\documentclass[12pt]{article}
\usepackage[utf8]{inputenc}
\usepackage[T1]{fontenc}
\usepackage{geometry}
\usepackage{xcolor}
\usepackage{amsthm}
\usepackage{mathrsfs}
\usepackage{fdsymbol}
\usepackage{mathdots} 
\usepackage{grffile}
\usepackage{wrapfig}
\usepackage{rotating}
\usepackage[normalem]{ulem}
\usepackage{textcomp}
\usepackage{capt-of}
\usepackage{hyperref}
\usepackage{cite}
\usepackage{mathdots} 
\usepackage{berentypestyle}
\usepackage{imakeidx}
\usepackage{todonotes}

\newtheorem{theorem}{Theorem}
\newtheorem{corollary}{Corollary}
\newtheorem{conj}{Conjecture}
\newtheorem{prop}{Proposition}
\newtheorem{revisionprop}{Proposition}

\newtheorem{revisioncorollary}{Corollary}

\newtheorem{lem}{Lemma}
\newtheorem*{claim}{Claim}
\newtheorem*{defn}{Definition}
\newtheorem{fact}{Fact}
\newtheorem*{rem}{Remark}
\newtheorem{exmp}{Example}
\newtheorem*{nota}{Notation}
\newtheorem*{readerNote}{NOTE TO READER}
\newtheorem{cutprop}{Proposition}

\newtheorem{cutthm}{Theorem}

\newtheorem{cutcor}{Corollary}

\newtheorem{embeddingprop}{Proposition}

\newtheorem{bmprop}{Proposition}

\newcommand{\Oz}{\textsc{Oz}}

\newcommand{\logasymp}{\asymp^{\mathbb{L}}}
\newcommand{\kpreceq}{\preceq^\kappa}
\newcommand{\kprec}{\prec^\kappa}
\newcommand{\kasymp}{\asymp^{\kappa}}

\newcommand{\forkindep}[1]{\mathrel{\mathop{\vcenter{\hbox{\oalign{\suralign{\kern-.3ex}\hfil$\vert$\hfil\cr\suralign{\kern-.7ex}$\smile$\cr\suralign{\kern-.3ex}}}}}\displaylimits_{#1}}}
\newcommand{\nrk}{\underset{-}{\blacktriangleleft}}
\newcommand{\D}{\mathbb{D}}
\newcommand{\reducedrel}[2]{#1 \backpropto #2}
\newcommand{\reducedone}[2]{#1\backpropto_1 #2}
\newcommand{\reducedtwo}[2]{#1\backpropto_2 #2}

\newcommand{\sfnL}[2]{\bigcup\limits_{x\in(#1,#2)}\bigcap\limits_{y\in[x,#2)}}
\newcommand{\sfnR}[2]{\bigcup\limits_{x\in(#1,#2)}\bigcap\limits_{y\in(#1,x]}}
\newcommand{\sfnlimit}[4]{\left(
\begin{matrix}
\left.\left\{p\colon p<\sup\left(\sfnL{#1}{#2}\mathfrak{L}_{{#4}(y)}\cap\sfnR{#2}{#3}\mathfrak{L}_{{#4}(y)}\right)\right\}\hspace{3mm} \right\vert\\
\left\{q\colon q>\inf\left(\sfnL{#1}{#2}\mathfrak{R}_{{#4}(y)}\cap\sfnR{#2}{#3}\mathfrak{R}_{{#4}(y)}\right)\right\}
\end{matrix}\right)}
\newcommand{\leftsfnlimit}[3]{\left(
\begin{matrix}
\left.\left\{p\colon p<\sup\left(\sfnL{#1}{#2}\mathfrak{L}_{{#3}(y)}\right)\right\}\hspace{3mm} \right\vert
\left\{q\colon q>\inf\left(\sfnL{#1}{#2}\mathfrak{R}_{{#3}(y)}\right)\right\}
\end{matrix}\right)}
\newcommand{\rightsfnlimit}[3]{\left(
\begin{matrix}
\left.\left\{p\colon p<\sup\left(\sfnR{#1}{#2}\mathfrak{L}_{{#3}(y)}\right)\right\}\hspace{3mm} \right\vert
\left\{q\colon q>\inf\left(\sfnR{#1}{#2}\mathfrak{R}_{{#3}(y)}\right)\right\}
\end{matrix} \right)}

\newcommand{\geneset}{\mathcal{G}}

\newcommand{\rinf}{r.\inf}
\newcommand{\rsup}{r.\sup}
\author{Alexander Berenbeim}
\date{\today}
\title{Foundations for the Analysis of Surreal-Valued Genetic Functions}

\newcommand{\nrgene}[2]{\unlhd^{#1}_{#2}}

\begin{document}
\maketitle
\begin{abstract}
Conway's surreal numbers, $\sur$, is a class-sized field that was originally introduced for the analysis of certain two-person games, but which has proven interesting from multiple (including model-theoretic) points of view.
For instance, Gonshor \cite{Gonshor} showed that $\sur$ can be equipped with a natural exponential function, which Ehrlich and van den Dries \cite{vdDEhr00} showed makes $\sur$ into a class-sized model of the real field with exponentiation.
Considering the truncated surreal numbers of height less than some ordinal results in a set-sized structure; Ehrlich and van Den Dries \cite{vdDEhr00} showed that the ordinals $\alpha$ such that truncation at $\alpha$ results in an exponential field that is a model of the reals with exponentiation were precisely the epsilon numbers.
In recent years, various additional structures and functions on the surreal numbers have been considered in the literature (e.g. restricted analytic functions, derivations, logs, the $\omega$ map, valuations, etc) demonstrating that the surreal numbers form a universal object in the sense that set-sized models naturally embed as substructures.

In this thesis we ask how far the results of van den Dries and Ehrlich on elementary truncations extend to expansions by \emph{genetic functions}.
We study the exponential and the $\omega$ map, the logarithm on its positive domain, and other recursively defined functions.
The induced restricted analytic operations provide a point of comparison, since their preservation of whole trees at epsilon heights is known independently of genetic admission.
We begin by amending  
the construction of arbitrary genetic functions given in \cite{R-SS}, so that we may properly compose functions, and so that one can easily recover the definition of $\exp$.
We then analyze our newly proposed inductive construction with two natural notions of complexity, that of \emph{generation}, which tracks the dependence on earlier genetic functions, and that of \emph{Veblen rank}, the dissertation's original fixed-epsilon-input growth invariant.
We add \emph{Berenbeim--Veblen rank}, which measures preservation of Veblen-height trees.
For a set $\mathcal{G}$ of admitted construction codes with joint evaluation, these bounds select a set-sized base structure from which we define an inductive theory $T_{\mathcal G}$.

The revised rank section proves unary closure bounds for both invariants and, for ordinal-bounded ranks, the bridge $VR(f)\le BVR(f)\le VR(f)+1$.
A BVR bound $\alpha$ supplies invariant trees $\sur(\varphi_{\alpha+1}(\gamma))$, including when $\alpha=0$.
Rank zero for either invariant means preservation of every epsilon-height tree.
Lettered BVR corollaries follow the corresponding preserved VR results, and a final remark explains their distinct partial behavior.
For individual finite-arity adjunctions we obtain a common preservation level by induction on the chosen constructions.
A two-valued function can nevertheless acquire its first positive value arbitrarily late.
The true inductive fragment of a base tree can therefore fail in a larger invariant tree.
We characterize elementary inclusions of whole trees by bounds on witnesses and ask when these bounds follow from the presentations.
\end{abstract}\pagebreak
\section*{Foreword}
\addcontentsline{toc}{section}{Foreword}
I returned to my dissertation after more than a half decade after its 'completion'. 
The circumstances under which it was composed and it was reviewed are unusual enough to warrant some discussion.
At UIC, my original advisor was  David E. Marker, and the germ of this project began as an independent study with him, where I would study the surreal numbers in parallel to ongoing work concerning transseries.
David Marker was a wonderful advisor, and I am grateful for his guidance and support, but for bureaucratic reasons, he had retired in the middle of my studies, and his former student, James Freitag, became my official advisor.
I am most especially grateful to James Freitag for his support and guidance, continuing as he did with Dave's laissez-faire approach.

However, that laissez-faire approach also let this project grow beyond the scope of what ordinarily constitutes a doctoral dissertation. I recall below the various threads and research questions that drove my work.
It is the \emph{sprawl} of the project that led to the difficulty faced by my committee in reviewing the materials.
After spending several months during the COVID lockdown trying to tie up thematic loose ends of the dissertation, given the size and scope of the project, I determined to limit the major body of the work to the material concerning the foundations of analysis for surreal valued genetic functions.
The main thrust of this theme is that one can remain agnostic regarding the set theory needed to study the analysis of genetic functions given that they are always properly bounded in complexity such that one can suitably cut off the binary tree of the surreal numbers with the simplicity partial order at an ordinal determined by that genetic functions \emph{Veblen Rank}.
In the paper, I defined Veblen rank, and will discuss this in greater detail below.
The dissertation was submitted for review in the summer of 2020, and over more than a year of reviews came and went with the occasional comment or request from my committee.
Three talks were prepared to cover the various background details in the dissertation, and the materials were successfully defended in October 2021. 

Despite my successful dissertation defense, I knew I was not done with this project.
In one respect, it was because I had always intended to formally verify this work, as I had also intended for my Masters work at the University of Waterloo.
Indeed, my motivation to seek out a research problem involving the surreal numbers grew out of my Masters work, which was concerned with producing a formal verification of the proof of the Weil Conjectures with the homotopy type theory fork of the Coq proof assistant.
What do the Weil conjectures, which are a set of four conjectures concerning the zeta function of a smooth projective variety over a finite field (proven by Pierre Deligne in 1974) have to do with the surreal numbers?
Well, in both the Homotopy Type Theory book and the fork for Coq, the surreal numbers are initially investigated and given some formal treatment as a natural inductive type, and my Masters work concerned the then in vogue exploration of HoTT and univalent foundations, locking onto the Weil conjectures as a suitably fertile problem to organize the development of HoTT-fork modules to replace base Coq's MathComp (a library of mathematical theorems).
This project itself was too ambitious for an ordinary Masters thesis and academic calendar.
More than half the thesis was spent elaborating on how replacing setoids with higher inductive types would allow for one to reasonably produce a valid proof object witnessing the Weil conjectures, and independent of the paper, there was and remains a gargantuan amount of background material one needs to have available in a proof assistant, particularly one that was actively being built, that were simply lacking.
In comparison, the surreal numbers, built via recursion, were comparably less of a lift than the Weil conjectures, as they were already in the library.

My initial exposure to the surreal numbers in this context prepared me to enjoy Knuth's book \emph{Surreal Numbers}, after which I then read Conway's book \emph{On Numbers and Games}, establishing my serious first contact with combinatorial game theory.
While I decided to pursue a PhD at UIC because of my interest in model theory, and desire to study real algebraic geometry with model theoretic tools under David Marker, the surreal numbers and game theory more broadly, remained more than a mere recreational interest.
So it was fortuitous that I was able to properly combine the two interests in my dissertation, even though I was unable at the time to also properly formalize the majority of this material.
Even after completing my dissertation, I would periodically return to its contents to work on expand results.

In some cases, during the return, I would find mistakes, typos or other issues in the original proofs, errors introduced by myself in exposition, or otherwise from authors whose corrigenda and errata I had not read in my initial research.
I began compiling these corrections and clarifications that I would need to make. 
Many of them surround Rubinstein-Salzedo and Swaminathan's work on the surreal numbers and analysis, as I had not seen their later updates when I read their initial manuscript in 2017.
However, a majority of issues were downstream from transcription errors.
It was to my dismay that I found out in 2022 that I would be unable to submit an updated, or corrected version of my dissertation to UIC; that after acceptance, it was final.
So I determined then instead to ensure that any future updates to be released on arXiV or be made available to the public would constitute a formally verified version, free of typos, and consonant with the work of the many mathematicians whose work I attempted to integrate into my own.
The enormity of this task and my own professional life left these revisions as an idle hobby for several years, much as I might have described my initial interest in formal verification after my Masters degree.

And yet, what a difference more than a decade makes! 
In the time from my first exposure to the surreal numbers, to present day, Lean and its MathLib has grown considerably, surpassing what I found available in Coq.
Additionally, transformer based large language models have grown in capabilities such that when I returned to revising this manuscript, I was able to use both Anthropic and OpenAI models to comb through more than 270 pages of text to identify \emph{brainos} of types 0,1, and 2.

It was Tobias Fritz at Waterloo who introduced me to the idea of the braino, with a (0)-braino being an ordinary typo that does not fundamentally alter the meaning or correctness of an argument or exposition, and which can be readily resolved by surrounding context. 
Higher order brainos then can be understood as follows: a (1)-braino amounts to a misstatement of a fact or definition, or a misattribution of a result, which can be readily repaired (often by adding what may have been omitted or omitting what may have been mistakenly added) -- a conceptual typo, if you will.
A (2)-braino is a more serious error, which may be a misstatement of a theorem, lemma, or proposition; a misattribution of a result; or a defective proof, argument, or construction, including those whose conclusions may remain true, but whose applicability may be irrelevant or at cross purposes with the larger context of an argument.

Over the year in which I had been working on this revision, I have seen the capabilities of these models improve. Initial combing through the dissertation, these models were overly eager to find mistakes beyond mere typos, classifying arguments as wrong or damaged, when upon inspection it was clear that they were themselves confused by differences between sets and Classes, and that the scope of the dissertation when fed into the context window would hamper the ability to fix at scale.
This lead to the development of an interesting regime for repairing the text: the evolution of a dialectic model where the brainos were to be treated as tickets. 
In each ticket, I would grill the models about the mistake, having in many cases to defend my own work, or direct the models to properly understand what they were ignoring or omitting.

The second use of models was to expedite the formal verification of the text
The Lean4 MathLib has grown considerably since I first began formalizing results in this dissertation into Coq during my PhD.
Not only have capabilities of these models have improved where the impression of mathematical understanding via text conversation is concerned, they evidently have improved with respect to faithfully converting the mathematical statements made in LaTeX into Lean4 code.
In particular, I am most impressed with ChatGPT Astra 6.3, which has been able to convert the lion's share of the revised dissertation into Lean4 code.
This code will be made available on my \href{https://github.com/logostheorist/foundations_for_surreal_analysis}{GitHub}, and I will continue to work on it to ensure that it is complete and correct.

The most fundamental and destabilizing issue that was found was a counterexample to several results involving the Veblen rank introduced in the original paper. 
The Veblen rank was defined as a measure of the complexity of a genetic function, and it was used to determine the height at which a given genetic function would preserve the surreal tree.
The definition of Veblen rank remains, but it appears inadequate for the full task, and several key theorems needed substantial repair, which was largely handled by the introduction of the Berenbeim-Veblen rank, and a ratcheting Lemma to handle the pathological corner cases found by an Anthropic model.
The Berenbeim-Veblen rank similarly describes the complexity of a genetic function in terms of the least ordinal determining which ordinals in the Veblen hierarchy suffice to truncate the surreal tree and close a function.
Whereas the original Veblen rank looked at the fixed epsilon height trees, the Berenbeim-Veblen rank looks at the preservation of fixed Veblen ordinal function heights. 

However, my experience has also made me deeply skeptical of autoformalization efforts that remove intimate human-in-the-loop efforts.
During this revision I repeatedly had to push back when an AI agent lost sight of the point of an argument.
As an example in the text, consider the estimate for the size of the support in Fact~\ref{iotafacts}(7).
An OpenAI agent tried $1=\omega^0\cdot 1$ and found that the printed estimate gave $1\leq 0$.
It proposed devoting a separate correction to the exception and inserting a maximum with $1$ into the formula.

I asked the agent to return to the meaning of a formal sum in an ordered real vector space.
The real numbers are our scalars.
The constant term occupies at most one place in the support, however large its coefficient.
What needs proof is how many distinct exponents of bounded length can occur in strictly decreasing order.
The infinite cardinal bound we use already takes care of every finite support.

Lean could check both the counterexample and the estimate we needed.
It fell to me to insist that the agent explain what the estimate was for.
That question matters throughout this work, and agents without consistent intervention were liable to move beyond the immediate autoformalization task.

In one instance I had given two different answers to the same question.
At the beginning of Chapter~6 of the original dissertation I said that $\kappa$ and $\lambda$ were not entire genetic functions, and thirteen pages later I said that they were.
How could we use $\log$ in defining a function on all the surreal numbers when we could not even take the logarithm of zero?
It helped to ask just which numbers we were taking logarithms of.
In either recursion, even after any finite number of logarithms, they have the form $\omega^{\omega^a}$.
We found a function defined on the whole tree which gives the logarithm at every one of these arguments.
We verified in Lean that this function, and then $\kappa$ and $\lambda$ individually, satisfy our revised definition of a genetic function.
The second answer was right, and \hyperref[erratum:atomic-admission]{Correction~204} supplies the missing argument.

In all, there have been over two hundred corrections made to the original dissertation, with a full corrigendum and erratum included in the Appendix of this document.
Many of the amendments suggested by the models were minor, but some, as in this example, required new proofs.
The text and voice remain my own.
I am grateful in part for the many mathematicians whose work I have cited and been inspired by, and I am grateful that we happen to be living at a time where I can repair something dear to me that I knew needed the attention.
I am also grateful that I may share the scope and fruits of these collective efforts with the reader, whose attention I now direct to an overview of the motivating questions and material covered in my dissertation, and corrected in this revision.

\newpage
\begin{center}
  {\large\bfseries From genetic functions to elementary truncations\par}
\end{center}

\noindent
As mentioned above, the dissertation grew out of a study pairing the surreal numbers with transseries; it also grew out of a question about how much we could know about the Class of surreal numbers when studying a subset of them.
When we truncate the surreal tree, which first-order truths about the numbers that remain are preserved?
For an ordinal $\alpha$, write $\sur(\alpha)=\{x\in\sur:\iota(x)<\alpha\}$, where $\iota(x)$ is the birthday of $x$.
Our inspiration is the theorem of van den Dries and Ehrlich that, at every epsilon number $\alpha$, the \emph{whole} tree $\sur(\alpha)$, with the induced restricted analytic functions and exponentiation, is an elementary substructure of the corresponding surreal expansion \cite[Corollary~5.5, p.~187]{vdDEhr00}.
Their erratum leaves this conclusion intact \cite[p.~295]{vdDEhr01Erratum}.
We ask which heights play a similar role when we expand the ordered field by a given family of genetic functions.

\medskip
\noindent\textbf{Which trees are closed under the operations?}
The search for a bound on the birthday of a product led us to study how arithmetic propagates complexity.
Correction~76 separates the proved surd inequality from the open full birthday estimate.
Revision~26 distinguishes two uses of the Veblen hierarchy.
Veblen rank measures output growth on a fixed epsilon-height input tree.
Berenbeim--Veblen rank measures preservation.
For example, if a family of unary functions has a common bound $m$ on this second rank, every member $g$ satisfies
\[
 g\bigl(\sur(\alpha)\bigr)\subseteq\sur(\alpha)
 \qquad\text{for every }\alpha=\varphi_{m+1}(\gamma),\quad \gamma\in\ord.
\]
Corrections~78--82 clarify how the arguments of a recursive call, the earlier functions it uses and the choice of presentation enter the bounds.

\medskip
\noindent\textbf{Which trees contain the witnesses?}
Consider two set-sized trees $A=\sur(\alpha)\subseteq B=\sur(\beta)$ closed under the named operations, with the same interpretations on shared inputs.
Their inclusion preserves term values and hence quantifier-free truth in the expanded ordered-field language.
Suppose now that $B\models\exists y\,\psi(\bar a,y)$ for parameters $\bar a$ from $A$.
How early can a witness appear?
Put
\[
 W^B_\psi(\bar a)=
 \min\{\iota(y):y\in B,\ B\models\psi(\bar a,y)\}.
\]
The inequality $W^B_\psi(\bar a)<\alpha$ says exactly that some witness in $B$ belongs to $A$.
By the Tarski--Vaught criterion, these inequalities for all formulas and all such parameters are equivalent to $A\preccurlyeq B$.

For a $\forall\exists$ sentence with a quantifier-free matrix, it suffices for downward transfer to find a tuple of witnesses in $A$ for each tuple of parameters from $A$ whenever $B$ satisfies the sentence.
Can the complexity of the functions and the formula give a uniform bound on the birthdays of such witnesses?
This question connects the study of ranks to our broader aims of identifying elementary embeddings between truncations and understanding which genetic theories are model complete or have homogeneous models.
These problems remain open in the generality envisaged here.

\begin{center}
  {\large\bfseries Witnesses and closure on a family of trees\par}
\end{center}

Which classes have a representative in the tree?
If we apply the chosen operations to any branches in the tree, can we continue to calculate at that same height?

\medskip
\noindent\textbf{The first witness.}
Write $A_\alpha=\sur(\alpha)$.
The trace of a class $C$ on the tree is $C\cap A_\alpha$.
If $C$ has a simplest member $c$ in the tree order, then $c$ is an initial segment of every member.
Hence
\[
 C\cap A_\alpha\ne\varnothing
 \quad\Longleftrightarrow\quad c\in A_\alpha
 \quad\Longleftrightarrow\quad \iota(c)<\alpha .
\]
The first height is $\iota(c)+1$.
For a general inhabited fiber several witnesses may attain the least birthday.
If $\bar a$ has maximum birthday $h$ (zero for the empty tuple), the first positive height containing the parameters and a witness is $\max\{h,W^B_\psi(\bar a)\}+1$.
We still evaluate $\psi$ in $B$.

\medskip
\noindent\textbf{Closure under finite composition.}
The role of the ranks is to identify families of heights $\alpha$ at which every named operation preserves the whole tree.
For each such $\alpha$ require
\[
       g[A_\alpha^{n_g}]\subseteq A_\alpha\qquad(g\in\mathcal G),
\]
including constants of arity zero.
Every intermediate value then belongs to $A_\alpha$ and may be used as an input to the next operation.
Induction on terms gives the same guarantee for all finite compositions, with no increase in height.
For unary operations a common $BVR$ bound $m$ gives every $\alpha=\varphi_{m+1}(\gamma)$.
The least such height is a separate question.
To transfer $\forall\exists$ sentences we also need the appropriate witnesses.

\medskip
\noindent\textbf{How much of the class is present?}
The simplest member of our class is $\kappa(0)=\omega$ \cite[Remark~5.22, p.~29]{BM00}.
Its first height is $\omega+1$.
That tree contains $\omega$ and $1$ but misses their sum.
For the field operations, exponential and positive logarithm, the first height is $\epsilon_0$ by \hyperref[erratum:epsilon-ordinal-truncations]{Clarification~1}.
Here we extend reciprocal and logarithm by zero off their domains for the closure test.

The number $\omega+\omega^{-\epsilon_0}$ lies between $\omega$ and $\omega+1$, hence in the same exp-log class.
Yet it lies outside $A_{\epsilon_0}$.
Otherwise subtraction would put $\omega^{-\epsilon_0}$ in the tree, although its birthday is at least $\epsilon_0$ \cite[Lemma~4.1, p.~181]{vdDEhr00}.
Adding $\kappa$ requires $\kappa(1)=\epsilon_0$.
For both $\kappa$ and $\lambda$, Theorem~\ref{restored:log-atomic-closure} gives closure at every $\varphi_2(\gamma)$.

\begin{center}
  {\large\bfseries Four cautions from surreal analysis\par}
\end{center}

What can the ranks tell us about limits?
Consider the entire genetic function $f(x)=\omega^{x^2}$.
At zero its value is $1$.
For every $x\ne0$, however small, $f(x)$ exceeds every natural number.
As $x$ approaches zero, these values eventually fall below each positive infinite number.
They approach the gap $\infty$ above the finite numbers.

\medskip
\noindent\textbf{Bounded monotone behavior can lead to a gap.}
As $x$ decreases to zero in $(0,1)$, the values decrease and lie between $1$ and $\omega$.
They have no surreal infimum.
From the other side, the natural numbers are bounded above by $\omega$ and have no surreal supremum.
The same gap appears in both problems.

\medskip
\noindent\textbf{Approach to a gap need not be Cauchy.}
Every punctured neighborhood of zero contains positive $x$ and $x/2$ for which $f(x)-f(x/2)$ is infinite.
Order comparisons on either side of a gap need not yield a narrow bracket around it.

\medskip
\noindent\textbf{An everywhere defined formula can be discontinuous.}
The open ray below $\infty$ has inverse image $\{0\}$.
On $[0,1]$ the function skips $2$ between its endpoint values.
The intermediate value theorem requires continuity in the topology specified in Section~\ref{prelim:fundamentalsofsa}.

\medskip
\noindent\textbf{Rank zero allows all three phenomena.}
Squaring and the omega map preserve every epsilon tree, so $VR(f)=BVR(f)=0$.
The ranks control where the values lie.
Even the simplest question about an intermediate value asks for a witness.
In this example no such witness for $f(x)=2$ exists in the entire surreal order.

What if there \emph{is} a witness, and we have cut it off?

\begin{center}
  {\large\bfseries Most Substantive Updates\par}
\end{center}
On page~221 of my original dissertation I asked whether a function mapping the surreal numbers onto themselves would still be onto when restricted to one of our trees.
I checked injectivity and went on to the next result.
An injection stays injective on restriction.
For a surjection I had to find a preimage in the tree for each target I had kept.

In Proposition~\ref{prop:missed-zero} we construct an entire genetic permutation which preserves every epsilon tree and sends $\epsilon_0$ to zero.
Its restriction to the first such tree misses just one number, zero, whose only preimage is the very first ordinal we left out.
How much of the assertion can we recover?
For a globally onto map preserving $\sur(T)$, Lemma~\ref{veblenrankmodels} gives an exact test. Its restriction is onto if and only if the least possible birthday of a preimage of each retained target is strictly below $T$.
For tuples we take the greatest birthday of a coordinate.
Under the joint evaluation and replacement hypotheses of Proposition~\ref{prop:onto-heights}, there are arbitrarily high epsilon trees on which all the designated surjections are onto at once.
I had hoped to generalize the theorem of van den Dries and Ehrlich by keeping track of the birthdays of the values of genetic functions.
I now want to know how early we can find witnesses for the formulas in which those functions occur.

\newpage
In Section~\ref{furtherresultstg} I asked what happens to a witness as we extend a branch.
For $h(x)>0$ we need just one nonnegative Left value.
If its term depends only on the predecessors, the same assignment works on every extension.
I had asked in Conjecture~\ref{branchextension} for the inequality to hold at every new pair as well.
Even $v+1-2u$ defeats this stronger demand.

What if a Left term uses $x$ itself?
Take $\min(0,\xi-x)$ for each $\xi<\epsilon_0$, with no Right terms.
These continuous functions are linearly ordered by pointwise comparison.
At every ordinal below $\epsilon_0$ some term is zero.
At $\epsilon_0$ they are all negative.
The value of the cut drops from one to zero just where I needed the induction to go through.

I retract the assertion of Theorem~54 of the dissertation that every entire genetic function is strongly tame.
The unit step already refutes it.
The \hyperref[proof:strict-samples]{replacement test} asks us to sample an interval in increasing order at a fixed threshold.
Count each successive pair that crosses the threshold or has an endpoint on it.
For a nonconstant slice the counts must stay bounded as we vary the sample, and this condition also suffices.
At threshold zero every pair in the zero plateau of the step counts.

In introducing the intermediate value theorem of Rubinstein-Salzedo and Swaminathan I had also omitted their requirement of continuity in the topology they specify \cite[arXiv v3, Theorem~37, p.~22]{R-SS}.

In the case of the Berarducci--Mantova derivative I went too far in the other direction.
On page~211 I dismissed it as lying outside the scope of the dissertation because, I said, it was not entire genetic.
I withdraw that assertion and leave the question open.
We have nevertheless been able to compute both its ranks.
They are zero, and the derivative, though it fails even to be tame, is uniformly continuous in the order sense and takes intermediate values (Propositions~\ref{proof:bm-ranks} and~\ref{proof:bm-levels}).

\newpage
\begin{center}
  {\large\bfseries Surreal numbers and transseries since the dissertationdefense\par}
\end{center}

\noindent
The Berarducci-Mantova derivative brings me back to the two subjects I began studying together with Dave Marker.
In 2022, Bournez and Guilmant gave sufficient conditions for a surreal field to be closed under exponentiation, logarithms, differentiation and antidifferentiation \cite{BournezGuilmant2022}.
We use one of their estimates here. Even after bounding the birthday of each path contribution, we must still bound the order type of the support.

Naturally, one should ask if we can go on taking leading exponents indefinitely, when will we reach a generalized epsilon number?
In Theorem~\ref{finitetower} we use a fixed point criterion from Bagayoko and van der Hoeven's \emph{Surreal substructures}, published in 2024 \cite{BagayokoVdH24}.
Their 2023 preprint \emph{Surreal numbers as hyperseries} gives a unique hyperserial description of \emph{every} surreal number, with a surreal parameter for each infinite path in the expansion \cite[Theorem~1.3, p.~8]{BagayokoVdHHyperseries2023}.

In 2024 Rolin, Servi and Speissegger represented certain fields of germs of definable functions at $+\infty$ by transseries \cite[Main Theorem, p.~13]{RolinServiSpeissegger2024}.
Cut off such a series and we still have the series of a germ in the same field.
I wanted to do much the same thing with sign sequences in the dissertation, and to ensure that the results can be transported across representations.

In 2021 Ehrlich and Kaplan asked whether every model of the theory of the real exponential field has an initial copy in $\sur$ \cite[p.~25]{Ehr-Kaplan2021}.
In October 2024 Pietro Freni treated elementary extensions of the real exponential field \cite[Corollary~5.14, p.~33]{Freni2024v2}.

Now consider what this leaves out -- a countable elementary submodel satisfies the same theory and cannot even contain a copy of $\R$.
This omission \emph{consistently} tripped up every agent in review, even after explicitly coding it into the \texttt{AGENTS.md} file once more than 100k were used in conversation sessions.
Importantly, Freni's 2026 revision covers every model \cite[(C2), p.~4, and \S5.1]{Freni2026v5}.
He credits Mantova with suggesting how to apply the work of Ehrlich and Kaplan.

The story of how I came upon Freni's proof is illustrative of the dynamic needed to use LLMs for autoformalization.
An OpenAI agent had mistakenly recommended that I withdraw the assertion in the Introduction about initial embeddings of models of the theory of $\R_{\exp}$.
In its eagerness to find fault with the text, it had hallucinated the claim that every such model was isomorphic to a \emph{whole} truncation of $\sur$ was made in the text.
I pointed out that the real numbers alone would make this absurd.
A full tree omitting $\omega$ consists of finite sign sequences and is at most countable. One containing $\omega$ is non-Archimedean.
I asked the agent to find where I had said such a thing and, if I had, to correct it.
It could find no such passage. What was in the text that could raise a related question is found on pages~247--248 of the dissertation, where I had asked for an isomorphism onto an initial subtree $B$ \emph{of} $\sur(\alpha)$.

Had I not already had intimate familiarity with the subject, the mechanics of my papers argument, and the limitations of agents, it is entirely possible that I could have approved a perfectly sound refutation of something I had never said, never argued, and would have facially rejected given rudimentary mathematics education.
This is why I want a human in the loop who knows the mathematics well enough to notice when the question has changed.

These tools work best when you can task them with specific search and repair queries. Many mistakes identified in the paper were downstream of typos, omissions, and transcription errors. These mistakes persisted as misclassification and improper internal representations of the document. It was only after initial repair and an ongoing dialogue that agents gradually were able to correctly repair profound mistakes actually present in the text, and most fortunately, produce stronger results than those which were initially proven.

In many cases, this also relied on the increased competence that agents have come to possess in terms of tool use matched to specfici queries. Regarding the Freni pre-print, I had asked the agent to look for a proof that the image could be made initial.
That search turned up Freni's preprint, and in the Introduction we determine the least epsilon height of a tree containing a given initial copy.

In all, I am grateful that I can close this chapter of my life, repairing what I knew to be broken, and leaving a solid foundation for others.
I also am excited for the future of mathematical research, not because I believe these tools will \emph{democratize} knowledge production, or other meaningless tripe, but because these tools are in fact quite capable of performing certain combinatorial calculations that at large scales are simply exhausting for ordinary mathematicians.
Rather than assume these systems will replace humans at this activity, I suspect, and indeed hope, they will be used closer to Hilbert's dream.

\clearpage

\tableofcontents
\pagebreak

\section{Introduction}
%
%
%
%
%
%
%
%
%
Conway \cite{ONAG} introduced the ordered field $\sur$ of surreal numbers, which extends the field $\R$ of real numbers to a Class sized object.
Gonshor et al interpret this Class sized object as a lexicographically ordered binary tree that is endowed with a partial well-ordering $\le_s$ such that a surreal number $x$ is a simpler than a surreal number $y$ if and only if $x$ may be regarded as an initial segment of $y$ when numbers are interpreted as branches of the underlying tree.
Van den Dries and Ehrlich \cite{vdDEhr00} show that $\sur$, endowed with Kruskal's exponential as first published by Gonshor, is an elementary extension of the real exponential field.
They further show that $\sur$, equipped with restricted analytic functions and exponentiation, is an elementary extension of the field of real numbers with restricted analytic functions and real exponentiation.

Which models can we find inside this tree?
A substructure $A$ of $\sur$ is \emph{initial} if $x<_s y$ and $y\in A$ imply $x\in A$.
Ehrlich showed that every real closed ordered field is isomorphic to an initial subfield of $\sur$ \cite[Proposition~1.2, p.~2]{Ehr-Kaplan2021}.
Every model of the theory of $\R_{\rm an,\exp}$ admits an initial elementary embedding into the corresponding surreal expansion \cite[Corollary~10.3, p.~32]{Ehr-Kaplan2021}.
For the language of ordered fields with exponentiation alone, Ehrlich and Kaplan posed the question in 2021 \cite[\S9, p.~25]{Ehr-Kaplan2021}.
Freni has since proved that every model of the theory of $\R_{\exp}$ likewise admits an initial elementary embedding \cite[(C2), p.~4, and proof of Corollary~5.14, pp.~48--49]{Freni2026v5}.

Which whole trees are elementary?
For every epsilon number $\epsilon_\gamma$, van den Dries and Ehrlich proved that $\sur(\epsilon_\gamma)$ is elementary in the surreal field with the induced restricted analytic functions and exponentiation, hence also in its exponential and ordered-field reducts \cite[Corollary~5.5, p.~187]{vdDEhr00}, \cite[p.~295]{vdDEhr01Erratum}.
Ehrlich's work on homogeneous universal models \cite{Ehrlich1989} motivates the corresponding question for genetic expansions.
The true $\forall\exists$ fragment of a fixed base admits joint embedding by Lemma~\ref{tgjep}.
Even ordinary amalgamation can fail by Proposition~\ref{prop:marked-span}.
For the selected axioms both questions depend on the selection.
The intended expansion can even fail to satisfy the true fragment, as explained at Proposition~\ref{sursatstg}.

A primary question motivating this research has been given a particular function $f:\sur\to\sur$, is there an identifiable subclass of ordinals such that "cutting off the construction" at that length preserves the given structure.
While this seems perhaps impossible to do in general, by refining the construction of genetic functions to be in line with their definition in \cite{Fornasiero}, and introducing the Veblen rank, I establish that if a genetic function has Veblen rank zero, each $\sur(\epsilon_\gamma)$ is closed under it, while if it has nonzero Veblen rank $\alpha$, each $\sur(\varphi_{\alpha+2}(\gamma))$ is closed under it.
These are sufficient closure bounds rather than a characterization of every closed truncation.
In particular, we provide a definition of genetic function that captures the properties of many well-studied definitions appearing in the literature \cite{ONAG, Gonshor, vdDEhr01, R-SS}, among them being composition as well as their first order properties.
The exponential is an entire genetic function of Veblen rank zero.
The induced unary restricted analytic functions also have rank zero by the closure theorem of van den Dries and Ehrlich.
We leave their general genetic admission open in Section~\ref{restricted-analytic-functions}.
The revised rank section introduces preservation-based Berenbeim--Veblen rank alongside the original Veblen rank.
For Gonshor's surreal extensions $\Phi_\alpha$, Section~\ref{Veblen} proves the birthday estimate and ordinal agreement required by Theorem~\ref{Veblenfunctionveblenranks} and verifies genetic admission.
Both global ranks equal $\alpha$.
The polynomial upper bounds are stated separately for each invariant in Proposition~\ref{vrkpoly} and Corollary~\ref{cor:bvr-polynomial}.
For the examples in Section~\ref{newtheories} we may ask which additional hypotheses yield homogeneous models.
Closure under the functions alone cannot settle this question.

\subsection{Background}
  Deep connections between various abstract two-player games and logic abound in mathematical literature.
  Games have been used to study set theory; descriptive set theorists use games to study Baire space and complexity; Henkin used games to give a semantics for infinitary languages;  Ehrenfeucht-Fra\"iss\'e games are used to build partial embeddings between structures in classical model theory, and in general, Hodges and others study how games can be used to produce families of pairwise non-isomorphic structures.

One particular class of abstract games rife with examples of interest for logicians is the class of \emph{combinatorial games}.
These are abstract two-player games with no hidden information, and no chance elements, and which are recursively defined in terms of simpler games.
The two players of these games are traditionally named Left and Right, who play alternately, and whose moves affect the \emph{position} of a game in a manner determined by the rule set of a game.\footnote{ Throughout this document, the term game refers to an individual position in a combinatorial game, and the available moves to a given player are referred to as Left and Right options respectively.
Each option is a direct move from the current game position to a new game position, which in turn affects the available options for the next player.}

The Class of \textbf{partizan games}\footnote{ Although the formal study of \emph{partizan games} can be said to have been underway when Zermelo first analyzed chess at the turn of the $20^{th}$ century, the Class of partizan games was not defined in earnest until Conway, Berlekamp, and Guy began to study them in the latter half of the $20^{th}$ century.
This Class contains many familiar games, like Go and Chess.}, denoted by $\cat{PG}$, which distinguishes the two players by the moves available to them\footnote{Specifically, Left and Right have distinct, non-identical option sets.}, ought to be of particular interest to logicians.
Conway \cite{ONAG} established that this class of games can be recursively endowed with a partial ordering relation and with a notion of addition, which endows $\cat{PG}$ with the structure of a partially ordered abelian group.
Following the work of \cite{Ehrlich1989, lurie2002, Moews}, $\cat{PG}$ is the universal homogeneous embedding model for the theory of partially ordered abelian groups.
These include $\ell$-groups, and interval effect algebras, which interpret the semantics of deductive systems.

The recursive construction of the class of partizan games, of $\le$, and of $+$ also leads to a \emph{distinguished} subclass: the surreal numbers, denoted by $\sur$.
One can recursively define multiplication on this ordered abelian group and endow it with the structure of an absolutely saturated real closed ordered field in Ehrlich's sense (Section~\ref{prelim:mtwithclasses}).
The recursive process outlined in \cite{ONAG,Gonshor,Alling} for defining multiplication, and in \cite{Gonshor} for defining $\exp$, imitates the game construction of \cite{ONAG,Gonshor}, and a function constructed this way has been called a genetic function.

Throughout this dissertation, our primarily interest is in the global surreal valued functions that can be defined with respect to a recursive construction whose unique value is expressible in terms of a partizan game respecting order and uniformity conditions.
Precisely, the Left and Right options of the genetic function are defined with respect to surreal numbers and genetic functions of lower complexity than the term presently being evaluated.
In this dissertation, we make these notions precise in general by building off the work of Gonshor, Ehrlich, van den Dries, and others.

  Although the literature is rife with genetic functions, there have been scant few that actually attempt to define genetic functions in general.
  Specifically the seminal work of \cite{Fornasiero, Fornasiero2006RecursiveDO ,R-SS} provides the basis of a general definition for a surreal-valued genetic function.
  My modest contribution here is to correct for minor defects in \cite{R-SS}, described below, and make explicit the fundamental relationship between uniformity and simplicity that allows us to recursively construct surreal-valued functions as one recursively constructs surreal numbers.
  
The original program had three aims.
We distinguish their status here.
\begin{enumerate}
    \item[(I)] Bound Veblen rank.
    Corollary~\ref{genebounds} gives uniform preservation for set-indexed individual constructions with joint evaluation, and bounds both unary ranks.
    \item[(II)] Identify homogeneous universal models.
    The original proposal used the whole surreal expansion for the true $\forall\exists$ fragment of an invariant base.
    It fails in general, as explained at Proposition~\ref{sursatstg}.
    The witness criterion of Proposition~\ref{prop:witness-criterion} addresses elementary inclusions of whole truncations.
    \item[(III)] Investigate whether, for arbitrary ordinals $\alpha$, one can study specific classes of genetic functions corresponding to $\alpha$ inside $\cat{ZFC}$ by restricting the definition of genetic functions over the convex subclasses to proper convex sets of the corresponding initial subtree identified with the Veblen rank of the genetic function.
\end{enumerate}


  This approach in turn ought to serve as the basis for defining genetic functions for other distinguished (partially) ordered abelian groups, even though it will require going beyond the contemporary convention of regarding surreal numbers solely in terms of their sign sequences.
  The approach considered in this dissertation is an attempt to reconcile the differing approaches to defining the surreal numbers in the literature, and in particular the subtle distinction between a partizan game being in canonical form, that is, of minimal set theoretic rank and options, and a surreal number in the sense of Gonshor having a canonical form being expressible in terms of a sign sequence.
  The subtle distinction here is that the latter can be said to be the \textbf{position closure} of the canonical form (see Section 2.1 for further details).
  This distinction is important, as we find that the uniformity condition we wish to impose must extend to the maximal position closed Class of options (see Section 2.4 for further details), which following \cite{R-SS} we call the \emph{Dedekind representation}.
  Using recursively define Conway cuts for option terms satisfying certain properties that extend to the Dedekind representation of the function output, we can then identify the initial subtrees satisfying the properties of the function and further ensure that all such functions are closed under composition (when composed with other entire genetic functions).

  Curiously, Conway expresses his dismay in the Epilogue of the second edition of \cite{ONAG} regarding the development of research into the surreal numbers in terms of sign sequences and the importance of researching genetic definitions in the general sense, as follows:
  \begin{quote}

This has the great advantage of making equality be just identity rather than an inductively defined relation, and also of giving a clear mental picture from the start.
However, I think it has probably also impeded further progress.
Let me explain why.

The greatest delight, and at the same time, the greatest mystery, of the Surreal numbers is the amazing way that a few simple "genetic" definitions magically create a richly structured Universe out of nothing.
Technically, this involves in particular the facts that each surreal number is repeatedly redefined, and that the functions the definitions produce are independent of form.
Surely real progress will only come when we understand the deep reasons why these particular defintions have this property?
It can hardly be expected to come from an approach in which this problem is avoided from the start?

The sign-sequence definition has also the failing that it requires a prior construction of the ordinals, which are in ONAG produced as particular cases of the surreals.
To my mind, this is another symptom of the same problem, because the definitions that work universally should automatically render such prior constructions unnecessary.
There is also a peculiar emphasis on the number $\frac{1}{2}$ that is totally unnecessary -- in ONAG $\{ \frac{1}{3} | \frac{2}{3}\}$ is just as good a definition of $\frac{1}{2}$ as $\{0|1\}$ is -- and that I think serves to obscure the underlying structure.

I believe the real way to make "surreal progress" is to search for more of these "genetic" definitions and seek to understand their properties.
  \end{quote}

  This complaint is curious because in correspondences with Ehrlich \cite{Ehr01} Conway expressed regret in terms of how he expressed the inductive structure of numbers in terms of birthdays and ambiguity over what was meant by x being simpler than y.
  The sign sequence approach and the corresponding binary tree has the benefit of making the concept of simplicity explicit: a surreal number (sign sequence) x is simpler than a surreal number (sign sequence) y if it is a proper initial segment of y.
  
  The surreal numbers form a densely linearly ordered subgroup of $\cat{PG}$, equipped with a complete simplicity hierarchy.
  Our aim is to use its canonical cut realizations and Veblen-rank bounds to identify initial truncations satisfying $T_{\mathcal{G}}$, and to establish the extension properties yielding homogeneity of the surreal expansion.

The author proposes that this is a \emph{distinguished group} in the following sense: it can be endowed with a notion of commutative multiplication, and the canonical form of elements of the group (those of minimal set theoretic rank) correspond to branches in a tree such that the initial segments of each branch correspond to the options of the position closure of the canonical form of the game.
What distinguishes this group from other substructures of $\cat{PG}$ is that one can define polynomials and by extension, genetic functions, using the game notation, which can equivalently be understood as the unique minimal set-theoretic realization of a partial type; in the case of the surreal numbers, the unique minimal realization of a cut (see Section \ref{cuesta-dutaricuts} for further details).

To make all of this explicit, we now provide the sign sequence definition of surreal numbers:

\begin{defn}
A \textbf{surreal number}\index{surreal number} $a$ is a function from an initial segment of the ordinals $\ord$ into the two valued set $\{\ominus,\oplus\}$ \cite{Gonshor}.
The surreal numbers can be lexicographically ordered with the rule that $\ominus<\emptyset<\oplus$, and can be informally understood as an ordinal length sequence consisting of pluses and minuses which terminate.
We call such sequences \textbf{sign sequences}.
This includes the empty sequence.

In turn, the \textbf{surreal numbers}\index{surreal numbers}, $\sur$, can be identified with the binary tree \[\bigcup\limits_{\alpha\in\ord} {}^\alpha2=2^{<\ord},\] which can be endowed with the aforementioned lexicographical linear ordering.
\end{defn} 

\begin{rem}Gonshor's construction is contrary to the construction presented in \cite{ONAG}; the principle advantage of adopting Gonshor's definition is that we are able to reason directly about the complexity of a surreal number without also needing to consider the equivalence class to which the number belongs as in the Conway construction. 
\end{rem}
Furthermore, we are able to introduce the following function:
\begin{defn}
Let $\iota:\sur\to\ord$ denote the function which determines the domain of a surreal number, i.e. for $a\in \sur$, $\iota(a)=\alpha$, such that $a:\alpha\to \{\ominus,\oplus\}$.
\end{defn}

\begin{rem}
While Gonshor refers to $\iota$ as the \textbf{length}\index{length} of a surreal number, given that there is a corresponding sign sequence, Ehrlich refers to $\iota(a)$ as the \textbf{tree-rank}\index{tree rank} of a surreal number $a$.
This is directly related to the notion of the \emph{birthday of a game}, introduced by Conway and Knuth, which will be examined in more detail in Section \ref{PG}.
\end{rem}

In turn, by identifying sign-sequences with branches of a binary tree, we can interpret the Class of all sign sequences as a lexicographically ordered binary tree in the spirit of Ehrlich \cite{Ehr01,Ehr02}.
Specifically, we have the following definitions:

\begin{defn}
 Let $<_s$ denote the \textbf{simplicity} partial order, so-called because each surreal number can be assigned to an ordinal indicating the level of recursion via the \emph{birthday function} (equivalently, the $\iota$ mapping) so that $x$ is said to be simpler than $y$ if x is born prior to y, e.g $\iota(x)<\iota(y)$, and $x$ is an initial segment of $y$.

Equivalently, $x$ is \textbf{simpler than} y if and only if $x$ is a proper initial segment of $y$.

 Equivalently, when regarding surreal numbers as functions from ordinals to a two-valued set, we say that $x$ is simpler than $y$ if there is some ordinal $\alpha\in \iota(y)$ such that $y\upharpoonright\alpha =x$.

 Equivalently, using the game notation of the cut construction, supposing that $x,y$ are surreal numbers such that $x=X|Y$, where $X$ is used to denote the set of \emph{left options} of $x$ (the moves available to the Left player), and $Y$ is used to denote the set of \emph{right options} of x (the moves available to the Right player), and $X<x<Y$,  we say $x$ is \emph{simpler in the tree-theoretic sense than} $y$ whenever $X<y<Y$ and $x\ne y$.

A tree $\langle A,<_s\rangle$ is a partially ordered Class such that for each $x\in A$, the Class of predecessors $pr_A(x)=\langle y\in A\mid y<_sx\rangle$ is well-ordered by $<_s$, and $x$ is said to have \textbf{tree-rank}\index{tree-rank}\index{birthday} $\alpha$, denoted by $\rho_A(x)=\alpha$, where $\alpha$ is the order type of $pr_A(x)$.
Precisely, the birthday function (equivalently, the $\iota$ mapping) assigns each surreal number to the \textbf{tree-rank} of its set of predecessors.
 
A \textbf{root} of a tree $A$\ is a member of the zeroth level, the $\alpha$ level of a tree A is the Class $Lev_A(\alpha)=\{x\in A\mid \rho_A(x)=\alpha\}$.

If $A$ is a tree, and $x,y\in A$, then y is an \textbf{immediate successor} of x if $x<_sy$ and $\rho_A(y)=\rho_A(x)\oplus 1$.
If $(x_\alpha)_{\beta}$ is a chain ordered by $<_s$ of order type $\beta$, then $y$ is an immediate successor  of the chain if $x_\alpha<_sy$ for all $\alpha\in \beta$ and $\rho_A(y)=\inf\{\gamma\in \ord\mid \forall \alpha\in \beta. \gamma>\rho_A(x_\alpha)\}$.
 
A binary tree $\langle A,<_s\rangle$ is \textbf{full} if every element has two immediate successors and every empty chain or of limit ordinal length has an immediate successor.

A binary tree $\langle A,<_s,<\rangle$ is \textbf{lexicographically ordered}\index{lexicographically ordered} by the order relation $<$ if for every $x,y\in A$, $x$ is $<_s$ incomparable with $y$ if and only if there is a common $<_s$ ancestor $z<_sx,y$ such that $x<z<y$ or $y<z<x$.
A lexicographically ordered binary tree $\langle A,<_s,<\rangle$ is \textbf{complete} if whenever $L$ and $R$ are subsets of $A$ such that $L<R$, then there is a  $y\in A$ such that $L<\{y\}<R$.
All s-hierarchical structures appearing in \cite{Ehr01,Ehr02,Ehr03,Ehr04,Ehr05} are said to be complete whenever they are complete as lexicographically ordered trees.
A binary tree $A^\prime$ is said to be an \textbf{initial subtree}\index{initial subtree} of a binary tree $A$ if $A^\prime \subseteq A$ and the induced ordering is such that for all $x\in A^\prime$, the set of predecessors $pr_{A^\prime}(x)=\{y\mid y<_sx\}=pr_A(x)$.

A class of $A\subset\sur$ is \textbf{convex} if and only if for all $x,y\in A$ and for all $z\in \sur$, if $x<z<y$, then $z\in A$.
\end{defn}

To make the notion of simplicity precise, the surreal numbers can be considered branches of a binary tree endowed with a partial order relation $<_s$ corresponding to $\sqsubset$, and an order relation $<$ recursively defined by $\ominus<\emptyset<\oplus$.
In this sense, the base language for any theory of surreal numbers consists of $\lang_{base}=\{<,<_s,0\}$ \cite{Ehr01,Ehr02,Ehr03,Ehr04,Ehr05}, with $T_{base}$ a theory of a lexicographically ordered binary tree with 0 as the $<_s$ minimal element.
However, many important and interesting properties of the surreal numbers cannot be expressed within First-order logic.

As is customary, 0 is the unique surreal number whose domain is the empty set, and from this it is immediate that $\iota(x)=0$ if and only if $x=0$.
Further, it is known that $\iota(x+y)\le \iota(x)+\iota(y)$ by induction on $\iota(x),\iota(y)$ (see \cite{Gonshor} for details).
However, it remains unknown whether $\iota$ is pseudo-absolute value; Gonshor claims in \cite{Gonshor} that there is a proof of $\iota(xy)\le\iota(x)\iota(y)$, but did not include this result in the final publication.
As of the time of this writing, a proof of this product inequality remains unpublished; the status of this result having been unpublished was noted in \cite{vdDEhr00}, where the authors work around this by proposing a weaker product inequality:

\[\iota(xy)\le \omega\iota(x)^2\iota(y)^2.\]

It can be shown that the surreal numbers constructed by Gonshor are the canonical elements of the corresponding equivalence class of a surreal number in the sense of Conway.
However, throughout this thesis we will prefer to explicitly work with Gonshor's construction given that we may straightforwardly induct on the length/tree-rank of surreal arguments.
We nonetheless will appeal to the Conway cut construction, to be defined below, by identifying the minimal length sequence satisfying a cut, as the \emph{simplest} game, as in Ehrlich.

We can summarize the properties of $(\sur,\le,\le_s)$ with the following theorem:
\begin{theorem}
\begin{enumerate}
    \item $(\sur,\le)\models \cat{DLO}$
    \item $(\sur,\le_s)\models\cat{WFPO}$ (Well-founded partial order)
    \item For every $a\in \sur$, $\mathcal{S}(a):=\{x\in \sur\mid a\le_s x\}$ is a convex subclass of $\sur$;
    \item Whenever $A$ is a non-empty convex subclass of $\sur$, there is a unique simplest element $a\in A$ such that for all $x\in A$, $a\le_s x$;
    \item For strict subsets $L,R\subset \sur$ such that $L<R$, the corresponding type $p_{L|R}(x):=\{x\in \sur\mid L<x<R\}$ is a non-empty convex class with simplest element $a=L|R$, the \emph{cut-realization} of the Conway construction.
\end{enumerate}
\end{theorem}

Additionally, Conway established that surreal numbers $a$ can be expressed in a normal form 
\[a=\sum r_i\omega^{y_i}\]
where $r_i\in \R$ and $(y_i)$ forms a well-ordered descending sequence. 

Throughout this dissertation, the following Greek letters are used denote functions describing surreal numbers:

\begin{defn}
\begin{itemize}
\item $\alpha: \sur\to (\ord\to \ord)$ such that $\alpha(a)(i)=\alpha_i(a)=$ the ordinal number of $\oplus$ symbols in the $i^{th}$ pair of sign symbols in the sign sequence of a;
\item $\beta: \sur\to (\ord\to \ord)$ such that $\beta(a)(i)=\beta_i(a)=$ the ordinal number of $\ominus$ symbols in the $i^{th}$ pair of sign symbols in the sign sequence of a;
\item $\gamma: \sur \to (\ord\to\ord)$ where $\gamma(a)(i)=\gamma_i(a)=\bigoplus\limits_{j\le i}\alpha_j(a)$.
\item $\phi: \sur \to \ord$ describes the number of non-trivial pairs in the sign sequence of a surreal number.
\item $\nu: \sur \to \ord$ describes the number of non-trivial summands in the Conway normal form of a surreal number, to be described in the following definition.
In particular, $\nu$ describes the order type of the \textbf{support} of a surreal number.
\item $\iota:\sur\to\ord$ describes the \textbf{length} (alternately, \textbf{tree-rank}) of a surreal number which can be computed as follows:
\[\iota(a)= \bigoplus\limits_{i<\phi a}(\alpha_i(a)\oplus\beta_i(a))\]
where in the equation above, addition is understood to be ordinal addition and not surreal addition.
  \end{itemize}
  \end{defn}

To reiterate, $\sur$ can be recursively built in the following three equivalent ways:
\begin{defn}
\begin{enumerate}
\item Sign sequence: Given a surreal number $a$ with tree-rank $\alpha$, we can decompose $a:\alpha\to 2$ as a sequence of pairs:

  $\langle \alpha_i,\beta_i\rangle$ where $\alpha_i,\beta_i$ are ordinals, such that $\alpha_i=0$ only if $i=0$ or i is a limit ordinal, or for some $j\le i$, for all $k\ge j$, $\alpha_k=0$, and $\beta_i=0$ if and only if there is some $j\le i$ such that for all $k\ge j$, $\beta_k=0$.
  We then concatenate these pairs to describe the \textbf{sign sequence}\index{sign sequence} of $a$ as
\[ (a)=\frown_{\phi a}\langle
  \alpha_i(a),\beta_i(a)\rangle\]
\item Cuts\footnote{As we shall see in Section \ref{PG}, the partial ordering relation of partizan games emerges from a condition on the sets of left and right options which define a game.
For this reason, definition with respect to cuts only applies to a recursive construction of surreal numbers and not the broader Class of games itself.
In the broadest possible sense, surreal numbers are recursively defined with respect to loop-free partizan games that are totally ordered by the partial order relation defined for games.}:
 \begin{itemize}
     \item[\underline{Cuesta-Dutari}] Historically this was the first development of what can be identified as the surreal numbers.
     
     We let \(X\) denote an ordered (not necessarily proper) Class in \(\cat{NBG}\), and denote by \((L,R)\) a disjoint pair such that \(L\cup R=X\) and \(L<R\).
\begin{readerNote}
The Class terminology here is schematic for the limiting construction.
The formal construction is carried out at set-sized stages, using ordinary sets of cuts and transfinite induction.
If a proper Class is discussed, its cuts are understood through predicates or an explicitly specified coding; we do not form a Class whose elements are pairs of proper Classes.
Thus the Class-level object records the stabilized limit of the set-stage constructions.
Readers who want an explicit top-down foundational setting may use NBG, while the arguments below otherwise proceed in the usual ZFC-style set theory.
\end{readerNote}
\begin{defn} $\mathscr{C}(X)=\{(L,R)\colon L\cup R= X \land L<R\}$ \end{defn}
It is immediate that \(\mathscr{C}(X)\) is non-empty for every ordered Class \(X\) (including the empty set).
    \begin{defn} Let $\chi(X)=X\cup \mathscr{C}(X)$ denote the \textbf{Cuesta Dutari completion} of $X$, ordered by
    \begin{enumerate}
\item if $x,y\in X$, then $x$ and $y$ are ordered as in $X$;
\item if $x\in X$ and $y=(L,R)\in \mathscr{C}(X)$, then $x<y$ if $x\in L$ and $y<x$ if $x\in R$;
\item if $x=(L,R)$ and $y=(F,G)$ in $\mathscr{C}(X)$ such that $L\ne F$, then $x<y$ if $L\subsetneq F$, o.w. $y<x$.
    \end{enumerate}
    \end{defn}
    It is a routine proof by cases to verify that $\chi(X)$ is an ordered Class.
    It is further an easy exercise to verify that $\chi(X)$ contains its infimum and supremum, at Cuesta-Dutari cuts $(\emptyset,X)$ and $(X,\emptyset)$.
    Finally, we have the following proposition:
    \begin{prop} For ordered Class $X$
\begin{enumerate}
\item For all $x<y$ in $X$, there is $c\in \mathscr{C}(X)$ such that $x<c<y$;
\item For all $c<d\in \mathscr{C}(X)$ there is $x\in X$ such that $c<x<d$;
\end{enumerate}
    \end{prop}
    \begin{proof} Following the proof found in Section 4.02 of \cite{Alling}, for (1), let $L=\{t\colon t\le x\}$ and $R=\{t\colon x<t\}$.
    Then by the ordering established above, $x<(L,R)<y$.
    For item (2), if $c<d$, then with $c=(L,R)$ and $d=(F,G)$, it follows by the ordering established above that $L\subsetneq F$, so we may choose $x\in F\backslash L$.
    \end{proof}
We can recover the surreal numbers as follows:

Let $X_0=\emptyset$.
Then define $X_{\alpha+1}=\chi(X_\alpha)$ and for limit ordinals $\lambda$, let $X_\lambda=\bigcup\limits_\lambda X_\alpha$.

By induction $(X_\alpha)_{\alpha\in \ord}$ is defined as a transfinite increasing chain ordered by inclusion.

Following \cite{ONAG}, denote by $O_\alpha= X_\alpha$, which we'll identify with the numbers defined before day $\alpha$.
Set $N_\alpha= X_{\alpha+1}\backslash X_\alpha$ to denote the new numbers made on day $\alpha$, and finally set $M_\alpha=X_{\alpha+1}=O_\alpha\cup N_\alpha$, denoting all the numbers made by $\alpha$.
Following these identifications, we find \[\sur=\bigcup\limits_{\alpha\in \ord}O_\alpha=\bigcup\limits_{\alpha\in \ord}M_\alpha.\]

We note that $(N_\alpha)_\alpha$ partitions $\sur$.
In fact, $N_\alpha=Lev_\sur(\alpha)$, i.e. the numbers with tree-rank $\alpha$.
Further, our birthday/tree-rank function identifies for each $x\in \sur$ the least $\beta\in \ord$ such that $x\in M_\beta$.
\item[\underline{Conway Cuts}] Given two \emph{sets} $F,G$ of surreal numbers such that every element of $F$ is less than every element of $G$, we can define a surreal number as the \emph{simplest}\footnote{Simplicity in the sense of \cite{Ehr01} is identical to the minimal length requirement of \cite{Gonshor}.} number $c$ such that $F<c<G$, i.e. for any $d\in \sur$ such that $F<d<G$, $c\sqsubseteq d$.
For the corresponding number (game) $c$, we call $F$ and $G$, the \textbf{option sets of c}, with $F$ denoting the \textbf{Left options} and $G$ denoting the \textbf{Right options}.

 In this sense, $c$ is a cut with representative sets $F,G$.
 Every surreal number has a unique \textbf{canonical cut} consisting of sets $L_c$ and $R_c$ such that every element of $L_c,R_c<_s c$, and for every cut $c=F|G=L_c|R_c$, $F$ must be cofinal in $L_c$ with respect to $<$ and $G$ must be coinitial in $R_c$ with respect to $<$ (Theorems 2.8, 2.9 \cite{Gonshor}).
 \end{itemize}
\item Conway normal form: surreal numbers can also be described as formal sums with base $\omega$ in their Conway normal form.
Precisely, $a=\sum\limits_{\nu a} \omega^{a_i}r_i$, where $(a_i)_{\nu a}$ forms a descending sequence of surreal numbers $a_i$, while for each $i\in \nu a$, $r_i\in \R^\times$.
Additionally, we can describe surreal numbers in Ressayre normal form, with base respect to $\exp$.
\end{enumerate}
\end{defn}
\begin{rem}
  Because our results will need to move freely between \emph{ordinal} addition and \emph{surreal} addition, we will prefer to write ordinal sums as $\bigoplus\limits_i\omega^{\alpha_i}$ to distinguish from surreal sums $\sum\limits_i\omega^{\alpha_i}$.
  We further note that $\bigoplus\limits_{i\le n}\omega^{\alpha_i}=\sum\limits_{i\le n} \omega^{\alpha_i}$ whenever $(\alpha_i)$ form a descending sequence.
\end{rem}

Throughout this dissertation, every operation of interest is defined \textbf{genetically} vis a vis the $<_s-$ minimal realization of recursively constructed partial types.

\begin{defn} We say that the sets of formula appearing in the left and right option sets of the Conway cuts are \textbf{genetic formula}\index{genetic formula}.\footnote{Technically, these should be called \textbf{genetic terms}\index{genetic term}; the genetic relation here is the one saying that the realization of the formula satisfies $t^L<x<t^R$, where $t^L$ and $t^R$ are generic terms from the left and right sets respectively, and $x$ is the simplest surreal number satisfying this order relation.}
We say $f$ is a \textbf{genetic function} if it is an recursively defined function with respect to cuts that possesses the \textbf{uniformity property}\index{uniformity property}.
 
Any recursively defined operation with respect to cuts has the uniformity property in the sense of \cite{Gonshor} if the formulas do not depend on a given representation of the specific arguments.
Explicitly, following \cite{Fornasiero2006RecursiveDO} this means given arbitrary left options $f^L(x,y,z;f(y),f(z))$ and right options $f^R(x,y,z;f(y),f(z))$ where the function symbols appearing in $f^o$ are not necessarily evaluated on $y$ or $z$, we have the following two conditions holding:

\begin{itemize}

    \item[\underline{Gonshor Uniformity}] for $x\in \sur$ such that $x=G|H$ where $G|H$ is any representation of $x$ with left elements $g$ and right elements $h$, then \[f(x)=\game{f^L(x,g,h)}{f^R(x,g,h)}=\game{f^L(x,x^L,x^R)}{f^R(x,x^L,x^R)}\] with $f^L,f^R$ ranging over terms from the option sets.

    \item[\underline{Global cofinality}] for all $x,y,z\in \sur$ such that $y<x<z$ \[f^L(x,y,z;f(y),f(z))<f(x)<f^R(x,y,z;f(y),f(z))\] for all Left option terms $f^L$ and all Right option terms $f^R$;
\end{itemize}
\end{defn}
For example, addition is commonly given with respect to the canonical representatives of the addends, i.e. \[a+b=\game{a^L+b,a+b^L}{a^R+b,a+b^R},\] but uniformity holds that if $a=F|G$ and $b=H|K$, then \[a+b=\game{f+b,a+h}{g+b,a+k}=\game{a^L+b,a+b^L}{a^R+b,a+b^R}.\]
When analyzing functions with the uniformity property, unless otherwise stated, we will let $a^L,a^R$ denote arbitrary elements of the left and right set of the canonical representation of $a$.
Furthermore, these left and right sets precisely correspond to the Left and Right options of a game.\\
We will be returning to and expand this definition in Section \ref{geneticfunctions}.
We are primarily concerned throughout this dissertation with the following:
\begin{itemize}
    \item providing a rigorous definition for genetic functions, specifically surreal-valued genetic functions;
    \item providing a measure of complexity for surreal-valued genetic functions;
    \item providing a means of constructing a theory for sets of genetic functions such that $\sur$ is a model of said theory, and relevant model theoretic characterizations of $\sur$.
\end{itemize}
The following theorem lists a few examples of genetic functions in the literature \cite{Alling,vdDEhr00,Gonshor, R-SS}
  \begin{theorem} 
  Addition, the successor function $S(x)=x+1$, multiplication, $\omega$, $\epsilon$, $\exp$, $\log$, and $\arctan$, are all genetic functions on some convex class of $\sur$.
  In particular, addition, the successor function, multiplication, $\omega$, $\epsilon$ and $\exp$ are entire genetic functions.
  \end{theorem}
The uniformity property discussed by Gonshor \cite{Gonshor} requires a recursive rule to give the same number on every admitted presentation of its argument.
The birthday illustrates why this requirement matters.
\begin{theorem}\label{counterexamplerss}
On the canonical simplicity presentation $a=L_a\mid R_a$ the rule
\[
 \iota(a)=\{\iota(t):t\in L_a\cup R_a\}\mid\emptyset
\]
computes the birthday.
This rule fails uniformity and hence is inadmissible as a genetic presentation of $\iota$.
\end{theorem}
\begin{proof}
The proper prefixes of the sign sequence of $a$ have precisely the lengths $\beta<\iota(a)$.
By induction the Left options in the display are all these ordinals.
Their cut with empty Right side is $\iota(a)$, including at zero and at limit birthdays.

Now evaluate the same rule on two presentations of zero, using the birthdays already obtained by canonical recursion.
The empty presentation gives $\emptyset\mid\emptyset=0$.
The presentation $\{-1\}\mid\{1\}$ gives $\{1\}\mid\emptyset=2$, since both options have birthday one.
\end{proof}
\begin{readerNote}
The birthday of zero is of course unchanged.
The two computations test the proposed rule.
Whether some other uniform genetic presentation gives the birthday of every surreal number is a separate question that we leave open.
\end{readerNote}

\subsection{Summaries}
The three original aims of this dissertation were motivated by the work of Ehrlich and van den Dries \cite{vdDEhr00}, whereby they establish that the natural (genetic definition) of exponentiation given in \cite{Gonshor} (and credited to Kruskal), endows $\sur$ with the structure of a real-closed field with exponentiation.
In \cite{vdDEhr00}, the authors established several bounds on the complexity of surreal numbers and $\exp$ as a genetic function.
For an ordinal $\lambda$, the initial sign-sequence tree $\sur(\lambda)$ is a real-closed subfield of $\sur$ if and only if $\lambda=\varepsilon_\alpha$ for some ordinal $\alpha$, equivalently $\omega^\lambda=\lambda$.
For such $\lambda$, the truncation is also closed under surreal exponentiation and logarithms \cite[Proposition 4.7(2) and Corollaries 4.9 and 5.5]{vdDEhr00}.
The author of this document noticed that since epsilon numbers are fixed points of a genetic function $\omega$, and that higher epsilon numbers correspond to both the Veblen functions in the Veblen hierarchy, as well as genetic functions guaranteed by Gonshor's fixed point theorem \cite{Gonshor}, that said higher epsilon numbers ought to provide a good measure for the complexity of genetic functions in general, as well as indicating some natural models for a given theory of genetic functions.
Toward this end, we now summarize how each section of this dissertation relates to these questions.

The longest section, Section \ref{Prelims} is intended as a comprehensive view of the background material underlying these questions.
As such, and given the relatively disjoint nature of each subsection, we summarize each subsection with its own paragraph.
The remaining Sections afterward will be summarized with their own paragraph.

 %
 %
In Section \ref{PG} we answer the following questions: What is a combinatorial game?
What is a Partizan game?
And how does one form the surreal numbers using the tools of combinatorial game theory?
Further, we provide the foundational recursive constructions for addition, additive inverse, and partial order which are used to endow the class of Partizan games, $\cat{PG}$ with a partially ordered abelian group structure.

In Section \ref{UE} we provide an outline of Lurie's proof \cite{lurie2002} that $\cat{PG}$ is a universal embedding structure for partially ordered abelian groups, and relate this proof to the notion of the \emph{s-hierarchy} found in Ehrlich \cite{Ehr01,Ehr02,Ehr03,Ehr04,Ehr05}, and use this to provide constructions of the surreal numbers, in terms of \emph{simplicity}.

In Section \ref{surreal numbers as functions: normal and standard forms}, we begin a study of surreal numbers proper, first by defining the Conway normal form of surreal numbers, and motivating the point of view that the surreal numbers is a Hahn field of series.
We further summarize work from \cite{MMat01,BKMM02,BM00} on nested-truncation rank to motivate the eventual natural definition of a derivative on surreal numbers.

In Section \ref{prelimsa},  begins by describing gaps in the surreal numbers and how to approach understanding the Dedekind completion of $\sur$.\footnote{Unlike the previous three subsections of preliminaries, in this subsection we provide some new definitions and results, although these are ultimately variations or amendments to the work found in \cite{R-SS} and \cite{Alling}.}
This section In Section \ref{cuesta-dutaricuts}, we prove several elementary results about the intervals satisfying arbitrary Conway cuts.
In Section \ref{prelim:dedekindreps} we amend results of \cite{R-SS} concerning the Dedekind representation of surreal numbers and gaps, in the process defining two operators to identify Conway cuts with their corresponding minimal realization in the surreal number tree, which we use to define the Dedekind completion.
In Section \ref{prelim:fundamentalsofsa}, we amend the work of \cite{R-SS} to study general $\ord$-length sequences of surreal numbers and functions, recovering classical real analysis definitions such as limit and continuity for surreal-valued sequences and functions using Dedekind representations.

In Section \ref{prelimss}, we first summarize various results concerning the sign sequence representation of surreal numbers found in \cite{Gonshor,vdDEhr00}, among them several bounds.
This subsection is of particular importance since the length of surreal numbers is of central importance for defining our notion of Veblen rank.
Additionally, we undertake an extensive examination of the \emph{reduced sign sequences} first discussed in Gonshor, and introduce a strict order relation that is induced by the \emph{reduced sign sequences}.
We denote this strict order relation by $\backpropto$, and will discuss further properties and consequences of $\backpropto$ in Section \ref{addendum:passingtheorems}.\\
Section~\ref{pav} introduces pseudo-absolute values.
We distinguish the proposed bound $\iota(xy)\le\iota(x)\cdot_s\iota(y)$ from its consequence for the leading Cantor monomial of the birthday.
The surd estimate holds for unrestricted products.
The full birthday estimate remains open.\\
In Section \ref{rag}, we provide several definitions and results from real-algebraic geometry which are of particular importance for defining genetic functions as well as for deriving properties of genetic functions, as the least complicated genetic functions are polynomials with surreal coefficients.\\ 
In Section \ref{prelim:mtwithclasses}, we provide some background on how one is to study the model theory of a proper class.
Following Ehrlich, we motivate the use of \cat{NBG}, a conservative extension of $\cat{ZFC}$.
We discuss Ehrlich's results on homogeneous universal models.
Their application to a genetic expansion requires additional hypotheses, as explained at Proposition~\ref{sursatstg}.\\
In Section \ref{Properties of Genetic Functions}, we begin our study of genetic functions proper.
In Section \ref{geneticdefinable}, we first provide several examples of compounds of combinatorial games, and motivate the importance of the \emph{uniformity property} for recursively defined functions on the class of Partizan games.
Namely, the uniformity property is what allows for the composition of such functions, which we identify with as game-valued genetic functions.
We then proceed to inductively define surreal-valued genetic functions, amending the defintion given by \cite{R-SS}.
In particular, when defining a new genetic function by adjoining a new function symbol to a given set of genetic functions, when drawing terms for the option sets, we do so now from a ring localized on the cone of strictly positive functions defined in our base ring.
On numbers, strict betweenness and cofinality in the canonical output cut ensure uniformity of the value.
We further provide a multi-variable construction for genetic functions.
Afterwards, we discuss the notion of $\le_s$-minimality in light of our construction of genetic functions and relate this to the ring operations.
In Section \ref{generationsandancestors}, we introduce one notion of complexity, generation, which allows for  a decomposition of the class of genetic functions in terms of dependence on previously defined genetic functions.\\
Section~\ref{PAVandDF} studies the initial plus run and the surd $\rho(x)=S(\iota(x))$, where $S$ retains one leading Cantor monomial and $S(0)=0$.
Theorem~\ref{surdiotapav} gives the unrestricted product bound.
Section~\ref{addendum:surd-proof} supplies its proof and the uniform prefix consequence.\\
In Section \ref{Veblen}, we first recall the Veblen hierarchy and retain the original fixed-epsilon-input growth invariant as Veblen rank, $VR$.

We then introduce Berenbeim--Veblen rank, $BVR$, through tail partial ranks testing preservation of the trees $\sur(\varphi_{\alpha+1}(\gamma))$.
The preserved unary VR results retain their growth interpretations; lettered BVR results state the corresponding preservation estimates.
In particular, BVR composition has a maximum bound, whereas VR composition has the general maximum-plus-one bound.
A comparison proposition proves $VR(f)\le BVR(f)\le VR(f)+1$ for bounded ranks and equivalence of ordinal boundedness.
The final interplay remark explains why the partial ranks differ.
Higher-Veblen calibration retains its explicit full-surreal length hypothesis.
Corollary~\ref{genebounds} treats set-indexed individual adjunctions with joint evaluation.
Closure yields agreement on terms.
For first-order truth we must also control witnesses, as in Proposition~\ref{prop:witness-criterion}.
The following example preserves the historical VR closure-cutoff correction: if $VR(g)=0$, all epsilon trees are invariant; if $VR(g)=\alpha>0$, the height $\varphi_{\alpha+2}(\gamma)$ is sufficient.
For new BVR a bound $\alpha$ supplies the invariant height $\varphi_{\alpha+1}(\gamma)$, with epsilon-height trees at rank zero.

\begin{exmp}\label{exmp:veblen-plus-one-step-counterexample}
For the original VR, the positive-rank cutoff cannot in general be lowered by replacing $\varphi_{\alpha+2}$ with $\varphi_{\alpha+1}$.
Let
\[
H=\varphi_2(0)
\qquad\text{and}\qquad
h(x)=H\chi_{\geq\epsilon_0}(x),
\]
using the step functions admitted in Section \ref{primitivecharacteristicfunctions}.
On $\sur(\epsilon_0)$ the function $h$ is identically zero.
For every $\gamma>0$, it takes only the values $0$ and $H$, and $H<\varphi_2(\gamma)$.
Moreover, at $\gamma=1$,
\[
\epsilon_0\in\sur(\epsilon_1)
\qquad\text{and}\qquad
h(\epsilon_0)=H\notin\sur(\epsilon_1).
\]
It follows directly from the definition that $VR(h)=1$.
Nevertheless,
\[
\epsilon_0\in\sur(H)
\qquad\text{while}\qquad
h(\epsilon_0)=H\notin\sur(H),
\]
so $\sur(\varphi_2(0))$ is not closed under $h$.
This counterexample is a consequence of admitting step functions among the genetic functions: their discontinuity permits a jump to the excluded boundary.
It therefore does not rule out sharper closure bounds for particular rank-one functions or for more regular subclasses of genetic functions.
\end{exmp}
\noindent
The two maps $\kappa$ and $\lambda$ in Section~\ref{sec:atomic-maps} illustrate what more we can say about particular functions.
Both use logarithms in their recursive definitions.
For example, the Right options for $\kappa(-1)$ include $\log_n(\kappa(0))=\log_n(\omega)$ for every $n\in\N$.
To obtain entire genetic presentations we construct one earlier operation on all of $\sur$ which agrees with $\log$ at every argument needed in either recursion.
We can then adjoin the two maps individually.
Both have $VR=BVR=1$, and Theorem~\ref{restored:log-atomic-closure} gives closure of $\sur(\varphi_2(\gamma))$ under both maps and hence under all their finite compositions.
The question of witnesses for formulas in this expansion remains separate.

In Section \ref{Conclusion}, we discuss several future directions of research, among them discussions of model complete theories with genetic functions, as well as genetic functions for characteristic p Class-sized fields which are analogoues to the surreal numbers.
Notably, Conway discusses the characteristic 2 field in \cite{ONAG}, and diMuro \cite{Onp} provides the corresponding simplicity notion to define a characteristic p field.
However, the function theory for these fields remains undeveloped at this point. \\
In Section \ref{addendums} we provide further details for material appearing in earlier sections.
In Section \ref{addendum:passingtheorems} we study $\backpropto$ in further detail, namely providing necessary and sufficient conditions on which an interval of surreal numbers consist of elements whose corresponding sign sequences are all reduced.
Section~\ref{addendum:log-atomic-heights} returns to the maps used in our account of the Berarducci--Mantova derivative in Section~\ref{additionalgeneticfunctions}.
There we determine exactly which trees are closed under $\kappa$ and $\lambda$ and which exp-log classes and levels meet them.
Finally, we finish the dissertation with a discussion of several known model complete theories satisfied by $\sur$ in Section \ref{SomeModelTheory}, among them real-closed fields, and real-closed fields with exponentiation. 

\subsection*{Changes to the results and developments since 2021}
Multiplication illustrates two changes to the original dissertation.
In adapting the recursion of Rubinstein-Salzedo and Swaminathan \cite[\S2.3, pp.~9--10]{R-SS}, we now choose only the options a term uses.
In computing $1^2$, for instance, a simultaneous choice on both sides would lose the Left option obtained from $0$, since $1$ has no canonical Right option.
In several variables a recursive call may leave some coordinates unchanged, as in multiplying $x^L$ by $y$.
The conclusion of Theorem~\ref{surdiotapav} survives, although its original proof overlooked the collection and cancellation of terms.
Building on the estimates of van den Dries and Ehrlich \cite{vdDEhr00,vdDEhr01Erratum}, we give a new proof of $\rho(ab)\leq\rho(a)\cdot_s\rho(b)$ for arbitrary supports.
The corresponding inequality for the birthdays themselves remains open.

We withdraw the claim that $VR(f)=\alpha>0$ ensures closure at every height $\varphi_{\alpha+1}(\gamma)$, but prove that the height $\varphi_{\alpha+2}(\gamma)$ suffices.
Even two functions of Veblen rank one can have a composite of rank two.
However, the original cutoff and the maximum bound for composition both hold for the newly introduced Berenbeim--Veblen rank.
For the maps $\kappa$ and $\lambda$ we obtain entire genetic presentations and determine all positive invariant heights, namely $\varphi_2(\gamma)$ and $\varphi_2(\gamma)+1$.
Only the former survive the addition of the field operations.
The Berarducci--Mantova derivative itself preserves every epsilon tree.
Here Proposition~\ref{proof:bm-ranks} bounds the birthdays of the individual path contributions and treats separately the order type of the support, as in the 2022 work of Bournez and Guilmant \cite[Corollary~6.44, p.~50]{BournezGuilmant2022}.

\paragraph{From transseries to initial embeddings.}
There are two senses of truncation to keep in view.
One may stop a series after an initial segment of its support, or stop a sign sequence at an earlier birthday.
For an example of the first, in 2024 Rolin, Servi and Speissegger embedded Hardy fields of definable germs at $+\infty$ into the field of logarithmic-exponential transseries \cite[Main Theorem, p.~13]{RolinServiSpeissegger2024}.
For the generalized quasianalytic classes satisfying their hypotheses the embedding respects the ordering and differentiation, and its image contains every truncation of each of its series.
For an initial embedding into $\sur$ we require the second kind of closure.
Ehrlich and Kaplan's Theorem~9.1 \cite[p.~25]{Ehr-Kaplan2021} connects the two requirements for ordered exponential fields by means of a truncation-closed, cross-sectional exponential subfield of a transserial Hahn field.

Freni's proof shows how to obtain such a representation for an arbitrary $K\equiv\R_{\exp}$ \cite[Theorem~5.13 and proof of Corollary~5.14, pp.~48--49]{Freni2026v5}.
For the restricted analytic part of his construction it suffices here to name the restriction of $\exp$ to $[-1,1]$, extended by zero elsewhere.
This function is already definable in $K$.
In the Hahn representation $\eta$, the exponential of each infinitesimal $u$ is given by the formal sum
\[
                 \eta(\exp u)=\sum_{n<\omega}\frac{\eta(u)^n}{n!}.
\]
The compatibility of the logarithm with the monomials and Schmeling's condition (T4) on successive logarithmic supports allow the use of the transserial embedding theorem of Ehrlich and Kaplan.
Their Proposition~5.1 gives initiality of the image of $K$ \cite[pp.~11, 23--25]{Ehr-Kaplan2021}.

\paragraph{How high a tree do we need?}
Let $j:K\to\sur$ be the resulting initial elementary embedding and let $\mu=|K|$ be an infinite cardinal.
Every proper sign prefix of $j(a)$ belongs to $j[K]$, so $|\iota(j(a))|\leq\mu$.
Consequently $j[K]\subseteq\sur(\mu^+)$, where $\mu^+$ denotes the initial ordinal of the successor cardinal.
For this particular copy the least epsilon height we can use is
\[
 T_j=\min\left\{T:\omega^T=T,\quad T\geq
                 \sup_{a\in K}\bigl(\iota(j(a))+1\bigr)\right\}.
\]
In fact $T_j<\mu^+$.
The supremum has cardinality at most $\mu$, and so does the supremum of its finite iterates under $\xi\mapsto\omega^\xi$, by Cantor normal form.
By continuity the latter supremum is the required least fixed point.
For every epsilon number $T\geq T_j$ we therefore have
\[
                  j[K]\preccurlyeq\sur(T)_{\exp}\preccurlyeq\sur_{\exp}.
\]
Indeed, both structures on the left are elementary in the ambient exponential field, the first by Freni and the second by van den Dries and Ehrlich \cite[Corollary~5.5, p.~187]{vdDEhr00}.

For a prescribed family of genetic functions we can again use birthdays to locate a tree containing a given copy.
Which such trees preserve first-order truth in the expanded language?
This is where the question of witnesses in Proposition~\ref{prop:witness-criterion} enters.
\pagebreak

\section{Surreal Number Preliminaries}\label{Prelims}
As summarized at the end of the introduction, we break the preliminaries in this dissertation into eight subsections.
The reader is advised to consult the summaries in that section for further guidance.
The primary motivations to divide these preliminaries into eight parts are:
\begin{enumerate}
    \item to give the readers a sufficiently robust background to understand the primary results, theorems (I) and (II) of the introduction;
    \item  to provide enough context to understand the additional open problems discussed in the concluding remarks and the addendum.
\end{enumerate}  
Of all the subsections, the furthest removed from goal (1) are the first two subsections, which pertain to the broader class of combinatorial games, which contains the surreal numbers, and a summary of a proof of the conjecture of Conway that the class of Partizan games is a universal embedding object for partially ordered abelian groups, which is adapted from \cite{lurie2002}.\\
While Lurie's proof motivated the content of theorem (II),  the primary motivation for including these two subsections has been to give the readers a complete primer on the background material, and to provide context for the discussion of future model theoretic research involving the hierarchical structure of the class of Partizan games and first order algebraic function theories, along with a discussion in the conclusion regarding fuzzy functions, which relies on material from the first subsection.\\
If readers are comfortable with the definition of surreal numbers as branches of a binary tree given in the introduction, they may skip to the third subsection.
The third subsection can be skipped if readers are not interested in the several topics mentioned in the conclusion or the addendum, as little use is made of the Conway normal form in the pursuit of theorems (I) and (II); the third subsection is provided for readers interested in understanding the surreal numbers as a real closed valued field, real closed exponential field, or real closed differential field.
Subsection 4 and 5 are recommended for all readers interested in the main results.
Subsections 6, 7, and 8 are provided primarily to give definitions and technical results used in proving theorems (I) and (II).

\subsection{Preliminary: Combinatorial Games}\label{PG}
We begin by providing a formal definition for combinatorial games:
\begin{defn}
A \textbf{combinatorial game} is a two-player game where:
\begin{enumerate}
\item both players have complete knowledge of the game state at all times;
\item and the effects of each move are fully determined beforehand by some ruleset $\Gamma$ that describe how players are to move with respect to their available options, which we define below, given the games' current position.
\end{enumerate}
We describe such games as containing no hidden information, and no chance elements respectively.\\
We use the term \textbf{game}\index{game} to refer to an \textbf{individual position} in a combinatorial game.
Informally, this may be thought of as the present configuration of game, such as a given board position in a game of chess.\\
Formally, a \textbf{ruleset}\index{ruleset} is a pair $(\Gamma,N)$, such that $\Gamma$ is set of games, called the \textbf{positions} of the ruleset, and $N:\Gamma\to\N$, is a function whose values $N(G)$ is called the \textbf{input complexity} of a position $G$.\\
Following the literature, we denote the two players as Left and Right.
With each position corresponding to a combinatorial game, we say given two positions $G$ and $H$ of a game, that $H$ is a \textbf{Left option}\index{Left option} of $G$ if Left can move according to $\Gamma$ directly from the position $G$ to position $H$.
Similarly, we define a \textbf{Right option}\index{Right option}.\\
We formally represent the current position $G$ of a game as depending on the options available to the two players by
\[G:= L|R,\]
where $L$ consists of options available to the Left player and $R$ consists of the options available to the Right player at the present position.\footnote{The choice of notation here is to treat $L$ and $R$ as their own sets, with a dividing line between them, while throughout the rest of the literature, these sets are contained inside set brackets with a dividing line.
Since the dividing line can be interpreted in an alternate fashion with standard set-builder notation, we hope this notation is clearer.
As an added bonus, when restricting our attention to the surreal numbers, the dividing line is intended to indicate that this is a cut satisfied by an element between the Left and Right option sets.}
Our choice of notation here indicates that for a current position $G$ of a combinatorial game, the ruleset $\Gamma$ presents Left with the options of $L$ and Right with the options of $R$ for the next game position. \\
A game is \textbf{impartial} if both players have the same moves available to them at each subposition of G.
Otherwise, the game is \textbf{partizan}.
In \textbf{normal play} the players alternate moves until the player whose turn it is has no legal move. That player loses.
\end{defn} 
We now introduce four fundamental combinatorial games:
\begin{defn}
The simplest combinatorial game is the \textbf{endgame}\index{endgame}.
This game is the empty game, where neither Left nor Right have any available options, and so the set of possible subpositions for both players will be empty.
Following the notation above, we denote the endgame by
\[0\equiv\game{}{}.\]
It is customary to say that 0 is the endgame precisely because when no moves are available, a game is over.
The second player always wins this game under \textbf{normal play}, as the first player will always be unable to make the first move.
In \textbf{misère play}, the player unable to move wins, so the first player wins the empty game. \\
With 0 denoting the endgame, we let
\[\oplus\equiv 1\equiv\game{0}{}\]
\[\ominus\equiv-1\equiv\game{}{0}\]
\[*\equiv\game{0}{0}\]
We use $\oplus$ or 1, to indicate that a game is \textbf{positive}, with the meaning that under Normal play, the Left mover wins by playing the endgame option.
We use $\ominus$ or -1, to indicate that a game is \textbf{negative}, with the meaning that under Normal play, the Right mover wins by playing the endgame option.
We use $*$ to denote that a game is \textbf{fuzzy}, in that the winner is the first mover, and not necessarily by the options available to the players.
\end{defn}
\begin{rem}
Use the canonical sign-sequence representation of a surreal number: its Left options are all proper initial segments below it, and its Right options are all proper initial segments above it.
In this representation, a number is positive precisely when its Left options contain $0$, and negative precisely when its Right options contain $0$.
The corresponding game is said to reflect the \emph{strength} of a given Player's position.
\end{rem}
We introduce the following notation to keep track of options:
\begin{nota}
For two combinatorial games $G,H$, $H$ is a Left (respectively Right) \textbf{option}\index{option} of $G$ if Left can move directly from G to H, while $H$ is a \textbf{subposition} of $G$ if there exists a sequence of consecutive moves leading from $G$ to $H$.
We indicate a left option of $G$ by $G^L$ and a right option of $G$ by $G^R$, while the set of left options is denoted by $L_G$ and right options by $R_G$.\\
We say two games $G,H$ are \textbf{identical}\index{identical}, denoted by $G\equiv H$, if their respective sets of options agree, i.e. if for every $G^L$ in $L_G$ there is a $H^L$ in $L_H$ such that $G^L\equiv H^L$, and similarly for the sets of right options.
\end{nota}
This distinction is important, because the discussion of \emph{equality} within Class sized objects in combinatorial game theory is done by restricting our analysis to a definable equivalence relation related to invariance of game outcomes under a \emph{compound operation} (see Section \ref{geneticdefinable}). 
\begin{defn}
The four \textbf{outcome Classes} are:
\begin{enumerate}
\item First player (the Next player) can force a win, denoted by $\mathfrak{N}$;
\item Second player (the Previous player) can force a win, denoted by $\mathfrak{P}$;
\item Left can force a win no matter who moves first, denoted by $\mathfrak{L}$;
\item Right can force a win no matter who moves first, denoted by $\mathfrak{R}$.
\end{enumerate} 
\end{defn}
\begin{rem}
A quick analysis of $*$ shows that the first player to move can force a win.\\
Both the Left and Right player have the option to choose $0$.
That is, for any combinatorial game in the position of $*=\game{0}{0}$, both the Left and Right player can choose to move the game to the position $0$, i.e. to end the game.
Specifically, the first player who can move chooses option 0, moving the game from $*$ to $0$.
Since $0=\game{}{}$, the second player to move will then have no available options to choose from, whence the first player wins in conventional play.
\end{rem}
We now provide the first two primitive genetic functions, also called \textbf{genetic compounds}:
\begin{defn}
We define the \textbf{negative} of a game G by \[-G:=\game{-(G^R)}{-(G^L)}.\]
If $G$ and $H$ are any two combinatorial games, we denote the \textbf{disjunctive sum} of G and H by $G+H$.
When working in a game defined by a disjunctive sum, on a given players turn, a player must move in either G or H, but not both.
In larger disjunctive sums, such as \[G_1+G_2+\cdots +G_n,\] the current player must move in exactly one component.
The \emph{genetic} construction of the disjunctive sum is given by \[G+H:=\game{G^L+H,G+H^L}{G^R+H,G+H^R}.\]
\end{defn}
Proofs that $+,-$ satisfy the axioms for abelian groups can be found in \cite{ONAG,CGT}.
Most importantly, $\langle\cat{PG},+,\le\rangle$ can be regarded as a Class sized partially ordered abelian group, with neutral element the endgame $0$.
As developed below, one can restrict attention to a proper set of Partizan games by specifying restriction to a given birthday, typically some limit ordinal, in order to preserve closure under $+$.
\begin{defn}
Given a combinatorial game with ruleset $(\Gamma,N)$ at position $G$, let $\mathcal{A}$ denote the set of all subpositions of $G$, including $G$ itself.
A \textbf{Left strategy}\index{strategy} (resp. Right) for $G$ is a partial function $\sigma:\mathcal{A}\to\mathcal{A}$ such that whenever $X\in \mathcal{A}$ and $X$ has at least one Left option, then $\sigma(X)$ is defined and is a Left option for $X$ (similarly for Right).
Fix the starting player. A \textbf{$\sigma$-play} is a maximal alternating play $G_0=G,G_1,\ldots$ in which $G_{i+1}=\sigma(G_i)$ whenever the player following $\sigma$ moves. The opponent may choose any legal option.
A strategy $\sigma$ is a \textbf{survival strategy} if the player following it loses no $\sigma$-play.
It is a \textbf{winning strategy} if it forces every $\sigma$-play to end with the opponent unable to move on their turn. Under the Descending Game Condition every play is finite, so the two notions coincide in normal play.
We recursively define a partial ordering relation on combinatorial games in normal play as follows:
\begin{enumerate}
    \item $G>0$ if Left has a winning strategy for either choice of starting player;
    \item $G<0$ if Right has a winning strategy for either choice of starting player;
    \item Denote by $G=0$ that there is a winning strategy for the second player;
    \item $G\|0$, read G is \textbf{fuzzy} if there is a winning strategy for the first player;
    \item $G\ge 0$ if $G>0$ or $G=0$; $G\le 0$ if $G<0$ or $G=0$;
    \item $G \mid\rhd0$ if $G>0$ or $G\|0$, and $G\lhd\mid0$ if $G<0$ or $G\|0$.
\end{enumerate}
\end{defn}
These are to be read as $G\ge 0$ meaning that supposing Right is the first player, there is a winning strategy for Left, while $G\mid\rhd0$ means that there is a winning strategy for Left if Left is the first player.\cite{ONAG}.\\
It is worth noting that $G\le 0$ and the other relations above are well-defined by the \textbf{Descending Game Condition} (equivalently, the Conway Induction Principle).\footnote{The Descending Game Condition is equivalent to the Conway induction principle which states for $n\ge 1$, $P$ is a property of an n-tuple of games $G_1,\hdots,G_n$ if it is a property of all left and right options for $G_i$, $1\le i\le n$.}\footnote{Otherwise, without loss of generality, if $G\le 0$ were not well-defined, then by DGC, some option $G^R\le 0$ would need to be undefined, and so on, which would violate DGC.
See \cite{SS} or \cite{ONAG} for further details.}\\
For any combinatorial game $G$, $L_G\ge 0$ denotes that for every $G^L\in L_G$, we have $G^L\ge 0$; similarly, $R_G\le 0$ if for every $G^R\in R_G$, we have $G^R\le 0$ (and vice versa for the respective option sets and ordering relation).
The partial ordering relation for arbitrary combinatorial games $G,H$ can then be restated with the following properties:
\begin{enumerate}
    \item $G\ge H$ if and only if the following two independent conditions hold:
    \[
    \neg\bigl(\exists G^R\in R_G\;(G^R\le H)\bigr)
    \;\land\;
    \neg\bigl(\exists H^L\in L_H\;(G\le H^L)\bigr).
    \]
    Equivalently,
    \[
    \bigl(\forall G^R\in R_G\;\neg(G^R\le H)\bigr)
    \;\land\;
    \bigl(\forall H^L\in L_H\;\neg(G\le H^L)\bigr).
    \]
    Thus no Right option of $G$ is at most $H$, and no Left option of $H$ is at least $G$.
    If one option set is empty, its own condition is vacuously true, while the other condition must still be checked.

    Writing $o(K)$ for the outcome label of $K$, an equivalent characterization is
    \[
    G\ge H\quad\Longleftrightarrow\quad
    \forall X\in\cat{PG}\;o(G+X)\ge_{\mathrm{out}}o(H+X).
    \]
    Here $\le_{\mathrm{out}}$ orders the four outcome labels by favorability to Left, with maximal chains
    \[
    \mathsf{R}\le_{\mathrm{out}}\mathsf{N}\le_{\mathrm{out}}\mathsf{L},
    \qquad
    \mathsf{R}\le_{\mathrm{out}}\mathsf{P}\le_{\mathrm{out}}\mathsf{L},
    \]
    and $\mathsf{N},\mathsf{P}$ incomparable.
    The finite labels represent the corresponding formal outcome Classes, and the quantifier ranges over all game contexts.
    \item $G\le H\iff H\ge G$;
    \item $G\| H$ if and only if $\lnot (G\ge H \lor H\ge G)$;
    \item $G\mid\rhd H$ if and only if $G\not\le H$;
    \item $G\lhd\mid H$ if and only if $G\not\ge H$;
\end{enumerate}
\begin{defn}
A combinatorial game $G$ is \textbf{confused}\index{confused} with $H$ whenever $G\lhd\mid\rhd H$.
Specifically, a game $G$ is \textbf{fuzzy} if it is confused with 0.
\end{defn}
\begin{exmp}
Two useful (albeit not-surreal) games are $\uparrow:=\game{0}{*}$ and $\downarrow:=\game{*}{0}$.\\
It is immediate from the definitions that $\uparrow>0$ since Left can choose to move to 0, while Right can only choose to move to $*$, which is losing, since Left can then choose 0.\\ Similarly, $\downarrow<0$.
Moreover, \[\cdots>\uparrow+\uparrow>\uparrow>0>\downarrow>\downarrow+\downarrow>\cdots.\]
One can show via a straightforward analysis of the game trees that $\uparrow\lhd\mid\rhd *$ while $\uparrow+\uparrow >*$.
\end{exmp}
\begin{revisionprop}\label{up-below-positive-surreals}
In the game order,
\[
0<\uparrow<a\qquad\text{for every }a\in\sur_{>0}.
\]
Thus $\uparrow$ is a positive game infinitesimal relative to the formal Class of positive surreal numbers, and $\uparrow\notin\sur$.
\end{revisionprop}
\begin{proof}
Use number representations with set-sized option sets, whose options are themselves number representations.
First we show by Conway induction that $*<a$ for every positive surreal $a$.
Every Right option $a^R$ satisfies $0<a<a^R$, so inductively $*<a^R$.
The recursive game comparison gives $*\le a$: the sole Left option $0$ of $*$ is below $a$, and no Right option $a^R$ of $a$ is at most $*$.
Moreover, $a\le *$ is impossible because $*$ has the Right option $0\le a$.
Hence $*<a$.

Now $\uparrow\le a$: its sole Left option is $0<a$, and for every Right option $a^R$ of $a$, the Right option $*\le a^R$ of $\uparrow$ excludes $a^R\le\uparrow$.
The same comparison rule excludes $a\le\uparrow$, since $\uparrow$ has the Right option $*\le a$.
Thus $\uparrow<a$.
Together with the preceding example this proves $0<\uparrow<a$.
If $\uparrow$ were a surreal number, it could itself be substituted for $a$, contradicting $\uparrow<\uparrow$.
\end{proof}
\begin{defn}\index{equality}
For a family $\mathcal C$ of games, write $G\sim_{\mathcal C}H$ if $o(G+X)=o(H+X)$ for every $X\in\mathcal C$.
With all games as contexts this is \textbf{game equality}, denoted by $G=H$.
By the comparison above it is equivalent to $G\ge H$ and $H\ge G$.
The \textbf{game value} of $G$ is its equivalence Class under this equality.

Equal games agree in every family of contexts.
Conversely, if $-G\in\mathcal C$, relative agreement gives $o(H-G)=o(G-G)=\mathsf P$, whence $H-G=0$ and $H=G$ \cite[Definition~2.9 and Theorems~2.10, 2.16--2.17, pp.~8--10]{SS}.
This applies, for instance, when $G,H\in\mathcal C$ and $\mathcal C$ is closed under negation.
In contrast, testing only nonnegative $X$ gives the same outcome for $1+X$ and $2+X$, since both are positive, although $1<2$.

A \textbf{solution} to $\Gamma$ is a polynomial-time algorithm for computing $o(G)$, the \textbf{outcome of a game}, for any position $G$ of $\Gamma$.
\end{defn}
\begin{rem}
The four outcome Classes of normal play partizan games correspond\footnote{This result is refered to as the fundamental theorem of combinatorial game theory.
Inductive proofs can be found in \cite{ONAG} and in \cite{CGT}.} to the following relations to the game $0$.
\begin{itemize}
    \item $G=0$ if and only if $o(G)$ is that the Second player can always force a win.
    \item $G>0$ if and only if $o(G)$ is that the Left player can always force a win.
    \item $G<0$ if and only if $o(G)$ is that the Right player can always force a win.
    \item $G\lhd\mid\rhd 0$ if and only if $o(G)$ is that the First player can always force a win.
\end{itemize}
\end{rem}
\begin{prop}With $=$ given as above, $*$ is an order 2 element.
\end{prop}
\begin{proof}
A quick analysis of the game $*+*$ shows that the first player will make a losing move to $*+0=*$.
This establishes the equivalence $*+*=0$.
\end{proof}
We shall often replace a presentation by another of the same value.
For surreal numbers the \textbf{canonical representation}\index{canonical representation} uses all proper sign prefixes, divided into Left and Right options by their order relative to the number.
For general games we first describe two local operations that preserve value.
\begin{defn} Suppose $G$ is a partizan game, and $G^{L_1}$ and $G^{L_2}$ are two Left options, and $G^{R_1}$ and $G^{R_2}$ are two Right options.
\begin{itemize}
    \item $G^{L_1}$ is \textbf{dominated by} $G^{L_2}$ if $G^{L_2}\ge G^{L_1}$.
    \item $G^{R_1}$ is \textbf{dominated by} $G^{R_2}$ if $G^{R_1}\ge G^{R_2}$.
    \item $G^{L_1}$ is \textbf{reversible through} $G^{L_1R}$, a Right option of the subposition $G^{L_1}$, if $G^{L_1R}\le G$.
    \item $G^{R_1}$ is \textbf{reversible through} $G^{R_1L}$, a Left option of the subposition $G^{R_1}$, if $G^{R_1L}\ge G$.
\end{itemize}
One may delete a dominated option while retaining the option that dominates it.
For a Left option reversible through $G^{L_1R}$, one may replace $G^{L_1}$ by all the Left options of $G^{L_1R}$.
This is called \textbf{bypassing the reversible option}.
The dual rule applies to Right.
Both operations preserve the game value \cite[Lemmas~2.21 and~2.23, pp.~11--12]{SS}.
A game $G$ is in \textbf{canonical form} if neither $G$ nor any of its subpositions has a dominated or reversible option.
A game $G$ is \textbf{position closed} if for every $A\in L_G$, $L_A\subset L_G$ and for every $B\in R_G$, $R_B\subset R_G$.
\end{defn}
The normal form theorem for short games \cite[Theorem~2.25, p.~13]{SS} cannot be extended to all transfinite games.
Consider any $G$ equal in value to $\omega$, as in the discussion before Definition~2.24 of \cite[p.~12]{SS}.
For each natural number $n$, some Left option of $G$ is at least $n$, since otherwise $G\le n$ by the comparison rule and the absence of Right options of $n$.

Take a Left option $A$ of $G$.
We have $A\not\ge G=\omega$.
If $A$ has a Right reply at most $\omega$, it is reversible.
Otherwise comparing $A$ with the ordinal presentation of $\omega$ gives $A\le n$ for some natural number $n$.
Another Left option of $G$ is at least $n+1$ and thus strictly dominates $A$.
No representative of $\omega$ is in canonical form in this sense.
Its canonical sign presentation remains available for the cofinality arguments about numbers.

The Class of partizan games, $\widetilde{\cat{PG}}$, is inductively formed as:
\[\widetilde{\cat{PG}}:=\bigcup\limits_{\alpha\in \ord} \tilde{\mathbb{G}}_\alpha\]
where for each $\alpha$, \[\tilde{\mathbb{G}}_\alpha:=\left\{L_G\mid R_G\colon L_G,R_G\subset\bigcup\limits_{\beta\in \alpha}\tilde{\mathbb{G}}_\beta\right\}.\]
The \textbf{formal birthday} of a game $G$ is the least ordinal such that $G\in \tilde{\mathbb{G}}_\alpha$.\\
\begin{rem}
As mentioned in the introduction, birthdays and simplicity are related, and whenever talking strictly about surreal numbers or surreal valued functions, we prefer working explicitly with respect to the concept of simplicity, which allows us to directly invoke a tree structure, as opposed to the substantially more complicated poset structure Partizan games.
\end{rem}
\begin{nota}We let $\mathbb{G}_\alpha$ denote the set of values of games in $\tilde{\mathbb{G}}_\alpha$.
In particular, and let $\cat{PG}$ denote the Class of games values of $\tilde{\cat{PG}}$ - care needs to be taken when constructing this equivalence relation, since $\tilde{\cat{PG}}$ is a proper Class, and the equivalence Class of any particular game is in general a proper Class, so the formation of a Class of all such Classes is not legally formable inside.
The workaround in practice has been to work in a conservative extension of set theory, such as $\cat{NBG}$ (see \cite{Ehr01,Ehr02}), and to restrict each =-equivalence Class to the elements of minimal set-theoretic rank.
\end{nota}
\begin{defn}
Alternatively, we can construct the Class of transfinite partizan games as follows:\\
Let $L,R$ denote two sets of games in $\cat{PG}$.
Then the ordered pair $G:=\langle L,R\rangle$ is a game provided that $G$ also satisfies the \textbf{descending game condition}\index{descending game condition}: there is no infinite sequence of games $G^i=L^i|R^i$ such that $G^{i+1}\in L^i\cup R^i$ for all $i\in \omega$.
\end{defn}

\subsection{Preliminary: Universal Embedding}\label{UE}
We can endow the Class $\langle\cat{PG};+,-,\le\rangle$ with the structure of a partially ordered Abelian group, as the rest of Chapter 7 in \cite{ONAG} proceeds to show.
Furthermore, $\cat{PG}$ is the universally embedding partially ordered abelian group in the sense that every partially ordered abelian group is isomorphic to some subgroup of $\cat{PG}$, as will be summarized below (see \cite{lurie2002} for further details).
Precisely,
\begin{theorem}\label{universallyembeddinggroup}
Suppose that $S\subseteq S^\prime$ are two sets such that $S,S^\prime$ are partially ordered abelian groups, and $\phi:S\to \cat{PG}$ is an order-preserving homomorphism.
Then there exists an order-preserving homomorphism $\phi^\prime:S^\prime\to \cat{PG}$ such that $\phi^\prime|_S=\phi$.
\end{theorem}
It is instructive to summarize Lurie's proof of Theorem \ref{universallyembeddinggroup}.
To begin, Lurie proved a \emph{weak embedding theorem} where $S,S^\prime$ instead are partially ordered sets.
This tracks with the approach employed in \cite{Ehr01,Ehr02,Ehr03,Ehr04,Ehr05} where the author studies structures which are initial subtrees in the s-hierarchy, which can be seen as a restriction of the implicit \emph{hereditary hierarchy} or \emph{h-hierarchy} employed by Lurie in \cite{lurie2002}.\\
\begin{defn}
Let $S\subsetneq \cat{PG}$ be a proper set of games.
$S$ is \textbf{hereditary} if for every $G\in S$, $L_G\subseteq S$ and $R_G\subseteq S$.
In particular, for any $S\subseteq \cat{PG}$ that is a proper set, we can always form a hereditary set $S^*\supseteq S$ by recursively adjoining all options of elements of $S$, and the options of those elements, and so on.
\end{defn}
Lurie uses the following lemma to guarantee the existence of a game G that allows for the extension of an order preserving homomorphism.
\begin{lem}\label{hsets}
Suppose $S\subsetneq \cat{PG}$ is a set of games such that $S=S^*$, and let $L,R\subset S$ such that
\begin{enumerate}
    \item $L$ is closed downward in $S$, i.e. if $y\le x$ and $x\in L$, then $y\in L$;
    \item $R$ is closed upward in $S$, i.e. if $x\le y$ and $x\in R$, then $y\in R$;
    \item $L\le R$, i.e. for all $x\in L$ and $y\in R$, $x\le y$.
\end{enumerate}
Now let $G=L_G|R_G$ be a game with $L_G:=S\backslash R$ and $R_G:=S\backslash L$.
Then for any $x\in S$, $G\le x$ if and only if $x\in R$, and $x\le G$ if and only if $x\in L$.
\end{lem}
In order to prove the weak embedding theorem, one uses Zorn's lemma to reduce the problem of extending an embedding in general to extending the definition of the map by a single new element, as in Ehrlich \cite{Ehr01,Ehr02}, after one enlarges a partially ordered set $S$ into a hereditary set.\\
For the strong embedding result, Lurie requires that a partially ordered set $S$ be enlarged so that it is both hereditary, but also enlarged in a way that accounts for the arithmetic of games.
This enlargement is \textbf{justified} in the following sense:
\begin{defn}
Let $S$ be a subgroup of $\cat{PG}$.
A \textbf{framing} of $S$ is a collection of subsets $S_i\subseteq S$, indexed by the integers, such that
\begin{itemize}
    \item $S_i+S_j\subseteq S_{i+j}$;
    \item $g\in S_0$ if and only if $g\ge 0$.
\end{itemize}
If $S\subseteq S^\prime$ is a subgroup of $\cat{PG}$, then a framing of $S^\prime$ \textbf{extends} a framing of $S$ if $S_i=S_i^\prime\cap S$ for all $i\in \Z$.
For a framed subgroup $S$ of $\cat{PG}$,  with $g\notin S_n$ for some $g\in S$ and $n>1$, the pair $(g,n)$ is \textbf{justified} if there exists an $x\in S_{-1}$ such that $g+x\notin S_{n-1}$.
Similarly if $g\notin S_{-n}$, we say $(g,-n)$ is justified if there exists $x\in S_1$ such that $g+x\notin S_{-n+1}$.
Any framed subgroup $S$ is called \textbf{justified} if whenever $g\notin S_n$, $n\ne -1,0,1$, then $(g,n)$ is justified in $S$.\end{defn}
Lurie shows that for any framed subgroup $S$ of $\cat{PG}$ such that $g\notin S_n$ and $g\in S$, there is a framed subgroup of $\cat{PG}$ extending $S$ in which $(g,n)$ is justified.
Having proved this, Lurie proceeds to show that any framed subgroup of $\cat{PG}$ can be extended to a justified, hereditarily framed subgroup.
This entails that for any framed subgroup $S$, there exists a game $x$ such that $S_n=\{y\in S\mid nx\le y\}$ for every $n\in \Z$, which is necessary to prove Theorem \ref{universallyembeddinggroup}.
Importantly, these operations are defined with respect to arbitrary combinatorial games, although our primary interest will be the restriction of these operations solely to the surreal numbers.\\
We define surreal numbers as a subclass of $\cat{PG}$ as follows:
\begin{defn} Inductively, we can define numbers as games $G=L_G|R_G$ whose left and right options are sets of numbers such that $L_G<R_G$.
Precisely, we let $\sur$ be the subclass of $\cat{PG}$ defined by the following \textbf{simplicity rule}: if all options $G^L,G^R$ for a game G are numbers such that $G^L<G^R$, then $G=L_G|R_G$ is the simplest number such that $L_G<G<R_G$.
\end{defn}
This definition of simplicity can be restated by redefining $\cat{PG}$ and $\sur$ as follows:
\begin{defn}
With $\cat{PG}_0=\{0\}$, let \[\cat{PG}_{\alpha}=\{\game{G^L}{G^R}\mid L_G,R_G\subset \bigcup\limits_{\beta\in \alpha}\cat{PG}_\beta\},\] and set \[\cat{PG}:=\bigcup\limits_{\alpha\in \ord}\cat{PG}_\alpha\]
Furthermore, letting $\sur_0=\cat{PG}_0$, let \[\sur_\alpha=\{\game{a^L}{a^R}: L_a<R_a \land L_a,R_a\subset \bigcup\limits_{\beta\in \alpha} \sur_\beta\}\] and set
\[\sur=\bigcup\limits_{\alpha\in \ord}\sur_\alpha\]
For a given game (number) $G$, we say the \textbf{birthday}, (or preferably \textbf{length}) of $G$ is the least $\alpha$ such that $G\in \cat{PG}_\alpha$, (respectively, $G\in \sur_\alpha$).
Following Ehrlich \cite[Section~2, pp.~4--6]{Ehr02}, for surreal numbers $x,y$ write $x<_s y$, and say that $x$ is \textbf{simpler than} $y$, precisely when $x$ is a predecessor of $y$ in the surreal number tree.
In the sign-sequence realization, this means that $x$ is a proper initial segment of $y$.
Consequently, $\iota(x)<\iota(y)$, but the converse does not hold.
The \textbf{canonical sign-sequence representation} of $G$ is
\[
 \begin{gathered}
 G=\left\{L_s(G)\mid R_s(G)\right\},\\
 L_s(G)=\{a\in\sur:a<_s G\land a<G\},\quad
 R_s(G)=\{a\in\sur:a<_s G\land G<a\}.
 \end{gathered}
\]
Both option families are sets, indexed by ordinals below $\iota(G)$; the cut identity is Ehrlich's Proposition~2.3(i) \cite[p.~6]{Ehr02}.
Finally, the order relation involved in the definition above is simultaneously defined by induction at each stage $\alpha$ according to the definition given above. \end{defn}
In turn, we have the following definitions recapitulating the idea that games can be understood in terms of numbers, courtesy of \cite{ONAG,Alling,CGT}:
\begin{defn} Suppose $x\in\cat{PG}$.
We say $x$ is a \textbf{number}\index{number} if $y^L<y^R$ for every subposition y of x, and every $y^L$ and $y^R$.
An \textbf{ (omnific) integer}\index{omnific integer} is any number $a$ such that $a=\game{a-1}{a+1}$.
We denote the Class of numbers and omnific integers by $\sur$ and $\Oz$ respectively.\footnote{ $\Oz$ is a maximal discretely ordered subring of $\sur$, and its fraction field is $\sur$; see \cite{ONAG} and \cite[Section~6.2, p.~14]{Ehr05} for the integer-part property.}\\
Finally, let $\mathcal{I}\subset \cat{PG}$.
We say $\mathcal{I}$ is an \textbf{interval}\index{interval} if whenever $x,y\in \mathcal{I}$ such that $y\le x$, and $y\le z \le x$, then $z\in \mathcal{I}$.
\end{defn}

\subsection{Preliminary: Normal Forms and Standard Form}
\label{surreal numbers as functions: normal and standard forms}
 Every surreal number \(x\in \sur\) has a \textbf{Conway normal form}, which can be regarded as a formal sum consisting of real coefficients and monomials $\mathfrak{m}$ drawn from a Class of monomials $\mathfrak{M}$.
 For every \(x\in\sur\), its Conway normal form has an ordinal length \(\nu(x)\), nonzero real coefficients \(r_\mu\), and strictly decreasing surreal exponents \(a_\mu\), with
\[
x=\sum\limits_{\mu<\nu(x)}\omega(a_\mu)r_\mu.
\]
Its \textbf{support} is the set of monomials
\[
S(x):=\{\omega(a_\mu):\mu<\nu(x)\}.
\]
For \(x=0\), the sum and support are empty.
\begin{defn}
Let \(x\in \sur\).
If we express \(x=\sum\limits_\mathfrak{m} x_\mathfrak{m}\mathfrak{m}\), as above:
\begin{enumerate}
\item The \textbf{support} of \(x\) is the set \(S(x):=\{\mathfrak{m}\in \mathfrak{M}\mid x_\mathfrak{m}\ne 0\}\);
\item The \textbf{terms} of \(x\) are the elements of the set \(\{x_\mathfrak{m}\mathfrak{m}\mid x_\mathfrak{m}\ne 0\}\subset\R^\times\mathfrak{M}\);
\item The \textbf{coefficient} of \(\mathfrak{m}\) in \(x\) is \(x_\mathfrak{m}\);
\item The \textbf{leading monomial} of \(x\) is the maximal monomial in \(S(x)\);
\item The \textbf{leading term} of \(x\) is the leading monomial multiplied by its coefficient.
\item Given \(\mathfrak{m}\in \mathfrak{M}\), the \textbf{truncation} of x at \(\mathfrak{m}\) is the number
\[x\upharpoonright\mathfrak{m}:=\sum\limits_{\mathfrak{m}<\mathfrak{n}}x_\mathfrak{n}\mathfrak{n}\].
\item If \(y\in \sur\) is a truncation of \(x\), we denote this by \(y\unlhd x\).
\end{enumerate}
\end{defn}

The above definitions are intended to track with those we establish for Hahn fields.
As an aside, we introduce the following important properties for distinguished subfields of a Hahn field $\R((t^\Gamma))$ with value group $\Gamma$.
\begin{defn}
Let $\Gamma$ be an ordered class.
We let $\R((t^\Gamma))_{\ord}$ denote the ordered \textbf{Hahn group} of formal power series consisting of all formal power series of the form $\sum\limits_{\alpha\in \beta}t^{s_\alpha}r_\alpha$, where $(s_\alpha)_{\alpha\in\beta}$ is a possibly empty descending sequence of elements of an ordered class $S$, and $r_\alpha\in \R^\times$ for each $\alpha$.
We call $\Gamma$ the \textbf{value class} of $\R((t^\Gamma))_\ord$.
If $\Gamma$ is an ordered abelian group, then $\Gamma$ is the \textbf{value group}\index{value group}, and $\R((t^\Gamma))_\ord$ is a \textbf{Hahn field}\index{Hahn field}.

For subclasses $S\subset \Gamma$, let $t^S$ denote $\{t^s\colon s \in S\}$.
A subgroup (subfield) $G\subset \R((t^\Gamma))_\ord$ is \textbf{cross-sectional} if $\{t^g\colon g\in \Gamma\}\subset G$.

For an element $x\in \R((t^\Gamma))_\ord$, where $x=\sum\limits_{\alpha\in \beta}t^{y_\alpha}r_\alpha$, we say $y$ is a \textbf{truncation} of $x$ if $y=\sum\limits_{\alpha\in \gamma}t^{y_\alpha}r_\alpha$ with $\gamma\le \beta$.

A subgroup (subfield) $G\subset \R((t^\Gamma))_\ord$ is \textbf{truncation closed} if every truncation of every member of $G$ is a member of $G$.
\end{defn}

We now cite Theorem 1 from \cite{Ehr-Kap2018}, which will be of great importance for our subsequent model theoretic work.

\begin{theorem}\label{ehrkapinitialgroup}
An ordered abelian group is isomorphic to an initial subgroup of $\sur$ if and only if it is isomorphic to a truncation closed, cross-sectional subgroup $G$ of a power series group $\R((t^\Gamma))_\ord$, where
\begin{enumerate}
    \item $\Gamma$ is isomorphic to an initial ordered subclass of $\sur$;
    \item every y-coefficient group $\R_y=\{r\in \R\colon rt^y\in G\}$ of $G$ is an initial subgroup of $\R$;
    \item $\D\subseteq \R_y$ for all $x,y\in \Gamma$ where $y\in R_x$.
\end{enumerate}
\end{theorem}

Following \cite{BM01}, we have the following inductively defined map \(\Sigma:\R((\mathfrak{M}))\to \sur\):

\begin{defn} Recall given a field $K$ and a set (or Class) of monomials $\mathfrak{M}$, we let $K((\mathfrak{M}))$ denote the field of \emph{formal Laurent series}.
Let \(f\in \R((\mathfrak{M}))\).
With \(f_\mathfrak{m}\in\R\) and \(\mathfrak{m}\in \mathfrak{M}\), and \(f\upharpoonright\mathfrak{m}\) denoting the truncation at \(\mathfrak{m}\), we define:
\begin{enumerate}
\item If \(S(f)=\emptyset\), then \(\Sigma f:=0\in \sur\);
\item If \(S(f)\) contains a smallest monomial \(\mathfrak{n}\), define \[\Sigma
   f:=\Sigma f\upharpoonright\mathfrak{n}+f_\mathfrak{n}\mathfrak{n}\]
\item If \(S(f)\ne\emptyset\) and has no smallest monomial, with \(q^L,q^R\) arbitrary dyadic rationals such that
   \[q^L<f_\mathfrak{m}<q^R\]
   then
   \[\Sigma
   f:=\game{\Sigma f\upharpoonright\mathfrak{m}+q^L\mathfrak{m}}{\Sigma
   f\upharpoonright \mathfrak{m}+q^R\mathfrak{m}}\]
\end{enumerate}
\end{defn}

In particular, we recognize that 
\[\sur=\R((\omega^{\sur}))=\R((\mathfrak{M}))\]

Given that we may regard \(\omega^{\sur}\) as the complete system of representatives of Archimedean equivalence classes of \(\sur_{>0}\), and that we can take the map Ind from \cite{Gonshor} that sends each surreal number to the exponent \(a_0\) of its leading monomial in normal form, we may regard the surreal numbers as a valued field which is its own value group.
Moreover, Ind can be identified with the natural Krull valuation $\ell$ of the real closed field \(\sur\), with \(Ind(\omega^a)=a\) for all \(a\in \sur\).
We can further deduce that \(\sur\) is a \textbf{Hahn field of series} in the following sense of \cite{2012arXiv1203.4538K}, Proposition~2.5(2):

\begin{theorem}
\begin{enumerate}
\item For any \(a\in \sur\), \(\omega(\omega(a))\) is the representative of minimal length among the positive infinitely large members of its comparability class.
For positive infinitely large \(x,y\), define
\[
\forall x,y\in \sur_{>0}^{\gg 1},\quad
x\sim_{comp}y\iff
\exists n\in\N_{>0}\;\bigl(x^n\ge y\ge x^{1/n}\bigr).
\]
We set \(x\sim_{comp}\frac{1}{x}\). Minimality still refers only to positive infinitely large members. For example, when \(a=1\), the ordinal \(x=\omega^\omega\) has length \(\omega^\omega\), but \(1/x=\omega^{-\omega}\) has length \(1+\omega\cdot\omega=\omega^2<\omega^\omega\) by Theorem~\ref{signsequencetheorem}.
\item Any \(a\in \sur\) can be uniquely written as
\[a=\sum\limits_{i\in\lambda}\left(\prod\limits_{j\in\lambda_i}\left(\omega^{\omega(b_{i,j})}\right)^{s_{i,j}}\right)r_i\]
where, for each \(i\in\lambda\), we identify the inner product with a single Conway monomial:
\[
\prod\limits_{j\in\lambda_i}
\left(\omega^{\omega(b_{i,j})}\right)^{s_{i,j}}
=\omega(a_i),
\qquad
a_i=\sum\limits_{j\in\lambda_i}\omega^{b_{i,j}}s_{i,j}.
\]
Here \((a_i)_{i\in\lambda}\) and, for each \(i\), \((b_{i,j})_{j\in\lambda_i}\) are strictly decreasing sequences of surreals, and \(s_{i,j},r_i\in\R^\times\).
Thus the displayed sum of products is the Conway normal form
\[
a=\sum\limits_{i\in\lambda}\omega(a_i)r_i.
\]
\end{enumerate}

In particular, using the definition of Hahn fields from \cite{2012arXiv1203.4538K}, we find \[\sur=\R\left(\left(\left(\omega^{\omega^\sur}\right)^\R\right)\right)\]
\end{theorem}

Let \(\mathbb J\subset\sur\) denote the non-unital Class ring of \textbf{purely infinite surreal numbers}, following \cite[Section~2.5, p.~12]{BM00}.
These are precisely the surreal numbers all of whose support monomials are infinite:
\[
\mathbb J:=\{a\in\sur:\forall y\in S(a)\ \exists z>0\ (y=\omega(z))\}.
\]
In particular, \(0\in\mathbb J\), since its support is empty.
Purely infinite numbers may have either sign; an infinite number need not be purely infinite, as \(\omega+1\) shows.
It follows from the constructions above that
\[\omega(\sur)=\exp(\mathbb{J})\]

A very important substructure of the surreal numbers are the \textbf{omnific integers}.

\begin{defn}
The \textbf{omnific integers} are the numbers of the form \(x=\game{x-1}{x+1}\).
The class of omnific integers, denoted \(\Oz\), has the direct sum decomposition \(\mathbb{J}\oplus \Z\).
\end{defn}

\begin{rem}
We note that surreal numbers can be given a natural direct sum decomposition of
\[\sur=\mathbb{J}\oplus \R\oplus o(1)\]
where \(o(1)\) denotes the class of infinitesimal numbers.
\end{rem}

Every surreal number $a$ has a unique \textbf{Ressayre normal form} \cite[Section~3.2, p.~14]{BM00}:
\[
a=\sum_{\mu<\varrho a}\exp(y_\mu)r_\mu,
\]
where $\varrho a$ is an ordinal, the $y_\mu\in\mathbb J$ form a strictly decreasing sequence, and $r_\mu\in\R^\times$.
For $a=0$, the sum is empty.

\begin{defn}
Given \(x\ne 0\) with Ressayre normal form \(\sum\limits_{a\in \mathbb{J}}r_a\exp(a)\), with \(r_a\ne 0\) if and only if \(\exp(a)\in S(x)\), we define \(\ell:\sur^\times \to \mathbb{J}\) by \(\ell(x)=\max \{a\in \mathbb{J}\mid r_a\ne 0\}\).
Here the exponents $a$ with $r_a\ne0$ index the support monomials $\exp(a)$; $S(x)$ denotes the set of those monomials.
\end{defn}

\begin{rem}
The map above can be regarded as the logarithm \(a\) of the largest monomial \(\mathfrak{m}=\exp(a)\) appearing in the Conway normal form of x.
Further, \(-\ell\) defines a Krull valuation on \(\sur\), given that
\begin{enumerate}
\item \(\ell(x+y)\le \max\{\ell(x),\ell(y)\}\)
\item \(\ell(xy)=\ell(x)+\ell(y)\).
\end{enumerate}
\end{rem}
An almost immediate consequence of these two normal forms is that the surreal numbers can be understood as a valued field which is its own valued group.

The following are facts about the normal form with respect to the simplicity hierarchy (see \cite{Ehr02} for more details):
\begin{fact}
\begin{enumerate}
\item For all \(a,b\in \sur\), \(\omega(a)<_s\omega(b)\) if and only if \(a<_sb\).
\item For \(x\in\sur\) and \(r,s\in\R\), if \(r<_ss\), then \(\omega(x)r<_s\omega(x)s\) by the sign expansion of a real multiple \cite[p.~85, Theorem~5.12(a,b)]{Gonshor}.
\item \(\sum\limits_{i\in \mu}\omega(y_i)r_i<_s\sum\limits_{j\in \nu} \omega(y_j)r_j\) whenever \(\mu<_s\nu\)
\item If \(\mu\) is a limit ordinal, then with \(\gamma\) ranging over \(\mu\), and
\(n\) ranging over \(\omega\), we have \[\sum\limits_{i\in
   \mu}\omega(y_i)r_i:=\game{\sum\limits_{i\in\gamma}\omega(y_i)r_i+\omega(y_\gamma)(r_\gamma-\frac{1}{2^n})}{\sum\limits_{i\in\gamma}\omega(y_i)r_i+\omega(y_\gamma)(r_\gamma+\frac{1}{2^n})}\]
\item If \(r\in \R\backslash \mathbb{D}\), or \(r\in \mathbb{D}\backslash \Z\) and there is no \(y^L\), then
\[\omega(y)r=\game{\omega(y)r^L}{\omega(y)r^R}\]
\item For all \(r^L,r^R\), \[\omega(y)r^L<_s\omega(y)r\] and \[\omega(y)r^R<_s\omega(y)r\]
\item If \(r\in \mathbb{D}\backslash \Z\), and there exist \(y^L\), then
\[\omega(y)r=\game{\omega(y)r^L+\omega(y^L)n}{\omega(y)r^R-\omega(y^L)n}\]
\item \(\omega(y)r^L+\omega(y^L)n<_s \omega(y)r\).
\item \(\omega(y)r^R-\omega(y^L)n<s\omega(y)r\).
\item For all \(n\), \(\frac{1}{2^n}\omega(x^R)<_s\omega(x)\).
\end{enumerate}
\end{fact}
Consequently, we have
\begin{prop}
If \(x\unlhd y\), then \(x\le_s y\); if additionally \(x\ne y\), then \(x<_s y\).
Here \(x\le_s y\) means \(x=y\) or \(x<_s y\).
\end{prop}

Following Berarducci--Mantova \cite[Proposition~2.8, p.~11]{BM00}, truncation is a weakening of the simplicity \emph{partial order}: it is a subrelation of \(\le_s\), retaining fewer comparable pairs.
The strict conclusion agrees with Ehrlich's Proposition~3.6(iii) \cite[p.~10]{Ehr02}.
The converse fails, as \(1<_s2\) but \(1\not\unlhd2\).

\subsubsection{Summability}
\label{surreal numbers as functions: summability}
Having identified surreal numbers with \(\R((\mathfrak{M}))\), we can explore the notion of infinite sums.
Namely,
\begin{defn}
Let \((x_i)_{i\in I}\) be an indexed set of surreal numbers.
We say \((x_i)_I\) is \textbf{summable} if \(\bigcup\limits_{I}S(x_i)\) is reverse well-ordered, and if for each \(\mathfrak{m}\in \bigcup S(x_i)\) there are only finitely many \(i\in I\) such that \(\mathfrak{m}\in S(x_i)\).

When \((x_i)_I\) is summable, then the \textbf{sum} \[y:=\sum\limits_{i\in I} x_i\] is the unique surreal number such that:
\begin{itemize}
\item \(S(y)\subseteq \bigcup_I S(x_i)\)
\item for every \(\mathfrak{m}\in \mathfrak{M}\), \(y_\mathfrak{m}=(\sum\limits_{i\in I}x_i)_\mathfrak{m}=\sum\limits_{i\in I} {x_i}_\mathfrak{m}\)
\end{itemize}
\end{defn}

\begin{defn}
A function \(F:\sur\to\sur\) is \textbf{strongly linear} if for all \(x=\sum x_\mathfrak{m}\mathfrak{m}\), \[F(x)=\sum x_mF(\mathfrak{m}).\]
In particular, \((x_\mathfrak{m}F(\mathfrak{m}))\) is summable.
\end{defn}
\begin{prop}
IF \(F\) is a strongly linear function, then for any summable \((x_i)\), the family \((F(x_i))\) is summable and \[F(\sum x_i)=\sum F(x_i)\]
\end{prop}
\begin{proof}
The following one line proof is from \cite{BM01}:
\[F(\sum
x_i)=F\left(\sum\limits_{\mathfrak{m}\in\mathfrak{M}}\left(\sum\limits_{i\in
I}x_i\right)_\mathfrak{m}\mathfrak{m}\right)=\sum\limits_{\mathfrak{m}\in\mathfrak{M}}\sum\limits_{i\in
I}{x_i}_\mathfrak{m}F(\mathfrak{m})=\sum\limits_{i\in I}F(x_i)\]
\end{proof}

\subsubsection{Nested truncation and standard forms}
\label{surreal numbers as functions: nested truncation and standard forms}
As observed above, we have that the \(\omega\) map monotonically preserves simplicity, but that the \(\exp\) map does not (as will be made clearer once we have \(\log\) defined).
However, there are a subclass of numbers where \(\exp\) is a monotonic map preserving simplicity, as the following theorem from \cite{BM00} shows
\begin{theorem}
If \(a,b\in \mathbb{J}\) and \(a\unlhd b\), then \(\exp(a)\le_s\exp(b)\).
\end{theorem}
In general, the above result is not sufficient for studying \(\exp\) and \(\le_s\).
The authors \cite{BM00} remedied this by introducing the notion of \textbf{nested truncation} and a corresponding rank.

\begin{defn}
A finite sum of surreal numbers \(y=x_1+x_2+\cdots+x_n\) is in \textbf{standard form} if \(S(x_1)>S(x_2)>\cdots> S(x_n)\).

For \(x\in \sur^\times\), set \(\sgn(x)=1\) if \(x>0\) and \(\sgn(x)=-1\) otherwise.

We then inductively define ranks \(\nrk_n\) on \(\sur^\times\) over \(n\in\omega\) as follows:
\begin{enumerate}
\item \(x\nrk_0 y\) if \(x\unlhd y\);
\item \(x\nrk_{n+1} y\) if there are \(a\nrk_n b\) with \(a,b\in\mathbb{J}^*\), and \(z,w\in \sur\) and \(r\in \R^\times\) such that \[x=z+\sgn(r)\exp(a)\]\[y=z+r\exp(b)+w\] where both sums are in standard form.
\end{enumerate}

We say \(x\nrk y\), or that \(x\) is a \textbf{nested truncation of y} if there is an \(n\) such that \(x\nrk_n y\).
\end{defn}
The strict part of \(\nrk\), given by \(y\nrk x\) with \(y\ne x\), induces a foundation rank.
Indeed, by \cite[Theorem~4.26, p.~23]{BM00}, such a predecessor satisfies \(y<_s x\), hence \(\iota(y)<\iota(x)\).
Its predecessors form a subset of the set of proper initial segments of its sign sequence.
Following \cite[Definition~4.27, p.~24]{BM00}, we therefore define:
\begin{defn}
For all \(x\in \sur^\times\), the \textbf{nested truncation rank}, \(NR(x)\) is defined by
\[NR(x):=\sup \{NR(y)+1\mid y\in\sur^\times,\ y\nrk x,\ y\ne x\}\]
With \(NR(0)=0\) and \(\sup\varnothing=0\).
\end{defn}
\begin{rem}
Real numbers have no proper nonzero nested truncations, so all real numbers have nested truncation rank \(0\) \cite[following Definition~4.27, p.~24]{BM00}.
\end{rem}
\begin{theorem}
\(\nrk\) partially orders \(\sur^\times\).
\end{theorem}
\begin{proof}
It is immediate that \(\nrk\) is reflexive since \(x\unlhd x\) for all \(x\).

We prove antisymmetry as follows.
Suppose for some \(n\) that \(x\nrk_n y\) and \(y\nrk x\).
Immediately o.t. S(x) = o.t. S(y).
Proceeding by induction on n, for n=0,  we have \(x=y\).
For \(n>0\), write x and y in the standard forms as above with \(a\nrk_{n-1} b\).
By the observation on order types, we have that \(w=0\) and by the hypothesis that \(y\nrk x\), we have that \(r=\sgn(r)\), and \(b\nrk a\).
But then by our inductive hypothesis, we have \(a=b\), and hence \(x=y\).

For transitivity we prove by induction on \(n\), for all \(m\in\omega\), that
\[
 x\nrk_n y\ \land\ y\nrk_m z
 \quad\Longrightarrow\quad x\nrk_n z\ \lor\ x\nrk_m z.
\]
If \(m=0\), then \(y\unlhd z\).
Extending \(y\) by a tail preserves the witness to \(x\nrk_n y\), including the case of ordinary truncation.
Thus \(x\nrk_n z\).
If \(m>0\), write in standard form
\[
 y=u+\sgn(r)\exp(b),\qquad z=u+r\exp(c)+w,
\]
where \(b,c\in\mathbb J^*\) and \(b\nrk_{m-1}c\).
If \(n=0\), either \(x=y\) or \(x\) omits the last term of \(y\).
In the first case \(x\nrk_m z\).
In the second, \(x\unlhd u\unlhd z\), so \(x\nrk_0 z\).

Suppose \(n>0\).
The witness to \(x\nrk_n y\) selects a term of \(y\).
If it lies in \(u\), the term and all its predecessors are unchanged in \(z\), so \(x\nrk_n z\).
Otherwise it is the last term of \(y\).
By uniqueness of the Ressayre form and \(\sgn(\sgn(r))=\sgn(r)\), we then have
\[
 x=u+\sgn(r)\exp(a),\qquad a\in\mathbb J^*,\qquad a\nrk_{n-1}b.
\]
Induction gives \(a\nrk_{n-1}c\) or \(a\nrk_{m-1}c\).
The existing standard forms of \(x\) and \(z\) now give \(x\nrk_n z\) or \(x\nrk_m z\), respectively.
Thus \(x\nrk z\) in every case.
\end{proof}
Berarducci and Mantova \cite{BM00} establish the following facts on \(\nrk\):
\begin{fact}
\begin{enumerate}
\item For all \(x,y\in \sur^\times\) and \(z\in \sur\), if \(z+x\) and \(z+y\) are in standard form, then \(x\nrk y\iff x+z\nrk y+z\).
\item For all \(x\in \sur^\times\), and \(\mathfrak{m}\in \mathfrak{M}\), if \(x\nrk \mathfrak{m}\), then \(x\in\mathfrak{M}\).
\item \(\nrk\) is the smallest transitive relation such that: 
\begin{itemize}
\item for all \(x,y\in \sur^\times\), \(x\unlhd y\Rightarrow x\nrk y\);
\item for all \(a,b\in \mathbb{J}^*, a\nrk b\) implies that \(\exp(a)\nrk \exp(b)\) and \(-\exp(a)\nrk -\exp(b)\);
\item for all \(\mathfrak{m}\in \mathfrak{M}^{\ne 1}\) and \(r\in \R^\times\), \(\sgn(r)\mathfrak{m}\nrk r\mathfrak{m}\);
\item \(\forall x,y\in \sur^\times\), and \(z\in \sur\), if \(z+x,z+y\) are both in standard form, then if \(x\nrk y\), then \(z+x\nrk z+y\).
\end{itemize}
\item For all \(x\in \sur\), the class \(\{y\in \sur\mid x\unlhd y\}\) is convex.
\item For all \(x\in \sur^\times\), the class \(\{y\in \sur^\times\mid x\nrk y\}\) is convex.
\item \(\mathbb{J}\) is closed under \(\unlhd\) and \(\nrk\).
Namely, for all \(x\in \sur^\times\) and \(a\in \mathbb{J}^*\), if \(x\nrk a\), then \(x\in \mathbb{J}^*\).
\item \(x\nrk y\) implies that \(x\le_s y\), implying that \(\nrk\) is well-founded in its strict part, so that \(\nrk\) has an associated ordinal rank which we'll call our \textbf{nested tree rank}.
\end{enumerate}
\end{fact}
We state without proof several facts regarding the nested truncation rank:
\begin{fact}
\begin{enumerate}
\item For all \(x\in \sur\), \(NR(x)=NR(-x)\).
\item For all \(a\in \mathbb{J}\), \(NR(a)=NR(\pm \exp(a))\).
\item For all \(\mathfrak{m}\in \mathfrak{M}^{\ne 1}\), and \(r\in \R^\times\), if \(r\ne \pm 1\), then \(NR(r\mathfrak{m})=NR(\mathfrak{m})+1>NR(\mathfrak{m})\).
\item If \(x\ne 0\), and if \(r\mathfrak{m}\) is a term of \(x\), then \(NR(r\mathfrak{m})\le NR(x)\) and if \(\mathfrak{m}\) is not minimal in \(S(x)\), then \(NR(r\mathfrak{m})<NR(x)\).
\end{enumerate}
\end{fact}

\subsection{Preliminary: Surreal Analysis}\label{prelimsa}
The primary goal of this subsection is to reconcile the existing approaches to the analysis of surreal numbers and surreal-valued functions that exist in the literature  (specifically \cite{Alling}, \cite{Fornasiero}, and \cite{R-SS}) with the simplicity structure of the surreal binary tree that we will use to define surreal-valued genetic functions in Section \ref{geneticfunctions}.
In particular, our definition of genetic functions extends our identification with simplicity as the minimal set theoretic realization of a cut defined by Left and Right option sets (a perspective developed in detail below).

Intuitively, our goal means that we want to be able to reason about the limits of sequences of surreal numbers in a fashion analogous to real analysis, i.e. we want to have a meaningful ability to distinguish between convergent and divergent sequences.
Specifically, we want a notion analogous to Cauchy convergence, which we can handle via the satisfaction of
\[\forall \epsilon \exists \alpha ((m,n\ge \alpha)\rightarrow(|a_n-a_m|<\epsilon))\]
and
\[\forall \epsilon>0 \exists \delta >0 (|x-y|<\delta\rightarrow (|f(x)-f(y)|<\epsilon)\]
for sequences of surreal numbers and for surreal-valued functions.

There are two obstacles to this goal:
\begin{enumerate}
\item the existence of \textbf{gaps} in the surreal numbers;
\item potential discrepancies between analyzing sequences of \(\ord\) length, with the satisfaction of first order sentences in elementary submodels with respect to sentences with functions symbols that are interpreted to be surreal-valued, even though we may interpret \(\epsilon\) as ranging over all positive \emph{surreal} numbers.
\end{enumerate}

Conway's discussion of gaps \cite{ONAG} leads us to consider sections of the entire surreal order.
As in Correction~92 we can study their restrictions to sets of earlier birthdays and describe the two sides by predicates.
Readers using $\cat{NBG}$ may take the sides as Class parameters.

Given two sets $L,R$ of surreal numbers with $L<R$, there may be many numbers $x$ satisfying $L<x<R$.
Conway's simplicity theorem gives a unique simplest one, denoted by $L\mid R$.
For example, $0<x<1$ and $\frac14<x<\frac34$ admit different classes of solutions, yet
\[
  0\mid 1=\tfrac14\mid\tfrac34=\tfrac12.
\]
Every solution extends the simplest one in the simplicity tree.
We shall see when the whole subtree occurs.

Following Gonshor, we use cofinality and coinitiality to compare presentations with the canonical presentation of a number \cite[Theorems~2.6, 2.7 and 2.9, pp.~10, 12]{Gonshor}.
This is particularly useful in genetic recursion.
A change of input options can change the output options while preserving the simplest number between them.
Overcoming our second obstacle amounts to extending the transfer principle from Robinson's non-standard analysis as it applies to all hyperreal number systems to the Class of surreal numbers proper.
In non-standard analysis, propositions in the language \(\lang_{or}\) are true at a set-theoretic level with respect to internal sets; in extending non-standard analysis to \(\sur\), we must make sure that the interpretation of propositions is true at a Class theoretic level, which in our general setting will be the \(\cat{NBG}\) definable Class extending the underlying set (see Section \ref{prelim:mtwithclasses} for a discussion of interpreting the truth of formula in a Class).

In Section~\ref{prelim:fundamentalsofsa} we distinguish the unrestricted order topology from the topology of Rubinstein-Salzedo and Swaminathan \cite{R-SS}.
Their intermediate value theorem applies to functions continuous on a closed interval in the latter topology.
Recalling from Section 2.2, a Class \(I\subseteq\cat{PG}\) is an interval if, for all \(x,y\in I\) and \(G\in\cat{PG}\), \(y\le G\le x\) implies \(G\in I\).
For a densely linearly ordered subclass \(X\subseteq\cat{PG}\), such as \(\sur\), the same definition applies with \(I\subseteq X\) and \(G\) ranging over \(X\).
Following Lurie's proof, we can bound every partizan game by an ordinal.
In fact, we can bound every game with a surreal number.
This leads to the following definition:

     \begin{defn} For any $G\in \cat{PG}$, the \textbf{Dedekind section}\index{Dedekind sections} of $G$ in the sense of Conway \cite{ONAG} is defined as the pair of Classes $\langle \mathfrak{X},\mathfrak{Y}\rangle$ such that $\mathfrak{X}\cup\mathfrak{Y}=\sur$ and $\mathfrak{X}<\mathfrak{Y}$.
     In particular, this means $\mathfrak{X},\mathfrak{Y}$ are intervals.

We define the Left and (respectively Right) Dedekind sections as follows:
\[\mathfrak{L}(G)=\langle \{x\in\sur\colon x\lhd\mid G\},\{x\in \sur\colon G\le x\}\rangle\]
\[\mathfrak{R}(G)=\langle\{x\in \sur\colon x\le G\},\{x\in \sur\colon G\lhd\mid x\}\rangle\]
 Sections $(\mathfrak{X},\mathfrak{Y})$ are \textbf{numeric} if they are of the form $\mathfrak{L}(G)$ or $\mathfrak{R}(G)$ for $G\in \sur$.
\end{defn}
\begin{rem}
The definition of Dedekind sections in the sense of Conway is helpful for the studying the temperature theory of general Partizan games, as it can be shown that every partizan game $G$ is bounded by some ordinal $\alpha\in\ord$, i.e. $-\alpha\le G\le \alpha$.
\end{rem}
There is no particular reason why our analysis of the surreal numbers and Partizan games must stop with respect to the construction of games that have ordinal length.
In particular, following Conway, we can consider the games created on Day \(\ord\) to be those with at least one option Class.
This leads to the following definition:
\begin{defn}
Let $\mathfrak{L}$ and $\mathfrak{R}$ be two subclasses of $\sur$ such that $\mathfrak{L}\cup\mathfrak{R}=\sur$.
Following \cite{ONAG}, if $\mathfrak{L}<\mathfrak{R}$, then a \textbf{gap}\index{gap} is defined if there does not also exist some $a\in \mathfrak{L}$ and $b\in\mathfrak{R}$ such that $a\ge b$.
In these instances, we let $g$ denote the gap defined by $\mathfrak{L}|\mathfrak{R}$, such that $\mathfrak{L}<g<\mathfrak{R}$.
\end{defn}
Gaps can be understood as Dedekind sections on \(\sur\) itself.
As mentioned above, they are born on day \(\ord\), while in terms of tree-rank, they're precisely branches of length \(\ord\).
We will return to the tree-rank notion shortly.

Furthermore, Conway \cite{ONAG} established that gaps have  normal forms of the following two types\index{Type I}\index{Type II}:
 \begin{defn} All gaps $\mathfrak{g}$ are of one of the following two types:\footnote{Not a type in the sense of Model theory nor in the sense of Type theory.}
\begin{itemize}
    \item[\underline{Type I}] $\sum\limits_{\ord}\omega^{y_i}r_i$, where $(y_i)$ is a descending sequence of surreals, and $r_i$ are non-zero reals.
    \item[\underline{Type II}] $\sum\limits_{\alpha}\omega^{y_i}r_i\oplus (\pm\omega^{\Theta})$, with $(y_i)$ and $(r_i)$ as above, and $\Theta$ a gap whose Right option Class contains all of the $y_i$, and $\oplus$ denotes the sum of a number $a$ and a gap $g$, i.e. $a\oplus g=\game{a+g^{\mathfrak{L}}}{a+g^\mathfrak{R}}$, and $\omega^{\Theta}=\game{0,a\omega^l}{b\omega^r}$, and $a,b\in \R_{>0}$, $l\in \mathfrak{L}_\Theta$, and $r\in \mathfrak{R}_\Theta$.
\end{itemize}
\end{defn}
\begin{rem}
The following are named gaps which are helpful in guiding the notions of limit and completion for the purpose of analyzing surreal-valued functions:
\begin{enumerate}
    \item $\ord=\sur|\emptyset=\omega^{\ord}$.
    The Class of ordinals is the gap larger than all the surreal numbers- it is properly speaking, the surreal notion of infinity.
    \item $\frac{1}{\ord}=\sur_{\le 0}|\sur_{>0}=\omega^{-\ord}$ is the gap between 0 and all positive numbers.
    \item $\cat{Off}=\emptyset|\sur=-\ord$.
    The gap smaller than all surreal numbers is the surreal notion of negative infinity.
    \item $\infty=(\sur_{<0}\cup\sur^{\le 0})|\sur^{>0}_{>0}=\omega^{1/\ord}$.
    This object is the infinity used in real analysis.
    \item $\frac{1}{\infty}=\sur^{<0}|\sur^{\ge 0}_{>0}=\omega^{-1/\ord}$, the gap between the infinitesimals and the positive reals.
\end{enumerate}
\end{rem}
Just as we may take the Dedekind completion of any linearly ordered set, we can take the Dedekind completion of \(\sur\):
\begin{defn} The \textbf{Dedekind completion} of $\sur$, denoted by $\sur^\mathfrak{D}$, contains all numbers and (analytic) gaps, which we identify by their corresponding Dedekind representations.
\end{defn}
\begin{rem} The surreal numbers differ from $\R$ in the sense that the surreals are demonstrably not Dedekind complete, whereas the real numbers are.
However, the basic arithmetic operations on $\sur^\mathfrak{D}$ other than negation must be defined differently from $\sur$.
\end{rem}

We will return to how exactly we may define \(\sur^\mathfrak{D}\) and what we mean by analytic gaps after we discuss cuts in greater detail.

Following the exposition on Cuesta-Dutari cuts found in \cite{Alling}, we have the following definitions:
\begin{defn}
   For any linearly ordered set $X$, if $L,R\subseteq X$ and $L<R$, then the pair $(L,R)$ is a \textbf{Conway cut in $X$}\index{Conway cut}.
   Whenever $(L,R)$ is a Conway cut such that $L\cup R=X$, then $(L,R)$ is a \textbf{Cuesta Dutari cut}\index{Cuesta-Dutari cut}.
   Finally, if $(L,R)$ is a Cuesta-Dutari cut with both sides nonempty, then $(L,R)$ is a \textbf{Dedekind cut}\index{Dedekind cut} or cut for short.
   For any Dedekind cut $(L,R)$ in $X$, if $L$ has a greatest element $a$ or $R$ has a least element $b$, then $(L,R)$ is \textbf{rational}, and $a$ or $b$ is a \textbf{cut point} of $(L,R)$.
   Otherwise, $(L,R)$ is a \textbf{gap}\index{gap}.
\end{defn}
\begin{readerNote}
For the full surreal order read these definitions using the two side predicates of Correction~92.
We follow Ehrlich in taking the simplicity order as fundamental to the surreal tree \cite[Proposition~2.3]{Ehr02}.
In the Cuesta--Dutari construction a cut exhausting the earlier tree determines a new number.
In the Dedekind completion of a dense order a rational section is identified with its cut point.
For instance the nonpositive and positive dyadics partition $O_\omega$.
The simplest surreal above the former and below the latter is $1/\omega$, whereas the greatest nonpositive dyadic is zero.
We shall specify the ambient order and distinguish these two uses of a cut.
\end{readerNote}
\begin{nota}
Following the distinction between a cut and its value, write
\[
 (L\mid R)=\{l<x:l\in L\}\cup\{x<r:r\in R\},
 \qquad
 \mathscr S_A(L\mid R)=\{x\in A:L<x<R\}.
\]
Here each parameter names its own value.
Parenthesized cuts are equal when their two families of conditions agree, including when a side is empty.
For proper-Class sides the conditions are schematic.
Omit $A$ for the ambient surreal order.
If the interval is inhabited, $a=L\mid R$ means that $a$ belongs to it and $a\le_s b$ for every member $b$.
Equality of these numbers alone need not give equality of the conditions or their realization classes.
\end{nota}
Cuesta-Dutari cuts are worth developing in some detail as they provide an alternate (and historically earlier) development of the surreal numbers.

\subsubsection{Filling in Conway Cuts}
\label{cuesta-dutaricuts}
It is instructive to recall Conway's simplicity theorem \cite{ONAG}.
\begin{theorem} Let $L,R\subset \sur$ such that $L<R$.
Let $I=\{y\in \sur\colon L<y<R\}$.
Then $I$ is a non-empty convex class for which there exists a unique $x\in I$ such that $\iota(x)<\iota(y)$ for all $y\in I\backslash \{x\}$.
\end{theorem}
\begin{proof} See Theorem 11 of \cite{ONAG} for details.
\end{proof}
We have summarized this result earlier in our introduction, but are including it as a separate result here as a reminder.

\begin{defn}
For sets $L,R\subseteq\sur$ with $L<R$, write $a=L\mid R$.
The cut $(L\mid R)$ is \textbf{timely} if $L\cup R\subseteq O_{\iota(a)}$.
In particular the canonical simplicity presentation is timely.
Write $\mathfrak E$ for the Class of separated set presentations, and use $\mathfrak E^*$ schematically to allow either or both sides to be proper Classes.
\end{defn}

\begin{prop}\label{prop:timely-cone}
Let $L_a,R_a$ be the Left and Right simplicity predecessors of $a$.
For every $(F\mid G)\in\mathfrak E^*$ with $a=F\mid G$,
\[
 \{a\}\subseteq\mathscr S(F\mid G)\subseteq
 \mathcal S(a)=\{b:a\le_s b\}=\mathscr S(L_a\mid R_a).
\]
For a timely presentation $\mathscr S(F\mid G)=\mathcal S(a)$.
\end{prop}
\begin{proof}
In an inhabited convex interval choose a member of least birthday.
This minimum exists by restricting first to birthdays at most that of any one witness.
If two members are incomparable in the tree, their common predecessor at the first disagreement lies between them.
Thus a member of least birthday must be a prefix of every member, and is unique.
This gives the inclusions.
The description by canonical predecessors follows from \cite[Proposition~2.3(ii)]{Ehr02}.

If the cut is timely, comparison of $a$ with each option is decided before the end of the sign sequence of $a$.
Every extension of that sequence therefore still lies above $F$ and below $G$.
\end{proof}
\begin{rem}
The presentations $\emptyset\mid\emptyset$ and $\{-1\}\mid\{1\}$ both give zero.
Their intervals are $\sur$ and $(-1,1)$ respectively.
Only the first of these presentations is timely.
\end{rem}
\begin{theorem}\label{fillingtheorem}
For every $(L|R)\in\mathfrak{E}^*$, the realization Class $\mathscr{S}(L|R)$ in $\sur$ is empty, a singleton, or a proper Class.
\end{theorem}
The notation $|\mathscr{S}(L|R)|\in\{0,1,\ord\}$ abbreviates these alternatives, with $\ord$ serving as a proper-Class size marker.
\begin{proof}
The realization Class is convex: if $a<b$ are realizations and $a<x<b$, then $l<x$ for every $l\in L$ and $x<r$ for every $r\in R$.
If the Class has fewer than two elements, it is empty or a singleton.
Otherwise choose $a<b$ in it and, for each ordinal $\alpha$, set
\[
 x_\alpha=a+\frac{b-a}{\alpha+2},
\]
where the arithmetic is surreal field arithmetic.
Since $0<1/(\alpha+2)<1$, each $x_\alpha$ lies between $a$ and $b$, hence belongs to $\mathscr{S}(L|R)$.
Distinct ordinals give distinct values, so the realization Class cannot be a set.
It is therefore a proper Class.
\end{proof}
The closure definitions in the following subsection make the empty case explicit:
\[
\mathscr{S}(L|R)=\varnothing
\quad\Longleftrightarrow\quad
\mathfrak{L}_{\rsup L}\cup\mathfrak{R}_{\rinf R}=\sur.
\]
Indeed, a number is outside both closures exactly when it satisfies all left and right constraints.
The condition $L\cup R\ne\sur$ alone does not imply a realization exists, as $L=\ord$, $R=\varnothing$ shows.

\subsubsection{Dedekind representations and the Dedekind Completion}
\label{prelim:dedekindreps}
\begin{defn} For every $a\in \sur$, the \textbf{Dedekind representation} of $a$ is the cut $(\mathfrak{L}_a|\mathfrak{R}_a)$, where $\mathfrak{L}_a=\{y\in \sur\colon y<a\}$ and $\mathfrak{R}_a=\{y\in \sur\colon a<y\}$.
\end{defn}
In $\cat{NBG}$ the two sides are definable Classes with parameter $a$.
Their joint description by predicates also makes sense under the convention of Correction~92.
To compare the construction by birthdays with the sections used in analysis \cite{R-SS}, we first follow a single number through the stages.

\begin{cutprop}\label{prop:birthday-refinement}
Let $\alpha=\iota(a)$.
For $\beta\ge\alpha$ split $O_\beta$ into the sides $L_\beta(a)=\{x\in O_\beta:x<a\}$ and $R_\beta(a)=\{x\in O_\beta:a<x\}$, omitting $a$ itself.
At $\alpha$ this is a Cuesta--Dutari cut of $O_\alpha$.
At every such stage $L_\beta(a)\mid R_\beta(a)=a$.
The ambient realization intervals decrease from $\mathcal S(a)$ and have intersection $\{a\}$.
\end{cutprop}
\begin{proof}
At $\alpha$ the sides exhaust the earlier tree and include the canonical predecessors.
Hence $a$ is simplest, and timeliness gives the first interval by Proposition~\ref{prop:timely-cone}.
Enlarging the sides retains $a$ and only removes realizations.
Every $b\ne a$ enters one of the sides by the first stage under consideration with $\beta>\iota(b)$.
\end{proof}
Conversely, every exhaustive cut of $O_\alpha$ has a simplest ambient realization born on day $\alpha$.
Its option birthdays give the upper bound $\alpha$, and exhaustion excludes every earlier birthday.
This applies also at day zero and at limit days.
It is an important result that $\sur$ is not Dedekind complete.
In particular, we can see this when examining $\inf$ and $\sup$ over the Class of $\sur$ with respect to unbounded \emph{sets}.

For example, consider the set $A=\{-\frac{1}{n+1}\colon n\in \omega\}$.
Intuitively in $\R$, we would say $\sup A=0$.
However, $-\frac{1}{\omega}$ is strictly less than $0$ and strictly greater than $-\frac{1}{n}$.
In fact, there's an entire class of values that we can say is rooted at $0$ that would be above $-\frac{1}{n+1}$ for all $n\in\omega$ and below 0.
So there is no least upper bound for $A$ in $\sur$.
That is, $\sup A=\mathfrak{g}$ for a gap $\mathfrak{g}$.






To assist in our analysis, we will introduce the following values

\begin{defn}
For all $A\subseteq \sur$, we define the classes
\[\mathfrak{L}_{\rsup A}=\{y\in \sur\colon \exists a\in A (y\le a)\}\]
\[\mathfrak{R}_{\rinf A}=\{y\in \sur\colon \exists a\in A (a\le y)\}\]
\end{defn}

We now state and prove several novel, if elementary theorems, that will inform our re-derivation of the results of \cite{R-SS} in Section \ref{prelim:fundamentalsofsa}.

\begin{theorem}\label{cofinaldedekindclass}
For all $a\in \sur$, and every $(F|G)\in \mathfrak{E}^*$ such that $F|G=a$,  $(\mathfrak{L}_a,\mathfrak{R}_a)$ is cofinal in $(F,G)$.
\end{theorem}

\begin{proof}
This immediately follows from $F\subset \mathfrak{L}_a$ and $G\subset \mathfrak{R}_a$.
\end{proof}
\begin{theorem}\label{nestedrelatives}
Suppose $A\subseteq B\subseteq\sur$.
Then
\[\mathfrak{L}_{\rsup A}\subseteq\mathfrak{L}_{\rsup B}\]
and
\[\mathfrak{R}_{\rinf A}\subseteq\mathfrak{R}_{\rinf B}.\]
\end{theorem}
\begin{proof}
If $x\in\mathfrak{L}_{\rsup A}$, there is an $a\in A$ with $x\le a$.
Since $a\in B$, the same witness gives $x\in\mathfrak{L}_{\rsup B}$.
Similarly, if $x\in\mathfrak{R}_{\rinf A}$, some $a\in A\subseteq B$ satisfies $a\le x$, so $x\in\mathfrak{R}_{\rinf B}$.
\end{proof}

The Class interval $\mathscr{S}(F|G)$ is the object that shrinks.
This interpretation follows the treatment of Dedekind Classes by Rubinstein-Salzedo and Swaminathan \cite[Definition~17, p.~20]{R-SS}.
The fraktur Classes above are the downward and upward closures of the option families.
Their relationship to the realization interval is
\[
\mathscr{S}(F|G)=\sur\setminus
 \bigl(\mathfrak{L}_{\rsup F}\cup\mathfrak{R}_{\rinf G}\bigr).
\]
Indeed, $x$ lies outside both closures precisely when $f<x$ for every $f\in F$ and $x<g$ for every $g\in G$.
Consequently, for cuts with $F\subseteq F'$ and $G\subseteq G'$, we have
\[
\mathscr{S}(F'|G')\subseteq\mathscr{S}(F|G).
\]
Thus enlarging the option families expands both side closures and shrinks the complementary realization Class interval.
No surreal-valued infimum or supremum is required for this argument.

\begin{theorem}\label{cutsequencetheorem}
Let $(F_\alpha\mid G_\alpha)$ be a uniformly given ordinal sequence of set cuts with increasing sides and $F_\alpha<G_\beta$ for all $\alpha,\beta$.
Write $F,G$ for the respective unions.
Then
\[
 \mathscr S(F\mid G)=
 \bigcap_{\alpha\in\ord}\mathscr S(F_\alpha\mid G_\alpha).
\]
The simplest values form a chain in the simplicity order.
This intersection is empty precisely when the downward closure of $F$ and the upward closure of $G$ exhaust $\sur$.
\end{theorem}
\begin{proof}
Each inequality in the union occurs at some stage.
Satisfying all of them is therefore equivalent to membership in every interval.
Each later simplest value realizes the earlier cut and hence extends its simplest value by Proposition~\ref{prop:timely-cone}.
Apply the complement identity above.
The unions and intersection here abbreviate predicates with ordinal quantifiers.
\end{proof}

\begin{defn}\phantomsection\label{def:extended-cuts} For a separated presentation $c=(F\mid G)$ in $\mathfrak E^*$ put
\[
 K(c)=(\mathfrak L_{\rsup F}\mid\mathfrak R_{\rinf G}).
\]
For a family $\mathfrak X$ of cuts, $[\mathfrak X]$ denotes schematically the extended values obtained by taking the simplest realization when one exists and retaining the exhaustive section of closed sides otherwise.
This is the sense in which we allow branches continuing through every ordinal stage.
We keep the number and section cases distinct.

The \textbf{Cuesta--Dutari operator} evaluates the closed sides of each $c\in\mathfrak E^*$ in the full surreal order,
\[
 c^{\mathfrak N}=
 \begin{cases}
 F\mid G & \mathscr S(c)\ne\emptyset,\\
 K(c) & \mathscr S(c)=\emptyset .
 \end{cases}
\]
The first line uses $\mathscr S(K(c))=\mathscr S(c)$.
Both cases give values in $[\mathfrak E^*\setminus\mathfrak E]$.
Indeed the strict Dedekind sides present any numerical value, and an exhaustive section of $\sur$ must have a proper-Class side.
For a number $a$ put $J(a)=(\mathfrak L_a\mid\mathfrak R_a)$, and for an exhaustive section $v$ let $J(v)$ be its own presentation.
The \textbf{Dedekind operator} takes the value of this representative: $c^{\mathfrak D}=J(c^{\mathfrak N})^{\mathfrak N}$.
Here and below the exponent on $J(v)$ acts on the whole cut.
\end{defn}

\begin{readerNote}
A Cuesta--Dutari cut of an earlier tree is evaluated in the larger surreal order when constructing numbers.
For example, splitting $O_2$ into $\{-1,0\}$ and $\{1\}$ gives $\frac12$.
Both sides have an endpoint, so a rule selecting the cut point would even be ambiguous here.
We keep the construction of \cite[Section~4.02]{Alling} separate from the following convention for analysis.
\end{readerNote}

\begin{defn}[Analytic projection]\phantomsection\label{def:analytic-projection} On the full surreal order define $\pi$ to fix each number and to send a rational exhaustive section to its cut point, the greatest Left or least Right member.
It fixes every other section.
Use $\pi(c^{\mathfrak D})$ as the analytic value and $J(\pi(c^{\mathfrak D}))$ as its representative.
An \textbf{analytic gap}\index{analytic gap} is an exhaustive section with both sides nonempty and neither cut point.
The two sections with an empty side are the external endpoints $\cat{Off}$ and $\ord$.
\end{defn}

\begin{theorem}\label{thm:cut-invariance}
The operators $\mathfrak N,\mathfrak D$ are well defined.
Mutual cofinality of the Left families and mutual coinitiality of the Right families preserve both values.
On numerical presentations equality of the simplest numbers already suffices.
\end{theorem}
\begin{proof}
The two families of inequalities determine their respective closures.
These are disjoint by separation.
If the interval is inhabited, Proposition~\ref{prop:timely-cone} and its proof give a unique simplest member.
Otherwise the closures exhaust $\sur$.
Mutual domination in the indicated directions is equivalent to equality of the respective closures, by transitivity of $\le$.
Thus $\mathfrak N$ is well defined and so is evaluation after $J$.
For equal numerical values the representative is the same strict pair, regardless of the presenting intervals.

Density precludes both a greatest Left and a least Right member of an exhaustive section.
Hence $\pi$ is single-valued as well.
\end{proof}

\begin{theorem}\label{numbersvgapsoperations}
The value $c^{\mathfrak N}$ is a section exactly when the sides of $K(c)$ exhaust $\sur$.
Furthermore,
\[
 K(c)=J(c^{\mathfrak N})
 \quad\Longleftrightarrow\quad |\mathscr S(c)|\le 1 .
\]
\end{theorem}
\begin{proof}
Exhaustion is equivalent to emptiness by the complement identity.
In this case the pair is retained.
Otherwise put $a=F\mid G$.
Separation at $a$ gives
\[
 \begin{aligned}
 \mathfrak L_{\rsup F}&=\{x:x<a\ \land\ x\notin\mathscr S(c)\},\\
 \mathfrak R_{\rinf G}&=\{x:a<x\ \land\ x\notin\mathscr S(c)\}.
 \end{aligned}
\]
Thus the sides are precisely the strict sides of $a$ if and only if $\mathscr S(c)=\{a\}$.
For an empty interval the realizations alone cannot recover the boundary.
\end{proof}

\begin{theorem}\label{c-d-doperatorsequiv}
For every extended value $v$, $J(v)^{\mathfrak N}=v$.
Hence $c^{\mathfrak D}=c^{\mathfrak N}$.
The analytic projection is idempotent and $\pi(c^{\mathfrak D})=c^{\mathfrak N}$ exactly when $c^{\mathfrak N}$ is not a rational exhaustive section.
\end{theorem}
\begin{proof}
The strict sides of a number leave precisely that number between them.
An exhaustive section is already closed on both sides.
This proves the first two assertions.
The only values changed by $\pi$ are rational sections, which it sends to numbers and hence fixes on a second application.
\end{proof}

\begin{rem}
For the analytic completion $\sur^{\mathfrak D}$ we take the numbers and the analytic gaps, adjoining the two external endpoints when specified.
Thus the distinct sections
\[
 (\{x:x\le a\}\mid\{x:a<x\}),\qquad
 (\{x:x<a\}\mid\{x:a\le x\})
\]
both project to $a$, although neither has a realization in $\sur$.
In particular the section $1/\ord$ projects to zero.
We continue to use the unprojected sections in the study of Conway's gaps.
\end{rem}
In \cite{R-SS}, the authors show that $\ord$-length sequences are necessary in order to obtain a standard $\delta\epsilon$ notion of convergence.
Namely, by Theorem 16 in \cite{R-SS}, for any $a\in \sur$, there do not exist eventually non-constant sequences $(t_n)$ of limit-ordinal length $\alpha$ such that for every surreal $\e>0$, there is a $\beta\in \alpha$ such for all $\gamma\ge \beta$, $|t_\gamma-a|<\e$.
See \cite{R-SS,Fornasiero} for a full discussion on the pathologies that arise when considering non-ordinal length sequences, but following Sikorski, we need sequences of length $\ord$ to obtain convergence for nontrivial sequences of surreal numbers, as convergent nontrivial sequences must at least be of length $\omega_\mu$ in fields with character $\omega_\mu$, where $\omega_\mu$ is an initial regular ordinal (and $\sur$ has character $\ord$).\\
\begin{defn}
Let $\mathfrak{A}$ be a sequence of surreal numbers of $\ord$ length.
Let
\[X=\left\{p\in\sur\colon p<\sup\left(\bigcup\limits_{i\in \ord}\bigcap\limits_{j\ge i}\mathfrak{L}_{a_j}\right)\right\}\]
\[Y=\left\{q\in\sur\colon q>\inf\left(\bigcup\limits_{i\in \ord}\bigcap\limits_{j\ge i}\mathfrak{R}_{a_j}\right)\right\}\]
When these sides are separated, the proposed analytic limit of $\mathfrak A$ is
\[
 \mathscr L(\mathfrak A)=\pi\bigl((X\mid Y)^{\mathfrak D}\bigr).
\]
This construction is distinct from the order convergence test in Theorem~\ref{thm:stage-order-limit}.
\(\mathfrak{A}\) is a \textbf{Cauchy sequence}\index{Cauchy sequence} if for every surreal \(\epsilon>0\), there exists \(\alpha\in \ord\) such that for all \(i,j\in \ord\backslash \alpha\), \(|a_i-a_j|<\epsilon\).
\end{defn}

One immediate consequence of the above definition is that $\sur^\mathfrak{D}$ will not contain certain kinds of Type II gaps.
In particular, the definition given above omits gaps like $\frac{1}{\ord}$.
An immediate motivation for this is that we wish to preserve the intuition that a sequence like $(\frac{1}{\alpha+1})_{\alpha\in\ord}$ ought to converge to 0 under the classical $\epsilon$-$\delta$ definition of a limit. 

\subsubsection{Fundamentals of Surreal Analysis}\label{prelim:fundamentalsofsa}
The intermediate value theorem depends on what we mean by an open class.
We use two conventions for the same linear order.
In both, a basic interval has endpoints in $\sur\cup\{\cat{Off},\ord\}$ and excludes its endpoints.

\medskip
\noindent\textbf{The unrestricted order topology.}
A class is open if each of its points lies in a basic interval contained in the class.
Any two numbers $a<b$ can be separated by an analytic gap.
Indeed the order isomorphism
\[
 t\longmapsto a+(b-a)\frac{t}{1+t},\qquad t>0,
\]
carries the gap $\infty$ of the positive ray into $(a,b)$.
Extend its sides outward to partition $\sur$.
Neither side has an endpoint at the cut, so both are open by the local criterion.
Intersecting them with any class containing $a,b$ separates that class.
This is total disconnectedness.

\medskip
\noindent\textbf{The topology of Rubinstein-Salzedo and Swaminathan.}
In the RSS topology a class is open if it is a union of a \emph{set} of basic intervals, allowing the empty union \cite[Definitions~7 and~10, arXiv version~3]{R-SS}.
These open classes are closed under finite intersections and set-indexed unions.
Read the convention schematically as in Correction~92.
On a subclass $A$ use intersections with $A$.
Continuity means that the inverse image of every open class is open in the domain.
We use this convention for Theorem~\ref{RSSanalysis}.

\begin{readerNote}
Consider the two sides of $\infty$ (Example~8 of the same paper).
The lower side
\[
 U=(\cat{Off},\infty)=\bigcup_{n<\omega}(\cat{Off},n)
\]
is open in both senses.
The upper side $V=(\infty,\ord)$ is locally open, since $r-1$ is still positive infinite for each $r\in V$.
Suppose a set of basic intervals covered $V$ exactly.
Each nonempty interval would have a positive infinite Left endpoint.
If $E$ is the set of these endpoints, then $\{n:n<\omega\}\mid E$ is positive infinite and lies below every interval in the cover.
Thus $V$ is not RSS-open.
The two sides of this gap do not separate $\sur$ in the RSS topology.
\end{readerNote}
For comparison we recall the sequence results of Rubinstein-Salzedo and Swaminathan \cite{R-SS} in their conventions (arXiv version~3, Lemmas~26--27 and Theorem~28, pp.~18--20).
\begin{lem}
If an $\ord$-length sequence of surreal numbers approaches an analytic gap of Type~II, it is not Cauchy.
If it is Cauchy and approaches a Type~I gap $\sum_{i\in\ord}\omega^{y_i}r_i$, then the exponents tend to $\cat{Off}$.
A Cauchy sequence of this length that does not approach such a Type~Ia gap converges to a surreal number.
\end{lem}
Given the redefinition of Dedekind sections relative to the one given in \cite{R-SS}, the following is an adjusted definition of the limit of a surreal-valued function at a point \(a\in\sur\).
\begin{defn}
Let $a,b,c\in\sur$ such that $b<a<c$,  and let $\mathcal{I}=(b,a)\cup(a,c)$.
For a function $f:\mathcal{I}\to\sur$, we define the limit of $f(x)$ as $x\to a$ with the following Conway cuts:
\[\mathscr{L}(f)[a]:=\sfnlimit{b}{a}{c}{f}\]
Finally, we can describe the limits from the left and right of $a$ as follows:
\[\mathscr{L}(f)[a^-]:=\leftsfnlimit{b}{a}{f}\]
and
\[\mathscr{L}(f)[a^+]:=\rightsfnlimit{a}{c}{f}.\]
For these displays retain the proposed invariance test on the \emph{presenting pair} $P$ on each right-hand side.
Require separation and $P=J(\pi(P^{\mathfrak D}))$, and read the resulting limit as $\pi(P^{\mathfrak D})$.
Equality here compares the two sides.
Idempotence on values alone would give no test of existence.
In the displays the extrema are taken in the analytic completion, with external endpoints allowed.
\end{defn}
\begin{rem}
Our two-sided definition requires each eventual bound to hold on both sides of $a$.
The function $f(x)=1/x$ illustrates why we also require invariance of the presenting pair.
As $x$ approaches zero from the left, $1/x$ falls below every surreal number.
From the right it exceeds every surreal number.
Thus there is neither an eventual lower bound nor an eventual upper bound on a punctured neighborhood of zero.
The presenting pair is $P=(\varnothing,\varnothing)$.
Every surreal number realizes these empty constraints, and the simplest realization is zero.
But the Dedekind presentation of zero is
\[J(0)=(\mathfrak L_0\mid\mathfrak R_0)\ne P.\]
Hence the pair fails the invariance test and the two-sided limit does not exist.
\end{rem}
\begin{lem}\label{infsup}
For all $a,b,c,d,e\in \sur$ such that $a<b<c<d<e$ and any surreal valued function defined on $(a,e)$ or $(a,c)\cup(c,e)$, let $g:=f\upharpoonright (b,c)\cup(c,d)$.
Then $\mathscr{L}(f)[c]=\mathscr{L}(g)[c]$.
\end{lem}
\begin{proof}
This proof is nearly identical to the proof of Lemma 21 from \cite{R-SS}.
The main differences are instead of considering sequences of $\ord$-length, we're evaluating the monotonicity properties of the $\sup$ and $\inf$ operations on image of Class-sized intervals under the function $f$.\\
To prove this we need to show that
\begin{enumerate}
    \item $\sup\left(\bigcup\limits_{x\in (a,c)}\bigcap\limits_{y\in [x,c)}\mathfrak{L}_{f(y)}\right)=\sup\left(\bigcup\limits_{x\in (b,c)}\bigcap\limits_{y\in [x,c)}\mathfrak{L}_{f(y)}\right)$
    \item $\sup\left(\bigcup\limits_{x\in (c,e)}\bigcap\limits_{y\in (c,x]}\mathfrak{L}_{f(y)}\right)=\sup\left(\bigcup\limits_{x\in (c,d)}\bigcap\limits_{y\in (c,x]}\mathfrak{L}_{f(y)}\right)$
    \item$\inf\left(\bigcup\limits_{x\in (a,c)}\bigcap\limits_{y\in [x,c)}\mathfrak{R}_{f(y)}\right)=\inf\left(\bigcup\limits_{x\in (b,c)}\bigcap\limits_{y\in [x,c)}\mathfrak{R}_{f(y)}\right)$
    \item $\inf\left(\bigcup\limits_{x\in (c,e)}\bigcap\limits_{y\in (c,x]}\mathfrak{R}_{f(y)}\right)=\inf\left(\bigcup\limits_{x\in (c,d)}\bigcap\limits_{y\in (c,x]}\mathfrak{R}_{f(y)}\right)$
\end{enumerate}
It will suffice to prove (1), since the proofs for (2)-(4) are nearly identical.
Let $M=\left(\bigcup\limits_{x\in (a,c)}\bigcap\limits_{y\in [x,c)}\mathfrak{L}_{f(y)}\right)$ and $N=\left(\bigcup\limits_{x\in (b,c)}\bigcap\limits_{y\in [x,c)}\mathfrak{L}_{f(y)}\right)$.
Since for all $a<x\le z<c$, we have $\bigcap\limits_{y\in [x,c)}\mathfrak{L}_{f(y)}\subseteq \bigcap\limits_{y\in[z,c)}\mathfrak{L}_{f(y)}$, it follows that $P=\left(\bigcup\limits_{x\in(a,b]}\bigcap\limits_{y\in[x,c)}\mathfrak{L}_{f(y)}\right)\subseteq N$.
However, $P\cup N=M$, and so $N=M$.
Finally, it follows that $\sup M=\sup N$.\\
Next, by (1)-(4), it will suffice to set 
\[M_1=\sfnL{a}{c}\mathfrak{L}_{f(y)}\]
\[M_2=\sfnR{c}{e}\mathfrak{L}_{f(y)}\]
\[S_1=\sfnL{a}{c}\mathfrak{R}_{f(y)}\]
\[S_2=\sfnR{c}{e}\mathfrak{R}_{f(y)}\]
and let $M=M_1\cap M_2$ and $S=S_1\cap S_2$.
Further, it is immediate that $\sup M=\min\{\sup M_1,\sup M_2\}$ and $\inf S=\max \{\inf S_1,\inf S_2\}$, from which we find
\[\mathscr{L}(f)[c]=\left(\game{p\colon p<\sup M}{q\colon q>\inf S}\right)^\mathfrak{D}=\mathscr{L}(g)[c].\]
\end{proof}
\begin{lem}\label{leftrightagrees}
For $a,b,c\in\sur$ such that $b<a<c$, and $f:(b,a)\cup(a,c)\to\sur$,
\begin{enumerate}
    \item $\mathscr{L}(f)[a^-]=\mathfrak{l}\in\sur$ if and only if for \[M_1=\sfnL{b}{a}\mathfrak{L}_{f(y)}\] and \[S_1=\sfnL{b}{a}\mathfrak{R}_{f(y)},\] we have $\sup M_1=\inf S_1\in\sur$;
    \item Similarly, $\mathscr{L}(f)[a^+]\in\sur$, if and only if for \[M_2=\sfnR{a}{c}\mathfrak{L}_{f(y)}\] and \[S_2=\sfnR{a}{c}\mathfrak{R}_{f(y)},\] we have $\sup M_2=\inf S_2\in\sur$.
    \item $\mathscr{L}(f)[a]\in\sur$ if and only if $\mathscr{L}(f)[a^-]=\mathscr{L}(f)[a^+]\in\sur$.
    \end{enumerate}  
\end{lem}
\begin{proof}
It will suffice to prove (1), since the proof for (2) is identical.
First, since $f$ is surreal valued on $(b,a)\cup(a,c)$, it follows for all $y\in(b,a)\cup(a,c)$ that we have \[\mathfrak{L}_{f(y)}\cup\mathfrak{R}_{f(y)}=\sur\backslash\{f(y)\}.\]\\
Now, in the converse direction, if $\sup M_1=\inf S_1=\mathfrak{l}\in \sur$, then by straightforward application of the definitions, we have $\mathscr{L}(f)[a^-]=(\mathfrak{L}_{\mathfrak{l}}|\mathfrak{R}_{\mathfrak{l}})^{\mathfrak{D}}=\mathfrak{l}$.\\
So now, for the forward direction, we'll prove the contrapositive statement.
If we first suppose that $\sup M_1\ne \inf S_1$, then by the linear ordering of $\sur$, it follows either that $\sup M_1> \inf S_1$ or $\sup M_1<\inf S_1$.
If the former, then we have an immediate contradiction, since then the function would be fuzzy on some subinterval $(x,a)\subset (b,a)$, contradicting that $f$ is surreal-valued on $(b,a)$.
Specifically, the function must be fuzzy on some subinterval as some of the Right options of the function would be less than some of the Left options of the function\\
So we now suppose that $\sup M_1<\inf S_1$.
Then it follows immediately that we do not have a Cuesta-Dutari cut, and so the limit will be undefined.\\
Finally, for (3), we note that by definition, since $M=M_1\cap M_2$ and $S=S_1\cap S_2$, if the limit is defined, then $\sup M=\inf S$, and so $\min \{\sup M_1,\sup M_2\}=\max \{\inf S_1,\inf S_2\}$.
It is straightforward case check to show that $\sup M_1=\inf S_1=\sup M_2=\inf S_2$.
One case check is as follows (the rest are nearly identical).
Suppose that $\min\{\sup M_1,\sup M_2\}=\sup M_1$.
Then $\sup M_1\le \sup M_2$.
Since $\sup M_1\le \inf S_1$ and $\sup M_2\le \inf S_2$, we must have that $\sup M_1\le \inf S_1\le \inf S_2$, so $\inf S_2=\max\{\inf S_1,\inf S_2\}$, whence $\inf S_1=\inf S_2=\sup M_1=\sup M_2$.\\
The result is immediate in the converse direction.
\end{proof}
\begin{theorem}\label{deltaep}
Let $f$ be a surreal-valued function defined on $(b,a)\cup(a,c)$.
If $\mathscr{L}(f)[a]=\mathfrak{l}\in \sur$, then for every surreal $\epsilon>0$, there exists a $\delta>0$ such that whenever $0<|y-a|<\delta$, we have $|f(y)-\mathfrak{l}|<\epsilon$.
Conversely, if $\mathfrak{l}\in \sur$ is a such that for every surreal $\epsilon>0$, there is a $\delta>0$ such that whenever $0<|y-a|<\delta$, we have $|f(y)-\mathfrak{l}|<\epsilon$, then $\mathscr{L}(f)[a]=\mathfrak{l}$.
\end{theorem}
\begin{proof}
Compare Rubinstein-Salzedo and Swaminathan \cite[Theorem~30, p.~21, arXiv version~3]{R-SS}.
We give a direct proof for our two-sided definition.

Write $I=(b,a)\cup(a,c)$ with $b<a<c$.
A condition holds \emph{eventually} if it holds for all $x\in I$ with $0<|x-a|<\delta$ for some surreal $\delta>0$.
This is equivalent to its holding on both $[u,a)$ and $(a,v]$ for some $b<u<a<v<c$.
Indeed, choose $u,v$ strictly inside the given neighborhood, or conversely take $\delta=\min\{a-u,v-a\}$.

Let $L_*$ consist of the numbers $m$ for which $m<f(x)$ eventually, and $R_*$ of the numbers $s$ for which $f(x)<s$ eventually.
For any $m\in L_*$ and $s\in R_*$, taking the smaller of the two radii gives a nonempty punctured neighborhood on which $m<f(x)<s$.
In particular, $m<s$.

Suppose $\mathscr L(f)[a]=\mathfrak l\in\sur$.
By invariance the presenting pair is $J(\mathfrak l)$.
Thus for every $\epsilon>0$, $\mathfrak l-\epsilon$ lies below $\sup L_*$ and $\mathfrak l+\epsilon$ lies above $\inf R_*$.
Choose $m\in L_*$ and $s\in R_*$ with $\mathfrak l-\epsilon<m$ and $s<\mathfrak l+\epsilon$.
Eventually
\[
 \mathfrak l-\epsilon<m<f(x)<s<\mathfrak l+\epsilon,
\]
as required.

Conversely, suppose $|f(x)-\mathfrak l|<\epsilon$ eventually for each $\epsilon>0$.
For $m<\mathfrak l$ take $\epsilon=\mathfrak l-m$ to obtain $m\in L_*$.
For $s>\mathfrak l$ take $\epsilon=s-\mathfrak l$ to obtain $s\in R_*$.
Since each member of $L_*$ is below each member of $R_*$, no number above $\mathfrak l$ belongs to $L_*$ and no number below $\mathfrak l$ belongs to $R_*$.
Hence
\[
 \sup L_*=\mathfrak l=\inf R_*.
\]
Taking the strict sides gives exactly $J(\mathfrak l)$, so the presenting pair is invariant and $\mathscr L(f)[a]=\mathfrak l$.
\end{proof}

\begin{readerNote}
Theorem~\ref{deltaep} assumes a numerical limit.
For an analytic gap $G=(L\mid R)$, comparison on both sides of the gap still makes sense.
Write $I=(b,a)\cup(a,c)$ with $b<a<c$, and say that a condition holds eventually if it holds for all $x\in I$ with $0<|x-a|<\delta$ for some surreal $\delta>0$.
Then $\mathscr L(f)[a]=G$ is equivalent to
\[
 \text{for each }l\in L,\ r\in R,\qquad l<f(x)<r
 \quad\text{eventually}.
\]
Indeed let $M$ and $S$ be the classes of eventual strict lower and upper bounds of $f$ in the defining display.
Its two sides are the numbers below $\sup M$ and above $\inf S$.
If they are $L$ and $R$, each $l\in L$ is exceeded by a member of $M$ and each $r\in R$ exceeds a member of $S$.
Conversely the displayed test gives $L\subseteq M$ and $R\subseteq S$.
Since $M$ and $S$ are disjoint and $L,R$ exhaust $\sur$, equality holds on both sides.
Neither side has a cut point, so forming the strict sides recovers $G$.
\end{readerNote}

Call $f:I\to\sur$ \textbf{Cauchy at $a$} if for every surreal $\epsilon>0$ there is a surreal $\delta>0$ such that
\[
 x,y\in I,\quad |x-a|,|y-a|<\delta
 \quad\Longrightarrow\quad |f(x)-f(y)|<\epsilon .
\]
For a function tending to $G$ this is equivalent to
\begin{equation}\tag{$\ast$}\label{eq:gap-brackets}
 \forall\epsilon>0\ \exists l\in L\ \exists r\in R
 \quad r-l<\epsilon .
\end{equation}
Indeed a bracket of this width eventually contains all the values.
Conversely take a punctured neighborhood on which the differences are less than $\epsilon/3$ and fix one value $v$ there.
Then $v-\epsilon/3\in M=L$ and $v+\epsilon/3\in S=R$.
All the differences used here are differences of surreal numbers.

\begin{prop}\label{limsfsarenottypeii}
If $f$ is Cauchy at $a$ and its limit is an analytic gap, the gap cannot be of Type~II.
\end{prop}
\begin{proof}
Translation and reflection preserve the widths of brackets.
By the Type~II normal form it therefore suffices to treat $\omega^\Theta$.
A gap with both sides nonempty and no cut point excludes $\Theta=\ord$ and $\Theta=\cat{Off}$.
Choose a number $d<\Theta$.
Every positive number below $\omega^\Theta$ has leading exponent below $\Theta$, and every number above it has leading exponent above $\Theta$, by the defining monomial cut.
Thus for $l<\omega^\Theta<r$, adding $\omega^d$ to $l$ leaves it below the cut.
For $l>0$ the leading exponent is at most the larger of $d$ and that of $l$, and for $l\le0$ use $l+\omega^d\le\omega^d$.
Hence $r-l>\omega^d$, contrary to \eqref{eq:gap-brackets}.
\end{proof}

\begin{prop}\label{gaplimsfaretypeia}
If $f$ is Cauchy at $a$ and its limit is an analytic gap, then the gap has Type~Ia.
In its normal form $\sum_{i\in\ord}\omega^{y_i}r_i$ the exponents tend to $\cat{Off}$.
\end{prop}
\begin{proof}
Proposition~\ref{limsfsarenottypeii} leaves Type~I.
If the decreasing exponents were bounded below, choose $d$ strictly below them all.
Every surreal $l$ has a set of terms in normal form.
Its comparison with the gap is therefore decided at a first different term, possibly when the terms of $l$ run out.
The deciding exponent is at least the exponent of the gap at that index and hence exceeds $d$.
Adding $\omega^d$ leaves that comparison unchanged.
Again every bracket has width greater than $\omega^d$, contradicting \eqref{eq:gap-brackets}.
The exponents are thus unbounded below and, being decreasing, tend to $\cat{Off}$.
\end{proof}

\begin{rem}
The gap $\infty$ illustrates why we must distinguish approach in order, the Cauchy condition and continuity.
Consider the entire genetic function $f(x)=\omega^{x^2}$.
Each value at $x\ne0$ exceeds every natural number.
For any positive infinite $r$ its leading exponent $z$ is positive.
Whenever $0<|x|<\min\{1,z\}$ we have $x^2<z$ and $f(x)<r$.
Thus the limit at zero is the Type~II gap $\infty=\omega^{1/\ord}$.
Here $1/\ord$ denotes the original section in the exponent of Conway's gap.
Projecting that exponent first would change the cut.

Every bracket around $\infty$ has width greater than $1$.
Indeed for each $x>0$, the monomials at $x$ and $x/2$ have distinct leading exponents, so
\[
 f(x)>2f(x/2),\qquad f(x)-f(x/2)>f(x/2)>n\quad(n<\omega).
\]
This directly contradicts the Cauchy condition at zero.

Finally $f(0)=1$.
For the open class $U=(\cat{Off},\infty)$ discussed above we have $f^{-1}(U)=\{0\}$.
This singleton contains no neighborhood of zero in either topology.
Even on $[0,1]$ the function is discontinuous at zero and misses $2$ between $f(0)=1$ and $f(1)=\omega$.
The obstruction to applying Theorem~\ref{RSSanalysis} is now explicit.
\end{rem}
The definition of limit requires that the Left and Right options are drawn from both intervals to the left and right.
We now see that limits from the left and right behave as we expect them to behave.
Furthermore, the limit laws are satisfied by this definition:
\begin{theorem}\label{limitlaws}
For functions $f,g:(b,a)\cup(a,c)\to\sur$ such that $\mathscr{L}(f)[a]=\mathfrak{l}$ and $\mathscr{L}(g)[a]=\mathfrak{g}$, with $\mathfrak{l},\mathfrak{g}\in\sur$, we have
\begin{itemize}
    \item[\underline{Addition}]$\mathscr{L}(f+g)[a]=\mathscr{L}(f)[a]+\mathscr{L}(g)[a]$; 
    \item[\underline{Multiplication}]$\mathscr{L}(fg)[a]=\mathscr{L}(f)[a]\mathscr{L}(g)[a]$.
    \item[\underline{Scalar}] for $k\in \sur$, for $\mathscr{L}(f)[a]=\mathfrak{l}\in\sur^\mathfrak{D}$, then $\mathscr{L}(kf)[a]=k\mathfrak{l}$.
    \item[\underline{Difference}]$\mathscr{L}(f-g)[a]=\mathscr{L}(f)[a]-\mathscr{L}(g)[a]$.
    \item[\underline{Reciprocal}]If $\mathscr{L}(f)[a]\in \sur^\times$, then $\mathscr{L}(1/f)[a]\in \sur^\times$.
    \item[\underline{Quotient}] If $\mathscr{L}(f)[a],\mathscr{L}(g)[a]\in \sur$ and $\mathscr{L}(g)[a]\ne 0$, then $\mathscr{L}(f/g)[a]=\mathscr{L}(f)[a]/\mathscr{L}(g)[a]$.
    \item[\underline{Composition}] If $\mathscr{L}(g)[a]=\mathfrak{g}\in\sur$, and $\mathscr{L}(f)[\mathfrak{g}]=f(\mathfrak{g})$, then $\mathscr{L}(f\circ g)[a]=f(\mathfrak{g})$.
\end{itemize}
\end{theorem}
\begin{proof}
Suppose that $f,g$ and $b<a<c$ are as in the statement of the theorem.
Further suppose that $\mathscr{L}(f)[a]=\mathfrak{l}$ and $\mathscr{L}(g)[a]=\mathfrak{g}$ where both limits are defined. 
We use the triangle inequality and Theorem \ref{deltaep} as in the standard proof found for elementary real analysis.
Specifically, we fix a surreal $\epsilon_0>0$, and let $\epsilon_1=\frac{\epsilon_0}{2}.$
By Theorem \ref{deltaep}, we have that there exists $\delta_1,\delta_2>0$ such that
\[0<|x-a|<\delta_1\Rightarrow |f(x)-\mathfrak{l}|<\epsilon_1\]
and
\[0<|x-a|<\delta_2\Rightarrow |g(x)-\mathfrak{g}|<\epsilon_1.\]
Setting $\delta_0=\min \{\delta_1,\delta_2\}$, it follows that
\[0<|x-a|<\delta_0\Rightarrow |f(x)-\mathfrak{l}|<\epsilon_1\land |g(x)-\mathfrak{g}|<\epsilon_1\]
So \[|f(x)-\mathfrak{l}|+|g(x)-\mathfrak{g}|<\epsilon_0.\]
Thus by the triangle inequality
\[|(f(x)+g(x))-(\mathfrak{l}+\mathfrak{g})|<\epsilon_0.\]
Since our choices of $a,b,c$, $f,g$, and $\epsilon_0>0$ was arbitrary, we find that
\[\mathscr{L}(f+g)[a]=\mathfrak{l}+\mathfrak{g}=\mathscr{L}(f)[a]+\mathscr{L}(g)[a].\]
For multiplication, given $\epsilon>0$, set
\[
 \epsilon_1=\sqrt{\frac{\epsilon}{3}},\qquad
 \epsilon_2=\frac{\epsilon}{3(1+|\mathfrak g|)},\qquad
 \epsilon_3=\frac{\epsilon}{3(1+|\mathfrak l|)}.
\]
Apply Theorem~\ref{deltaep} to $f$ with tolerances $\epsilon_1$ and $\epsilon_2$, and to $g$ with tolerances $\epsilon_3$ and $\epsilon_1$.
Let $\delta$ be the least of the four resulting positive radii.
Then for $0<|x-a|<\delta$ we have
\[
 |f(x)-\mathfrak l|<\min\{\epsilon_1,\epsilon_2\},\qquad
 |g(x)-\mathfrak g|<\min\{\epsilon_3,\epsilon_1\}.
\]
Since
\[|f(x)g(x)-\mathfrak{l}\mathfrak{g}|=|\mathfrak{l}(g(x)-\mathfrak{g})+\mathfrak{g}(f(x)-\mathfrak{l})+(f(x)-\mathfrak{l})(g(x)-\mathfrak{g})|\]
by the triangle inequality we have
\[|f(x)g(x)-\mathfrak{l}\mathfrak{g}|\le |\mathfrak{l}||g(x)-\mathfrak{g}|+|\mathfrak{g}||f(x)-\mathfrak{l}|+|f(x)-\mathfrak{l}||g(x)-\mathfrak{g}|.\]
The first two terms are bounded above by $|\mathfrak l|\epsilon_3$ and $|\mathfrak g|\epsilon_2$, respectively, each strictly less than $\epsilon/3$.
The last term is strictly less than $\epsilon_1^2=\epsilon/3$.
Hence $|f(x)g(x)-\mathfrak l\mathfrak g|<\epsilon$.
By Theorem~\ref{deltaep},
\[
 \mathscr L(fg)[a]=\mathfrak l\mathfrak g
                 =\mathscr L(f)[a]\mathscr L(g)[a].
\]
The proof for scalar multiplication follows by the proof of multiplication, where we can treat the scalar as a constant function.
The proof of the difference follows by the scalar result.\\
For the reciprocal law, suppose $\mathscr L(f)[a]=\mathfrak l\ne0$.
Given $\epsilon>0$, set $\epsilon_1=|\mathfrak l|/2$ and $\epsilon_2=\mathfrak l^2\epsilon/2$.
Let $\delta$ be the smaller of the two positive radii supplied by Theorem~\ref{deltaep} for these tolerances.
For $0<|x-a|<\delta$, the triangle inequality gives
\[
 |f(x)|\ge |\mathfrak l|-|f(x)-\mathfrak l|>|\mathfrak l|/2>0.
\]
Thus $1/f(x)$ is defined there and
\[
 \left|\frac{1}{f(x)}-\frac{1}{\mathfrak l}\right|
 =\frac{1}{|\mathfrak l|}\frac{1}{|f(x)|}|f(x)-\mathfrak l|
 <\frac{1}{|\mathfrak l|}\frac{2}{|\mathfrak l|}\epsilon_2
 =\epsilon.
\]
As a direct result of the product and reciprocal law, we get the quotient law.\\
Finally, for composition, let $\epsilon>0$.
Since $\mathscr L(f)[\mathfrak g]=f(\mathfrak g)$, choose $\delta_1>0$ so that $f$ is defined for $|y-\mathfrak g|<\delta_1$ and
\[
 0<|y-\mathfrak g|<\delta_1
 \quad\Longrightarrow\quad |f(y)-f(\mathfrak g)|<\epsilon.
\]
Choose $\delta_2>0$ so that $0<|x-a|<\delta_2$ implies $|g(x)-\mathfrak g|<\delta_1$.
For such $x$, if $g(x)=\mathfrak g$, then $|f(g(x))-f(\mathfrak g)|=0<\epsilon$.
Otherwise the displayed estimate applies with $y=g(x)$.
Hence $\mathscr L(f\circ g)[a]=f(\mathfrak g)$.
\end{proof}
We now give the connectedness argument underlying the intermediate value theorem of Rubinstein-Salzedo and Swaminathan \cite[Lemmas~35--36 and Theorem~37, arXiv version~3]{R-SS}.
A separation is a partition into two nonempty relatively open classes.
A class is connected if it admits no separation.
\begin{theorem}\label{RSSanalysis}
In the RSS topology every convex subclass of $\sur$ is connected.
If $f:[a,b]\to\sur$ is continuous, its image is connected and every $u$ between $f(a)$ and $f(b)$ equals $f(p)$ for some $p\in[a,b]$.
\end{theorem}
\begin{proof}
A separation of a convex class would restrict to one of $[s,t]$ with $s<t$ in different parts $A,B$, respectively.
Let $D$ consist of the upper bounds of $A$ in $[s,t]$.
Relative openness at $t$ gives an upper bound below $t$.
There can be no least member $d$ of $D$.
Indeed $d>s$ by openness at $s$.
If $d\in A$, openness gives a larger member of $A$.
If $d\in B$, an interval about $d$ in $B$ gives a smaller upper bound.

Write each part as the trace of a set of basic intervals, discarding intervals with empty trace.
Take the Right endpoints of the intervals for $A$ as a set $F$.
Each such endpoint lies in $[s,t]$ and is at most every member of $D$, by density.
Since $D$ has no least member, every element of $F$ lies strictly below all of $D$.
For the intervals for $B$ meeting $D$, take their Left endpoints as a set $H$.
Each belongs to $D$, since no member of $A$ can lie between that endpoint and an upper bound in the interval.
Thus $F<H$.
The number $F\mid H$ lies above $s$ and below $t$.
It exceeds every member of $A$, hence belongs to $D$ and therefore to $B$.
But it lies below every interval for $B$ meeting $D$, a contradiction.

A separation of the image would pull back by continuity to a separation of $[a,b]$.
If a strictly intermediate $u$ were omitted, the rays below and above $u$ would separate the image.
Endpoint values are attained directly.
\end{proof}

\begin{readerNote}
The discussion following the IVT in \cite{R-SS} concerns zeros at gaps.
A gap is outside the domain of a function on numbers.
If $l<G<r$ and $f(l),f(r)$ have opposite signs, continuity on $[l,r]$ gives a numerical zero inside that bracket.
If every bracket about $G$ contains such a pair, every bracket contains a zero.
To require brackets of arbitrarily small width one must also check \eqref{eq:gap-brackets}.
Even the identically zero function cannot supply such brackets at $\infty$.
\end{readerNote}

\subsection{Preliminary: Sign Sequences and Reductions}\label{prelimss}
The following results are a summary of Gonshor Chapter 5 \cite{Gonshor}, as well as some results of Ehrlich \& van den Dries \cite{Ehr01}, and Kuhlmann \& Matusinski \cite{2012arXiv1203.4538K}.
While each author has their own preferred notation for concatenation and representing the sign sequence, I have opted to use notation keeping in line with Kunen \cite{Kunen}, Jech \cite{Jech}, and other more set-theoretically inclined authors \cite{Anush}.

\begin{defn}
Following Gonshor, a surreal number \(a\) can be regarded as a function from some ordinal \(\alpha\) to a set of cardinality 2.
These functions are so that for two surreal numbers \(a,b\), we may \textbf{concatenate} them to form a third number, \(a\frown b\).
The concatenation operation respects standard results on ordinal length, i.e.
\[\iota(a\frown b)=\iota(a) \oplus \iota(b) \]
as can be verified by an induction argument on the lengths of numbers.
\end{defn}
Whenever necessary, we will use \(\oplus\) to indicate ordinal addition, and \(\otimes\) to indicate ordinal multiplication.
Otherwise, from context \(\alpha\beta\) and other string concatenations of Greek letters will indicate surreal multiplication.

\begin{nota}
Given a surreal number a, we will denote by (a) the sign sequence of \(a\), and write out the sign sequence as a sequence of ordered pairs \((\langle\alpha_\mu,\beta_\mu\rangle:\mu\in \phi a)\), where \(\phi a \in \ord\) denotes the number of pairs of signs in a.
Note, if \(\alpha_\mu=0\), then \(\mu=0\) or \(\mu\in Lim(\ord)\), and if \(\beta_\mu=0\), then \(\mu\) is the maximum element in \(\phi a\), i.e. the sequence terminates at \(\mu\).
\end{nota}
\begin{defn}
Given \(a\in \sur\), let \(a^+\) denote the total number of \(+\) appearing in the sign sequence of \(a\), so
\[a^+=\bigoplus\limits_{\mu}\alpha_\mu\] 
as an ordinal sum.\\

Given \(a\in \sur_{>0}\), define \(a^\flat\) to be the surreal number attained by omitting the first \(\oplus\) sign. \\

Given \(a\in \sur_{<0}\), define \(a^\sharp\) to be the surreal number attained by omitting the first \(\ominus\) sign.\\

Given a surreal number \(a=\sum\limits_{i\in \nu a}\omega^{a_i}r_i\) in normal form, we define the \textbf{reduced sequence} \((a_i^o| i\in \nu a)\) by omitting \(\ominus\) from the following sign sequences:
\begin{itemize}
\item given \(\gamma\in \ord\), if \(a_i(\gamma)=\ominus\) and there exists \(j<i\) such that \(a_j(\delta)=a_i(\delta)\) for all \(\delta\le \gamma\), then omit the \(\gamma^{\text{th}}\) \(\ominus\);
\item if \(i\) is a successor, \(a_{i-1}\frown \ominus\sqsubseteq a_i\) and if \(r_{i-1}\) is not a dyadic rational, then omit \(\ominus\) after \(a_{i-1}\) in \(a_i\).
\end{itemize}
\end{defn}

The following theorems provide a concise overview of the sign sequence lemma, as well as the sign sequence of generalized epsilon numbers, and the proofs found in \cite{Ehr01}.

\begin{theorem}\label{signsequencetheorem}
For $a=0$ we have $\phi a=0$ and the sign sequence of $\omega^a$ is the single pair $\langle 1,0\rangle$.
For $a\ne0$ write $(a)=(\langle\alpha_i,\beta_i\rangle)_{i<\phi a}$ and put $\gamma_i=\bigoplus_{j\le i}\alpha_j$.
Then, with ordinal arithmetic,
\[
 (\omega^a)=\frown_{i<\phi a}\langle A_i,\omega^{\gamma_i+1}\otimes\beta_i\rangle,
 \qquad A_i=\begin{cases}
 \omega^{\gamma_i}&i=0\text{ or }\alpha_i>0,\\
 0&\text{otherwise}.
 \end{cases}
\]
\end{theorem}
\begin{proof}
By Gonshor's individual sign rule \cite[Theorem~5.11(a), p.~80]{Gonshor}, begin with one plus.
Each input sign preceded by $p$ pluses contributes $\omega^{p+1}$ copies of itself.
This gives the assertion at zero.
For a nonempty plus run of length $\alpha_i$ preceded by $q$ pluses, the sum of the lengths is
$\bigoplus_{\xi<\alpha_i}\omega^{q+\xi+1}=\omega^{q+\alpha_i}=\omega^{\gamma_i}$,
by absorption at successors and continuity at limits.
The first such run absorbs the initial plus if $\alpha_0>0$.
If $\alpha_0=0$, the initial plus alone gives $A_0=1$.
Every later empty plus run contributes zero.
Throughout the following minus run the plus count stays at $\gamma_i$, giving the stated ordinal product.
\end{proof}

\begin{theorem}\label{signsequencereal}
Given a positive real \(r\) with sign sequence \((\langle \rho_i,\sigma_i\rangle)\), the sign sequence of \(\omega^ar\) is
\[(\omega^a)\frown\langle\omega^{a^+}\rho_0^\flat,\omega^{a^+}\sigma_0\rangle\frown(\langle\omega^{a^+}\rho_i,\omega^{a^+}\sigma_i\rangle: 0<i<\phi r)\]
with \(\omega^{a^+}\rho\) and \(\omega^{a^+}\sigma\) being the standard ordinal multiplication (with absorption).

If \(r\) is a negative real, we reverse the signs.
\end{theorem}

\begin{theorem}\label{signsequencereduced}
Given \(a=\sum\limits_{i\in\nu a} \omega^{a_i}r_i\),
\[(a)=\frown_{i\in\nu a}(\omega^{a_i^o}r_i)\]
\end{theorem}
\begin{corollary}\label{keycor} For all \(a\in \sur\), with Conway normal form \(\sum\limits_{i\in \nu a}\omega(a_i)r_i\), we have \[\iota(a)=\bigoplus\limits_{i\in \nu}\iota(\omega(a_i^o)r_i)\]
\end{corollary}
\begin{proof}
This follows directly from \(\iota(a\frown b)=\iota(a)\oplus \iota(b)\), and by induction on \(\nu a\).
\end{proof}
The following theorem is a combination of theorems 9.5 and 9.6 in \cite{Gonshor}
\begin{theorem}\label{signsequenceepsilon} We say that $a\in\sur$ is an (general) \textbf{epsilon number}\index{epsilon number} if $\omega^a=a$.
Further,
\begin{enumerate}
\item \(a=\frown_{\phi a}\langle\alpha_i,\beta_i\rangle\) is an epsilon number if and only if \(\alpha_0\ne 0\), all \(\alpha_\mu\ne 0\) are ordinary epsilon numbers such that \(\alpha_\mu> \sup\limits_{\lambda\in\mu}\alpha_\lambda\), and \(\beta_\mu\) is a multiple of \(\omega^{\alpha_\mu\omega}\) for all \(\alpha_\mu\ne 0\), and a multiple of \(\omega^{\gamma_\mu\omega}\) for $\gamma_\mu=\bigoplus\limits_{i\le \mu}\alpha_i$ whenever $\alpha_\mu=0$.
\item For $a=0$, the sign sequence of $\e(a)$ is the single pair $\langle\e_0,0\rangle$.
For $a\ne0$ and $\mu<\phi a$, put $\gamma_\mu(a)=\bigoplus_{\nu\le\mu}\alpha_\nu(a)$.
Then, with ordinal arithmetic,
\[
 \alpha_\mu(\e(a))=
 \begin{cases}
 \e_{\gamma_\mu(a)} & \mu=0\text{ or }\alpha_\mu(a)>0,\\
 0 & \text{otherwise},
 \end{cases}
 \qquad
 \beta_\mu(\e(a))=(\e_{\gamma_\mu(a)})^\omega\otimes\beta_\mu(a).
\]
See the proof of Corollary~\ref{veblensignsequence} at $\delta=1$.
\end{enumerate}
\end{theorem}
We give the fixed point test of Gonshor \cite[p.~133, Theorem~9.7]{Gonshor} in the pair notation above.
\begin{theorem}\label{fixpointsignsequence}
Let $f:\sur\to\sur$ and $g,h:\ord\to\ord$, with $g$ strictly increasing and continuous, its values powers of $\omega$, and $h$ everywhere positive.
Fix $a\in\sur$ and write $\alpha_\mu=\alpha_\mu(a)$, $\beta_\mu=\beta_\mu(a)$ and $\gamma_\mu=\bigoplus_{i\le\mu}\alpha_i$.
For each $\mu<\min\{\phi a,\phi(f(a))\}$ suppose that $\alpha_\mu(f(a))=g(\gamma_\mu)$ and $\beta_\mu(f(a))=h(\gamma_\mu)\otimes\beta_\mu$.
Then $f(a)=a$ if and only if $\phi(f(a))=\phi a$ and for every $\mu<\phi a$ there is an ordinal $\xi_\mu$ such that
\[g(\alpha_\mu)=\alpha_\mu,\qquad \sup_{i<\mu}\alpha_i<\alpha_\mu,\qquad \beta_\mu=h(\gamma_\mu)^\omega\otimes\xi_\mu.\]
All operations on block lengths here are ordinal operations.
\end{theorem}
\begin{proof}
At a fixed point the counts agree.
Since $g$ dominates the identity, $\alpha_\mu=g(\gamma_\mu)\ge\gamma_\mu\ge\alpha_\mu$.
Hence $\gamma_\mu=\alpha_\mu=g(\alpha_\mu)>0$.
The sum before $\mu$ is strictly below $\alpha_\mu$, for otherwise appending $\alpha_\mu$ would exceed it.
This sum bounds the supremum of the earlier lengths.
Conversely, under the first two conditions, induction gives $\gamma_\mu=\alpha_\mu$.
Indeed the preceding sum is zero initially, the last preceding length at a successor, and the supremum of earlier lengths at a limit.
In every case the additively indecomposable $\alpha_\mu$ absorbs it on the left.
Thus the plus lengths agree.
For $k=h(\gamma_\mu)$ the solutions of $k\otimes\beta=\beta$ are precisely $k^\omega\otimes\xi$.
This is clear for $k=1$.
For $k>1$, $k\otimes k^\omega=k^\omega$.
Write $\beta=(k^\omega\otimes\xi)\oplus\rho$ with $\rho<k^\omega$.
Canceling the common initial summand gives $k\otimes\rho=\rho$.
A positive such $\rho$ would dominate every $k^n$ for $n<\omega$ by induction, a contradiction.
Thus the third condition is exactly agreement of the minus lengths.
Equal counts and equal lengths determine the same word, including the empty word.
\end{proof}
We now derive the block lengths directly from the fixed point construction of Section~\ref{Veblen}.
\begin{corollary}\label{veblensignsequence}
Write $\Phi_\delta$ for Gonshor's surreal maps and $\varphi_\delta$ for the ordinal hierarchy, beginning with $\varphi_0(\xi)=\omega^\xi$.
All arithmetic on lengths and indices is ordinal arithmetic.
\begin{enumerate}
\item $\Phi_0(a)=\omega^a$.
\item $\Phi_1(a)=\e(a)$.
\item Let $\delta>1$.
For completeness, at $a=0$ the sign sequence of $\Phi_\delta(a)$ is the single pair $\langle\varphi_\delta(0),0\rangle$.
For $a\ne0$ put $\gamma_\mu=\bigoplus_{\nu\le\mu}\alpha_\nu(a)$ and $q_\mu=\varphi_\delta(\gamma_\mu)$.
Then
\[
 (\Phi_\delta(a))=\frown_{\mu<\phi a}
 \langle A_\mu,\ q_\mu^{\omega^\delta}\otimes\beta_\mu(a)\rangle,
 \qquad
 A_\mu=
 \begin{cases}
 q_\mu&\mu=0\text{ or }\alpha_\mu(a)>0,\\
 0&\text{otherwise}.
 \end{cases}
\]
\end{enumerate}
\end{corollary}
\begin{proof}
The first two identifications are the initial steps of Gonshor's construction.
We prove the last rule simultaneously for all positive levels.
We use the \hyperref[proof:gonshor-veblen]{ordinal agreement} proved in Section~\ref{Veblen}, which is independent of the present calculation.
In particular it gives the word at zero.

Write $p(x)$ for the ordinal count of plus signs in $x$.
We shall show that each $\Phi_\delta$ preserves unions of nonempty chains of proper prefixes and that appending a single sign to $x$ appends a constant run of that sign to $\Phi_\delta(x)$.
Its length, with $p=p(x)$, is
\[
 P_\delta(p)=\varphi_\delta(p+1)\quad\text{for plus},\qquad
 M_\delta(p)=
 \begin{cases}
 \omega^{p+1}&\delta=0,\\
 \varphi_\delta(p)^{\omega^\delta}&\delta>0
 \end{cases}
 \quad\text{for minus}.
\]
At level zero these assertions follow from the initial plus and the individual sign rule of Gonshor \cite[Theorem~5.11(a), p.~80]{Gonshor}.
Indeed each sign contributes $\omega^{p+1}$ copies of itself, where $p$ counts preceding pluses.
The partial concatenations exhaust the word at a limit.

Here are two consequences at any level $b$ where the assertions hold.
First, $p(\Phi_b(x))=\varphi_b(p(x))$.
At zero use ordinal agreement.
A minus does not change the count.
A plus contributes $\varphi_b(p+1)$, a power of $\omega$ which absorbs the smaller previous count on the left.
At limits take suprema and use normality.
Second, appending $t>0$ identical signs gives a run of length
\[
 \varphi_b(p+t)\quad\text{for plus},\qquad
 M_b(p)\otimes t\quad\text{for minus}.
\]
Indeed the successive plus contributions absorb their predecessors, whereas the minus multiplier stays constant.
Normality and continuity of ordinal multiplication in its right argument give the limit cases.

Fix $\delta>0$ and assume the assertions at each $b<\delta$.
By Gonshor's construction \cite[Theorems~9.4 and 9.4a]{Gonshor}, $\Phi_\delta$ is strictly increasing and maps onto the common fixed points of these earlier functions.
It preserves prefixes.
Indeed, if $x$ is a prefix of $y$, the canonical sides of $x$ bracket $y$.
In the cut for $\Phi_\delta(x)$ the corresponding sides bracket $\Phi_\delta(y)$ by monomial dominance and strict increase of the earlier compositions, which fix $\Phi_\delta(y)$.
Apply simplicity.
The map reflects prefixes as well.
For every proper prefix $u$ of $x$, comparison of $\Phi_\delta(u)$ with any extension of $\Phi_\delta(x)$ has the same direction as its comparison with $\Phi_\delta(x)$.
Strict increase and the canonical cut of $x$ now give reflection.

If $x$ is the union of such a chain, the union of their images is a prefix of $\Phi_\delta(x)$.
It is fixed by every earlier map by the induction hypothesis.
Its preimage is a prefix of $x$ extending the entire chain, hence equals $x$.
This proves preservation of the union, with no terminal run added.

We prove the single sign rule by induction on input length, maintaining $p(\Phi_\delta(x))=\varphi_\delta(p(x))$ by the count argument above.
Put $q=\varphi_\delta(p)$.
Since $\Phi_\delta(x)$ is fixed by every earlier map, a constant continuation of positive length $t$ is a common fixed point precisely when its length is unchanged by each earlier run rule.
The shortest such continuation of a given sign is the image of the corresponding child of $x$.
Indeed, its preimage extends $x$ on that side, so the image of the child is an initial segment of the continuation.
It too is a proper extension and a common fixed point.

For a plus the equations are $\varphi_b(q+t)=t$ for every $b<\delta$.
Since $\varphi_0$ dominates the identity, $q+t=t$ and $t>q$.
Thus $t$ is a common ordinal fixed point above $q$.
The first such point is $\varphi_\delta(p+1)$, which absorbs $q$ and solves the equations.

For a minus the equations are $M_b(q)\otimes t=t$ for all $b<\delta$.
Since $\omega^q=q$ and $\varphi_b(q)=q$, we have
\[
 q^{\omega^b}\le M_b(q)\le q^{\omega^b+1}.
\]
For $b=0$ the multiplier is $q\otimes\omega$ and for $b>0$ the lower bound is exact.
Since $\omega^b+1<\omega^\delta$, the upper bound gives $M_b(q)\otimes q^{\omega^\delta}=q^{\omega^\delta}$ by absorption of exponents.
Conversely, a positive solution dominates every finite power of $q^{\omega^b}$ by induction, hence dominates
\[
 (q^{\omega^b})^\omega=q^{\omega^{b+1}}.
\]
At a successor level use its predecessor for $b$.
At a limit level take the supremum over $b<\delta$.
In both cases the least solution is $q^{\omega^\delta}$.
This completes both inductions.

Finally group the sign contributions into the input pairs.
The initial $\varphi_\delta(0)$ pluses are absorbed by a nonempty first plus run and remain when the first sign is minus.
At a nonzero limit of pairs the previous images exhaust the image of the prefix.
An empty plus run there contributes nothing, while the following minuses still use the full cumulative count $\gamma_\mu$.
Every actual sign contributes a nonempty run of its own sign.
Thus the indicated boundaries exhaust the output and give precisely the stated pairs.
\end{proof}
Finally, the following results from Chapter 6 of \cite{Gonshor} and \cite{Ehr01}.\\
\begin{fact}\label{iotafacts}
Supposing that \(\iota(a)\le \iota(b)\le \iota(c)\):
\begin{enumerate}
\item \(\iota(a+b)\le \iota(a) + \iota(b)\);
\item \(\iota(ab)\le 3^{\iota(a) + \iota(b)}\);
\item \(|\iota(a^{-1})|\le \aleph_0|\iota(a)|\);
\item For \(a\in\sur\backslash \mathbb{D}\), then \(|\iota(\omega(a))|=|\iota(a)|\);
\item For $a\ne0$ and $r\in\R^\times$, $|\iota(\omega^a r)|=|\iota(\omega^a)|$ \cite[Lemma~6.2, p.~98]{Gonshor}.
\item If \(\omega(b)r\) is a term in the normal from of \(a\), then \(\iota(\omega(b))\le \iota(a)\);
\item For $a=\sum_{\alpha<\beta}\omega(a_\alpha)r_\alpha$ in normal form, $|\beta|\leq\max\{\aleph_0,|\sup_{\alpha<\beta}\iota(a_\alpha)|\}$, where we take the ordinal supremum before passing to its cardinality.
For finite support this is immediate.
\item For \(a=\sum\limits_{\alpha\in \beta}\omega(a_\alpha)r_\alpha\), then \(|\iota(a)|\le|\mbox{lub}_{\alpha\in \beta}\iota(a_\alpha),\omega|\);
\item For \(a=\sum\limits_{\alpha\in \beta}\omega(a_\alpha)r_\alpha\) and \(\mbox{lub}_{\alpha\in \beta}(|\beta|,|\iota(a_\alpha)|,\aleph_0)\le \kappa\), then \(|\iota(a)|\le \kappa\).
\item The set of surreals with lengths less than a fixed ordinal \(\epsilon\) number form a subfield of surreal numbers;
\item For \(a_1,\hdots,a_n\) arbitrary surreal numbers and \(r_1,\hdots, r_n\) rational numbers, then \(|\iota(\sum r_ia_i)|\le |\max \iota(a_i)|\aleph_0\).
\item In the proof of Gonshor's Theorem~6.4 suppose that $\alpha$ bounds the birthdays of the coefficients of the odd-degree polynomial and $\kappa=|\alpha|$ is infinite. The least epsilon number above $\alpha$ has cardinality $\kappa$ and bounds the birthdays of the exponents in the normal form of the constructed root \cite[pp.~102--103]{Gonshor}.
\item For every infinite cardinal $\kappa$, the surreals $a$ with $|\iota(a)|\le\kappa$ form a real closed field \cite[p.~103]{Gonshor}.
In particular, $|\iota(a)|\le\aleph_0$ is equivalent to $\iota(a)<\omega_1$, so all countable ordinal birthdays are included. For uncountable $\kappa$ the same holds with $|\iota(a)|<\kappa$.
Indeed each finite tuple in this strict cut belongs to the field for the weak bound $\lambda$, where $\lambda$ is the maximum of $\aleph_0$ and the birthday cardinalities of the tuple.
Since $\lambda<\kappa$, field operations, square roots of positive elements and roots of odd-degree polynomials can all be taken in such a field.
At $\kappa=\aleph_0$ the strict cut consists of the dyadic rationals and omits $1/3$.
\item For dyadic rationals \(a>0\), \(\iota(a)=\iota([a])+\iota(a-[a])\) where \([a]\) denotes the natural number part of \(a\);
\item For \(a,b\in \R\), \(\iota(ab)\le \iota(a)\iota(b)\);
\item Let \(x,y\in \sur\), and \(0<r\in \R\), then we have:
\begin{enumerate}
    \item 
 \((x+y)^{+} \le x^+ + y^+\);
\item $\iota(\omega^{x}r)=\iota(\omega^{x})\oplus \omega^{x^+}\otimes\iota(r^\flat)$
\item If \(r\) is a dyadic rational, then \(\iota(\omega^x r)=\iota(\omega^x)+\omega^{x^+}\iota(r^\flat)\);
\item if r is not a dyadic rational, then \(\iota(\omega^{x}r)=\iota(\omega^x)+\omega^{x^+}(\omega-m)\) where $m\in \omega$ is the coefficient of $\omega^{x^+}$ in the Cantor normal form of $\iota(\omega(x))$.
\end{enumerate}

\item For all surreal numbers x and y such that \(\iota(\omega^x\omega^y)\le \iota(\omega^x)\iota(\omega^y)\),
then for all \(r,s\in \R\), \[\iota((\omega^xr)(\omega^ys))\le
    \iota(\omega^xr)\iota(\omega^ys)\]
\item If \(a=\omega^xr\) and \(b=\omega^ys\), then \(\iota(ab)\le \iota(a)\iota(b)\).
\item For all \(a\), \(\iota(a)\le \iota(\omega^a)\le \omega^{\iota(a)}\);
\item For all \(a\), \(\nu a\le \iota a\);
\item For all \(\alpha\in \nu a\), \(\iota(\omega^{a_\alpha}r_\alpha)\le \iota(a)\);
\item If \(\xi\in \ord\) such that \(\iota(\omega^{a_\alpha}r_\alpha)\le \xi\) for all \(\alpha\in \nu (a)\), then \(\iota(a)\le \xi\nu(a)\).
\item For any surreal numbers a and b, \(\iota(ab)\le \omega\iota(a)^2\iota(b)^2\)
\end{enumerate}
\end{fact}
  Reductions were first introduced in \cite{Gonshor} as part of the proof the sign sequence theorem.\footnote{See Ch. 5 Section E of \cite{Gonshor} for further details.
  Specifically the sign sequence theorem is Theorem 5.12.}
  We summarize the content of the sign sequence theorem below with the following definition:
  \begin{defn}
  Given any surreal number $a\in \sur$ with Conway normal form $\sum\limits_{\nu a}\omega(a_i)r_i$, we define the \textbf{reduced sequence} of a, denoted by $(a_i^o)$, from the sequence of exponents $(a_i)$ as follows:
  \begin{enumerate}
      \item for every $x\in \ord$, if $a_i(x)=\ominus$ and there is $j<i$ such that for all $y\le x, a_j(y)=a_i(y)$, then we omit the $x^{th}$ $\ominus$ symbol from $a_i$ when forming $a_i^o$;
      \item if $i=j+1$ and $a_j\frown\ominus\sqsubseteq a_i$, and $r_j\in \R\backslash \D$, then we omit the $\ominus$ after $a_j$ when forming $a_i^o$.
  \end{enumerate}
\end{defn}
\begin{rem}
  In \cite{Gonshor}, the reduction of a surreal number is denoted by $a^o$.
  Throughout this dissertation, we will denote by $b^oa$ that $b$ has been reduced relative to a specific $a$.
  For Rule~I take the union of the common heads of $b$ with the earlier exponents and delete the minus signs of $b$ in that union.
  One earlier exponent suffices if its common head with $b$ is the whole union.
  For example, consider the descending sequence of all-minus words of lengths $1,2,\ldots$ followed by the all-minus word $b$ of length $\omega$.
  Every minus of $b$ is shared with some earlier exponent, although no one earlier exponent shares them all.
  Rule~II applies only with the immediate predecessor, when it exists and the coefficient and sign conditions above hold.
\end{rem}
   From this definition of reductions internal to a given sequence of descending surreal numbers, we  define a binary relation $\backpropto$ as follows:
 \begin{defn}Let $(a,r)$ and $(b,s)$ be elements of $(\sur\times\R^\times)\backslash(\ord\times \D)$.
 We say $(b,s)$ is \textbf{reduced relative to} $(a,r)$, and denote this\footnote{Throughout the dissertation we will use $(b,s)^o(a,r)$ and $b^oa$ to denote the surreal number formed by reduction, in contrast to the relation that one number is reduced relative to another number.} by $\reducedrel{(b,s)}{(a,r)}$, if $a > b$ 
 and either of the following conditions hold:
 \begin{enumerate}
     \item \[\exists x \in \ord\forall y\le x( b(x)=\ominus \land a(y)=b(y))\]
     \item \[((a\frown\ominus) \sqsubseteq b )\land r\in \R\backslash \D\]
 \end{enumerate}
 \end{defn}

\subsubsection{$\backpropto$ is a strict order relation}
  We immediately can see the following hold:
\begin{theorem} $\backpropto$ is irreflexive.
  \end{theorem}
  \begin{proof} For any $(a,r)\in \sur^\times\times\R^\times$, since $>$ is irreflexive, we have that $\backpropto$ must be irreflexive.
  \end{proof}
  \begin{theorem}
    $\backpropto$ is transitive.
  \end{theorem}
  \begin{proof} Suppose that $\reducedrel{(b,s)}{(a,r)}$ and $\reducedrel{(c,t)}{(b,s)}$.
  Then we have
  \begin{itemize}
      \item $a>b>c$;
      \item conditions 1 or 2 holding for $(a,b)$ and $(b,c)$.
  \end{itemize}
  We consider 4 cases now.\\
  If condition 1 holds for both pairs, then $\exists x_{ba},x_{cb}$ such that $\forall y_1\le x_{ba},y_2\le x_{cb}$, we have that $b(y_1)=a(y_1)$, $c(y_2)=b(y_2)$,  $b(x_{ba})=a(x_{ba})=\ominus$, and $b(x_{cb})=c(x_{cb})=\ominus$.
  But then for $x=\min \{x_{ba},x_{cb}\}$, we have that $a(x)=\ominus$, and for all $y\le x$, $c(x)=a(x)$.
  Thus $\reducedrel{(c,t)}{(a,r)}$. \\
  If condition 1 holds for the first pair, and condition two holds for the second pair, then because $b\sqsubsetneq c$, by condition 1 we have some $x\in \ord$ such that for all $y\le x$, $a(y)=b(y)=c(y)$ and $b(x)=c(x)=\ominus$, whence $\reducedrel{(c,t)}{(a,r)}.$\\
  If condition 2 holds for the first pair, and condition 1 holds for the second pair, we have that $a\frown\ominus\sqsubseteq b$ and $\exists x \forall y\le x(b(y)=c(y))$.
  In particular, either condition 1 holds for $(c,t)$ and $(a,r)$, or $a \frown \ominus \sqsubseteq c$ as well, since we can take $x$ to be the least such ordinal that $c(x)=\ominus$, and either $a(x)=\ominus$ by the conditions above, or $a$ is an ordinal and $x=\iota(a)$.
  Thus $\reducedrel{(c,t)}{(a,r)}$.\\
  Finally, if condition 2 holds for both pairs, then we have $a\frown\ominus \sqsubseteq b\frown \ominus \sqsubseteq c$, and $r,s\in \R\backslash \D$, whence $\reducedrel{(c,t)}{(a,r)}$.
  In particular, we find that condition 1 is satisfied for $(c,t)$ and $(b,s)$ by setting $x=\iota(a)$.\footnote{This should be revisited in the future, since condition 2 for triples $a>b>c$ can only be applied to successor pairs, and not $a$ and $c$.}  \\
  \end{proof}
Consequently, we have that:
  \begin{prop} $\backpropto$ is a strict order on $(\sur \times \R^\times)\backslash (\ord\times \D)$.
  \end{prop}
In fact, we can decompose $\backpropto$ into two disjoint order relations as follows:
\begin{theorem}
If $a\in \sur\backslash \ord$, then if $\reducedrel{(b,s)}{(a,r)}$ and condition 2 holds, then condition 1 must also hold.
\end{theorem}
\begin{proof}
If $a\in \sur\backslash \ord$, then $\beta_0(a)\ne 0$, and if condition 2 holds, we must have $a\frown\ominus \sqsubseteq b$, so in particular, we must have $a(\alpha_0(a))=b(\alpha_0(a))=\ominus$, so condition 1 should also hold.
\end{proof}
Hence, we can decompose $\backpropto:=\backpropto_1\coprod \backpropto_2$, where $\backpropto_1$ is the component where condition one holds, and which partially orders $((\sur\backslash \ord)\times \R^\times)\times((\sur\backslash \ord)\times \R^\times)$.
In particular, by the result above, we find that $\backpropto_1$ applies to $\sur\backslash \ord \times \R^\times$, and furthermore, since the satisfaction of condition 1 is independent of our choice of $r,s$, we can project $\backpropto_1$ down to a strict partial order on $\sur\backslash \ord$ without issue.\\
On the other hand, we find that $\backpropto_2$ must be defined solely on $(\sur\backslash \ord\times \R^\times)\times (\ord\times \R\backslash \D)$.
Consequently, maximal elements\footnote{Throughout this dissertation, we take an element to be maximal with respect to the ordinary linear ordering on the first component.} with respect to $\backpropto$ are those pairs that are the second component of $\backpropto_2$.
We clarify this with the following theorem.
\begin{theorem}\label{maxl}
Let $\mathfrak C$ be a nonempty chain of admissible pairs under $\backpropto$.
This includes an increasing chain $\langle(a_i,r_i)\mid i\in I\rangle$ with $a_i<a_j$ whenever $i<j$, where $I$ is a well-ordered set or a well-ordered proper Class in \textnormal{\cat{NBG}}.
The first coordinates have a least ordinal upper bound given by
\[
 \Omega_{\mathfrak C}=\alpha_0(a)\qquad\text{for any }(a,r)\in\mathfrak C.
\]
The chain attains this bound if and only if no admissible pair can be appended above all its members.
If attained, the pair over $\Omega_{\mathfrak C}$ is the unique greatest member.
Otherwise, for any $r_*\in\R\setminus\D$, we may append $(\Omega_{\mathfrak C},r_*)$ above the entire chain, even if the chain already has a greatest member.
For the empty chain the bound is $0$ and the same adjunction applies.
\end{theorem}
\begin{proof}
For pairs in $(\sur\times\R^\times)\setminus(\ord\times\D)$ we have
\[
 \reducedrel{(b,s)}{(a,r)}
 \quad\Longleftrightarrow\quad
 b<a\ \land\ \alpha_0(b)=\alpha_0(a).
\]
Indeed, agreement through a minus forces the initial runs of plus signs to coincide.
The same holds if $a\frown\ominus\sqsubseteq b$, including when $a$ is an ordinal.
Conversely, suppose $b<a$ and the common initial run has length $\Omega$.
If $a<\Omega$, both sequences have a minus at $\Omega$.
If $a=\Omega$, then $a\frown\ominus\sqsubseteq b$ and admissibility gives $r\in\R\setminus\D$.
These are the two conditions for reduction.

Fix any member $(a,r)$ of the nonempty chain.
Comparison with it gives the same initial run length $\alpha_0(a)$ for every member.
This ordinal majorizes all the first coordinates, and every smaller ordinal is strictly below $a$.
This proves leastness even for a proper Class chain.

Distinct members have distinct first coordinates.
Thus a member over $\Omega_{\mathfrak C}$ is the unique greatest member.
If the bound is absent, each first coordinate is strictly below $\Omega_{\mathfrak C}$, and the second condition allows us to append $(\Omega_{\mathfrak C},r_*)$.
For an indexed chain we may take the ordered sum of $I$ with a singleton.
In either case any further member above the pair over $\Omega_{\mathfrak C}$ would have first coordinate greater than its own least ordinal majorant.
The empty chain has least ordinal bound $0$ and admits $(0,r_*)$ as its first member.
\end{proof}
For example, $\{(1/2,1)\}$ has a greatest member.
After appending $(1,1/3)$ we cannot extend the chain further at its upper end.
It is still possible to insert $(3/4,1)$ between these two members, so the extended chain need not be maximal under inclusion.

We now find that $\backpropto$ can be used to partially order $\sur$ by the following theorem.
\begin{theorem}\label{iso}
Define an equivalence relation $E$ on $\sur\backslash\ord\times \R^\times\coprod \ord\times \R\backslash \D$ such that $(a,r)E(b,s)$ if and only if \[a=b \land (a\in \ord\rightarrow r,s\in \R\backslash\D).\]
Let $\mathfrak{M}:=(\sur\backslash\ord\times \R^\times\coprod \ord\times \R\backslash \D)/E$.
Then $\mathfrak{M}\cong \sur$ and $\mathfrak{M}$ inherits a partial order from $\backpropto$.
\end{theorem}
\begin{proof}
On admissible pairs, $E$ is equality of the first coordinates and hence is an equivalence relation.
The map $[(a,r)]_E\mapsto a$ is a bijection from $\mathfrak M$ to $\sur$ with inverse $a\mapsto[(a,1/3)]_E$, since $1/3$ is nonzero and nondyadic.
Consider $\backpropto_*$ the quotient of $\backpropto$ with respect to $E$.
We check that it is a strict partial order on $\mathfrak{M}$ as follows:
\begin{enumerate}
    \item[\underline{Irreflexivity}] $(a,r)\not\backpropto(a,r)\iff [(a,r)]_E\not\backpropto_*[(a,r)]_E$;
    \item[\underline{Anti-symmetry}] Suppose $(a,r)\backpropto(b,s)$.
    Then either $(a,r)\backpropto_1(b,s)$ or $(a,r)\backpropto_2(b,s)$.
    In either case, $a\ne b$, whence $[(b,s)]_E\not\backpropto_*[(a,r)]_E$.
    \item[\underline{Transitivity}] Suppose that $(a,r)\backpropto(b,s)$ and $(b,s)\backpropto(c,t)$.
    Then $[(a,r)]_E\backpropto_*[(c,t)]_E$ follows from $(a,r)\backpropto(c,t)$, as either $(a,r)\backpropto_1(c,t)$ or $(a,r)\backpropto_2(c,t)$.
    If $(a,r)\backpropto_1(c,t)$, then condition 1 holds, and it is immediate that $[(a,r)]_E\backpropto_*[(c,t)]_E$.
    If $(a,r)\backpropto_2(c,t)$, then $c\frown\ominus\sqsubseteq a$ and $t\in \R\backslash\D$, whence $[(a,r)]\backpropto_*[(c,t)]$ holds.
\end{enumerate}
Thus $\backpropto_*$ is a strict partial order on $\mathfrak{M}$, and in turn, we have induced a strict partial order on $\sur$, such that the maximal elements of the order are the ordinals by Theorem \ref{maxl}.
\end{proof}
The partial order that we have induced on $\sur$ is not well-behaved in the following sense:
\begin{theorem}\label{badorder}
Some chains ordered by $\backpropto_1$ form proper classes. 
\end{theorem}
\begin{proof}
Consider arbitrary $(a,r)\in \sur\backslash\ord\times \R^\times$.
Set $a_0=a$ and let $a_{i+1}:=(a_i)\frown\langle 1,1\rangle$, and for limit ordinals $\lambda$, let $a_\lambda=(a)\frown_{\lambda}\langle1,1\rangle$.
Let $\mathfrak{C}:=\langle (a_i,r)\mid i\in\ord\rangle.$
It is immediate that $\mathfrak{C}$ is a proper class, as it is the size of the ordinals.
\end{proof}
Theorem~\ref{maxl} applies also to the proper Class chains of Theorem~\ref{badorder}.
If $\mathfrak C$ already contains a pair over $\Omega_{\mathfrak C}$, retain that pair.
Otherwise append $(\Omega_{\mathfrak C},r_*)$ with $r_*\in\R\setminus\D$.
The projection of the resulting chain into $\sur$ has the unique greatest element $\Omega_{\mathfrak C}$, independently of the choice of $r_*$.
The tradeoff for uniqueness is that the reduction relationship ceases to have its original use: determining the sign sequence of a surreal number given its Conway normal form as we lose information about the coefficient of a monomial whose exponent is an ordinal number.
Nonetheless, even though arbitrary chains can be very badly behaved, being that chains of arbitrary cardinality exist, we can prove several results that control the structure of reduction (see Section \ref{addendum:passingtheorems} for additional details).

\subsection{Preliminary: Pseudo-absolute Values}\label{pav}
\begin{defn}
Let $\varsigma:S_1\to S_2$ be a map between two semi-rings.
We say $\varsigma$ is a \bf{pseudo-absolute value}\index{pseudo-absolute value} if the following holds:
\begin{enumerate}
    \item $\varsigma(x)=0\iff x=0$;
    \item $\varsigma(xy)\le \varsigma(x)\varsigma(y)$;
    \item $\varsigma(x+y)\le \varsigma(x)+\varsigma(y)$
\end{enumerate}
\end{defn}
Pseudo-absolute values are of vital importance in the general analysis of surreal structures.
It is an important open question that the length function, $\iota:\sur\to\ord$ is a pseudo-absolute value, as it is an open question whether $\iota(xy)\le\iota(x)\iota(y)$ for all $x,y\in\sur$.
This is the alleged product lemma found in \cite{vdDEhr00} and \cite{Gonshor}.
van den Dries and Ehrlich were able to prove a weaker inequality, $\iota(xy)\le \omega\iota(x)^2\iota(y)^2$ for their purposes, but we will provide a sharper result using several pseudo-absolute values.\\
While the status of the product lemma is an open question, the following theorem can be found in both \cite{Gonshor} and \cite{vdDEhr00}:
\begin{theorem}\label{iotathm} For all $a,b\in \sur$, $\iota(a+b)\le \iota(a)+\iota(b)$.
\end{theorem}
We now measure the complexity of addition by the number of sign pairs introduced in Section~\ref{prelimss}.
Unlike length, this count can violate the triangle inequality even on dyadic rationals.
For a surreal $x$, read its sign word in maximal blocks of pluses followed by maximal blocks of minuses.
Let $\phi(x)$ be the order type of these pairs, with $\phi(0)=0$.
Either at the start or at a limit of pairs, a minus can begin a pair with empty plus block.
A final plus block may have empty minus block.
Throughout the following theorem and proof $+_s$ is surreal addition (the natural sum on ordinals), and $+_o$ and $\cdot_o$ are ordinary ordinal addition and multiplication.
For an ordinal $\theta$ let $L(\theta)$ be the infinite part of its Cantor normal form, obtained by deleting the term of exponent zero if present.
Equivalently,
\[
 L(\theta)=\omega\cdot_o q
 \quad\text{where}\quad \theta=(\omega\cdot_o q)+_o n,\qquad n<\omega.
\]
Write $\widehat\phi(x)=L(\phi(x))$ and let $E(x)$ be the set of positive exponents in the Cantor normal form of $\phi(x)$.

\begin{theorem}\label{phithm}
For the sign-sequence pair count on $\sur$ the following hold.
\begin{enumerate}
\item For all $a,b\in\sur$, $\widehat\phi(a+_s b)\le\widehat\phi(a)+_s\widehat\phi(b)$.
\item Equivalently, for all $a,b\in\sur$, $\phi(a+_s b)<(\phi(a)+_s\phi(b))+_o\omega$.
\item The least ordinal $\xi$ satisfying $\phi(a+_s b)\le(\phi(a)+_s\phi(b))+_s\xi$ for every pair of surreals $a,b$ is $\omega$.
\item For every ordinal $\xi$ there are $a,b$ with $\phi(a)>\phi(b)$ and some $\alpha\in E(a)$, $\beta\in E(b)$ with $\alpha<\beta$, such that
\[
 \phi(a+_s b)>(\phi(a)+_o\phi(b))+_o\xi.
\]
\item If $\alpha\ge\beta$ for every $\alpha\in E(a)$ and $\beta\in E(b)$, then
\[
 \phi(a+_s b)<(\phi(a)+_o\phi(b))+_o\omega.
\]
\end{enumerate}
\end{theorem}
\begin{proof}
\textit{Finite remainders.}
In this proof write $\rho\sim\sigma$ when $L(\rho)=L(\sigma)$.
Natural addition adds corresponding Cantor coefficients, so $L(\rho+_s\sigma)=L(\rho)+_s L(\sigma)$.
The next multiple of $\omega$ strictly above $\sigma$ is $L(\sigma)+_o\omega=\sigma+_o\omega$.
Hence
\[
 L(\rho)\le L(\sigma)\quad\Longleftrightarrow\quad
 \rho<\sigma+_o\omega.
\]
This proves the equivalence of (1) and (2).

We shall use the following observation about ordinary ordinal sums.
If corresponding summands in two sums over the same ordinal are nonzero and equivalent under $\sim$, the sums are equivalent.
At a successor stage finite summands leave the infinite parts unchanged and infinite summands absorb the preceding finite tails.
At a nonzero limit the two sequences of partial sums have equal suprema.
Indeed, if the index is a limit $\lambda$ and $i<\lambda$, the two partial sums at $i$ differ by finitely many successor steps.
Both sequences increase strictly, and $i+_o m<\lambda$ for every finite $m$.
Thus each sequence is cofinal in the other.
In particular, replacing each point of a well-order by a nonempty finite interval preserves $L$ of its order type.

A run is a maximal nonempty convex interval of constant signs.
The order types of the runs and of the pairs agree under $\sim$, since a pair groups one or two runs.
The minus runs also give the same infinite part, since only a possible final plus-only pair is omitted.
This includes words beginning with a minus or starting a new pair with a minus at a limit.

\medskip
\noindent\textit{An auxiliary count for (1).}
Traverse the Conway normal form of $x$ in decreasing exponent order.
For each exponent $e$, list in increasing length its prefixes ending at the first minus of a minus run.
Record each distinct prefix only at its first occurrence in the traversal.
Then append a separate block tagged by $e$, of order type $1$ for a dyadic coefficient and $\omega$ otherwise.
Let $C(x)$ be the order type of this list, with $C(0)=0$.
The support and all lists used here are sets.

We claim $C(x)\sim\phi(x)$.
Use Gonshor's Theorem~5.11(a), the reduction rules and Theorem~5.12 \cite[pp.~80, 84--85]{Gonshor} (PDF pp.~89, 93--94).
In one exponent the minuses shared through their positions with earlier exponents form an initial segment of the minus occurrences.
Indeed, sharing through one minus implies sharing through every preceding minus.
Removing them leaves precisely the minus runs whose starts were newly recorded, with at most one additional partially retained run.
The exceptional reduction after a nondyadic coefficient deletes at most one further minus.
This last minus, when present, immediately follows the preceding exponent, so all earlier minuses were shared.
Thus the discrepancy is at the beginning of the retained list.
Deleting a single sign can remove just one singleton run and can join its two neighbors.
These finite changes preserve the infinite part of the run count.

Passing from the reduced exponent to the monomial prepends a plus and stretches each sign into a nonempty constant block.
Sign reversal preserves the runs.
The coefficient contributes finitely many further runs in the dyadic case, and $\omega$ in the nondyadic case, since a nondyadic real has length $\omega$ with both signs cofinal \cite[pp.~29, 33]{Gonshor} (PDF pp.~38, 42).
A merge at the join does not change this comparison.
Thus the run count of each term's contribution agrees under $\sim$ with the order type of its marks.
Both are nonzero.
Apply the observation about sums before joining runs across terms.

No run of the concatenation can meet infinitely many terms.
Otherwise it contains an $\omega$-sequence of consecutive whole monochromatic contributions, all with dyadic coefficients.
For two consecutive exponents $e>f$ in this sequence, unless $f$ is a proper prefix of $e$, the first downward departure of $f$ is a minus (possibly just beyond the end of $e$).
Every exponent extending that prefix of $f$ is below $e$, so the minus is new.
It survives both reductions and gives a contribution with both signs, a contradiction.
Thus successive exponents would have strictly decreasing ordinal lengths.
Each merged run therefore groups only finitely many constituent runs.
Applying the observation to this finite grouping proves $C(x)\sim\phi(x)$.

\medskip
\noindent\textit{Addition and cancellation.}
In Conway normal form we add coefficients at each common exponent and discard zero coefficients.
Order the union of the two supports by decreasing exponent.
The exponents extending a fixed prefix form a convex interval in this order, by lexicographic comparison.
Its prefix mark precedes all term blocks in that interval.
Nested prefix marks occur shorter first and incomparable ones follow the order of their disjoint intervals.
A term outside an interval precedes or follows the entire interval.
Consequently restricting to any subset of the support only deletes marks, even if the first occurrence of a prefix is lost.
Here we compare prefix marks and the positions of the term blocks before accounting for their sizes.

Assign each prefix mark of $a+_s b$ to an input containing it.
Assign each surviving term block to an input at that exponent with at least as many marks.
This is possible since a nondyadic coefficient sum requires a nondyadic summand.
The two resulting sublists embed respectively into the lists for $a,b$.
At each initial cut of the output list, take the natural sum of the two sublist lengths up to that cut.
This increases strictly as the cut moves to the right, since one length increases and neither decreases.
Including the final cut gives
\[
 C(a+_s b)\le C(a)+_s C(b).
\]
By monotonicity of $L$ and the comparison just proved,
\[
 \widehat\phi(a+_s b)=L(C(a+_s b))
 \le L(C(a))+_s L(C(b))
 =\widehat\phi(a)+_s\widehat\phi(b).
\]
This proves (1).

\medskip
\noindent\textit{Sharpness in (3).}
Part (2) suffices for the upper bound since ordinary addition is bounded by natural addition.
For $n\ge1$, let $a_n,b_n$ be the positive dyadics with binary fractions consisting respectively of $n$ copies of $011110$ and $001100$, followed by zeros.
The two six-bit integers are $30$ and $12$, whose sum $42$ has binary digits $101010$.
Thus there is no carry between blocks.
For a dyadic in $(0,1)$, discard the trailing binary zeros and the last $1$, translate the remaining $0,1$ to $-,+$ and prepend $+-$, by Gonshor's Theorem~4.2 \cite[p.~29]{Gonshor}.
Each input has $n$ remaining runs of ones, while the sum has the alternating sign word $(+-)^{3n}$.
Thus the counts are $n+1,n+1,3n$.
Given $k<\omega$, choosing $n=k+3$ excludes a uniform correction of $k$.
The output count is unbounded in the finite ordinals even when both input counts equal one.
For $n\ge 1$, take the ordinal with terms $\omega^{2n-1},\omega^{2n-3},\ldots,\omega$ and the negative of the ordinal with terms $\omega^{2n-2},\ldots,1$ (even exponents).
Their sum has $2n$ alternating constant runs, since the exponents are ordinals and the coefficients alternate between $1$ and $-1$.
Its pair count is $n$.

\medskip
\noindent\textit{Absorption in (4) and (5).}
Given an ordinal $\xi$, put $\delta=\xi+_o1$, $\lambda=\omega^\delta$ and $\kappa=\omega^{\delta+_o1}$.
Since $\xi\le\omega^\xi<\omega^{\xi+_o1}$, we have $\xi<\lambda<\kappa$.
Take exponents $u>v>w$ with sign words
\[
 (+++-)\frown(+-)^\kappa,\qquad
 (++-)\frown(+-)^\kappa,\qquad
 (+-)\frown(+-)^\lambda,
\]
where powers of words denote ordinal repetition.
Let $a=\omega^u+_s\omega^w$ and $b=\omega^v$.
The words disagree before sharing any minus, so there is no reduction.
Stretching the signs preserves the alternating runs, and the finite prefixes are absorbed by the limit repetitions.
The successive contributions concatenate in decreasing exponent order.
Hence
\[
 \phi(a)=\kappa+_o\lambda>\kappa=\phi(b),\qquad
 \phi(a+_s b)=(\kappa+_o\kappa)+_o\lambda.
\]
Here $\delta\in E(a)$ and $\delta+_o1\in E(b)$.
Since $\lambda+_o\kappa=\kappa$, the ordinary sum of the two input counts loses $\lambda$.
In particular,
\[
 (\phi(a)+_o\phi(b))+_o\xi
 =(\kappa+_o\kappa)+_o\xi
 <(\kappa+_o\kappa)+_o\lambda=\phi(a+_s b),
\]
which proves (4).

Under the hypothesis of (5), no positive-exponent term of the first count is absorbed.
Terms of equal exponent combine by adding their finite coefficients.
Thus $L(\phi(a)+_o\phi(b))=L(\phi(a)+_s\phi(b))$, also when either positive support is empty.
Now apply (1) and the opening equivalence.
\end{proof}

\medskip
\noindent\textbf{Why (4) and (5) are compatible.}
The order of the two counts compares their leading terms first.
Part (5) compares even the smallest positive exponent of the first count with the largest of the second, when both exist.
For example, with $\xi=\omega$ the construction gives $\phi(a)=\omega^{\omega+_o2}+_o\omega^{\omega+_o1}$ and $\phi(b)=\omega^{\omega+_o2}$.
The ordinary sum absorbs the entire $\omega^{\omega+_o1}$ term, while the interleaved support places this term last.
The same argument works for every $\xi>\omega$.
In particular, ordering the inputs by $\phi$ alone cannot replace the hypothesis of (5).

We now turn to the support in Conway normal form.
Write $S(x)$ for the set of exponents with nonzero coefficient, $c_x(e)$ for the coefficient at $e$ (zero off the support), and $\nu(x)=\operatorname{ot}(S(x),>)$.
We keep the notation of Theorem~\ref{phithm}.
Thus $+_s,\cdot_s$ restrict to natural sum and product on ordinals, whereas $+_o,\cdot_o$ denote ordinary ordinal arithmetic.
We use juxtaposition for surreal multiplication.

\medskip
\noindent\textbf{Lemma A (merged supports).}
If $X,Y$ are reverse well-ordered sets of surreals of respective decreasing order types $\alpha,\beta$, then $X\cup Y$ has decreasing order type at most $\alpha+_s\beta$.
\begin{proof}
Every nonempty subset of the union has a greatest element, obtained by taking the larger of the available maxima in $X$ and $Y$.
Assign each point to one set containing it.
At each initial cut take the natural sum of the order types of the two assigned suborders before the cut.
As in the proof of Theorem~\ref{phithm}, this sum increases strictly with the cut.
Its final value is at most $\alpha+_s\beta$, proving the assertion.
\end{proof}

\medskip
\noindent\textbf{Lemma B (sumsets).}
With the same hypotheses, the set $X+_sY=\{u+_s v:u\in X,\ v\in Y\}$ is reverse well-ordered of decreasing order type at most $\alpha\cdot_s\beta$.
Each sum has only finitely many representations.
\begin{proof}
Index $X,Y$ in decreasing order.
An infinite sequence of representations of the same sum with strictly increasing first indices would have strictly decreasing second indices.
This proves finiteness, since each first index determines the second uniquely.

Choose one pair of indices for each distinct sum.
In decreasing order of the sums, an earlier pair $(i,j)$ and a later pair $(k,l)$ satisfy $i<k$ or $j<l$.
An infinite strictly increasing sequence of sums would give, on passing twice to infinite subsequences, nondecreasing indices in both coordinates, a contradiction.
Here every sequence of ordinals has an infinite nondecreasing subsequence, obtained by successively taking the minimum of the remaining tail.
This proves reverse well-ordering.

We bound the length of any well-ordered list of pairs satisfying the displayed order condition by induction on $\alpha$ and then on $\beta$.
Empty factors are immediate.
If $\alpha$ is not a single power of $\omega$, split off one copy of its leading Cantor monomial.
The two successive intervals have smaller order types $\alpha_0,\alpha_1$ with $\alpha_0+_o\alpha_1=\alpha_0+_s\alpha_1=\alpha$.
Split the list by these intervals in its first coordinate.
By induction, Lemma~A applied to the positions (in their list order), and distributivity of natural multiplication, the bound is
\[
 (\alpha_0\cdot_s\beta)+_s(\alpha_1\cdot_s\beta)
 =\alpha\cdot_s\beta.
\]
The same argument applies to the second coordinate.

Suppose both factors are powers of $\omega$.
Before a pair $(p,q)$ every pair has first index below $p$ or second index below $q$.
The preceding segment therefore has order type at most $(p\cdot_s\beta)+_s(\alpha\cdot_s q)$, by induction and the same merge argument.
This is strictly below $\alpha\cdot_s\beta$.
Indeed, writing $\alpha=\omega^\rho$ and $\beta=\omega^\sigma$, all Cantor exponents in the bound are below $\rho+_s\sigma$.
No pair can therefore occupy position $\alpha\cdot_s\beta$.
\end{proof}

\medskip
\noindent\textbf{Lemma C (support arithmetic).}
In Conway normal form
\[
\begin{aligned}
 c_{a+_s b}(e)&=c_a(e)+c_b(e),\\
 c_{ab}(e)&=\sum_{\substack{u\in S(a),\,v\in S(b)\\u+_s v=e}}
                   c_a(u)c_b(v).
\end{aligned}
\]
In particular $S(a+_s b)\subseteq S(a)\cup S(b)$ and $S(ab)\subseteq S(a)+_sS(b)$.
\begin{proof}
These are the coefficient rules for addition and multiplication of Conway normal forms.
In the product, $\omega^u\omega^v =\omega^{u+_s v}$, and Lemma~B ensures that the products at a given exponent form a finite sum.
Cancellation can only remove exponents from the indicated sets.

For a direct explanation of the support inclusion from simplicity, write $m=\omega^e$ for an active monomial of $ab$.
The truncation $z$ retaining only terms above $m$ is shorter than $ab$, and $|ab-z|$ is bounded by a finite multiple of $m$.
The recursive product cut gives shorter $a',b'$ with
\[
 |a-a'|\,|b-b'|\le |ab-z|.
\]
Indeed, on the side containing $z$, take the simplest point of the closed interval between $z$ and $ab$.
It differs from $ab$ and is covered by an option on that side.
Otherwise simplicity would make $ab$ at least as simple as that point.
Use the canonical input cuts and subtract the option from $ab$ to obtain the inequality.

Some active monomial of $a$ is bounded by a finite multiple of $|a-a'|$.
Otherwise truncating $a$ above the Archimedean class of this difference would leave $a$ unchanged, although $a'$ belongs to the same truncation class and is shorter.
Likewise for $b$.
Write $p,q$ for the two monomials so obtained.
Then $pq\le m$ since monomials are the simplest positive representatives of their Archimedean classes.
Equality supplies the desired pair.
If $pq<m$, truncate $a,b$ strictly above $p,q$, obtaining $a_0,b_0$.
The product $(a-a_0)(b-b_0)$ is infinitesimal relative to $m$.
Thus the coefficient at $e$ survives in at least one of $a_0b,ab_0,a_0b_0$.
Induction on the natural sum of the input lengths finishes the inclusion, since truncation only removes terms.
\end{proof}

\begin{theorem}\label{nuthm}
For all $a,b\in\sur$, $\nu(a+_s b)\le\nu(a)+_s\nu(b)$.
\end{theorem}
\begin{proof}
Apply Lemma~A to the support inclusion of Lemma~C.
\end{proof}

\begin{rem}
Disjointness alone does not give equality.
Take $a=1$ and $b=\sum_{1\le n<\omega}\omega^{-n}$.
Then $\nu(a+_s b)=\omega<1+_s\omega=\omega+_o1$.
Conversely, take
\[
 a=\sum_{n<\omega}\omega^{-n},\qquad
 b=1+\sum_{n<\omega}\omega^{-(\omega+_o n)}.
\]
Exponent zero occurs in both supports, yet the merged support consists of two consecutive blocks of type $\omega$, giving $\nu(a+_s b)=\omega\cdot_o2=\nu(a)+_s\nu(b)$.
\end{rem}

\begin{theorem}\label{nupav}
The support order type $\nu:\sur\to\ord$ is a pseudo-absolute value.
In particular $\nu(ab)\le\nu(a)\cdot_s\nu(b)$.
\end{theorem}
\begin{proof}
Only zero has empty support.
Lemmas~B and~C give the product inequality, and Theorem~\ref{nuthm} gives the addition inequality.
The support estimate also occurs in the proof of \cite[Corollary~4.3, p.~181]{vdDEhr00} (PDF p.~9), with the natural arithmetic convention of p.~175 (PDF p.~3).
\end{proof}

The pair count $\phi$ fails to be a pseudo-absolute value.
For example, $a=9/4$ and $b=9/8$ each have one pair, whereas $ab=81/32$ has two.
The next theorem measures how far the product can depart from the proposed multiplicative estimate.

\begin{theorem}\label{thm:pair-product}
Put $A=\widehat\phi(a)$ and $B=\widehat\phi(b)$ for $a,b\in\sur$.
\begin{enumerate}
\item If $\phi(a),\phi(b)<\omega$, then $\phi(ab)<\omega$.
\item $\displaystyle\sup\{\phi(ab):a,b\in\sur,\ \phi(a)=\phi(b)=1\}=\omega$.
\item For each positive integer $n$ there are $a,b$ with $\phi(a)=\omega$, $\phi(b)=1$ and $\phi(ab)=\widehat\phi(ab)=\omega\cdot_o n$.
\item For all $a,b$,
\[
 \phi(ab)<
 \big((A+_s B)+_o\omega\big)\cdot_o
 \big((A+_o\omega)\cdot_s(B+_o\omega)\big).
\]
\item For every infinite cardinal $\kappa$, if $|\phi(a)|,|\phi(b)|\le\kappa$, then $|\phi(ab)|\le\kappa$.
\end{enumerate}
\end{theorem}
\begin{proof}
By Theorem~\ref{phithm} the auxiliary list for $x$ has order type $C(x)$ satisfying $L(C(x))=\widehat\phi(x)$.
Its first coefficient mark at each exponent witnesses $\nu(x)\le C(x)$.
For $u\in S(x)$, each prefix ending at the start of a minus run of $u$ occurs in the list, possibly at an earlier term.
These marks occur in increasing order of prefix length, since every exponent sharing a longer prefix shares all the shorter ones.
Only a final plus-only pair can lack such a mark.
Thus
\[
 \phi(u)\le C(x)+_o1,\qquad
 \widehat\phi(u)\le\widehat\phi(x).
\]

\medskip
\noindent\textit{Finite closure and sharpness.}
It follows that $\phi(x)$ is finite precisely when the support is finite, every coefficient is dyadic and every exponent has finite pair count.
Indeed, a nondyadic coefficient contributes $\omega$ marks, and conversely the three conditions give a finite list.
For finite input counts, Lemma~C gives a finite product support and dyadic product coefficients.
Each product exponent is a sum of two exponents of finite pair count, so has finite pair count by Theorem~\ref{phithm}(2).
This proves (1).

For $n\ge1$ put
\[
 a_n=\frac{4^n-1}{3},\qquad b_n=2^{1-2n},\qquad
 a_nb_n=\sum_{j=1}^{n}2^{-(2j-1)}.
\]
The positive integer $a_n$ and the inverse power of two $b_n$ each have one pair.
The product has alternating binary digits starting and ending with $1$.
By the dyadic rule used in Theorem~\ref{phithm}, its sign word is $(+-)^n$.
Together with (1) this gives (2).

\medskip
\noindent\textit{An infinite obstruction.}
Let $r$ have sign word $(+-)^\omega$ and put
\[
 a=\omega^r,\qquad b_n=\sum_{j<n}\omega^j,\qquad
 ab_n=\sum_{j<n}\omega^{j+_s r},
\]
where the terms are read in decreasing exponent order.
Here $0<r<1$ and $b_n$ is a positive ordinal for $n>0$.
Adding a natural number $j$ to $r$ prepends $j$ plus signs.
Indeed, the two bounding integers become $j$ and $j+1$, and each successive dyadic bisection is translated by $j$.
The infinite path selects the translated real.
Thus distinct exponents first turn to a minus at distinct finite positions and share no minus prefix.
No coefficient calls for the exceptional reduction.
By the sign expansion used in Theorem~\ref{phithm}, each term starts with a plus block and contributes $\omega$ alternating pairs, with both signs cofinal and no final run.
Concatenation therefore gives exactly $\omega\cdot_o n$ pairs.
The single term $a$ has $\omega$ pairs, proving (3).
The same reasoning works for $r=1/3$, since its sign word also starts with $+-$ and both signs occur cofinally.
In particular, for any finite $m$, taking $n=m+1$ defeats even the proposed strict bound
\[
 \phi(ab)<\big(m\cdot_s\phi(a)\cdot_s\phi(b)\big)+_o\omega.
\]

\medskip
\noindent\textit{The ordinal estimate.}
Put $D=(A+_s B)+_o\omega$ and $\alpha=(A+_o\omega)\cdot_s(B+_o\omega)$.
Since $\nu(a)\le C(a)<A+_o\omega$, and likewise for $b$, Theorem~\ref{nupav} yields $\nu(ab)<\alpha$.
For any $e=u+_s v$ in the product support, take $u\in S(a)$ and $v\in S(b)$ as in Lemma~C.
Then
\[
 \widehat\phi(e)\le\widehat\phi(u)+_s\widehat\phi(v)
 \le A+_s B
\]
by Theorem~\ref{phithm}(1).
The newly recorded minus prefixes at $e$ have order type at most $\phi(e)$, and the coefficient contributes at most $\omega$ marks.
Thus that term contributes at most $\phi(e)+_o\omega=\widehat\phi(e)+_o\omega\le D$.
In decreasing support order this gives $C(ab)\le D\cdot_o\nu(ab)$.
Consequently
\[
\begin{aligned}
 \phi(ab)&<C(ab)+_o\omega\\
 &\le D\cdot_o\big(\nu(ab)+_o1\big)
 \le D\cdot_o \alpha.
\end{aligned}
\]
This proves (4).
We do not assert optimality of this bound.

\medskip
\noindent\textit{Cardinal preservation.}
Suppose $|\phi(a)|,|\phi(b)|\le\kappa$ with $\kappa$ infinite.
Then $|\nu(a)|,|\nu(b)|\le\kappa$ by the bounds above.
By Lemma~C the product support has cardinality at most $\kappa\cdot\kappa=\kappa$.
Also $|D|\le\kappa$.
Indeed the initial ordinal of the successor cardinal is additively indecomposable, hence a power of $\omega$ and closed under natural sums of smaller ordinals.
Now apply the preceding bound through $D\cdot_o(\nu(ab)+_o1)$ to obtain (5).
\end{proof}

Both $\nu(a)$ and $\phi(a)$ are at most $\iota(a)$.
The support order type is a pseudo-absolute value, whereas the pair count can grow arbitrarily large on products of two inputs of one pair each.
Even a single pair permits arbitrarily large length, as the positive ordinals show.
For the subtrees considered in Section~\ref{surdpav}, we will use the leading monomial of the length.

\subsection{Preliminary: Real-algebraic Geometry}\label{rag}
Before stating the positivestellensatz, we recall several definitions from real algebraic geometry:
\begin{defn}
With $R$ an ordered field, $K$ a real closed field containing $R$ as an ordered subfield, and $\bar{x}$ an n-tuple of indeterminates, for a given subset $X\subset K^n$, the \emph{ideal}\index{ideal} \[\mathcal{I}(X)=\{p\in R[\bar{x}]\mid \forall \bar{x}\in X.p(\bar{x})=0 \}\] consists of the polynomials in the polynomial ring that vanish on $X$.
If given a set of polynomials $G\subset R[\bar{x}]$, the ideal generated by $G$ is denoted by $\langle G\rangle$.\\
Let $\mathcal{A}(X)$ denote the semiring of polynomials in $R[x]$ that are nonnegative on $X$.
For a given subset $S\subset R[\bar{x}]$, let \[\mathcal{V}(S)=\{\bar{x}\in K^n\mid \forall p\in S. p(\bar{x})=0\}.\]
Further, let \[\mathcal{W}(S):=\{\bar{x}\in K^n\mid \forall p \in S. p(\bar{x})\ge 0\}.\]
A subset $W\subseteq K^n$ is \emph{basic closed semialgebraic over $R$}%
\index{semialgebraic set!basic closed} if $W=\mathcal W(S)$ for some finite $S\subseteq R[\bar x]$.
A set is \emph{semialgebraic over $R$}%
\index{semialgebraic set} if it is a finite Boolean combination of polynomial sign conditions $p(\bar x)<0$, $p(\bar x)=0$ or $p(\bar x)>0$ with $p\in R[\bar x]$.
By quantifier elimination for real closed fields, coordinate projections of semialgebraic sets over $R$ are semialgebraic over $R$.\\
For any subset $C$ of a ring containing $R$, let $S(C)$ be the semiring generated by the positive elements of $R $ and the square elements of $C$.\\
For a commutative ring $C$ and an ideal $I\subset C$, and a subsemiring $A\subset C$ containing all squares in $C$, the {\bf A-radical of I}\index{A-radical,radical} is the subset of $C$ such that \[\mathcal{Q}_A(I)=\{c\mid c^{2m}+a\in I, \mbox{ for some} m>0,a\in A\}.\]
An ideal I is an \emph{A-radical ideal} if it is its own A-radical.\footnote{One can consult Lemma 1 from \cite{Stengle1974} to see proof that every $\mathcal{Q}_A(I)$ is an A-radical ideal.}\\
A set $P\subset R[\bar{x}]$ is a {\bf cone}\index{cone} if
\begin{enumerate}
    \item $f_1,f_2\in P$ implies that $f_1+f_2\in P$; 
    \item $f_1,f_2\in P$ implies that $f_1f_2\in P$;
    \item $f\in R[\bar{x}]$ implies that $f^2\in P$.
\end{enumerate}
P is a {\bf proper cone} if $-1\notin P$.
For a given set $S\subset R^n$, the corresponding cone
\[\mathcal{C}(S):=\{f\in R[\bar{x}]\mid f(\bar{x})\ge 0 \forall x\in S\}\]
We say $f\in R[\bar{x}]$ is a {\bf sum-of-squares}\index{sum-of-squares} if $f(x)=\sum\limits_{i=1}^m[s_i(x)]^2$ for polynomials $s_1,\hdots, s_m$.
We denote the cone of sum-of-squares polynomials with coefficients in $R$ by $\Sigma_R$.\\
Given $F=\{f_1,\hdots, f_m\}\subset R[\bar{x}]$, we define the {\bf monoid of F}\index{monoid} by $\cat{mon}(F)$ as the set of all finite products of polynomials $f_i\in F$ together with 1.\\
The smallest cone containing $F$ is given by
\[\mathcal{C}(F)=\{\sum\limits_{i=0}^ns_ig_i\mid s_i\in \Sigma_R, g_i\in \cat{mon}(F)\}\]
Finally, an ideal $I\subset R[\bar{x}]$ is {\bf real} over $R$ if for every $\sum\limits_{i=1}^n f_i^2p_i\in I$ with $f_i\in R[\bar{x}]$ and $p_i\in R^2\backslash\{0\}$, $f_1,\hdots, f_n\in I$.
\end{defn}
Next, we recall the Krivine-Stengle \emph{Positivstellensatz} and the weak form of the Positivstellensatz\cite{Krivine1964,Stengle1974}
\begin{theorem}\label{positivstellensatz}
\begin{enumerate}
    \item
Let $R$ be an ordered integral domain, $k=\operatorname{Frac}(R)$ with the induced order, and $K$ its ordered real closure.
For finite $F,G\subseteq R[\bar x]$ put
\[
 W=\mathcal W(F)\cap\mathcal V(G)\subseteq K^n.
\]
Regard the input polynomials as elements of $k[\bar x]$.
In this ring let $S$ be the semiring generated by $k_{>0}$, all polynomial squares and $F$.
Put $I=\langle G\rangle$ and $P(F,G)=S+I$.
For $p\in R[\bar x]$ we have
\begin{itemize}
\item $p\ge0$ on $W$ if and only if there exist $q_1,q_2\in P(F,G)$ and an integer $s\ge1$ such that $q_1p=p^{2s}+q_2$.
\item $p>0$ on $W$ if and only if there exist $q_1,q_2\in P(F,G)$ such that $q_1p=1+q_2$.
\end{itemize}

\begin{proof}
Adjoin $-p$ to the inequalities, so the new locus is $Y=\{\bar x\in W:p(\bar x)\le0\}$.
The enlarged semiring is
\[
 S[-p]=\{A-pB:A,B\in S\},
\]
since $p^2\in S$ and we can collect even and odd powers of $-p$.
By Stengle's semialgebraic Nullstellensatz \cite[Definitions~3 and~5 and Theorem~1, pp.~88--89]{Stengle1974}, a polynomial $h\in k[\bar x]$ vanishes on $Y$ exactly when
\[
 u=h^{2s}+A-pB\in I
 \quad\text{for some integer }s\ge1\text{ and }A,B\in S.
\]
For nonnegativity of $p$ on $W$ we require $p$ to vanish on $Y$.
For strict positivity we require $Y=\varnothing$, equivalently that $1$ vanish on $Y$.
Take $h=p$ and $h=1$, respectively.
In both cases $Bp=h^{2s}+(A-u)$, so $q_1=B$ and $q_2=A-u$ belong to $P(F,G)$ and give the required certificate.

Conversely, every member of $P(F,G)$ is nonnegative on $W$.
At a point where $p<0$, either identity would have a nonpositive left side and a strictly positive right side.
The second identity also excludes $p=0$.
\end{proof}
\item \textup{(Weak Positivstellensatz)} Let $K$ be a real closed field and $F,G,H$ finite subsets of $K[\bar x]$.
Put $D=\prod_{h\in H}h$.
Let $X$ consist of the tuples $\bar x\in K^n$ satisfying
\[
 \left(\bigwedge_{f\in F} f(\bar x)\ge 0\right)
 \land\left(\bigwedge_{g\in G} g(\bar x)=0\right)
 \land\left(\bigwedge_{h\in H} h(\bar x)\ne 0\right).
\]
An empty conjunction is true and an empty product is $1$.
Then $X=\varnothing$ if and only if there are $c\in\mathcal C(F)$, $u\in\langle G\rangle$ and an integer $m\ge 1$ such that
\[
 c+u+D^{2m}=0.
\]
Indeed, emptiness means that $D$ vanishes on $\mathcal W(F)\cap\mathcal V(G)$.
Since every positive element of $K$ is a square, Stengle's criterion \cite[Definitions~3 and~5 and Theorem~1, pp.~88--89]{Stengle1974} expresses this as $D^{2m}+c\in\langle G\rangle$ for such $m,c$.
\end{enumerate}
\end{theorem}
In one variable we can obtain a polynomial sum of squares directly from factorization over a real closed field.
\begin{corollary}\label{cor:univariate-squares}
Let $R$ be a linearly ordered commutative ring and $p\in R[x]$.
If $p\in\Sigma_R$, then $p(a)\ge 0$ for every $a\in R$.
If $R$ is a real closed field, then
\[
 (\forall a\in R)\ p(a)\ge 0
 \ \Longleftrightarrow\ p\in\Sigma_R
 \ \Longleftrightarrow\ (\exists u,v\in R[x])\ p=u^2+v^2.
\]
\end{corollary}
\begin{proof}
Evaluation preserves sums and products, and each square is nonnegative.
It remains to find two squares when $R$ is real closed and $p$ is nonnegative on $R$.
For $p=0$ take $u=v=0$.
Otherwise factor $p$ over $R(\sqrt{-1})$, which is algebraically closed \cite[Theorem~3.3.5, p.~94]{Mar01}.
Conjugate nonreal roots pair to give strictly positive factors $(x-a)^2+b^2$ with $a,b\in R$ and $b\ne0$.
Pair equal real roots as far as possible, so that
\[
 p=cq\prod_{r\in S}(x-r),
\]
where $c\ne0$ is the leading coefficient, $S$ is the finite set of real roots of odd multiplicity, and $q$ is the product of the quadratic factors and the paired linear factors.
Empty products are $1$.

To the right of all real roots every factor after $c$ is positive, so $c>0$.
If $S$ is nonempty, choose a point below $\max S$ and above every strictly smaller real root of $p$.
The order is dense and has no endpoints, so such a point exists even if there is no smaller root.
There $q>0$ and exactly one unpaired factor is negative, a contradiction.
Thus $S=\varnothing$.
Since $c$ is a square in $R$, each factor of $cq$ is a sum of two squares, allowing a zero summand.
The identity
\[
 (a^2+b^2)(c^2+d^2)=(ac-bd)^2+(ad+bc)^2
\]
completes the proof.
\end{proof}

We also have the following two Lemmas and Corollary of the Real nullstellensatz courtesy of Dickmann \cite{Dickmann}:
\begin{lem}\label{vicky48}
  If $I$ is a proper ideal of $R[\bar{x}],$  then $I$ is real over $R$ if and only if $I$ is a radical ideal and the intersection of finitely many prime ideals that are real over $R$.
\end{lem}
\begin{lem}\label{vicky49}
For any subset $X\subset R^n$, $\mathcal{I}(X)$ is real over $K=R^{rcf}$.
\end{lem}
\begin{corollary}\label{vicky50}
For $k$ a real closed field and $I\subseteq k[\bar{x}]$, then $I=\mathcal{I}(\mathcal{V}(I))$ if and only if $I$ is real over $k$.
\end{corollary}
Dickmann's proof of Corollary \ref{vicky50} is notable because it makes use of model completeness in the forward direction.
Moreover, because multiplicative inverses are genetic functions, our analysis can extend beyond polynomial terms defining genetic functions to genetic functions defined by rational functions (the exponential function is the most notable example).
However, because our principal interest is whether all rational function terms appearing in the Left option are non-positive, it will always suffice to consider the sign value of the polynomial terms in the rational expression of the options.
Before beginning the general survey from polynomial to rational functions, we recall some definitions and the proof of Hilbert's 17th problem, which is one of many notable examples of model completeness being satisfied by substructures of the surreal numbers.
\begin{defn}
Let $k$ be a real closed field and write $f\in k(\bar x)$ in lowest terms as $p/q$, where $p,q\in k[\bar x]$ and $q\ne0$. We call $f$ \textbf{positive semi-definite}\index{positive semi-definite} if $f(\bar a)\ge0$ for every $\bar a\in k^n$ with $q(\bar a)\ne0$.
\end{defn}
\begin{theorem}\label{Hilbert17}\index{Hilbert's 17th problem}
If $k$ is a real closed field and $f\in k(\bar{x})$ is a positive semi-definite rational function, then $f$ is the sum of squares of rational functions over $k$.
\end{theorem}
\begin{proof}
Suppose toward a contradiction that $f=p/q$ is not a sum of squares in $L=k(\bar x)$.
The field $L$ is formally real, since we can order it by adjoining the indeterminates successively, each positive and larger than every element of the preceding field.
By the Artin--Schreier theorem applied to $-f$, there is an ordering of $L$ in which $f<0$ \cite[Theorem~3.3.3, p.~94]{Mar01}.
This ordering restricts to the unique ordering of $k$.
Let $K$ be the real closure of $L$ with respect to this ordering.

The tuple of indeterminates $\bar x$ witnesses
\[
 K\models\exists\bar v\,
 \bigl(q(\bar v)\ne0\ \land\ p(\bar v)q(\bar v)<0\bigr),
\]
since $q(\bar x)\ne0$ and $p(\bar x)q(\bar x)=f(\bar x)q(\bar x)^2<0$.
By model completeness of real closed fields, $k\preccurlyeq K$ \cite[Corollary~3.3.16, p.~97]{Mar01}.
Thus the same formula, with coefficients in $k$, has a witness $\bar a\in k^n$.
Then $f(\bar a)=p(\bar a)q(\bar a)/q(\bar a)^2<0$, a contradiction.
\end{proof}

\subsection{Preliminary: Model Theory with Classes}\label{prelim:mtwithclasses}

When we call a model universal we must specify both the models that it receives and the maps by which it receives them.
For homogeneity we must also say which maps are to be extended.
We first give Marker's conventions for sets.
We then compare them with Ehrlich's conventions for sets and for proper Classes.

\medskip
\noindent\textbf{Set models.}
Work in \cat{ZFC}.
For a set structure $\model M$ with universe $M$, satisfaction is defined by recursion on formulas.
A map $f:A\to N$, where $A\subseteq M$, is \emph{partial elementary} from $\model M$ to $\model N$ if for every formula and every finite tuple $\bar a$ from $A$,
\[
 \model M\models\phi(\bar a)
 \quad\Longleftrightarrow\quad
 \model N\models\phi(f\bar a).
\]
This includes sentences.
An elementary embedding has domain $M$.
We write $\model M\preccurlyeq\model N$ when the inclusion is elementary.
Write $S_n^{\model M}(A)$ for the complete $n$-types over $A$ consistent with the theory of $\model M$ with the elements of $A$ named.
Equivalently these are the types of $n$-tuples in elementary extensions of $\model M$, by compactness.

\begin{defn}[Marker]
Let $T$ be a complete theory with infinite models in a countable language $\lang$, let $\model M\models T$, and let $\kappa$ be an infinite cardinal.
\begin{enumerate}
\item $\model M$ is \textbf{$\kappa$-universal} if every $\model N\models T$ of size $<\kappa$ admits an elementary embedding into $\model M$.
\item $\model M$ is \textbf{$\kappa$-homogeneous} if every partial elementary self-map $f:A\to M$ with $|A|<\kappa$ extends, for each $a\in M$, to a partial elementary map on $A\cup\{a\}$.
\item $\model M$ is \textbf{$\kappa$-saturated} if for every $A\subseteq M$ of size $<\kappa$ and every positive finite $n$, each $p\in S_n^{\model M}(A)$ is realized in $\model M$.
\end{enumerate}
Without an index, homogeneous and saturated use $\kappa=|M|$, whereas universal uses $\kappa=|M|^+$.
\end{defn}
See \cite[Definitions~4.2.12, 4.3.1 and~4.3.16, pp.~133, 138, 143]{Mar01}.

\begin{theorem}\label{homgunivequivsat}
Under these hypotheses the following are equivalent.
\begin{enumerate}
\item $\model M$ is $\kappa$-saturated.
\item $\model M$ is $\kappa$-homogeneous and $\kappa^+$-universal.
\end{enumerate}
For $\kappa\ge\aleph_1$ they are also equivalent to
\begin{enumerate}
\item[3.]
$\model M$ is $\kappa$-homogeneous and $\kappa$-universal.
\end{enumerate}
\end{theorem}

\begin{proof}
We follow \cite[Propositions~4.3.2--3, Lemma~4.3.17 and Theorem~4.3.18, pp.~138, 143--144]{Mar01}.
Assume (1).
Given a partial elementary map $f:A\to M$ from $\model N\models T$ with $|A|<\kappa$ and $b\in N$, transport the type of $b$ to $f[A]$.
Its formulas are
\[
 \phi(x,f\bar a)\qquad
 (\bar a\text{ from }A,\ \model N\models\phi(b,\bar a)).
\]
Every finite conjunction has a witness in $\model M$ by elementarity of $f$ applied to its existential closure in $x$.
Saturation gives a simultaneous witness, hence an extension at $b$.
Taking $\model N=\model M$ proves homogeneity.
For $|N|\le\kappa$ enumerate $N$ in order type $|N|$.
The empty map is partial elementary by completeness of $T$.
Extend at each step and take unions at limits.
Every formula involves only finitely many parameters, and every extension step has fewer than $\kappa$ predecessors, even for singular $\kappa$.
This gives (2), which implies (3).

Conversely, take $p\in S_n^{\model M}(A)$ with $|A|<\kappa$.
Realize it by $\bar b$ in an elementary extension.
By downward L\"owenheim--Skolem take an elementary submodel $\model N$ of that extension containing $A$ and $\bar b$ with
\[
 |N|\le\max(\aleph_0,|A|)\le\kappa .
\]
The bound is strictly below $\kappa$ when $\kappa$ is uncountable.
Thus (2), or in that case (3), gives an elementary embedding $j:\model N\to\model M$.
Both structures agree over $A$, so $j(a)\mapsto a$ on $j[A]$ is partial elementary in $\model M$.
Extend it one coordinate at a time over $j\bar b$ by homogeneity.
The resulting image realizes $p$ over the original $A$.
\end{proof}

For $(\N,<)$ every partial elementary self-map fixes its domain, since each number is defined by its finite number of predecessors.
Yet the singleton isomorphism $0\mapsto1$ cannot extend to an automorphism.
Also (3) holds at $\aleph_0$ since the theory has no finite models.
The requirements that $x$ have at least $n$ predecessors, one for each $n<\omega$, are finitely satisfiable and extend to an omitted complete type over the empty set.

\medskip
\noindent\textbf{Ehrlich's conventions for sets.}
For a theory $T$, Ehrlich's $\kappa$-universality tests \emph{embeddings} of all models of $T$ of size $\le\kappa$.
His $\kappa$-homogeneity extends to automorphisms the isomorphisms between substructures of size $<\kappa$ that themselves model $T$ \cite[p.~39]{Ehrlich1989}.
His saturation test uses one variable.
Realizing complete one-types suffices for finite tuples.
Realize the type of the first $n-1$ coordinates, then substitute this tuple in the last coordinate's requirements.
Each finite collection is consistent by the existential formula in the first $n-1$ coordinates.
Only finitely many parameters have been added.

If $T$ is model complete, embeddings between its models are elementary.
Thus Ehrlich's $\kappa$-universality then agrees with Marker's $\kappa^+$-universality.
Isomorphisms between submodels of $T$ inside $\model M$ are now partial elementary in $\model M$.
For arbitrary substructures, quantifier elimination would suffice for this last step, since isomorphisms preserve quantifier-free formulas.

When $\kappa=|M|$, Marker's homogeneity extends any partial elementary self-map of size $<\kappa$ to an automorphism.
Enumerate $M$ in order type $\kappa$ and alternately extend the map and its inverse to include the next element in domain and range.
At stage $\alpha<\kappa$ at most two elements per earlier stage have been added to the original domain.
The union is an elementary bijection \cite[Proposition~4.2.13, pp.~133--134]{Mar01}.
Thus for model-complete $T$ this yields Ehrlich's homogeneity at $|M|$.

In fact, under the hypotheses of Theorem~\ref{homgunivequivsat}, if $T$ is also model complete and $|M|=\kappa>\aleph_0$, then
\[
 \model M\text{ is saturated}
 \quad\Longleftrightarrow\quad
 \model M\text{ is homogeneous universal in Ehrlich's sense}.
\]
For the reverse implication put $A$ from the proof above inside $\model B\preccurlyeq\model M$ of size $<\kappa$.
Take $\model N$ there to contain $B$ and $\bar b$, still of size $<\kappa$.
Embed $\model N$ into $\model M$ by $j$.
Ehrlich's homogeneity extends $j(b)\mapsto b$ on $j[B]$ to an automorphism because both substructures model $T$.
It carries $j\bar b$ to a realization of $p$.
This use of a small submodel would fail at $\aleph_0$.

\medskip
\noindent\textbf{Proper Classes.}
We now work in Ehrlich's \cat{NBG} with Global Choice and a set-sized language.
Here $\ord$ denotes the size of a proper Class in his terminology.
It lies beyond all set cardinals.
Code the domain and the interpretations by a single Class of tagged tuples, with a separate tag for the domain and a tag for each relation or function graph.
This permits a set of symbols even when their interpretations are proper Classes.

We need only specified fragments of satisfaction \cite[pp.~39--41]{Ehrlich1989}.
Write the structure $\mathfrak A$ on $A$ as the union of an increasing chain of set substructures $(\mathfrak A_\beta)_{\beta\in\ord}$, given by a single Class relation.
One may close successive initial sets of a global enumeration under the finitary operations.
Quantifier-free truth agrees at every stage containing the parameters.
In particular, for quantifier-free $\psi$,
\[
 \mathfrak A\models\forall\bar x\,\exists\bar y\,\psi
 \quad\Longleftrightarrow\quad
 \forall\bar a\in A^{|\bar x|}\ \exists\beta\in\ord\
 \bigl(\bar a\in A_\beta^{|\bar x|}\ \land\
 \mathfrak A_\beta\models\exists\bar y\,\psi(\bar a,\bar y)\bigr).
\]
Indeed a tuple and its witnesses occur together at some stage, and a witness there persists.
For a model-complete theory one can use existential equivalents modulo the theory, also after naming a set of parameters.
This supplies the type test below.
We assume no general truth predicate for arbitrary Class structures \cite[p.~174]{vdDEhr00}.

For a $\forall\exists$ theory $T$, a Class model is \emph{absolutely homogeneous universal} if all set and Class models of $T$ embed in it and every isomorphism between its \emph{set submodels} of $T$ extends to an automorphism.
For a model-complete theory, \emph{absolute saturation} requires realization of every consistent one-type over each set of parameters, with consistency taken in the theory of the named structure.
A J\'onsson theory here is a $\forall\exists$ theory with an infinite model, joint embedding and amalgamation for set models.

\begin{theorem}[Ehrlich]\label{ehrlichmain}
In this setting, up to isomorphism,
\begin{enumerate}
\item every J\'onsson theory has a unique absolutely homogeneous universal model,
\item every complete model-complete theory with an infinite model has a unique absolutely saturated model.
\end{enumerate}
\end{theorem}
These are Theorems~1 and~2 of \cite[p.~41]{Ehrlich1989}.
For the first assertion, Corollary~1 on p.~42 gives an equivalent test for a Class model of $T$.
Every extension $\model B\subseteq\model C$ of set models of $T$, with $\model B$ already a substructure of the proposed model, must embed there fixing $B$ pointwise.

For the second assertion, Ehrlich's Corollary~2 on p.~43 makes the connection with Theorem~\ref{homgunivequivsat} explicit.
Absolute saturation is equivalent to elementary universality for all models of $T$ together with either of the following conditions.
\begin{enumerate}
\item Every isomorphism between set submodels of $T$ extends to an automorphism.
\item For set-indexed tuples $\bar a,\bar b$ of the same type and any $c$, some $d$ makes $(\bar a,c)$ and $(\bar b,d)$ have the same type.
\end{enumerate}
In the second condition equality of types means agreement on all formulas in finitely many coordinates.
Enumerating the domain of a partial elementary map and its image in corresponding order recovers exactly the one-point condition.
Under the hypotheses of Theorem~\ref{ehrlichmain}(2) all embeddings between models of $T$ are elementary.
Hence for this same $T$ the absolutely homogeneous universal model and the absolutely saturated model coincide up to isomorphism \cite[Corollary~2 and Section~2, p.~43]{Ehrlich1989}.

For example, $\sur$ is absolutely saturated as a real closed ordered field and absolutely homogeneous universal for ordered fields \cite[pp.~43--44]{Ehrlich1989}.
In the latter assertion the set subfields need not be real closed.
An order-preserving embedding of an ordered field into a real closed field extends uniquely to its ordered real closure.
Thus an isomorphism of two set ordered subfields extends first to their relative real closures and then to an automorphism by the real closed case.
This explains the change of theory.
With additional genetic symbols, extension must respect every new interpretation.
For the two theories considered below see Theorem~\ref{thm:historical-universal}.
Even for the natural inclusion of two invariant trees, elementary agreement requires the witness test of Proposition~\ref{prop:witness-criterion}.
\pagebreak

\section{Properties of Genetic Functions}\label{Properties of Genetic Functions}

\subsection{Genetic Functions}\label{geneticdefinable}
\begin{readerNote}
For numbers, identical options give identical presentations.
Mutual cofinality on the Left and mutual coinitiality on the Right give the same two side closures and hence the same class of realizations.
Even when these classes differ, their simplest members may agree, as in $0\mid1=\frac14\mid\frac34$.

Uniformity requires the same simplest output for every admitted presentation of a given input.
The actual options still matter for recursion and for estimates obtained from the presentation.
Theorem~\ref{counterexamplerss} illustrates what can go wrong.

For a birthday tree $\sur(\alpha)$, Proposition~\ref{prop:cut-tree-test} asks whether any separator has birthday below $\alpha$.
If so, the simplest separator belongs to that tree.
This gives the test used for preservation by a genetic operation.
Reflection of witnesses for general formulas requires the additional bounds discussed in Section~\ref{addendum:witness-complexity}.
\end{readerNote}
\begin{defn}
We say that a representation of games of the form $\game{L}{R}$ is given by \textbf{genetic formula}, with the phrasing inspired by the fact that each game has a \emph{birthday}.
The formulas $L$ and $R$ define the Left and Right options for a game, and modulo the notion of equality above, the game defined by $L$ and $R$ are the unique such game.
Below are several genetic formulas defining \textbf{compounds}\index{compound} of games, with description and notation borrowed from \cite{ONAG} or otherwise from \cite{CGT}:
\begin{enumerate}
    \item \textbf{Disjunctive}\index{disjunctive game} move in exactly one component, \[G+H\equiv \game{G^L+H,G+H^L}{G^R+H,G+H^R}\]
    \item \textbf{Conjunctive}\index{conjunctive game} Move in all components at once, where play ends whenever one component terminates
    \[G\land H\equiv \game{G^L\land H^L}{G^R\land H^R}\]
    \item \textbf{Selective}\index{selective game} Move in any number of components, but at least one component
    \[G\lor H \equiv \game{G^L\lor H,G\lor H^L,G^L\lor H^L}{G^R\lor H,G\lor H^R,G^R\lor H^R}\]
    \item \textbf{Diminished disjunctive} Move in exactly one component with play ending immediately whenever any one component terminates
    \[G\boxplus H\equiv \left\{\begin{matrix}0 & G\equiv 0 \mbox{ or } H \equiv 0\\ \game{G^L\boxplus H, G\boxplus H^L}{G^R\boxplus H,G\boxplus H^R}& o.w.\end{matrix}\right.\]
    \item \textbf{Continued conjunctive} Move in all non-terminal components with play ending only when all components terminate
    \[G\medtriangledown H \equiv \left\{\begin{matrix} G+H& G \equiv 0 \mbox{ or } H\equiv 0\\
    \game{G^L\medtriangledown H^L}{G^R\medtriangledown H^R}\end{matrix}\right.\]
    \item \textbf{Shortened selective} Move in either component or both.
    Play ends as soon as either component has no moves \cite[Figure~4.9, p.~41]{CGT}.
    In that case $G\medtriangleup H\equiv 0$.
    Otherwise
    \[
    \begin{aligned}
     L&=\{G^L\medtriangleup H,G\medtriangleup H^L,G^L\medtriangleup H^L\},\\
     R&=\{G^R\medtriangleup H,G\medtriangleup H^R,G^R\medtriangleup H^R\},\\
     G\medtriangleup H&\equiv\game{L}{R}.
    \end{aligned}
    \]
    \item \textbf{Ordinal} Move in $G$ or $H$, but any move on $G$ annihilates $H$
    \[G:H \equiv \game{G^L, G:H^L}{G^R, G:H^R}\]
    \item \textbf{Side} Move in $G$ or $H $, with Left's moves on $H$ annihilating $G$, and Right's moves on $G$ annihilating $H$
    \[G \diamond H \equiv \game{G^L\diamond H,H^L}{G^R,G\diamond H^R}\]
    \item \textbf{Sequential} Move in $G$ unless $G$ has terminated, in which case move in H.
    \[G\to H \equiv \left\{\begin{matrix}H & G\equiv 0\\ \game{G^L\to H}{G^R\to H} & o.w. \end{matrix}\right.\]
\end{enumerate}
We can also construct more sophisticated compounds, such as the \textbf{Conway product}\index{Conway product}, \[GH\equiv \left\{G^LH+GH^L-G^LH^L,G^RH+GH^R-G^RH^R\}\right|\]\[\{G^LH+GH^R-G^LH^R,GH^L+G^RH-G^RH^L\}.\]
\end{defn}
\begin{rem}
One principle motivation to study when genetic functions are defined, when they become fuzzy, and when they become undefined, stems from the ubiquity of genetic functions whose term construction depends on the Conway product.
Notably, the Conway product fails to satisfy the uniformity property when taken over arbitrary partizan games, while it does satisfy the uniformity property when restricted to the Class of surreal numbers.
This is because there are partizan games $G_1,G_2,$ and $H$ such that $G_1=G_2$ but $G_1H\ne G_2H$ under the definition of $=$ modulo disjunctive sums.
Equal game values may have different presentations.
However, $G_1=G_2$ means that both $G_1\ge G_2$ and $G_2\ge G_1$ hold, whereas technical confusion means that neither comparison holds.
The relevant issue is whether the product preserves equality when an input presentation is replaced by an equal-valued one.
For example, put $A\equiv\{1\mid\}$, $B\equiv\{0,1\mid\}$ and $*\equiv\{0\mid0\}$.
Then $A=B=2$, but direct recursion gives
\[
 A*=\{*\mid*\}=0,\qquad B*=\{0,*\mid0,*\}\ne0.
\]
In the first product the second player wins; in the second product the first player wins by moving to $0$.
This establishes the claimed failure of uniformity on arbitrary game presentations.

Restricting both inputs to surreal numbers supplies a linearly ordered domain on which multiplication respects equality, including equality between different number presentations.
Furthermore, the Conway product satisfies the ordinary axioms for commutative ring multiplication with respect to the defined equivalence relation $=$ used in the literature of combinatorial game theory (that is, if $x,y,z$ are surreal numbers such that $x=y$, then $xz=yz$), and satisfies the linear order relation.
Specifically, because each number $a\in \sur$ is the unique such number of minimal length that $L_a<a<R_a$, and for all $a,b,c,d\in \sur$ such that $a>b$ and $c>d$, we have $ac-bc>ad-bd$, from which we may prove the uniformity property for multiplication when restricting to the surreal numbers (see Theorem 3.4 of \cite{Gonshor} for details).
Thus, we have that the Conway product is a genetic function from $\sur\to\sur$, but this will not extend to a genetic function in $\cat{PG}\to\cat{PG}$.\\
For this reason, we first will provide a definition for genetic functions for the Class of partizan games, before examining the definition of genetic functions given by \cite{R-SS}.
The principle restriction introduced by \cite{R-SS} is the order property.
Separation gives a number on each set cut.
We must also check that the value is independent of the presentation.
Restriction to a tree requires closure under the interpreted operations.
\end{rem}
In order to prove that the standard field operations and various genetic functions that arise in constructing the surreal numbers (such as the $\omega$ function, or $\exp$) are well defined, and possess the properties we claim they do, it is necessary to clarify the notions of cofinal and coinitial representative sets of Left and Right options respectively.
\begin{defn}
Let $(L,R)$ and $(L',R')$ be pairs of sets of partizan game values.
We extend Gonshor's convention for numbers \cite[pp.~9--10]{Gonshor} using the game order \cite[Theorem~II.1.20]{CGT}.
We say that $(L',R')$ is \textbf{cofinal in} $(L,R)$ if both conditions hold\[\begin{aligned} &(\forall l\in L)(\exists l'\in L')\quad l\le l' &&\text{($L'$ cofinal in $L$)},\\ &(\forall r\in R)(\exists r'\in R')\quad r'\le r &&\text{($R'$ coinitial in $R$)}.\end{aligned}\]The sets need not be nested.
For a chosen presentation $x=\game{L_x}{R_x}$ we apply this comparison to its option sets.\\
In particular, every surreal number $a\in \sur$ has a canonical representation where $L_a=\{x\in \sur\colon x<_s a \land x<a\}$ and $R_a=\{x\in \sur\colon x<_s a\land a<x\}$.
\end{defn}
We condense the cofinality theorems of Gonshor \cite{Gonshor} (see Theorems 2.6-2.9) in the following result:
\begin{theorem}\label{cofinalthms}
Suppose $a\in\sur$ with sets $F_1,F_2,G_1,G_2$ of surreal numbers.
\begin{enumerate}
    \item Suppose $a=\game{F_1}{G_1}$.
    If $F_2<a<G_2$, and $(F_2,G_2)$ is cofinal in\footnote{Any ordered pair of sets $(F_2,G_2)$ of surreal numbers will be cofinal in another pair $(F_1,G_1)$ provided $F_2$ is cofinal in $F_1$ and $G_2$ is coinitial in $G_1$.}
    $(F_1,G_1)$, then $a=\game{F_2}{G_2}$.
    \item Suppose that $(F_1,G_1)$ and $(F_2,G_2)$ are mutually cofinal.
    Then $F_1|G_1=F_2|G_2$.
    \item Suppose $F_1=\{b\in \sur\colon b<a \land b<_s a\}$ and $G_1=\{b\in \sur\colon b>a\land b<_sa\}$.
    Then $a=F_1|G_1$.
    (In fact, these are the canonical representations of $a$, and without loss of generality, we denote these by $L_a,R_a$.)
    \item(Inverse Cofinality) Let $a=L_a|R_a=F|G$.
    Then $(F,G)$ is cofinal in $(L_a,R_a)$.
\end{enumerate}
\end{theorem}
We use the scalar results in each coordinate of a surreal tuple.
\begin{defn}
A set representation of $\bar a\in\sur^n$ is a family of pairs $(F_i,G_i)_{1\le i\le n}$ of sets with $a_i=\game{F_i}{G_i}$.
Two families represent the same tuple when their coordinate values agree.
In the canonical representation each pair consists of the Left and Right initial-segment options of $a_i$.
A second family $(F'_i,G'_i)_i$ is cofinal in the first if for each $i$ every element of $F_i$ is at most some element of $F'_i$ and every element of $G_i$ is at least some element of $G'_i$.
\end{defn}
\begin{prop}\label{gamecompounds}
An ordered tuple of games by itself specifies no rule for play.
\end{prop}
\begin{proof}
On the same pair $(1,-1)$ the ordinary selective rule gives $\game{-1}{1}=0$, since neither player can move in both components.
Shortened selective play instead gives $\game{0}{0}$, since either move terminates a component.
Thus the tuple leaves the rule undetermined.
The original comparison with the Cartesian product did not establish any assertion about the coding of pairs as games.
See also Proposition~\ref{prop:selective-sum}.
\end{proof}
Both products $\prod_i F_i$ and $\prod_i G_i$ are empty for the canonical presentations of $(0,1)$ and $(0,0)$.
They cannot distinguish these tuples.
We therefore retain the indexed pairs throughout.

\begin{theorem}\label{generalcofcoi}
\begin{enumerate}
 \item Suppose $(F_i,G_i)_i$ represents $\bar a$ and $(F'_i,G'_i)_i$ is cofinal in it.
 If $F'_i<a_i<G'_i$ for each $i$, the second family also represents $\bar a$.
 \item Mutually cofinal families of set cuts represent the same tuple.
 \item Each representation of $\bar a$ is cofinal in its canonical representation.
\end{enumerate}
\end{theorem}
\begin{proof}
In (1), any separator of the new pair at coordinate $i$ separates the old pair.
Since $a_i$ still separates the new pair, it is still the simplest separator.
In (2) the sets of separators agree at each coordinate.
For (3), if a canonical Left option had no dominating Left option in the given representation, it would itself separate that pair and be simpler than $a_i$.
The Right argument is dual.
These are the scalar cofinality and inverse cofinality arguments of Gonshor \cite[Theorems~2.6--2.9, pp.~10--12]{Gonshor}.
The choices in different coordinates need not be realized by one element of a prescribed set of correlated tuples.
\end{proof}
\begin{defn}
Suppose $f:\cat{PG}\to\cat{PG}$ is a recursively defined function in terms of the set of Left and Right options of a game $a$.
We denote this by saying that $f^L$ is a {\bf Left option} drawn from the set $L_f(u,v)$, where $u$ and $v$ indicate indeterminates for the Left and Right options defining an argument.
We similarly define \textbf{Right options} $f^R$.
For $L_f(L_a,R_a)$ take the union of the values of the Left terms, assigning each written term exactly its occurring option slots.
An empty list has one assignment and a required empty side permits none.
Similarly for $R_f(L_a,R_a)$, as well as for other sets $G,H$ that are cofinal and coinitial in $L_a$ and $R_a$ respectively.\\
We say that such a recursively defined function has the \textbf{uniformity property}\index{uniformity property} if for every $a\in\dom{f}$ and every comparison $a=\game{L_a}{R_a}=\game{G}{H}$ with $(G,H)$ cofinal in $(L_a,R_a)$, the pair\[\bigl(L_f(G,H),R_f(G,H)\bigr)\quad\text{is cofinal in}\quad\bigl(L_f(L_a,R_a),R_f(L_a,R_a)\bigr)\]and the two output presentations have the same game value.
Whenever $f$ is a recursively defined function with the uniformity property, we say that $f$ is a {\bf genetic function}\index{genetic function}.
\end{defn}
\begin{rem}
This convention for games compares selected option families.
For numbers we use uniformity of the value, as distinguished in Theorem~\ref{equivuniformity}.
Recall from Theorem~\ref{cofinalthms}(1) that if $a=\game{F}{G}$, $F'<a<G'$ and $(F',G')$ is cofinal in $(F,G)$, then $\game{F'}{G'}=a$.
Every separator of the new pair separates the old pair, and $a$ remains the simplest separator.
In particular, let $a=\game{L_a}{R_a}=\game{G}{H}$ and $f(a)=\game{L_f(L_a,R_a)}{R_f(L_a,R_a)}$.
If $L_f(G,H)$ is cofinal in $L_f(L_a,R_a)$ and $R_f(G,H)$ is coinitial in $R_f(L_a,R_a)$, then
\[ L_f(G,H)<f(a)<R_f(G,H)\quad\Longrightarrow\quad \game{L_f(G,H)}{R_f(G,H)}=f(a). \]
\end{rem}
\begin{prop}\label{basicgenes} The following functions are genetic functions:
\begin{enumerate}
    \item The zero-function is genetic;
    \item The identity function, $\cat{id}(x):=\game{x^L}{x^R}$;
    \item The successor function on $\sur$, $S(x):=\game{x,S(x^L)}{S(x^R)}=x+1$;
    \item Projections are genetic functions.
\end{enumerate}
\end{prop}
\begin{proof}
\begin{enumerate}
    \item Let $\mathbf{0}(x):=\game{}{}=0$ for all games $x$.
    This is allowed as we may choose to define the function without selecting any options of $x$.
    This satisfies the uniformity property vacuously, as the result will be defined for all mutually cofinal and coinitial sets of options defining a game.
    \item This follows immediately by construction.
    If $x=\game{x^L}{x^R}=L_x|R_x=F|G=\game{f}{g}$, then by the cofinality and inverse cofinality theorems of \cite{Gonshor} we witness the uniformity property, as \[\cat{id}(x)=\cat{id}(L_x|R_x)=\game{x^L}{x^R}=\game{f}{g}=\cat{id}(F|G).\]
    \item Specializing surreal addition to $1=\game{0}{}$ gives
    \[
      x+1=\game{x,x^L+1}{x^R+1}.
    \]
    Induction on the input presentation identifies the displayed recursion for $S$ with addition by $1$, whose uniformity makes the value independent of the representation of $x$.
    Translation by $1$ preserves cofinality of left-option sets and coinitiality of right-option sets; the additional left option $x$ is unchanged.
    The order condition follows from $x<x^R+1$ and $x^L+1<x^R+1$ whenever these options occur.
    The left option $x$ is always present, while $S(x^L)$ and $S(x^R)$ range independently over their respective option sets, so $S(0)=1$.
    This is the specialization of Definition 2(3), printed/PDF page 3, in the arXiv:1307.7392v3 version (19 May 2015) of \cite{R-SS}; it also fits the genetic construction and Example 11 on printed/PDF page 7 of that version.
    On ordinal inputs, $S$ agrees with ordinal successor.
    \item For a tuple of surreal numbers with coordinate representations $(F_j,G_j)_j$, the Left term for $\pi_i$ uses only the Left slot of coordinate $i$, and its Right term only the Right slot of that coordinate.
    Its output is $\game{F_i}{G_i}=x_i$ even if other coordinates have empty sides.
    Theorem~\ref{generalcofcoi} gives the cofinality assertions for this projection.
\end{enumerate}
\end{proof}
\begin{rem}\label{primrec}
Can ordinal and sequential play together with the functions of Proposition~\ref{basicgenes} simulate primitive recursion by a finite construction?
The original suggestion remains a question.
Proposition~\ref{prop:natural-grid} gives a different extension using a set of terms.
\end{rem}
We now provide a recursive definition of the Class of genetic functions defined with respect to the surreal numbers proper:
\begin{defn}\label{geneticfunctions}\index{Genetic function}
Let $\mathfrak{S}$ be a Class of genetic functions defined on all of $\sur$ such that if $f\in \mathfrak{S}$, then $f(\sur)\subset \sur$.
We define a new genetic function $f:\sur\to\sur$ in one of two ways:
\begin{itemize}
    \item[\underline{Composition}] For $g,h\in\mathfrak S$ set $f(x)=g(h(x))$.
    If the evaluated option sets of $h$ at $x$ represent $h(x)$, supply this pair to the presentation of $g$.
    Evaluate each outer term on its own required slots.
    A cut for the composite follows whenever the outer presentation gives the value $g(h(x))$ on this representation, as tested below.
    \item[\underline{Adjunction}] Let $v,w$ denote indeterminates, and let $f:\sur\to \sur$ be a function symbol.
    We outline this process in the following stages:
    \begin{enumerate}
        \item We form the Ring $K:=\sur[\{g(v),g(w)\mid g\in S\cup \{f\} \}]$, where $S$ is a set closed under composition consisting of previously defined genetic functions on one variable. 
        \item We obtain a Class \[S(v,w)=\{c_1+c_2h(c_3x+c_4)\colon c_1,c_2,c_3,c_4\in K, h\in S\}.\]    
        \item We then form Ring $R(v,w):=\sur[S(v,w)]_{P_S}$, where $P_S$ is the cone of strictly positive polynomials with function from $S$.
        \item Choose sets $L_f,R_f$ of specified option terms in $R(v,w)$.
        For $x=\game{A}{B}$ let $E_t(A,B;x)$ be the set of values of $t$ at $x$, assigning $v$ from $A$ only if it occurs and $w$ from $B$ only if it occurs.
        Use the chosen presentation before algebraic simplification.
        Each required denominator must be nonzero on the admitted assignments.
        \item In the canonical recursion use $A=L_x$, $B=R_x$.
        Calls $f(v)$ and $f(w)$ are then on simpler inputs.
        A missing required slot gives no value.
        With no predecessor slots there is exactly one assignment, including at $x=0$.
        Set
        \[
          U=\bigcup_{t\in L_f} E_t(A,B;x),\qquad
          V=\bigcup_{t\in R_f} E_t(A,B;x).
        \]
        For set-indexed terms with joint evaluation these are sets by replacement and union.
        Require $U<V$ and set $f(x)=\game{U}{V}$.
        \item After constructing $f$ globally, test each set representation of $x$ using the same evaluation rule.
        Require $U<f(x)<V$ and cofinality of $(U,V)$ in the canonical output cut, as in \eqref{genetic:canonical-output-cofinality} below.
        These two conditions are equivalent to the output cut having value $f(x)$.
        They do not require mutual cofinality with every other representation.
    \end{enumerate}
    Then $f\in \mathfrak{S}$.
\end{itemize}
We similarly define genetic functions of higher arity via composition and adjunction, to define the Class of higher genetic functions $\mathcal{G}$.
\begin{itemize}
    \item[\underline{Composition}] For $g$ of arity $n$ and $h_i$ of arity $m$, set
    \[
      f(\bar x)=g(h_1(\bar x),\ldots,h_n(\bar x)).
    \]
    Suppose each evaluated inner pair represents $h_i(\bar x)$.
    Together they represent the input tuple for $g$ by Theorem~\ref{generalcofcoi}.
    Supply one pair per coordinate, using only the slots of each outer term.
    If $g$ passes the output test on these representations, the resulting cut has value $f(\bar x)$.
    This argument also covers constant inner functions and one-sided inner cuts.
    \item[\underline{Adjunction}] Fix $n\geq 1$ and a fresh $n$-ary function symbol $f$.
    Write $S_r$ for the $r$-ary part of the earlier interpreted family $S$ in this construction.
    An arity may be absent or have many symbols.
    Write $\bar x$ for the current variables and $\bar v,\bar w$ for their Left and Right option slots.
    \begin{enumerate}
        \item Form the following collections of formal expressions:
        \begin{equation}\label{genetic:finite-arity-adjunction}
        \begin{aligned}
        \mathcal O_n&=\{v_i,w_i:1\leq i\leq n\},\\
        \mathcal P_n&=\left(\prod_{i=1}^n\{v_i,x_i,w_i\}\right)
                         \setminus\{\bar x\},\\
        E_S^n&=\bigcup_{r<\omega}
          \{g(\bar t):g\in S_r,\ \bar t\in\mathcal O_n^r\},\\
        C_f^n&=\{f(\bar u):\bar u\in\mathcal P_n\},\qquad
        K_f=\sur[E_S^n\cup C_f^n].
        \end{aligned}
        \end{equation}
        Earlier operations may select, permute and repeat slots.
        Only the calls in $C_f^n$ may introduce $f$.
        Their values serve as coefficients once the current input and the required options are fixed.
        For $n=1$ and unary $S$, these rules give exactly the generators $g(v),g(w)$ for $g\in S\cup\{f\}$ of the unary construction.
        \item Form the affine expressions
        \[
        S_f(\bar v,\bar w)=\bigcup_{r<\omega}
        \left\{c_1+c_2 h(A\bar x+\bar b):
        \begin{array}{l}
        h\in S_r,\quad c_1,c_2\in K_f,\\
        A\in K_f^{r\times n},\quad \bar b\in K_f^r
        \end{array}\right\}.
        \]
        Only earlier operations occur as the outer $h$.
        For unary $h$ and $n=1$ the argument is the usual scalar affine expression.
        \item Form the Ring $\mathscr R_f(\bar v,\bar w)=\sur[S_f(\bar v,\bar w)]_{P_S}$.
        Here $P_S$ consists of strictly positive denominator expressions using only earlier operations, with no occurrence of $f$.
        \item Choose sets $L_f,R_f$ of specified option terms in $\mathscr R_f(\bar v,\bar w)$, with joint evaluation and nonzero denominators on the admitted assignments.
        \item Fix $\bar x\in\sur^n$.
        We evaluate a selected presentation of each option term using only the predecessor variables occurring in that presentation.
        Let $I_L(t)$ and $I_R(t)$ be the sets of indices of its Left slots $v_i$ and Right slots $w_i$, respectively.
        For coordinatewise set representations $x_i=\game{A_i}{B_i}$, abbreviate
        \begin{equation}\label{genetic:termwise-options}
        E_t(\mathbf A,\mathbf B;\bar x)
        =\left\{t(\bar x;\mathbf v,\mathbf w):
        \begin{array}{ll}
        v_i\in A_i & (i\in I_L(t)),\\
        w_i\in B_i & (i\in I_R(t))
        \end{array}\right\}.
        \end{equation}
        There are no choices for absent slots.
        An empty product of choices has one assignment, so a term with no predecessor variables contributes its value once.
        A genuinely used slot with an empty option set contributes no values.
        The selected term presentations are part of this recursive presentation; their slot sets are syntactic data, not additional Classes of functions.

        For the canonical construction take $A_i=L_{x_i}$ and $B_i=R_{x_i}$.
        Every self-recursive call $f(\bar u)$ must satisfy
        \[
        u_i\le_s x_i\quad(1\le i\le n),\qquad
        u_j<_s x_j\quad\text{for some }j.
        \]
        The natural sum of the component lengths strictly decreases.
        This permits unchanged current coordinates and mixed Left/Right predecessors, provided the required recursive evaluations are justified.
        It does not use a lexicographic cut on $\sur^n$ to encode the tuple as one number.

        \item Define the evaluated option sets by
        \[
        \begin{aligned}
        \mathcal L_f(\mathbf A,\mathbf B;\bar x)
          &=\bigcup_{t\in L_f}E_t(\mathbf A,\mathbf B;\bar x),\\
        \mathcal R_f(\mathbf A,\mathbf B;\bar x)
          &=\bigcup_{t\in R_f}E_t(\mathbf A,\mathbf B;\bar x).
        \end{aligned}
        \]
        These abbreviations denote sets of surreal values: the chosen option-term sets and the coordinate option sets are sets.
        Provided that the canonical evaluations exist and satisfy the \textbf{order condition}
        \[
        \mathcal L_f(\mathbf L_{\bar x},\mathbf R_{\bar x};\bar x)
        <\mathcal R_f(\mathbf L_{\bar x},\mathbf R_{\bar x};\bar x),
        \]
        put
        \[
        f(\bar x)=
        \game{\mathcal L_f(\mathbf L_{\bar x},\mathbf R_{\bar x};\bar x)}
             {\mathcal R_f(\mathbf L_{\bar x},\mathbf R_{\bar x};\bar x)}.
        \]
        Here $\mathbf L_{\bar x}=(L_{x_i})_{i=1}^n$ and $\mathbf R_{\bar x}=(R_{x_i})_{i=1}^n$ are the coordinate families; they are not the full Cartesian-product tuple option sets.

        \item Once this recursion defines the total Class function $f$, impose \textbf{betweenness and output cofinality}.%
        \index{cofinality condition}\label{genetic:output-cofinality}
        Fix arbitrary coordinatewise set representations $x_i=\game{A_i}{B_i}$, and put
        \[
        a=f(\bar x),\qquad
        U=\mathcal L_f(\mathbf A,\mathbf B;\bar x),\qquad
        V=\mathcal R_f(\mathbf A,\mathbf B;\bar x).
        \]
        Write $C^-(a),C^+(a)$ for the canonical initial-segment options of the single surreal number $a$.
        Require separately
        \begin{equation}\label{genetic:output-betweenness}
        U<a<V
        \end{equation}
        and
        \begin{equation}\label{genetic:canonical-output-cofinality}
        \begin{aligned}
        &\forall\ell\in C^-(a)\ \exists u\in U\quad \ell\le u,\\
        &\forall r\in C^+(a)\ \exists v\in V\quad v\le r.
        \end{aligned}
        \end{equation}
        Both conditions refer to the evaluated output sets, not just to coordinate inequalities.
        Arbitrary representations need not consist of simplicity predecessors; their evaluation here is performed after the canonical construction has defined $f$ globally.

        The corrected predicate for an ambient weak tuple bracket is
        \begin{equation}\label{genetic:ambient-tuple-bracket}
        \left(\bigwedge_{i=1}^n y_i\le x_i\le z_i\right)
        \land\left(\bigvee_{i=1}^n y_i<x_i<z_i\right).
        \end{equation}
        This bracket alone does not make every substitution admissible.
        A used Left slot requires $y_i<x_i$, and a used Right slot requires $x_i<z_i$.
        An unchanged coordinate may be a current argument, but cannot be used as a strict predecessor slot.
        In particular, the ambient bracket does not replace \eqref{genetic:output-betweenness} or \eqref{genetic:canonical-output-cofinality}, and is not an extra restriction on evaluating terms when one coordinate option side is empty.

        Since $a=\game{C^-(a)}{C^+(a)}$, the two output conditions give
        \[
        \game{U}{V}=f(\bar x)
        \]
        by Gonshor's cofinality theorem \cite[Theorem~2.6, p.~10]{Gonshor}.
        Thus this formulation gives representation independence of the value.
        Conversely, when $\game{U}{V}=a$, betweenness and cofinality in this canonical output cut follow from the cut inequalities and inverse cofinality \cite[Theorem~2.9, p.~12]{Gonshor}.
        This does not assert mutual cofinality of arbitrary output presentations, nor prove the conditions for every proposed genetic construction.
        The stronger comparison of arbitrary output families in the earlier uniformity definition requires separate verification.
    \end{enumerate}
    Then $f\in\mathfrak{G}$.
\end{itemize}
Finally, without loss of generality, we may omit $\bar{(-)}$ when describing arbitrary genetic functions, unless necessary.
\end{defn}

\noindent\textbf{Two examples of the argument rule.}
For multiplication write
\[
 p(u,v)=M(u,y)+M(x,v)-M(u,v).
\]
The Left terms are $p(x^L,y^L)$ and $p(x^R,y^R)$, and the Right terms are $p(x^L,y^R)$ and $p(x^R,y^L)$.
Here the superscripts denote formal slots.
The first two calls in $p$ each retain one current coordinate.
The third changes both.
All three calls belong to $C_M^2$ for each indicated substitution.
This illustrates the recursive presentation of an operation already available as a polynomial.

For $\Omega(x)=\omega^x$, the Left terms are $0$ and $k\Omega(v)$, and the Right terms are $2^{-k}\Omega(w)$, where $0<k<\omega$.
Only the two unary calls occur.
The constant Left term survives even when both option sets are empty.
In both examples the coefficient expressions give option terms by taking $c_2=0$ with an earlier identity operation and a constant argument.

\begin{rem}
The evaluated cuts in Theorem~\ref{counterexamplerss} are both separated.
They have different simplest members, so separation alone cannot establish uniformity.
\end{rem}
\begin{theorem}\label{equivuniformity}
Fix a number presentation by the preceding rules with total canonical recursion $f$ and defined term evaluations on all admitted assignments.
For each tuple $\bar a$ and each coordinatewise set representation $\mathcal D$ of it, put
\[
 U=\bigcup_{t\in L_f}E_t(\mathcal D;\bar a),\qquad
 V=\bigcup_{t\in R_f}E_t(\mathcal D;\bar a),
\]
where $E_t$ ranges only over assignments to the slots of $t$.
The output has value $b=f(\bar a)$ on every such representation if and only if on each one $U<b<V$, $U$ is cofinal in $C^-(b)$ and $V$ is coinitial in $C^+(b)$.
\end{theorem}
\begin{proof}
The two unions are sets by replacement and union.
If $\game{U}{V}=b$, the cut inequalities give betweenness.
Each canonical Left option of $b$ must be at most some member of $U$, since otherwise that simpler option would separate $U$ and $V$.
The Right argument is dual.
Conversely, a simpler separator of $U,V$ would separate the canonical sides of $b$ by the two domination conditions, which is impossible.
This is the scalar argument of \cite[Theorems~2.6 and~2.9]{Gonshor} applied to the output.
\end{proof}

\begin{readerNote}
Uniformity here means that each evaluated cut has the same simplest member.
For two presentations of an input we require $U\mid V=U'\mid V'$.
Their realization intervals may differ.
Gonshor's cofinality and inverse cofinality theorems certify the value by comparison with its canonical options \cite[Theorems~2.6 and~2.9]{Gonshor}.
\end{readerNote}

\begin{rem}
The published equivalence compared the evaluated families with those obtained on the canonical \emph{input}.
That comparison is stronger when added to the value test.
Take the sole Left term $-v^2-1$ and no Right terms.
All Left values are negative, so even when the Left side is empty the result is $0$.
The two input presentations $\game{0}{1}=\game{1/4}{3/4}=1/2$ give Left sets $\{-1\}$ and $\{-17/16\}$, respectively.
The latter is not cofinal in the former.
This concerns one presentation.
The same constant function also has the empty presentation.
For composition on numbers one needs the correct inner values and the outer value test on their supplied cuts.
The birthday induction uses just the canonical evaluations.
\end{rem}
\begin{rem}
While the construction above concerns a ring of genetic functions closed under composition, if we relax our requirement to study entire functions, we can provide definitions of partial genetic functions, such as $\frac{1}{x}$ or $\log (x)$ whose images lie in the surreal numbers by way of genetic formula and by stipulating that we are to ignore options, such as when division by zero occurs.
For example, we can define $y$ to be the multiplicative inverse\index{multiplicative inverse,division} of $x$ whenever $x>0$ (and similarly, whenever $x<0$) by
\[y=\game{0,\cfrac{1+(x^R-x)y^L}{x^R},\cfrac{1+(x^L-x)y^R}{x^L}}{\cfrac{1+(x^L-x)y^L}{x^L},\cfrac{1+(x^R-x)y^R}{x^R}}.\]
This construction requires that we have $x^L$ range over all positive elements of $x$, and with the reciprocals of $x^L,x^R$ recursively defined, along with the $y^L,y^R$, the definition of $y$ is recursive with the closure formed by iteratively feeding the options constructed at each stage back into the definition.
This construction, from \cite{ONAG} and \cite{CGT}, differs only slightly from the construction in \cite{Gonshor}, where inverses are defined with respect to successive approximations of the left and right options of $y$.\\ 
It is important to note that if we are to define these options in the Class of partizan games, the multiplicative inverse is still not defined at 0.
It is of great importance to find conditions for genetic formulas under which a partial function maximally defined with respect to the surreals so that its range lies in the surreals, can be extended to an entire function on the surreals such that complements of the domain of the function are mapped to some non-surreal partizan game.
\end{rem}
We record some consequences and limitations of the genetic constructions discussed in \cite{R-SS}.
\begin{lem}\label{basicgenefacts}
\begin{enumerate}
    \item For $\mathfrak{S}\subset \mathscr{G}$, the Class of single variable genetic functions is closed under addition, multiplication and composition, so in particular all polynomial functions with surreal coefficients are genetic.
    \item Given explicit restrictions on domain, rational polynomial functions are also genetic given the genetic definition of $f(x)=\frac{1}{x}$.
    \item A limit ordinal index alone does not ensure that a power series defines an entire function.
    At \(x=1\) every term of \(\sum_{n<\omega}x^n\) contributes to the unit monomial, so the family is not summable in normal form.
    Nor do the partial sums converge in the order topology, since successive sums differ by \(1\).
    \item Genetic functions are not necessarily continuous: for example the unit step function\index{step function} \[f(x)=\left\{\begin{matrix}0 & x<0\\ 1& x\ge 0\end{matrix}\right.\]
    has the following\footnote{This step function relies completely on simplicity to assign the values to 0 and 1 respectively.}\footnote{The uniformity of this definition is not proven in \cite{R-SS}, but can be checked readily by the uniformity of the left option, e.g. that the rational function $\frac{x}{1+x^2}$ is an entire genetic function, and that the right options are vacuously uniform.} genetic construction:
    \[f(x):=\game{\cfrac{x}{1+x^2}}{}.\]
\end{enumerate}
\end{lem}
For a power series one must specify the powers, the domain and the summation rule.
Even where the sum exists, it remains to show that the resulting function admits a genetic presentation.
We leave this question open in general.\par In fact, genetic functions can be everywhere discontinuous:
\begin{corollary}\label{omegadisc}
$\omega$ is discontinuous everywhere with respect to the standard order topology.
\end{corollary}
\begin{proof}
Fix $x\in\sur$ and put $\epsilon=\omega^x>0$.
Given any surreal $\delta>0$, take $y=x+\delta/2$.
Then $0<|x-y|=\delta/2<\delta$.
Since $x<y$, Gonshor's Theorem~5.2 \cite[pp.~55--56]{Gonshor} gives $\omega^y>2\omega^x$.
Hence
\[
 |\omega^y-\omega^x|=\omega^y-\omega^x>\omega^x=\epsilon.
\]
Thus the omega map is discontinuous at $x$.
\end{proof}
There is an immediate tension given the construction of genetic functions above with the previous construction of the genetic operations of addition, multiplication, and negation from the literature \cite{ONAG,Gonshor} et al, as these operations are used to define the Ring operations that characterize the surreal numbers, while also being claimed to be surreal functions proper in the sense of \cite{R-SS}.
We resolve this tension as follows:
\begin{defn}
Given genetic functions $f$ and $g$ of arity $n$, $f$ is \textbf{$\le_s$-minimal}\index{s-minimal}\index{$\le_s$-minimal} relative to $g$ if for all $\bar{x}\in\sur^n$ such that $f(\bar{x})\ne g(\bar{x})$, we have $f(\bar{x})<_sg(\bar{x})$.
Here $=_s$ denotes equality in the simplicity partial order.
Given a family $\mathcal F$ of genetic functions of arity $n$, we say that $f\in\mathcal F$ is \textbf{$\le_s$-minimal in $\mathcal F$} if there is no $g\in\mathcal F$ satisfying both
\[
  \exists\bar x\in\sur^n\;\;g(\bar x)\ne f(\bar x)
  \qquad\text{and}\qquad
  \forall\bar x\in\sur^n\;\;
  \bigl(g(\bar x)\ne f(\bar x)\implies g(\bar x)<_s f(\bar x)\bigr).
\]
A family may have several mutually incomparable minimal elements.
\end{defn}
Addition is a minimal element among binary genetic functions strictly increasing in each argument.
Multiplication is a minimal element among binary genetic functions $g$ satisfying $g(x,y)+g(x',y')>g(x',y)+g(x,y')$ whenever $x'<x$ and $y'<y$.
Similarly, the omega map is a minimal element among unary genetic functions $g$ satisfying $g(x)>n g(x')$ whenever $x'<x$ and $n\in\N$ (including zero).\\
The tension noted above is obviated by first recognizing that every genetic function is an $\le_s$\emph{-minimal function} whose Left and Right options satisfy a theory for the corresponding function symbol. 
Then, the following proposition verifies that introducing new functions symbols to handle addition, negation, and multiplication will be equivalent to the Ring operations defined in \cite{ONAG,Gonshor}. 
\begin{prop}\label{GenRing}
The Ring operations $+,\cdot,$ and $-$ are genetic functions in the sense of \cite{R-SS}.
Specifically, we identify addition with $\sigma(x,y)$, multiplication with $\mu(x,y)$, and negation with $\nu(x)$, and show that their construction in \cite{Gonshor} agrees with their construction in \cite{R-SS}.
That is, $S=\{id\}=\{id,\nu,\sigma,\mu\}$.
\end{prop}
\begin{proof}
The coefficient and option Rings in Definition~\ref{geneticfunctions} use the ambient surreal arithmetic.
We select explicit affine representatives for the three constructions.
The displayed finite families are generating sets; the proposition's final equality refers to the Classes they generate.
Evaluate each term using only the predecessor slots occurring in that representative, as in \eqref{genetic:termwise-options}, with arity $1$ for negation and arity $2$ for addition and multiplication.
Thus an absent slot imposes no choice, and an empty used slot contributes no value.
The selected term sets are finite, and their evaluated option sets are sets.

For these constructions the predecessor indeterminates are coefficient parameters, with parameter Rings
\[
 K_0=\Z[v,w]\quad(n=1),\qquad
 K_0=\Z[v_1,v_2,w_1,w_2]\quad(n=2).
\]
Each selected coefficient polynomial is evaluated using only the predecessor parameters it contains, giving an element of the ambient field $\sur\subseteq K$.
The following affine calculations apply to every such assignment.
With $h=id$, $c_2=1$ and $c_3=0$, the affine stage admits
\[
 c_1+A\bar x,\qquad A\in K^{1\times n}.
\]
Constant terms are obtained by taking $c_2=0$.
These observations verify membership of each selected representative in the existing option Ring.

\begin{itemize}
\item[\underline{Negation}] Start with $S=\{id\}$ and adjoin $\nu$ using
\[
 L_\nu=\{-w\},\qquad R_\nu=\{-v\}.
\]
These are constant affine terms with coefficients in $K$.
If $x=\game{A}{B}$ is any set representation, their evaluated cut is
\[
 \game{\{-b:b\in B\}}{\{-a:a\in A\}}=-x.
\]
Sign reversal preserves simplicity and reverses order, so the cut has strict betweenness and is cofinal in the canonical cut of $-x$ \cite[Theorems~2.6, 2.9 and~3.3, pp.~10, 12 and~16]{Gonshor}.
Hence $\nu(x)=-x$.
Its usual recursive notation $\game{\nu(x^R)}{\nu(x^L)}$ agrees with these selected representatives.

\item[\underline{Addition}] Start with $S=\{id\}$ and adjoin $\sigma$ using the affine terms
\[
 \begin{aligned}
 L_\sigma&=\{v_1+y,\ x+v_2\},\\
 R_\sigma&=\{w_1+y,\ x+w_2\}.
 \end{aligned}
\]
For example, $v_1+y$ is obtained with $c_1=v_1$ and $A=(0,1)$; $x+v_2$ uses $c_1=v_2$ and $A=(1,0)$.
The Right terms are obtained with $w_1,w_2$ in place of $v_1,v_2$.
Termwise evaluation gives exactly
\[
 \sigma(x,y)=\game{x^L+y,\ x+y^L}{x^R+y,\ x+y^R}.
\]
Gonshor's addition definition and uniformity theorem identify this cut with $x+y$ for arbitrary coordinatewise set representations \cite[Definition, p.~13, and Theorem~3.2, p.~15]{Gonshor}.
The recursive expressions $\sigma(x^L,y)$, $\sigma(x,y^L)$ and their Right counterparts therefore agree with the selected affine representatives.

\item[\underline{Multiplication}] Use the previously available generators $S=\{id,\sigma,\nu\}$, with addition and negation now identified with $\sigma$ and $\nu$, and adjoin $\mu$.
For predecessor parameters $a,b$, put
\[
 T(a,b;x,y)=ay+xb-ab.
\]
This is an allowed affine term: take
\[
 h=id,\qquad c_1=-ab,\qquad c_2=1,\qquad
 A=(b,a),\qquad c_3=0.
\]
Choose the four representatives
\[
 \begin{aligned}
 L_\mu&=\{T(v_1,v_2;x,y),\ T(w_1,w_2;x,y)\},\\
 R_\mu&=\{T(v_1,w_2;x,y),\ T(w_1,v_2;x,y)\}.
 \end{aligned}
\]
Their predecessor-slot sets are respectively $\{v_1,v_2\}$, $\{w_1,w_2\}$, $\{v_1,w_2\}$ and $\{w_1,v_2\}$.
Termwise substitution therefore gives the standard multiplication cut.
Its strict betweenness follows from
\[
 xy-T(a,b;x,y)=(x-a)(y-b):
\]
same-side predecessors give Left options, and mixed-side predecessors give Right options.
Gonshor's multiplication definition and uniformity theorem show that this cut equals $xy$ for arbitrary coordinatewise set representations \cite[Definition, p.~17, and Theorem~3.5, pp.~18--19]{Gonshor}.
Thus $\mu(x,y)=xy$.
In particular,
\[
 T(a,b;x,y)=\mu(a,y)+\mu(x,b)-\mu(a,b).
\]
This justifies the recursive notation for all four options, including the two distinct mixed Right options.
For canonical predecessors, every recursive call in this shorthand strictly decreases the natural sum of the component lengths; arbitrary representations are evaluated after $\mu$ has been defined globally.
The selected affine representatives already establish their admission into the option Ring.
\end{itemize}

For each of the three constructions, the arithmetic cut identity gives strict betweenness.
Inverse cofinality then gives cofinality in the canonical output cut \cite[Theorem~2.9, p.~12]{Gonshor}, exactly as required by \eqref{genetic:canonical-output-cofinality}.
Empty option sides are handled by the specified term supports.
Hence these constructions agree with ordinary negation, addition and multiplication, and adjoining their function symbols leaves the generated Class unchanged.
\end{proof}
\begin{rem}
We have shown that introducing new function symbols $\sigma,\mu,\nu$ to handle the Ring structure will agree with the ordinary construction of the surreal numbers.
We could also redefine genetic functions as being built first with respect to the Ring operations, and then for new function symbols.
In any case, one major goal of this dissertation is to understand the substructures of the surreal numbers that are closed under some subring of genetic functions.
This in turn requires that at a minimum we include addition and multiplication as generating functions.
\end{rem}
\begin{corollary}\label{cor:sum-negation-calls}
For $n\ge2$ write $\bar x[i:u]$ for replacement of coordinate $i$ by $u$.
The respective recursions
\[
 \begin{aligned}
 F(\bar x)&=\game{\{F(\bar x[i:u]):i\le n,\ u\in L_{x_i}\}}
                       {\{F(\bar x[i:v]):i\le n,\ v\in R_{x_i}\}},\\
 N(x)&=\game{\{N(v):v\in R_x\}}{\{N(u):u\in L_x\}}
 \end{aligned}
\]
give $\sum_{i=1}^n x_i$ and $-x$.
Indices start at one.
\end{corollary}
\begin{proof}
On canonical inputs the natural sum of birthdays strictly decreases.
Substitution of the earlier sums gives the cut for addition of $n$ summands, by iterating the binary addition rule.
Each term needs only the indicated slot.
For negation the earlier values give $-v<-x$ and $-x<-u$ on their respective sides, exactly the negation cut.
Both empty sides give zero.
This proves the identities by induction.
The arithmetic cuts remain valid for arbitrary input presentations by the uniformity of addition and negation.
\end{proof}

\subsection{Generations and ancestors}\label{generationsandancestors}
Before we cover several explicit examples of genetic functions, we will introduce the following concept to track the dependence of genetic functions on previously defined genetic functions in the adjunction and composition stages of forming $\mathscr{G}$.
\begin{defn}
Let $S_0=\sur[\bar{x}]$, and set $S_0=S^0$.
Then for every $\alpha\in \ord$ greater than 0, set
\[S^\alpha=\bigcup\limits_{\beta\in \alpha}S_\beta.\]
For $\alpha>0$ apply \eqref{genetic:finite-arity-adjunction} with $S=S^\alpha$.
For each proposed adjunction of an $n$-ary symbol $f$, $1\le n<\omega$, write
\[
 K_f^\alpha=\sur[E_{S^\alpha}^n\cup C_f^n],\qquad
 \mathscr R_f^\alpha
   =\sur[S_f^\alpha(\bar v,\bar w)]_{P_{S^\alpha}},
\]
where $S_f^\alpha(\bar v,\bar w)$ is the affine family formed over $K_f^\alpha$ with outer operations from $S^\alpha$.
Here the $r$-ary part of $S^\alpha$ is selected by arity, independently of the generation index in $S_\beta$.

Let $\mathcal F_n^\alpha$ consist of the operations admitted by these adjunctions.
Each must have a presentation by sets of terms $L_f,R_f\subseteq\mathscr R_f^\alpha$ satisfying the evaluation, totality, order and uniformity requirements above.
Each adjunction uses only its own recursive symbol and earlier operations.
Collect the resulting operations and set
\[
 \mathcal F^\alpha=\bigcup_{1\le n<\omega}\mathcal F_n^\alpha,
 \qquad
 S_\alpha=\sur[\langle S^\alpha\cup\mathcal F^\alpha\rangle].
\]
Constants are already in the ground Ring.
The brackets $\langle\,\cdot\,\rangle$ denote closure under well-typed finite composition, followed here by polynomial closure in each arity.
Then, we properly define \textbf{generation}\index{generation} as the function $\gimel:\mathscr{G}\to\ord$ such that $\gimel(f)$ sends $f$ to the least ordinal $\alpha$ such that $f\in S_\alpha$.\\
For the ancestor construction fix presentations.
A function symbol is a code with an arity and an interpretation supplied by a joint evaluation Class.
A set of functions here and below means a set of such codes.
For each code $i$ specify the set $D(i)$ of symbols directly used in its presentation, including named constants and parameters.
In a recursive definition, a call to the function being defined on earlier arguments is internal to that definition.
For a set $J$ of root codes put
\[
 J_0=J,\qquad J_{k+1}=\bigcup_{i\in J_k}D(i),\qquad
 J^+=\bigcup_{k<\omega}J_k .
\]
The assignment $i\mapsto D(i)$ is part of the data.
Replacement and union give sets at each step and for $J^+$.
Every dependency of a member of $J^+$ occurs at the next finite step.
Conversely, induction on $k$ shows that any dependency-closed set containing $J$ contains $J^+$.
This leastness concerns the specified presentations.

For a chosen presentation of $f$ let $\mathcal A_f$ be the closure under well-typed finite composition of the dependencies reached by nonempty paths from $f$.
This implements the ancestor convention for that presentation.
A construction code records a well-founded set of nodes, the chosen written terms with their masks, and pointers to earlier operations.
Distinct occurrences may use distinct presentations of one value.
Generation minimizes the stage of the interpreted operation over successful constructions of that arity.
It need not equal the stage of an arbitrarily supplied code.

For the generation equality below choose a witness at the least stage for each root.
Assume fixed predicates for admission and joint evaluation, with separation and replacement for these parameters.
For a set of indices with a joint graph, first minimize the stage of a witnessing code, then its set-theoretic rank at that stage.
Replacement bounds these ranks by one ordinal.
Separation in the resulting set of candidate codes and set choice suffice to select the witnesses.
No proper Class occurs as a member of this set.
The joint graph records triples $(i,\bar a,b)$ with $g_i(\bar a)=b$.
On a set structure closed under the family these become the equations $g_i(c_{\bar a})=c_b$ of its positive atomic diagram.
The \hyperref[par:genetic-diagrams]{full diagram convention} also records the negative instances.
Neither table selects a construction code for the operation.
For every nonempty set $\mathcal{G}$ of genetic functions, define
\[
 \gimel(\mathcal{G}):=\sup\{\gimel(g):g\in\mathcal{G}\}.
\]
This equals the largest generation whenever that value is attained.
The individual generation remains the least stage containing the function; the family extension here is restricted to sets.
For a set $\mathcal G$ of presented roots let $\mathcal G^*$ be the set of finite term codes in finite variable lists, tagged by arity.
Use variables, $0,1$, the ordered-ring operations, all symbols in the selected dependency closure $\mathcal G^+$ and any explicitly declared parameters.
At an $r$-ary symbol substitute $r$ terms on the same list, allowing repetition and unused variables.
Nullary symbols require no arguments.
A symbol naming a term abbreviates that term.
We use the joint interpretation when referring to values or generations.
This construction adds neither new genetic adjunctions nor functions defined by quantifiers.

The original prescription was the ring
\[
 \Z\!\left[\left\langle\bigcup_{g\in\mathcal G}
                (\mathcal A_g\cup\{g\})\right\rangle\right].
\]
With projections, constants and the binary arithmetic generators in the substitution closure, this suffices.
For a restricted supply it can fail.
Take just the unary identity and $U(x)=\mathbf1[x\ge0]$.
Every nonidentity composition is constant on $x<0$, so every polynomial in these compositions restricts to a polynomial there.
It cannot agree with $U(x+1)$, which vanishes on $x<-1$ and takes value one at $-1$.
\end{defn}
There are several properties of $\gimel$ we need to verify:
\begin{prop}\label{generationproperties}
Let $\mathcal{G}\subseteq\mathscr{G}$ be a nonempty set.
Use least-stage presentations for (4), or require explicitly that $\mathcal A_g\subseteq S_{\gimel(g)}$ for each chosen root $g$.
For $f,g\in\mathscr{G}$ of appropriate arities,
\begin{enumerate}
    \item $\gimel(f+g)\le\max \{\gimel(f),\gimel(g)\}$;
    \item $\gimel(fg)\le\max \{\gimel(f),\gimel(g)\}$;
    \item $\gimel(f\circ g)\le\max \{\gimel(f),\gimel(g)\}$;
    \item $\gimel(\mathcal{G}^*)=\gimel(\mathcal{G})$.
\end{enumerate}
\end{prop}
\begin{proof}
Every stage is closed under simultaneous substitution and pointwise arithmetic.
At zero this is polynomial substitution.
At a positive stage the composition closure already contains the projections, constants and binary polynomial operations from stage zero.
Composing these with two terms of like arity realizes each pointwise sum, difference or product.
Hence the final polynomial closure adds nothing.
The stages are increasing by construction, so the larger of the two generations suffices in (1)--(3).

Induct on the stage of a construction, and within that stage on its finite term formation.
A polynomial uses only stage-zero data.
At an adjunction each external operation has an earlier construction, so all its dependencies belong to the current stage by induction.
Self-calls are internal.
At a term node use the induction hypotheses for its children and the closure just proved.
Thus a least-stage witness for $g$ has $\mathcal A_g\subseteq S_{\gimel(g)}$.
Put $\alpha=\gimel(\mathcal G)$.
All selected symbols belong to $S_\alpha$, including any named constants.
Term induction gives $\mathcal G^*\subseteq S_\alpha$ on interpretations, while the root terms give the reverse inequality of generation suprema.
This proves (4) even when no root has generation $\alpha$.
\end{proof}
\pagebreak

\section{(Pseudo)-absolute values and descriptive functions}\label{PAVandDF}

\subsection{Some results characterizing $\alpha_0$}\label{alpha0}
We first introduce the following definition:
\begin{defn}
For $a=\sum_{i<\nu a}\omega^{a_i}r_i$, let $n_a$ be the length of the longest initial segment for which $(a_i,r_i)\in\ord\times\Z^+$ for every $i<n_a$.
The \textbf{ordinal head} of $a$ is $H_a=\sum_{i<n_a}\omega^{a_i}r_i$, the maximal truncation of $a$ that is an ordinal.
\end{defn}
\begin{rem}
Since there is no infinite strictly decreasing sequence of ordinals, $n_a\in\omega$.
\end{rem}
\begin{theorem}\label{alphanulldef}
For every $a\in\sur$, if $n_a=\nu a$, then $\alpha_0(a)=H_a=a$.
In particular, $\alpha_0(0)=0$.
Otherwise let $(a_{n_a},r_{n_a})$ be the first pair outside $\ord\times\Z^+$.
Then
\[\alpha_0(a)=\left\{\begin{matrix}\sum\limits_{i<n_a}\omega^{a_i}r_i+\omega^{\alpha_0(a_{n_a})}&a_{n_a}\in \sur\backslash \ord\land r_{n_a}>0\\\sum\limits_{i<n_a}\omega^{a_i}r_i+\omega^{a_{n_a}}\alpha_0(r_{n_a})&a_{n_a}\in \ord \land r_{n_a}\in \R_{>0}\backslash\Z^+\\
\sum\limits_{i<n_a}\omega^{a_i}r_i&r_{n_a}<0
\end{matrix}\right.\]
\end{theorem}
\begin{proof}
Let $\delta$ be the length of the initial run of plus signs of $a$, with length zero for the empty sequence.
Every ordinal below $\delta$ ends where $a$ still has a plus sign.
At $\delta$ the sequence of $a$ ends or has a minus sign.
Thus
\[
 \alpha_0(a)=\delta=\min\{\gamma\in\ord\mid a\le\gamma\}.
\]
If the head exhausts the normal form, $a$ is an ordinal and the assertion follows.

Otherwise write $x=a_{n_a}$ and $r=r_{n_a}$.
Compare coefficients in decreasing order of exponents, taking absent coefficients as zero.
Any ordinal differing from $H_a$ above $x$ is ordered relative to $a$ by that first difference.
If $r<0$, then $a<H_a$ and every ordinal below $H_a$ first differs from it above $x$, so is below $a$.

Suppose $r>0$.
If $x$ is an ordinal, $r$ is nonintegral.
Keeping the head fixed, the least integer coefficient at $x$ exceeding $r$ is $\lceil r\rceil=\alpha_0(r)$.
Taking no lower terms gives the least ordinal above $a$.
If $x$ is not an ordinal, an ordinal cannot have a term at $x$.
To exceed $a$ it must increase a coefficient above $x$.
The least possible exponent for this increase is $\alpha_0(x)$, and the least increase is one.
All head exponents are at least $\alpha_0(x)$, so the result is $H_a+\omega^{\alpha_0(x)}$, including when the last head coefficient increases by one.
\end{proof}
Throughout this subsection, sums and products of ordinal values are taken in the surreal field and hence are natural sums and products.
\begin{corollary}\label{alphanulllb}
For all $a,b\in\sur$ with $a,b\ge0$,
\[
 \max\{H_a,H_b\}\le\max\{\alpha_0(a),\alpha_0(b)\}\le\alpha_0(a+b).
\]
Consequently $H_a+H_b\le 2\alpha_0(a+b)$.
The factor $2$ is the least ordinal $C$ for which some fixed ordinal $D$ gives $H_a+H_b\le C\alpha_0(a+b)+D$ for all such inputs.
\end{corollary}
\begin{proof}
Theorem~\ref{alphanulldef} gives $H_x\le\alpha_0(x)$ in every case.
As the least ordinal majorant, $\alpha_0$ is monotone.
Both $a$ and $b$ are at most $a+b$, so each head is at most $\alpha_0(a+b)$.

Given $D$, choose an ordinal $\delta$ with $\omega^\delta>D$ and take
\[
 a=\omega^{\delta+1}-\omega^\delta,\qquad b=\omega^\delta.
\]
These are positive, and the negative term of $a$ cancels $b$.
Hence
\[
 H_a+H_b=\omega^{\delta+1}+\omega^\delta
 >\omega^{\delta+1}+D=\alpha_0(a+b)+D.
\]
This excludes every $C<2$ even on strictly positive inputs.
\end{proof}
\begin{rem}
Without a sign restriction no ordinal-valued function of $a+b$ can bound $H_a+H_b$ from above.
For $a=\gamma$ and $b=-\gamma$ with $\gamma$ an arbitrary ordinal, the sum is zero while the sum of the heads is $\gamma$.
\end{rem}
  We will need some of the results to prove facts about intervals of reduction:
  \begin{lem}\label{alphanullrealceil} For all $r,s\in \R_{>0}$, $\alpha_0(r+s)\le\alpha_0(r)+\alpha_0(s)$.
    \end{lem}
    \begin{proof}
    This follows immediately after observing that for all positive non-integral reals,  $\alpha_0(r)=\lfloor r\rfloor +1=\lceil r\rceil$, and otherwise, $\alpha_0(r)=\lfloor r\rfloor =\lceil r\rceil$.
    From here, we note that \[\lceil r+s\rceil \le \lceil r\rceil+\lceil s\rceil\]
    \end{proof}
  \begin{theorem}[Properties of $\alpha_0$]\label{alphanullprops} Below are a few properties of $\alpha_0$:
  \begin{enumerate}
  \item if $\phi(a)=1$ and $\beta_0(a)=0$, then $\alpha_0(a)=a$ is an ordinal;
  \item $\alpha_0$ is idempotent;
  \item For all $a\in \sur$, $\alpha_0(a+1)\le \alpha_0(a)+1$;
  \item  $\alpha_0(a+b)\le \alpha_0(a)+\alpha_0(b)$;
  \end{enumerate}
  \end{theorem}
  \begin{proof}
  \begin{enumerate}
      \item This is immediate, as $\alpha_0:\sur\to \ord$;
      \item Following (1), this is immediate, as $\alpha_0\upharpoonright_\ord = \mbox{id}_\ord$;
      \item Apply (4) below with $b=1$, since $\alpha_0(1)=1$.
      \item For arbitrary $a,b\in\sur$,
      \[
       a+b\le\alpha_0(a)+\alpha_0(b).
      \]
      The right-hand side is an ordinal.
      The least ordinal majorant of $a+b$ is therefore at most this sum.
  \end{enumerate}
  \end{proof}

\begin{corollary}\label{cor:ordinal-majorant-interval}
For all nonnegative $a,b\in\sur$,
\[
 \alpha_0(a+b)\in
 [\max\{\alpha_0(a),\alpha_0(b)\},\,\alpha_0(a)+\alpha_0(b)].
\]
\end{corollary}
\begin{proof}
Combine Corollary~\ref{alphanulllb} and Theorem~\ref{alphanullprops}(4).
\end{proof}

The initial run of plus signs has length zero on every negative number.
To measure magnitude for either sign, put
\[
 \mathcal A(a)=\alpha_0(|a|)=\max\{\alpha_0(a),\alpha_0(-a)\},
\]
where the second equality follows by monotonicity.

\newtheorem{ordinalmajoranttheorem}{Theorem}
\renewcommand{\theordinalmajoranttheorem}{\Alph{ordinalmajoranttheorem}}
\begin{ordinalmajoranttheorem}[Least ordinal majorant of absolute value]
\label{thm:ordinal-majorant-pav}
The map $\mathcal A:\sur\to\ord$ is the pointwise least pseudo-absolute value with ordinal values satisfying $|a|\le\mathcal A(a)$ for all $a$.
For arbitrary $a,b\in\sur$,
\[
 \alpha_0\bigl(|\mathcal A(a)-\mathcal A(b)|\bigr)
 \le\mathcal A(a+b)\le\mathcal A(a)+\mathcal A(b).
\]
Here the difference is taken in the surreal field.
\end{ordinalmajoranttheorem}
\begin{proof}
Since $0\le|a|\le\mathcal A(a)$ and $\mathcal A(0)=0$, $\mathcal A(a)=0$ holds exactly when $a=0$.
Moreover,
\[
 \begin{aligned}
 |ab|&=|a||b|\le\mathcal A(a)\mathcal A(b),\\
 |a+b|&\le|a|+|b|\le\mathcal A(a)+\mathcal A(b).
 \end{aligned}
\]
Both final bounds are ordinals.
Taking least ordinal majorants on the left proves the two remaining pseudo-absolute value inequalities.
Any ordinal-valued map majorizing $|a|$ also majorizes $\alpha_0(|a|)$ pointwise, which proves minimality.

Finally, apply the sum inequality to $a=(a+b)+(-b)$ and to $b=(a+b)+(-a)$.
Since $\mathcal A(-x)=\mathcal A(x)$, we obtain $|\mathcal A(a)-\mathcal A(b)|\le\mathcal A(a+b)$.
Taking the least ordinal majorant on the left gives the asserted lower bound.
\end{proof}

We now characterize equality in Theorem~\ref{alphanullprops}(4) and determine which translations preserve the length of the initial plus run.
Write $d(x)=\alpha_0(x)-x$, with subtraction in the surreal field.

\begin{theorem}\label{alphanullub}
Let $a,b\in\sur$, $A=\alpha_0(a)$ and $\Gamma=A+_s\alpha_0(b)$.
Here $+_s$ is surreal addition, hence natural addition on ordinals.
The variables $\gamma$ and $\xi$ below range over ordinals.
\begin{enumerate}
\item The deficit $d$ is nonnegative and vanishes exactly on ordinals.
It is subadditive, with
\[
 d(a)+d(b)-d(a+b)=\Gamma-\alpha_0(a+b).
\]
If $a,b\le0$, then $\alpha_0(a+b)=\Gamma=A=0$.
\item For all signs,
\[
\begin{aligned}
 \alpha_0(a+b)=\Gamma
 &\iff (\forall\gamma<\Gamma)\quad \gamma<a+b\\
 &\iff (\forall\gamma<\Gamma)\quad d(a)+d(b)<\Gamma-\gamma.
\end{aligned}
\]
For $\Gamma=0$ equality is automatic.
For successor $\Gamma$ the test is $d(a)+d(b)<1$.
\item For all signs,
\[
 \alpha_0(a+b)=A
 \iff b\le d(a)\ \text{and}\ (\forall\gamma<A)\quad \gamma-a<b.
\]
If $b\ge0$, only $b\le d(a)$ is needed.
For successor $A$ and arbitrary $b$ the test is $d(a)-1<b\le d(a)$.
\item For $\Gamma>0$ let $\vartheta$ be one copy of the last monomial in its Cantor normal form.
Then
\[
 \alpha_0(a+b)=\Gamma
 \iff (\forall\xi<\vartheta)\quad d(a)+d(b)<\vartheta-\xi.
\]
\end{enumerate}
\end{theorem}
\begin{proof}
By Theorem~\ref{alphanulldef}, $\alpha_0(x)$ is the least ordinal majorizing $x$.
This gives the sign and zero set of $d$, and $\alpha_0(x)=0$ precisely for $x\le0$.
Expanding the deficits gives the identity in (1), whose right side is nonnegative by Theorem~\ref{alphanullprops}(4).

For any ordinal $C$, the equality $\alpha_0(x)=C$ means precisely that $x\le C$ and $\gamma<x$ for every $\gamma<C$.
Take $x=a+b$.
For $C=\Gamma$ the upper bound is automatic and $\Gamma-(a+b)=d(a)+d(b)$, giving (2).
For $C=A$ the upper bound says $b\le d(a)$, and subtracting $a$ gives the lower tests in (3).
When $b\ge0$, every $\gamma<A$ already satisfies $\gamma<a\le a+b$.
At zero there are no lower tests.
At a successor it suffices to test the predecessor $C-1$, giving both strict lower boundaries.

For (4), remove the last copy of $\vartheta$ to obtain $H=\Gamma-\vartheta$.
For every $\xi\le \vartheta$, the ordinary ordinal sum $H+_o\xi$ equals $H+_s\xi$, since no exponent in the remaining head lies below that of $\vartheta$.
Thus $H+_s\xi$ for $\xi<\vartheta$ enumerates the ordinal interval $[H,\Gamma)$.
This family is cofinal below $\Gamma$, with a greatest member when $\vartheta=1$.
Testing (2) there suffices, since every earlier ordinal is below $H$.
Finally $\Gamma-(H+_s\xi)=\vartheta-\xi$.
\end{proof}

The bound for the first plus run does not extend to matching initial segments of several runs.

\begin{theorem}\label{subsums}
For $x\in\sur$ extend the sequence of plus-run lengths by zeros after its last pair or beyond its domain.
Write $\gamma_\mu(x)=\bigoplus_{i\le\mu}\alpha_i(x)$, using ordinary ordinal summation.
For all $a,b\in\sur$ and $\mu\in\ord$,
\[
 \gamma_0(a+b)\le\gamma_0(a)+_s\gamma_0(b),\qquad
 \gamma_\mu(a+b)\le(a+b)^+\le a^++_s b^+.
\]
Already at $\mu=1$ no ordinal-valued function of $\gamma_1(a)$ and $\gamma_1(b)$ bounds $\gamma_1(a+b)$, even for positive inputs with equality in the first inequality.
\end{theorem}
\begin{proof}
The first inequality is Theorem~\ref{alphanullprops}(4).
The cumulative count is the order type of an initial segment of the plus signs.
The total-plus bound is Lemma~3.4(1) of van den Dries and Ehrlich \cite[p.~179]{vdDEhr00}.

For example, the sign sequences of $1/2$, $23/32$ and their sum $39/32$ are $+-$, $+-+-++$ and $++---++$.
Their respective $\gamma_1$ values are $1$, $2$ and $4$.
More generally, for an ordinal $\eta>0$ let $z$ have sign sequence $++---$ followed by $\eta$ plus signs.
Comparing with $++---$ and $++--$ gives $9/8<z<5/4$.
Put $a=1/2$ and $b=z-a$.
Then $5/8<b<3/4$.
The endpoints have sequences $+-+-$ and $+-+$, so $b$ begins with $+-+-+$.
Consequently
\[
 \gamma_1(a)=1,\qquad \gamma_1(b)=2,\qquad
 \gamma_1(a+b)=2+_o\eta.
\]
These output counts are unbounded, although $\alpha_0(a+b)=2=\alpha_0(a)+_s\alpha_0(b)$ throughout.
\end{proof}

\subsection{The $\surd$ pseudo-absolute value}\label{surdpav}
The surd measures complexity by retaining a single leading power of $\omega$ in the Cantor normal form of a birthday.
We first recall three families of nonzero limit ordinals.

\begin{defn}
A gamma ordinal $\gamma$ is additively indecomposable, so $x+_o y<\gamma$ for all $x,y<\gamma$.
A delta ordinal $\delta$ is multiplicatively indecomposable, so $x\cdot_o y<\delta$ for all $x,y<\delta$.
An epsilon ordinal $\epsilon$ satisfies $\omega^\epsilon=\epsilon$.
The operations in these conditions are ordinary ordinal operations.
\end{defn}

\begin{defn}
Set $S(0)=0$.
For a positive ordinal $\xi$ write its Cantor normal form as a finite ordinary ordinal sum of powers of $\omega$ in nonincreasing order, allowing repetitions.
If the first exponent is $\delta$, set $S(\xi)=\omega^\delta$.
Define
\[
 \xi\sim_\Gamma\eta\quad\Longleftrightarrow\quad S(\xi)=S(\eta).
\]
\end{defn}
This is an equivalence relation.
The class of zero is $\{0\}$.
Every other class has least member its common leading monomial, which is $1$ for the positive finite ordinals.

\begin{rem}
The ordinal surd $\surd\xi=S(\xi)$ is the simplest ordinal in $[\xi]_{\sim_\Gamma}$, since simplicity on ordinals agrees with their order.
For $x\in\sur$ put $\rho(x)=S(\iota(x))$.
For every ordinal $\delta$,
\[
 S(\omega^\delta)=\omega^\delta,\qquad
 \rho(x)<\omega^\delta\iff\iota(x)<\omega^\delta.
\]
Indeed $S(\xi)\le\xi$, and if $\xi\ge\omega^\delta$ its leading monomial is at least $\omega^\delta$.
\end{rem}
{The following are some immediate lemma concerning $\surd$:}
{\begin{lem}\label{quasiultrametric} For all $a,b\in \sur$, \[\surd\iota(a+b)\le \max\{\surd\iota a,\surd \iota b\}.\]
\end{lem}}
\begin{proof}
{First, $\iota(a+b)\le \iota(a)+\iota(b)$, from which we derive \[\surd(\iota(a+b))\le \surd(\iota a + \iota b).\]
We see that $\surd(\iota a+\iota(b))= \max\{\surd(\iota a),\surd(\iota b)\}$ follows because $\surd(\iota a+\iota b)$ is the leading term of the Cantor normal form of $\iota a+\iota b$, which by the descending order of the Cantor normal form must belong to either $\iota a$ or $\iota b$, which in turn is $\surd \iota a$ or $\surd \iota b$.}
\end{proof}
{\begin{rem}The argument above, and throughout this dissertation, uses the convention that the Cantor normal form of an ordinal $\alpha$ be written in terms $\omega^{\alpha_i}$ such that $\alpha_i\ge \alpha_{i+1}$ for $i\in N\alpha$, where $N\alpha\in \omega$ denotes the number of summands in the normal form.
These arguments can be modified to handle the alternate conventions where the Cantor normal form consists of terms $\omega^{\alpha_i}n_i$ such that $n_i\in \omega$ and $\alpha_i>\alpha_{i+1}$.
However, it is more convenient to use the former convention, especially when we partition the sign sequence into the constituent parts contributing to each summand.
For example, $\omega\frac{1}{2}$ has the sign sequence $\langle \omega,\omega\rangle.$
It has length $\omega2$, but when analyzing the sequence, we may find it useful to first note that $\omega$ contributes to the first summand of the Cantor normal form, and that the coefficient $\frac{1}{2}$ contributes to the second term.
In contrast, $\omega 2+\pi$ has length $\omega 3$, and we find that the final term in the first convention is contributed entirely by $\pi$.
In the latter convention, we would need to decompose the $n_i$ term, as opposed to examining the $i^{th}$ term of the sum.
\end{rem}}
{We further make the following observation regarding $\surd\iota$:}
{\begin{theorem}\label{surdvalue}$\surd:\ord\to\Gamma"\ord\cup\{0,1\}$ is an extended absolute value, namely:
\begin{enumerate}
    \item $\surd x=0 \iff x=0$;
    \item $\surd xy=\surd x\surd y$;
    \item the triangle inequality holds.
\end{enumerate}
\end{theorem}}
{\begin{proof} \begin{enumerate}
    \item In the reverse direction, if $x=0$, then $\surd 0=0$.
    In the forward direction, if $\surd x=0$, then the leading term of the Cantor normal form is $0$.
    But then $x=0$ since the exponent of the terms of the Cantor normal form are $\omega^{\alpha_i}$ such that $\alpha_i\ge \alpha_{i+1}$ or $0$.
    \item Let $x=\sum \omega^{\alpha_i}$ and $y=\sum \omega^{\beta_j}$.
    Then $\surd xy=\omega^{\alpha_0+\beta_0}=\omega^{\alpha_0}\omega^{\beta_0}=\surd x\surd y.$
    \item This follows by weakening Lemma \ref{quasiultrametric}.
\end{enumerate}\end{proof}}
It remains to be shown that we can extend $\surd$ to an extended absolute value on the surreals by way of $\surd\iota$.
Conditions (1) and (3) are immediate, and so it can be extended to a quasi-metric.
What would need to be shown is that $\surd\iota(xy)=\surd\iota x\surd\iota y$ for all $x,y\in\sur$.
By Theorem \ref{surdvalue}, this follows immediately whenever $\iota (xy)=\iota x\iota(y)$.
However, this will not hold in general.
Consider reciprocals, $x=\omega$ and $y=\omega^{-1}$.
It is known that $\iota x=\omega$ and $\iota y=\omega$, while $\iota xy=1$.
So we have $\surd\iota xy=1<\omega^2=\surd\iota x\surd \iota y$.
So it is clear that $\surd$ can't be extended to an absolute value on $\sur$ by pre-composing with $\iota$.
However, we may be able to prove that it can be extended to a pseudo-absolute value, i.e. that $\surd\iota(xy)\le\surd\iota x\surd \iota y$, and from there, we can use that to study the complexity of surreal-valued functions.
Toward this end, we will need several results:
\begin{theorem}\label{surdred}
\begin{enumerate}
    \item For all $a\in \sur$, there is no pair $b,c\in\sur$ such that $\surd\iota b,\surd\iota c<\surd \iota a$, and $b+c=a$.
    \item For all $a\in \sur$, if $\surd\iota(a)\in \Delta"\ord$, then there is no pair $b,c\in\sur$ such that $\surd\iota b,\surd\iota c<\surd \iota a$, and $bc=a$.
\end{enumerate}
\end{theorem}
\begin{proof}
\begin{enumerate}
    \item This follows immediately from Lemma \ref{quasiultrametric}, since $\surd \iota a<\surd \iota a$ otherwise. 
    \item Put $\alpha=\rho(a)$.
    Since $\alpha$ is a delta ordinal, it is a power of $\omega$.
    The cutoff test gives $\iota(b),\iota(c)<\alpha$.
    By van den Dries and Ehrlich \cite[Corollary~4.4, p.~182]{vdDEhr00}, $\sur(\alpha)$ is a subring, including when $\alpha=\omega$.
    Thus $\iota(bc)<\alpha\le\iota(a)$, and $bc\ne a$.
\end{enumerate}
\end{proof}
By van den Dries and Ehrlich \cite[Lemma~4.1, p.~181]{vdDEhr00}, $\iota(x)\le\iota(\omega^x)\le\omega^{\iota(x)}$ for every $x\in\sur$.
\begin{corollary}\label{surdredcor}
Let $a,b,c\in\sur$ and $\alpha=\rho(a)$.
If $\rho(b),\rho(c)<\alpha$, then
\[
 \rho(\omega^{b+c})<\omega^\alpha\le\omega^{\iota(a)}.
\]
\end{corollary}
\begin{proof}
The hypotheses force $\alpha>0$, so $\alpha$ is a power of $\omega$.
Lemma~\ref{quasiultrametric} gives $\rho(b+c)\le\max\{\rho(b),\rho(c)\}<\alpha$.
Thus $\iota(b+c)<\alpha$.
By the birthday estimate and strict increase of ordinal exponentiation with base $\omega$,
\[
 \rho(\omega^{b+c})\le\iota(\omega^{b+c})
 \le\omega^{\iota(b+c)}<\omega^\alpha\le\omega^{\iota(a)}.
\]
\end{proof}
\begin{theorem}[Product bounds for the surd]\label{surdiotapav}
For all $a,b\in\sur$,
\[\rho(ab)\le\rho(a)\cdot_s\rho(b).\]
Thus $\rho$ is a pseudo-absolute value.
For $a,b\in\sur$ each collected term $t$ in the normal form of $ab$ satisfies $\rho(t)\le\rho(a)\cdot_s\rho(b)$.
Moreover,
\[
 \begin{aligned}
 \rho(ab)&\le\rho(a)\cdot_s\rho(b) &&\text{if }\nu(ab)<\omega,\\
 \rho(ab)&\le\omega\cdot_s\rho(a)^2\cdot_s\rho(b)^2
     &&\text{for arbitrary supports}.
 \end{aligned}
\]
Here products and squares of ordinal bounds use natural arithmetic.

More generally, put $P=\rho(a)\cdot_s\rho(b)$.
Partition the collected nonzero terms of $ab$, in support order, into finitely many consecutive blocks $B_j$.
Let $\lambda_j$ be the order type of $B_j$ and $D_j$ an ordinal upper bound on the birthdays of its individual terms.
Then
\[
 \bigl(\forall j\quad S(\lambda_j)\cdot_s S(D_j)\le P\bigr)
 \quad\Longrightarrow\quad \rho(ab)\le P .
\]
The blocks themselves may be infinite.
\end{theorem}
\begin{proof}
The unrestricted inequality is proved in Section~\ref{addendum:surd-proof}.
The zero criterion and Lemma~\ref{quasiultrametric} give the other pseudo-absolute value conditions.
The following arguments retain independent term, finite-support and block estimates.

Write $u_i=\omega^{a_i}r_i$ and $v_j=\omega^{b_j}s_j$ for the terms of $a$ and $b$.
For an exponent $z$, put $F_z=\{(i,j):a_i+b_j=z\}$.
By the convolution formula of Lemma~C in Section~\ref{pav}, this fiber is finite and its contribution is
\[
 t_z=\sum_{(i,j)\in F_z}u_i v_j
     =\omega^z\sum_{(i,j)\in F_z}r_i s_j.
\]
Omit $t_z$ from the support if the coefficient sum vanishes.

By van den Dries and Ehrlich \cite[Proposition~3.6 and Lemma~4.2(2), pp.~180--181]{vdDEhr00},
\[
 \iota(u_i v_j)\le\iota(u_i)\cdot_s\iota(v_j)
                 \le\iota(a)\cdot_s\iota(b).
\]
Apply the monotone map $S$ and Theorem~\ref{surdvalue} to obtain $\rho(u_i v_j)\le\rho(a)\cdot_s\rho(b)$.
By Lemma~\ref{quasiultrametric} the same holds for the finite sum $t_z$.
When the output support is finite, sum the surviving terms and apply the lemma again.
An empty sum has surd zero, covering zero factors and complete cancellation.

For arbitrary supports, the weak product estimate \cite[Corollary~4.3, p.~181]{vdDEhr00} gives $\iota(ab)\le\omega\cdot_s\iota(a)^2\cdot_s\iota(b)^2$.
Apply $S$ and use $S(\omega)=\omega$.

For the block assertion let $w_j$ be the difference of the normal form truncations at the end and beginning of $B_j$.
Its normal form consists of exactly the collected terms of that block.
By \cite[Lemma~4.2(3), p.~181]{vdDEhr00},
\[
 \iota(w_j)\le\lambda_j\cdot_s D_j,\qquad
 \rho(w_j)\le S(\lambda_j)\cdot_s S(D_j).
\]
The truncation differences telescope to $ab$.
Apply Lemma~\ref{quasiultrametric} to this finite sum.
In particular one can isolate finitely many exceptional terms as singleton blocks, using the collected-term bound for those blocks.
\end{proof}

Proposition~\ref{prop:residual-length} gives an independent proof of the individual term estimate.
Proposition~\ref{prop:uniform-product-prefix} reduces the general question to one uniform finite multiple bounding all proper collected prefixes.

For nonzero factors put $P=\rho(a)\cdot_s\rho(b)=\omega^\delta$.
The unrestricted result gives $\iota(ab)<P\cdot_o\omega$ and hence one finite multiplier bounding every proper collected prefix.
The stronger birthday estimate $\iota(ab)\le\iota(a)\cdot_s\iota(b)$ remains open.

In the following chapters, when the argument is a surreal number, we abbreviate $\surd\iota(x)$ by $\surd x$, that is, $\rho(x)$.
On ordinal arguments the two conventions agree since $\iota(\xi)=\xi$.
\pagebreak

\section{The Veblen hierarchy and Veblen rank}\label{Veblen}
Our primary interest is the analysis of genetic functions.
Given a recursive construction by games, how does the choice of the simplest number between the evaluated options control the birthday of the output?
We seek a bound from the construction itself, so that we can tell where to truncate the surreal tree and still evaluate the function.
First, we recall the general fixed point theorems of \cite{Gonshor} (Theorems 9.4 and 9.4a), summarized below as the following theorem:
\begin{theorem}\label{generalfixedpoint}
Suppose $f\colon \sur\to \sur$ satisfies the following properties:
\begin{enumerate}
    \item For all $a\in\sur,$ $f(a)$ is a power of $\omega$;
    \item $a<b\Rightarrow f(a)<f(b)$;
    \item There are two fixed sets $C$ and $D$ such that whenever $a=G|H$, such that $G$ contains no maximum and $H$ contains no minimum, then $f(a)=(C\cup f(G))|(D\cup f(H))$.
\end{enumerate}
Then the function $g$ defined by \[g(b):=\game{f^{(n)}(C), f^{(n)}(2g(b^L))}{f^{(n)}(D),f^{(n)}(\frac{1}{2}g(b^R))}\] is onto the set of all fixed points of $f$ and satisfies the above hypotheses with respect to the sets $f^{(n)}(C)$ and $f^{(n)}(D)$, where $f^{(n)}$ denotes the $n^{th}$ iterate of $f$.\\
Furthermore, there is a $\ord$-length family of functions $f_\alpha$ satisfying all three conditions, such that $f_0=f$ and for $\alpha>0$, $f_\alpha$ is onto the set of all common fixed points of $f_\beta$ for $\beta\in\alpha$ and satisfies condition (iii) with respect to the sets $h(C)$ and $h(D)$ where $h$ runs through all finite compositions of $f_\beta$ for $\beta\in \alpha$.\end{theorem}
We use the Veblen hierarchy, first described in \cite{VeblenContinuousIF}, to measure this growth.
\begin{defn}
A normal ordinal valued function $\varphi_0$ is any continuous (with respect to the order topology) strictly increasing ordinal valued function.
Given a normal function $\varphi_0$, the \textbf{Veblen functions}\index{Veblen functions} with respect to $\varphi_0$ are the sequence of functions $\langle \varphi_\alpha\colon \alpha\in\ord\rangle$ such that each $\varphi_\alpha$ enumerates the common fixed points of $\varphi_\beta$ for every $\beta\in \alpha$.
The \textbf{Veblen hierarchy}\index{Veblen hierarchy} is the class of functions $\langle \varphi_\alpha\colon \alpha\in\ord\rangle$ generated by $\varphi_0(x)=\omega^x$.\\
Finally, we have the following ordering on the Veblen hierarchy:
\[\varphi_{\alpha}(\beta)<\varphi_\gamma(\delta)\iff (\alpha=\gamma\land \beta<\delta)\lor(\alpha<\gamma\land \beta<\varphi_\gamma(\delta))\lor(\alpha>\gamma\land \varphi_\alpha(\beta)<\delta))\]
\end{defn}
We distinguish the ordinal functions $\varphi_\alpha$ from the surreal maps $\Phi_\alpha$ obtained in Theorem~\ref{generalfixedpoint} from $\Phi_0(x)=\omega^x$, $C=\{0\}$ and $D=\varnothing$.
After Corollary~\ref{cor:bvr-veblen-calibration} we prove the birthday estimate for these maps and check their genetic presentations.
The two arguments address different questions.
The first controls the outputs on whole trees.
The second exhibits a stage at which each map is available.

We define both ranks for every total unary Class function $f:\sur\to\sur$.
The \textbf{Veblen rank} is the dissertation's original fixed-epsilon-input growth rank.
The new \textbf{Berenbeim--Veblen rank} measures preservation of Veblen-height trees.
Both depend only on the values of $f$.
We can therefore ask for either rank before we know how to construct $f$ genetically.
Even a computation of both ranks leaves us to exhibit an admissible recursion and prove that the simplest output is independent of the presentation of the input.
For example, in Section~\ref{sec:atomic-maps} we give individual genetic presentations of $\kappa$ and $\lambda$ and compute their ranks separately.

For an arbitrary total function the global ranks may be unbounded.
For the individual adjunctions of Section~\ref{geneticdefinable} we obtain more.
Corollary~\ref{genebounds} derives a common ordinal preservation bound for a set of successful construction codes with their well-founded dependencies, specified primitive bounds and total joint evaluation.
For a single such unary construction this bounds both global ranks.
The bound may depend on the construction.
We shall also ask what further hypotheses give tameness in the sense of Fornasiero and when a tree closed under the operations contains witnesses to formulas.
Throughout, $\sur(\vartheta)=\{x:\iota(x)<\vartheta\}$ has a strict length cutoff and is a set for each ordinal $\vartheta$.
The functions are Classes in the framework of Section~\ref{prelim:mtwithclasses}; predicates such as $P_f$ below are abbreviations, not additional Class objects.
All successors and sums of rank indices are ordinary ordinal operations.
For higher arities the same corollary treats preservation on finite Cartesian powers.

\begin{defn}\label{def:berenbeim-veblen-rank}
For a total unary Class function $f:\sur\to\sur$, abbreviate
\[
 P_f(\alpha,\gamma)\quad\Longleftrightarrow\quad
 f\bigl(\sur(\varphi_{\alpha+1}(\gamma))\bigr)
 \subseteq\sur(\varphi_{\alpha+1}(\gamma)).
\]
The \textbf{partial Berenbeim--Veblen rank}%
\index{Berenbeim--Veblen rank!partial} is
\[
 BVR(f,\gamma)=\sup\{\beta+1:\neg P_f(\beta,\gamma)\}.
\]
The empty supremum is $0$.
If the failure indices are not ordinal-bounded, write $BVR(f,\gamma)=\ord$; $\ord$ is an unbounded-rank marker, not an ordinal.
Equivalently, when an ordinal bound exists,
\[
 BVR(f,\gamma)=\min\{\alpha:\forall\beta\ge\alpha\ P_f(\beta,\gamma)\}.
\]
Its inductive presentation is
\begin{enumerate}
 \item $BVR(f,\gamma)\ge0$;
 \item for limit $\lambda$, $BVR(f,\gamma)\ge\lambda$ if and only if $BVR(f,\gamma)\ge\eta$ for every $\eta<\lambda$;
 \item $BVR(f,\gamma)\ge\alpha+1$ if and only if there are $\beta\ge\alpha$ and $x\in\sur(\varphi_{\beta+1}(\gamma))$ such that $f(x)\notin\sur(\varphi_{\beta+1}(\gamma))$.
\end{enumerate}
Define the global \textbf{Berenbeim--Veblen rank}%
\index{Berenbeim--Veblen rank} by
\[
 BVR(f)=\sup_{\gamma\in\ord}BVR(f,\gamma),
\]
again using $\ord$ when no ordinal bound exists.
Comparisons with the marker put every ordinal below $\ord$.
\end{defn}

\begin{proof}[Equivalence of the descriptions]
For an ordinal $a$, the displayed supremum is at most $a$ exactly when there is no failed test at an index $\beta\ge a$.
This proves the partial minimum formula and the inductive clauses, including the quantified successor clause.
A first successful test alone does not suffice.

Write $Q_f(a)$ for $\forall\gamma\,P_f(a,\gamma)$.
If $a<b$ and $\vartheta=\varphi_{b+1}(\gamma)$, the Veblen fixed-point identities give $\varphi_{a+1}(\vartheta)=\vartheta$.
Applying $Q_f(a)$ at parameter $\vartheta$ proves $P_f(b,\gamma)$.
Thus global preservation is upward closed in its index.
Consequently $Q_f(a)$ holds if and only if every partial tail rank is at most $a$, and hence
\[
 BVR(f)=\min\{a:\forall\gamma\ P_f(a,\gamma)\}
\]
whenever either side is ordinal-bounded.
Otherwise both descriptions have the marker $\ord$.
\end{proof}

\begin{defn}\label{def:veblen-rank}
The \textbf{partial Veblen rank}\index{Veblen rank!partial} is the dissertation's original fixed-input growth rank:
\[
 \begin{aligned}
 VR(f,\gamma)&=\min\{\alpha:
 f(\sur(\epsilon_\gamma))\subseteq
 \sur(\varphi_{\alpha+1}(\gamma))\},\\
 VR(f)&=\sup_{\gamma\in\ord}VR(f,\gamma).
 \end{aligned}
\]
The original inductive clauses are retained under this name:
\begin{enumerate}
 \item $VR(f,\gamma)\ge0$;
 \item for limit $\lambda$, $VR(f,\gamma)\ge\lambda$ if and only if $VR(f,\gamma)\ge\eta$ for all $\eta<\lambda$;
 \item $VR(f,\gamma)\ge\alpha+1$ if and only if there exists $x\in\sur(\epsilon_\gamma)$ with $\surd f(x)\ge\varphi_{\alpha+1}(\gamma)$.
\end{enumerate}
Here the original $\surd$ test is equivalent to the length-cutoff test at these epsilon heights.
Indeed the leading Cantor monomial of a length is below an epsilon ordinal $\vartheta$ exactly when the length is below $\vartheta$.
The global unbounded-rank convention is the same as for $BVR$.
Original quotations using $VR$ refer to this construction.
In particular, the existing Lean declarations named \texttt{VR}, \texttt{PVR}, \texttt{Bound} and \texttt{PartialBound} in \texttt{FV\_materials/B060} formalize VR; they are not proofs about the new Berenbeim--Veblen rank.
\end{defn}

\begin{revisioncorollary}\label{cor:bvr-partial-function}
For a total unary Class function $g$, the assignment $BVR_g:\gamma\mapsto BVR(g,\gamma)$ is single-valued, with values in the ordinals together with the marker $\ord$.
It is an ordinal-valued Class function if all its partial ranks are ordinals; in particular this holds if $BVR(g)$ is an ordinal.
\end{revisioncorollary}
\begin{proof}
The partial supremum definition gives a unique ordinal or the specified marker.
An ordinal global bound bounds each partial supremum.
Unlike VR, BVR tests a tail of growing input trees, so the fact that one input tree is a set does not prove ordinal-valuedness of all BVR partials.
\end{proof}
\begin{prop}\label{pvrisafunction}
For every total unary Class function $g$, the assignment
\[
 VR_g:\gamma\mapsto VR(g,\gamma)
\]
is an ordinal-valued Class function.
\end{prop}
\begin{proof}
Class replacement makes $g(\sur(\epsilon_\gamma))$ a set.
Its lengths have an ordinal bound.
For fixed $\gamma$, the cutoffs $\varphi_{\alpha+1}(\gamma)$ are nondecreasing and cofinal in the ordinals as $\alpha$ varies, so there is a least successful cutoff.
This argument does not imply an ordinal bound uniform in $\gamma$.
\end{proof}

\begin{revisioncorollary}\label{cor:bvr-profile-dichotomy}
If all the partial ranks of $g$ are ordinals, $BVR_g$ has either an $\ord$-length constant subsequence or an $\ord$-length strictly increasing subsequence.
\end{revisioncorollary}
\begin{proof}
More generally let $u:\ord\to\ord$ be a Class function.
If some fiber is a proper Class, its increasing enumeration gives a constant subsequence.
Otherwise every fiber is a set.
At stage $i$, after choosing indices $a_j$ for $j<i$, put
\[
 A_i=\sup_{j<i}(a_j+1),\qquad
 B_i=\sup_{j<i}(u(a_j)+1),\qquad
 F_i=\{\eta:u(\eta)<B_i\}.
\]
The set-indexed union of the fibers below $B_i$ is a set, so $F_i$ is a set.
Choose
\[
 a_i=\max\{A_i,\sup_{\eta\in F_i}(\eta+1)\},\qquad b_i=u(a_i).
\]
Then $a_i\notin F_i$, so $b_i\ge B_i$.
For $j<i$ we obtain $a_j<a_i$ and $b_j<b_i$, as required.
Empty suprema at stage $0$ are $0$.
\end{proof}
\begin{prop}\label{vrpseudomono}
The ordinal-valued profile $VR_g$ always has the same subsequence dichotomy.
\end{prop}
\begin{proof}
Apply the preceding argument using Proposition~\ref{pvrisafunction}.
\end{proof}

\begin{revisioncorollary}\label{cor:bvr-set-image}
If all $BVR(g,\gamma)$ are ordinals, $BVR(g)$ is an ordinal if and only if $BVR_g"\ord$ is a set.
\end{revisioncorollary}
\begin{proof}
A set of ordinals has an ordinal supremum.
Conversely an ordinal global bound places the entire image in a set of ordinals.
The ordinal-valuedness hypothesis prevents confusing the marker $\ord$ with an ordinal in this argument.
\end{proof}
\begin{corollary}\label{vrsetimage}
$VR(g)$ is an ordinal if and only if $VR_g"\ord$ is a set.
\end{corollary}
\begin{proof}
VR partial ranks are always ordinals, so the same supremum argument applies.
\end{proof}

We will use the following closure facts at every epsilon ordinal $\vartheta$.
The set $\sur(\vartheta)$ is a subring of $\sur$: an epsilon ordinal is multiplicative, so this follows from van den Dries and Ehrlich's \cite[Corollary~4.4, p.~182]{vdDEhr00}.
Their \cite[Corollary~5.5, p.~187]{vdDEhr00} also gives closure under $\exp$.
These are the 2001 journal statements, read with the authors' \cite[p.~295]{vdDEhr01Erratum}.
The subring result precedes and does not use the incorrect Lemma~4.5.
The published correction changes estimates used in the exponential argument but preserves the closure theorem.
Thus the multiplication closure used below is closure under surreal multiplication, without assuming a sharp product-length estimate.

\begin{revisioncorollary}\label{cor:bvr-rank-zero}
Identity, negation, $\exp$ and $x\mapsto\omega^x$ have Berenbeim--Veblen rank $0$.
For any total unary $f$, $BVR(f)=0$ if and only if $f$ preserves every $\sur(\epsilon_\gamma)$.
\end{revisioncorollary}
\begin{proof}
Each $\vartheta=\varphi_{\beta+1}(\gamma)$ is an epsilon ordinal.
Identity and negation preserve length, while $\iota(\omega^x)\le\omega^{\iota(x)}<\vartheta$ for $\iota(x)<\vartheta$.
The cited exponential closure applies at each such $\vartheta$.
The final equivalence is the global preservation characterization at level $0$, since $\varphi_1(\gamma)=\epsilon_\gamma$.
Addition and multiplication as operations of two arguments require the separate finite-arity convention; the unary arithmetic closure arguments are stated below.
\end{proof}
\begin{prop}\label{vrk0funcs}
Identity, negation, $\exp$ and $x\mapsto\omega^x$ have Veblen rank $0$.
For any total unary $f$, $VR(f)=0$ if and only if $f$ preserves every $\sur(\epsilon_\gamma)$.
\end{prop}
\begin{proof}
Identity, negation and $x\mapsto\omega^x$ preserve each epsilon-height tree by the same length bounds, and $\exp$ does by the cited closure theorem.
The equivalence is exactly the VR definition with $\varphi_1(\gamma)=\epsilon_\gamma$.
\end{proof}

\begin{theorem}\label{Veblenfunctionveblenranks}
Suppose the total surreal extension $\varphi_\alpha$ agrees with the ordinal Veblen function on ordinals and satisfies the full-surreal length estimate
\begin{equation}\label{eq:veblen-length-hypothesis}
 \iota(\varphi_\alpha(x))\le\varphi_\alpha(\iota(x))
 \qquad(x\in\sur).
\end{equation}
Then
\[
 VR(\varphi_\alpha)=VR(\varphi_\alpha,0)=\alpha,
 \qquad VR(\varphi_\alpha,\gamma)\le\alpha.
\]
\end{theorem}
\begin{proof}
Put $\vartheta=\varphi_{\alpha+1}(\gamma)$.
We have $\epsilon_\gamma\le \vartheta$ and $\varphi_\alpha(\vartheta)=\vartheta$, so the length hypothesis bounds every output from $\sur(\epsilon_\gamma)$ strictly below $\vartheta$.
If $b<\alpha$, the input $0$ has output $\varphi_\alpha(0)\ge\varphi_{b+1}(0)$, excluding the VR bound $b$ at parameter $0$.
\end{proof}
\begin{revisioncorollary}\label{cor:bvr-veblen-calibration}
Under the hypotheses of Theorem~\ref{Veblenfunctionveblenranks},
\[
 BVR(\varphi_\alpha)=BVR(\varphi_\alpha,0)=\alpha,
 \qquad BVR(\varphi_\alpha,\gamma)\le\alpha.
\]
\end{revisioncorollary}
\begin{proof}
If $\beta\ge\alpha$, then $\alpha<\beta+1$, and $\vartheta=\varphi_{\beta+1}(\gamma)$ is fixed by $\varphi_\alpha$.
For $\iota(x)<\vartheta$, the hypothesis and strict increase give $\iota(\varphi_\alpha(x))\le\varphi_\alpha(\iota(x))<\vartheta$.
This proves the upper bounds.
If $s<\alpha$, then $s+1\le\alpha$.
The input $0$ lies below $\varphi_{s+1}(0)$ in length, whereas its output is the ordinal $\varphi_\alpha(0)\ge\varphi_{s+1}(0)$.
Thus every test at $s<\alpha$ fails at parameter $0$, proving the lower bound.
\end{proof}
\medskip
\phantomsection\label{proof:gonshor-veblen}
\noindent\textbf{Application to Gonshor's hierarchy.}
For every ordinal $\alpha$ the map $\Phi_\alpha$ is genetic and satisfies the two hypotheses of Theorem~\ref{Veblenfunctionveblenranks}.
In particular,
\[
 VR(\Phi_\alpha)=VR(\Phi_\alpha,0)
 =BVR(\Phi_\alpha)=BVR(\Phi_\alpha,0)=\alpha .
\]
We first establish the hypotheses, then verify admission and give bounds on generation.

\medskip
\noindent\emph{The cuts.}
Write $W(x)=\omega^x$.
For $\alpha>0$ let $\mathcal W_\alpha$ be the set of finite words in indices $\beta<\alpha$.
Write $w(t)$ for the corresponding composition of the $\Phi_\beta$ at $t$, with the empty word acting as the identity.
Gonshor's construction \cite[Theorems~9.4 and~9.4a, pp.~124--129]{Gonshor} gives
\[
 \Phi_\alpha(x)=
 \game{w(0),\,w(2\Phi_\alpha(x^L))}
      {w(\Phi_\alpha(x^R)/2)}
 \qquad(w\in\mathcal W_\alpha).
\]
The two Left families range independently.
We start with canonical options.
The maps are strictly increasing and the values of $\Phi_\alpha$ are common fixed points of all earlier maps.
In particular they are positive monomials, since $W$ fixes them.
The empty word can be included even when only nonempty words are used initially.
For any such fixed point $e$, monomial dominance gives $2e<W(2e)$ and $W(e/2)<e/2$, and $0<W(0)$.

\medskip
\noindent\emph{Birthdays and ordinal inputs.}
We prove together, by induction on $\alpha$, that
\[
 \iota(\Phi_\alpha(x))\le\varphi_\alpha(\iota(x))\quad(x\in\sur),
 \qquad
 \Phi_\alpha(\xi)=\varphi_\alpha(\xi)\quad(\xi\in\ord).
\]
All operations on ordinal indices here are ordinary ordinal operations.
For $\alpha=0$ the length bound is Lemma~4.1 of van den Dries and Ehrlich \cite[p.~181]{vdDEhr00}.
On an ordinal $\xi$ the omega cut has no Right options.
By induction on $\xi$ its Left options are $0$ and the finite multiples of $\omega^\eta$ for $\eta<\xi$.
The least ordinal strictly above them is $\omega^\xi$, also for $\xi=0$.

Fix $\alpha>0$ and induct on $\xi=\iota(x)$.
Put $\vartheta=\varphi_\alpha(\xi)$.
This epsilon number is fixed by each $\varphi_\beta$ for $\beta<\alpha$.
By the outer induction, if $\iota(t)<\vartheta$, then
\[
 \iota(\Phi_\beta(t))\le\varphi_\beta(\iota(t))
 <\varphi_\beta(\vartheta)=\vartheta .
\]
Thus every finite word preserves $\sur(\vartheta)$.
The inner induction puts the recursive values on the canonical options of $x$ in $\sur(\vartheta)$ by strict increase of $\varphi_\alpha$.
This tree is a field by \cite[Corollary~4.9, p.~184]{vdDEhr00}, read with \cite[pp.~295--297]{vdDEhr01Erratum}.
It contains $0,2,1/2$.
Hence all options in the displayed cut have birthday $<\vartheta$.
The birthday of the simplest separator is at most the supremum of the successor birthdays of these options, which is at most $\vartheta$.
This argument includes limit $\alpha$ and permits the birthdays of the options to be cofinal in $\vartheta$.

For ordinal input $\xi$ the Right side is empty, so the value is an ordinal.
By ordinal agreement at the earlier indices, this value is a common ordinal fixed point.
The increasing sequence of these values has its $\xi$-th member at least $\varphi_\alpha(\xi)$, the $\xi$-th member of the increasing enumeration of all such points.
The length bound gives the opposite inequality, since an ordinal is its own birthday.
This completes the induction.

\medskip
\noindent\emph{Joint evaluation.}
For any ordinal $\alpha$ and any set of input birthdays choose $\upsilon=\varphi_{\alpha+1}(\eta)$ above them all.
For $\beta\le\alpha$ the preceding argument works inside $\sur(\upsilon)$, since $\varphi_\beta(\upsilon)=\upsilon$.
More explicitly, form a table on $(\alpha+1)\times\sur(\upsilon)$ by set recursion on the index and then on birthdays below $\upsilon$.
At each index Gonshor's cut gives the canonical values, and the same birthday induction keeps all calls, intermediate arguments and results in the table's domain of inputs.
The tables agree on overlaps by uniqueness of the recursion.
Thus evaluation at $(\beta,x)$ is defined by any sufficiently large table.
This gives a joint evaluation Class by set recursion and replacement.
For each $\alpha$ the words, their term codes and the two evaluated sides at any set representation are sets.

\medskip
\noindent\emph{Genetic admission.}
The omega cut of Section~\ref{ordinalzoo} uses the constant Left term $0$, the terms $nW(v)$ on Left options and $2^{-n}W(u)$ on Right options, for positive integers $n$.
These terms are available over $S_0$ with $W$ as the one new symbol.
Their order and uniformity follow from \cite[Theorem~5.2 and its corollary, pp.~55--56]{Gonshor}.

For $\alpha>0$ suppose all earlier maps are available in the pool of Section~\ref{generationsandancestors}.
Adjoin the single symbol $f=\Phi_\alpha$ using \eqref{genetic:finite-arity-adjunction}.
In $c_1+c_2 h(c_3x+c_4)$ take $h=w$, $c_1=c_3=0$, $c_2=1$ and, respectively,
\[
 c_4=0,\qquad c_4=2f(v),\qquad c_4=\tfrac12 f(u).
\]
Here $v$ is a Left slot and $u$ a Right slot.
The first term uses neither slot, and each of the others uses only its own slot.
A missing side therefore removes only the terms needing that side.
The scalar $1/2$ belongs to the ground field.
Only $f$ recurses, and its canonical calls have strictly smaller birthdays.

Now let $x=\game{L}{R}$ be any set representation, evaluated after the canonical recursion.
Put $a=f(x)$.
For $v\in L$ the distinct monomials $f(v)<a$ give $2f(v)<a$.
For $u\in R$ we likewise have $a<f(u)/2$.
Each word is increasing and fixes $a$, so
\[
 w(0)<a,\qquad w(2f(v))<a,\qquad a<w(f(u)/2)
\]
whenever the indicated slots exist.
By inverse cofinality each canonical Left option of $x$ is bounded above by some $v\in L$ and each canonical Right option is bounded below by some $u\in R$.
The corresponding terms are increasing in their slots.
Hence the new Left values are cofinal in the original Left values and the new Right values coinitial in the original Right values.
The constant terms are unchanged.
Together with the inequalities this gives the same simplest separator $a$, and inverse cofinality at $a$ gives \eqref{genetic:canonical-output-cofinality} \cite[Theorems~2.6 and~2.9, pp.~10, 12]{Gonshor}.
This proves uniformity of the value as required by Theorem~\ref{equivuniformity}.

At $\alpha=1$ this construction agrees with the epsilon map in Section~\ref{ordinalzoo}.
For an epsilon value $e$,
\[
 e+1<2e<W(e+1),\qquad W(e-1)<e/2<e-1 .
\]
Indeed $W(e+1)=e\omega$ and $W(e-1)=e/\omega$ in the surreal field.
Iteration by $W$ therefore makes the two Left families mutually cofinal and the two Right families mutually coinitial.
The constant iterates differ by a shift since $W(0)=1$.
Induction on canonical options gives equality of values \cite[pp.~122--125]{Gonshor}.

\medskip
\noindent\emph{Generation and ranks.}
Take $d_0=1$ and $d_\alpha=\sup_{\beta<\alpha}(d_\beta+1)$ for $\alpha>0$.
If $\Phi_\beta\in S_{d_\beta}$ for $\beta<\alpha$, each nonempty word is available at the largest of the finitely many stages it uses, by closure under composition.
That stage is strictly below $d_\alpha$.
The identity is in $S_0$.
Thus the preceding adjunction is over $S^{d_\alpha}$ and gives $\Phi_\alpha\in S_{d_\alpha}$.
Ordinal induction yields
\[
 \gimel(\Phi_\alpha)\le d_\alpha=
 \begin{cases}
  \alpha+1,&\alpha<\omega,\\
  \alpha,&\alpha\ge\omega .
 \end{cases}
\]
In particular $d_\omega=\sup_{n<\omega}(n+2)=\omega$.
Whether these stages are least among all presentations remains open.

Applying Theorem~\ref{Veblenfunctionveblenranks} and Corollary~\ref{cor:bvr-veblen-calibration} proves the rank equalities above.
At arbitrary $\gamma$ both partial ranks are at most $\alpha$.
For $H=\varphi_2(0)=\epsilon_H$, the estimate $\iota(\Phi_1(x))\le\epsilon_{\iota(x)}<H$ for $\iota(x)<H$ gives $VR(\Phi_1,H)=0$, whereas $VR(\Phi_1,0)=1$.
Preservation of these trees under the maps leaves the reflection of witnesses for formulas in the expanded language to be proved separately.

\begin{revisioncorollary}\label{cor:bvr-constants}
For a constant function $C_c(x)=c$,
\[
 BVR(C_c,\gamma)=\min\{a:\iota(c)<\varphi_{a+1}(\gamma)\},
 \qquad BVR(C_c)=BVR(C_c,0).
\]
Its partial profile is nonincreasing and eventually $0$.
\end{revisioncorollary}
\begin{proof}
For a constant, preservation is equivalent to membership of its value in the output tree.
At fixed $\gamma$ the heights are nondecreasing and cofinal in the index, so once successful all later tests succeed.
Increasing $\gamma$ increases each height, proving monotonicity and the global maximum at $0$.
Eventually $\epsilon_\gamma>\iota(c)$, giving rank $0$.
\end{proof}
\begin{prop}\label{prop:vr-constants}
For a constant function $C_c$,
\[
 \begin{aligned}
 VR(C_c,\gamma)&=\min\{a:\iota(c)<\varphi_{a+1}(\gamma)\},\\
 VR(C_c)&=VR(C_c,0).
 \end{aligned}
\]
The partial profile is nonincreasing and eventually $0$.
For constant functions, the partial and global BVRs equal the corresponding VRs.
\end{prop}
\begin{proof}
The displayed cutoffs agree with those in Corollary~\ref{cor:bvr-constants}, so the same membership argument gives equality of the ranks.
In particular, $BVR(C_{\epsilon_0})=VR(C_{\epsilon_0})=1$.
\end{proof}

\begin{revisioncorollary}\label{cor:bvr-additive}
For total unary surreal Class functions $f,g$, both partially and globally,
\[
 \begin{aligned}
 BVR(f+g,\gamma)&\le\max\{BVR(f,\gamma),BVR(g,\gamma)\},\\
 BVR(f+g)&\le\max\{BVR(f),BVR(g)\}.
 \end{aligned}
\]
Also $BVR(-f,\gamma)=BVR(f,\gamma)$ and $BVR(-f)=BVR(f)$.
\end{revisioncorollary}
\begin{proof}
Each tested height $\vartheta$ is an epsilon ordinal.
The length bound $\iota(u+v)\le\iota(u)\mathbin{\oplus}\iota(v)$ uses the natural ordinal sum, which remains below $\vartheta$ when both arguments are below $\vartheta$.
Thus $\sur(\vartheta)$ is addition-closed.
Above the maximum of the two partial tail ranks both outputs lie in this same tree, so their sum lies there too.
Take suprema for the global assertion.
If a right-hand rank is $\ord$, the inequality is automatic.
Negation preserves length in both directions.
No pointwise estimate by $\varphi_{BVR(f)}(\iota(x))$ is used.
\end{proof}
\begin{lem}\label{vrkadditive}
For total unary $f,g$,
\[
 \begin{aligned}
 VR(f+g,\gamma)&\le\max\{VR(f,\gamma),VR(g,\gamma)\},\\
 VR(f+g)&\le\max\{VR(f),VR(g)\}.
 \end{aligned}
\]
Negation preserves both partial and global VR.
\end{lem}
\begin{proof}
For $m=\max\{VR(f,\gamma),VR(g,\gamma)\}$ both outputs on the fixed input $\sur(\epsilon_\gamma)$ lie below the epsilon height $\varphi_{m+1}(\gamma)$.
Addition closure of that output tree proves the partial bound directly; take suprema.
This proof does not infer a sharp VR bound from the global bridge.
\end{proof}

\begin{revisioncorollary}\label{cor:bvr-multiplicative}
For total unary functions $f,g$,
\[
 \begin{aligned}
 BVR(fg,\gamma)&\le\max\{BVR(f,\gamma),BVR(g,\gamma)\},\\
 BVR(fg)&\le\max\{BVR(f),BVR(g)\}.
 \end{aligned}
\]
\end{revisioncorollary}
\begin{proof}
On each tree above the maximum tail bound both factors have values in that tree.
Its height is an epsilon ordinal, so the subring closure proved above puts their surreal product in the same tree.
The partial bound and then its global supremum follow.
A marker on the right makes the inequality automatic.
\end{proof}
\begin{lem}\label{vrkmultiplicative}
For total unary functions $f,g$,
\[
 \begin{aligned}
 VR(fg,\gamma)&\le\max\{VR(f,\gamma),VR(g,\gamma)\},\\
 VR(fg)&\le\max\{VR(f),VR(g)\}.
 \end{aligned}
\]
\end{lem}
\begin{proof}
Put $m=\max\{VR(f,\gamma),VR(g,\gamma)\}$, which is an ordinal.
Both factors on the fixed epsilon input slice have values in $\sur(\varphi_{m+1}(\gamma))$.
Its height is an epsilon ordinal, so subring closure puts their surreal product in this same output tree.
This proves the partial bound directly; taking suprema proves the global bound.
The argument uses VR's fixed-input estimates rather than inferring the bound from the global bridge.
\end{proof}

\begin{revisioncorollary}\label{cor:bvr-polynomial}
For a finite polynomial $p(x)$ in $x$, constant functions $C_{c_j}$ and values of total unary functions $g_i(x)$,
\[
 BVR(p)\le\max\bigl(\{0\}\cup\{BVR(g_i),BVR(C_{c_j}):
                    g_i,c_j\text{ occur in }p\}\bigr).
\]
The same bound holds at each partial parameter with partial ranks.
\end{revisioncorollary}
\begin{proof}
Identity has rank $0$.
Apply the additive and multiplicative bounds to the finitely many products and sums defining $p$.
Only the finitely many functions and constants actually occurring are used.
\end{proof}
\begin{prop}\label{vrkpoly}
The same polynomial bound holds with $VR$ in place of $BVR$.
\end{prop}
\begin{proof}
Use Lemmas~\ref{vrkadditive} and~\ref{vrkmultiplicative}.
This is a polynomial in pointwise values; arbitrary nested compositions require the different bound in Lemma~\ref{vrkcomp}.
\end{proof}

\begin{revisioncorollary}\label{cor:bvr-composition}
For total unary $f,g$, both partially and globally,
\[
 \begin{aligned}
 BVR(f\circ g,\gamma)&\le\max\{BVR(f,\gamma),BVR(g,\gamma)\},\\
 BVR(f\circ g)&\le\max\{BVR(f),BVR(g)\}.
 \end{aligned}
\]
\end{revisioncorollary}
\begin{proof}
Above the maximum of the two partial tail ranks, $g$ and $f$ both preserve every tested tree.
Their composite preserves it as well.
Taking suprema proves the global bound.
A marker on the right makes the inequality automatic; it makes no claim that the composite has unbounded rank.
\end{proof}
\begin{lem}\label{vrkcomp}
For total unary functions with ordinal global VR bounds $a,b$, put $M=\max\{a,b\}$.
If $VR(f)\le a$ and $VR(g)\le b$, then
\[
 VR(f\circ g)\le M+1.
\]
Every finite composition word in functions of VR at most $M$ has VR at most $M+1$; if all generators have VR $0$, every word has VR $0$.
\end{lem}
\begin{proof}
For $\vartheta=\varphi_{M+2}(\gamma)$, both $\epsilon_\vartheta=\vartheta$ and $\varphi_{M+1}(\vartheta)=\vartheta$.
The VR bounds applied at parameter $\vartheta$ show that both functions preserve $\sur(\vartheta)$.
Any finite word therefore preserves it.
Restricting its input to $\sur(\epsilon_\gamma)\subseteq\sur(\vartheta)$ gives VR at most $M+1$.
For zero bounds, every generator preserves the original epsilon input slice itself, so every word does also.
The argument requires global VR bounds, not merely the partial bounds at one parameter.
\end{proof}
The original VR maximum rule is false.
Explicitly, let $H=\varphi_2(0)$, $K=\varphi_2(H)$, $p(x)=H\chi_{\ge\epsilon_0}(x)$ and $q(x)=K\chi_{\ge H}(x)$.
Then $VR(p)=VR(q)=1$ but $VR(q\circ p)=2$: the composite sends the admitted input $\epsilon_0\in\sur(\epsilon_1)$ to $K>\varphi_2(1)$, while every output is below $\varphi_3(0)$.
For $p$, rank $0$ fails at parameter $1$, and its nonzero outputs are below $\varphi_2(\gamma)$ for $\gamma>0$.
For $q$, it vanishes on the epsilon slice when $\gamma\le H$; for $\gamma>H$ its output $K$ is below $\varphi_2(\gamma)$, while rank $0$ fails at $\gamma=H+1$.
The strict-cutoff checks and the replacement VR bounds have existing Lean proofs under the original names; they do not refute the new BVR lemma.

\begin{revisioncorollary}\label{cor:bvr-generated-terms}
Let $\mathcal F=(f_i)_{i\in I}$ be a set-indexed family of total unary Class functions, with a fixed joint evaluation Class on $I\times\sur$.
Put
\[
 M=\sup_{i\in I}BVR(f_i)\in\ord.
\]
Every unary term formed from $\mathcal F$, identity, $0,1$, pointwise arithmetic and composition has BVR at most $M$, as does every positive integer power of that term.
\end{revisioncorollary}
\begin{proof}
Induct on the finite term, using the rank-zero primitives and the maximum bounds for addition, negation, multiplication and composition.
Every actually used generator has rank at most $M$.
\end{proof}
\begin{lem}\label{polytermvrk}
If the family $\mathcal F$ has global VR at most an ordinal $M$, its unary arithmetic/composition terms all have VR at most $M+1$.
If $M=0$, the bound improves to $0$.
\end{lem}
\begin{proof}
Every actual generator preserves the common tree $\sur(\varphi_{M+2}(\gamma))$ by the fixed-point argument above.
Identity and the constants $0,1$ do also.
The height is an epsilon ordinal, so subring closure and composition keep every term in that tree.
Restriction to the epsilon input slice gives VR at most $M+1$, uniformly in term depth.
For $M=0$ carry out the same induction on the epsilon trees.
\end{proof}

\begin{revisionprop}\label{prop:bvr-generated-family}
Let $\mathcal F=(f_i)_{i\in I}$ be the actual set-indexed family of total unary Class generators, with a fixed joint evaluation Class, including all adjoined ancestors and named constants.
Put $M=\sup_{i\in I}BVR(f_i)\in\ord$.
The unary term closure $\mathcal C(\mathcal F)$ under arithmetic and composition has $BVR(\mathcal C(\mathcal F))=M$.
Here the closure is the family of interpretations of the set of finite term codes; family rank abbreviates the supremum of their ranks.
No set has proper Classes as members.
\end{revisionprop}
\begin{proof}
Corollary~\ref{cor:bvr-generated-terms} gives the upper bound; inclusion of the generators gives the lower bound.
For the typed closure of Section~\ref{generationsandancestors} take $\mathcal F$ to consist of the actual unary generators and declared constants, with constants read as unary constant functions.
If these are the only additional symbols, the unary part of $\mathcal G^*$ has precisely the interpretations in $\mathcal C(\mathcal F)$, by expanding term names and substituting.
Hence the BVR equality here and the VR bounds of Theorem~\ref{veblenrankofG} apply to that part.
Extra parameters used only to obtain an upper bound cannot be counted among its generators for the lower bound.
For instance, $\chi_{\ge\epsilon_0}\chi_{\le\epsilon_0}$ has rank zero by its range, although the displayed construction uses a constant of rank one.
\end{proof}
\begin{theorem}\label{veblenrankofG}
For the same actual set-indexed family $\mathcal F=(f_i)_{i\in I}$, if $M=\sup_{i\in I}VR(f_i)\in\ord$,
\[
 M\le VR(\mathcal C(\mathcal F))\le M+1.
\]
For $M=0$, equality with $0$ holds.
\end{theorem}
\begin{proof}
Use inclusion of the generators and Lemma~\ref{polytermvrk}.
The composition counterexample rules out a universal equality with $M$.
\end{proof}

\begin{revisionprop}\label{prop:vr-bvr-bridge}
For every total unary Class function, BVR is ordinal-bounded if and only if VR is ordinal-bounded.
When these ranks are ordinals,
\[
 VR(f)\le BVR(f)\le VR(f)+1.
\]
If an actual set-indexed family has a common BVR bound $a$, the trees
\[
 \sur(\varphi_{a+1}(\gamma))\qquad(\gamma\in\ord)
\]
are invariant under every member, including when $a=0$.
\end{revisionprop}
\begin{proof}
If $BVR(f)\le a$, preservation at level $a$, restricted from $\sur(\varphi_{a+1}(\gamma))$ to $\sur(\epsilon_\gamma)$, gives $VR(f,\gamma)\le a$.
Take suprema to obtain $VR(f)\le a$.
Conversely, let $VR(f)\le b$.
At $\vartheta=\varphi_{b+2}(\gamma)$ we have $\epsilon_\vartheta=\vartheta=\varphi_{b+1}(\vartheta)$.
The VR estimate at parameter $\vartheta$ therefore proves preservation of $\sur(\vartheta)$, giving $BVR(f)\le b+1$.
These implications also prove equivalent ordinal boundedness.
The family assertion is the uniform preservation characterization of BVR.
\end{proof}

\begin{rem}[Interplay of VR and BVR]\label{rem:vr-bvr-interplay}
VR fixes the set-sized epsilon input tree and measures its output growth; its partial bounds retain the original inductive estimates and can be used to approach fixed points from below.
BVR tests a tail of growing Veblen-height trees and directly records invariant truncations.
The global bridge in Proposition~\ref{prop:vr-bvr-bridge} converts VR estimates to invariant-tree bounds and preservation bounds back to VR growth bounds.
It does not identify the partial constructions at the same parameter.

For an explicit admitted step function, put $\vartheta_0=\epsilon_0$, $\vartheta_1=\varphi_2(0)$ and $s(x)=\vartheta_1\chi_{\ge \vartheta_0}(x)$.
At parameter $0$, the test at level $0$ succeeds because the threshold is excluded by the strict input cutoff; the test at level $1$ fails because $s(\vartheta_0)=\vartheta_1$; every level $\beta\ge2$ succeeds.
Thus
\[
 \min\{a:P_s(a,0)\}=0,\qquad BVR(s,0)=2,
 \qquad VR(s,0)=0.
\]
Globally $VR(s)=1$ and $BVR(s)=2$.
For VR, the upper bound follows because $s$ vanishes on $\sur(\epsilon_0)$ and $\vartheta_1<\varphi_2(\gamma)$ for $\gamma>0$.
At $\gamma=\vartheta_0+1$, the threshold is admitted and $\epsilon_\gamma<\vartheta_1$, giving the lower bound.
The global bridge bounds BVR from above, and the partial rank at $0$ gives the matching lower bound.
First-success local minima fail to recover BVR: for $\gamma>0$ the level $1$ tree has height $\varphi_2(\gamma)>\vartheta_1$ and is preserved, so the supremum of first-success minima is at most $1$, whereas $BVR(s)=2$.

In particular $BVR(s,0)\le VR(s,0)$ is false.
There is nevertheless a one-sided partial estimate: if $BVR(f,\gamma)=a$ is ordinal, restriction of the successful level-$a$ test gives $VR(f,\gamma)\le a$.
The reverse partial inequality, or the upper global estimate $BVR(f)\le VR(f)+1$ parameter by parameter, does not follow; the same example has $BVR(s,0)=2>VR(s,0)+1$.
The zero ranks do agree globally: each is zero exactly when $f$ preserves every epsilon-height tree.
For constants the ranks agree even at every partial parameter, as recorded above.

These conclusions concern ranks and invariant trees.
Epsilon-tree arithmetic and exponential closure have been supplied by the cited source results.
The presentation bounds below depend on explicit arity and dependency data.
The scope of the construction argument is specified after Corollary~\ref{genebounds}.
It does not settle the model theory.
Syntactic ranks of formulas must likewise be distinguished from any intrinsic complexity of a definable Class.
\end{rem}

\medskip
\begin{cutprop}\label{prop:cut-tree-test}
Let $f(\bar x)=L_{\bar x}\mid R_{\bar x}$ be a genetic evaluation.
For every ordinal $\vartheta$,
\[
 f(\bar x)\in\sur(\vartheta)\quad\Longleftrightarrow\quad
 \mathscr S(L_{\bar x}\mid R_{\bar x})\cap\sur(\vartheta)\ne\emptyset .
\]
\end{cutprop}
\begin{proof}
The value itself is a separator.
Conversely every separator $y$ extends it, so $\iota(f(\bar x))\le\iota(y)$.
\end{proof}
\begin{cutcor}
For a total unary genetic function $f$, $BVR(f)\le\alpha$ exactly when, for every $\gamma$ and $\vartheta=\varphi_{\alpha+1}(\gamma)$, each $x\in\sur(\vartheta)$ admits a separator of its evaluated cut in $\sur(\vartheta)$.
\end{cutcor}
\begin{proof}
Apply Proposition~\ref{prop:cut-tree-test} pointwise in the global preservation criterion.
This uses the least birthday among separators.
Other separators may have unbounded birthdays, as for the empty presentation of zero.
\end{proof}

\noindent\textbf{From primitive bounds to recursive functions.}
The original Theorem~53 assigned order type $\tau$ to its option family and put $\mu=\max\{\tau,\sup_i VR(g_i)\}$ for its listed functions.
It asserted $VR(f)\le\mu+1$ and characterized equality by a cofinal sequence of option surds.
The argument inferred a predecessor bound by $\varphi_{\mu+1}(\gamma)$ from a bound below $\varphi_{\mu+2}(\gamma)$.
The former does not follow.
The upper bound holds for single-valued option functions under their stated growth bound.
The reading in terms of primitive ranks requires a different estimate, as shown below.

\begin{theorem}[Bounds for presented unary recursions]\label{mainveblenrktheorem}
Let $f$ be a total unary surreal Class function given at each $x$ by the simplest separator of two sets of evaluated options.
Each value must be obtained by a finite term in $x$, earlier inputs $y$ with $\iota(y)<\iota(x)$, calls $f(y)$ on such inputs, field operations with nonzero denominators, and a fixed set-indexed family of total unary primitives $G_i$ with joint evaluation.
Include all named constants and all ancestors used in the evaluation.
Then
\[
 \begin{aligned}
  (\forall i\ BVR(G_i)\le m)&\implies VR(f)\le BVR(f)\le m+1,\\
  (\forall i\ VR(G_i)\le M)&\implies VR(f)\le BVR(f)\le M+2
 \end{aligned}
\]
for ordinals $m,M$.
Moreover, given an ordinal $a$ with $VR(f)\le a+1$, equality $VR(f)=a+1$ holds if and only if for some $\gamma$ and some $x\in\sur(\epsilon_\gamma)$ there is no separator of the evaluated options at $x$ in $\sur(\varphi_{a+1}(\gamma))$.
\end{theorem}
\begin{proof}
The two bounds follow from the birthday induction in Proposition~\ref{prop:unary-option-bound}.
Its intermediate bound at birthday $\beta$ is \emph{at most} $\varphi_{m+1}(\beta+1)$.
The strict inequality is obtained at the next tested height.

Given the successor bound, equality holds exactly when the global VR test at $a$ fails.
This requires an input in some $\sur(\epsilon_\gamma)$ with output length at least $\varphi_{a+1}(\gamma)$.
Since the output is a simplest separator, this is equivalent to the stated condition on all separators.
\end{proof}

\noindent\textbf{Why cofinal option lengths do not suffice.}
Put $c_0=\varphi_\omega(0)$ and $c_{n+1}=\varphi_\omega(c_n)$.
Take $f(x)=\game{\varnothing}{\{c_n:n<\omega\}}$ for every $x$.
The constant Right terms use no predecessor slots.
All their values are positive, so $f(x)=0$ on every presentation.

The sequence increases strictly by normality.
Its supremum is fixed by $\varphi_\omega$ by continuity, and every fixed point bounds the sequence by induction.
Since such a fixed point is fixed at all lower levels too, the supremum is $\varphi_{\omega+1}(0)$.
Each $c_n$ is an epsilon number.
The constant term $t_n(x)=c_n$ has VR $\omega$ by Proposition~\ref{prop:vr-constants}, since $\varphi_\omega(0)\le c_n<\varphi_{\omega+1}(0)$.
In the printed notation $\tau=\mu=\omega$.
With $x=\gamma=0$, the surds $\rho(t_n(0))=c_n$ dominate $\varphi_n(0)$ and are cofinal in $\varphi_{\mu+1}(0)$, but $VR(f)=0$.

\medskip
The statement of the original Theorem~53 speaks of option functions.
A term containing a slot can instead give a set of values.
For a direct test of all those values see Proposition~\ref{prop:direct-options}.
Proposition~\ref{prop:sharp-gates} attains the primitive bound $M+2$.

\medskip
\noindent\textbf{Finite arities and presentations.}
Say that an $n$-ary operation preserves level $m$ if it maps $\sur(\vartheta)^n$ into $\sur(\vartheta)$ at every $\vartheta=\varphi_{m+1}(\gamma)$.
For $n=0$ its value must lie in each tree.
Preservation passes to higher levels by the fixed-point law.
In particular a named constant $c$ can be assigned level $\iota(c)$, since $\varphi_{\alpha+1}(0)\ge\alpha+1$ by strict increase in the index at argument zero.
This is a sufficient level.

\begin{corollary}[Boundedness for specified presentations]\label{genebounds}
Fix a set of root codes and the dependency closure of Section~\ref{generationsandancestors}, with finite arities and a joint evaluation Class for total functions.
Suppose the direct dependency relation is well founded.
Require each code to have one of the following presentations.
\begin{enumerate}
 \item A primitive with no dependencies and a specified ordinal preservation level.
 \item A finite term in the input coordinates, $0,1$, its direct dependencies and field operations with nonzero denominators.
 \item A simplest separator of two sets of options at each input.
 Each option is a finite term using its direct dependencies, field operations with nonzero denominators, current coordinates, simpler coordinate options and recursive calls on tuples weakly simpler in every coordinate and strictly simpler in at least one.
 Constants used here are included among the dependencies.
\end{enumerate}
There is a common ordinal preservation level for the roots, all their dependencies and their well-typed finite terms.
In particular the unary outputs have a common ordinal bound for both VR and BVR.
\end{corollary}
\begin{proof}
Assign levels by well-founded recursion.
Retain the given primitive levels.
At each other code let $m$ be the supremum of the levels of its direct dependencies, with empty supremum zero.
Assign $m$ at a term and $m+1$ at a recursive definition.
A self-call on earlier arguments is internal to the latter step.

To justify the assignment, all direct dependencies preserve level $m$ by induction and upward closure.
Each $\upsilon=\varphi_{m+1}(g)$ is an epsilon number, so $\sur(\upsilon)$ is a subfield by van den Dries and Ehrlich \cite[Corollary~4.9, p.~184]{vdDEhr00}, read with \cite[p.~295]{vdDEhr01Erratum}.
Induction on terms proves the second case, including simultaneous substitution.

For the recursive case let $\beta$ be the natural sum of the input birthdays.
It decreases strictly at each self-call.
Induct on $\beta$ to bound the output birthday by $\upsilon_\beta=\varphi_{m+1}(\beta+1)$.
Each coordinate has birthday at most $\beta<\upsilon_\beta$.
An earlier recursive output at measure $\xi<\beta$ has birthday at most $\upsilon_\xi<\upsilon_\beta$.
Thus the two option sets lie in $\sur(\upsilon_\beta)$ by term induction.
The supremum of the successors of their birthdays is at most $\upsilon_\beta$, so a simplest separator has birthday at most $\upsilon_\beta$.

If all input birthdays are below $\vartheta=\varphi_{m+2}(\gamma)$, their finite natural sum is below $\vartheta$ since $\vartheta$ is an epsilon number.
As $\vartheta$ is a limit,
\[
 \iota(f(\bar x))\le \upsilon_\beta<\varphi_{m+1}(\vartheta)=\vartheta.
\]
This proves preservation at the assigned level.
Each assigned level bounds the levels of the direct dependencies.
Hence the supremum over the roots also bounds every code reached by a finite path.
Apply term closure once more and use Proposition~\ref{prop:vr-bvr-bridge} on the unary outputs.
\end{proof}

\noindent\textbf{Applicability to individual adjunction.}
Every set of construction codes of Section~\ref{generationsandancestors} with joint evaluation satisfies this corollary.
Indeed, unwind the construction trees, retaining separate occurrences.
External edges either descend to an earlier stage at an adjunction or pass to a subexpression in a finite construction.
The lexicographic measure of stage and remaining finite construction depth decreases.
Each written option mentions finitely many coefficients and symbols.
Union over its two sets of terms and then over finite dependency paths gives a set by replacement and union.

To check the third case, specialize to canonical inputs.
Each slot ranges over a set of prefixes.
Take the finite product just over the indicated slots, and the union of the images over the chosen terms.
A selected argument is a coordinate or a prefix.
Each affine row is a finite sum of products, followed by the earlier operation at its declared arity on the resulting vector.
Localization uses a nonzero denominator.
Every self-call changes at least one coordinate to a proper prefix and leaves all others unchanged or simpler.
This verifies the required expression form by induction, and Theorem~\ref{equivuniformity} supplies simplest separation.
Constants have the levels given above and projections preserve every tree.
This proves boundedness for the stated codes, including all their finite terms, without requiring a rank for tuples.
It assumes successful admission and total joint evaluation.
It makes no assertion about arbitrary external symbols, simultaneous adjunction, tameness or reflection of existential witnesses.

The following syntactic conventions record ranks of displayed formulas and theories; they do not define an intrinsic rank of a definable Class.
Their finite-arity and boundedness applications remain subject to the obligations above.
\begin{defn}\index{Veblen rank}
Let $\geneset$ be a set of genetic functions, and let $\lang=\lang_{oring}\cup\geneset$.
Regard every $\lang$-term as a surreal-valued function.
The syntactic Veblen rank of a displayed $\lang$-formula $\phi$ is the maximum of the Veblen ranks of its terms $t_i(\bar{x})$.
Its partial rank is
\[
 VR(\phi,\gamma)=\max_i VR(t_i,\gamma),
\]
where $\iota\bar{x}\le\gamma$, with strict inequality whenever $\gamma$ is a fixed point of $\omega$.
For a $\lang$-theory $T$ with $\sur\models T$, its Veblen rank is the supremum of the ranks of all sentences $\psi\in T$.
Similarly, its partial rank is
\[
 VR(T,\gamma)=\sup\{VR(\phi,\gamma):\phi\in T\}.
\]
\end{defn}

\paragraph{Ranks of inverses.}
Suppose $f$ maps $\sur$ bijectively onto a Class $B$.
For $y\in B$ the birthday of $f^{-1}(y)$ is the least birthday of a witness to $f(x)=y$.
Which trees contain these witnesses?

Write $K_\alpha=\sur(\alpha)$.
For a unary function $r$ on a Class $D\subseteq\sur$ we restrict the input of each rank test to $D$.
Thus
\[
 VR_D(r,\gamma)=\min\{a:
 r[D\cap K_{\epsilon_\gamma}]\subseteq K_{\varphi_{a+1}(\gamma)}\}.
\]
For $BVR_D$ the preservation test at $(a,\gamma)$ is $r[D\cap K_\alpha]\subseteq K_\alpha$ with $\alpha=\varphi_{a+1}(\gamma)$.
We retain the tail condition for partial $BVR_D$ and take the same global suprema as before.
Equivalently, extend $r$ by zero off $D$ for these tests, since every tested output tree contains zero.
This convention requires no genetic presentation of the extension.
We omit $D$ when the domain is clear.

\begin{lem}[Preimages]\label{inversevr}
Let $f:\sur\to B$ be a bijection with inverse $r:B\to\sur$.
For all ordinals $a,\gamma$,
\[
 VR_B(r,\gamma)\le a
 \quad\Longleftrightarrow\quad
 B\cap K_{\epsilon_\gamma}\subseteq f[K_{\varphi_{a+1}(\gamma)}].
\]
Moreover, $BVR_B(r)\le a$ if and only if $B\cap K_\alpha\subseteq f[K_\alpha]$ for every $\alpha=\varphi_{a+1}(\gamma)$.
In particular,
\[
 VR(f)=VR_B(r)=0
 \quad\Longleftrightarrow\quad
 f[K_{\epsilon_\gamma}]=B\cap K_{\epsilon_\gamma}
 \quad\text{for every }\gamma.
\]
The same equivalence holds with both ranks replaced by $BVR$.
\end{lem}
\begin{proof}
For any heights $\beta,V$ we have
\[
 r[B\cap K_\beta]\subseteq K_V
 \quad\Longleftrightarrow\quad B\cap K_\beta\subseteq f[K_V].
\]
Indeed, for $y\in B\cap K_\beta$, if $r(y)\in K_V$ then $f(r(y))=y$.
Conversely, if $y=f(x)$ with $x\in K_V$, then $r(y)=x\in K_V$.
Take $\beta=\epsilon_\gamma$ and $V=\varphi_{a+1}(\gamma)$ for $VR$.
For global $BVR$ take $\beta=V=\varphi_{a+1}(\gamma)$ for every $\gamma$ and use the global preservation characterization.
At level zero the forward test gives the opposite inclusion $f[K_{\epsilon_\gamma}]\subseteq B\cap K_{\epsilon_\gamma}$, so together the two tests give equality.
\end{proof}

There is a diagram reading of the preservation test.
On $K_\alpha$ use the relation $R_f$ given by the trace of the ambient graph.
For each $y\in B\cap K_\alpha$, the inverse stays in $K_\alpha$ exactly when some $x\in K_\alpha$ gives a positive atomic entry $R_f(c_x,c_y)$.
Otherwise its entire column is negative in the atomic diagram on $K_\alpha$.
Reversing the coordinates gives the inverse graph.
The domain restriction to $B$ remains essential.
See the \hyperref[par:genetic-diagrams]{diagram conventions}.

\begin{rem}[A genetic permutation]
The ranks of a function and its inverse can differ even when both are entire genetic functions.
Put $E=\epsilon_0$ and include zero in $\mathbb N$.
Let $p$ move each term of the following chain one place to the right, fixing every other surreal.
Let $q$ move each term one place to the left, again fixing every other surreal.
\[
 \cdots\longrightarrow E+2\longrightarrow E+1\longrightarrow E
 \longrightarrow 0\longrightarrow 1\longrightarrow 2\longrightarrow\cdots
\]
The two sequences $n$ and $E+n$ are disjoint.
The arrows give $p(E)=0$, $p(n)=n+1$ and $p(E+n+1)=E+n$ for $n<\omega$, so $q=p^{-1}$.

For any set $S$ of surreal numbers the cut
\[
 I_S(x)=\game{-(x-a)^2:a\in S}{}
\]
gives its characteristic function.
Off $S$, zero is the simplest separator.
On $S$, the maximum Left option is zero and the simplest separator is one.
The Left terms are polynomials indexed by a set.
They use no predecessor slots, so all presentations of $x$ give the same options.
With $N=\mathbb N$, $N^+=N\setminus\{0\}$ and $E+A=\{E+n:n\in A\}$, the genetic terms are
\[
 \begin{aligned}
 p(x)&=x+I_N(x)-E I_{\{E\}}(x)-I_{E+N^+}(x),\\
 q(x)&=x-I_{N^+}(x)+E I_{\{0\}}(x)+I_{E+N}(x).
 \end{aligned}
\]
Only the natural numbers on the chain have birthday below $E$.
Thus $p[K_E]=K_E\setminus\{0\}$ and $q[K_E]=K_E\cup\{E\}$.
Since $E<\varphi_2(0)$, we have $VR(q,0)=1$.
Every later epsilon tree contains the entire chain and each permutation maps it onto itself.
The same holds for every tree of height $\varphi_2(\gamma)$.
Consequently
\[
 VR(p)=BVR(p)=0,\qquad VR(q)=BVR(q)=1.
\]

In the ordered field expanded by $p$ alone, $\exists y\,(p(y)=0)$ holds in $K_{\epsilon_1}$ and fails in $K_E$.
The unique witness has birthday $E$.
Here $E$ occurs in the presentation and is omitted from the language.
Compare Proposition~\ref{prop:missed-zero}, where every chosen dependency preserves $K_E$.
\end{rem}
\begin{exmp}
At each epsilon height $\alpha$, $\exp$ maps $K_\alpha$ onto its positive part.
The forward and inverse tests follow from the closure of $K_\alpha$ under $\exp$ and under $\log$ on positive arguments \cite[Corollary~5.5, p.~187]{vdDEhr00}, read with \cite[p.~295]{vdDEhr01Erratum}.
\end{exmp}
\begin{exmp}
The functions $h$ and $g$ of Section~\ref{explogg} likewise restrict to inverse bijections between $K_\alpha$ and its positive part at each epsilon height $\alpha$.
Proposition~\ref{hvr0gvr0} gives the two birthday estimates.
\end{exmp}

We now recall the following definition of \emph{tameness} from \cite{Fornasiero2006RecursiveDO}:
\begin{defn}
For $n\in \N$, Class-sized linearly ordered Field $(\mathbb{K},\le)$ with Dedekind completion $\mathbb{K}^\mathcal{D}$, and $f:\mathbb{K}^{n+1}\to \mathbb{K}$, we say $f$ is \textbf{tame}\index{tame} if and only if for every $\bar{d}\in \mathbb{K}^n$, either $f(x,\bar{d})$ is constant, or for every $\zeta\in \mathbb{K}^\mathcal{D}\backslash \mathbb{K}$, and $c\in \mathbb{K}$, there exists $a,b\in \mathbb{K}$ such that $a<\zeta<b$ and either
\[\forall x\in (a,\zeta), f(x,\bar{d})>c \hspace{1cm} \mbox{or}\]
\[\forall x\in (a,\zeta), f(x,\bar{d})<c.\]
and similarly for $(\zeta,b)$.

We say $f:\sur^{n+1}\to\sur$ is \textbf{strongly tame}\index{strongly tame} if and only if for all $a<b\in \sur$ and $\bar{e}\in \sur^n$, $d\in \sur$, either $f(x,\bar{e})$ is constant, or there exists $\zeta_0,\zeta_1,\hdots, \zeta_m\in \sur^{\mathcal{D}}$ such that \[a=\zeta_0<\zeta_1<\hdots<\zeta_m=b\] and for $i=0,\hdots,m-1$
\[\forall x\in (\zeta_i,\zeta_{i+1}), f(x,\bar{e})>d \hspace{1cm} \mbox{or}\]
\[\forall x\in (\zeta_i,\zeta_{i+1}), f(x,\bar{e})<d.\]
\end{defn}
The output bounds of Corollary~\ref{genebounds} do not control how often a function takes a given value on an interval.
\begin{theorem}\label{tame}
The unit step $U=\chi_{\ge 0}$ is an entire genetic function with $VR(U)=BVR(U)=0$.
It fails to be strongly tame, even when the strict sign test is restricted to an epsilon-height tree.
\end{theorem}
\begin{proof}
The unit step of Section~\ref{primitivecharacteristicfunctions} takes only the values $0$ and $1$.
Both lie in every epsilon-height tree, giving the two rank assertions.

Take $a=-1$, $b=1$ and $d=0$.
The function is nonconstant on $(-1,1)$, since $U(-1/2)=0$ and $U(0)=1$.
Each point of $(-1,0)$ satisfies $U(x)=d$.
Neither strict alternative can hold on an open partition interval containing such a point.
Thus every point of $(-1,0)$ would have to occur among the finitely many endpoints, which is impossible.

For $K=\sur(\alpha)$ with $\alpha=\epsilon_\gamma$, take the interval $(-1,1)_\alpha$ in $K$ and allow endpoints in $K^{\mathcal D}$.
The same argument applies since $K$ contains all the distinct points $-1/n$ for integers $n\ge 2$.
\end{proof}

\begin{claim}[Strong tameness and finite samples]\phantomsection\label{proof:strict-samples}
Fix a nonconstant slice $g(x)=f(x,\bar e)$, an interval $(a,b)$ and a threshold $d$.
For each finite sample $a<x_0<\cdots<x_n<b$ count the indices $i<n$ for which
\[
 (g(x_i)-d)(g(x_{i+1})-d)\le0.
\]
The strict partition in the definition exists if and only if these counts have a common finite bound.
Thus strong tameness is equivalent to the existence of such a bound for each choice of $\bar e,a,b,d$ to which the strict test applies.
The bound may depend on all these data.
\end{claim}
\begin{proof}
Given a partition into $m$ open intervals, each counted pair must have a partition endpoint in $[x_i,x_{i+1}]$.
An interior endpoint can belong to at most two such closed intervals.
The count is therefore at most $2(m-1)$.

Conversely, suppose the bound is $N$.
For $a<x<b$, let $k(x)$ be the largest count attained by a sample ending at $x$.
The one-point sample has count zero, and all possible counts lie in $\{0,\ldots,N\}$.
If $x<y$, append $y$ to a sample attaining $k(x)$.
Then $k(y)\ge k(x)$, with strict inequality whenever $(g(x)-d)(g(y)-d)\le0$.

Each nonempty level of $k$ is convex.
Any two distinct points of the same level have the same strict sign relative to $d$.
In particular a point of equality forms a singleton level.
Take the infimum and supremum of each nonempty level in the Dedekind completion, adjoin $a,b$, remove repetitions and sort.
Each intervening open interval lies in one level and avoids all singleton levels.
This gives the required partition.
\end{proof}
The same test applies inside any epsilon tree with its own completion.
For a fixed ambient slice and parameters the bound must work uniformly on the traces in a cofinal family of whole trees, since every finite sample occurs in one of them.
Counting only strict reversals would miss the zero plateau in Theorem~\ref{tame}.

We recall another definition from \cite{Fornasiero2006RecursiveDO}.\nopagebreak
\begin{defn}
Let $n\in\N$ and $f:\mathbb K^{n+1}\to\mathbb K$.
We say $f$ has the \textbf{sup property} if for each $\bar d\in\mathbb K^n$, $a<b$ and $c$ in $\mathbb K$, both
\[
 \{x:a<x<b,\ f(x,\bar d)\le c\},\qquad
 \{x:a<x<b,\ f(x,\bar d)\ge c\}
\]
have infima and suprema in $\mathbb K\cup\{\pm\infty\}$.
For $\mathbb K=\sur$ use $\cat{Off}$ and $\ord$ as the external endpoints.
The empty class has supremum $\cat{Off}$ and infimum $\ord$.
\end{defn}

Even a bounded level class may determine a gap.
We seek a criterion for the sup property in terms of set-sized approximations.
\begin{nota}[Local cuts]\phantomsection\label{nota:local-cuts} For an entire genetic function $g$ of arity $n+1$ and $\bar e=(a,b,c,\bar d)$ as above, denote the two classes by $B[\bar e]$ and $C[\bar e]$, respectively.
Fix either one as $X$.
Write $\vartheta_\gamma=\varphi_{\alpha+1}(\gamma)$, $A_\gamma=\sur(\vartheta_\gamma)$ and $X_\gamma=X\cap A_\gamma$.
One may use $\alpha=VR(g)$ for a unary function of ordinal rank.
Only increasing cofinal heights are needed here.
We take traces of a fixed predicate.
Internal evaluation additionally requires parameters in the tree and coherent interpretations.

Split the entire stage into the sets
\[
 \begin{aligned}
 L_\gamma(X)&=\{t\in A_\gamma:\exists x\in X_\gamma\ (t<x)\},\\
 R_\gamma(X)&=\{t\in A_\gamma:\forall x\in X_\gamma\ (x\le t)\}.
 \end{aligned}
\]
Define the local simplicity approximations in the ambient order by
\[
 S_\gamma(X)=L_\gamma(X)\mid R_\gamma(X),\qquad
 M_\gamma(X)=-S_\gamma(-X),
\]
where $-X=\{-x:x\in X\}$.
Reserve $s_\gamma(X)$ and $m_\gamma(X)$ for the supremum and infimum of $X_\gamma$ in $A_\gamma$, when they exist.
\end{nota}
\begin{rem}
The internal supremum is the least member of $R_\gamma(X)$ when there is one.
It need not be attained.
For example, in a densely ordered subfield the interval $(-1,0)$ has supremum zero.
Splitting the interval into a level set and its complement may even fail separation.
See Section~\ref{sec:cut-witnesses}.
\end{rem}
\begin{prop}\label{goodnotation}
For every $\gamma$, $\iota(S_\gamma(X))=\iota(M_\gamma(X))=\vartheta_\gamma$.
Thus both belong to $A_\delta\setminus A_\gamma$ for $\gamma<\delta$.
\end{prop}
\begin{proof}
A non-upper-bound lies below a member of $X_\gamma$ and hence below every upper bound.
The two sides exhaust the stage.
The option birthday bound gives at most $\vartheta_\gamma$ and exhaustion excludes every earlier birthday.
Apply this also to $-X$ and use invariance of birthday under negation.
\end{proof}

\begin{prop}\label{strongconstants}
If the internal suprema $s_\gamma(X)$ exist and equal $s$ on a tail, then $s=\sup X$.
The dual statement holds for infima.
\end{prop}
\begin{proof}
Each $x\in X$ occurs in a stage on the tail, so $x\le s$.
Any upper bound $t$ occurs in such a stage and bounds its trace, so $s\le t$.
Reverse the order for infima.
\end{proof}

Here convergence to $s$ in the order sense means eventually exceeding each $p<s$ and eventually lying below each $q>s$.
At the external endpoints use the corresponding one-sided tests.
This criterion makes no identification with the earlier cut definition of a limit.
\begin{theorem}\label{thm:stage-order-limit}
An entire genetic function has the sup property if and only if, for every parameter tuple above and each of the two level classes, $S_\gamma(X)$ and $M_\gamma(X)$ converge in the order sense to members of $\sur\cup\{\cat{Off},\ord\}$.
For nonempty $X$ the limits are respectively its supremum and infimum.
\end{theorem}
\begin{proof}
For each fixed surreal $t$, eventually $t\in A_\gamma$ and
\[
 t<S_\gamma(X)\quad\Longleftrightarrow\quad
 \exists x\in X\ (t<x).
\]
Indeed any such witness eventually belongs to every later stage.
In its absence $t$ belongs to the Right side once it enters the tree, so $S_\gamma(X)<t$.

If $s=\sup X$, apply this test to each $p<s<q$ to obtain $p<S_\gamma(X)<q$ eventually.
Conversely, given a numerical limit $s$, any $x\in X$ above $s$ would give a test point strictly between $s$ and $x$, contradicting convergence.
Any upper bound below $s$ would eventually lie above the approximations, again a contradiction.
Hence $s=\sup X$.
Apply the same argument to $-X$.
For nonempty $X$ the bounds $a,b$ and any member of $X$ exclude both infinite limits by the test.
For empty $X$ the two limits are $\cat{Off}$ and $\ord$, respectively.
\end{proof}

\subsection{Extending the notion of Nested Truncation Rank}\label{generalnrk}
Berarducci and Mantova introduced nested truncation in their study of the surreal exponential and the transserial Hahn field structure of $\sur$ \cite[Section~4, especially Definitions~4.3 and~4.27, pp.~17 and~24]{BM00}.
In view of our interest in $\mathcal G$-structured Hahn fields (Section~\ref{TGtheories}), we extend their finite-level relations to an arbitrary entire unary genetic function $g$.
Whether the resulting relation is a partial order and whether it admits a foundation rank are separate questions.

\begin{defn}
Let $g\in\mathscr G$ be entire.
In testing a sum for standard form, omit zero summands and require that every monomial of each remaining summand exceed every monomial of every later summand.
For $x,y\in\sur^\times$ define the relations $\nrgene{g}{n}$ by induction on $n\in\omega$.
\begin{enumerate}
\item $x\nrgene{g}{0}y$ if and only if $x\unlhd y$.
\item $x\nrgene{g}{n+1}y$ if and only if there are $a,b\in\mathbb J^*$ with $a\nrgene{g}{n}b$, $z,w\in\sur$ and $r\in\R^\times$ such that both sums
\[
 x=z+\sgn(r)g(a),\qquad y=z+rg(b)+w
\]
are in standard form.
\end{enumerate}

We call $x$ a \textbf{nested $g$-truncation} of $y$ and write $x\nrgene{g}{}y$ if $x\nrgene{g}{n}y$ for some $n\in\omega$.
For the rank we delete the diagonal, putting
\[
 y\prec_g x\quad\Longleftrightarrow\quad
 y\nrgene{g}{}x\ \text{ and }\ y\ne x,\qquad
 P_g(x)=\{y\in\sur^\times\mid y\prec_g x\}.
\]
If $\prec_g$ is well-founded and each $P_g(x)$ is a set, define the \textbf{nested $g$-truncation rank} by
\[
 NR_g(0)=0,\qquad NR_g(x)=\sup\{NR_g(y)+1\mid y\in P_g(x)\}
 \quad(x\ne0),
\]
where $\sup\varnothing=0$.
\end{defn}

\noindent\textbf{Existence of the rank.}
In NBG, fix $x\ne0$ and put $X_0=\{x\}$ and
\[
 X_{n+1}=X_n\cup\bigcup_{u\in X_n} P_g(u).
\]
By Class replacement and union, each $X_n$ is a set, as is $X=\bigcup_{n<\omega}X_n$.
Every predecessor of a member of $X$ belongs to $X$.
Well-founded recursion on $X$ therefore gives a unique ordinal value at $x$.
Two such recursions agree on the intersection of their domains, since it too is closed under predecessors.
This defines $NR_g$ on the whole Class.

It suffices that $y\prec_g x$ imply $y<_s x$.
Indeed, the proper sign prefixes of $x$ form a set, and each has birthday less than $\iota(x)$.
Induction on birthday now gives $NR_g(x)\le\iota(x)$, since $NR_g(y)+1\le\iota(y)+1\le\iota(x)$ for each predecessor $y$.
For $g=\exp$ this simplicity criterion follows from \cite[Theorem~4.26, pp.~23--24]{BM00}.

\medskip
\noindent\textbf{A cycle.}
Write $U=\chi_{\ge 0}$ and take $g(t)=1+U(t)$.
Put $A=\omega^2$ and $B=\omega^2+\omega$.
Both $A\unlhd B$ and $-A\unlhd -B$ are proper truncations in $\mathbb J^*$.
With $z=w=0$ the first successor clause gives
\[
 \begin{array}{c|c|cc}
 (a,b)&r&x=\sgn(r)g(a)&y=rg(b)\\ \hline
 (-A,-B)&2&1&2\\
 (A,B)&1/2&2&1
 \end{array}
\]
Each sum has just one term.
Thus $1\prec_g 2$ and $2\prec_g 1$, contradicting both antisymmetry of $\nrgene{g}{}$ and the strict decrease of any ordinal rank along predecessors.
Even requiring proper inner truncations would leave this cycle intact.

\medskip
\noindent\textbf{A proper Class of predecessors.}
Using the omega map, the unit step and closure under arithmetic and composition (Sections~\ref{ordinalzoo} and \ref{primitivecharacteristicfunctions}), form the entire genetic function
\[
 h(t)=1+(t-1)U(t-\omega^t)U(\omega^t-t).
\]
It equals $t$ when $\omega^t=t$ and $1$ otherwise.
For every epsilon ordinal $E$, take $a=E=\omega^E$ and $b=E+\omega$.
Then $a$ is a proper truncation of $b$ in $\mathbb J^*$.
Since $b$ has two monomials, $b\ne\omega^b$.
Taking $r=1$ and $z=w=0$ yields $E\prec_h 1$.
Hence $P_h(1)$ contains a proper Class of ordinals.
This shows why we check the size of predecessor collections separately.
Their size alone does not determine whether the predecessor ranks are bounded.

\medskip
For the unit step itself, the first successor clause can change a coefficient even when the inner truncation is proper.
\begin{exmp}
Let $g=\chi_{\ge 0}$, with values $0$ and $1$.
Take $a=\omega^2$ and $b=\omega^2+\omega$ in $\mathbb J^*$.
Truncating $b$ at the monomial $\omega$ gives $a$, so $a\nrgene{g}{0}b$ and $a\ne b$.
With $z=w=0$ and $r=2$ the two sums reduce to single terms in standard form,
\[
 x=\sgn(2)g(a)=1,\qquad y=2g(b)=2.
\]
Hence $1\nrgene{g}{1}2$, whereas $1\not\unlhd 2$.
An ordinary truncation of $2$ either drops its sole term or keeps the coefficient $2$.
The same calculation holds for the sign function since both inner arguments are positive.
\end{exmp}

\begin{rem}
For both the unit step and the sign function the rank exists and
\[
 NR_g(1)=0,\qquad NR_g(2)=1.
\]
Indeed, a nonzero ordinary truncation preserves the leading sign.
Thus for either function, whenever $a,b\in\mathbb J^*$ and $a\unlhd b$, we have $g(a)=g(b)\in\{0,1,-1\}$.

We prove by induction on $n$ that if $x\nrgene{g}{n}y$, then either $x\unlhd y$ or $y$ has a nonzero real term $c$ and $x$ is obtained by retaining the terms above the monomial $1$, replacing $c$ by $\sgn(c)$ and dropping the infinitesimal tail.
Level zero is immediate.
At a successor level the inner target $b$ is purely infinite, so has no real term.
The induction hypothesis gives $a\unlhd b$.
If $g(a)=g(b)=0$, then $x=z$ and $y=z+w$ in standard form, whence $x\unlhd y$.
Here it is essential to compare the surviving summands.
Merely comparing adjacent supports in $z+0+w$ would impose no restriction on $z$ and $w$.
Otherwise $c=rg(b)\ne0$ and $\sgn(r)g(a)=\sgn(c)$, as required.

Ordinary truncation gives $x\le_s y$ \cite[Proposition~2.8, p.~11]{BM00}.
In the other case $\sgn(c)\le_s c$ by the first sign of $c$.
Adding the common head in standard form preserves simplicity \cite[Proposition~4.22, p.~21]{BM00}, so
\[
 x=z+\sgn(c)\le_s z+c\le_s y,
\]
where the last comparison is again ordinary truncation.
Thus every distinct predecessor is strictly simpler.
The number $1$ has no proper nonzero sign prefix, and the only such prefix of $2$ is $1$.
The example gives $1\prec_g 2$ for both functions, which proves the displayed ranks.
\end{rem}

\section{Examples of genetic functions and Veblen Rank}\label{additionalgeneticfunctions}
So far we have treated genetic functions in the abstract setting, with only a few concrete examples.
We give an entire genetic presentation of $\exp$ and examine what can be said about restricted analytic functions from the trees they preserve.
We study the ranks of $\log$ on the convex Class of positive numbers.
In Section~\ref{sec:atomic-maps} we show how to use its iterates in entire genetic presentations of $\kappa$ and $\lambda$ under the individual adjunction rule of Section~\ref{geneticdefinable}.
We then compute both ranks of the Berarducci--Mantova derivative and test it for tameness.
Whether the derivative itself admits an entire genetic presentation remains open here.

\subsection{Ordinal functions}\label{ordinalzoo}
Two very important maps that will appear throughout this dissertation are the $\omega$ maps and the $\epsilon$ maps:
\begin{defn}
For any $a\in \sur$
\[\omega(a):=\game{0,\omega(a^L)\cdot n}{\cfrac{\omega(a^R)}{2^n}}\]
We set $\omega_0(a)=a$ and $\omega_{n+1}(a)=\omega(\omega_n(a))$.
Then we can define
\[\epsilon(a):=\game{\omega_n(1),\omega_n(\epsilon(a^L)+1)}{\omega_n(\epsilon(a^R)-1)},\qquad n\in\N_{>0}.\]
\end{defn}
These are $\Phi_0$ and $\Phi_1$ in Gonshor's hierarchy.
The \hyperref[proof:gonshor-veblen]{application in Section~\ref*{Veblen}} compares the two cuts for $\Phi_1$ and proves ordinal agreement and the birthday estimate for every $\Phi_\alpha$.
Theorem~\ref{Veblenfunctionveblenranks} and Corollary~\ref{cor:bvr-veblen-calibration} therefore give $VR(\Phi_\alpha)=BVR(\Phi_\alpha)=\alpha$.

\subsection{Primitive Characteristic functions and other definable functions}\label{primitivecharacteristicfunctions}
Recall the genetic unit-step function
\[
U(t):=\game{\cfrac{t}{1+t^2}}{},
\]
which is $0$ for $t<0$ and $1$ for $t\geq 0$.
We can define arbitrary step-functions as follows:
\begin{defn}\index{step-functions}
For every $a\in \sur$,
\[\chi_{\ge a}(x):=U(x-a)\]
\[\chi_{>a}(x):=1-U(a-x)\]
\[\chi_{<a}(x):=1-U(x-a)\]
\[\chi_{\le a}(x):=U(a-x)\]
\[\chi_{=a}(x):=\chi_{\le a}(x)\chi_{\ge a}(x)\]
\[\chi_{\ne a}(x):=\chi_{<a}(x)+\chi_{>a}(x)\]
and if $X$ is a finite set of points $x_0,\hdots x_n$
\[\chi_X=\sum_{i\in [n]} \chi_{x_i}\]
Further, for $I=[a,b]$, we can define $\chi_I=\chi_{\ge a}\chi_{\le b}$, and similarly for the half-open and open interval cases.
\end{defn}
To verify the unit step, put $q(t)=t/(1+t^2)$.
If $t<0$, then
\[
-1<q(t)<0,
\]
whereas if $t\geq0$, then
\[
0\leq q(t)<1.
\]
The strict bounds follow from $t^2+t+1=(t+\frac12)^2+\frac34>0$ and $t^2-t+1=(t-\frac12)^2+\frac34>0$.
Simplicity therefore gives $U(t)=0$ in the first case and $U(t)=1$ in the second.
The option term $q(t)$ is independent of the choice of Left and Right representatives of $t$, so the Left option set is unchanged under a change of representation; the Right option set is empty.
Thus $U$ has the uniformity property, and its order condition on the empty Right option set is vacuous.
Since translations, negation, addition, and multiplication are genetic operations, each characteristic function displayed above is genetic.

Furthermore, given $(I_j)_{j\in [n]}$, and $g_j$ are also genetic functions, then
\[f=\sum_{j\in[n]}g_j\chi_{I_j}\]
is genetic.
The ranks of characteristic functions measure their bounded outputs, not the syntactic complexity of a formula defining the underlying Class.
\begin{corollary}\label{vrdefinablecharacteristcs}
For a definable Class $E\subseteq\sur$, the total characteristic Class function satisfies $VR(\chi_E)=0$, with every partial Veblen rank zero.
This does not imply equality with the syntactic rank of a defining formula.
\end{corollary}
\begin{proof}
Every output is $0$ or $1$, of length less than every epsilon height.
Thus every epsilon-input growth rank is zero.
\end{proof}
\begin{revisioncorollary}\label{cor:bvr-characteristic-functions}
For the same $E$, $BVR(\chi_E)=0$, with every partial BVR zero.
\end{revisioncorollary}
\begin{proof}
Its outputs $0,1$ lie in every epsilon input tree, so it maps each such tree into itself.
For example, $E=\{x:x\ge\epsilon_0\}$ has a defining formula containing the constant $\epsilon_0$, whose constant-function VR is $1$, although $VR(\chi_E)=0$.
No intrinsic rank of $E$ is defined by choosing a presentation of its formula.
\end{proof}
The unit step also gives the maximum and minimum of two numbers.
By the finite-arity convention preceding Corollary~\ref{genebounds}, a binary operation preserves level zero if it maps $K^2$ into $K$ for every $K=\sur(\epsilon_\gamma)$.
\begin{defn}
Put
\[
 M(x,y)=y+(x-y)U(x-y).
\]
\end{defn}
\begin{prop}
$M$ is the genetic maximum function and preserves level zero.
\end{prop}
\begin{proof}
The formula composes the coordinate projections, subtraction, the unit step, multiplication and addition.
If $x<y$, the step vanishes and $M(x,y)=y$.
If $x\ge y$, the step is $1$ and $M(x,y)=y+(x-y)=x$.
In particular $M(x,x)=x$.
The output belongs to any set containing both inputs.
\end{proof}
\begin{defn}
Define truncated subtraction by
\[
 x\dotminus y=(x-y)U(x-y).
\]
\end{defn}
\begin{prop}
Truncated subtraction is genetic and preserves level zero.
\end{prop}
\begin{proof}
This is the genetic term added to $y$ in the maximum formula.
Its value is $0$ for $x<y$ and $x-y$ for $x\ge y$.
Both possibilities lie in $K$ when $x,y\in K$, since $K$ is a subfield.
\end{proof}
\begin{defn}
Put
\[
 m(x,y)=x-(x\dotminus y).
\]
\end{defn}
\begin{prop}
$m$ is the genetic minimum function and preserves level zero.
\end{prop}
\begin{proof}
The formula is a composition of genetic operations.
For $x<y$ it returns $x$, and for $x\ge y$ it returns $x-(x-y)=y$.
In particular $m(x,x)=x$.
Once again the output is one of the inputs.
\end{proof}

\subsection{exp, log, and the $g$ function}\label{explogg}
 \begin{defn}
For each \(x\in \sur\) and \(n\in \omega\), let \[[x]_n:=\sum\limits_{i\le
n} \cfrac{x^i}{i!}\]
Write $v=x^L$, $w=x^R$.
We define $\exp:\sur\to\sur_{>0}$ by
\[
 \exp(x)=\game{0,\ \exp(v)[x-v]_n,\ \exp(w)[x-w]_{2n+1}}
                  {\dfrac{\exp(w)}{[w-x]_n},\
                   \dfrac{\exp(v)}{[v-x]_{2n+1}}}.
\]
In each term take $n<\omega$ and range over the indicated option alone.
Include the term with $[x-w]_{2n+1}$ only when this factor is positive, and the term with $[v-x]_{2n+1}$ only when this denominator is positive.
Since $w>x$, we have $[w-x]_n\ge 1$.
\end{defn}

\noindent\textit{An entire genetic presentation.}
Gonshor proves that the preceding recursion on canonical options defines a positive number and gives the same value on every set representation of $x$ \cite[pp.~144--145, Theorem~10.1 and Corollary~10.1, pp.~147--149]{Gonshor}.
Including $n=0$ is harmless.
For $r>0$ we have $[r]_1>[r]_0$, and if $[-r]_1>0$, then $r<1$ and $[-r]_3-[-r]_1=r^2(3-r)/6>0$.
Thus in each family the bound for $n=1$ is stricter whenever the one for $n=0$ occurs.

We now express the two restrictions by the adjunction terms of Section~\ref{geneticdefinable}.
For $b=[x-w]_{2n+1}$ take $\exp(w)\chi_{>0}(b)b$ on the Left.
When $b\le0$ this repeats the constant Left option $0$.

On the Right we need an upper bound available even when $x$ has no Right options.
First adjoin the function
\[
 a(x)=\game{0,x}{},\qquad H(x)=\omega^{\omega^{a(x)+1}}.
\]
The first cut uses no predecessor slots.
Its value is the least ordinal above both $0$ and $x$, since a minus in the simplest separator would give a shorter, larger prefix.
Form $H$ by composition with successor and the omega map twice.
Writing $a=a(x)$, we have $x<a\le\omega^a$.
For the already defined exponential, Gonshor's Theorems~10.11 and 10.14 \cite[pp.~169--170, 176]{Gonshor} give $g(a)\le a+1$ and hence
\[
 \exp(x)<\exp(\omega^a)=\omega^{\omega^{g(a)}}\le H(x).
\]
Only the proof of this bound uses $g$.

Put $d=[v-x]_{2n+1}$ and $s=\chi_{>0}(d)$.
Replace the last Right term by
\[
 \frac{s\exp(v)+(1-s)H(x)}{sd+(1-s)}.
\]
For $d>0$ it is $\exp(v)/d$.
For $d\le0$ it is $H(x)$ with denominator $1$.
Both denominators use only earlier operations.
To make the first denominator positive even off its prescribed assignments, write it as $[\max(w-x,0)]_n$.
For each $n$ we may first compose the Taylor polynomial with the strict step to evaluate the selector on the affine argument $v-x$ or $x-w$.
Only the exponential recurses, on the indicated option.

For any set representation of $x$ the resulting sides are sets, indexed by the natural numbers and the individual option sets, with $0$ always present on the Left.
Every original bound remains and every additional Right bound exceeds $\exp(x)$.
Thus $\exp(x)$ still separates the sides, and every separator satisfies the original bounds.
It follows that $\exp(x)$ is still simplest.
Induction on the canonical inputs therefore recovers the exponential, and the same comparison on arbitrary representations proves uniformity.

The following facts summarize the main results of Chapter 10 of \cite{Gonshor}:
\begin{fact}\label{expfacts}
\begin{enumerate}
\item \(\exp\) is a monotonic function onto \(\sur_{>0}\);
\item \(\exp\upharpoonright\R\) is the real exponential function.
\item \(\exp(x+y)=\exp(x)\exp(y)\) for all \(x,y\in \sur\); furthermore, \(\exp\) is an isomorphism between ordered abelian groups \((\sur,+,<)\) and \((\sur_{>0},\cdot,<)\).
\item \(\exp\) is not a $<_s$-hierarchy preserving map.
\item For \(x\in \sur_{>0}\), \(\exp(\omega(x))=\omega(\omega(g(x)))\), where \(g:\sur_{>0}\to \sur\) defined by \[g(x):=\game{c(x),g(x^L)}{g(x^R)},\] with \(c(x)\) the unique number such that \(\omega(c(x))\sim x\).
In the recursive calls to $g$ take only $x^L>0$.
Every $x^R$ is already positive.
\begin{itemize}
    \item for every positive integer $n$, $g(n)=n$;
    \item for every positive ordinal $\alpha$, we have $g(\alpha)=\alpha+1$ if $\epsilon_\gamma\le\alpha<\epsilon_\gamma+\omega$ for some ordinal $\gamma$, and $g(\alpha)=\alpha$ otherwise;
    \item if $\beta\in\ord$ and $n$ is a positive integer, then $g(2^{-n}\omega^{-\beta})=-\beta+2^{-n}$
    \item if $x\ge 1, g(x)\ge x$;
    \item if $\epsilon_\gamma+\omega\le x\le\alpha<\epsilon_{\gamma+1}$ for ordinals $\gamma,\alpha$, then $g(x)=x$;
    \item if $1\le x\le\alpha<\epsilon_0$ for an ordinal $\alpha$, then $g(x)=x$ \cite[Theorem~10.17, p.~181]{Gonshor}.
    \item for all x, if $y$ such that $y=\omega(y)$ and $y\le x\le y+n$ for some $n\in \omega$, then the sign sequence of $(x)$ is the sign sequence $(y)$ concatenated by the sequence $S$, and the sign sequence of $g(x)$ is $(y)\frown \langle 1,0\rangle\frown S$.
    \item $g(x)=x$ if and only if $x$ is one of the following two forms:
 \begin{enumerate}
     \item $x$ is less than some ordinal $\alpha<\epsilon_0$, and $x>\frac{n}{\omega}$ for all integers $n$.
     \item the sign sequence of $x$ begins with at least $\epsilon_0$ many pluses and the first string in the sequence such that initial segment of $x$ which terminates at the end of the string is not a generalized epsilon is a string of pluses.
     Furthermore, if $\alpha$ is the number of pluses, choose\footnote{Such an $\epsilon$ exists since the least upper bound of an epsilon number is also an epsilon number.}
     $\epsilon$ to be the largest number of pluses such that $\epsilon\le \alpha$ and the sequence obtained by replacing the final string of $\alpha$ pluses by $\epsilon$ pluses is a generalized epsilon number.
     Then $x> \epsilon+n$ for all integers by $n$.
 \end{enumerate}\end{itemize}
\end{enumerate}
\end{fact}
Every fact pertaining to function $g(x)$ follows by induction from the recursive definition Gonshor presents, which is the content of Theorem 10.11 of \cite{Gonshor}, provided below in full:
\begin{theorem}
Let \(a=\normform{\alpha}{i}{a}{r}>0\) and put \(c=a_0\), the unique surreal number such that \(a\sim \omega^c\).
Taking only positive Left options $a_L$ in the recursive calls, we have
\[g(a):=\game{c,g(a_L)}{g(a_R)}.\]
\end{theorem}
\begin{proof}
From our earlier work, we have for positive surreal numbers \(x\) that
\[\exp(\omega^x)=\omega^{\omega^{g(x)}}\]
so we identify \(G(a)=\omega^{g(a)}\) by the theorem where \(g\) was introduced.\\

Now, we define \(G(0)=0\), and then from the proof where \(g\) was introduced, by cofinality we find that
\[G(a):=\game{rG(a_L)+na}{sG(a_R)}=\game{0,rG(a_L)+na}{sG(a_R)}.\]

The option $a_L=0$ contributes $na$ since $G(0)=0$.
For positive options $a^o$ we substitute $G(a^o)=\omega^{g(a^o)}$ and obtain
\[G(a)=\game{0,na,r\omega^{g(a_L)}+na}{s\omega^{g(a_R)}}.\]

Since \(na\) will be equicofinal with \(n\omega^c\) and \(r\omega^{g(a_L)}+na\) will be equicofinal with \(r\omega^{g(a_L)}+n\omega^c\) and thus equicofinal with
\[n\omega^{\max(g(a_L),c)},\]
we find that
\[G(a)=\game{0,n\omega^c,n\omega^{\max(g(a_L),c)}}{s\omega^{g(a_R)}}.\]
Thus, with \(G(a)=\omega^{g(a)}\), by our definition of the \(\omega\) map and cofinality we have
\[g(a)=\game{c,\max(g(a_L),c)}{g(a_R)}=\game{c,g(a_L)}{g(a_R)}\]
\end{proof}
\begin{exmp}
We quickly verify that \(\exp (\omega^\frac{1}{\omega})=\omega\) using \(g\) as follows.
By induction, assume that \(g(2^{-n})=2^{-n}\).
Then
\[g(2^{-n-1})=g(\game{0}{2^{-n}})=\game{0}{g(2^{-n})}=\game{0}{2^{-n}}=2^{-n-1}\]
whence
\[g(\omega^{-1})=g(\game{0}{2^{-n}})=\game{-1}{2^{-n}}=0.\]
Thus
\[\exp(\omega^{\frac{1}{\omega}})=\omega^{\omega^0}=\omega.\]
\end{exmp}
Sharp-eyed readers may immediately ask whether the definition
\[g(a):=\game{c,g(a_L)}{g(a_R)}\] 
is genetic in the sense of Section~\ref{Properties of Genetic Functions}.
For $a>0$ the cut uses the leading exponent $c(a)=\operatorname{ind}(a)$, characterized by $a\sim\omega^{c(a)}$.
This characterization has no solution at zero, and uniformity of the cut does not supply $c$ as a previously admitted genetic operation.
We prove the following generalized linearity property of \(\exp\) following \cite[Theorem~10.13, pp.~173--175]{Gonshor}.
\begin{theorem}
If  \(a_i>0\) for all \(i\in \alpha\), then
\[\exp(\normform{\alpha}{i}{a}{r})=\omega^y\]
where 
\[y=\normform{\alpha}{i}{g(a)}{r}\]
with \(g(a)_i=g(a_i)\).
\end{theorem}
\begin{proof}
Write \(A=\omega^a\) and \(B=\omega^{g(a)}\) for \(a>0\).
By Fact~\ref{expfacts}(5), \(\exp A=\omega^B\).
Exponential growth at the positive infinite \(A\) gives \(\omega^B>A^m=\omega^{ma}\) for every positive integer \(m\).
Thus \(B>ma\), so \(na<tB\) for every \(n<\omega\) and every positive real \(t\).

We first prove \(\exp(rA)=\omega^{rB}\) for real \(r\).
The two homomorphism laws give this for integers and then for rationals by uniqueness of positive roots.
For irrational \(r\), let \(p,q\) range over dyadics with \(p<r<q\).
For either monomial \(M=A,B\) we have \(rM=\game{pM}{qM}\).
Indeed, density forces every separator to have leading term \(rM\), a truncation and hence a simplicity predecessor or the separator itself.
The omega map therefore gives
\(\omega^{rB}=\game{0,\omega^{pB}}{\omega^{qB}}\):
a larger lower exponent absorbs every positive integer factor, and a smaller upper exponent absorbs every power of two in the denominator.

In the exponential cut for \(rA\), both distances \((r-p)A,(q-r)A\) are positive infinite.
For either distance \(d\), the odd partial sum \([-d]_{2n+1}\) is negative by its leading term, so the guarded options are absent.
Also \(1\le[d]_n<A^{n+1}\), since \(d/A\) is bounded by a positive real.
Thus the lower and upper options satisfy
\[
 \omega^{pB}[(r-p)A]_n<\omega^{pB+(n+1)a}<\omega^{rB}
 <\omega^{qB-(n+1)a}<\frac{\omega^{qB}}{[(q-r)A]_n}.
\]
At \(n=0\) the options include all bounds of the omega cut above.
Its simplest separator still separates the enlarged cut, proving the real coefficient case.
Now induct on \(\alpha\). The empty sum gives \(\exp(0)=1\).
At a successor, apply the real coefficient case to the last term and use both homomorphism laws.
Let \(\alpha\) be a nonzero limit and write \(X\) for the input and \(Y\) for the proposed exponent.
For \(\gamma<\alpha\) put
\[
 X_\gamma=\sum_{i\le\gamma}\omega^{a_i}r_i,\quad
 Y_\gamma=\sum_{i\le\gamma}\omega^{g(a_i)}r_i,\quad
 A=\omega^{a_\gamma},\quad B=\omega^{g(a_\gamma)}.
\]
Since \(g\) is strictly increasing, both tails have strictly lower exponents than their respective last prefix terms.
Hence \((X-X_\gamma)/A\) and \((Y-Y_\gamma)/B\) are infinitesimal.
With \(\gamma<\alpha\) and \(s\in\R_{>0}\) varying, we obtain
\[
 X=\game{X_\gamma-sA}{X_\gamma+sA},\qquad
 Y=\game{Y_\gamma-sB}{Y_\gamma+sB}.
\]
Indeed, every separator agrees through each indicated term, so the whole series is a truncation of the separator.
As before, the omega cut for \(\omega^Y\) has lower bounds \(0,\omega^{Y_\gamma-sB}\) and upper bounds \(\omega^{Y_\gamma+sB}\), since we can halve \(s\).
Since \(\gamma+1<\alpha\), induction and the real coefficient case give \(\exp(X_\gamma\pm sA)=\omega^{Y_\gamma\pm sB}\).
Each distance \(d=sA\pm(X-X_\gamma)\) is positive infinite with \(d/A\) infinitely close to \(s\).
Thus the same polynomial estimates apply, now with \(a=a_\gamma\).
At the exponent level, \((n+1)a<sB/2\) gives
\[
 Y_\gamma-sB+(n+1)a<Y_\gamma-sB/2<Y<Y_\gamma+sB/2<Y_\gamma+sB-(n+1)a.
\]
Applying the omega map shows that \(\omega^Y\) separates all exponential options.
Again \(n=0\) supplies the entire indicated omega cut, so simplicity gives \(\exp X=\omega^Y\).
\end{proof}
\begin{rem}
As a consequence of this result, studying the complexity of \(\exp x\) amounts to studying the growth of \(g\).
In particular, these results are essential for proving that $VR(\exp)=0$.
\end{rem}
We conclude this section by providing an explicit genetic definition for \emph{log}:
\begin{defn}
We will first define $\log\circ\omega$ as an entire-genetic function:
\[
\begin{aligned}
 &\log\circ\omega(x)=\log(\omega^x)\\
 &\quad=\game{
  \begin{gathered}
   \log(\omega^{x^L})+n,\\
   \log(\omega^{x^R})-\omega^{\frac{x^R-x}{n}}
  \end{gathered}
 }{
  \begin{gathered}
   \log(\omega^{x^R})-n,\\
   \log(\omega^{x^L})+\omega^{\frac{x-x^L}{n}}
  \end{gathered}
 },
\end{aligned}
\]
where $n$ runs through all positive integers.
By Theorem 10.8 of \cite{Gonshor}, one finds that $\log(x)$ is defined for all positive surreal numbers $x$, with Corollary 10.3 of \cite{Gonshor} confirming that $\exp$ is onto the class of all positive surreal numbers and $\log$ as the appropriate inverse function.\\
For nonzero $x$ with Conway normal form $x=\sum_{i<\alpha}\omega^{a_i}r_i$, write $\operatorname{ind}(x)=a_0$ for its leading Conway exponent.
The earlier Ressayre value is $\ell(x)=\log(\omega^{\operatorname{ind}(x)})$.
In practice, for $x>0$, we factor the Conway normal form into
\[x=\omega^{\operatorname{ind}(x)}r_0(1+\epsilon),\]
and then compute
\[\log(x)=\log(\omega^{\operatorname{ind}(x)})+\log(r_0)+\log(1+\epsilon),\]
where $\log(r_0)$ is the standard log for the real numbers and $\log(1+\epsilon)$ is given by the power series expansion \[\log(1+\epsilon)=\sum\limits_{n\ge 1}\cfrac{(-1)^{n+1}\epsilon^n}{n},\] given that $\epsilon$ is an infinitesimal number.
\end{defn}
\begin{prop}\label{prop:log-omega-rank}
$VR(\log\circ \omega)=0$.
\end{prop}
\begin{proof}
Let $\alpha$ be an epsilon number.
For $x\in\sur(\alpha)$, $\omega^x$ is positive and belongs to $\sur(\alpha)$ by Proposition~\ref{vrk0funcs}.
The positive logarithm carries this value into $\sur(\alpha)$ by van den Dries and Ehrlich \cite[Corollary~5.5, p.~187]{vdDEhr00}, read with \cite[p.~295]{vdDEhr01Erratum}.
Thus $\log\circ\omega$ preserves every epsilon tree, giving both $VR$ and $BVR$ zero.
\end{proof}
\begin{rem}
While $\log$ itself is not an entire genetic function, one can still reason about $\log\circ\omega$ as an entire genetic function with the notion of Veblen rank.
Can we use the iterates of $\log$ in an entire genetic presentation?
Consider $\kappa(-1)$, whose recursive Right options are $\log_n(\omega)$ for $n\in\N$.
The fact that every one of these logarithms exists still leaves us to produce an earlier entire genetic operation for the option terms.
In Section~\ref{sec:atomic-maps} we \hyperref[proof:atomic-admission]{construct such an operation} $T$ satisfying
\[
 T(\omega^{\omega^a})=\omega^{h(a)}=\log(\omega^{\omega^a}).
\]
For example, $T(\omega)=\omega^{1/\omega}$, while $T(1)=1$.
Every argument at which we need the logarithm in the recursions for $\kappa$ and $\lambda$ has the displayed form.
This gives entire genetic presentations of both maps and explains the affirmative answer in \hyperref[erratum:atomic-admission]{Correction~204}.
\end{rem}
While $\log$ is interesting in its own right, Gonshor introduces the definition of $\log$ to study growth properties of $\exp$, and in particular, to establish that $\exp$ is the correct notion of an natural exponential operation for the surreal numbers.
In particular, the growth rate of $\log$ can be studied with a genetic function $h:\sur\to \sur_{>0}$ which is the natural inverse to the $g$ function used for studying the growth rate of $\exp$, as seen with the following definition summarizing several results in Ch 10 of \cite{Gonshor}.
\begin{defn}
Let $a\in \sur^\times$ have the following Cantor normal form: $\sum\limits_{\nu a}\omega^{a_i}r_i$.\\
Then
\[\log(\omega^a)=\log\left(\prod\limits_{\nu a}(\omega^{\omega^{a_i}})^{r_i}\right)=\sum\limits_{\nu a}\omega^{h(a_i)}r_i\]
where
\[h(a)=\game{0,h(a^L)}{h(a^R),\cfrac{\omega^a}{2^n}}.\]
Many of the results listed above as Facts about $\exp$ and $g$ are consequences of $h=g^{-1}$.
\end{defn}
\begin{prop}
The function \[h(a)=\game{0,h(a^L)}{h(a^R),\cfrac{\omega^a}{2^n}}\] is genetic in the sense of Section \ref{Properties of Genetic Functions}.
In particular, it is an entire recursively defined function satisfying the order and cofinality properties.
\end{prop}
\begin{proof}
The order properties follow immediately by induction, and the proof of cofinality follows from the proof of uniformity found in Ch 10 \cite{Gonshor}.
\end{proof}
\begin{prop}\label{hvr0gvr0}
For $h:\sur\to\sur_{>0}$ and $g:\sur_{>0}\to\sur$,
\[
 VR(h)=VR_{\sur_{>0}}(g)=0.
\]
At each epsilon height $\vartheta$, $h$ maps $\sur(\vartheta)$ bijectively onto $\sur(\vartheta)_{>0}$ with inverse the restriction of $g$.
\end{prop}
\begin{proof}
We use the two birthday estimates
\[
 \begin{aligned}
 \iota(h(x))&\le\omega^{\iota(x)+1} &&(x\in\sur),\\
 \iota(g(y))&\le\iota(y)+1 &&(y>0).
 \end{aligned}
\]
The first is due to Aschenbrenner, van den Dries and van der Hoeven \cite[Lemma~3.1, p.~10 of v1]{AvDvH02}.
The second is due to van den Dries and Ehrlich \cite[Lemma~5.1, pp.~185--186]{vdDEhr00}.
They follow separately from the canonical cuts.
For $h$, put $\alpha=\iota(x)$.
The recursive options have birthdays at most $\omega^\alpha$ by induction.
The dyadic parts of $\omega^x$ have birthdays strictly below $\omega^{\alpha+1}$ by the monomial and finite dyadic multiplier estimates in the proof of the first bound.
Hence the simplest separator has birthday at most $\omega^{\alpha+1}$.
For $g$, every positive canonical option $y^o$ has $\iota(g(y^o))\le\iota(y^o)+1\le\iota(y)$ by induction.
The remaining Left option $c=\operatorname{ind}(y)$ satisfies $\iota(c)\le\iota(\omega^c)\le\iota(y)$, giving the second bound.

Now $\vartheta$ is a limit ordinal with $\omega^\vartheta=\vartheta$.
Thus for every $\beta<\vartheta$ both $\beta+1$ and $\omega^{\beta+1}$ are below $\vartheta$.
The two estimates give the required growth bounds and also $BVR(h)=BVR_{\sur_{>0}}(g)=0$.

To identify the inverses, write $W(x)=\omega^x$.
Gonshor's Theorems~10.11--10.12 and the discussion on p.~172 \cite[pp.~169--172]{Gonshor} give
\[
 \begin{aligned}
 \exp(W(y))&=W(W(g(y))) &&(y>0),\\
 \exp(W(h(x)))&=W(W(x)) &&(x\in\sur).
 \end{aligned}
\]
Substituting $y=h(x)>0$ in the first identity gives $g(h(x))=x$ by injectivity of $W$.
Substituting $x=g(y)$ in the second gives $h(g(y))=y$ by injectivity of $\exp$ and $W$.
Lemma~\ref{inversevr} now gives the assertion about the restrictions.
\end{proof}

\begin{rem}
The permutation in the remark following Lemma~\ref{inversevr} also gives unequal ranks with a proper convex image.
The entire genetic function $h\circ p$ maps $\sur$ onto $\sur_{>0}$ and preserves every epsilon tree.
Its inverse on this interval is $q\circ g$.
The uniform recursion for $g$ gives a representation of $g(y)$ on each admitted presentation of $y>0$, to which we apply the uniform presentation of $q$.
Since $g(1/\omega)=0$,
\[
 (q\circ g)(1/\omega)=E,\qquad \iota(1/\omega)=\omega<E.
\]
This rules out rank zero.
At every height $\varphi_2(\gamma)$ both steps preserve the tree on their respective domains.
Hence the inverse has $BVR$ at most one, and $VR\le BVR$ gives both ranks exactly one.
\end{rem}

Having studied $\exp$ and $g$ implicitly with the application of $\log$ and $h$, it is natural to ask if we can study $\log$ as a genetic function.
We give above an inductive construction for $\log$, but before we can conclude $\log$ is genetic, we need to verify the uniformity property holds.
\begin{theorem}\label{loguniform}
The uniformity theorem is valid for the natural log function.
\end{theorem}
\begin{proof}
We summarize the proof, which can be found in \cite{Gonshor}.
The following inequalities are derived from standard order of magnitude arguments and properties we have established about the \(\omega\) map: For lower elements \(a_L<x<a\), we have \(\log(\omega^x)+n\ge \log(\omega^{a_L})+n\) and \(\log(\omega^x)+\omega^{\frac{a-x}{n}}\le \log(\omega^{a_L})+\omega^{\frac{a-a_L}{n}}\).
For upper elements \(a<x<a_R\), we have \(\log(\omega^x)+n\le \log(\omega^{a_R})+n\) and \(\log(\omega^x)-\omega^{\frac{x-a}{n}}\ge \log(\omega^{a_R})-\omega^{\frac{a_R-a}{n}}\). Subtracting \(2n\) from both sides of the first inequality gives the Right option comparison \(\log(\omega^x)-n\le \log(\omega^{a_R})-n\).
As with almost all uniformity theorem proofs, the rest of the proof is handled by the use of the inverse cofinality theorem and an application of the cofinality theorems after these inequalities have been established.
\end{proof}
The details of the proof of Theorem \ref{loguniform} can be filled out with the following facts, summarizing several Theorems and Corollaries of Chapter 10.B and 10.C in \cite{Gonshor}. 
\begin{fact}\label{logfacts}
\begin{enumerate}
    \item For all $a>b$, $\log(\omega^a)-\log(\omega^b)\in \sur_{>0}^{>0};$
    \item For all $a>b$, $\log(\omega^a)-\log(\omega^b)<\omega^{\cfrac{a-b}{n}}$ for all positive integers $n$;
    \item For $a>0$, $\log(\omega^a)<\omega^{\frac{a}{n}}$;
    \item For all $a$, $\exp(\log(\omega^a))=\omega^a$;
    \item For all $a$, $\log( \omega^{\omega^a})$ is a power of $\omega$ (as seen in the previous definition where we introduced the $h$ functions).
\end{enumerate}
\end{fact}
\begin{rem}
For $\log$ itself we use the domain convention of Lemma~\ref{inversevr}.
Both ranks are zero on $\sur_{>0}$ by the same positive logarithm closure.
In an iterate of $\log$ each successive argument must still be positive.
\end{rem}

\subsection{Real-analytic functions}\label{restricted-analytic-functions}
What does a power series expansion tell us about a genetic presentation?
Consider the geometric series at \(x=1/2\).
Its real sum is \(2\), but for every \(n<\omega\) we have
\[
 s_n=\sum_{j=0}^n 2^{-j}=2-2^{-n},
 \qquad |2-s_n|=2^{-n}>\frac{1}{\omega}.
\]
Thus no partial sum lies in the surreal interval \((2-1/\omega,2+1/\omega)\).
Indeed, consecutive partial sums also differ by more than \(1/\omega\), so the sequence is not Cauchy in the surreal order topology.
Of course the rational expression \(1/(1-x)\) still gives the value \(2\) at this argument.
The difficulty lies in passing from real convergence to a rule for evaluating the function on surreal inputs.

Fornasiero takes a different approach in Section~4.2 of his 2004 dissertation (see \hyperref[erratum:restricted-analytic-admission]{Correction~203}).
For a positive infinitesimal \(x\) he uses Taylor polynomials at infinitesimal options of \(x\).
Their coefficients require values of the derivatives at those options, so he defines the function and its derivatives together.
In Section~\ref{geneticdefinable} only the function being adjoined may call itself recursively.
Proposition~\ref{prop:simultaneous-adjunction} treats simultaneous adjunction separately.
It remains to establish whether every induced restricted analytic operation has an individual genetic presentation on its full domain.

For the rank calculation we can proceed directly.
Let \(F\) be the interpretation on \(\sur\) of an \(r\)-ary restricted analytic symbol.
For every epsilon number \(\alpha\), van den Dries and Ehrlich give
\[
 F[\sur(\alpha)^r]\subseteq\sur(\alpha)
\]
by \cite[Proposition~4.7(2), p.~183]{vdDEhr00}, read with \cite[p.~295]{vdDEhr01Erratum}.
When \(r=1\), taking \(\alpha=\epsilon_\gamma\) gives \(VR(F,\gamma)=0\).
Every \(\varphi_{\beta+1}(\gamma)\) is itself an epsilon number, so there are no failures in the preservation test for \(BVR(F,\gamma)\).
Hence \(VR(F)=BVR(F)=0\).

For epsilon numbers \(\alpha<\delta\), Corollary~5.5 of \cite[p.~187]{vdDEhr00} also gives an elementary inclusion of the two whole trees with the induced restricted analytic functions and exponentiation.
Indeed, both are elementary in the same surreal expansion.
For other expansions the rank calculation alone leaves the question of witnesses for formulas unanswered.

\subsection{Novel Higher Veblen Rank Entire Genetic Functions}\label{newtheories}
Which higher-rank genetic functions yield a theory with a homogeneous universal model?
A bound on the birthdays of function values gives no such guarantee.
For an inductive theory with an infinite model one must still check joint embedding and amalgamation to apply Theorem~\ref{ehrlichmain}(1).
Even then, identifying the intended expansion of $\sur$ requires the extension test in Section~\ref{prelim:mtwithclasses}.
See Theorem~\ref{thm:historical-universal} for the obstruction.
%

\subsection{The log-atomic numbers: $\kappa$ and $\lambda$ maps}\label{sec:atomic-maps}
Following \cite{MMat01,BM00,BM01}, we also describe two additional maps necessary for studying log-atomic numbers and the Berarducci-Mantova derivative.
We shall give entire genetic presentations of both maps and determine their ranks.

First, we define the log-atomic numbers as follows:
\begin{defn}
Let $a\in \sur$ with $a>\N$.
We say $a$ is \textbf{log-atomic}\index{log-atomic number} if for all $n\in \N$, there is a $b_n\in \sur$ such that for the $n$-fold iterate of $\log$ we have \[\log^{(n)}(a)=\omega^{b_n}.\]
We denote the class of log-atomic numbers by $\mathbb{L}$.
\end{defn}
\begin{prop}
Let $\mathbb{E}=\epsilon"\ord$ denote the class of epsilon numbers.
Then $\mathbb{E}\subsetneq\mathbb{L}$
\end{prop}
\begin{proof}
This follows from the Fact \ref{logfacts}.
\end{proof}
Write $\exp_n$ and $\log_n$ for the $n$-fold iterates, including the identity at $n=0$.
All finite logarithms of a positive infinite number remain positive infinite.
We use the exp-log comparison of \cite[Definition~5.19 and Proposition~5.20, p.~29]{BM00}.
\begin{defn}
For any two \(x,y\in \sur\) such that \(x,y>\N\):
\begin{enumerate}
\item \(x\kpreceq y\) if \(x\le \exp_n(y)\) for some \(n\in \N\);
\item \(x\kprec y\) if \(x<\log_n (y)\) for all \(n\in \N\);
\item \(x \kasymp y\) if \(\log_n(y)\le x\le \exp_n(y)\) for some \(n\in \N\).
\end{enumerate}
One may make the upper inequality strict by increasing $n$.
We say that $x$ and $y$ belong to the same \textbf{exp-log class}\index{exp-log class} if $x\kasymp y$.
\end{defn}
\begin{prop}
\(\kasymp\) is an equivalence relation.
\end{prop}
\begin{prop}
If $x,y>\N$ and $x\logasymp y$, that is, $\log_n(x)\sim\log_n(y)$ for some $n$, then $x\kasymp y$.
\end{prop}
The finer classes are the levels defined below.
We first parametrize the exp-log classes.
\begin{defn}
For the canonical options of $x\in\sur$ put
\[\kappa(x):=\game{\exp_n(0),\exp_n(\kappa(x^L))}{\log_n(\kappa(x^R))}\]
where $n\in\N$.
The first Left family is present even when $x$ has no Left options.
\end{defn}
By \cite[Definition~5.21, Remark~5.22 and Theorem~5.23, p.~29]{BM00}, $\kappa$ is defined on all of $\sur$ and selects the simplest members of the exp-log classes.
Its values are log-atomic.
\begin{rem}
We have $\kappa(0)=\omega$ and $\kappa(1)=\epsilon_0$.
\end{rem}
\begin{prop}\label{kappavr1}
For every $x\in\sur$,
\[
 \iota(\kappa(x))\le\epsilon_{\iota(x)},
 \qquad VR(\kappa)=BVR(\kappa)=1.
\]
\end{prop}
\begin{proof}
Write $K_\vartheta=\sur(\vartheta)$.
We use the field operations, $\exp$ and $\log$ on positive arguments inside each $K_{\epsilon_\alpha}$ by \cite[Corollaries~4.9 and~5.5, pp.~184, 187]{vdDEhr00}, read with \cite[p.~295]{vdDEhr01Erratum}.

Induct on $\alpha=\iota(x)$.
Each canonical option $y$ of $x$ has birthday $\beta<\alpha$.
Thus
\[
 \iota(\kappa(y))\le\epsilon_\beta<\epsilon_\alpha .
\]
Every Left value $\exp_n(0)$ or $\exp_n(\kappa(x^L))$ and every Right value $\log_n(\kappa(x^R))$ lies in $K_{\epsilon_\alpha}$.
The logarithms are defined throughout since the recursive values are positive infinite.
This also covers $x=0$, with only the first Left family present.
The set of option birthdays may be cofinal in $\epsilon_\alpha$.
The birthday of the simplest separator is at most the supremum of their successors, hence at most $\epsilon_\alpha$.

Put $\vartheta=\varphi_2(\gamma)$.
Since $\epsilon_\vartheta=\vartheta$, for $\iota(x)<\vartheta$ we obtain
\[
 \iota(\kappa(x))\le\epsilon_{\iota(x)}<\epsilon_\vartheta=\vartheta.
\]
This gives $BVR(\kappa)\le1$ and therefore $VR(\kappa)\le1$.
At height $\epsilon_0$ the input $1$ belongs to the tree and $\kappa(1)=\epsilon_0$ does not.
Both ranks are consequently one.
\end{proof}

See also \cite[Remark~5.22 through Proposition~5.24, p.~29]{BM00}.
\begin{fact}
\begin{enumerate}
\item \(x\le_s y\) if and only if \(\kappa(x)\le_s \kappa(y)\).
\item For all \(x>\N\), there exists \(\kappa(y)\le_s x\) such that \(\kappa(y)\kasymp x\), so each \(\kappa(y)\) is the simplest element in its respective equivalence Class.
\item \(x<y\) implies that \(\kappa(x)\kprec \kappa(y)\).
\item Each $\log_n(\kappa(x))$ is a monomial of the form $\omega^{\omega^y}$ for some $y$.
\item \(\kappa(\sur)\subset \mathbb{L}\).
\item There are numbers in \(\mathbb{L}\) which cannot be obtained from \(\kappa(\sur)\) by finitely many applications of \(\log\) and \(\exp\)
\end{enumerate}
\end{fact}
For the pre-derivation we need the negative ordinal indices.
By \cite[Remark~5.25, p.~30]{BM00}, for $\alpha\in\ord$ we have
\[
 \kappa(-\alpha)=
 \game{m}{\log_n(\kappa(-\beta))}
 \qquad(m,n\in\N,\ \beta<\alpha).
\]
Indeed the canonical Right options of $-\alpha$ are the $-\beta$ for $\beta<\alpha$, and there are no Left options.
The real sequence $\exp_n(0)$ and the naturals are mutually cofinal.
Thus $\kappa(-\alpha)$ is the simplest positive infinite number below every indicated Right option.
At $\alpha=0$ only the naturals remain on the Left and the Right side is empty.

\begin{prop}
The sequence $\langle\kappa(-\alpha)\mid\alpha\in\ord\rangle$ is decreasing and coinitial in the positive infinite numbers.
In particular $\mathbb L$ is coinitial there.
\end{prop}
\begin{proof}
Given $x>\N$, choose $y$ with $\kappa(y)\kasymp x$.
Choose an ordinal $\alpha$ with $-\alpha<y$.
Then $\kappa(-\alpha)\kprec\kappa(y)$, hence $\kappa(-\alpha)<x$.
Strict decrease follows from strict increase of $\kappa$.
See \cite[Proposition~5.26, p.~30]{BM00}.
\end{proof}

\begin{defn}
For $a,b>\N$ we say that $a$ and $b$ have the same \textbf{level}\index{level} if $\log_n(a)\sim\log_n(b)$ for some $n\in\N$.
A $\lambda$-number is the simplest member of its level.
For the canonical options of $x\in\sur$ put
\[
 \lambda(x)=
 \game{k,\ \exp_h\bigl(k\log_h(\lambda(x^L))\bigr)}
      {\exp_h\bigl(\tfrac1k\log_h(\lambda(x^R))\bigr)} .
\]
Here $h$ and $k$ vary independently over the positive integers.
The constant Left family uses only $k$.
\end{defn}
Berarducci and Mantova prove that this recursion defines an increasing map on all surreal inputs, uniform under changes of presentation \cite[Definition~5.12 through Corollary~5.15, pp.~27--28]{BM00}.
Every level has a unique representative of this form, and $x\le_s y$ if and only if $\lambda(x)\le_s\lambda(y)$ \cite[Remark~5.14 and Proposition~5.16, p.~28]{BM00}.

\begin{rem}
We have $\lambda(0)=\omega$, $\lambda(1)=\exp(\omega)$ and $\lambda(n)=\exp_n(\omega)$ for $n\in\N$ \cite[Remark~5.18, pp.~28--29]{BM00}.
We verify $\lambda(\omega)=\epsilon_0$ in the proof of Proposition~\ref{lambdavr1}.
\end{rem}
\begin{theorem}
The $\lambda$-numbers are exactly the log-atomic numbers.
\end{theorem}
\begin{proof}
This is \cite[Corollaries~5.9 and~5.17, pp.~26--28]{BM00}.
\end{proof}

\medskip
\phantomsection\label{proof:atomic-admission}
\noindent\textbf{Entire genetic presentations of $\kappa$ and $\lambda$.}
Why can we use the logarithm here?
Take any value $z$ of either map and any $n\in\N$.
By log-atomicity $\log_{n+1}z=\omega^b$ for some $b>0$, since this iterate is positive infinite.
By Fact~\ref{expfacts}(5),
\[
 \log_n z=\exp(\omega^b)=\omega^{\omega^{g(b)}}.
\]
It therefore suffices to construct an entire genetic function $T$ with
\[
 T(\omega^{\omega^a})=\omega^{h(a)}=\log(\omega^{\omega^a})
 \qquad(a\in\sur).
\]
The last equality follows from $g(h(a))=a$.

We use the genetic function $M$ constructed in the counterexample to Conjecture~\ref{contvrconj}.
That construction uses the step function, arithmetic and maximum and is independent of either map under consideration.
For the proof write
\[
 p(x)=\max(1,x),\qquad e_x=\operatorname{ind}(p(x)),\qquad M(x)=\omega^{e_x}.
\]
Thus $e_x\ge0$ and $e_x$ is nondecreasing in $x$.
We use the exponents to verify the cuts, without assuming that the operation $\operatorname{ind}$ is genetic.
Recall that $\omega^a$ is an initial segment of every positive member of its Archimedean class and the omega map preserves simplicity \cite[Theorems~5.2--5.3, pp.~55--57]{Gonshor}.

\medskip
\noindent\textit{Taking square roots of the monomials.}
First adjoin $Q(x)=\omega^{e_x/2}$.
For any set representation $x=\game{A}{B}$ take $0$ on the Left and $M(x)+1$ on the Right.
For each indicated option $t$ put $q=Q(t)$ and $r=M(x)q/M(t)$.
Add the following pairs of bounds for $n\in\N$.
\[
\begin{array}{lcc}
 &\text{Left}&\text{Right}\\ \hline
 t\in A,\ M(t)<M(x)&nq&r/2^n\\
 t\in B,\ M(t)>M(x)&nr&q/2^n\\
 t\in A\cup B,\ M(t)=M(x)&q/2&2q
\end{array}
\]
Here $r=\omega^{e_x-e_t/2}$, so all bounds are strict.
If the last row occurs, every separator is in the Archimedean class of $Q(x)$, hence extends $Q(x)$.

Otherwise
\[
 e_x=\game{e_v\ (v\in A)}{e_w\ (w\in B)}.
\]
Indeed $e_x$ separates the sides, which suffices when $e_x=0$.
If $e_x>0$ and a proper prefix $d$ of $e_x$ separated them, strict comparison of the monomials would give $A<\omega^d<B$.
But $\omega^d<_s M(x)\le_s x$ since $x$ is positive infinite.
This contradicts simplicity.
Multiply the displayed cut by $1/2=\game{0}{1}$ using the Conway product to obtain
\[
 e_x/2=\game{e_v/2,\ e_x-e_w/2}{e_w/2,\ e_x-e_v/2}.
\]
The first two rows and the fixed Left zero give precisely the omega cut at this exponent.
The extra Right bound $M(x)+1$ exceeds $Q(x)$, so simplicity is preserved.
By finite composition we now have $D_j(x)=Q^{\circ j}(M(x))=\omega^{e_x/2^j}$ for $j\in\N$.

\medskip
\noindent\textit{Taking the logarithms we need.}
For $e_x>0$ write $a_x=\operatorname{ind}(e_x)$.
We shall adjoin
\[
 T(x)=
 \begin{cases}
  1 & e_x=0,\\
  \omega^{h(a_x)} & e_x>0.
 \end{cases}
\]
If $x=\omega^{\omega^a}$, then $e_x=\omega^a$ and $a_x=a$, as required.
For example, $T(2\omega)=T(\omega)$, whereas $\log(2\omega)=\log 2+\log\omega$.

To select the terms put $s\preceq t$ here if $e_s\le k e_t$ for some $k\in\N$.
This is the test $M(s)\le M(t)^k$ for some $k$.
With $U_0$ the nonnegative step of Section~\ref{primitivecharacteristicfunctions}, its indicator is
\[
 \game{U_0(M(t)^k-M(s))-1\quad(k\in\N)}{}.
\]
It has no predecessor slots and is $1$ if a Left option is zero and $0$ otherwise.
Also $e_x>0$ is tested by $M(x)>1$.
Write $t\asymp x$ here for comparison in both directions and $t\prec x$ for $t\preceq x$ and $x\npreceq t$.

For $e_x>0$ take all $n$ on the Left and all $D_j(x)/2^n$ on the Right, with $j,n\in\N$ independent.
For $e_x=0$ take $0$ and $2$ respectively.
Write $l_0,r_0$ for these fixed bounds at $j=n=0$.
For $t$ in the indicated side put $u=T(t)$ and add the following pairs for $n\in\N$.
\[
\begin{array}{lcc}
 &\text{Left}&\text{Right}\\ \hline
 t\in A,\ t\prec x&nu&r_0\\
 t\in B,\ x\prec t&l_0&u/2^n\\
 t\in A\cup B,\ t\asymp x&u/2&2u
\end{array}
\]
For $e_x>0$ the cut for $h(a_x)$ gives $0<h(a_x)<\omega^{a_x}/2^k$ for all $k$.
Since $e_x\sim\omega^{a_x}$, the two families $e_x/2^j$ and $\omega^{a_x}/2^k$ are mutually coinitial.
Thus $h(a_x)<e_x/2^j$ for every $j$.
This proves strictness of the fixed bounds.
Among positive exponents the strict comparisons in the table give strict inequalities of their leading exponents, and $h$ is strictly increasing.
The corresponding values of $T$ therefore lie in strictly ordered Archimedean classes.
This holds also when the smaller exponent is zero, since then the smaller value is $1$ and the larger one is positive infinite.
All the bounds are consequently strict.

For $e_x=0$ the fixed Left zero suffices for simplicity of $1$.
If $t\asymp x$ then $T(t)=T(x)$, and again the last pair forces every separator to extend the intended monomial.
It remains to consider $e_x>0$ with no such option.
The preceding cut for $e_x$ applies, and now
\[
 a_x=\game{a_v\ (v\in A,\ e_v>0)}{a_w\ (w\in B)}.
\]
Indeed every $e_w$ is positive.
If a proper prefix $d$ of $a_x$ separated these sides, then $\omega^d$ would separate the sides for $e_x$, including the zero Left exponents.
This contradicts $\omega^d<_s\omega^{a_x}\le_s e_x$.

Apply the uniform cut for $h$ to this representation and then the omega cut to its output.
The Left exponent $0$ contributes the naturals and the exponents $h(a_v)$ contribute $nT(v)$.
Options with $e_v=0$ merely repeat the naturals.
The Right exponents $h(a_w)$ contribute $T(w)/2^n$.
The remaining Right exponents $\omega^{a_x}/2^k$ can be replaced by $e_x/2^j$ by the mutual coinitiality just proved.
This gives precisely the fixed Right family $D_j(x)/2^n$.
Hence the simplest separator is $T(x)$.

\medskip
\noindent\textit{Checking the adjunctions.}
In each table a previously constructed indicator $c$ selects between two expressions $u,v$ by $cu+(1-c)v$.
Both expressions are defined on every assignment, and the denominator $M(t)$ in the first table is positive and uses only an earlier operation.
The term families are countably indexed and each term uses at most one predecessor slot, so joint evaluation on set sides gives sets.
For each adjunction in turn, simplicity induction identifies the canonical recursion, and the same calculations on arbitrary set representations prove uniformity by Theorem~\ref{equivuniformity}.

Finally $T^{\circ n}(z)=\log_n z$ by induction for every log-atomic $z$.
Replace each $\log_n$ in the two defining cuts by $T^{\circ n}$.
In the $\lambda$ cut first form the earlier functions $z\mapsto\exp_h(cT^{\circ h}(z))$ for $c=k,1/k$ by composition.
Each recursive slot value may serve as the constant part of an affine argument in \eqref{genetic:finite-arity-adjunction}.
The constant Left families are unchanged.
Thus on the intended recursive values every option agrees with the original one.
Canonical induction and the uniformity of the two original cuts \cite[Corollary~5.15 and Remark~5.22, pp.~28--29]{BM00} give two individual entire genetic presentations.

\begin{prop}\label{lambdavr1}
For every $x\in\sur$,
\[
 \iota(\lambda(x))\le\epsilon_{\iota(x)},
 \qquad VR(\lambda)=BVR(\lambda)=1.
\]
\end{prop}
\begin{proof}
Induct on $\alpha=\iota(x)$.
For each canonical option $y$, $\iota(\lambda(y))\le\epsilon_{\iota(y)}<\epsilon_\alpha$.
Every $\lambda(y)$ is positive infinite.
Hence the finite iterates $\log_h(\lambda(y))$ are defined and stay in $K_{\epsilon_\alpha}$.
For any positive integers $h,k$, that field contains $k$, its reciprocal and the two products
\[
 k\log_h(\lambda(x^L)),\qquad
 k^{-1}\log_h(\lambda(x^R))
\]
whenever the respective option is present.
Applying $\exp_h$ keeps each value in the same tree, by the closure used in Proposition~\ref{kappavr1}.
The constant Left options also belong to the tree.
Taking the simplest separator gives $\iota(\lambda(x))\le\epsilon_\alpha$.
At $\vartheta=\varphi_2(\gamma)$ the strict inequality $\epsilon_{\iota(x)}<\vartheta$ again holds for every $x\in K_\vartheta$.
Thus $VR(\lambda)\le BVR(\lambda)\le1$.

We verify the lower bound at $\omega$.
Its options are the naturals on the Left.
Each $\lambda(n)=\exp_n(\omega)$ belongs to $K_{\epsilon_0}$, so the same option calculation, now with the single budget $\epsilon_0$, gives $\iota(\lambda(\omega))\le\epsilon_0$.
Conversely $\lambda(\omega)$ exceeds every $\exp_n(\omega)$ by strict increase.
These are the recursive Left options of $\kappa(1)$.
It also exceeds every $\exp_n(0)$, and there are no Right options for $\kappa(1)$.
Hence
\[
 \epsilon_0=\kappa(1)\le_s\lambda(\omega).
\]
The birthday bound forces equality.
Since $\omega<\epsilon_0$, the first epsilon tree fails the rank-zero test.
\end{proof}

\begin{theorem}\label{restored:log-atomic-closure}
For every ordinal $\gamma$, put $\alpha=\varphi_2(\gamma)$ and $A_\gamma=\sur(\alpha)$.
Then
\[
 \kappa[A_\gamma]\subseteq A_\gamma,\qquad
 \lambda[A_\gamma]\subseteq A_\gamma .
\]
\end{theorem}
\begin{proof}
For either map $f$, Propositions~\ref{kappavr1} and~\ref{lambdavr1} give $\iota(f(x))\le\epsilon_{\iota(x)}<\epsilon_\alpha=\alpha$ whenever $\iota(x)<\alpha$.
This checks preservation at the input height itself.
The growth test $VR(f,\gamma)\le1$ only uses inputs of birthday below $\epsilon_\gamma$.
\end{proof}

Fix any $\gamma$.
Every finite composition of $\kappa$ and $\lambda$ preserves this same $A_\gamma$.
Indeed, starting with any branch $x$ of birthday below $\alpha$, the first value again has birthday below $\alpha$ and so is an admissible input for the next map.
For example,
\[
 x\in A_\gamma\quad\Longrightarrow\quad
 \lambda(x),\ \kappa(\lambda(x)),\ \lambda(\kappa(\lambda(x)))
 \in A_\gamma .
\]
The choice of height is independent of the branch and the number of compositions.
Proposition~\ref{prop:atomic-heights} describes the classes witnessed in these trees and determines which other heights also work.

\subsubsection{\(\partial_{BM}\)}\label{BMderivative}
The genetic presentations of $\kappa$ and $\lambda$ give us functions used in the study of the log-atomic numbers.
We can ask two further questions about the Berarducci--Mantova derivative.
Does it preserve the same trees, and can we construct it by an individual genetic recursion?
We answer the first question below.
The second remains open here.
In \cite{BM00} Berarducci and Mantova provide a construction of a derivative \(\partial_{BM}\) such that \((\sur,+,\cdot,\exp,\partial_{BM})\) is a Hardy type series derivation.
More precisely, \(\sur\) can be equipped with a derivation so that \(\sur\) is a Liouville closed H-field such that \(\partial_{BM}\) is surjective and sends infinitesimals to themselves.\\
We provide the definitions of surreal pre-derivations \(D_\mathbb{L}\) and surreal derivations \(D\) in such a way to make \((\sur,D)\) an H-field, a generalized notion of a Hardy field.
Afterwards, we will provide the definition of the Berarducci-Mantova derivative, and then explore some immediate facts and properties of the derivative. 
\begin{defn}
A \textbf{(surreal) pre-derivation} is a map \(D_\mathbb{L}:\mathbb{L}\to \R_{>0}\mathfrak{M}\) such that 
\begin{enumerate}
\item \(\log(D_{\mathbb{L}}(\lambda))-\log(D_\mathbb{L}(\mu))\prec \max \{\lambda,\mu\}\).
\item \(D_\mathbb{L}(\exp(\lambda))=\exp(\lambda)D_\mathbb{L}(\lambda)\) for all \(\lambda,\mu\in \mathbb{L}\).
\end{enumerate}
A \textbf{surreal derivation} is a function \(D:\sur\to \sur\) with the following properties:
\begin{enumerate}
\item (Leibniz rule): \(D(xy)=xD(y)+yD(x)\)
\item (Strong Additivity): \(D(\sum\limits_{i\in I}x_i)=\sum\limits_{i\in I}D(x_{i})\) for all summable sequences \(\langle x_i\mid i\in I\rangle\)
\item (Compatibility): \(D(\exp(x))=\exp(x)D(x)\)
\item (Real constant field): \(\ker(D)=\R\)
\item (H-field): if \(x>\N\), then \(D(x)>0\)
\end{enumerate}
\end{defn}
The following facts are true for all surreal derivations \(D\):
\begin{fact}
\begin{enumerate}
\item if \(1\not\asymp x\succ y\), then \(D(x)\succ D(y)\);
\item if \(1\not\asymp x\sim y\), then \(D(x)\sim D(y)\);
\item if \(1\not\asymp x \asymp y\), then \(D(x)\asymp D(y)\)
\item For \(x,y\in \sur\), if \(x,y,x-y\) are all positive infinite, then
\[\log(D(x))-\log(D(y))\prec x-y\preceq \max\{x,y\}\]
\end{enumerate}
\end{fact}
Berarducci-Mantova define their derivation \(\partial_{BM}\) first by defining one on \(\mathbb{L}\to \sur_{>0}\), and then extending the definition to all of \(\sur\) by means of path-derivatives.
\begin{defn}
For \(\lambda\in \mathbb{L}\), with \(\alpha\) ranging over the ordinals, let
\[\partial_\mathbb{L}(\lambda):=\exp\left(-\sum\limits_{\lambda \kpreceq
\kappa(-\alpha)}\sum\limits_{i=1}^\infty \log^{(i)}(\kappa(-\alpha))+\sum\limits_{i=1}^\infty\log^{(i)}(\lambda)\right)\]
Since \(\langle\log^{(i)}\lambda\rangle\) is a strictly decreasing sequence of monomials, it is summable.
Similarly, \(\langle \kappa(-\alpha) \rangle\) is decreasing, so \(\langle \log^{(i)}(\kappa(-\alpha)) \rangle\) will also be summable.
Furthermore, if \(\lambda=\kappa(-\alpha)\) for some ordinal \(\alpha\), then the terms \(\log^{(i)} (\lambda)\) cancel out, and we find that
\[\partial_\mathbb{L}(\lambda)=\exp\left(-\sum\limits_{\beta<\alpha}\sum\limits_{i=1}^\infty
\log^{(i)}(\kappa(-\beta))\right)\] with \(\partial_\mathbb{L}(\omega)=\partial_\mathbb{L}(\kappa(0))=1\).
\end{defn}
We now define paths and path derivatives, before we define \(\partial_{BM}\) with respect to the pre-derivative \(\partial_\mathbb{L}\).
\begin{defn}
A \textbf{path} is a sequence \(P:\N\to \R^\times\mathfrak{M}\) such that for every \(n\in \N\), \(P(n+1)\) is a term of \(\ell(P(n))\).
\(\mathcal{P}(x)\) is the set of paths such that \(P(0)\) is a term of \(x\).
Given a path \(P\), the \textbf{path derivative} \(\partial(P)\in \R\mathfrak{M}\) is defined as follows:
\begin{enumerate}
\item if for some \(n\in \N\) such that \(P(n)\in \mathbb{L}\), set \(\partial(P)=\prod\limits_{i<n} P(i)\cdot \partial_L(P(n))\);
\item if for all \(n\in \N\), \(P(n)\notin \mathbb{L}\), set \(\partial(P)=0\).
\end{enumerate}
We define the \textbf{Berarducci-Mantova} derivative \(\partial:\sur\to\sur\) by
\[\partial(x):=\sum\limits_{P\in \mathcal{P}(x)}\partial(P)\]
Given \(x\in \sur\backslash \R\), the \textbf{dominant path} of \(x\) is the path \(Q\in \mathcal{P}(x)\) such that \(Q(0)\) is the term of maximum non-zero \(\ell\) value of \(x\) and \(Q(i+1)\) is the leading term of \(\ell(Q(i))\) for all \(i\in \N\).
\end{defn}
We now state many facts about the pre-derivative, paths, and the Berarducci-Mantova derivative:
\begin{fact}
\begin{enumerate}
\item For all \(\lambda,\mu\in\mathbb{L}\), \(\log(\partial_\mathbb{L}(\lambda))-\log(\partial_\mathbb{L}(\mu))\prec \max\{\lambda,\mu\}\)
\item For all \(\lambda\in \mathbb{L}\), \(\partial_\mathbb{L}(\exp(\lambda))=\exp(\lambda)\partial_\mathbb{L}(\lambda)\)
\item If \(P\) is a path, then \(1\prec P(i+1)\preceq \log(|P(i)|)\prec P(i)\) for all \(i>0\).
\item If \(t\preceq u\) are both monomial terms, and \(v\) is a term of \(\ell(t)\) but not \(\ell(u)\), then \(v^n\prec \frac{u}{t}\) for all \(n\in \N\).
\item If \(P,Q\) are two paths such that \(\partial(P),\partial(Q)\ne 0\), then if \(P(0)\preceq Q(0)\) and \(P(1)^n\prec \cfrac{Q(0)}{P(0)}\) for all \(n\in \N\), then \(\partial(P)\prec \partial(Q)\).
\item Extending item~(5), let \(P,Q\) be two paths with nonzero path derivatives. If there exists an \(n\) such that for all \(m\le n\), \(P(m)\preceq Q(m)\), and \(P(n+1)^k\prec \cfrac{Q(n)}{P(n)}\) for all \(k\in \N\), then \(\partial(P)\prec \partial(Q)\).
\item If P,Q are two paths with non-zero path derivative and there exists an \(n\in \N\) such that for all \(m\le n\), \(P(m)\preceq Q(m)\) and \(P(n+1)\) is not a term of \(\ell(Q(n))\), then \(\partial (P)\prec \partial(Q)\).
\item Given \(P\in \mathcal{P}(x)\), \(NR(P(0))\le NR(x)\), and if \(NR(P(0))=NR(x)\), then the minimum \(\mathfrak{m}\) of \(S(x)\) is such that \(P(0)=r\mathfrak{m}\) for some \(r\in \R^\times\).
\item Similarly, for all \(n\in \N\), \(NR(P(n+1))\le NR(P(n))\) and if equality holds, then there is a minimum \(\mathfrak{m}\) in \(S(\ell(P(n)))\) such that \(P(n+1)=r\mathfrak{m}\) for some \(r\in \R^\times\).
\item For all \(x\in \sur\), there is at most one path \(P\in \mathcal{P}(x)\) such that \(NR(P(n))=NR(x)\) for all \(n\in \N\).
\item If \(x\in \sur\backslash \R\) with dominant path \(Q\), then \(\partial(Q)\ne 0\) and \(\partial(Q)\) is the leading term of \(\partial(x)\).
\item \(\ker\partial=\R\).
\item If \(x>\N\), then \(\partial(x)>0\)
\item \(\partial\) is strongly linear, and therefore strongly additive.
\item For all \(\gamma\in \mathbb{J}\), \(\partial\)(\(\exp\)(\(\gamma\)))=\(\exp\)(\(\gamma\))\(\partial\)(\(\gamma\)).
\item For all \(x,y\in \sur\), \(\partial(xy)=x\partial(y)+y\partial(x)\).
\item For all \(x\in \sur\), \(\partial(\exp(x))=\exp(x)\partial(x)\).
\end{enumerate}
\end{fact}
Using the facts above, we summarize the proof of summability from \cite[Proposition~6.20, pp.~34--35]{BM00}.
\begin{theorem}
For all \(x\in \sur\), the family \(\langle\partial(P)\mid P\in \mathcal{P}(x) \rangle\) is summable.
\end{theorem}
\begin{proof}
Zero contributions have empty support and do not affect summability.
Every nonzero contribution is a single term.
It therefore suffices to exclude a sequence of pairwise distinct paths \(P_j\in\mathcal P(x)\) with
\[
 \partial(P_j)\ne0,\qquad \partial(P_j)\preceq\partial(P_{j+1})\quad(j\in\N).
\]
Indeed, failure of reverse well-ordering gives a strictly increasing sequence of support monomials, while infinite multiplicity gives a constant sequence of monomials on distinct paths.

Suppose such a sequence exists. Let \(\alpha=NR(x)\) and let \(m\) be the first coordinate at which the paths do not all agree.
We argue by induction on \((\alpha,m)\) in lexicographic order.
Choose the term \(t=r\exp(\gamma)\) of maximum \(\ell\)-value among the \(P_j(0)\), using reverse well-ordering of the support of \(x\).
The nested rank inequalities give \(NR(\gamma)=NR(\ell(t))\le NR(t)\le\alpha\).
If \(NR(\gamma)=\alpha\), Fact~9(8) places \(t\) at the minimum of the support of \(x\).
Thus every \(P_j(0)=t\) and \(m>0\). Keep the entire sequence in this case.
If \(NR(\gamma)<\alpha\), start with an occurrence of \(t\) and repeatedly choose a term of maximum \(\ell\)-value in the remaining tail of the sequence.
After reindexing, in either case
\[
 t=P_0(0)\succeq P_1(0)\succeq P_2(0)\succeq\cdots.
\]
If \(P_j(1)\) were not a term of \(\gamma=\ell(P_0(0))\), Fact~9(7) at \(n=0\) would give \(\partial(P_j)\prec\partial(P_0)\), a contradiction.
Thus \(Q_j(n)=P_j(n+1)\) defines a path in \(\mathcal P(\gamma)\) for every \(j\).
By the path derivative formula, \(\partial(P_j)=P_j(0)\partial(Q_j)\), using Fact~9(2) if the initial term is log-atomic.
In particular \(\partial(Q_j)\ne0\), and division by the nonincreasing initial magnitudes in the domination order gives \(\partial(Q_j)\preceq\partial(Q_{j+1})\).

The shifted paths are pairwise distinct. Indeed, if \(Q_j=Q_k\) with \(j<k\), then \(P_j(0)\ne P_k(0)\).
Distinct terms of \(x\) have distinct monomials, so \(P_j(0)\succ P_k(0)\).
Multiplying by the common nonzero shifted derivative gives \(\partial(P_j)\succ\partial(P_k)\), a contradiction.
Let \(m'\) be the first coordinate at which the shifted paths do not all agree.
Either \(NR(\gamma)<\alpha\), or \(NR(\gamma)=\alpha\) and \(m'=m-1\).
In both cases the shifted sequence contradicts the induction hypothesis. This proves summability.
\end{proof}

\begin{theorem}
\(\partial_{BM}\) extends \(\partial_\mathbb{L}\).
\end{theorem}
\begin{proof}
By Fact~9(12)--(17), \(\partial_{BM}\) is a surreal derivation.
Let \(\lambda\in\mathbb L\). Each iterated logarithm of \(\lambda\), including \(\lambda\) itself, is a monomial.
Thus the only initial term is \(\lambda\), and at each step the logarithmic value is the next iterated logarithm, with just one term.
Hence \(\mathcal P(\lambda)=\{P\}\), where \(P(n)=\log^{(n)}(\lambda)\) \cite[Remark~6.12]{BM00}.
Since \(P(0)\in\mathbb L\), the empty product in the path derivative gives
\[
 \partial_{BM}(\lambda)=\partial(P)
 =\left(\prod_{i<0}P(i)\right)\partial_{\mathbb L}(\lambda)
 =\partial_{\mathbb L}(\lambda).
\]
\end{proof}

\medskip
\phantomsection\label{proof:bm-descent}
\noindent\textbf{Paths and simplicity.}
A path step need not be a permissible recursive call in Section~\ref{geneticdefinable}.
Take $x=-\omega$.
Its only term is $-\omega$, which is outside $\mathbb L$.
The next term is $\ell(-\omega)=\log\omega\in\mathbb L$, since we take the logarithm of the monomial.
Thus $\partial_{BM}(-\omega)=-\omega\,\partial_{\mathbb L}(\log\omega)=-1$.
But $\log\omega$ is positive, and every nonempty initial segment of the sign sequence of $-\omega$ starts with a minus.
A recursive call at $\log\omega$ would therefore be unavailable on the canonical input.
The same argument applies to the negative of any log-atomic number.
This rules out using the path steps themselves as canonical recursive calls.
It leaves open the possibility of a different uniform game giving the same values.

\begin{bmprop}[The two ranks of the derivative]\label{proof:bm-ranks}

For every epsilon number $\vartheta$ we have
\[
 \partial_{BM}\bigl(\sur(\vartheta)\bigr)\subseteq\sur(\vartheta),
 \qquad VR(\partial_{BM})=BVR(\partial_{BM})=0.
\]\end{bmprop}
\begin{proof}
Fix $x$ with $\alpha=\iota(x)<\vartheta$.
Two difficulties remain after summability.
The paths need not reach a log-atomic term at a common finite depth, and an infinite sum of numbers born before $\vartheta$ can have birthday $\vartheta$.
For example, the sum of $\omega^{-\xi}$ over $\xi<\vartheta$ has support of order type $\vartheta$.
We bound the birthdays of the contributions uniformly in the path and then bound the order type of the support.

\smallskip
\noindent\emph{A bound from simplicity.}
Suppose that every exponent in every option of a cut has birthday at most $A$.
Then every exponent in the simplest separator has birthday at most $A+_o1$.
Indeed, write the separator as $z+r\omega^b+w$ in standard form, where $b$ is the first exponent with birthday greater than $A$, if there is one.
Let $c$ be the initial segment of $b$ of length $A+_o1$.
Every exponent of birthday at most $A$ compares with $b$ and $c$ in the same way, by the sign comparison rule.
Consequently
\[
 z+\operatorname{sgn}(r)\omega^c
\]
still separates the cut.
In comparing an option with either number, a difference above the indicated monomial is unchanged.
If there is none, the sign of $r$ decides the comparison in both cases.
The new number is weakly simpler, since the omega map preserves simplicity, the signed monomial is weakly simpler than the term and we may prepend the common head in standard form \cite[Proposition~4.22, p.~21]{BM00}.
Simplicity forces equality, so $b=c$ and $w=0$.

Apply this observation to the canonical cut for $h$ in Section~\ref{explogg}.
By induction the recursive options have exponents of birthday at most $\iota(a)$, and the other nonzero options are dyadic multiples of $\omega^a$.
Thus
\[
 \omega^b\in S(h(a))\quad\Longrightarrow\quad \iota(b)\le\iota(a)+_o1.
\]
Here $S$ denotes the support in monomials.

\smallskip
\noindent\emph{A common bound along the paths.}
Write $P(n)=r_n\omega^{a_n}$ and put $\delta=\alpha+_o\omega<\vartheta$.
For each $n$ there is a $b_n$ with $\omega^{b_n}\in S(a_n)$ and $a_{n+1}=h(b_n)$, by the normal form of $\log(\omega^{a_n})$.
Since the birthday of an exponent is at most that of the number in whose normal form it occurs, the preceding estimate gives
\[
 \iota(b_n)\le\alpha+_o n,\qquad \iota(a_n)<\omega^\delta .
\]
For the second inequality use $\iota(a_0)\le\alpha$ and the estimate for $h$ in Proposition~\ref{hvr0gvr0}.
Thus all the path terms have birthdays at most $\omega^{\omega^\delta}<\vartheta$, including their real coefficients \cite[Lemmas~4.1--4.2, p.~181]{vdDEhr00}.

\smallskip
\noindent\emph{The pre-derivative at a log-atomic term.}
Suppose $L=P(k)\in\mathbb L$.
Thereafter $P(k+j)=\log^{(j)}L$.
Since the next logarithm is itself a monomial with coefficient one and $h$ is strictly increasing, the formula for $\log(\omega^{a_{k+j}})$ gives
\[
 P(k+j)=\omega^{\omega^{b_{k+j}}}.
\]
Write $u_{\beta,j}=(\omega\cdot_o\beta)+_o j$ for the ordinal index.
By Aschenbrenner, van den Dries and van der Hoeven \cite[Lemma~2.6 and Corollary~2.9, pp.~9--10 of v3]{AvDvH02},
\[
 \log^{(j)}\kappa(-\beta)=\omega^{\omega^{-u_{\beta,j}}}.
\]
In particular $b_k\ge -\iota(b_k)>-\delta\ge -u_{\delta,0}$ gives $L>\kappa(-\delta)$.
If $\beta>\delta$ then every finite exponential iterate of $\kappa(-\beta)$ lies below $\kappa(-\delta)$.
Hence $I_L=\{\beta:L\kpreceq\kappa(-\beta)\}$ is contained in $\delta+_o1$.

Apply the exponential formula for purely infinite series in Section~\ref{explogg} to the defining logarithmic sums.
Since $g(h(b))=b$, we get $\partial_{\mathbb L}(L)=\omega^E$ with
\[
 E=-\sum_{\beta\in I_L}\sum_{j<\omega}\omega^{-u_{\beta,j}}
       +\sum_{j<\omega}\omega^{b_{k+j}} .
\]
The index $j$ starts at zero because the first logarithm in the definition contributes the exponent of the original monomial.
The two sums have support orders at most $\omega\cdot_o(\delta+_o1)$ and $\omega$, respectively.
Indeed the first family decreases in lexicographic order and the second decreases with the logarithmic iterates.
All these monomials have birthdays at most $\omega^{\omega\cdot_o(\delta+_o1)}$.
The length of a sum in normal form is at most the natural product of its support order and a common bound on the term birthdays \cite[Lemma~4.2(3), p.~181]{vdDEhr00}.
Applying this to each sum, then the natural sum bound for addition and $\iota(\omega^E)\le\omega^{\iota(E)}$, gives one bound below $\vartheta$ independent of $P$ and $k$.

Choose $\eta<\vartheta$ so that $T=\omega^{\omega^\eta}<\vartheta$ strictly exceeds both this bound and the path term bound.
The tree $\sur(T)$ is closed under multiplication by the surd product bound of Theorem~\ref{surdiotapav}.
Every path contribution thus has birthday below $T$, irrespective of the length of its finite initial product.

\smallskip
\noindent\emph{Collecting the contributions.}
The support estimate we need is that of Bournez and Guilmant \cite[Corollary~6.44]{BournezGuilmant2022}.
We give the argument for the support monomials directly.
Write $M(x)$ for the monomials of the nonzero path contributions in decreasing order.
This is a well-order by summability.
Put $r=NR(x)$ and $\mu_r=\omega^{\omega^{r+_o1}}$.
We show that $M(x)$ has order type at most $\mu_r$.

For a path $P$ with nonzero contribution, bound the order type strictly before its monomial by $<\mu_r$.
Induct lexicographically on $r$ and the first log-atomic index $k$ of $P$.
At smaller rank $s$ the bound on all strict initial segments gives order type at most $\mu_s<\mu_r$ for the whole order.
Write $t=P(0)$ and $v=\ell(t)$.
Consider a path $Q$ contributing a strictly larger monomial.
\begin{itemize}
\item If $Q(0)\succ t$, it is a path in the nonzero proper truncation of $x$ above $t$, of smaller nested rank.
\item If $Q(0)=t$, there is no such $Q$ when $k=0$.
Otherwise shift both paths once to paths in $v$.
The common factor $t$ preserves comparison of monomials, $NR(v)\le r$, and the first hit for the shifted $P$ is $k-1$.
\item If $Q(0)\prec t$, the term $t$ is not last, so $NR(v)\le NR(t)<r$.
By Fact~9(7), $Q(1)$ must be a term of $v$.
Hence the shifted $Q$ is a path in $v$.
The contributing monomial is a product of one from $S(x)$ and one from $M(v)$.
The support of $x$ has order type at most $r+_o1$. Indeed, at each nonzero position the preceding nonempty truncation has rank below $r$, and these ranks increase strictly. The order type is therefore at most $1+_o r\le r+_o1$.
Choosing a representing pair for each product orders a subset of the two orders compatibly with their coordinate order.
The natural product therefore bounds the resulting order type.
\end{itemize}
Both factors in this last bound are below $\mu_r$, which is closed under natural products and finite natural sums.
The union of the three parts still has order type below $\mu_r$.
This proves the induction, including the case of an empty support.

Every strict nested predecessor is simpler \cite[Theorem~4.26]{BM00}, whence $r\le\iota(x)$ by induction.
Thus $\mu_r<\vartheta$.
After collection and cancellation the support of $\partial_{BM}(x)$ is contained in $M(x)$.
Each surviving monomial occurs in a contribution of birthday below $T$.
With its new real coefficient its birthday is at most $\omega^T$ by the real multiple bound.
One last application of \cite[Lemma~4.2(3)]{vdDEhr00} gives $\iota(\partial_{BM}(x))<\vartheta$.
Corollary~\ref{cor:bvr-rank-zero} and Proposition~\ref{vrk0funcs} give the two equalities.
\end{proof}

\begin{bmprop}[Tameness and the intermediate value property]\label{proof:bm-levels}

Let $D$ be any surreal derivation.
In the sense of Fornasiero \cite[Definitions~3.1--3.3 and~3.13]{Fornasiero2006RecursiveDO}, $D$ fails tameness, strong tameness and the sup property.
Nevertheless $D$ is uniformly continuous in the order sense, and if $D$ is onto it has the intermediate value property.
In particular all these conclusions apply to $\partial_{BM}$ by \cite[Theorem~6.30, Proposition~7.6 and Theorem~7.7]{BM00}.\end{bmprop}
\begin{proof}
We have $D(n)=0$ for every natural number and $D(\omega)>0$.
At the gap $\zeta=\sup_{\sur^\mathcal D}\N$, every left neighbourhood contains a zero, so neither strict sign at level zero is possible there.
On $(0,\omega)$ no finite partition can put all the positive integers at its endpoints.
Finally the class
\[
 X=\{x:-1<x<\omega,\ D(x)\le0\}
\]
contains $\N$, and each $x\in X$ is bounded above by a natural number by the H-field axiom.
It has precisely the upper bounds of $\N$.
If $s$ is one such bound, so is $s-1$.
Thus $X$ is bounded and has no surreal supremum.

For every positive infinitesimal $u$ we have $D(u)<0$ by applying the product rule to $u\cdot u^{-1}$.
Consequently $|z|<u$ implies $|D(z)|<-D(u)$, by applying this sign rule to $u\pm z$.
Given $\varepsilon>0$, put $v=1/\omega$ and choose
\[
 0<t<\min\{v,\varepsilon/(-2D(v))\}.
\]
For $|x-y|<t^2$ it follows that
\[
 |D(x)-D(y)|<-D(t^2)=-2tD(t)<-2tD(v)<\varepsilon.
\]
This proves uniform continuity.

For the intermediate value assertion, let $a<b$ and let $d$ lie strictly between $D(a)$ and $D(b)$ in either order.
Choose $y$ with $D(y)=d$.
It suffices to find a real number strictly between $a-y$ and $b-y$.
These endpoints have derivatives of opposite signs.
An infinite endpoint has derivative of its own sign.
A finite endpoint with nonzero derivative has a nonzero infinitesimal difference from its real part, and its derivative has the opposite sign to this difference.
If the finite endpoints have different real parts, choose a real strictly between their real parts.
If they have the same real part, the opposite signs put that real strictly between the endpoints.
If just one endpoint is infinite, choose a real beyond the finite endpoint in the direction of the infinite one. If both are infinite they have opposite signs, so zero suffices.
Adding $y$ to the chosen real gives the desired preimage.
\end{proof}

\begin{rem}
Following Berarducci and Mantova \cite[Remark~6.31 and Definition~8.1]{BM00}, let
\(K=\R\langle\langle\mathbb L\rangle\rangle\) be the smallest subfield of \(\sur\) containing \(\R\cup\mathbb L\) and closed under exponentiation, logarithms of positive elements and sums of summable families.
The logarithmic sums defining \(\partial_{\mathbb L}\) belong to \(K\), since their arguments \(\lambda\) and \(\kappa(-\alpha)\) are log-atomic.
Exponentiation and Theorem~62 therefore give \(\partial_{BM}(\mathbb L)\subseteq K\).

Write \(D=\partial_{BM}\) and put \(F=\{x\in K:D(x)\in K\}\).
The field derivation laws make \(F\) a subfield, and it contains \(\R\cup\mathbb L\).
The identities \(D(\exp x)=\exp(x)D(x)\) and \(D(\log y)=D(y)/y\) for \(y>0\) give closure under exponentiation and logarithms.
For a summable family in \(F\), strong additivity makes the family of derivatives summable with sum equal to the derivative of the original sum.
Both sums lie in \(K\), so the original sum lies in \(F\).
Minimality now gives \(F=K\).
Thus \(D\) restricts to a derivation on \(K\) with constants \(\R\).
Elements greater than every real have positive derivative by Fact~9(13), and every finite element of \(K\) differs from its real constant term by an infinitesimal in \(K\).
Hence \(K\) with this restriction is an H-field.
\end{rem}
\begin{corollary}
Let \(d:\mathbb{L}\to \sur_{>0}\) be a map such that:
\begin{enumerate}
\item for all \(\lambda,\mu\in \mathbb{L}\), \(\log(d(\lambda))-\log(d(\mu))\prec \max\{\lambda,\mu\}\);
\item for all \(\lambda\in\mathbb{L}\), \(\,d(\exp(\lambda))=\exp(\lambda)d(\lambda)\);
\item \(d(\mathbb{L})\subset \R^\times\mathfrak{M}\).
\end{enumerate}

Then \(d\) extends to a surreal derivation \(D\) on \(\sur\) \cite[Theorem~6.32]{BM00}.
\end{corollary}
\begin{rem}
It is a worthwhile exercise to check that the following are entire genetic functions: $+; -; \times; \omega; \e; \varphi_\alpha; \exp$.
Furthermore, one can define the Krull valuation $\ell$ as a genetic function on all non-zero surreal numbers.
\end{rem}

\section{$T_\mathcal{G}$}\label{TGtheories}
The published program asks for a first-order theory of real closed fields with specified genetic operations.
Can the surreal interpretation supply a homogeneous universal model?
Do joint embedding and strong amalgamation hold?
The first step is to determine which truncations satisfy the selected axioms.
We distinguish this theory from the true fragment considered below.

The other two aims of the original program remain questions.
One is to construct a value group $\Gamma_{\mathcal G}$ from the field generated by rational inputs and their term values, and to define $\mathcal G$-structured Hahn fields.
The other is to characterize initial representations of models by truncation-closed subfields of such Hahn fields with a cross-section.
The transfer argument here concerns specified inclusions of trees.

\begin{defn}
Fix a set $\mathcal G$ of codes for entire genetic functions, with the chosen dependencies and joint evaluation of Section~\ref{generationsandancestors}.
For an ordered subfield $K$ of $\sur$ put
\[
 \mathcal G^*[K]=\operatorname{Frac}
 \bigl(K[\,g(\bar a):g\in\mathcal G^*,\ \bar a\in K^{n_g}\,]\bigr),
\]
where $n_g$ is the arity and the empty tuple supplies the constants.
This spells out the tuple convention in the published construction.
Put $K_0=\mathcal G^*[\Q]$, $K_{n+1}=\mathcal G^*[K_n]$ and
\[
 Q_{\mathcal G}=\bigcup_{n<\omega}K_n .
\]
This is the $\mathcal G$-\textbf{definable field}%
\index{G-definable field} in the terminology of the dissertation.
The name refers to generation by the displayed operations.
\end{defn}
\begin{prop}
$Q_\geneset$ is an ordered field.
\end{prop}
\begin{proof}
Each stage is a subfield with the induced order.
The stages increase, so their union is an ordered field.
Every finite tuple in the union lies in a single stage, and its term values lie in the next one.
By induction every subfield closed under these operations contains each stage.
Joint evaluation and replacement make each stage and the union sets.
\end{proof}

\paragraph{Function graphs and diagrams.}\label{par:genetic-diagrams}
Fix a set structure $M$ in a set language $\lang$.
Add a fresh name $c_a$ for every $a\in M$, interpreted by $a$, even if a closed term already denotes it.
Write $c_{\bar a}$ for the tuple of names.
Following the diagram convention of \cite[pp.~56--57]{Doets1996} we distinguish three sets of sentences in $\lang(M)$.
\begin{itemize}
\item The \emph{positive atomic diagram} $\operatorname{Diag}^+(M)$ consists of the true atomic sentences.
\item For the \emph{diagram} or \emph{atomic diagram}, write $\operatorname{Diag}(M)=\operatorname{Diag}_{\rm at}(M)$.
Take all true atoms and the negations of false atoms.
These decide every quantifier-free sentence.
\item The \emph{elementary diagram} $\operatorname{Diag}_{\rm el}(M)$ consists of all true sentences with these names, including those with quantifiers.
\end{itemize}
For an $n$-ary genetic operation the link with its graph is exact.
\[
 (\bar a,b)\in\operatorname{graph}(g^M)
 \quad\Longleftrightarrow\quad
 \bigl(g(c_{\bar a})=c_b\bigr)\in\operatorname{Diag}^+(M).
\]
For a nonmember the corresponding disequality belongs to $\operatorname{Diag}_{\rm at}(M)$.
In a relational language use $R_g(c_{\bar a},c_b)$ and its negation instead.
This describes a single interpretation.
It does not exhibit a formula defining the graph in the ordered-field reduct or a genetic presentation.

Given interpretations of the new names in $N$, send $a$ to $c_a^N$.
The positive atoms enforce the function tables, constants and preservation of relations.
The diagram also enforces distinctness and reflection of relations, hence gives an embedding.
Conversely an embedding realizes the diagram by induction on terms.
Realizing the elementary diagram is equivalent to elementarity, since every formula at a parameter tuple gives such a sentence.
Theories in the original language have no access to arbitrary fresh names.

In the graph language, for a nonempty $A\subseteq M$ the trace on $A^{n+1}$ can lack an output at $\bar a\in A^n$.
Every named pair in that row is then negative in the relational diagram on $A$.
A larger structure can supply an output without changing any of these literals.
The induced graph is a total function precisely when $g^M[A^n]\subseteq A$.
For substructures, compare the diagrams on common names.
Atomic agreement tests the embedding, whereas elementary agreement requires all the formulas of Proposition~\ref{prop:witness-criterion}.

\begin{defn}[Selected scheme]
Use the ordered-ring language with the specified function symbols, their dependencies and parameters, and a name $c_q$ for each $q\in Q_{\mathcal G}$.
Identify parameter names with the corresponding $c_q$.
Expand names for derived terms by substitution.
Equivalently give each such name its universal defining equation.
Fix a set $S$ of designated globally onto operations among the positive-arity terms in $\mathcal G^*$.
It may be empty.

Write $T_{\rm ax}(\mathcal G,S)$ for the following selected scheme, with the choices of presentations and structural properties understood.
\begin{enumerate}
\item The axioms of real closed ordered fields.
\item For each specified genetic presentation of $g$ include the universal closures of the following implications, one for each option term $t$ on the indicated side:
\[
 \begin{array}{ll}
 C_t\ \Longrightarrow\ t<g(\bar x) & (t\in L_g),\\
 C_t\ \Longrightarrow\ g(\bar x)<t & (t\in R_g).
 \end{array}
\]
Here $C_t$ imposes $v_i<x_i$ for its used Left slots and $x_i<w_i$ for its used Right slots, as in \eqref{genetic:termwise-options}.
Use no variables for absent slots.
For each division $a/b$ in evaluation order introduce a fresh variable $u$, substitute it for the quotient and include $b\ne0$ and $bu=a$ in $C_t$, together with any required positivity condition.
Universally quantify these auxiliary variables too.
These guards express comparisons where the terms are defined.
Legality of the presentation is checked at admission.
The empty conjunction is true.
A missing side supplies no axioms.
\item The ordered-field diagram of $Q_{\mathcal G}$ in the names $c_q$, including the tables of addition and multiplication, the values of zero and one, and all strict comparisons.
\item Include the specified universally valid monotonicity and injectivity sentences for the indicated operations, recording the orders and argument places used.
For example, injectivity says $g(\bar x)=g(\bar z)\Rightarrow\bar x=\bar z$.
For each $g\in S$ include in addition
\[
 \forall y\ \exists \bar x\quad g(\bar x)=y .
\]
\item Include the selected universal homomorphism identities valid in the intended interpretation, for example $g(h(x,y))=k(g(x),g(y))$ for the indicated arities.
\end{enumerate}
\end{defn}

The printed fourth clause mentions onto functions in the selection but omits surjectivity in the conclusion.
Choosing $S=\varnothing$ keeps only the universal structural requirements there.
Choosing all globally onto terms implements the stronger reading.
The diagram names, the specified axioms and the interpretations are fixed throughout a comparison.
Clause (3) gives the field tables of $Q_{\mathcal G}$.
In an ordered field these tables and comparisons force its ordered-field atomic diagram by trichotomy.
They do not prescribe $g(c_{\bar q})=c_{g(\bar q)}$ for every genetic symbol.
Including all such equations would specify the expanded tables and would change the selection used after Proposition~\ref{prop:marked-span}.

For the option comparisons it is essential to check the range of the guards.
For the presentations of Section~\ref{geneticdefinable} insert the finitely many selected values into the corresponding sides of the canonical coordinate cuts.
Each $x_i$ still separates its enlarged sides and every separator already separated the canonical sides.
Thus the enlarged cuts still represent $\bar x$.
Betweenness in \eqref{genetic:output-betweenness} gives the required inequality, and legal divisions determine the auxiliary values uniquely.
This uses evaluation on arbitrary representations.
Canonical recursion alone would not prove the assertion.
Conversely these inequalities alone do not express simplest realization.

\begin{lem}\label{veblenrankmodels}
Let $A=\sur(\vartheta)$ be a real closed subfield closed under every operation of the specified language, including all constants and dependencies, with the induced interpretations.
Suppose the universal comparisons and structural axioms hold in the ambient interpretation.
Then
\[
 A\models T_{\rm ax}(\mathcal G,S)
 \quad\Longleftrightarrow\quad
 \forall g\in S\ \forall y\in A\ \exists\bar x\in A^{n_g}
 \quad g(\bar x)=y .
\]
\end{lem}
\begin{proof}
Induction on terms gives agreement on all tuples from $A$.
Hence atomic formulas and their Boolean combinations agree, so each universal comparison, monotonicity assertion, injection and identity descends.
The field contains $Q_{\mathcal G}$ by induction on the stages above, and its induced order realizes the diagram.
Real closedness is a hypothesis.
The remaining sentences are precisely the displayed preimage requirements.
\end{proof}

The published proof used the rank $\alpha$ of the roots to claim closure at every height $\varphi_{\alpha+1}(\gamma)$.
Use instead a common preservation level for the actual family, as in Corollary~\ref{genebounds}.
Even then including the identity only shows that the images together cover the tree.
The individual surjectivity assertion can fail by Proposition~\ref{prop:missed-zero}.

In a larger set tree $B$ with coherent interpretations where $g$ is onto, the condition at $y$ is exactly $W^B_{g(\bar x)=y}(y)<\vartheta$, minimizing the maximum birthday of a preimage tuple as in Section~\ref{addendum:witness-complexity}.
One tuple must satisfy the equation.
No definable choice of such tuples is required.

\begin{corollary}
Every model of $T_{\rm ax}(\mathcal G,S)$ is an ordered $Q_{\mathcal G}$-vector space under the named scalar action.
\end{corollary}
\begin{proof}
The diagram makes $q\mapsto c_q$ an ordered-field embedding.
Restrict scalar multiplication along this embedding.
\end{proof}

\begin{theorem}\label{thm:scheme-union}
The selected scheme is $\forall\exists$-axiomatizable.
A nonempty directed union of a set of its models under substructure inclusions in the fixed language is a model.
Under the joint evaluation and replacement assumptions of Proposition~\ref{prop:onto-heights}, the intended surreal interpretation satisfies each axiom of the scheme.
\end{theorem}
\begin{proof}
Use the ordered-field axioms with inverses for nonzero elements, square roots for positive elements and a root for each odd-degree polynomial, in the usual $\forall\exists$ form.
The other axioms are universal or explicitly $\forall\exists$.
For any finite tuple of parameters in the union choose a stage containing it.
That stage supplies witnesses and the quantifier-free matrix persists in the union.

The original proof used every tree at the proposed heights.
Proposition~\ref{prop:onto-heights} instead supplies a cofinal family of whole trees satisfying Lemma~\ref{veblenrankmodels}.
Every finite tuple of surreals lies in one of them.
Apply the same argument separately to each displayed axiom in the intended Class interpretation.
This last assertion is schematic and uses no satisfaction predicate for arbitrary Class structures.
\end{proof}

\subsection*{Retained revision treatment of $T_{\mathcal G}$}
\noindent The following alternative starts with truths of a fixed base model.
The preimage construction for the selected scheme in Theorem~\ref{thm:scheme-union} covers the designated equations.
It gives no upward transfer of all the base model's $\forall\exists$ sentences.
\begin{defn}
Use the ordered-ring language with the interpreted symbols of $\mathcal G^*$, expanding term names by their definitions.
Write $A_\gamma=\sur(\vartheta_\gamma)$ with the induced structure.
For a unary supply let $\alpha$ be the VR supremum of the actual unary terms including named constants.
Use
\[
 \vartheta_\gamma=\begin{cases}
 \epsilon_\gamma & \alpha=0,\\
 \varphi_{\alpha+2}(\gamma)& \alpha>0.
 \end{cases}
\]
This suffices by the bridge and term closure.
For mixed arities use $\vartheta_\gamma=\varphi_{m+1}(\gamma)$ for a common preservation level $m$ as in Corollary~\ref{genebounds}.
Include nullary symbols and check the corresponding Cartesian powers.
At a nonzero limit $\alpha$ one may instead choose $\varphi_\alpha(\gamma)$ with an independent proof of preservation there for the whole family.
Fix the choice of heights before forming the theory.

Call $A_0$ the \textbf{base model}\index{base model}.
In this treatment the $\mathcal G$-\textbf{constructible inductive theory}%
\index{G-constructible theory} is
\[
 T_{\rm AE}(\mathcal G,A_0)=\operatorname{Th}_{\forall\exists}(A_0),
\]
the set of true sentences with universal then existential blocks and quantifier-free matrix.
Allow empty blocks.
Write $T_\mathcal G$ for this theory here only.
Its identification with the preceding selected scheme would require a comparison in the same language.
\end{defn}

The former limit clause tested the outputs only on epsilon inputs.
Proposition~\ref{prop:witness-limit} shows why that test can fail.
Even invariant trees need not satisfy the same sentences.
The former assertion $\sur\models T_\mathcal G$ for every such family fails by the sentence $\forall x\exists y\,(y=0\land D(x)=0)$ preceding that proposition.
Its failure already between two set structures avoids any need for Class satisfaction.

\begin{prop}\label{sursatstg}
A nonempty directed union of a set of models of $T_\mathcal G$ under substructure inclusions in this language is again a model.
\end{prop}
\begin{proof}
Each finite parameter tuple occurs together in one stage.
Take the witnesses there.
Terms have the same values in the union, relations are induced and Boolean combinations preserve agreement.
Thus the matrix remains true there.
This uses satisfaction at every stage.
\end{proof}

\paragraph{The attempted initial representation.}
The earlier proof sought to cover the surreals by an increasing chain of such models.
It applied the initial representation of real closed fields to the reduct and tried to transport the genetic operations by induction on their generations.
Even on the surreal side the formula for $\bar b$ with coordinate cuts $\mathcal D$ is
\[
 g(\bar b)=
 \game{\bigcup_{t\in L_g}E_t(\mathcal D;\bar b)}
      {\bigcup_{t\in R_g}E_t(\mathcal D;\bar b)}.
\]
Each term uses only its own slots.
Neither the corresponding recursion in an arbitrary model nor the preservation of simplest separators follows from an ordered-field isomorphism.

In fact take $A$ and $P$ from Proposition~\ref{prop:witness-naturals}.
Add to $\operatorname{Th}(A)$ a fresh constant $c$ with
\[
 P(c)=1,\qquad c>\underline n\quad(n<\omega).
\]
Every finite part is realized in $A$ by a sufficiently large natural number.
By compactness some set model realizes the whole type and its reduct to the original language satisfies $T_\mathcal G$.
No embedding into the intended surreal expansion is possible.
It would fix each numeral, whereas every point marked by $P$ in that expansion is a numeral.
This obstruction concerns arbitrary models, even before requiring initial images.

There is a useful restricted transport argument.
Let $\eta:K\to L$ be an ordered-field embedding of real closed fields.
Suppose each extra operation has a common ordered-field graph definition with parameters $\bar d$ in $K$ and $\eta(\bar d)$ in $L$.
Quantifier elimination makes $\eta$ elementary in the reduct.
Applying this to the graph at $(\bar a,g^K(\bar a))$ and using uniqueness in $L$ gives $\eta(g^K(\bar a))=g^L(\eta(\bar a))$.
This gives an expanded embedding.
In diagram terms, interpreting each $c_a$ by $\eta(a)$ realizes the atomic diagram of the expansion.
If graphs are given by predicates the same argument transfers both signs of their instances.
Initiality and preservation of simplicity, where defined, require separate arguments.

\paragraph{Realizing the right cuts.}
Upward L\"owenheim--Skolem controls cardinality.
For example the real algebraic numbers are elementary in $\R$ as ordered fields, and both are initial in $\sur$.
Neither realizes $n<x$ for all $n<\omega$, although each finite part has a solution.
The dual example uses $x<-n$.
A missing side of the canonical cut for $\omega$ or $-\omega$ gives no endpoint of the smaller field.

\begin{embeddingprop}[Prescribed cuts]\label{prop:prescribed-cuts}
Let $M$ be a set structure in a set language expanding a dense linear order without endpoints.
In one elementary extension of $M$ we can realize any set of individually specified strict cuts $L_i<R_i$ over $M$, with no further constraints between the new points.
\end{embeddingprop}
\begin{proof}
Use the elementary diagram of the whole expansion and a fresh constant $d_i$ for each request.
Include $c_l<d_i$ for $l\in L_i$ and $d_i<c_r$ for $r\in R_i$, where $c_a$ names $a$.
In a finite fragment take a point between the largest lower and smallest upper bound, above the largest lower bound or below the smallest upper bound if only one side occurs, and anywhere if neither occurs.
The choices are independent.
Apply compactness and the elementary diagram lemma \cite[pp.~56--57]{Doets1996}.
\end{proof}

\paragraph{Large initial fields can still omit the cut.}
Put $E=\epsilon_0$.
For each epsilon number $\lambda>E$ take
\[
 \Gamma_\lambda=\{x\in\sur(\lambda): |x|<\beta
                 \text{ for some ordinal }\beta<E\},\qquad
 K_\lambda=\R((\tau^{\Gamma_\lambda})).
\]
Here the Hahn field allows every reverse well-ordered set of exponents in $\Gamma_\lambda$, with no length bound.
The group is additive since the natural sum of two ordinal bounds below $E$ is below $E$.
It is divisible by the field property of $\sur(\lambda)$.
If $x<\beta$, a prefix greater than $\beta$ would extend the all-plus string for $\beta$ by a plus sign, forcing $x>\beta$ as well.
Use negation for the other side.
Equality with a bound is harmless since $\beta+1<E$.
Thus $\Gamma_\lambda$ is initial.

By van den Dries and Ehrlich \cite[Lemma~4.6 and Propositions~4.7, 6.1, pp.~182--183, 187]{vdDEhr00}, read with \cite[p.~295]{vdDEhr01Erratum}, these are increasing initial real closed subfields containing $\sur(E)$.
Indeed every exponent in a normal form from $\sur(E)$ has birthday below $E$ and hence belongs to $\Gamma_\lambda$.
In Lemma~4.6 take an uncountable regular cardinal above $|\Gamma_\lambda|$ as the epsilon bound on support lengths.
This bound is vacuous.
The ordinal part of $\Gamma_\lambda$ is $E$, so the ordinal part of $K_\lambda$ is $\omega^E=E$ and is cofinal there.
There are arbitrarily many different exponents already among strings of length below $\lambda$ beginning with one plus followed only by minuses.
Thus these elementary extensions in the ordered-field language have unbounded cardinalities, yet all omit the request $\beta<x$ for every $\beta<E$.
One may start with $\sur(E)$ and take unions at set limits without losing this omission.

\begin{embeddingprop}[Exhaustion]\label{prop:initial-exhaustion}
Let $(M_\alpha,j_{\alpha\beta})$ be an ordinal-indexed Class chain of set structures with coherent embeddings in the fixed expanded language.
Suppose $e_\alpha:M_\alpha\to\sur$ are embeddings for one fixed interpretation of every symbol, $e_\beta j_{\alpha\beta}=e_\alpha$ for $\alpha\le\beta$, and each image $S_\alpha$ is initial for simplicity.
Whenever $S_\alpha$ contains every proper prefix of $x$, suppose some $S_\beta$, $\beta\ge\alpha$, contains a separator of its canonical sides.
Then the images exhaust $\sur$.
\end{embeddingprop}
\begin{proof}
Suppose $x$ is missing with least birthday.
Its proper prefixes form a set.
For each take the least stage containing it.
Class replacement bounds all these indices by one ordinal, their supremum, with empty supremum zero.
Compatibility puts the entire set in that stage.
Every separator of the canonical sides extends $x$ \cite[Theorem~2]{Ehr01}.
Initiality of the later image now puts $x$ there too.
\end{proof}

Proposition~\ref{prop:prescribed-cuts} supplies no extension of the maps $e_\alpha$.
Even when these maps exist, the exhaustion argument needs the separator hypothesis.
There is another approach if the goal is to find whole trees satisfying given sentences.

\begin{embeddingprop}[Whole trees for specified sentences]\label{prop:ae-heights}
Fix a set of $\forall\exists$ sentences with quantifier-free matrices in a set language with joint Class evaluation of the finitary operations and relations on $\sur$.
Assume separation and replacement with these Class parameters.
The intended interpretation satisfies all the sentences if and only if arbitrarily high epsilon trees are closed under the operations and satisfy them with the induced structure.
\end{embeddingprop}
\begin{proof}
Use satisfaction here only for the displayed blocks, evaluating quantifier-free matrices by finite syntax.
This extends the construction in Proposition~\ref{prop:onto-heights}.
In the forward direction, for each ordinal $t$ consider all parameter tuples of maximum birthday below $t$, with empty maximum zero.
Let $C(t)$ be the supremum of the successors of the output birthdays of all operations on such tuples and of the least possible maximum birthdays of simultaneous witness tuples for each sentence at each such instance.
Include the constants.
Each minimum exists by the hypothesis and well ordering, restricting first to birthdays no larger than that of any one solution.
The inputs and codes at this step form sets, so replacement applies.

Start above any prescribed ordinal and take
\[
 t_{n+1}=\max\{t_n+1,C(t_n),\omega^{t_n}\},\qquad
 \vartheta=\sup_{n<\omega} t_n .
\]
Normality gives $\omega^\vartheta=\vartheta$.
A finite tuple below $\vartheta$ lies below some $t_n$.
The operation values and suitable witnesses lie below $t_{n+1}$.
Quantifier-free agreement gives the sentences in $\sur(\vartheta)$.
Conversely take a qualifying tree containing the given parameters.
Its witnesses work in the Class interpretation by the same agreement.
\end{proof}

Thus one still has to establish truth of the chosen sentences.
The earlier $D$ example rules this out in general for the true fragment of a smaller base.
The construction gives no uniform Veblen estimate.
Reflection for every quantifier-free matrix with parameters is a further requirement, and for elementarity between set structures use Proposition~\ref{prop:witness-criterion}.

\begin{prop}\label{gstaristg}
For the true fragment, the terms occurring in its sentences, after expanding abbreviations, exhaust $\mathcal G^*$ up to choice of variables.
Consequently the supremum of the ranks of the occurring terms equals that of the term family for any common defined rank assignment.
In particular this gives the original syntactic VR equality wherever those ranks are defined.
\end{prop}
\begin{proof}
Expand every term name by simultaneous substitution.
Conversely each term $t(\bar x)$ occurs in the true sentence $\forall\bar x\exists y\,(y=t(\bar x))$.
Taking suprema proves the assertion.
For unary VR compare the unary parts on both sides.
No tuple rank or truth of the fragment in the entire surreal Class is assumed.
The occurrence argument does not apply to an arbitrary selected list of axioms.
\end{proof}
\begin{lem}\label{definableground}
Let $\mathcal G$ contain the unit-step function $U$ of Section \ref{primitivecharacteristicfunctions}.
Assume that $\mathcal G^*$ contains the unary functions interpreted by all finite well-typed terms in its function symbols and the ordered-ring operations.
Fix named parameters whose constant functions belong to $\mathcal G^*$.
If $E=\{x\in\sur:\phi(x)\}$ for a quantifier-free formula $\phi$ in this language with these parameters, then $\chi_E\in\mathcal G^*$.
\end{lem}
\begin{proof}
Recall that $U(z)=0$ for $z<0$ and $U(z)=1$ for $z\ge0$.
For atomic formulas, with terms $s,t$, the characteristic functions are
\[
 \chi_{s=t}=U(-(s-t)^2),\qquad
 \chi_{s<t}=1-U(s-t).
\]
These are in $\mathcal G^*$ by the term-closure hypothesis.
Induction on Boolean combinations uses
\[
 \chi_{\neg\phi}=1-\chi_\phi,\qquad
 \chi_{\phi\wedge\psi}=\chi_\phi\chi_\psi,\qquad
 \chi_{\phi\vee\psi}=\chi_\phi+\chi_\psi-\chi_\phi\chi_\psi.
\]
Thus every quantifier-free formula has its characteristic function in $\mathcal G^*$, without adjoining a new genetic function.

For the special case $E=\{x:t(x)=0\}$, the corrected cut in the original proof is
\[
 \chi_E(x)=\game{\cfrac{-t(x)^2}{1+t(x)^2}}{}=U(-t(x)^2).
\]
Indeed, its Left side is a singleton set and its Right side is empty.
Its denominator is positive; at $t(x)=0$ the cut is $\game{0}{}=1$, and otherwise its Left option is negative and the cut is $0$.
The displayed equality with $U(-t(x)^2)$ follows from these values, not from literal substitution into the defining cut for $U$.
\end{proof}
\begin{rem}
The original further assertions about the cutoff $E_0=\{x\in E:\iota x<\varphi_{\alpha+1}(0)\}$ (where $\alpha=VR(\mathcal G^*)$), extrema and isolated points are withdrawn in their original generality; additional hypotheses are needed for a replacement.
The characteristic-function lemma supplies no endpoint or isolated-point conclusion for the base structure $A_0$.
The typed term definition now supplies the term closure in this lemma.
Whether the former cutoff agrees with the chosen base still requires checking.
No endpoint conclusion follows from that choice.
\end{rem}

\begin{cutprop}\label{prop:cut-endpoints}
Let $A\subseteq B$ be linearly ordered sets with the induced order on $A$, and let $X\subseteq B$.
Suppose $s=\sup_B X$ belongs to $A$.
Then $s=\sup_A(X\cap A)$ if and only if for every $t\in A$,
\[
 (\exists x\in X\ (t<x))\ \Longrightarrow\
 (\exists x\in X\cap A\ (t<x)).
\]
The dual assertion holds for infima.
If $u,v\in A$ and $X\cap(u,v)=\{b\}$ in $B$, then $b\in A$ whenever existence in this interval reflects to $X\cap A$.
\end{cutprop}
\begin{proof}
The element $s$ bounds the trace.
Each $t\in A$ below $s$ fails to bound $X$, and the displayed condition says precisely that each such $t$ fails to bound the trace.
Reverse the order for the infimum.
In the last assertion the reflected witness must be $b$ by uniqueness in $B$.
\end{proof}
For a definable $X$, identify its interpretation in $A$ with the trace only after checking agreement for its defining formula, with all parameters in $A$.
Section~\ref{sec:cut-witnesses} illustrates the particular witness tests above.
Elementarity requires the full criterion of Proposition~\ref{prop:witness-criterion}.

\paragraph{Which diagrams can be combined?}
Work with set models and ordinary embeddings of the full language.
In an amalgam the two embeddings must agree on the specified base.
In a strong amalgam their images must also intersect exactly in the image of that base.
Joint embedding has no specified base.
We use the \hyperref[par:genetic-diagrams]{atomic diagram convention} of Section~\ref{TGtheories} throughout.

\begin{lem}\label{tgjep}
Every set of models of $T_{\rm AE}(\mathcal G,A_0)$ embeds jointly in a model of $\operatorname{Th}(A_0)$.
\end{lem}
\begin{proof}
Use disjoint fresh names for the elements of the different models, retaining the original symbols, including constants.
Combine their atomic and negated atomic diagrams with $\operatorname{Th}(A_0)$ in the original language.
Each finite conjunction from one diagram is realized in $A_0$.
Otherwise, replacing the fresh names by variables and universally closing the negation gives a universal truth of $A_0$ false in that model.
The existential block may be empty.
Make these finite choices independently in $A_0$.
Compactness gives the result.
Only the universal truths of $A_0$ are needed as hypotheses on the given models.
There is no claim of initial images.
\end{proof}

\begin{lem}\label{tgstrongamalgamation}
For models $A\subseteq B,C$ of a common first-order theory, if $A$ is existentially closed in $B$, the span has a strong amalgam in which the embedding of $C$ is elementary.
\end{lem}
\begin{proof}
Use the elementary diagram of $C$ and the atomic and negated atomic diagram of $B$, identifying exactly the fresh names from $A$.
Include $c_b\ne c_c$ for $b\in B\setminus A$ and $c\in C\setminus A$.
In any finite part the conjunction from $B$ is realized over $A$ in $A$ by existential reflection, including the negated atoms.
Assign any other new $B$-names in this part values in $A$ too.
In $C$ these choices automatically satisfy the cross-inequalities.
Apply compactness.
This argument refines the diagram method of \cite[pp.~56--57]{Doets1996}.
In particular it works over models of every model-complete theory.
\end{proof}

\begin{embeddingprop}[Two incompatible extensions]\label{prop:marked-span}
For the family of Proposition~\ref{prop:witness-naturals} and $A=A_0=\sur(\epsilon_0)$, even ordinary amalgamation fails for both $T_{\rm AE}(\mathcal G,A)$ and $\operatorname{Th}(A)$.
\end{embeddingprop}
\begin{proof}
Write $U=U_0$ and $P=\chi_{\mathbb N}$, with $0\in\mathbb N$.
Use the ordered-ring language with $U,P$ and their indicated dependencies.
Additional term names have their defining equations.
Real parameters are allowed.
There is no original name for $\omega$.
For any nonempty open interval $I=(a,b)\subseteq(0,1)$ with rational endpoints we claim that there is an embedding $i:A\to B$ with $B\equiv A$ and
\[
 B\models\exists p\ (P(p)=1\land a<p-i(\omega)<b).
\]
Rational inequalities abbreviate inequalities with denominators cleared.

Use the diagram construction of Proposition~\ref{prop:witness-naturals}, replacing its last existential sentence by this one with $c_\omega$ in place of $i(\omega)$.
The atomic diagram includes $P(c_\omega)=c_0$ and $P(c_n)=c_1$ for each natural $n$.
It does not require a new mark to have an old name.
The names $c_x$ are fresh.
Keep $\operatorname{Th}(A)$ in the original language only.
In each finite diagram fragment also require $c_\omega>t$ in the auxiliary ordered-field system, even if the name was unused.
For each real $t>0$ the original tuple still solves that system.
After flattening terms, positive $P$-arguments are fixed at their standard integers.
Arguments giving zero stay negative, between consecutive integers, or above $t$ as appropriate.

As in Proposition~\ref{prop:witness-naturals}, real closed field transfer and semialgebraic selection give real functions $w(t)>t$ for $c_\omega$ and $z_j(t)>t$ for the finitely many unlimited $P$-arguments.
On a common tail each fiber $z_j(t)=m$ is finite.
Indeed the semialgebraic set of points of local constancy cannot contain a ray since $z_j(t)>t$.
It is bounded, and beyond it each fiber is semialgebraic without an interval.
Let $D$ be the countable union of the bad fibers for $m\in\mathbb N$ on this tail, possibly empty.

The image of the tail under $w$ is unbounded and semialgebraic, so contains a ray.
Take an integer $N$ so large that $(N-b,N-a)$ is in that ray.
Choose a value in this interval outside the countable set $w(D)$ and take a preimage on the tail.
All recorded $P$-evaluations are correct and $p=N$ works.
Compactness proves the claim.
An elementary diagram of $A$ would prevent this construction.

Use $I=(0,1/4)$ and $I=(1/4,1/2)$ to obtain the two legs over $A$.
In any amalgam the common image $w$ of $\omega$ would give marks $p,q$ satisfying
\[
 0<p-w<1/4<q-w<1/2,\qquad P(p)=P(q)=1 .
\]
Thus $0<q-p<1/2$.
Distinct marks in $A$ are at distance at least one.
This universal sentence belongs to both theories.
\end{proof}

\paragraph{A separate selection in the accepted scheme.}
\label{sec:marked-scheme}
Use the formulation of Section~\ref{TGtheories} with $S=\varnothing$, identity, $U$ and $P$ as above.
Take just rational parameters.
Here $Q_{\mathcal G}=\Q$ since all the operations preserve rational inputs.
Use the identity equation, the comparisons from Section~\ref{primitivecharacteristicfunctions} and Proposition~\ref{prop:witness-naturals}, and the ordered-field diagram of $\Q$.
We may include monotonicity of $U$ and the usual identity properties.
For the homomorphism clause choose $g=\mathrm{id}$, the binary term $k(x,y)=0$ and
\[
 h(x,y)=P(x)P(y)(y-x)\,U(1-4(y-x)^2),\qquad
 g(h(x,y))=k(g(x),g(y)).
\]
Use term abbreviations throughout and no other structural requirements.
This identity is valid on the intended surreals.
If both inputs are marked they are either equal or at least one apart.
The base satisfies this scheme, and so do the two extensions above with the uniquely determined rational names.
In any model, $U(t)>t/(1+t^2)$ gives $U(t)>0$ for $t>0$.
For the displayed $p,q$ the product $h(p,q)$ would therefore be positive.
This same span has no amalgam even for this selection.

Joint embedding also fails for this selection.
In a second copy of $A$ replace $P$ by $2P$, interpreting derived terms accordingly.
Every Left comparison still holds, there are no Right comparisons for $P$, and the identity remains true.
The two structures force different values $1,2$ at the shared term $P(0)$.
This example does not assert failure for every selection in Definition~83 of the accepted dissertation (p.~220).

\begin{theorem}[Scope of the homogeneous universal model argument]
\label{thm:historical-universal}
For $T_{\rm AE}(\mathcal G,A_0)$ with infinite base, the J\'onsson condition reduces to ordinary amalgamation.
In the example of Proposition~\ref{prop:marked-span} no model can be both universal for the set models and homogeneous for isomorphisms between set submodels.
\end{theorem}
\begin{proof}
In Ehrlich's terminology a J\'onsson theory is a $\forall\exists$ theory with an infinite model, joint embedding and ordinary amalgamation for set models \cite[pp.~40--42]{Ehrlich1989}.
The true fragment has the required form, an infinite base and joint embedding by Lemma~\ref{tgjep}.
Thus the remaining test is ordinary amalgamation.
Proposition~\ref{prop:marked-span} shows it can fail.
The selected example fails both embedding tests.
In \cat{NBG} with Global Choice and a set language, Ehrlich's Theorem~1 supplies existence and uniqueness under his hypotheses.
Identifying a proposed Class model still requires verifying its theory and the extension property of his Corollary~1.

Indeed, if both legs embedded in a universal model, homogeneity for isomorphisms of set submodels would align the two copies of $A$ by an automorphism.
This gives the same forbidden pair of marks even in a Class model.
\end{proof}

We withdraw the general identification of $\sur$ as the unique absolutely homogeneous universal model.
Homogeneity alone has a different answer here.
With just the rational names and indicated terms, an isomorphism of set subfields in the intended expansion extends as an ordered-field map to an automorphism of $\sur$ \cite[p.~44]{Ehrlich1989}.
Such an automorphism fixes the numerals, so preserves $P$ and the order-defined $U$.
Yet the model with a mark above every numeral constructed before Proposition~\ref{prop:prescribed-cuts} cannot embed there.

\begin{corollary}[Set-sized scope]\label{cor:set-diagrams}
For a set language and given set structures the true fragment, the diagrams above and the compactness constructions can be treated in \cat{ZFC}.
\end{corollary}
\begin{proof}
The formulas and the added names form sets.
Satisfaction for a set structure is defined by recursion, and the diagram arguments use first-order compactness for sets of sentences.
\end{proof}
We withdraw the earlier inference that a Veblen rank supplies a level $V_\alpha$ defining every genetic family.
A bound on output birthdays gives no such coding or Class satisfaction theorem.

\pagebreak

\section{Conclusion and Future Research}\label{Conclusion}
The rank bounds in Corollary~\ref{genebounds} locate invariant trees for the indicated presentations.
Which of these trees preserve first-order truth?
Section~\ref{addendum:witness-complexity} gives a criterion and examples showing why operation bounds alone do not answer this question.

\medskip
\noindent\underline{Further results for $T_\mathcal G$} We refute the original continuity conjecture and retain the separate question about o-minimality.
For the alternative true fragment we revisit the three proposed height choices.
At rank zero even upward transfer can fail, and the shorter limit choice requires independent verification.
In Section~\ref{originalmotivation} we record the failure of the proposed sufficient condition for model completeness.
The necessity of eventual partial rank zero remains open.
Compare the examples in Section~\ref{SomeModelTheory}, including the motivation from \cite{ONAG,pynncoates2020model}.\\
    \underline{$T_{\exp,\omega}$} One of the conjectures described in the previous subsection may be able to be tested with a theory concerning the language $\lang=\{0,1,+,-,\times,\exp,\omega,<\}$.
    Specifically, models of this theory are real-closed exponential fields with the $\omega$ map that include fixed points for $\omega$.
    Since $\exp,\omega$ suffice to define a valuation function and identify the value group structure for the surreal numbers, we conjecture that $T_{\exp,\omega}$ is model complete.\\
    \underline{The Product Lemma} Section~\ref{addendum:product-prefixes} discusses obstructions to proving $\iota(xy)\le\iota(x)\cdot_s\iota(y)$ and the separate leading-monomial problem.

\subsection{Further results for $T_\mathcal{G}$}\label{furtherresultstg}
We first revisit the conjecture on p.~224 of the dissertation.
\begin{conj}[Historical, refuted below]\label{contvrconj}
If a genetic function \(g\) is uniformly continuous, then there is an ordinal \(\gamma\) such that \(VR(g,\delta)=0\) for all \(\delta\ge\gamma\).
\end{conj}
\begin{proof}[Counterexample]
Write \(p(x)=\max(1,x)\).
Let \(M(x)\) be the simplest positive member of the Archimedean class of \(p(x)\) and put \(J(x)=M(|x|)\).
By \cite[Theorems~5.2--5.3, pp.~55--57]{Gonshor}, \(M(x)\) is a monomial and an initial segment of every positive member of that class.
Thus \(J(x)=1\) for finite \(x\), and otherwise it is the leading monomial of \(|x|\).

We first obtain a genetic comparison using the unit step \(U_0(t)=\mathbf1[t\ge0]\) of Section~\ref{primitivecharacteristicfunctions}.
Adjoin the binary function
\[
 D(s,t)=\game{U_0(np(t)-p(s))-1\quad(n<\omega)}{}.
\]
There are no predecessor slots.
If \(p(s)\le np(t)\) for some \(n\), one Left option is zero and all are nonpositive, so \(D=1\).
Otherwise every Left option is \(-1\), so \(D=0\).
The earlier functions of two variables in this adjunction are obtained by finite composition and ring operations.

For \(x=\game{A}{B}\) use the single recursive rule
\[
 \begin{aligned}
 L(x,v)&=p(v)+\bigl(M(v)/2-p(v)\bigr)D(x,v),\\
 R(x,w)&=p(w)+\bigl(2M(w)-p(w)\bigr)D(w,x),\\
 M(x)&=\game{0,\ L(x,v)\ (v\in A)}{R(x,w)\ (w\in B)}.
 \end{aligned}
\]
In \eqref{genetic:finite-arity-adjunction}, the two arguments supplied to \(D\) are affine in \(x\) with the indicated slot held fixed.
Only \(M\) recurses, on that slot alone.
For \(v<x\), either \(p(v)\) belongs to a smaller class and \(L(x,v)=p(v)\), or \(M(v)=M(x)\) and \(L(x,v)=M(x)/2\).
For \(w>x\) the corresponding possibilities are \(p(w)\) in a larger class and \(2M(x)\).
Thus all bounds are strict.

To check simplicity for every representation, first suppose \(x\le1\).
The Left zero and betweenness suffice since \(M(x)=1\).
Otherwise put \(m=M(x)\).
Every canonical Left predecessor \(a\) of \(m\) is a Left predecessor of \(x\) and lies below \(m/2\), since both \(x\) and \(m/2\) extend \(m\).
By inverse cofinality some \(v\in A\) satisfies \(a\le v\).
Either \(L(x,v)=p(v)\ge v\) or \(L(x,v)=m/2>a\).
Similarly every canonical Right predecessor \(b\) of \(m\) exceeds both \(x\) and \(2m\).
Choose \(w\in B\) with \(w\le b\).
Then \(R(x,w)\) is either \(w\) or \(2m\), hence at most \(b\).
This proves the canonical output test of Section~\ref{geneticdefinable}.
Absolute value is genetic by the maximum construction, so \(J\) is genetic.

Now take \(F=\Phi_1\circ J\), using the \hyperref[proof:gonshor-veblen]{genetic epsilon map}.
Whenever \(|x-y|<1\), we have \(p(|x|)\le2p(|y|)\) and conversely, whence \(F(x)=F(y)\).
Thus the input tolerance \(1\) works for every positive output tolerance.
For \(\delta<\epsilon_\delta\) we have
\[
 \iota(\omega^\delta)=\omega^\delta<\epsilon_\delta,\qquad
 F(\omega^\delta)=\epsilon_{\omega^\delta}\ge\epsilon_\delta .
\]
The input belongs to the strict tree and the output does not.
Every successor \(\delta\) satisfies the hypothesis, since \(\epsilon_\delta\ge\delta\) is a limit ordinal.
This disproves eventual vanishing.
\end{proof}
A lower limit of the partial ranks would discard information about the individual heights where closure fails.
Uniform continuity alone cannot supply that closure, let alone reflection of witnesses for formulas.
The following question imposes a different hypothesis on the theory.
\begin{conj}\label{ominvrconj}
Given $\mathcal{G}$, a set of genetic functions, if $T_\mathcal{G}$ is o-minimal,  then there is some $\gamma\in \ord$ such that for all $\delta\ge\gamma$, $VR(g,\delta)=0$.
\end{conj}
As a counter-example for the reverse direction of this conjecture we note that there are cases of Veblen rank 0 functions that are discontinuous everywhere, such as $\omega$.
In the particular case of $\omega$, certain 1-variable definable classes are not able to be described as a finite union of intervals and points, namely, the class of fixed points of $\omega$.
It is of great interest to this author to provide necessary and sufficient conditions for a generating set of genetic functions to yield an o-minimal theory.\\
\medskip
\noindent\textbf{Further conjectures and qualifications in the accepted dissertation.}
The next two questions concern endpoints of level classes and coherence of their approximations on birthday trees.

\stepcounter{conj}
\begin{cutprop}\label{restored:sup-property-conjecture}
Under the set-indexed adjunction rule of Section~\ref{geneticdefinable}, an entire genetic function can fail the sup property of \cite[Definition~3.2]{Fornasiero2006RecursiveDO}, even with both ranks zero.
\end{cutprop}
\begin{proof}
Conjecture~3 in the accepted dissertation proposed that every entire genetic function has this property.
Consider the function
\[
 P(x)=\{-(x-n)^2:n<\omega\}\mid\emptyset .
\]
The identity and natural constants suffice to form these polynomial option terms.
Each term depends only on $x$, so every presentation of $x$ gives exactly the displayed Left set.
At a nonnegative integer one option is zero and all others are negative.
The simplest number above them is $1$.
Elsewhere all options are negative and the simplest number above them is $0$.
Thus $P$ is entire and uniform.
Both values belong to every epsilon tree, giving $VR(P)=BVR(P)=0$.

Taking $a=-1$, $b=\omega$ and $c=1$ gives
\[
 X=\{x:-1<x<\omega,\ P(x)\ge1\}=\{n:n<\omega\}.
\]
If $s$ bounds $X$ above, then $n+1\le s$ for every $n<\omega$.
Hence $s-1$ is a strictly smaller upper bound.
Since $X$ is nonempty and bounded it has neither external endpoint as supremum.
\end{proof}
\begin{readerNote}
The endpoints of the interval bound the level class.
The gap above the finite numbers is the obstruction to a numerical supremum here.
By Theorem~\ref{thm:stage-order-limit} the local approximations $S_\gamma(X)$ therefore have no order limit in $\sur\cup\{\cat{Off},\ord\}$, even though each extends every earlier one in the simplicity tree (Section~\ref{sec:cut-witnesses}).
The same characteristic function appears with a different presentation in Proposition~\ref{prop:witness-naturals}.
Which restrictions on the admitted presentations ensure the sup property?
\end{readerNote}
Conjecture~4 in the accepted text left $S_\gamma$ undefined.
For the local cuts defined on p.~\pageref{nota:local-cuts} we have the following criterion.
Write $\sqsubset$ for proper sign extension, with the shorter sequence on the left.
\stepcounter{conj}
\begin{cutthm}\label{restored:local-sup-coherence}
For $\gamma<\delta$, $S_\gamma(X)\sqsubset S_\delta(X)$ if and only if for every $t\in A_\gamma$,
\[
 (\exists x\in X_\delta\ (t<x))\ \Longrightarrow\
 (\exists x\in X_\gamma\ (t<x)).
\]
\end{cutthm}
\begin{proof}
Since $X_\gamma\subseteq X_\delta$, every old Left option remains on the Left.
The condition says that every old Right option remains on the Right.
Together these say exactly that $S_\delta(X)$ realizes the earlier split, since its comparison with each old element is determined by that element's side at stage $\delta$.
The earlier split is timely by Proposition~\ref{goodnotation}.
Apply Proposition~\ref{prop:timely-cone} and use $\vartheta_\gamma<\vartheta_\delta$ to obtain proper extension.
\end{proof}
Section~\ref{sec:cut-witnesses} gives a counterexample to unconditional extension and a positive result for restrictions of a fixed lower Class.

\medskip
\noindent\textbf{Simplicity and the Veblen hierarchy.}
Conjecture~5 in the accepted dissertation proposed that the only non-trivial functions preserving strict simplicity are the Veblen functions.
The term \emph{non-trivial} was left unspecified.
\stepcounter{conj}
\begin{cutprop}\label{restored:simplicity-veblen}
The condition
\[
 a<_s b\quad\Longrightarrow\quad f(a)<_s f(b)
\]
does not characterize the Veblen functions, even among strictly increasing entire genetic functions.
\end{cutprop}
\begin{proof}
First, negation interchanges the two signs at every position, so it preserves proper prefixes.
It reverses the linear order.

For an increasing example put $\Omega(x)=\omega^x$ and $f=\Omega\circ\Omega$.
The omega map is strictly increasing, entire and genetic.
Its uniformity permits the composition.
Twice applying preservation of proper prefixes by $\Omega$ gives the required implication.
Yet $f(0)=\omega$, while $\varphi_0(0)=1$ and $\varphi_\alpha(0)$ for $\alpha>0$ is a fixed point of $\varphi_0$.
Since $\omega^\omega>\omega$, none of these values is $\omega$.
\end{proof}
Which further conditions on a simplicity preserving function single out the Veblen hierarchy?
More generally, how do the analogous preservation conditions for nested truncation depend on the choice of rank?

We seek conditions under which the monomials of $\Gamma_{\mathcal G}$ can be described using $\mathcal G$.
For a proposed Hahn representation of a set model $M$, distinguish the comparisons imposed by the option terms from the atomic diagram of $M$.
Each equation $g(c_{\bar a})=c_b$ must hold at the corresponding series, with all distinct names kept distinct and all relation literals respected.
Option inequalities alone need not pick out that series.
See the \hyperref[par:genetic-diagrams]{diagram conventions} in Section~\ref{TGtheories}.

In particular, we wish to find constraints on $\mathcal G$ so that models of $T_{\mathcal G}$ have natural interpretations as Hahn series.
This leads to the following conjecture:
\begin{conj}\label{restored:structured-hahn}
$A\models T_{\mathcal G}$ is isomorphic to an initial substructure of $\sur$ if and only if $A$ is isomorphic to a cross-sectional, truncation closed subfield of a $\mathcal G$-structured Hahn field.
\end{conj}
We also would like to see if similar notions of genetic function can be defined for the characteristic $p$ case by using the generalization of minimal excludent described in \cite{Onp}.
Similarly, we are interested in finding a recursive construction of the $p$-adic fields that corresponds to the natural tree structure.
Indeed, we suspect that such constructions naturally can be found by carefully amending the definition of multiplication when isolating possible ring structures inside $\mathbf{PG}$.

Finally, while in the course of writing this dissertation the author believed to have found a proof that all genetic functions correspondingly defined Jonsson theories when taking the inductive fragment of theory of the minimal truncated tree corresponding to the Veblen rank of $g$, the actual details of the proof failed in a general setting precisely because there was no clear way to establish what we anticipate is the equivalent condition of being truncation closed and cross-sectional.
Indeed, further work needs to be done spelling out the connections between the model theory of valued fields and the various proposed structures above.
Our goal is to determine which genetic expansions of $\sur$ are absolutely saturated models of complete model-complete theories.
For a J\'onsson theory we can instead ask for an absolutely homogeneous universal model.
These questions coincide under the hypotheses of Ehrlich's Corollary~2 (Section~\ref{prelim:mtwithclasses}).
In general even amalgamation can fail, as Theorem~\ref{thm:historical-universal} shows.

While there are indeed many potential future directions, we find the above to be sufficient first steps for future research in applying the results of this dissertation.

\medskip
\noindent\textit{Revision.}
Lemma~\ref{tgjep} settles joint embedding for the true fragment.
Proposition~\ref{prop:marked-span} shows why the hoped-for J\'onsson conclusion fails in general.
Criteria on the operations and their witnesses that suffice for amalgamation remain of interest.

Suppose the whole trees $A\subset B$ are closed under the chosen operations, which agree on $A$.
If $A\models\forall x\,h(x)>0$, what would make the same sentence true in $B$?
\begin{conj}[Historical, refuted below]\label{branchextension}
Suppose $A$ and $B$ are successive trees for the chosen family $\mathcal G$.
Let $c$ be a polynomial over $A$ in the values $g_i(u),g_i(v)$ for $1\le i\le n$, with $g_i\in\mathcal G$.
For $x\in B$, suppose $c(u,v)\ge0$ at every canonical predecessor pair
$(u,v)\in(L_x\cap A)\times(R_x\cap A)$.
Then $c(u,v)\ge0$ on $L_x\times R_x$ and on $L_y\times R_y$ for every $y\in B$ with $x<_s y$.
\end{conj}
\begin{proof}[Counterexample]
Take the identity as generator and set $E=\epsilon_0$, $A=\sur(E)$ and $B=\sur(\epsilon_1)$.
Put $R=\{t\in A:t>1\}$ and form
\[
 r=\game{1}{R},\qquad
 w=\game{r}{R\cup\{2r-1\}},\qquad
 z=\game{r}{w}.
\]
Adjoining every member of $A$ below $1$ on the Left of the first cut leaves its separators unchanged.
By the observation following Proposition~\ref{prop:birthday-refinement}, $\iota(r)=E$.
In particular all proper predecessors of $r$ lie in $A$.
Since $1<r<2r-1$, the second cut is separated.
Its option birthdays are bounded strictly below $\epsilon_1$ by field closure in $B$ and the common bound $E$ for the old options.
The birthday bound for cuts gives $w\in B$ and then $z\in B$.

Now $r<z<w<2r-1$ and $w<R$.
Thus $z$ realizes the cuts defining both $r$ and $w$.
By simplicity, $r\in L_z$ and $w\in R_z$.
All three numbers exceed $1$ by a positive infinitesimal, so each has ordinal head $1$.
The old pair $(1,2)$ occurs at both $r$ and $z$, as their signs begin with $++-$.
For every old pair at either input we have $u\le1<v$, whence
\[
 c(u,v)=v+1-2u\ge v-1>0,\qquad c(r,w)=w+1-2r<0.
\]
Taking $x=z$ refutes the first conclusion.
Taking $x=r$ and $y=z$ refutes the second.
\end{proof}

\paragraph{What the polynomial argument gives.}
Let $A\subseteq B$ be real closed fields.
For a polynomial $c$ over $A$, suppose $c\ge0$ on the $A$-points of a locus $W$ given by finitely many polynomial equations and weak inequalities over $A$.
Theorem~\ref{positivstellensatz} gives $q_1c=c^{2s}+q_2$, where $s\ge1$ and the two multipliers are nonnegative on $W$ by their representations.
The identity and representations persist over $B$.
A negative value on $W(B)$ would make the left side nonpositive and the right side positive.
In the example $u\le1$ gives such a locus, but $(r,w)$ leaves it.
A bound on $x$ alone does not constrain both predecessor slots to this locus.
For a polynomial function $h$ over $A$ positive throughout $A$, the strict certificate on the whole line gives $h>0$ throughout $B$.

\paragraph{Which witness persists?}
Write $U_x,V_x$ for the sets of evaluated Left and Right values in a valid presentation of $h(x)$, as in \eqref{genetic:termwise-options}.
Then
\[
 h(x)>0\quad\Longleftrightarrow\quad
 (\exists l\in U_x)\ l\ge0.
\]
Indeed, such an $l$ lies strictly below $h(x)$.
Conversely, if $h(x)>0$ and every Left value were negative, zero would separate the two sides and be simpler.
Even a single formal term may have many assignments.
Only one evaluated value is needed.

\begin{claim}[Persistence of a predecessor witness]\phantomsection\label{proof:branch-persistence}
Let $x<_s y$ and let $c(u,v)$ depend only on the two predecessor slots, with fixed parameters and interpretations.
If $c(u,v)\ge0$ for some $(u,v)\in L_x\times R_x$, the same pair witnesses this inequality at $y$.
\end{claim}
\begin{proof}
Each proper prefix of $x$ remains a proper prefix of $y$.
The sign immediately following that prefix is unchanged.
Hence $L_x\subseteq L_y$ and $R_x\subseteq R_y$, and the value of $c$ on the pair is unchanged.
\end{proof}
For example, $c(1,2)=1$ still holds at $z$.
This argument works for arbitrary fixed functions of the slots.
It also applies along a branch of limit length as soon as a witness has occurred.

\paragraph{Failure at the first omitted birthday.}\phantomsection\label{proof:branch-limit}
A term that uses the current argument may change value even when every slot is retained.
In fact no slots are needed.
With $A,B,E$ as above, put
\[
 \ell_\xi(x)=\min(0,\xi-x)\quad(\xi<E),\qquad
 h(x)=\game{\{\ell_\xi(x):\xi<E\}}{\varnothing}.
\]
This is an individual genetic adjunction using the minimum of Section~\ref{primitivecharacteristicfunctions} on affine arguments.
It passes the same cut to every representation of $x$.
All coefficients lie in $A$.
The Left terms are pointwise increasing in $\xi$ and satisfy
$|\ell_\xi(x)-\ell_\xi(y)|\le |x-y|$.
In particular they are continuous and directed under pointwise comparison.

For $x\in A$ take $\xi=\iota(x)+1<E$.
Since $x\le\iota(x)$, this term is zero and all the others are nonpositive, giving $h(x)=1$.
At $E$ every Left term is negative, giving $h(E)=0$.
Thus $A\models\forall x\,h(x)>0$ while $B\not\models\forall x\,h(x)>0$.
In fact this gives a second presentation of $J$ in Section~\ref{addendum:witness-complexity}.
Since $E$ is a limit, $x\le\xi$ for some $\xi<E$ exactly when $x<\eta$ for some $\eta<E$.

Along the ordinal branch the successful indices at $\alpha<E$ are exactly
\[
 H_\alpha=\{\xi<E:\alpha\le\xi\}.
\]
Any finitely many tails have a common member, since we can take the largest of their starting indices. Yet no $\xi<E$ belongs to all the tails, since $\xi\notin H_{\xi+1}$.
This is where the proposed induction breaks down.
Which restrictions on terms involving the current argument guarantee a nonnegative Left value at a limit node whenever such a value exists at every proper prefix?
A general transfer result would also have to treat successor nodes.

For comparison we retain the three original proposals for the true fragment below, with their original choices of height.
The first fails and the second can fail even to specify a structure.
In the second, $\alpha=VR(\mathcal G^*)$ was a nonzero limit and $A_\gamma=\sur(\varphi_\alpha(\gamma))$.
\begin{conj}\label{zerovrstructure} If $VR(\mathcal{G}^*)=0$, with $A_0=\sur(\e_0)$ and $A_\gamma=\sur(\e_\gamma)$, we have $A_\gamma\models T_\mathcal{G}$ for $\gamma\in \ord$.
\end{conj}
\begin{conj}\label{limitvrstructure}
If $VR(\mathcal{G}^*)$ is a limit ordinal such that for every $g\in \mathcal{G}^*$ and for every $x\in \sur(\epsilon_\gamma)$, $\surd(g(x))<\varphi_\alpha(\gamma)$, then $A_\gamma\models T_\mathcal{G}$.
\end{conj}
\begin{conj}\label{generalvrstructure} If $VR(\mathcal{G}^*)=\alpha\ne 0$ and $\alpha$ not a limit ordinal, with $A_0=\sur(\varphi_{\alpha+2}(0))$ and $A_\gamma=\sur(\varphi_{\alpha+2}(\gamma))$, then $A_\gamma\models T_\mathcal{G}$ for all $\gamma\in \ord$.
\end{conj}
For Conjecture~\ref{zerovrstructure} the delayed witness example in Section~\ref{addendum:witness-complexity} separates the first two epsilon trees.
For Conjecture~\ref{limitvrstructure} even closure fails in Proposition~\ref{prop:witness-limit}.
Use the corrected base definition above.
In Conjecture~\ref{generalvrstructure} the sufficient operation bound still leaves transfer open.
For example, the uniform hypothesis of Proposition~\ref{prop:witness-veblen} for all matrices, with the corresponding common height choice, would give elementary inclusions and hence the required truth.
A calculation of term ranks alone does not establish this witness hypothesis.

\subsubsection{Original Motivation: Model Complete theories}\label{originalmotivation}
Our original question was which expansions of $\sur$ by genetic functions inherit model completeness and absolute saturation.
The ordered field, its exponential expansion and its differential expansion illustrate three different uses of the results in Section~\ref{prelim:mtwithclasses}.
We continue to work in \cat{NBG} with Global Choice.

We recall Theorem~2 and Lemma~1 of \cite[pp.~41--43]{Ehrlich1989}.
\begin{theorem}
Every complete model-complete theory in a set language with an infinite model has, up to isomorphism, a unique absolutely saturated model.
\end{theorem}
\begin{lem}
Let $\model M$ be an absolutely saturated model of a model-complete theory in a set language $\lang$.
Then $\model M$ is the union of a continuous elementary chain of set models $\model M_\alpha$, indexed by the cardinals $\alpha>\max(|\lang|,\aleph_0)$.
Each $\model M_{\alpha^+}$ is $\alpha^+$-saturated of size $2^\alpha$.
\end{lem}
Identifying a particular expansion with the unique model requires an argument.
Ehrlich gives it for $\sur$ as an ordered field, as an ordered additive group and as a linear order \cite[pp.~43--44]{Ehrlich1989}.
The chain in the lemma need not be the chain of birthday truncations.

\medskip
\noindent\textbf{Restricted analytic functions and exponentiation.}
Van den Dries and Ehrlich give elementarity of the whole trees at epsilon heights, with the induced operations \cite[Theorem~2.1 and Corollary~5.5, pp.~177, 187]{vdDEhr00}, \cite[p.~295]{vdDEhr01Erratum}.
Here is the extra argument for absolute saturation.
The theory of $\R_{\rm an,\exp}$ is o-minimal and model complete \cite[p.~177]{vdDEhr00}.
Take a complete one-type over a set of surreal parameters.
Some epsilon tree $E$ contains them all.
By elementarity and compactness the type is realized by a point $b$ in a set elementary extension of $E$.
If $b\in E$ we are done.
Otherwise put
\[
 L=\{a\in E:a<b\},\qquad R=\{a\in E:b<a\}.
\]
These are sets.
Take the simplest surreal $c=\game{L}{R}$ and a larger epsilon tree containing $c$.
In $E$ each unary definable set over $E$ is a finite union of points and intervals whose endpoints belong to $E\cup\{-\infty,+\infty\}$.
The same decomposition holds in both elementary extensions of $E$.
Since $b$ and $c$ have the same cut over $E$, they satisfy the same formulas over $E$ in their respective extensions.
Thus $c$ realizes the type in $\sur$.
This also gives saturation in the exponential reduct, since each finitely satisfiable type in the reduct remains finitely satisfiable in the expansion.
The argument establishes no general saturation test from the ranks of genetic functions.

\medskip
\noindent\textbf{The differential field.}
For $\partial_{BM}$, the embedding of transseries taking the variable to $\omega$ is elementary as an embedding of ordered differential fields.
Every $H$-field with small derivation and constant field $\R$ embeds over $\R$ as an ordered differential field, including every Hardy field containing $\R$ \cite[Theorems~1 and~3, pp.~1--2]{AvDvH02}.
In the ordered valued differential language, van den Dries and Ehrlich prove absolute homogeneity and universality relative to models of the model companion with small derivation \emph{and constant field $\R$} \cite[Theorem, pp.~1--2]{vdDEhr01}.
This restriction matters.
The requirements
\[
 \partial x=0,\qquad x>n\quad(n<\omega)
\]
are finitely satisfiable by real constants.
No real constant satisfies them all.
Hence even the ordered differential field omits a type over the empty set.
The restriction on constants prevents the use of the unrestricted universality hypothesis of Ehrlich's Corollary~2.

\medskip
The simplest realization of a cut thus suggests a question about types.
Which formulas in a genetic expansion can the order cut of a witness decide?
It was originally conjectured that for any set of genetic functions $\mathcal{G}$, the theory $T_\mathcal{G}$ would be model complete, with the thought that $\sur$ would certainly be saturated for any given $\mathcal{G}$.
The restricted analytic functions illustrate the distinction between closure and elementarity.
As we saw in Section~\ref{restricted-analytic-functions}, the unary operations have both ranks zero because they preserve every epsilon tree.
In the analytic-exponential language we also have the elementarity theorem of van den Dries and Ehrlich.
For a general genetic expansion we still need to account for witnesses to formulas.
For example, the \hyperref[proof:bm-ranks]{path estimates} give $VR(\partial_{BM})=BVR(\partial_{BM})=0$.
We may therefore interpret the derivative by restriction on every whole epsilon tree.
Its \hyperref[proof:bm-levels]{failure of tameness} already shows a limitation of what we can read from the ranks.
Whether it admits a genetic presentation is a separate question.
For elementarity in the expanded language one must still show that the smaller tree contains witnesses for formulas with parameters from that tree.
We recall the following historical conjectures 
\begin{conj}[Historical, refuted for the true fragment]\label{mctheory1}
If $\mathcal{G}$ is a set of genetic functions such that $VR(\mathcal{G})=0$ and for every $g\in \mathcal{G}$, $g(\R)\subseteq \R$, then $T_\mathcal{G}$ is model-complete.
\end{conj}
Proposition~\ref{prop:witness-naturals} refutes this sufficient condition and therefore also its proposed weakening omitting real preservation.
The embedding there fails existential reflection even between models of the complete base theory.
For model completeness one may ask which hypotheses give existential reflection along every embedding of models of the theory.
For whole trees the related question is how to bound witness birthdays uniformly.
The selected scheme requires its own verification.

Is the following condition necessary for model completeness?
\begin{conj}
If $T_\mathcal{G}$ is model-complete, then there is some $\gamma$ such that for all $\delta\ge \gamma$, $VR(\mathcal{G},\delta)=0$.
\end{conj}
There is no particularly clear or valid reason why this ought to be a necessary condition, certainly in light of the other conjectures made in the previous section.
However, in the case of polynomials or even power-series with large coefficients, since $T_\mathcal{G}$ will be a real-closed field, we suspect that after a point where all subsequent models are large-enough, successive truncated trees ought to not only be closed under $\mathcal{G}$, but ought to satisfy the same first order sentences as well, given that no new zeros can be introduced for the term-polynomials of $\mathcal{G}^*$.

\subsection{$T_{\exp,\omega}$}\label{Texpomega}
We work in the signature $\lang=\{0,1,+,-,\times,\exp,\omega,<\}$.
Write $W(t)=\omega^t$ for the interpretation of the omega map.
For a nonzero surreal $x$, the leading Conway exponent $a=\operatorname{ind}(x)$ is the unique exponent for which $W(a)$ belongs to the Archimedean class of $|x|$.
We can recover $a$ without quantifying over standard natural numbers.
Consider the universal formula
\[
 \psi(x,y)\ \equiv\ x\ne0\ \land\ \forall t\,
 \bigl((t<y\to W(t)<|x|)\land(y<t\to |x|<W(t))\bigr).
\]
Here $u<|x|$ abbreviates $u<x\lor u<-x$, and $|x|<u$ abbreviates $x<u\land -x<u$.
At $t=y$ neither implication imposes a bound.
For example, $\operatorname{ind}(-2\omega)=1$ although $2\omega>W(1)$.

Choose a positive integer $m$ with $W(a)/m\le |x|\le mW(a)$.
If $t<a$ then $mW(t)<W(a)$, and if $a<t$ then $mW(a)<W(t)$ \cite[Theorems~5.1--5.4, pp.~54--58]{Gonshor}.
Thus $\psi(x,a)$.
If both $y$ and $y'$ satisfied the formula with $y<y'$, any $t$ strictly between them would give $|x|<W(t)<|x|$.
This proves uniqueness.

Since $W(a+b)=W(a)W(b)$, multiplying the bounds for two nonzero inputs gives $\operatorname{ind}(xz)=\operatorname{ind}(x)+ \operatorname{ind}(z)$.
If also $x+z\ne0$, the triangle inequality bounds $|x+z|$ by a finite multiple of the larger leading monomial.
Hence
\[
 \operatorname{ind}(x+z)\le
 \max\{\operatorname{ind}(x),\operatorname{ind}(z)\}.
\]
Thus $v=-\operatorname{ind}$ is an additive valuation on nonzero inputs.
Every exponent occurs since $\operatorname{ind}(W(a))=a$.

We can locate the witness in a whole tree.
The simplest positive representative $W(a)$ is an initial segment of $|x|$ \cite[remark on p.~55]{Gonshor}.
Using the length bounds for the omega map \cite[Lemma~4.1, p.~181]{vdDEhr00}, we obtain
\[
 \iota(a)\le\iota(W(a))\le\iota(|x|)=\iota(x).
\]
If $\alpha$ is an epsilon number and $x\in\sur(\alpha)$, then $a\in\sur(\alpha)$.
For $t\in\sur(\alpha)$ we also have $\iota(W(t))\le\omega^{\iota(t)}<\alpha$.
With the induced operations on this field \cite[Proposition~4.7 and Remark~(2), p.~183]{vdDEhr00}, the same comparisons hold and the midpoint of two candidates is available.
Thus the graph agrees on shared inputs in any two such trees.
This proves witness preservation for this formula alone.

In the \hyperref[par:genetic-diagrams]{atomic diagram}, $W(c_t)=c_{W(t)}$ records a graph point.
For $a=\operatorname{ind}(x)$, $\psi(c_x,c_a)$ belongs to the elementary diagram.
Its separate comparisons at named $t$ cannot by themselves test new points of an extension.
Adding a predicate defined by $\psi$ would make the graph atomic, with a negative row at zero.

For $x\ne0$ the two comparisons are equivalently
\[
 \forall r>0\qquad W(-r)<|x|W(-y)<W(r).
\]
Indeed, take $t=y-r$ and $t=y+r$ and multiply by $W(-y)$.
Conversely, take $r=y-t$ or $r=t-y$ and multiply by $W(y)$.
For positive surreal $x$ the single shift $-a$ therefore works for every tolerance in item~(12) below.

Density gives uniqueness in any ordered field expansion.
For totality on nonzero inputs we consider $T_{\exp,\omega}+\tau$, where
\[
 \tau\ \equiv\ \forall x\,\exists y\,(x\ne0\to\psi(x,y)).
\]
Expanding $\psi$ gives the prefix $\forall\exists\forall$.
We leave recovery of a $\forall\exists$ axiomatization in the same language to \hyperref[addendum:exponent-totality]{future work} in Section~\ref{addendum:witness-complexity}.

The following proposal draws on the properties of the omega map and exponential in Chapters~5 and~10 of \cite{Gonshor}, summarized in Section~\ref{additionalgeneticfunctions}.
\begin{defn}
Let $T_{\exp,\omega}$ be axiomatized by the following axioms:
\begin{enumerate}
    \item $\cat{RCF}$
    \item $\forall x\forall y, \exp(x+y)=\exp(x)\exp(y)\land \exp(x)>0\land \exp(x)>x\land ((x<y)\rightarrow(\exp(x)<\exp(y)))$;
    \item $\forall x \exists y, x>0\rightarrow \exp(y)=x$;
    \item $\exp(0)=\omega(0)=1$, 
    \item for every positive integer $n$, $\forall x, x>n^2\rightarrow \exp(x)>x^n$;
    \item $\forall x \forall y, \omega(x+y)=\omega(x)\omega(y)\land ((x<y)\rightarrow \omega(x)<\omega(y))$;
    \item $\exists x, \omega(x)=x$;
    \item for all $n$, $\forall x, x>0\rightarrow \omega(x)> n$;
    \item for all n, $\forall x\forall y, x<y\rightarrow \omega(x)n<\omega(y)$;
    \item $\forall x \exists y \exists z, x=\omega(x)\rightarrow y<x<z\land (y=\omega(y)\land z=\omega(z))$;
    \item $\forall x \exists y, x>0 \rightarrow x\omega(y)<\omega(1)$;
    \item $\forall x\forall y\exists z, x>0\land y > 0 \rightarrow \omega(-y)<x\omega(z)<\omega(y)$
    \item Repeating (10) to preserve the numbering, $\forall x \exists y \exists z, \omega(x)=x\rightarrow (y<x<z \land y=\omega(y)\land z=\omega(z))$;
    \item $\forall x, \exists y,x>0\rightarrow \exp(\omega(x))=\omega(\omega(y))$;
    \item $\forall x\,\forall y\, \bigl((-1<y<0\land W(y)<x<1) \longrightarrow \exp(W(x))=W(W(x))\bigr)$;
    \item Include every atomic or negated atomic sentence on closed $\lang$-terms true in $\sur(\epsilon_0)$ with the induced $\lang$-structure.
    This ground diagram adds no new names.
    In particular,
    \[
      \exp(W(1))=W(W(1)),\qquad \exp(W(W(-1)))=W(1),
    \]
    and $\exp(W(\alpha))=W(W(\alpha))$ for every ordinal $0<\alpha<\epsilon_0$, using the closed terms described below.
    \item for every $\alpha\in \epsilon_0$, $\forall x, 1\le x\le \alpha\rightarrow \exp(\omega(x))=\omega(\omega(x))$.
\end{enumerate}
\end{defn}

\noindent\textit{Justification of (15) in the surreal numbers.}
Suppose $-1<y<0$ and $W(y)<x<1$.
For every positive integer $n$,
\[
 0<n/\omega=nW(-1)<W(y)<x<1
\]
by \cite[Theorems~5.2 and~5.4, pp.~55--58]{Gonshor}.
Since $1$ is an ordinal below $\epsilon_0$, Theorem~10.20(1) of \cite[pp.~188--189]{Gonshor} gives $g(x)=x$.
As $x>0$, Theorem~10.11 of \cite[pp.~169--170]{Gonshor} yields $\exp(W(x))=W(W(g(x)))=W(W(x))$.

\begin{rem}
In the order topology of the underlying field $K$, the exponential is continuous and the omega map is everywhere discontinuous.
Writing $E(x)=\exp(x)$ and $W(x)=\omega^x$, we obtain the following two $\forall\exists$ consequences of the preceding axioms.

By (2) and (3), $E$ is an order isomorphism from $K$ onto $K_{>0}$, so it is continuous.
Hence
\[
 \forall x\ \forall s>0\ \exists t>0\
 \bigl(E(x)-s<E(x-t)\ \land\ E(x+t)<E(x)+s\bigr).
\]
Indeed, take $t$ to be half a continuity radius at $x$ for tolerance $s$.
Conversely, since $E$ is increasing, the two endpoint bounds give $|E(y)-E(x)|<s$ whenever $|y-x|<t$.

For the omega map we have
\[
 \forall x\ \forall t>0\ \exists y\
 \bigl(x<y<x+t\ \land\ 2W(x)<W(y)\bigr).
\]
Take $y=x+t/2$ and apply (9) with $n=2$.
By (4) and (6), $W$ is increasing, $W(0)=1$ and $W(x)W(-x)=1$, so $W(x)>0$ for every $x$.
Thus $|W(y)-W(x)|>W(x)$ for the chosen $y$, with the same positive output tolerance $W(x)$ for every $t>0$.
\end{rem}

\noindent\textit{The ground diagram and the ordinal bounds in (16)--(17).}
The first epsilon tree is a field closed under $W$ and $E$ \cite[Proposition~4.7, Remark~(2) and Corollary~5.5, pp.~183, 187]{vdDEhr00}.
By induction on closed terms their values there agree with their surreal values.
Equality and order are induced, so the same holds for atomic sentences and their negations.
This argument uses only closure and agreement of the operations.
Item~(16) restricts the atomic diagram to closed terms without fresh names.
It determines their tables up to isomorphism without assuming $\sur(\epsilon_0)$ satisfies the other axioms.

Starting with $0$, write each nonzero ordinal $\alpha<\epsilon_0$ as a finite sum of powers of $\omega$ in decreasing order of exponent, repeating powers according to their coefficients.
Each exponent is strictly below $\alpha$.
Recursively name it and apply $W$ \cite[Theorem~5.4(c), pp.~57--58]{Gonshor}.
In this order the natural sum agrees with the ordinal sum, so surreal addition gives the required term for $\alpha$.
Negation then gives a term for $-\alpha$.

For $x>0$, Gonshor's identity $E(W(x))=W(W(g(x)))$ gives
\[
 E(W(x))=W(W(x))\quad\Longleftrightarrow\quad g(x)=x
\]
by injectivity of $W$.
The special values in (16) follow from $g(1)=1$ and $g(W(-1))=0$, since $W(-1)=1/\omega>0$ \cite[Theorem~10.11 and examples, pp.~169--170]{Gonshor}.
For $x\le0$ we have $0<W(x)\le1$, whence $E(W(x))\le e<\omega<W(W(x))$.

Every positive ordinal below $\epsilon_0$ is fixed by $g$.
More generally, $g(x)=x$ whenever $1\le x\le\alpha$ for an ordinal $\alpha<\epsilon_0$ \cite[Theorems~10.14 and~10.17, pp.~176, 181]{Gonshor}.
This proves (17), whose interval is empty for $\alpha=0$.
The ordinal upper bound matters.
In the surreal field, $\epsilon_0-1$ exceeds every ordinal below $\epsilon_0$, since $\alpha+1<\epsilon_0$ for each such ordinal.
Yet $g(\epsilon_0-1)>\epsilon_0-1$ \cite[note following Theorem~10.17, p.~181]{Gonshor}.

\noindent\textit{The growth scheme and a set model.}
For real \(x>0\), the maximum of \(\log(x)/\sqrt{x}\) is \(2/e<1\), attained at \(e^2\).
If \(x>n^2\) and \(n\ge1\), then \(n\log x<n\sqrt{x}<x\).
For each fixed \(n\) the resulting inequality in (5) transfers to every whole epsilon tree by \cite[Corollary~5.5, p.~187]{vdDEhr00}, read with \cite[p.~295]{vdDEhr01Erratum}.

To see that all the requirements can hold together, start with \(T_0'=\epsilon_1\).
Given an epsilon height \(T_i'\), consider the set of positive \(x\in\sur(T_i')\).
Collect their leading exponents and the values \(g(x)\).
For each fixed point \(x=W(x)\) there, write \(x=\epsilon_b\) with surreal index \(b\) and collect also \(\epsilon_{b-1}\) and \(\epsilon_{b+1}\) \cite[Theorems~9.1--9.3, pp.~122--124]{Gonshor}.
By replacement choose the least epsilon height \(T_{i+1}'>T_i'\) strictly above all the collected birthdays.
Then \(T=\sup_{i<\omega}T_i'\) is an epsilon number and \(\sur(T)\) is the union of these trees.

The induced exponential field gives (1)--(5) and the omega map gives (6), (8) and (9) by \cite[Theorems~5.2--5.4]{Gonshor}.
The fixed point \(\epsilon_0\) gives (7), and the two collected neighbours give (10) and (13).
For (11) and (12) take the shift \(-\operatorname{ind}(x)\), which works for every positive tolerance by the leading term comparison.
For (14) take \(y=g(x)\) by Theorem~10.11 of \cite{Gonshor}.
The preceding arguments verify (15)--(17).
This model also satisfies \(\tau\).
Whether every model does so remains a separate question.

For more on $\exp$ and $\omega$ see \cite{BKMM02}.
\pagebreak

\section{Addendums}\label{addendums}

\subsection{Additional Results for Reduction}\label{addendum:passingtheorems}
Reduction is intimately connected to the standard Krull valuation of a surreal number.
We will let $\operatorname{ind}:\sur^\times\to \sur$ denote the leader function, defined by \[a=\sum\limits_{\nu a}\omega^{a_i}r_i\mapsto a_0\]

\subsubsection{Passing Theorems}
Passing to the leading exponent discards the sign of the coefficient.
We first consider one orbit, before comparing two orbits under reduction.
\begin{theorem}\label{finitetower}
Let $a$ be surreal.
Put $W(x)=\omega^x$ and $x_0=a$.
Stop if $x_n=0$ and otherwise set $x_{n+1}=\operatorname{ind}(x_n)$.
Every infinite orbit has a tail on which the birthdays are constant and
\[
                 |x_n|=W(x_{n+1}).
\]
An infinite orbit reaches a generalized epsilon number if and only if it is eventually positive.
In that case it is eventually constant.
\end{theorem}
\begin{proof}
For each step, $W(x_{n+1})$ is the simplest positive representative of the Archimedean class of $|x_n|$.
It is an initial segment of $|x_n|$ \cite[Theorems~5.1--5.3 and the remark on p.~55]{Gonshor}.
By \cite[Lemma~4.1, p.~181]{vdDEhr00},
\[
 \iota(x_{n+1})\le\iota(W(x_{n+1}))\le\iota(|x_n|)=\iota(x_n).
\]
On an infinite orbit choose $N$ at which the birthdays attain their minimum.
For every $n\ge N$ the initial segment then has full length, giving the asserted equality.

If the orbit is eventually positive, increase $N$ so that $x_n>0$ for all $n\ge N$.
Thus $x_N=W^{\circ k}(x_{N+k})$ for each $k<\omega$.
For the monomials, the fixed point criterion of Bagayoko and van der Hoeven gives $\bigcap_{k<\omega}W^{\circ k}[\sur]=\{x:W(x)=x\}$ \cite[author version, Proposition~5.2 and Example~5.3, pp.~24--25]{BagayokoVdH24}.
Hence $W(x_N)=x_N$.
Conversely, if $W(x_j)=x_j$, then $x_j>0$ and $\operatorname{ind}(x_j)=x_j$, so every subsequent term equals $x_j$.
\end{proof}
\begin{rem}
Since $W(0)=1$, for $x\ne0$ we have $\operatorname{ind}(x)=0$ exactly when $|x|$ is Archimedean equivalent to $1$.
The exponent is positive when $|x|$ is infinite and negative when it is infinitesimal.
In particular a nonzero real and $1+\omega^{-1}$ both go to zero.
An infinite starting value need not lead to an eventually positive orbit.
For Gonshor's positive infinitesimal $u=\omega^{-u}$ \cite[Theorem~9.11, pp.~138--140]{Gonshor}, either sign of $\omega^u$ gives $u$, then $-u$, which repeats since $-u=-W(-u)$.
For Conway's discussion of signed towers and Lemire's results see \cite[author version, Example~5.17, pp.~29--30]{BagayokoVdH24}.
\end{rem}

We then have the following four theorems that handle passing between surreal numbers and their leaders.
\begin{theorem}[Passing Theorem 1]\label{passingone}
Let $a,b\in\sur_{>0}$, with $n=\operatorname{ind}(a)\in\N$ and $d=\operatorname{ind}(b)$.
Then
\[
 \reducedone{b}{a}\quad\Longleftrightarrow\quad
 \begin{cases}
 b<a<\alpha_0(b), & d=n,\\
 n\frown\ominus\sqsubseteq d\ \land\ a<\omega^n, & d\ne n.
 \end{cases}
\]
Writing $a=\omega^n r_0+u$ with $u$ the sum of the lower terms, we have $a<\omega^n$ exactly when $r_0<1$ or $r_0=1$ and $u<0$.
\end{theorem}
\begin{proof}
Suppose $b<a$.
The initial run of plus signs of $b$ has length $\alpha_0(b)$, the least ordinal majorizing $b$.
If $a<\alpha_0(b)$, then every ordinal below $\alpha_0(b)$ is less than $b$ and hence less than $a$.
Thus both sign sequences begin with $\alpha_0(b)$ plus signs followed by a minus.
Conversely, agreement through a minus forces the initial runs of plus signs to coincide and both sequences to continue with a minus.
Hence $\reducedone{b}{a}$ holds exactly when $b<a<\alpha_0(b)$.
This settles the case $d=n$, with $\alpha_0(b)$ given by Theorem~\ref{alphanulldef}.

If $d>n$, then $b>a$ and the prefix condition fails.
Suppose $d<n$.
Comparison of leading exponents gives $b<a$ and $b<\omega^n$.
Every ordinal below $\omega^n$ is less than $a$.
Since $\alpha_0(b)\le\omega^n$, we have $a<\alpha_0(b)$ precisely when $\alpha_0(b)=\omega^n$ and $a<\omega^n$.

If $d$ exceeds every ordinal below $n$, each nonzero ordinal below $\omega^n$ has leading exponent less than $d$ and hence is less than $b$.
Thus $\alpha_0(b)=\omega^n$.
Otherwise $d\le p<n$ for some ordinal $p$.
A sufficiently large positive integer multiple of $\omega^p$ majorizes $b$ and is an ordinal below $\omega^n$.
Consequently $\alpha_0(b)=\omega^n$ exactly when $d$ exceeds every ordinal below $n$.
Since $d<n$, this says precisely that $n\frown\ominus\sqsubseteq d$.
\end{proof}
\begin{theorem}[Passing Theorem 2]\label{passingtwo}
Let $a,b$ be nonreal surreal numbers with trivial ordinal heads.
Thus neither leading term $\omega^{a_0}r_0$ nor $\omega^{b_0}s_0$ is an ordinal.
Suppose $r_0\in\R\setminus\D$.
Then
\[
 \reducedone{b}{a}\quad\Longleftrightarrow\quad
 b<a\ \land\
 \bigl(a<0\ \lor\ (0<b\ \land\ \alpha_0(a)=\alpha_0(b))\bigr).
\]
For either positive input $t$ with leading term $\omega^z c$, we compute the run length in ordinal arithmetic by
\[
 \alpha_0(t)=
 \begin{cases}
   \omega^{\alpha_0(z)}, & z\notin\textnormal{\ord},\\
   \omega^z\lceil c\rceil, & z\in\textnormal{\ord}.
 \end{cases}
\]
\end{theorem}
\begin{proof}
First reduction requires $b<a$, so assume this inequality.
Neither number is zero.
If $a<0$, both sign sequences start with a minus.
If $b<0<a$, they disagree at the first sign.

Suppose $0<b<a$.
By Theorem~\ref{alphanulldef}, the initial run of plus signs of each input $t$ has length $\alpha_0(t)$.
Its ordinal head is empty, so the first term already determines this length by the displayed formula.
In the ordinal-exponent case $c$ is positive and nonintegral, whence $\alpha_0(c)=\lceil c\rceil$.
Since $t$ is nonzero with trivial ordinal head, it is not an ordinal.
Its next sign is therefore a minus.
If the two runs have equal length, the sequences agree through that minus.
Otherwise one sequence has a plus where the other first has a minus, which precludes agreement through any minus.
This proves both implications.
\end{proof}
\begin{theorem}[Passing Theorem 3]\label{passing3}
Let $b<a$ be nonzero surreal numbers with leading terms $\omega^{b_0}s_0$ and $\omega^{a_0}r_0$, respectively.
Suppose $b_0$ is nonordinal and either $a_0$ is nonordinal or $a_0$ is an ordinal with $r_0\in[-1,1]\setminus\D$.
Then
\[
 \reducedone{b}{a}\quad\Longleftrightarrow\quad
 \begin{cases}
  \text{true}, & a<0,\\
  \text{false}, & b<0<a,\\
  b_0=a_0\ \lor\ \reducedrel{(b_0,s_0)}{(a_0,r_0)}, & 0<b .
 \end{cases}
\]
\end{theorem}
\begin{proof}
If $a<0$, both numbers begin with a minus.
If $b<0<a$, their first signs differ.
This settles the first two cases.

Suppose $0<b<a$.
Comparison of leading terms gives $b_0\le a_0$.
When $a_0$ is an ordinal, positivity and the coefficient hypothesis give $0<r_0<1$, since $1$ is dyadic.
In every case the ordinal heads of both numbers are trivial.
By Theorem~\ref{alphanulldef},
\[
 \alpha_0(b)=\omega^{\alpha_0(b_0)},\qquad
 \alpha_0(a)=\omega^{\alpha_0(a_0)} .
\]
Indeed, for ordinal $a_0$ the second equality uses $\omega^{a_0}\lceil r_0\rceil=\omega^{a_0}$.
Each initial run of plus signs is followed by a minus, since neither number is an ordinal.
Thus $\reducedone{b}{a}$ holds exactly when the runs have equal length, or equivalently when $\alpha_0(b_0)=\alpha_0(a_0)$ by strict increase of ordinal exponentiation with base $\omega$.

This equality holds if $b_0=a_0$.
Suppose $b_0<a_0$.
Both leading pairs are admissible, so the proof of Theorem~\ref{maxl} identifies equality of these run lengths with $\reducedrel{(b_0,s_0)}{(a_0,r_0)}$.
Explicitly, if $a_0$ is nonordinal, equal runs give a common minus in the exponents.
If $a_0$ is an ordinal, equality says $\alpha_0(b_0)=a_0$, that is, $a_0\frown\ominus\sqsubseteq b_0$.
This gives the second condition because $r_0$ is nondyadic.
Conversely, either condition forces the runs of the exponents to have equal length.
\end{proof}

\begin{lem}\label{nopassing}
Suppose $\reducedone{b}{a}$.
Write $\omega^{b_0}s_0$ and $\omega^{a_0}r_0$ for the leading terms of $b$ and $a$, respectively.
Passage to the leading pairs succeeds exactly when both pairs belong to $(\sur\times\R^\times)\setminus(\textnormal{\ord}\times\D)$ and $\reducedrel{(b_0,s_0)}{(a_0,r_0)}$.
This is equivalent to the four conditions
\[
 b_0<a_0,\qquad b_0\notin\textnormal{\ord},\qquad
 \alpha_0(b_0)=\alpha_0(a_0),\qquad
 (a_0\notin\textnormal{\ord}\ \lor\ r_0\notin\D).
\]
For two admissible pairs, passage fails precisely when $b_0\ge a_0$ or $\alpha_0(b_0)\ne\alpha_0(a_0)$.
\end{lem}
\begin{proof}
First reduction requires agreement through a minus.
Thus neither number is zero, and $b<0<a$ is excluded by the first signs.
The leading coefficients are nonzero.
If either pair is inadmissible, the pair lies outside the domain of the relation.

For admissible pairs, the proof of Theorem~\ref{maxl} gives reduction exactly when $b_0<a_0$ and the initial plus runs have equal length.
If $b_0$ were an ordinal, we would have $\alpha_0(b_0)=b_0<a_0\le\alpha_0(a_0)$, a contradiction.
Admissibility of the upper pair gives the last condition.
Conversely, the second and fourth conditions put both pairs in the domain, and the first and third give reduction.
Negating these last two tests on the domain gives the failure criterion.
\end{proof}

\begin{theorem}[Passing Theorem 4]\label{passing4}
Suppose $\reducedrel{(b,s)}{(a,r)}$ on the domain of the pair relation.
Write $W(x)=\omega^x$.
Starting at $(B_0,A_0)=(b,a)$, form a sequence by the following rules.
\begin{enumerate}
\item If $\reducedone{B_i}{A_i}$ fails, stop without recording $(B_i,A_i)$.
\item Otherwise record $(B_i,A_i)$.
If either coordinate is real or fixed by $W$, stop here.
\item If neither stopping rule applies, put
      \[
       (B_{i+1},A_{i+1})=
       (\operatorname{ind}(B_i),\operatorname{ind}(A_i))
      \]
      and repeat the test.
\end{enumerate}
The sequence of recorded pairs has a unique maximal finite length $n$, possibly zero, under these rules.
\end{theorem}
\begin{proof}
First reduction requires agreement through a minus, so neither coordinate of a recorded pair is zero.
Thus every required leading exponent exists.
If the initial reduction uses only the second clause of the pair relation, the first test fails and $n=0$.
We test first reduction afresh at each step.
Lemma~\ref{nopassing} concerns reduction of the leading pairs with their coefficients.

Suppose the sequence were infinite.
For either coordinate $X=B$ or $X=A$ we would have
\[
 \iota(X_{i+1})\le\iota(W(X_{i+1}))
 \le\iota(|X_i|)=\iota(X_i).
\]
The first inequality is \cite[Lemma~4.1, p.~181]{vdDEhr00}.
For the second, $W(X_{i+1})$ is the simplest positive member of the Archimedean class of $|X_i|$, hence an initial segment of $|X_i|$ \cite[Theorems~5.1--5.3 and the remark on p.~55]{Gonshor}.
Each nonincreasing sequence of ordinals attains its minimum.
Choose $N$ after both have done so.
For $i\ge N$ the initial segment has the full length of $|X_i|$, whence
\[
 |B_i|=W(B_{i+1}),\qquad |A_i|=W(A_{i+1}).
\]
The first signs agree.
If both were negative, $B_i<A_i$ would give $W(B_{i+1})>W(A_{i+1})$ and hence $B_{i+1}>A_{i+1}$, contrary to the next test.
Thus both coordinates are positive throughout this tail.

It follows that $X_N=W^{\circ k}(X_{N+k})$ for every $k<\omega$.
Bagayoko and van der Hoeven identify the intersection of all finite iterated images of a surreal substructure map with its fixed points.
For the monomials the map is $W$ \cite[author version, Proposition~5.2 and Example~5.3, pp.~24--25]{BagayokoVdH24}.
Hence $W(X_N)=X_N$, contradicting the second stopping rule.
The initial pair and each required successor are uniquely determined.
Every permitted partial sequence is therefore a prefix of the finite sequence obtained at termination.
\end{proof}

\subsubsection{Intervals of Reduction}
When exponents are translated in forming a product, two exponents that shared an initial segment through a minus may cease to do so.
We determine exactly which translations have this effect.
The accumulation problem in Theorem~\ref{surdiotapav} is resolved by Section~\ref{addendum:surd-proof}.
\begin{theorem}[Interval of Reduction]\label{redinterval} 
\begin{enumerate}
    \item Given $a\in \sur\backslash \ord$, if
    \begin{enumerate}
        \item $a>0$, then $\reducedone{b}{a}$ if and only if $b\in \bigcap\limits_{\alpha\in \alpha_0(a)}(\alpha,a)$
        \item $a<0$, then $b<a\iff \reducedone{b}{a}$
    \end{enumerate}
\item Given $a\in\ord$, $r\in\R\backslash\D$ and $s\in\R^\times$, we have \[\reducedrel{(b,s)}{(a,r)}\quad\Longleftrightarrow\quad b<a\ \land\ (\forall\delta<a)\,\delta<b,\] where $\delta$ ranges over ordinals.
\end{enumerate}
\end{theorem}
\begin{proof}
For 1.a, suppose that $\reducedone{b}{a}$.
Then $b<a$ and $\alpha_0(a)=\alpha_0(b)$.
Thus $\alpha<b$ for all $\alpha\in \alpha_0(b)$ by the lexicographical ordering $<$ on $\sur$, whence \[b\in \bigcap\limits_{\alpha\in \alpha_0(b)}(\alpha,a)=\bigcap\limits_{\alpha\in \alpha_0(a)}(\alpha,a)\] as desired. \\
On the other hand, suppose that $b\in \bigcap\limits_{\alpha\in \alpha_0(a)}(\alpha,a)$.
Then $b<a$, and $\alpha_0(b)>\alpha$ for all $\alpha\in \alpha_0(a)$.
Since $b<a\le\alpha_0(a)$, it follows that $\alpha_0(b)=\alpha_0(a)$ and further, that $\beta_0(b)\ge \beta_0(a)$.
But then $\reducedone{b}{a}$.\\
For 1.b, this is immediate, as $b<a<0$ entails that $\alpha_0(a)=\alpha_0(b)=0$ and $\beta_0(a)\le \beta_0(b)$.\\
For item~2 the ordinal $a$ has no minus sign.
Since $r$ is nondyadic, reduction holds precisely when the word of $b$ begins with the $a$ plus signs of $a$ followed by a minus.
Equivalently, $b<a$ and every ordinal below $a$ is below $b$.
For $a=0$ this says exactly $b<0$.
\end{proof}
For first reduction the relevant boundary is an ordinal, including either endpoint of a translated interval.
In the following statements we read first reduction as the sign condition of the definition: the smaller and larger words agree through a common minus sign.
Consequently it fails if either word is an ordinal.

\begin{corollary}\label{addredintervalsuccesscor}
Let $b<a$ and $c\in\sur$.
Put $x=b+c$ and $y=a+c$.
Then
\[
 \reducedone{x}{y}\quad\Longleftrightarrow\quad y<\alpha_0(x).
\]
\end{corollary}
\begin{proof}
A shared initial segment through a minus gives the same initial plus run, followed by a minus in each word.
Thus $y<\alpha_0(y)=\alpha_0(x)$.
Conversely, $x<y<\alpha_0(x)$ implies $\alpha_0(y)=\alpha_0(x)$ by Theorem~\ref{alphanulldef}.
Both words continue past this run with a minus.
This includes the case of a run of length zero.
\end{proof}

\begin{corollary}\label{addredintervalfailurecor}
For $b<a$ and $c\in\sur$, first reduction of $b+c$ relative to $a+c$ fails precisely when $[b+c,a+c]$ contains an ordinal.
\end{corollary}
\begin{proof}
The least ordinal majorizing $b+c$ belongs to this interval exactly when it is at most $a+c$.
Apply Corollary~\ref{addredintervalsuccesscor}.
\end{proof}

\begin{theorem}\label{addredintervalfailure}
Let $b<a$.
The Class of translations $c$ for which $b+c\not\backpropto_1 a+c$ is
\[
 \bigcup_{\delta\in\ord}[\delta-a,\delta-b].
\]
The union abbreviates existence of an ordinal witness, and the subtractions are surreal.
\end{theorem}
\begin{proof}
For an ordinal $\delta$, the inequalities $b+c\le\delta\le a+c$ are equivalent to $\delta-a\le c\le\delta-b$.
Apply Corollary~\ref{addredintervalfailurecor}.
For example, $a=3/4$, $b=1/2$ and $c=1/4$ give the ordinal $1$ at the upper endpoint.
Increasing $a$ by $\omega^{-1}$ puts $1$ in the interior without changing the two leading real coefficients.
\end{proof}

\begin{corollary}\label{addredintervalfailurecortwo}
If $\reducedtwo{(b,s)}{(a,r)}$, then $b+c\not\backpropto_1 a+c$ precisely when $\delta-a\le c\le\delta-b$ for some ordinal $\delta$.
\end{corollary}
\begin{proof}
Second reduction entails $b<a$, which suffices for Theorem~\ref{addredintervalfailure}.
The conclusion concerns first reduction after translation.
\end{proof}

\begin{corollary}\label{addredintervalsuccess}
If $\reducedone{b}{a}$, the translations preserving first reduction are precisely those $c$ such that for every ordinal $\delta$,
\[
 c<\delta-a\quad\text{or}\quad \delta-b<c.
\]
\end{corollary}
\begin{proof}
Take the complement of the failure Class in Theorem~\ref{addredintervalfailure}.
\end{proof}
The criterion concerns the shared minus sign alone.
Any use of the full relation must also account for the coefficient condition in second reduction.

\begin{theorem}[Full reduction under translation]\label{a>b>0>c}
Let $b<a$ and put $x=b+c$, $y=a+c$.
Suppose $(x,s),(y,r)\in(\sur\times\R^\times)\setminus(\ord\times\D)$.
Then
\[
 (x,s)\not\backpropto(y,r)
 \quad\Longleftrightarrow\quad \alpha_0(x)<y
 \quad\Longleftrightarrow\quad [x,y)\cap\ord\ne\varnothing.
\]
Equivalently, full reduction fails precisely when $\delta-a<c\le\delta-b$ for some ordinal $\delta$.
\end{theorem}
\begin{proof}
By Corollary~\ref{addredintervalsuccesscor}, first reduction holds precisely when $y<\alpha_0(x)$.
Suppose it fails.
If the second rule applies, the word of $x$ begins with the word of $y$ followed by a minus, and $r$ is nondyadic.
Any minus in $y$ would therefore be shared, contrary to our assumption.
Thus $y$ is an ordinal and the first minus of $x$ occurs at $y$, so $y=\alpha_0(x)$.
Conversely, if $y=\alpha_0(x)$, then $x<y$ forces a minus immediately after the initial $y$ pluses of $x$.
Since $y$ is an ordinal, admissibility gives $r\notin\D$, so the second rule applies.
Hence full reduction fails exactly when $\alpha_0(x)<y$.
As $\alpha_0(x)$ is the least ordinal majorizing $x$, this is equivalent to $x\le\delta<y$ for some ordinal $\delta$.
Solving for $c$ gives the stated inequalities.
\end{proof}

\begin{corollary}\label{a>b>0>ctwo}
Suppose $a>b>0>c$ and $\reducedtwo{(b,s)}{(a,r)}$ for $r,s\in\R$.
Then $b+c\not\backpropto_1 a+c$ if and only if
\[
-a\le c\le-b\qquad\text{or}\qquad -b<c<0\ \text{ and }\ \alpha_0(b+c)\le a+c.
\]
\end{corollary}
\begin{proof}
By Corollary~\ref{addredintervalfailurecortwo} we ask whether $[b+c,a+c]$ contains an ordinal.
If $c<-a$ both endpoints are negative.
If $-a\le c\le-b$ the interval contains zero, including at either boundary.
For $-b<c<0$ the least possible ordinal is $\alpha_0(b+c)$.
To compute it, collect the normal form of $x=b+c$ and apply Theorem~\ref{alphanulldef}.
If $n_x=\nu x$, then $\alpha_0(x)=H_x=x$ and first reduction fails.
Otherwise the first term after the head determines the correction to $H_x$.
\end{proof}
\begin{theorem}\label{c>0>a>b}
Suppose $c>0$ and $0\ge a>b$.
Then
\[
 \reducedone{b+c}{a+c}
 \quad\Longleftrightarrow\quad
 0<c<-a
 \quad\text{or}\quad
 \bigl(-b<c\ \text{ and }\ a+c<\alpha_0(b+c)\bigr).
\]
\end{theorem}
\begin{proof}
By Corollary~\ref{addredintervalfailurecor}, first reduction fails precisely when the closed interval $[b+c,a+c]$ contains an ordinal.
We consider three cases.

If $0<c<-a$, both translated exponents are negative.
The interval contains no ordinal, so first reduction holds.

If $-a\le c\le-b$, the interval contains zero.
First reduction therefore fails, including at both endpoints.

If $-b<c$, both translated exponents are positive.
The least ordinal majorizing $b+c$ is $\alpha_0(b+c)$.
Thus the interval contains no ordinal precisely when $a+c<\alpha_0(b+c)$.
To compute $\alpha_0(b+c)$, collect the normal form of $b+c$ and apply Theorem~\ref{alphanulldef}.
\end{proof}

We obtain the following immediate corollary.
\begin{corollary}\label{c>0>a>btwo}
Suppose $c>0>b$ and $r,s\in\R$ satisfy $\reducedtwo{(b,s)}{(0,r)}$.
Then
\[
 b+c\not\backpropto_1 c
 \quad\Longleftrightarrow\quad
 0<c\le-b
 \quad\text{or}\quad
 \bigl(-b<c\ \text{ and }\ \alpha_0(b+c)\le c\bigr).
\]
\end{corollary}
\begin{proof}
Put $a=0$ in Theorem~\ref{c>0>a>b} and negate the equivalence.
\end{proof}
Finally, 
\begin{theorem}\label{0>a>b,c}
$\reducedone{b+c}{a+c}$ for all negative surreal numbers $a>b$ and $c$. 
\end{theorem}
\begin{proof}
This follows immediately from condition 1 defining $\backpropto$.
\end{proof}
One use of reduction of the first type is that we can study the behavior of the $\omega$ map.
Precisely,
\begin{lem}\label{iotaomegared}
Suppose $\reducedone{b}{a}$ and let $z=b^oa$ be the first reduction of $b$ by $a$.
Then
\[
 \iota(z)\le\iota(b),\qquad \iota(\omega^z)\le\iota(\omega^b).
\]
Equality in the first comparison implies equality in the second.
\end{lem}
\begin{proof}
Rule~I deletes precisely those minus signs of $b$ through which $a$ and $b$ agree \cite[pp.~84--85]{Gonshor}.
The retained positions in their original order give an increasing embedding of $\iota(z)$ into $\iota(b)$, proving the first inequality.
Write $p_x(i)$ for the order type of the plus positions of $x$ strictly before $i$.
By \cite[Theorem~5.11(a), p.~80]{Gonshor}, in ordinal arithmetic
\[
 \iota(\omega^x)=1+\sum_{i<\iota(x)}\omega^{p_x(i)+1}.
\]
Every retained sign has exactly the same preceding plus signs as before.
Thus the sum for $z$ embeds in the sum for $b$ by keeping the corresponding blocks, proving the second inequality.
Now suppose $\iota(z)=\iota(b)$ and compare the two words at the same index $i$.
Every plus at a position $j<i$ in $b$ occurs in $z$ at a position at most $j$, and their order is preserved.
Hence $p_b(i)\le p_z(i)$ for every $i$.
Embedding each block into the block of the same index gives the reverse inequality, also for words of limit length.
\end{proof}
\begin{corollary}
Under the same hypotheses, $\iota(\omega^z)<\iota(\omega^b)$ implies $\iota(z)<\iota(b)$.
The converse fails.
\end{corollary}
\begin{proof}
The implication follows by excluding equality in the first comparison of Lemma~\ref{iotaomegared}.
For the converse take $a=(-+)$ and $b=(--++)$.
The second sign gives $b<a$, and only the initial minus is shared.
Thus $z=(-++)$ and $\iota(z)=3<4=\iota(b)$, whereas
\[
 \iota(\omega^z)=1+\omega+\omega+\omega^2
 =\omega^2=1+\omega\cdot 2+\omega+\omega^2=\iota(\omega^b).
\]
\end{proof}
\pagebreak

\pagebreak

\subsection{Model Complete Theories of the Surreal Numbers with Genetic Function}\label{SomeModelTheory}
Our aim is to understand when an initial substructure preserves first-order truth in a language with specified genetic functions.
We take models and languages to be sets unless a Class is explicitly indicated.
An initial copy is an isomorphic copy with universe closed under sign prefixes, carrying the indicated interpretations.
The following results of Ehrlich \cite{Ehr01} suggested the question.
The theories of nontrivial divisible ordered abelian groups and of real closed ordered fields are both model complete.
\begin{theorem}\label{Ehr2001a}
Every divisible ordered abelian group is isomorphic to a recursively defined initial subgroup of $\sur$.
\end{theorem}
\begin{theorem}\label{Ehr2001b}
Every real-closed ordered field is isomorphic to a recursively defined initial subfield of $\sur$.
\end{theorem}
In turn, these proofs made use of the following results:
\begin{theorem}\label{Ehr2001c}
If $A$ is a divisible initial subgroup of $\sur$, and $a$ is the simplest element of $\sur$ that fills a cut in $A$, then the divisible subgroup of $\sur$ generated by $A\cup\{a\}$ is an initial subgroup of $\sur$.
\end{theorem}
and
\begin{theorem}\label{Ehr2001d}
IF $A$ is a real-closed initial subfield of $\sur$ and $a$ is the simplest element of $\sur$ that fills a cut in $A$, then the real-closed subfield of $\sur$ generated by $A\cup\{a\}$ is an initial subfield of $\sur$.
\end{theorem}

Ehrlich characterizes $\sur$ up to isomorphism as the absolutely homogeneous universal ordered field \cite[pp.~43--44]{Ehrlich1989}.
Every ordered field with set or proper Class universe embeds in it, and every ordered-field isomorphism between \emph{set} subfields extends to an automorphism.
See Section~\ref{prelim:mtwithclasses} for the passage through real closures.
Could the simplicity hierarchy be used to establish model completeness for theories whose models embed in $\sur$?

The proposed sufficient condition was that the language consist of a linear order, genetic functions and constants, and that every model have an initial copy.
It already fails with order alone.
Every set-sized linear order has such a copy, as we show in Section~\ref{add:dlo}.
Consider the theory of linear orders without endpoints.
Both $\Z$ and $\Q$ are initial in $\sur$.
Yet
\[
  \Q\models\exists x\,(0<x\land x<1),
  \qquad
  \Z\not\models\exists x\,(0<x\land x<1),
\]
where $0,1$ are parameters.
Even completeness of the theory would not suffice.
In $(\Z,<)$ the order embedding $n\mapsto 2n$ takes the adjacent pair $0,1$ to $0,2$, with $1$ between them.

\paragraph{Completeness and interval intersections.}
Work in \cat{NBG} with Global Choice.
A family of Classes here is given by one Class relation.
For sets $L,R\subseteq A$ write
\[
 I_A(L,R)=\{x\in A:(\forall l\in L)\ l<x\ \land\
                         (\forall r\in R)\ x<r\}.
\]
Completeness requires a separator whenever $L<R$, allowing either or both sets to be empty.
Cofinal and coinitial character $\ord$ mean respectively that no set is cofinal and no set is coinitial.
Equivalently, every set has a strict upper bound and every set has a strict lower bound.
We retain the first two clauses of \cite[Theorem~4, p.~1237]{Ehr01}.
The third incorporates Ehrlich's correction \cite[p.~1022]{Ehr01Corrigendum} and changes the family of intervals being tested.

\begin{theorem}\label{thm:tree-intersection}
For a nonempty lexicographically ordered binary tree $(A,<,<_s)$ the following are equivalent.
\begin{enumerate}
\item The tree is full.
\item The tree is complete.
\item The linear order is dense, has both characters $\ord$, and every decreasing family $(I_A(L_i,R_i))_{i<\beta}$ of inhabited intervals with \emph{both bounds nonempty sets} has nonempty intersection, for every set ordinal $\beta$.
The intersection then has a simplest member.
\end{enumerate}
\end{theorem}
\begin{proof}
In the canonical initial representation by signs, fullness gives the entire tree by induction, taking both children at successor lengths and continuing each path at limits.
Thus every set cut has its simplest separator.
Conversely a missing sign sequence of least length has all its proper prefixes present.
Its canonical sides are sets of these prefixes.
A separator in the image extends the missing sequence, contradicting initiality.
For this representation and the canonical interval see \cite[Theorems~1--2, pp.~1234--1235]{Ehr01} and \cite[Propositions~2.1--2.2]{Ehr05}.

Completeness applied to singleton bounds gives density.
An empty side gives the corresponding character.
For a decreasing family take the union of the lower bounds and the union of the upper bounds.
These are sets by replacement and union.
Any two opposite constraints hold together at a point of the later interval.
Completeness therefore gives a point of the intersection.
A nonempty convex subclass has a simplest member by the tree property.

Conversely the characters handle empty sides.
Suppose $L,R$ are nonempty sets with $L<R$.
First fix $l\in L$.
Well order $R$ and keep one $r_0\in R$ among the bounds throughout.
Start between $l$ and $r_0$ by density.
When adding an upper bound $r$, choose a point between $l$ and the smaller of $r$ and the preceding separator.
At a nonzero limit apply (3) to the preceding intervals.
This gives a separator $z_l$ for $\{l\},R$.
Now keep all of $R$ and one $l_0\in L$ fixed.
Start at $z_{l_0}$ and add the lower bounds in a well ordering of $L$.
At each successor take the larger of the preceding separator and $z_l$ for the new bound $l$.
At nonzero limits use (3) again.
The final point separates $L,R$.
No regularity of the lengths is required.
\end{proof}

The original intersection condition alone holds on the one-point tree.
The two characters exclude that example.
There is a further difficulty with arbitrary convex subclasses even after adding the characters.
In the full tree put
\[
 I_n=\{x\in\sur:n<x\ \land\ (\exists m\in\mathbb N)\ x<m\}
 \qquad(n<\omega).
\]
These convex Classes decrease and have simplest members $n+1$.
Any $x\in I_0$ is below some $m$ and hence misses $I_m$.
At the limit the union of the canonical sides of the simplest members gives $\game{n:n<\omega}{}=\omega$.
Its interval is disjoint from every $I_n$.
The upper restriction on each $I_n$ was lost.
This is why the proof above keeps the actual constraints.

This order theorem supplies no homogeneity or universality conclusion in an expanded language.
For the obstruction see Proposition~\ref{prop:marked-span} and the discussion following it.
For the rank-zero conjecture see Proposition~\ref{prop:witness-naturals}.

\paragraph{Three questions for an expansion.}
First, how are the symbols interpreted?
A genetic presentation must give a well-defined operation, independent of the chosen presentations of its arguments.
One must still check the axioms of the proposed theory in the intended structure.

Second, does each model admit an initial copy?
An isomorphism onto such a copy must respect all the symbols.
Given a set-sized image $S$, the least height of a whole tree containing that image is $\sup_{x\in S}(\iota(x)+1)$.
Closure of the \emph{whole} tree under the operations requires a separate argument.

Third, for each embedding of models, identify the source with its image $A\subseteq B$.
Does every existential formula with parameters from $A$ true in $B$ have witnesses in $A$?
Here one must allow quantifier-free matrices with inequalities, negations and finite tuples of variables.
Equations alone can miss the interval in the example above.
By Robinson's test, existential closure for every such inclusion is equivalent to model completeness, as recalled in Section~\ref{addendum:witness-complexity}.
For a single inclusion the Tarski--Vaught test uses all matrices, including quantified ones.
Proposition~\ref{prop:witness-criterion} states the resulting birthday test for a whole tree.
In a proper initial subtree one must check membership of a witness.

Our motivation included Wilkie's model completeness results for expansions of the real field \cite{Wilkie96} and the study of existentially closed exponential fields by Haykazyan and Kirby \cite{HK}.
The latter show that their existentially closed fields do not form an elementary class.
The questions above distinguish the uses of representation and witnesses in the examples that follow.

\subsubsection{Dense Linear Orders}\label{add:dlo}
In the language $\lang=\{<\}$ there are no operations to interpret.
Write \textsc{DLO} for the theory of dense linear orders without endpoints.
The surreal order has both properties by simplicity, using respectively two singleton bounds or just one bound.
We prove the representation and elementarity assertions separately.

\paragraph{Initial representation.}
Let $(A,<)$ be \emph{any} set-sized linear order.
Using Choice, enumerate its elements without repetition as $(a_\xi)_{\xi<\kappa}$.
This well-order of enumeration need not agree with $<$.
At stage $\xi$ let $L_\xi$ and $R_\xi$ be the images of all earlier points below and above $a_\xi$, respectively.
Put
\[
                 f(a_\xi)=\game{L_\xi}{R_\xi}.
\]
Both sides are sets and either may be empty.
They partition the earlier image and $L_\xi<R_\xi$ by induction.
The simplest separator therefore extends the order embedding by one new value \cite[Theorem~11, p.~23]{ONAG}, \cite[Theorem~2.1, pp.~4--7]{Gonshor}.

Suppose the earlier image is initial and put $x=f(a_\xi)$.
No proper sign prefix $p$ of $x$ separates the two sides, since it would be simpler than $x$.
If $p<x$, there is consequently an $l\in L_\xi$ with $p\le l<x$.
Every point between $p$ and $x$ extends $p$, by lexicographic comparison.
Thus $p$ is a prefix of $l$ and is already in the image.
If $x<p$, use $x<r\le p$ for some $r\in R_\xi$ in the same way.
At limits take the union of the prior maps.
The union is an order embedding with initial image.
This proves the assertion, starting from the empty map.
Compare Ehrlich's representation of a given lexicographically ordered binary tree by signs \cite[Propositions~2.2--2.3, p.~6]{Ehr02}.

The usual copies of $\Q$ and $\R$ are already initial.
Every proper prefix of a real has finite length and represents a dyadic rational, including the empty prefix $0$ when the real is nonzero.
Similarly the proper prefixes of an integer are integers.
The common height of $\Q$ and $\R$ is $\omega+1$, since $1/3$ has birthday $\omega$.
The tree $\sur(\omega+1)$ has endpoints $-\omega,\omega$.
The larger tree $\sur(\omega^2)$ satisfies \textsc{DLO}.
Indeed, at any positive limit height $\alpha$ the simplest separator of finite sets $L<R$ in $\sur(\alpha)$ has birthday at most $\sup_{z\in L\cup R}(\iota(z)+1)<\alpha$.

\paragraph{Why the back step fails.}
Cantor's back-and-forth for two countable models uses finite partial maps \cite[Theorem~2.4.1, pp.~48--49]{Mar01}.
A dense order without endpoints has no ordinal order type.
Even reading the proposed size comparison as one of cardinals, the least height giving a tree of size at least $|\R|$ is $\omega+1$.
Exhausting this target would require an isomorphism onto an order with endpoints.
More specifically, after the identity on the dyadics has been built, all predecessors of $\omega$ are present.
Each finite set of lower bounds has a real upper bound, but no real lies above all the dyadics.
Thus listing predecessors first cannot justify the proposed extension.

\paragraph{Witnesses and quantifier elimination.}
Let $A\subseteq B$ be any inclusion of models of \textsc{DLO}.
Suppose $B\models\theta(\bar b,\bar a)$, with $\bar a$ from $A$ and $\theta$ quantifier-free.
Record all comparisons and equalities among these entries.
Keep the distinct parameters fixed and place each witness equal to a parameter at that parameter.
Each remaining block of equal entries needs one point.
In each interval between successive parameters choose the required finite number of distinct points in increasing order by density.
On the two outer rays use absence of endpoints.
With no parameters start anywhere and continue upward.
This gives a tuple in $A$ with exactly the same comparisons, so it satisfies $\theta$.

Indeed, each complete finite order pattern is expressed by a conjunction of equalities and strict inequalities.
To eliminate $\exists\bar y$ from $\theta(\bar y,\bar x)$, take the disjunction of the restrictions to $\bar x$ of all patterns satisfying $\theta$.
There are finitely many.
The construction just given realizes every such extension of a parameter pattern in any model.
Use truth and falsity for the two possible sentence values.
Induction on formulas now gives quantifier elimination, so every embedding is elementary \cite[Theorem~3.1.3, pp.~72--73]{Mar01}.

Suppose now that $A$ is itself an initial copy in $\sur$.
For finite sets of bounds $L,R\subseteq A$ with $L<R$, density and absence of endpoints give some witness in $A$.
By Gonshor's Theorem~2.1 the simplest surreal separator is a prefix of this witness, so initiality puts that separator in $A$ as well.

\subsubsection{Ordered Divisible Abelian Groups}
First, let $\lang=\langle +,-,<,0\rangle.$
We give genetic definitions to $+$ and $-$ as follows:
\[a+b:=\game{a^L+b,a+b^L}{a^R+b,a+b^R}\]
\[-a:=\game{-(a^R)}{-(a^L)}\]
Proofs of the uniformity property for addition can be found in \cite{Gonshor}, whence $+$ is a genetic function.
Proof that the additive inverse map has the uniformity property follows by a routine induction argument - in this case, we note that we can establish the uniformity property directly by taking any cofinal set $F$ with respect to $L_a$ and coinitial set $G$ with respect to $R_a$ and by induction showing that $-G$ becomes cofinal with $(-a)^L$ and $-F$ becomes coinitial with $(-a)^R$.
Finally, the interpretation of $0$ in $\sur$ is immediate.\\
Secondly, as established by Theorems 7-9 of \cite{Ehr01}, every ordered vector space over an Archimedean ordered field is isomorphic to an initial subtree of $\sur$, and consequently, every ordered divisible abelian group is isomorphic to an initial subtree of the surreal numbers.\\

\paragraph{Witnesses in an ordered group.}\label{add:odag-witness}
For \cat{ODAG} we require the group to be nontrivial.
We follow Marker's proof of Corollary~3.1.17 \cite[pp.~79--80]{Mar01} with his correction of the two bounds \cite[Chapter~3, p.~80, lines~19--20]{MarkerErrata}.
Let $A\subseteq B$ be any inclusion of set-sized models.
An initial representation of $A$ need not make the given inclusion initial.
For example, $\Q\omega$ is a divisible ordered subgroup of $\sur$ containing $\omega$ but omitting its proper sign prefix $1$.

Suppose $B\models\phi(b,\bar a)$ for a quantifier-free formula with $\bar a$ from $A$.
Choose a disjunct true at $b$ in disjunctive normal form.
By trichotomy we may split negated comparisons into equalities and strict inequalities, again keeping a branch true at $b$.
Collecting the occurrences of the one variable $x$ on one side gives
\[
        mx=h\qquad\text{or}\qquad mx>h
        \qquad(m\in\Z,\ h\in A).
\]
For $m=0$ the condition is already true in $A$ and may be removed.
For $m\ne0$ write $h/m$ for the unique solution of $mx=h$ in $A$.
It exists by divisibility and remains unique in $B$ by torsion-freeness.
Thus any remaining equation gives $b=h/m\in A$ and settles the whole conjunction.

Otherwise form the two finite sets
\[
 L=\{h_i/m_i:m_i>0\},\qquad R=\{h_i/m_i:m_i<0\}
\]
from the inequalities $m_i x>h_i$.
Multiplication by a negative integer reverses the order.
Consequently $l<b<r$ for every lower bound $l$ and upper bound $r$, with each bound imposed even if the opposite side is empty.
Choose $d>0$ in $A$ and put
\[
 c=\begin{cases}
  (\max L+\min R)/2 & L,R\ne\varnothing,\\
  \max L+d & L\ne\varnothing,\ R=\varnothing,\\
  \min R-d & L=\varnothing,\ R\ne\varnothing,\\
  0 & L=R=\varnothing.
 \end{cases}
\]
Each choice belongs to $A$ and satisfies every bound.
In particular, $A\models\phi(c,\bar a)$.
For an initial copy of $A$ in $\sur$, the simplest value $\game{L}{R}$ works as well.
Indeed it is a sign prefix of the separator $c$, so initiality puts it in $A$.
Only separation by these finite sets is needed.
They need not be cofinal or coinitial in the full sets of options.

\paragraph{Model completeness.}
We apply Marker's test for quantifier elimination \cite[Corollary~3.1.6, p.~75]{Mar01}.
Take two models with a common ordered subgroup $D$.
If $D\ne\{0\}$, its ordered divisible hull embeds over $D$ in both models by sending each fraction $h/n$, $n>0$, to the unique solution of $nx=h$.
Comparison by positive common denominators makes these embeddings order preserving.
If $D=\{0\}$, use $\Q$ instead, sending $1$ to any positive element in each model.
For parameters from $D$, a witness in the first model therefore gives one in the common divisible group by the preceding argument, and hence one in the second model.
The test gives quantifier elimination and thus model completeness \cite[Proposition~3.1.14, p.~78]{Mar01}.
This proves existential closure for arbitrary finite tuples in the indicated language.

\subsubsection{Real Closed Ordered Fields}
First, given $\lang=\langle+,-,\cdot,0,1,<\rangle$, where $+,-$ are defined as before, and as we have done earlier in this dissertation, we define multiplication by
\[
 a\cdot b:=\game{\begin{gathered}
 a^L b+a b^L-a^L b^L,\\ a^R b+a b^R-a^R b^R
 \end{gathered}}{\begin{gathered}
 a^L b+a b^R-a^L b^R,\\ a^R b+a b^L-a^R b^L
 \end{gathered}}.
\]
Gonshor proves uniformity for multiplication and gives the genetic definition of multiplicative inverses for nonzero surreal numbers \cite[Chapter~3, in particular Section~C for inverses]{Gonshor}.\\
Theorem 19 of \cite{Ehr01} combines Theorem 18 and Proposition 7 of \cite{Ehr01} to show that every real closed field is isomorphic to an initial subtree of $\sur$.
Specifically, Theorem 18 shows that an ordered field is isomorphic to an initial subfield of $\sur$ if and only if it is isomorphic to a truncation complete, cross sectional subfield of a powerseries field $\R(G)_{\ord}$ where $G$ is isomorphic to an initial subgroup of $\sur$, while Proposition 7 shows that every real-closed ordered field is isomorphic to a truncation complete, cross sectional subfield of a power series field $\R(G)_{\ord}$ where $G$ is a divisible ordered abelian group.\footnote{Specifically, with multiplication defined \'{a} la Hahn, $\R(G)_\ord$ is a field of power series of the form $\sum\limits_{\alpha\in \beta}r_\alpha t^{y_\alpha}$ where $(y_\alpha)_{\alpha\in\beta}$ is a descending sequence of elements of an ordered abelian group $G$ and $r_\alpha\ne 0$.
A \textbf{truncation} of $\sum\limits_{\alpha\in \beta}r_\alpha t^{y_\alpha}$ is a power series $\sum\limits_{\alpha\in \sigma}r_{\alpha}t^{y_\alpha}$ where $\sigma\le \beta$.
A subfield $F\subset \R(G)_\ord$ is \textbf{truncation complete} whenever every truncation of a member of a subfield is in the subfield.
Further, a subfield $F$ is \textbf{cross-sectional} if $\{t^g\colon g\in G\}\subseteq F$.}\\

\paragraph{Witnesses in a real closed field.}\label{add:rcf-witness}
We follow the interval argument of David Marker \cite[Theorem~3.3.15, p.~97]{Mar01}, \cite[Theorem~3.5, pp.~24--25]{MarkerMSRI}.
For background on the model theory of fields see also \cite{MMP}.
Let $A\subseteq B$ be set-sized real closed ordered fields and let $B\models\phi(b,\bar a)$, with $\phi$ quantifier-free in the ordered-ring language and $\bar a$ from $A$.
As above, retain a conjunction true at $b$.
Subtracting the two terms in each comparison and using trichotomy gives
\[
 \bigwedge_{i=1}^{m} f_i(v)=0
 \quad\land\quad
 \bigwedge_{j=1}^{n} g_j(v)>0,\qquad f_i,g_j\in A[v].
\]
Discard equations given by the zero polynomial.
If any equation remains, $b$ is algebraic over $A$.
Since a real closed field has no proper ordered algebraic extension, $A(b)=A$, and $b$ itself works.

In the remaining case each $g_j$ is nonzero.
Real closedness gives
\[
 g_j(v)=s_j\prod_k(v-r_{jk})
              \prod_\ell\big((v-u_{j\ell})^2+w_{j\ell}^2\big),
\]
where all parameters are in $A$, $s_j\ne0$ and $w_{j\ell}\ne0$.
We include multiplicities and take empty products to be $1$.
Indeed, after the leading coefficient is removed, each irreducible monic quadratic has negative discriminant, and completing the square gives the displayed form.
These factors are strictly positive even in $B$.
The sign of $g_j$ is therefore the sign of $s_j$ times the signs of its linear factors.

Let $S$ be the finite set of all the roots $r_{jk}$ for all $j$.
No member of $S$ equals $b$.
Put
\[
             L=\{r\in S:r<b\},\qquad R=\{r\in S:b<r\}.
\]
Use the four choices of $c$ in the preceding argument, with $d=1$.
Then $c$ lies in the same interval of $B\setminus S$ as $b$, including the possibilities of a ray or the whole line.
Every linear factor has the same sign at both points.
Thus \emph{all} the $g_j(c)$ are positive, and $A\models\phi(c,\bar a)$.
For instance, $1-v^2>0$ requires the bounded interval $(-1,1)$, even though the polynomial also has a last root.

For a common ordered subring $D$ of two models, the ordered real closure of its fraction field embeds over $D$ in each by uniqueness of real closure \cite[Corollary~3.3.14, pp.~96--97]{Mar01}.
Apply the preceding witness argument inside the first model to this real closed subfield and transport the witness into the second.
The same test gives quantifier elimination for \cat{RCF}, hence model completeness and existential closure for finite tuples.

\paragraph{The partial genetic function.}
In an initial surreal copy of $A$, consider the finite cut
\[
               G(v)=\game{0}{g_1(v),\ldots,g_n(v)}.
\]
Its sides are separated exactly when all the $g_j(v)$ are positive.
Thus its domain records the conjunction of strict inequalities.
At the input $c$ already found in $A$, half the least Right option is a separator in $A$, or we may use $1$ if there are no Right options.
The simplest value $G(c)$ is therefore in $A$ by initiality.
The existence of this output at a given input does not supply the input.
It is the common interval argument that finds $c$.
In a language expanded by further genetic functions, closure under their values still leaves the corresponding formula witnesses to be found.

\subsubsection{Real Closed Fields with Exponentiation}
First, given $\lang=\langle+,-,\cdot,\exp,0,1,<\rangle$, with all the functions except $\exp$ defined as before, we will briefly review Kruskal's $\exp$ function as described in \cite{Gonshor}.
Importantly, \cite{Gonshor} contains proofs that $\exp$ has the uniformity, and is genetic.
The following result from van den Dries and Ehrlich is of model theoretic interest \cite{vdDEhr00,vdDEhr01Erratum}.
\begin{theorem}
The surreal numbers are a model of the elementary theory of the field of real numbers with the exponential function.
\end{theorem}
Finally, when adapting \cite{Wilkie96} proof of model completeness, we will first define $e(x):=\exp((1+x^2)^{-1})$.
As the composition of genetic functions, $e(x)$ is also genetic.
Furthermore, for every $n\in \omega$, we let $M_n$ denote the ring of functions from $\sur^n\to \sur$ over $k$, where $k\subseteq \sur$ and $k\models T_{\exp}$, that is generated by the functions $x_i,(1+x_i^2)^{-1}, e(x_i),\exp(x_i)$, and the elements of $k$ as constant functions.\\
Following our construction of $\mathcal{G}^*$, if we take $\mathcal{G}=\{\exp,\frac{1}{1+x^2}\}$, then $M_n\subset \mathcal{G}^*$.
Because entire genetic functions are closed under composition, addition and multiplication, every element of $M_n$ is a genetic function.
Additionally, $M_n$ is Noetherian for all $n\in \omega$, and each element of $M_n$ is a smooth function from $\sur^n$ to $\sur$.
Furthermore, $M_n$ is closed under differentiation, so for all $f_1,\hdots,f_n\in M_n$, the Jacobian $J(f_1,\hdots,f_n)\in M_n$.\\
From here we still identify the underlying real closed ordered field with the initial substructure as in the case of Real Closed Ordered Fields.

\subsection{Generalized Veblen growth profiles}%
\label{addendum:generalized-veblen-growth}

The distinction between output growth and preservation of a tree suggests a common framework for the two ranks of Section~\ref{Veblen}.
This addendum develops that framework for total unary surreal Class functions; genetic constructibility is not a hypothesis of the results below.
The additional problem for genetic functions is to establish the appropriate ordinal bounds from their admitted constructions.
Throughout,
\[
 \sur(\alpha)=\{x\in\sur:\iota(x)<\alpha\}
\]
has a strict length cutoff and is a set for every ordinal $\alpha$.
All sums of indices are ordinary ordinal sums, in the displayed order.
In particular, $a+b$ is not replaced by $b+a$ or by a natural sum.
We fix $f$ as a Class parameter; no collection with all Class functions as members is being formed.

\begin{defn}\label{def:generalized-veblen-growth}
For a total unary Class function $f:\sur\to\sur$, define
\begin{equation}\label{eq:generalized-veblen-growth-truth}
 \theta_f(a,b;\gamma)=
 \mathbf{1}\!\left[
 f\bigl(\sur(\varphi_b(\gamma))\bigr)
 \subseteq\sur(\varphi_{a+b}(\gamma))
 \right].
\end{equation}
The brackets denote the truth-value indicator, with values in $\{0,1\}$.
Thus $\theta_f$ is a Class function of ordinal parameters in the framework of Section~\ref{prelim:mtwithclasses}; the displayed inclusion is a predicate abbreviation.
This truth-value construction does not assert a genetic presentation for $\theta_f$.

The \textbf{generalized local Veblen growth coordinate} is
\[
 V(f;b,\gamma)=
 \min\{a:\theta_f(a,b;\gamma)=1\}.
\]
For a fixed input index $b$, put
\[
 V_b(f):=\sup_{\gamma\in\ord}V(f;b,\gamma).
\]
Use the marker $\ord$ when this supremum is not ordinal-bounded.
The semicolon separates the input-tree coordinate $b$ from the parameter $\gamma$.
We retain the original unqualified rank $VR(f)$, rather than assigning that notation a new supremum or infimum over $b$.
\end{defn}

\begin{revisionprop}\label{prop:generalized-veblen-growth-local}
Every $V(f;b,\gamma)$ is an ordinal.
For all ordinal $a,b,\gamma$,
\[
 \theta_f(a,b;\gamma)=1
 \quad\Longleftrightarrow\quad V(f;b,\gamma)\le a.
\]
Consequently, for an ordinal $a$,
\begin{equation}\label{eq:generalized-veblen-growth-uniform-bound}
 V_b(f)\le a
 \quad\Longleftrightarrow\quad
 \forall\gamma\ \theta_f(a,b;\gamma)=1.
\end{equation}
In particular, when $V_b(f)$ is an ordinal, it equals the least $a$ for which the right-hand side holds.
\end{revisionprop}
\begin{proof}
Class replacement makes $f(\sur(\varphi_b(\gamma)))$ a set, whose lengths have an ordinal bound.
For fixed $b,\gamma$, the output cutoffs $\varphi_{a+b}(\gamma)$ are cofinal in the ordinals as $a$ varies: $a\le a+b$, and the Veblen hierarchy is cofinal in its index.
Hence a successful $a$ exists and has a least value.
Ordinary ordinal addition is nondecreasing in its left argument, and the Veblen hierarchy is nondecreasing in its index at a fixed parameter.
Successful values of $a$ therefore form a tail.
This proves the local equivalence.
Taking the supremum of the local minima proves \eqref{eq:generalized-veblen-growth-uniform-bound}, including the case where the supremum is a limit ordinal.
\end{proof}

\medskip
\noindent\textbf{Stability of the truth profile.}
For fixed $a,b$, the relevant truth profile is the Class function
\[
 \gamma\longmapsto\theta_f(a,b;\gamma):\ord\longrightarrow\{0,1\}.
\]
We call this profile \emph{stable} when it is constant on all ordinal parameters.
The truncation conclusions concern the constant value $1$, which we call \emph{uniform truth}.
Recursive definitions may specify the functions and predicates under investigation; constancy of their truth profiles is a further property to establish.

Constancy of the least local rank is sufficient for this form of stability.
Indeed, if $V(f;b,\gamma)=c$ for every $\gamma$, then Proposition~\ref{prop:generalized-veblen-growth-local} gives
\[
 \theta_f(a,b;\gamma)=
 \begin{cases}
  0,&a<c,\\
  1,&c\le a,
 \end{cases}
\]
independently of $\gamma$.
This sufficient condition is stronger than uniform truth at one particular $a$.
For example, for $C(x)=\epsilon_0$ and $b=1$,
\[
 V(C;1,0)=1,\qquad V(C;1,\gamma)=0\quad(\gamma>0),
\]
but $\theta_C(1,1;\gamma)=1$ for every $\gamma$.
We will also see that an everywhere constant local-rank profile must have value zero.

Constancy on a cofinal Class or subsequence of parameters is a different assertion.
The profile in $\gamma$ need not be monotone, so such constancy alone does not establish uniform truth on all ordinals.
In particular, the subsequence dichotomy of Proposition~\ref{vrpseudomono}, or its BVR corollary, cannot replace the universal quantifier in \eqref{eq:generalized-veblen-growth-uniform-bound}.
An additional argument controlling the omitted parameters would be required.

\medskip
\noindent\textbf{Uniform implications between growth and preservation.}
For the following statements abbreviate
\[
 \begin{aligned}
 Q_d(f)&\quad\Longleftrightarrow\quad
       \forall\gamma\ \theta_f(0,d;\gamma)=1,\\
 G_{a,b}(f)&\quad\Longleftrightarrow\quad
       \forall\gamma\ \theta_f(a,b;\gamma)=1.
 \end{aligned}
\]
These are predicates, not additional Class objects.
The three forms of inclusion discussed here are respectively the truth profiles
\[
 \theta_f(0,a;\gamma),\qquad
 \theta_f(a,b;\gamma),\qquad
 \theta_f(0,a+b;\gamma).
\]
Thus preservation is the zero-growth row of the same construction, and the third form is the first at index $a+b$.

\begin{revisionprop}\label{prop:generalized-veblen-growth-ratchet}
For ordinal $a,b$,
\[
 Q_a(f)\ \Longrightarrow\ Q_{a+b}(f)
 \ \Longrightarrow\ G_{a,b}(f)
 \ \Longrightarrow\ Q_{a+b+1}(f).
\]
In general $G_{a,b}(f)$ does not imply $Q_{a+b}(f)$.
\end{revisionprop}
\begin{proof}
Global preservation is upward closed in its index.
If $d<e$ and $\alpha=\varphi_e(\gamma)$, then $\varphi_d(\alpha)=\alpha$; applying $Q_d(f)$ at parameter $\alpha$ gives preservation of $\sur(\alpha)$.
Since $a\le a+b$, this proves the first implication.
Since $b\le a+b$, restricting the preserved input tree proves the second.
For the last implication set $h=a+b$ and $\alpha=\varphi_{h+1}(\gamma)$.
Both $b$ and $h$ are less than $h+1$, so
\[
 \varphi_b(\alpha)=\alpha=\varphi_h(\alpha).
\]
Apply $G_{a,b}(f)$ at parameter $\alpha$.

For the claimed failure take $a=b=1$, $H=\varphi_2(0)$ and $s=H\chi_{\ge\epsilon_0}$, using the admitted step functions of Section~\ref{primitivecharacteristicfunctions}.
At $\gamma=0$ it vanishes on $\sur(\epsilon_0)$, and for $\gamma>0$ its outputs are below $\varphi_2(\gamma)$.
Thus $G_{1,1}(s)$ holds.
Nevertheless, $\epsilon_0\in\sur(H)$ and $s(\epsilon_0)=H\notin\sur(H)$, so $Q_2(s)$ fails.
The strict cutoff is essential at this boundary.
\end{proof}

\begin{revisioncorollary}\label{cor:generalized-veblen-growth-local-constancy}
An ordinal bound $V_b(f)\le a$ implies that the local rank is zero for cofinally many ordinal parameters $\gamma$.
Consequently, for fixed $b$, the local-rank profile is constant on all ordinals if and only if it is identically zero, equivalently if and only if $V_b(f)=0$.
\end{revisioncorollary}
\begin{proof}
Put $h=a+b$.
For each ordinal $\delta$, $\alpha=\varphi_{h+1}(\delta)$ is fixed by both $\varphi_b$ and $\varphi_h$.
Applying the uniform bound at parameter $\alpha$ therefore proves that $f$ preserves $\sur(\alpha)$.
At this same parameter the input tree for the local rank is $\sur(\varphi_b(\alpha))=\sur(\alpha)$, so the output bound with growth index $0$ succeeds.
Thus $V(f;b,\alpha)=0$.
These parameters $\alpha$ are cofinal in the ordinals.
If every local rank has the same ordinal value $c$, then $V_b(f)=c$, and the preceding argument forces $c=0$.
The converse and the remaining equivalence follow from the definition as a supremum of nonnegative ordinals.
\end{proof}

More precisely, if $V_b(f)=r$ is an ordinal, then for every $a<r$ the truth profile $\theta_f(a,b;\cdot)$ takes both values: it is false at some parameter by \eqref{eq:generalized-veblen-growth-uniform-bound}, but true at cofinally many parameters by the corollary.
For $a\ge r$ it is identically true.
Thus, within a bounded coordinate, $V_b(f)$ is exactly the threshold at which the truth profiles become constant.

This corollary sharpens the sufficient condition stated above.
Positive global growth bounds need not arise from a positive constant local rank; indeed such an everywhere constant positive local rank is excluded.
Stability of the chosen inclusion predicate, rather than constancy of its least local witness, is the primary notion.

\begin{revisionprop}\label{prop:generalized-veblen-growth-profile}
The global profile $b\mapsto V_b(f)$ is nonincreasing.
More precisely, if $d<b$ and $V_d(f)\le a$, then $V_b(f)\le a$.
\end{revisionprop}
\begin{proof}
Put $\alpha=\varphi_{a+b}(\gamma)$.
Ordinary ordinal addition is strictly increasing in its right argument, so $a+d<a+b$; also $d<b\le a+b$.
Hence
\[
 \varphi_d(\alpha)=\alpha=\varphi_{a+d}(\alpha).
\]
The uniform $d$-bound, applied at parameter $\alpha$, proves preservation of $\sur(\alpha)$.
Since $\varphi_b(\gamma)\le \alpha$, restricting the input proves the required $b$-bound.
If the earlier global rank is unbounded, the nonincreasing inequality with the marker on its right is automatic.
\end{proof}

This conclusion uses uniformity over $\gamma$ and is not a monotonicity claim about the individual partial profiles in $b$.
For example, $s=\epsilon_0\chi_{\ge1}$ satisfies
\[
 \bigl(V(s;0,0),V(s;1,0),V(s;2,0)\bigr)=(0,1,0).
\]
The first input tree is $\sur(1)$ and misses the threshold; the next admits it but excludes its image $\epsilon_0$; the third contains both.

\begin{revisioncorollary}\label{cor:generalized-veblen-growth-coordinates}
The original VR and the normalized BVR are recovered by
\[
 \begin{gathered}
 VR(f,\gamma)=V(f;1,\gamma),\qquad VR(f)=V_1(f),\\
 BVR(f)=\min\{a:V_{a+1}(f)=0\}.
 \end{gathered}
\]
The minimum has the unbounded marker if no such ordinal exists.
Furthermore,
\[
 \sup_{b\ge1}V_b(f)=V_1(f),\qquad
 \sup_{b\in\ord}V_b(f)=V_0(f).
\]
If any $V_b(f)$ is ordinal-bounded, then $\inf_{b\in\ord}V_b(f)=0$; otherwise every $V_b(f)$ has the unbounded marker.
\end{revisioncorollary}
\begin{proof}
The coordinate $b=1$ has input $\varphi_1(\gamma)=\epsilon_\gamma$ and output $\varphi_{a+1}(\gamma)$, exactly the original VR definition.
Also $V_b(f)=0$ holds exactly when $Q_b(f)$ holds.
The formula for BVR is therefore its global preservation characterization in Definition~\ref{def:berenbeim-veblen-rank}.
The two supremum identities follow from Proposition~\ref{prop:generalized-veblen-growth-profile}.

If $V_b(f)\le a$, Proposition~\ref{prop:generalized-veblen-growth-ratchet} gives $Q_{a+b+1}(f)$, so $V_{a+b+1}(f)=0$ and the infimum is zero.
Conversely, an ordinal preserving level $e$ supplies an ordinal bound at every input index: for $c=\max\{b,e\}$, $Q_c(f)$ and restriction give a bound with growth index $c$, since $b\le c\le c+b$.
Thus an ordinal bound at one coordinate implies ordinal bounds at all coordinates; if none exists, every global coordinate is unbounded.
\end{proof}

The point of the generalization is consequently the profile itself, rather than a new scalar obtained by either aggregation.
Including $b=0$ changes the input base to $\sur(\omega^\gamma)$: the constant function $1$ has $V_0=1$ but $V_b=0$ for all $b\ge1$, although it preserves every epsilon-height tree.
Taking the infimum loses the magnitude of any bounded rank.
The relationship between the retained invariants is more informative: \textbf{original VR is the profile's epsilon-input coordinate, while BVR records its preservation onset}.
The BVR formula uses the declared successor indexing; it does not mean ordinal subtraction.

\medskip
\noindent\textbf{A tower from a uniform growth bound.}
\begin{revisionprop}\label{prop:generalized-veblen-growth-closure-tower}
Suppose $G_{a,b}(f)$ and put $h=a+b$.
For any ordinal $t$, define
\[
 \alpha_0=t,\qquad \alpha_{n+1}=\varphi_h(\alpha_n),\qquad
 \alpha_\omega=\sup_{n<\omega}\alpha_n.
\]
Then
\[
 f(\sur(\alpha_n))\subseteq\sur(\alpha_{n+1}),\qquad
 f(\sur(\alpha_\omega))\subseteq\sur(\alpha_\omega).
\]
Moreover, $\alpha_\omega$ is the least fixed point of $\varphi_h$ at least $t$.
\end{revisionprop}
\begin{proof}
The sequence is nondecreasing because every ordinal Veblen function is at least the identity.
Since $\alpha_n\le\varphi_b(\alpha_n)$, the growth bound at parameter $\alpha_n$ gives
\[
 f(\sur(\alpha_n))
 \subseteq f(\sur(\varphi_b(\alpha_n)))
 \subseteq\sur(\varphi_h(\alpha_n))=\sur(\alpha_{n+1}).
\]
For the strict length cutoff,
\[
 \sur(\alpha_\omega)=\bigcup_{n<\omega}\sur(\alpha_n).
\]
Indeed a length below the supremum is below some $\alpha_n$, and the reverse inclusion is immediate.
Each $\alpha_n$, each tree, and their countable union are sets.
The displayed mapping property at each stage therefore proves preservation of the union.
If the ordinal iteration becomes constant, its value is fixed; otherwise normality at its supremum gives $\varphi_h(\alpha_\omega)=\alpha_\omega$.
Finally, if $\beta\ge t$ is fixed by $\varphi_h$, induction gives $\alpha_n\le \beta$ for every $n$, hence $\alpha_\omega\le \beta$.
\end{proof}

The leastness assertion concerns the normal-function fixed point, not the least height whose tree is invariant under $f$.
This tower describes a passage from uniform output growth to an invariant union.
It does not by itself provide elementary embeddings, indiscernibles, or extension of partial isomorphisms; a connection with an Ehrenfeucht--Mostowski or back-and-forth construction would require additional model-theoretic data.

\begin{revisionprop}\label{prop:majorant-deficit-surd}
With $d(x)=\alpha_0(x)-x$ as in Theorem~\ref{alphanullub},
\[
 \rho(x)=\max\{\rho(\alpha_0(x)),\rho(d(x))\}.
\]
\end{revisionprop}
\begin{proof}
The initial plus run has length at most $\iota(x)$.
Since ordinals have their own length, monotonicity of $S$ gives $\rho(\alpha_0(x))\le\rho(x)$.
Negation does not change length.
Apply Lemma~\ref{quasiultrametric} to $\alpha_0(x)-x$ to obtain $\rho(d(x))\le\rho(x)$, then to $\alpha_0(x)-d(x)=x$ for the reverse bound.
\end{proof}

\begin{revisioncorollary}\label{cor:majorant-deficit-ranks}
For a total unary surreal Class function $f$, put $f_0=\alpha_0\circ f$ and $f_d=d\circ f$.
For $R=VR$ and $R=BVR$,
\[
\begin{aligned}
 R(f,\gamma)&=\max\{R(f_0,\gamma),R(f_d,\gamma)\},\\
 R(f)&=\max\{R(f_0),R(f_d)\}.
\end{aligned}
\]
\end{revisioncorollary}
\begin{proof}
At every output height $\vartheta=\varphi_{\beta+1}(\gamma)$ the strict birthday test is equivalent to $\rho<\vartheta$ because $\vartheta$ is a power of $\omega$.
Proposition~\ref{prop:majorant-deficit-surd} therefore splits the output test into the two component tests on the same input.
For VR, keep the input tree $\sur(\epsilon_\gamma)$ fixed.
The two upward closed sets of successful indices first intersect at the larger of their minima.

For BVR, the input tree at each index is $\sur(\vartheta)$ itself.
The failure indices of $f$ are the union of those for $f_0$ and $f_d$.
Taking the supremum of their successors gives the larger partial rank, including the empty supremum $0$ and the unbounded marker $\ord$.
Taking suprema over $\gamma$ gives both global identities.
Applying the result to the identity function gives rank zero for each component operator.
This argument gives no genetic presentation of either operator.
\end{proof}

\begin{revisionprop}\label{prop:unary-option-bound}
Let $f$ be a total unary surreal Class function.
Fix a set $I$ of primitive indices and a joint evaluation Class $(i,t)\mapsto G_i(t)$ for total unary primitives.
Include every named constant as a constant function and every ancestor used in evaluating the options.

Suppose that at each $x$, $f(x)$ is the simplest separator of two sets of options, either of which may be empty.
Require each option to be the value of a finite term formed from $x$, earlier inputs $y$ with $\iota(y)<\iota(x)$, and calls $f(y)$ on such inputs, using the $G_i$ and field operations with nonzero denominators.
For ordinals $m,M$ we then have
\[
\begin{aligned}
 (\forall i\in I\ BVR(G_i)\le m)&\implies VR(f)\le BVR(f)\le m+1,\\
 (\forall i\in I\ VR(G_i)\le M)&\implies VR(f)\le BVR(f)\le M+2.
\end{aligned}
\]
\end{revisionprop}
\begin{proof}
For every ordinal $\gamma$, the first bound implies that each $G_i$ preserves $\sur(\varphi_{m+1}(\gamma))$.
These heights are epsilon numbers, so the trees are subfields by van den Dries and Ehrlich \cite[Corollary~4.9, p.~184]{vdDEhr00}, read with \cite[p.~295]{vdDEhr01Erratum}.

Put $\upsilon_\beta=\varphi_{m+1}(\beta+1)$.
We prove by induction on $\beta=\iota(x)$ that $\iota(f(x))\le \upsilon_\beta$.
We have $\beta<\upsilon_\beta$, and at every earlier birthday $\xi<\beta$ the induction hypothesis bounds the recursive value's length by $\upsilon_\xi<\upsilon_\beta$.
Induction on the finite terms therefore places every option in $\sur(\upsilon_\beta)$.
Taking representations of least birthday for the options gives a cut of birthday at most $\upsilon_\beta$, since the supremum of the successors of their birthdays is at most $\upsilon_\beta$.
Simplicity gives the asserted bound even when those birthdays are cofinal in $\upsilon_\beta$.

Now let $\vartheta=\varphi_{m+2}(\gamma)$.
If $\beta<\vartheta$, then $\beta+1<\vartheta$ since $\vartheta$ is a limit.
Hence
\[
 \iota(f(x))\le \upsilon_\beta<\varphi_{m+1}(\vartheta)=\vartheta.
\]
This gives $BVR(f)\le m+1$.
Proposition~\ref{prop:vr-bvr-bridge} gives $VR(f)\le BVR(f)$ and, under the second primitive bound, allows us to take $m=M+1$.
\end{proof}

\medskip
\noindent\textbf{Scope and prospective questions.}
These results concern specified total unary Class functions.
They do not establish bounded ranks for all admitted genetic functions, repair finite-arity recursion, or settle the ancestor and model theory obligations in Section~\ref{Veblen}.
Definability of $\theta_f$ alone supplies neither a genetic presentation nor a uniform bound.

Prospective forcing questions ask whether these truth profiles, local minima or uniform bounds are preserved between a specified ground model and extension.
Such comparisons must fix the interpretation of $f$, the surreal trees and any new inputs.
No absoluteness, forcing change of rank or independence result is asserted here.

\subsection{Witness complexity and elementary truncations}
\label{addendum:witness-complexity}

Corollary~5.5 of \cite[p.~187]{vdDEhr00}, read with \cite[p.~295]{vdDEhr01Erratum}, gives elementary whole trees at epsilon heights in the restricted analytic and exponential language.
Which heights have this property after we specify genetic functions?
The preceding growth profiles control values of operations.
Even the equation $f(y)=x$ asks a further question.
Given an output, how early does a preimage appear?

Fix a set language and a set structure $B$ on $\sur(\beta)$, where $\sur(t)=\{x:\iota(x)<t\}$.
Use ordinary satisfaction in $B$.
At a height $0<\alpha\le \beta$ require that the actual operations, including constants, preserve $\sur(\alpha)$ and give it the induced relations.
Write $A$ for this substructure.
When comparing heights use coherent interpretations.
For genetic presentations this requires a set of codes with joint evaluation, accounting for all the indicated arities, parameters and ancestors.
Induction on terms gives identical values on tuples from $A$.
The atomic formulas therefore agree, and Boolean induction gives quantifier-free agreement.

\begin{defn}[Witness birthdays]
For a finite tuple put $h(\bar a)=\max_i\iota(a_i)$, with $h(())=0$.
For a formula $\psi(\bar x,\bar y)$ define
\[
 W_\psi^B(\bar a)=
 \min\{h(\bar b): B\models\psi(\bar a,\bar b)\}
\]
only when the displayed set is nonempty.
For a set $\Delta$ of such formulas with the indicated variable groups put
\[
 F_\Delta^B(t)=
 \sup\{W_\psi^B(\bar a)+1:\psi\in\Delta,\ h(\bar a)<t,\
                         W_\psi^B(\bar a)\text{ defined}\}.
\]
Use $\sup\varnothing=0$.
These ordinals are computed externally.
\end{defn}

For $y=f(x)$ the minimum is $\iota(f(x))$.
For $f(y)=x$ it measures the least birthday in a fiber.
Several witnesses can attain the minimum.
No definable choice of witnesses is presumed.
For simultaneous solutions minimize the maximum over a \emph{single} satisfying tuple.
Separate solutions of the conjuncts may be incompatible.

For the \hyperref[par:genetic-diagrams]{atomic diagram} of $B$, these two minima search the same table in opposite directions.
Fixing the input name $c_a$ selects one output in the row $f(c_a)=c_b$.
Fixing $c_b$ instead asks for an input name in that column.
All entries over $A$ can agree even though a column empty in $A$ acquires a witness in $B$.
In that case $\neg\exists y\,(f(y)=c_b)$ belongs to the elementary diagram of $A$ and fails in $B$.

\begin{revisionprop}[Witness criterion]\label{prop:witness-criterion}
For all first-order matrices $\Delta$ with one witness variable,
\[
 A\preceq B\quad\Longleftrightarrow\quad F_\Delta^B(\alpha)\le \alpha.
\]
Here $\Delta$ denotes the entire collection, allowing matrices with quantifiers.
Equivalently one may allow all finite witness tuples.
For limit $\alpha$ the bound is equivalent to $F_\Delta^B(t)\le \alpha$ for every $t<\alpha$.
\end{revisionprop}
\begin{proof}
Under elementarity transfer each inhabited instance to $A$, then transfer its realized matrix back to $B$.
Conversely the bound places a minimizing witness in $A$ since its birthday is strictly below $\alpha$.
This is the Tarski--Vaught test.
A finite tuple belongs to the smaller tree coordinatewise exactly when its maximum birthday is below $\alpha$.
Taking successors before the supremum allows these maxima to be cofinal in $\alpha$.
At a limit retest each parameter tuple at $t=h(\bar a)+1<\alpha$ and use monotonicity for the reverse implication.
\end{proof}

For a proper initial subtree one must verify membership of a witness.
For example the real algebraic numbers are initial since proper prefixes of real numbers have finite length.
They contain nondyadic algebraic reals and omit transcendental reals of the same birthday $\omega$.

\paragraph{A provisional Veblen profile for witnesses.}
For $\varphi_b(\gamma)\le \beta$ investigate
\begin{align*}
 \theta_\Delta^B(a,b;\gamma)
 &=\mathbf1\!\left[F_\Delta^B(\varphi_b(\gamma))
                   \le\varphi_{a+b}(\gamma)\right],\\
 V_\Delta^B(b,\gamma)
 &=\min\{a:\theta_\Delta^B(a,b;\gamma)=1\}.
\end{align*}
Use ordinary ordinal addition in the displayed order.
The minimum exists since $F_\Delta^B(t)\le \beta$ and the levels eventually exceed $\beta$.
Indeed $\varphi_\xi(0)\ge\xi$ by induction, using strict increase of the initial values.
The interesting bounds are independent of the ambient height.
The case $b=1$ tests epsilon inputs.
At $a=0$ we test the proposed tree itself.
These relative profiles supplement the function profiles of Section~\ref{addendum:generalized-veblen-growth}.

\begin{revisionprop}[A sufficient height]\label{prop:witness-veblen}
Suppose for some ordinal $r$ and all $\epsilon_\delta\le \beta$ that
\[
 F_\Delta^B(\epsilon_\delta)\le\varphi_{r+1}(\delta).
\]
At every $\alpha=\varphi_{r+2}(\gamma)\le \beta$, each inhabited instance in $\Delta$ over $\sur(\alpha)$ has a witness tuple there, evaluated in $B$.
With the operation and relation hypotheses above and all first-order matrices this gives $\sur(\alpha)\preceq B$.
\end{revisionprop}
\begin{proof}
At $\delta=\alpha$ both fixed point identities apply, giving
\[
 F_\Delta^B(\alpha)=F_\Delta^B(\epsilon_\alpha)
 \le\varphi_{r+1}(\alpha)=\alpha.
\]
Apply the minimum argument of Proposition~\ref{prop:witness-criterion}.
\end{proof}

The goal is to obtain such an $r$ uniformly across coherent larger set structures from hypotheses on the genetic presentations and formulas.
A common preservation bound for a family of tuple functions whose outputs include a solution of every inhabited instance would suffice for reflection on each invariant tree.
A different sufficient condition is a uniform definitional expansion of an elementary reduct using shared parameters, by translating formulas.
Neither condition is assumed for general genetic operations.

\begin{revisionprop}[Closure points in a fixed ambient model]
\label{prop:witness-club}
Suppose $\operatorname{cf}(\beta)>\omega$.
Enlarge the supremum defining $F_\Delta^B(t)$ for all formulas to include $\iota(f^B(\bar a))+1$ for every operation and $h(\bar a)<t$.
Call the result $F(t)$.
If $F(t)<\beta$ for every $t<\beta$, a closed unbounded set of positive limit heights below $\beta$ gives elementary whole trees.
\end{revisionprop}
\begin{proof}
Start above any prescribed height below $\beta$ and put
\[
 t_{n+1}=\max\{t_n+1,F(t_n)\},\qquad \alpha=\sup_{n<\omega}t_n<\beta.
\]
For $t<\alpha$ choose $n$ with $t<t_n$.
Then $F(t)\le F(t_n)\le t_{n+1}<\alpha$.
Every finite tuple occurs below some $t<\alpha$, which proves operation closure and the witness criterion.
The positive limit heights satisfying $F(t)\le \alpha$ for all $t<\alpha$ are closed under taking limit points below $\beta$, by choosing an intermediate such height above each $t$.
\end{proof}

For example, under ordinary set choice the local bound follows from
\[
 \max\{\aleph_0,|\mathcal L|,|\sur(t)|\}<\operatorname{cf}(\beta)
 \qquad(t<\beta)
\]
by counting formulas and finite tuples.
If $\varphi_{m+1}$ maps $\beta$ into $\beta$, include $\varphi_{m+1}(t_n)$ in the maximum.
Continuity and normality make the limit a fixed point, hence a height in its range.
These size hypotheses need not hold at arbitrary epsilon heights.

\paragraph{Quantifier depth and the inductive fragment.}
For a quantifier-free $\theta$, suppose $B\models\forall\bar x\exists\bar y\,\theta$.
If each parameter tuple in $A$ has a witness tuple in $A$ satisfying the matrix in $B$, quantifier-free agreement gives the sentence in $A$.
Reflection for every inhabited quantifier-free matrix with parameters is existential closure in $B$.
To go from agreement through quantifier depth $d$ to depth $d+1$, require reflection for all matrices through depth $d$.
Apply agreement to the reflected witness and use negation for universal quantifiers.
In $\exists y\forall z\,\theta$ the same $y$ must serve for every $z$.
Separate bounds on solutions at individual $z$ do not suffice.
This distinguishes syntactic depth, term growth, witness bounds and complexity minimized over equivalent definitions.

In a nonempty directed union of set substructures satisfying an $\forall\exists$ theory, a finite parameter tuple lies in one stage.
That stage supplies witnesses, and the quantifier-free matrix persists in the union.
This argument requires the stages to be models.
In contrast, model completeness asks for every embedding between models to be elementary.
Existential closure for every such inclusion suffices by Robinson's test.
Indeed, compactness embeds the larger model over the smaller into an elementary extension of the smaller, using the elementary diagram of the smaller and the atomic and negated atomic diagram of the larger.
Existential closure gives finite satisfiability.
Iterating alternately gives two interleaved elementary chains with the same union, proving elementarity of the original inclusion.

Distinguish the selected scheme $T_{\rm ax}(\mathcal G,S)$ of Section~\ref{TGtheories} (revising accepted Definition~83, p.~220) from the retained $\operatorname{Th}_{\forall\exists}(A_0)$.
If the base satisfies the scheme and each axiom is expressible in this fragment over their common background, the fragment implies the scheme.
The reverse requires a separate proof.
Lemma~\ref{veblenrankmodels} separates preservation of the actual operations and the named diagram from the preimage requirements for $S$.
For a failure and a construction of suitable heights see Section~\ref{addendum:preimage-heights}.
An ordered-field embedding alone supplies neither compatibility with the additional symbols nor preservation of simplicity.
Realizing a specified cut requires a type-realization argument beyond upward L\"owenheim--Skolem.
See Propositions~\ref{prop:prescribed-cuts}--%
\ref{prop:ae-heights}.
Lemma~\ref{tgstrongamalgamation} uses existential reflection over a common base to obtain strong amalgamation.
Proposition~\ref{prop:marked-span} uses the example below to rule out even ordinary amalgamation in general.

\paragraph{Future work on recovering the $\forall\exists$ fragment.}
\label{addendum:exponent-totality}
Write $T_0=T_{\exp,\omega}$ for the seventeen numbered axioms of Section~\ref{Texpomega}.
The sentence $\tau$ requires a leading exponent for every nonzero input.
For $x>0$ put
\[
 C(x,z,r)\ \equiv\ W(-r)<xW(z)<W(r),\qquad W(t)=\omega^t.
\]
For each such $x$, compare the two requirements
\[
 \begin{aligned}
 \text{Item (12)} &\qquad \forall r>0\,\exists z\,C(x,z,r),\\
 \text{Totality}  &\qquad \exists z\,\forall r>0\,C(x,z,r).
 \end{aligned}
\]
On a whole epsilon-height tree the single shift $z=-\operatorname{ind}(x)$ works and satisfies $\iota(z)\le\iota(x)$.
Each comparison at named $x,z,r$ is decided by the atomic diagram.
The assertion that one $z$ works for every $r>0$ belongs, when true, to the elementary diagram.
The question concerns arbitrary models.

Does $T_0$ already imply $\tau$?
More generally, is there a set $\Sigma$ of $\forall\exists$ sentences with quantifier-free matrices in the original language such that $T_0+\Sigma$ and $T_0+\tau$ have the same models?
Naming the exponent by a new function symbol would let us state the comparisons universally in the expanded language.
The question asks for a recovery without that extra symbol.

Consider a chain of set models of $T_0+\tau$ under substructure inclusion.
Fix a positive $x$ in one stage.
Does its unique shift eventually stay the same as the chain grows?
A shift in the union would occur in some stage and satisfy every comparison in each later stage.
Conversely, a shift that works from some stage onward meets every positive tolerance in the union, since each tolerance appears in a stage.
A chain in which the shift never stabilizes would therefore rule out the proposed recovery by the union argument above.

\paragraph{Delayed witnesses and the shorter limit height.}
Use the genetic unit step $U_0(t)=\mathbf1[t\ge0]$ of Section~\ref{primitivecharacteristicfunctions}.
Set $E=\epsilon_0$, $H=\varphi_\omega(0)$ and define
\[
 J(x)=\game{\{-U_0(x-\xi):\xi<E\}}{\varnothing},
 \qquad D(x)=1-J(x).
\]
All terms here use only the current argument and earlier symbols, with no predecessor slots.
The Left values include zero if $x<\xi$ for some $\xi<E$, and otherwise all equal $-1$.
Thus $D$ vanishes on $\sur(E)$ since $x\le\iota(x)<E$ there and $E$ is a limit.
Yet $D(E)=1$.
In $\sur(\epsilon_1)$ the least witness birthday for $D(y)=1$ is exactly $E$.
Both ranks of $D$ are zero, and its chosen dependencies preserve every epsilon tree.
The sentence
\[
 \forall x\exists y\ (y=0\land D(x)=0)
\]
belongs to the true fragment of the first tree and fails in the second, and also under the full surreal interpretation.
This contradicts the unrestricted transfer assertion of the retained treatment.
No such sentence has been assumed in the selected scheme.
Replacing $E$ by any epsilon number delays the first witness correspondingly, with the same ranks of $D$ but a different coefficient supply.

\begin{revisionprop}[Failure at a limit index]\label{prop:witness-limit}
Even a generated family of growth rank $\omega$ passing the strict output test below $\varphi_\omega(\gamma)$ on every $\sur(\epsilon_\gamma)$ can fail to preserve $\sur(\varphi_\omega(0))$.
\end{revisionprop}
\begin{proof}
For $b\le H$ adjoin
\[
 g_b(x)=\game{\{g_a(x)+D(x)-1:a<b\}}{\varnothing}.
\]
Induction gives $g_b=bD$.
On success the Left values are all ordinals below $b$.
On failure they are all $-1$, with the empty cut at zero.
These are set-indexed, representation-independent presentations.
Take $g_H$ and its indicated ancestors and finite term operations.
The only ordinal literals required are below $E$.
Neither $E$ nor $H$ is a coefficient.
All operations preserve $\sur(E)$ by induction.
For $\gamma>0$ the epsilon-height field at $\varphi_\omega(\gamma)$ contains the input tree, all literals and every possible output of the $g_b$, hence all term values on that tree.
This proves the stated tests and gives the upper growth bound $\omega$.
Since $E\in\sur(\epsilon_1)$ and $g_H(E)=H>\varphi_{n+1}(1)$ for every finite $n$, the rank is exact.
But $E<H$ and $H\notin\sur(H)$.
\end{proof}

Thus the shorter limit branch of the retained definition requires an independent preservation proof.
Retesting at $H$ gives only the ceiling $\varphi_\omega(H)>H$.
The general sufficient height of Proposition~\ref{prop:witness-veblen} uses an additional fixed point.

\begin{revisionprop}[Rank zero and real inputs]\label{prop:witness-naturals}
For the retained base-model interpretation, the sufficient condition in Conjecture~\ref{mctheory1} fails.
There is a rank-zero family preserving the reals for which even the complete theory of its designated base is not model-complete.
\end{revisionprop}
\begin{proof}
Adjoin the characteristic function of the standard nonnegative integers by the cut
\[
 P(x)=\game{\{U_0(x-n)U_0(n-x)-1:n<\omega\}}{\varnothing}.
\]
Exactly at a natural number one Left term is zero.
Otherwise all are $-1$.
The presentation is uniform since no predecessor slots occur.
Choose the unit step, identity, arithmetic and natural constants as dependencies.
All preserve the reals and all epsilon trees.
Use $A=\sur(\epsilon_0)$ with these interpretations.
Every further symbol in the indicated generated family has a finite term definition over the ordered field, $U_0$ and $P$.
In particular there is no original name for $\omega$.

Add fresh names $c_a$ for $a\in A$.
Combine $\operatorname{Th}(A)$ in the original language with the atomic and negated atomic diagram of $A$ and the sentence
\[
 \exists y\ (P(y)=1\land c_\omega<y).
\]
We claim that every finite diagram fragment can be realized in $A$ with its new names interpreted by reals.

Expand derived symbols and introduce variables for the subterm values.
Here we use semialgebraic sets in the Boolean sense of Section~\ref{rag}, with real parameters.
The graph of $U_0$ is given by $(x<0\land y=0)\lor(x\ge0\land y=1)$.
Thus a named $U_0$-entry reduces to a Boolean combination of field atoms.
For $P$ we must preserve the finite list of answers actually used in the diagram.
We have no such field definition of the infinite discrete set of marked points.
Evaluate every occurrence of $P(z)$ at the original tuple.
For a positive answer fix $z$ to its actual standard integer and the result to one.
For a zero answer fix the result to zero.
Keep $z<0$ if negative, or $n<z<n+1$ if bounded and nonnegative.
The remaining arguments $z_1,\ldots,z_k$ exceed all standard integers.
Impose $z_j>t$ for every $j$.

For each real $t>0$ the resulting ordered-field system holds at the original tuple in $A$.
Real closedness and quantifier elimination give a solution in $\mathbb R$.
Choose a semialgebraic solution as a function of $t$.
Project to one coordinate at a time, retaining $t$.
These projections are semialgebraic by quantifier elimination.
In each nonempty fiber take zero if present, otherwise use its positive part if nonempty, reflecting a negative fiber.
Take the infimum if attained.
Otherwise the fiber contains an interval immediately above the infimum.
Use the midpoint up to the end of this first interval, or the infimum plus one if that interval is unbounded.
These choices are first-order and hence semialgebraic.
Repeat on the remaining coordinates.

For each $j$ the set of local constancy points of $z_j(t)$ is semialgebraic.
If unbounded it contains a ray, making $z_j$ constant there, contrary to $z_j(t)>t$.
Beyond one common cutoff every fiber $z_j(t)=n$ therefore contains no interval and is finite.
Avoid their countable union over all $j$ and standard naturals $n$.
The resulting tuple respects every prescribed $P$ evaluation, including nested ones.
If $k=0$ no avoidance is needed.

The name $c_\omega$ now has a real value, chosen freely if unused.
A larger standard integer witnesses the additional sentence.
Compactness therefore yields an embedding $i:A\to B$ with $B\models\operatorname{Th}(A)$ and a $P$-point above $i(\omega)$.
There is no such point above $\omega$ in $A$.
This embedding fails existential reflection.
Both structures also satisfy the true $\forall\exists$ fragment of $A$.
\end{proof}

The same pair works for any theory in this language satisfied by $A$.
Applying this observation to a formulation of the selected scheme in Section~\ref{TGtheories} (accepted Definition~83, p.~220) requires checking its language and axioms on $A$.
This example leaves open the separate proposed necessary condition concerning eventual partial rank.

\paragraph{A limitation of ordered-field definability.}
On an epsilon tree the omega map takes values in the tree by \cite[p.~183, Remark~(2)]{vdDEhr00}.
Its image is infinite and contains no interval.
Between distinct monomials $m<n$ lies $2m$, which belongs to the Archimedean class of $m$ and is not its canonical representative.
A definable graph would give a definable image, contradicting o-minimality of the ordered-field reduct.
Polynomial interpolation on finite graphs gives no uniform degree or single ordered-field formula.
An internal polynomial of nonstandard degree in an ultraproduct of suitable expansions need not describe a finite ordered-field term.
In the expansion by $W$ the atomic diagram nevertheless gives $W(c_x)=c_b$ or its negation for every named pair.
Returning to the reduct removes the symbol $W$.
Having the entire table externally is compatible with the failure of definability there.

\begin{revisionprop}[Least initial real closed hull]\label{prop:witness-hull}
Let $\sur(\lambda)$ be an initial real closed field preserved by a specified set of finite-arity operations $\mathcal G$.
For $X\subseteq\sur(\lambda)$ there is a least initial real closed subfield $H_{\mathcal G,\lambda}(X)$ containing $X$ and closed under $\mathcal G$.
It is independent of the admissible ambient height under coherent inclusions.
\end{revisionprop}
\begin{proof}
Intersect all eligible fields.
The ambient field is eligible, and intersection preserves initiality, field operations and the specified functions.
Any ambient root of a nonzero polynomial over the intersection is algebraic over each eligible field.
A real closed field has no proper ordered algebraic extension, so every such root lies in the intersection.
In particular positive elements have square roots and odd-degree polynomials have roots there.
This proves real closedness and the construction gives leastness.

For admissible $\lambda<\mu$ the smaller tree is eligible in the larger.
Thus the larger ambient hull lies inside the smaller tree and is eligible there.
Conversely the smaller ambient hull is initial and eligible in the larger tree.
Minimality in each direction proves equality.
\end{proof}

Equivalently iterate adjoining constants, field operations with legal inverses, all real roots of nonzero polynomials over the current set, all prefixes and the chosen function values.
The union at $\omega$ is closed since each rule has finitely many premises.
Each stage lies in every eligible field.
For the same family the empty hull contains the iterated field generated from the rationals.
Its leastness concerns this realization.
It implies neither primeness nor homogeneity, and does not identify definable closure.
For $D$ with its own dependencies the empty hull lies inside $\sur(E)$, missing all witnesses to $D(y)=1$ in the next tree.
The hull and the search for elementary whole trees therefore answer different questions.

\subsection{Simultaneous genetic adjunction in fixed arity}
\label{addendum:simultaneous-adjunction}

In Section~\ref{geneticdefinable} each adjunction introduces one recursive symbol.
Many such adjunctions can use the same earlier family $S$ independently.
Here we ask what happens if the new symbols can call one another.
We keep this extension separate from the generations of Section~\ref{generationsandancestors}.

Fix a positive finite arity $n$ and a set $I$ indexing fresh symbols $F_i$ of arity $n$.
Use the option slots and formal predecessor tuples of \eqref{genetic:finite-arity-adjunction}.
Replace the individual coefficient Ring by
\[
 K_I=\sur\big[E_S^n\cup
       \{F_j(\bar u):j\in I,\ \bar u\in\mathcal P_n\}\big].
\]
Use the same affine and polynomial constructions over $K_I$.
Only earlier operations may serve as outer functions in the affine expressions.
Denominators must be strictly positive and use only earlier operations.
Each $i$ has its own sets $L_i,R_i$ of option terms.
A singleton $I$ recovers individual adjunction.

\begin{revisionprop}[Simultaneous adjunction]
\label{prop:simultaneous-adjunction}
Suppose the presentations form a set of codes with joint evaluation of their earlier operations and parameters.
Use termwise evaluation as in \eqref{genetic:termwise-options}.
Suppose that at each canonical step, given the previously constructed values, the required term evaluations are defined and every Left value is strictly below every Right value for the same component.
Then the canonical cut equations have a unique joint interpretation on $\sur^n$.
If each component also satisfies \eqref{genetic:output-betweenness} and \eqref{genetic:canonical-output-cofinality} on arbitrary coordinate representations, those representations give the same values.
\end{revisionprop}

\begin{proof}
Let $\mu(\bar x)$ be the natural sum of the $n$ birthdays.
In a canonical call from $F_i(\bar x)$ to $F_j(\bar u)$, each coordinate is unchanged or replaced by a simpler option, and at least one is replaced.
Strict monotonicity of natural sum in each coordinate gives $\mu(\bar u)<\mu(\bar x)$, independently of $i$ and $j$.

Fix an ordinal $\alpha$.
The tuples with $\mu(\bar x)<\alpha$ form a set since they belong to $\sur(\alpha)^n$.
Recurse on the ordinals below $\alpha$.
At stage $\xi$ evaluate the terms for every $i\in I$ and every tuple of measure $\xi$.
All internal calls have values at earlier stages.
For each term take assignments only to its used slots.
Replacement and union give sets $U_i(\bar x),V_i(\bar x)$ of Left and Right values.
Set
\[
 F_i(\bar x)=\game{U_i(\bar x)}{V_i(\bar x)}.
\]
The order hypothesis gives a unique simplest separator.
Replacement collects this stage of the joint graph.
Induction gives uniqueness and agreement of the constructions for different bounds $\alpha$ on their common domain.
Taking $\alpha=\mu(\bar x)+1$ at each input thus defines joint Class evaluation by set recursion, using replacement with the indicated evaluation parameters.
Once the functions are defined, betweenness and output cofinality give the last assertion by the same cut argument as in Section~\ref{geneticdefinable}.
\end{proof}

For a set model closed under the simultaneous family, the joint graph gives all the tables $F_i(c_{\bar a})=c_b$ together.
Their negative instances and the remaining literals complete the atomic diagram as in Section~\ref{TGtheories}.
Keeping the tuple fixed matters when two operations share an argument.
The diagram specifies their values without recording which calls were internal to the recursion.

\noindent\textbf{A cyclic pair.}
Take the identity among the earlier operations.
Give $F$ the Left and Right terms $G(v),G(w)$ respectively, and give $G$ the terms $F(v),F(w)$.
Both components are the identity.
Indeed, if both agree with the identity on simpler inputs, both canonical cuts at $x$ are $\game{L_x}{R_x}$.
For any representation $x=\game{A}{B}$ the evaluated cuts are then $\game{A}{B}$ as well.
The cycle in the symbols precludes assigning a strictly smaller stage to the callee on every edge of this presentation, although both values already have polynomial presentations.

\medskip
\noindent\textbf{Scope of the induction.}
An ancestor argument for this construction must distinguish calls within the system from dependencies on earlier operations.
A common height estimate would require proving the bound for all components together at each input measure, including the effects of the external operations and cut formation.
The recursion alone gives no such estimate or witness bound.
Whether every component admits an individual genetic construction remains open here.

Changing arity also requires checking the decrease anew.
For example, a call from a unary symbol at the ordinal $5$ to a binary symbol at $(4,4)$ would increase the measure from $5$ to $8$, even though both arguments are simpler than $5$.
Such a call is outside the rule above.

\subsection{Evaluated options and the sharp primitive bound}
\label{addendum:recursive-bounds}

\begin{revisionprop}\label{prop:direct-options}
Suppose $f(x)$ is the simplest separator of two sets of options.
For every $\gamma$ and $x\in\sur(\epsilon_\gamma)$ suppose each evaluated option $u$ satisfies $\rho(u)<H_\gamma=\varphi_{m+1}(\gamma)$.
Then $VR(f)\le BVR(f)\le m+1$.
If $VR(f)=m+1$, at some such input $\iota(f(x))=H_\gamma$ and the option surds are cofinal from below in $H_\gamma$.
\end{revisionprop}
\begin{proof}
Since $H_\gamma$ is an epsilon number, all the option birthdays are strictly below it.
Their successors have supremum at most $H_\gamma$, so $\iota(f(x))\le H_\gamma$.
Now take $\iota(x)<\alpha=\varphi_{m+2}(\gamma)$.
Retest at $\delta=\iota(x)+_o1<\alpha$.
Then $\iota(x)<\epsilon_\delta$ and
\[
 \iota(f(x))\le\varphi_{m+1}(\delta)<\varphi_{m+1}(\alpha)=\alpha.
\]
Apply the global bridge.
Equality in VR forces failure of the level-$m$ growth test somewhere, hence equality in the weak birthday bound there.
If all the option surds there were at most $d<H_\gamma$, the option birthdays would be below $\omega^{d+_o1}<H_\gamma$, a contradiction.
\end{proof}

In particular the printed upper bound holds when the options really are single-valued functions with common VR bound $m=\mu$.
The number of functions is immaterial.
In the equality case $\gamma<H_\gamma$, since equality of these ordinals would permit the same retest below $\gamma$.
If the functions are enumerated in order type $\tau\le\mu$, put $\kappa=\operatorname{cf}(H_\gamma)\le|\tau|$.
Along a cofinal sequence of $\kappa$ targets choose successively a surd exceeding the current target, $\varphi_k(\gamma)$ and all earlier chosen surds, for $k<\kappa$.
This is possible by cofinality and $\varphi_k(\gamma)<\varphi_k(H_\gamma)=H_\gamma$.
Here $k$ indexes the new sequence.
The Right-only example after Theorem~\ref{mainveblenrktheorem} disproves the converse.
Short separators must still be excluded.

\begin{revisionprop}\label{prop:sharp-gates}
In the primitive VR estimate of Theorem~\ref{mainveblenrktheorem} the bound $M+2$ is attained at $M=\omega$, even with only countably many Left term schemata and no Right terms.
\end{revisionprop}
\begin{proof}
Put
\[
 c_0=\varphi_\omega(0),\qquad c_{n+1}=\varphi_{\omega+1}(c_n),
 \qquad \alpha=\sup_{n<\omega}c_n=\varphi_{\omega+2}(0).
\]
Indeed $c_0$ is below the first fixed point of $\varphi_{\omega+1}$, so the iterates increase strictly to that fixed point by normality.
For $b\le c_{n+1}$ put
\[
 D_n(t)=\mathbf1[-t\ge c_n],\qquad G_{n,b}(t)=bD_n(t).
\]
A nonzero response at $\iota(t)<\epsilon_\gamma$ requires $c_n\le -t\le\iota(t)<\epsilon_\gamma$.
Since $\epsilon_{c_n}=c_n$, we have $c_n<\gamma$ and $b\le c_{n+1}<\varphi_{\omega+1}(\gamma)$.
Thus each gate has VR at most $\omega$.
The constant $c_0$ has VR exactly $\omega$ by Proposition~\ref{prop:vr-constants}.

We must construct the gates without naming the larger amplitudes.
Write $q(z)=z/(1+z^2)$ inside terms.
It has the sign of $z$ and lies strictly between $-1$ and $1$.
Hence $D_0(t)=\game{q(-t-c_0)}{}$.
Given $D_n$, adjoin successively
\[
 G_{n,b}(t)=\game{\{G_{n,a}(t)+D_n(t)-1:a<b\}}{}.
\]
On success these are precisely the ordinals below $b$.
On failure the Left values are negative or absent.
For $z=-t-G_{n,c_{n+1}}(t)$ use
\[
 D_{n+1}(t)=\game{D_n(t)(1+q(z))-1}{}.
\]
The sole option is $-1$ on failure of the previous test and $q(-t-c_{n+1})$ otherwise.
All these terms are slot-free with positive denominators involving only earlier symbols.
The same construction gives $I_n(x)=\game{q(x-(n+1))}{}=\mathbf1[x\ge n+1]$.

For $x=\game{A}{B}$ use the constant Left term $c_0$ and the terms
\[
 I_n(x)G_{n,c_{n+1}}(-f(v)),\qquad n<\omega,\quad v\in A.
\]
The gate takes the affine argument $0x-f(v)$.
We claim the result is
\[
 f(x)=\sup\{c_j+_o1:j<\omega,\ j=0\ \text{or}\ j\le x\}.
\]
First use canonical recursion.
If $x\ge n+1$, some $v\in A$ satisfies $v\ge n$, since otherwise $n$ would be a simpler separator.
By induction $f(v)>c_n$, supplying $c_{n+1}$.
No other nonzero values occur besides the seed and the enabled amplitudes.
The simplest number above these ordinals is the displayed supremum.
With this value function established, the same argument applies to every representation, without recursion on arbitrary options.

The dependencies form a set by the displayed ordinal and natural index bounds.
The only named constants are $c_0$ and finite nonnegative integers.
Keep the signs and arithmetic inside the terms.
Even closing the unary primitives under composition costs no extra rank here.
A nonidentity inner primitive has nonnegative output, on which every negative-input gate vanishes, and the tests are bounded by one.
Arbitrary interleavings with field arithmetic are a different family.
The top schemata have order type $1+_o\omega$.
Since $\omega\in\sur(\epsilon_0)$ but $f(\omega)=\alpha$, the strict growth test fails at $\omega+1$.
The primitive bound now gives $VR(f)=BVR(f)=\omega+2$.
\end{proof}

Keeping just the seed and the first recursive schema gives $c_0+_o1$ below $1$ and $c_1+_o1$ from $1$ onward.
Since $\varphi_{\omega+1}(0)\le c_1<c_1+_o1<\alpha$, its VR is $\omega+1$.
Thus even necessity of infinitely many schemata depends on what is being charged.
Neither estimate supplies preimages or witnesses to general formulas.

\subsection{Lengths of terms and limits of collected products}
\label{addendum:product-prefixes}

Use positive monomials as scales.
Write $x_{>d}$ and $x_{\ge d}$ for the heads before and through scale $d$ in decreasing scale order, and $t_d(x)=x_{\ge d}-x_{>d}$.
The weak ball consists of elements bounded in absolute value by some positive integer multiple of $d$.
The strict ball consists of those smaller in absolute value than $d/n$ for every positive integer $n$.
The heads are the simplest representatives modulo these respective convex additive subgroups.

\begin{revisionprop}\label{prop:residual-length}
Let $H$ be a convex additive subgroup and $p$ the simplest element of $x+H$.
Then
\[
 \iota(x-p)\le\iota(x),\qquad \iota(t_d(x))\le\iota(x).
\]
\end{revisionprop}
\begin{proof}
We give the details of the length argument.
In a convex interval the simplest member is a sign prefix of every member, by the common prefix property.
Say that $a$ has gap $r>0$ if no number born earlier lies at distance less than $r$ from $a$.
Points with gap $r$ form an additive subgroup.
Indeed, if an earlier number lies just below $a+b$, take the simplest point between them, endpoints included.
It is a proper Left prefix of $a+b$.
By the addition cut a Left option obtained by changing one summand reaches at least this point.
That summand then has an earlier neighbor at distance less than $r$.
Negation gives the other side.
The same argument shows that if $a$ has gap $r$, translating an interval of width less than $r$ by $a$ preserves a simplest endpoint.
A competing simpler point would force either an earlier neighbor of $a$ or a simpler point of the original interval.
In particular translation by $p$ preserves prefix comparisons within $H$, since no earlier neighbor of $p$ differs from it by a member of $H$.

Here is the dyadic estimate we need.
For $R=d/2^n$,
\[
 \iota(kR+R/2)\ge\iota(R/2)\quad(k\in\mathbb Z),\qquad
 \iota(t_d(x))<\iota(R/2)\ \Longrightarrow\ t_d(x)\in R\mathbb Z.
\]
For $0<u\le R$ of scale $d$, $R$ is simplest in $[u,2R-u]$.
The same holds for positive $u$ in the strict ball having $d$ as a prefix.
At $n=0$ use simplicity in the Archimedean class and, in the latter case, simplicity on $[u,d]$.
For the induction, if $R$ is simplest there and $2u\le R$, the simplest $s$ of $[u,R-u]$ has $2s=R$.
Indeed if $2s<R$, comparison with the sum cut gives either an earlier Left option of $R$ at least $2s$, or an earlier Right option of $s$ at most $R-s$.
Both contradict minimality.
For $2s>R$ use an earlier Right option of $R$ at most $2s$, or a Left option of $s$ at least $R-s$.

Consequently $R$ has gap $R-u$.
In particular take $u=R/4$.
Taking the trim $u=R/2$ shows that $R$ is a prefix of $R/2$.
The prefix chain from $R$ to $R/2$ lies in $[R/2,R]$.
Indeed a smaller positive intermediate prefix below $R/2$ would contradict simplicity of $R/2$ on the trimmed interval just proved (use that prefix for the trim), and a prefix above $R$ contradicts prefix order.
Translating the chain by $kR$ preserves its strict prefix comparisons.
At least one endpoint of every adjacent grid pair has birthday at least $\iota(R)$.
At scale $d$ this follows from simplestness of $d$ and symmetry.
Starting at the later endpoint (reflect if necessary), the translated chain therefore gives the asserted birthday bound at the midpoint, since the chain has one prefix at every intervening birthday.
Every adjacent pair on the refined grid contains such a midpoint, completing the induction.
A pure term strictly between adjacent grid points has both endpoints as prefixes.
Indeed both distances are of scale $d$ by the real coefficient comparison, so for each endpoint choose $u$ of that scale smaller than the opposite distance and use gap $R-u$.
Apply this at mesh $R/2$.
A term born before $R/2$ must be on this finer grid and cannot be an odd half-step.

Now induct on $\iota(x)$ for all balls at once.
Write $x=p+z$ and by symmetry take $z>0$, the zero case being immediate.
If $\iota(z)>\iota(x)$, let $r$ be the prefix of $z$ born on day $\iota(x)$.
If $r\in H$, then $p+r$ is a proper prefix of $x$ with residual $r$, contradicting induction.
Hence $r>z$ and for its scale $d$ the whole of $H$ lies in the strict ball at $d$ by convexity and closure under integer multiples.

We have $p=p_{\ge d}$.
Otherwise the tail $p-p_{\ge d}$ lies outside $H$ by simplicity of $p$.
Its absolute value is between $z$ and $r$, yet by induction has birthday at most $\iota(p)<\iota(r)$.
This contradicts simplicity of $r$ on $[z,r]$.
Also $t_d(p)\ne0$, since otherwise the translation argument with the weak ball in place of $H$ gives the same contradiction using $p+r$.
By induction $\iota(t_d(p))\le\iota(p)<\iota(r)$.

Choose a dyadic part of $d$ at most $r$.
It exceeds $z$ and therefore has birthday at least $\iota(r)$.
It cannot be $d$ by simplicity of $d$ in its class.
Write it as $R/2$.
Then $t_d(p)=kR$ by the grid estimate.
Since $d$ is a prefix of $r$, hence of $z$, the trimmed interval argument gives $R$ gap $R-z$ and $R/2$ simplest on $[z,R/2]$.
The head $p_{>d}$ also has gap $R-z$ by simplicity modulo the weak ball.
Thus $p=p_{>d}+kR$ has this gap and $p+R/2$ is a proper prefix of $x$.
Its weak-ball residual is $kR+R/2$, born at least as late as $r$, contradicting induction.
Finally apply the residual bound to $x_{\ge d}$ modulo the weak ball and use $\iota(x_{\ge d})\le\iota(x)$.
This also covers absent terms and recovers \cite[Lemma~4.2(2), p.~181]{vdDEhr00}.
\end{proof}

\paragraph{The pair estimate.}
For pure terms we use \cite[Proposition~3.6, pp.~180--181]{vdDEhr00}.
The formal reduction in \texttt{TermLengths.lean} still takes \texttt{CoefficientLift} as a premise.
It passes from the birthday bound on a product of scale representatives to that on pure terms at those scales, the step of \cite[Lemma~3.5, pp.~179--180]{vdDEhr00}.
The residual result uses no such premise.
Given the pair estimate, a fiber of size $k$ has collected birthday at most $(\iota(x)\cdot_s\iota(y))\cdot_s k$ by the finite sum bound.
The support order is at most $\iota(x)\cdot_s\iota(y)$, by the natural product bound on the ordered contributing pairs.
Using $\omega$ for a common bound on $k$ gives the weak estimate in Theorem~\ref{surdiotapav} by \cite[Lemma~4.2(3), p.~181]{vdDEhr00}.

\begin{revisionprop}\label{prop:collected-signs}
For $z=xy$ define $q_d$ by $\iota(z_{>d})+_o q_d=\iota(z_{\ge d})$.
The half-open intervals between these birthdays partition the sign positions of $z$ after empty intervals are discarded.
Moreover $q_d>0$ exactly when the sum of coefficient products at $d$ is nonzero.
\end{revisionprop}
\begin{proof}
The two heads are nested prefixes.
They differ precisely when the collected coefficient is nonzero, by normal-form multiplication.
At a limit of heads the sign word is their union.
Indeed that union is a prefix of the limit head and lies in every earlier truncation coset by convexity.
Thus it agrees at every scale at or above some term of the head, including intermediate zero coefficients.
Simplicity of the head modulo the remaining tail forces equality.
This proves coverage and disjointness.
\end{proof}

For exponents $b<a$ first reduction fails after translation by $c$ exactly when $\delta-a\le c\le\delta-b$ for some ordinal $\delta$, by Theorem~\ref{addredintervalfailure}.
On a strictly decreasing sequence indexed by $\omega$, the least ordinal majorizing a term eventually stabilizes by well-ordering.
After one further step all terms lie strictly below that same ordinal, with no ordinal between any two, endpoints included.
Thus first-minus failure cannot recur indefinitely along such a translated row.
If a retained minus had an earlier candidate sharing the initial word through that minus, the full coefficient sum at that candidate must vanish.
A surviving candidate would delete the sign.
Cancellation of one candidate does not rule out others or settle later coefficient-dependent reductions.

\begin{revisionprop}\label{prop:uniform-product-prefix}
Let $x,y\ne0$, $z=xy$ and $P=\rho(x)\cdot_s\rho(y)=\omega^\delta$.
For the prefix $z_{\upharpoonright\xi}$ consisting of the first $\xi$ collected terms in support order,
\[
 \rho(z)\le P
 \quad\Longleftrightarrow\quad
 \exists N<\omega\ \forall\xi<\nu(z)\quad
 \iota(z_{\upharpoonright\xi})\le P\cdot_o N .
\]
For scales $a,b$ put $A=x_{>a}$ and $B=y_{>b}$.
Then
\[
 (xy)_{>ab}=(Ay+xB-AB)_{>ab}.
\]
\end{revisionprop}
\begin{proof}
The forward inequality says $\iota(z)<P\cdot_o\omega$.
Choose one finite multiple bounding this birthday and hence every prefix birthday.
Conversely at limit support every sign occurs in some proper prefix by Proposition~\ref{prop:collected-signs}.
At successor support the head before the last term has surd at most $P$.
Apply Theorem~\ref{surdiotapav} to the last term and Lemma~\ref{quasiultrametric} to their sum.
A separate finite multiple for each prefix would allow their supremum to reach $P\cdot_o\omega$.
For the identity the omitted product $(x-A)(y-B)$ lies in the weak ball at $ab$, even if the coefficient there cancels.
Thus both sides have the same head.
\end{proof}

\begin{revisioncorollary}\label{cor:product-obstruction}
In a counterexample of least natural sum of input birthdays, some proper input head must retain the full surd of its factor.
\end{revisioncorollary}
\begin{proof}
Otherwise at every active output scale choose one contributing pair $a,b$.
The three products in the identity have smaller input measure and hence surds strictly below $P$ by strict monotonicity in a factor with positive multiplier.
Their signed sum has birthday below $P$, as does its head.
Every proper output prefix occurs this way, so $N=1$ suffices, a contradiction.
\end{proof}

In particular an input with $\iota(x)=\rho(x)$ cannot supply that head.
At any proper split of a minimal failure the residual must retain the full birthday, since otherwise both pieces would be shorter with no greater surd by Proposition~\ref{prop:residual-length}.
For one finite support distributivity and the finite sum bound reduce the question to a pure term times an arbitrary series.
The pure-pair estimate alone does not give this case.

The stronger target $\iota(xy)\le\iota(x)\cdot_s\iota(y)$ would imply the surd bound by applying $S$.
Testing on ordinal inputs forces natural product as a lower bound on any universal function of the two birthdays.
For example $(\omega+1,2)$ has product birthday $\omega\cdot_o2+_o2$, exceeding even the larger ordinary product.
One sufficient approach would assign to each output sign a pair of input sign positions so that between any earlier and later output sign at least one coordinate increases strictly.
This orders a subset of the product compatibly with its coordinate order, so the natural product bounds its order type.
A corresponding assignment only for support positions gives no such sign bound.
The common finite prefix bound follows from Section~\ref{addendum:surd-proof}.
The stronger sign assignment remains a possible route to the full birthday estimate.

\subsection{Compounds on number forms and extensions from the natural grid}
\label{addendum:number-compounds}

\begin{revisionprop}\label{prop:selective-sum}
The ordinary selective compound of two number forms has their sum as its value.
\end{revisionprop}
\begin{proof}
Induct on the natural sum of the construction ranks of the forms.
By induction the single moves give the ordinary addition cut.
Every joint Left move gives $G^L+H^L<G^L+H$, already dominated by a single move.
Every joint Right move gives $G^R+H^R>G^R+H$.
Deleting these redundant constraints leaves the same separators.
This also covers empty sides.
Thus the value is independent of both presentations and the natural birthday-sum bound for addition applies.
\end{proof}

Write $O=\game{}{}$ and $Z=\game{-1}{1}$, two forms of zero.
Ordinal play gives $O:1=1$, whereas $Z:1=\game{-1,0}{1}=1/2$.
For canonical arguments the rule concatenates the sign words.
Indeed the first word supplies all options at its proper prefixes, and induction on the second word supplies exactly the remaining prefixes with the first word fixed.
Thus the canonical birthday is $\iota(G)+_o\iota(H)$, which preserves epsilon heights.
This does not establish a uniform genetic presentation.

For sequential play $O\to2$ gives $2$.
Since $(-1)\to2$ gives $\game{}{2}=0$ and $1\to2$ gives $\game{2}{}=3$, the result of $Z\to2$ is $\game{0}{3}=1$.
For $K=\game{Z}{}$ the result of $K\to2$ is therefore $\game{1}{}=2$.
Starting with the number form $\game{O}{K}$ and then playing $2$ gives $\game{2}{2}$, which fails strict separation.

For comparison, conjunctive play on $(O,1)$ and $(Z,1)$ gives $0$ and $1$, respectively.
Continued conjunctive play gives $1$ and $0$.
Diminished disjunctive and shortened selective play on $(1,-1)$ both give $\game{0}{0}$, as does side play on $(-1,1)$.
These tests concern the displayed presentations.

\begin{revisionprop}\label{prop:natural-grid}
Every $p:\mathbb N^k\to\mathbb N$ has an entire genetic extension by set-indexed adjunction, zero off the natural grid.
\end{revisionprop}
\begin{proof}
Use the nonnegative integers.
At arity zero take the ground constant.
Otherwise, with the unit step $U_0$ of Section~\ref{addendum:witness-complexity}, put
\[
 I_{\bar n}(\bar x)=\prod_{i=1}^k U_0(x_i-n_i)U_0(n_i-x_i).
\]
Use no Right terms and the slot-free Left terms
\[
 (j+1)I_{\bar n}(\bar x)-1,\qquad
 \bar n\in\mathbb N^k,\quad 0\le j<p(\bar n).
\]
Each step takes an affine argument of the required arity.
At a grid point the nonnegative options are precisely the integers from zero up to but excluding its prescribed value.
Every other option is $-1$.
Off the grid all options are negative or absent.
Simplicity gives the claimed values on every presentation.
All outputs lie in every epsilon tree.
Even for primitive recursive $p$ this uses the graph of $p$ to specify the family of terms, leaving the finite simulation question of the remark after Proposition~\ref{basicgenes} separate.
\end{proof}

Write $F$ for this extension on an epsilon tree.
The grid entries $F(\underline{\bar n})=\underline{p(\bar n)}$ already use closed numeral terms.
The atomic diagram goes further.
For every named tuple off the grid it contains $F(c_{\bar a})=c_0$ and excludes every different output.
It describes the table on this tree.
A model of that diagram can contain elements with no old name.

\subsection{Preimage birthdays for the selected scheme}
\label{addendum:preimage-heights}

\begin{revisionprop}[An omitted target]\label{prop:missed-zero}
There is an entire genetic surjection $F$ with $VR(F)=BVR(F)=0$ whose restriction to $\sur(\epsilon_0)$ misses zero.
All the chosen dependencies preserve every epsilon tree.
In $\sur(\epsilon_1)$ the restriction is onto and the least birthday of a preimage of zero is $\epsilon_0$.
\end{revisionprop}
\begin{proof}
Put $E=\epsilon_0$.
We give the permutation $p$ in the remark following Lemma~\ref{inversevr} a second genetic presentation.
This time we must obtain its values without naming $E$ as a coefficient.

Let $P=\chi_{\mathbb N}$, with $0\in\mathbb N$, and $Z=\chi_{\{0\}}$.
Use $D$ and the functions $g_b$ of Proposition~\ref{prop:witness-limit} only through $b=E$.
Thus $G=g_E$ has value $E$ when $D=1$ and zero otherwise.
Put $t=x-G(x)$ and form the term
\[
 F(x)=x+P(x)-G(x)Z(t)-D(x)P(t-1).
\]

If $D(x)=0$, then $x<E$ and both subtractions vanish.
If $D(x)=1$, then $t=x-E$, even when $x<E$.
The first subtraction removes $E$ exactly at $x=E$.
The second removes one exactly at $x=E+n+1$ for $n\in\mathbb N$.
Since $D(E+n)=1$ for every $n\in\mathbb N$, we obtain
\[
 F(n)=n+1,\qquad F(E)=0,\qquad F(E+n+1)=E+n.
\]
Every other surreal is fixed.
Thus $F=p$.

The characteristic functions $P$ and $Z$ use only natural number parameters.
The construction of $D$ uses the unit step and ordinals below $E$.
On $\sur(E)$ we have $D(x)=0$, since $x\le\iota(x)<\iota(x)+1<E$.
Hence every $g_b$ with $b\le E$ vanishes there.
Each later epsilon tree contains all their possible values, zero and the ordinals $b\le E$.
By field closure all intermediate terms preserve every epsilon tree.
This gives $VR(F)=BVR(F)=0$.

Only the natural numbers on the chain of $p$ belong to $\sur(E)$.
Thus $F[\sur(E)]=\sur(E)\setminus\{0\}$.
Every later epsilon tree contains the whole chain, so $F$ maps each such tree onto itself.
The unique preimage of zero is $E$, of birthday $E$.
\end{proof}

For the smaller tree every named input gives the negative literal $F(c_a)\ne c_0$.
The larger tree realizes that atomic diagram on the old names and adds $F(c_E)=c_0$.
Thus the elementary diagrams disagree on $\exists y\,(F(y)=c_0)$.
The field diagram in the selected scheme does not decide this preimage test by itself.

\begin{revisionprop}[Heights with preimages]\label{prop:onto-heights}
For the fixed set of codes and designated surjections of Section~\ref{TGtheories}, assume total joint evaluation on the surreals, the stated validity of the universal clauses, and separation and replacement with these Class parameters.
Then arbitrarily high epsilon trees with the induced interpretations satisfy $T_{\rm ax}(\mathcal G,S)$.
\end{revisionprop}
\begin{proof}
Take all the actual operations, including the dependencies and named constants.
For a finite tuple put $h(\bar x)=\max_i\iota(x_i)$, with empty maximum zero.
For $g\in S$ and any surreal $y$ put
\[
 w_g(y)=\min\{h(\bar x):g(\bar x)=y\}.
\]
To see that this minimum exists, take any one preimage of height $b$.
Search the set of tuples in $\sur(b+1)^{n_g}$.
Its minimum among the solutions is globally minimal since any better tuple would already belong to that set.
The ordinal is uniquely determined.
This argument requires no simultaneous selection of preimages.

For $t>0$ set
\[
 \begin{aligned}
 C(t)=\sup\bigl(&\{\iota(f(\bar x))+1:
          f\text{ an operation},\ h(\bar x)<t\}\\
       {}\cup{}&\{w_g(y)+1:g\in S,\ \iota(y)<t\}\bigr).
 \end{aligned}
\]
All inputs at this step range over sets, so replacement gives an ordinal.
Start at $t_0>0$ above any prescribed bound.
By recursion on the natural numbers let
\[
 t_{j+1}=\max\{t_j+1,\ C(t_j),\ \omega^{t_j}\},
 \qquad \alpha=\sup_{j<\omega}t_j .
\]
The sequence is strictly increasing.
Continuity gives $\omega^\alpha=\sup_j\omega^{t_j}\le \alpha$, and $\alpha\le\omega^\alpha$ gives equality.
Thus $\sur(\alpha)$ is a real closed field by \cite[Proposition~4.7(2), p.~183]{vdDEhr00}, read with \cite[p.~295]{vdDEhr01Erratum}.

Every finite tuple below $\alpha$ lies below some $t_j$.
Its operation values have birthdays below $t_{j+1}$, and each target below $t_j$ has, for each designated $g$, a preimage tuple of height below $t_{j+1}$.
Apply Lemma~\ref{veblenrankmodels}.
\end{proof}

This construction bounds the particular witness problems chosen in $S$.
It does not give a bound in terms of the ranks of the operations alone, or reflection for arbitrary matrices as in Proposition~\ref{prop:witness-criterion}.

\subsection{The unrestricted surd product inequality}
\label{addendum:surd-proof}
For a set $A$ of ordinal positions write $w(A)=S(\operatorname{otp}(A))$.
The following proof establishes Theorem~\ref{surdiotapav} independently of the stronger birthday estimate.
Products of ordinal bounds below are natural products, denoted $\otimes$.
\subsubsection*{Why the limit step works}

A \textbf{day} is an ordinal position in a sign sequence.
If \(A\) is a set of days in an ordinal \(c\), put
\[
 m(A)=\operatorname{otp}(A,{<}),\qquad w(A)=S(m(A)).
\]
The order in this definition is inherited.
A subset has no larger weight.
A finite union has weight at most the maximum of the weights, even for interleaved sets.
In fact the order type of a union of two sets is bounded by the natural sum of their order types, by the merge inequality for the scans of the sign and scale development.
Also \(w(A)<P\) implies \(m(A)<P\) for any positive power \(P\) of \(\omega\).
An infinite union can increase weight.
Even \(\omega\) successive singleton sets do so.

\subsubsection*{A comparison for ordered families}

\texttt{packing} concerns three families \(X_e,Y_f,Z_d\) of days in ordinals \(a,b,c\), respectively, indexed by positive scales (canonical monomials).
Within each family, every day at a larger scale precedes every day at a smaller scale.
Empty groups are allowed.
For a chosen set of output scales \(D\), assume that for each \(d\in D\) there exist \(e,f\) with
\[
 d=ef,\qquad w(Z_d)\le w(X_e)\otimes w(Y_f).
\]
Then
\[
 w\left(\bigcup_{d\in D} Z_d\right)\le S(a)\otimes S(b).
\]
This statement requires no bijection between output groups and input pairs.

\textbf{Proof.}
Induct on the two ordinals, with an induction hypothesis for decreasing either coordinate.
If \(a=l+_o r\) with \(l,r<a\), restrict \(X_e\) to the first or second interval, translating the second to \(r\).
For each comparison at least one restriction retains the full weight of \(X_e\), by the finite union inequality.
The two sets of output groups thus covered satisfy the respective induction hypotheses.
Merge the two resulting unions and use monotonicity.
The same argument applies to \(b\).
This is \texttt{bisectBill}.
A zero input permits no nonempty output group.

It remains to treat positive powers \(a,b\) of \(\omega\).
Put \(P=a\otimes b\).
Fix a nonempty group at \(d=ef\), and choose any day \(r\in X_e\) and \(s\in Y_f\).
A comparison for an earlier group at \(d'=e'f'>d\) must have \(e'>e\) or \(f'>f\).
In the first case its entire first input group lies below \(r\).
In the second case its entire second input group lies below \(s\).
Induction and finite union give for all the strictly earlier groups together the weight bound
\[
 \max\{S(r)\otimes b,\ a\otimes S(s)\}<P.
\]
Their \textbf{order type} is therefore less than \(P\).

If the union has order type at most \(P\), we are done.
Otherwise it has a day of index \(P\), counting from zero.
Its group must be the last nonempty group, since a later one would have at least \(P\) days preceding it in strictly earlier groups.
This last group has weight at most \(P\) by its comparison.
Merge it with the earlier groups.
This proves \texttt{principalBill} and closes the induction, even at limit support.

\subsubsection*{Establishing the local comparisons}

Write \(u\preceq v\) for sign prefix, including equality.
A lower prefix of a positive scale \(d\) is a \(t\preceq d\) with \(t<d\) in the field order.
Put
\[
 W(d)=w(\{\iota(t):t\preceq d,\ t<d\}).
\]
Zero is included, so \(W(d)>0\).
Each nonzero lower prefix is infinitesimal relative to \(d\) by simplicity of the scale in its Archimedean class.

\subsubsection*{Prefix intervals and dyadic coefficients}

Steps and Routes give two comparisons.

\begin{itemize}
\item If \(u\preceq v\) and \(v-u\) has scale \(d\), the interval of days \([\iota(u),\iota(v))\) has weight at least \(W(d)\).
Reflect signs to assume \(u<v\).
Each lower prefix \(t\) of \(d\) is a prefix of \(v-u\).
Indeed simplicity on \([t,d]\) extends to \([t,v-u]\), since any extra points beyond \(d\) have its scale.
Translation inside the prefix interval puts \(u+t\) between \(u\) and \(v\) in prefix order and strictly below \(v\) in value.
The order of lower prefixes by value agrees with their birthday order.
This gives the embedding in \texttt{slotCost}.
\item A single step along a constant sign from \(u=kR\) to \(v=u\pm R\), where \(R=d/2^n\) and \(k\) is an integer, has weight at most \(W(d)\).
To see the issue, reflect to the increasing case and take an intermediate prefix \(y\), including \(u\) and excluding \(v\).
Put \(t=y-u\).
We need \(t\) to be a lower prefix of \(d\).
For \(t>0\), let \(w\) be simplest in \([t,d]\).
If \(w=d\), the sign and scale development's \texttt{trimmed} or \texttt{part\_interval} makes \(R\) simplest in \([t,2R-t]\), according as \(t\) has scale \(d\) or is smaller.
Having no earlier point within a fixed closed radius is preserved under negation and addition.
Indeed an earlier point near a sum would, by the Conway cut for the sum, give an earlier point near one summand (\texttt{Safe.add}).
Applying this at radius \(R-t\) to \((k+1)R\) contradicts \(y\prec v\).
Thus \(w<d\), so \(w\) is infinitesimal relative to \(d\).
The gap at \(kR\) permits translation of the minimum on \([t,w]\).
Consequently \(u+w\preceq y\) and \(y\le u+w<v\).
Simplicity of \(y\) on \([y,v]\) forces \(w=t\).
This embeds the step in the lower prefixes (\texttt{slotBack}, \texttt{stepBound}).
Following the integer and midpoint paths of the sign and scale development and taking finite unions bounds the days from \(d\) to any positive dyadic multiple of \(d\) by \(W(d)\) (\texttt{gridPositive}).

\end{itemize}
\subsubsection*{Products and ancestors of scales}

ScaleWeights uses two facts about limits.
Infinitely many successive intervals of weight at least \(W(d)\) have combined order type at least \(W(d)\cdot_o\omega\), so their union has strictly greater weight (\texttt{growsWeight}).
In the other direction, if the days preceding each selected day have weight strictly below a positive power \(Q\) of \(\omega\), there can be no selected day of index \(Q\).
The whole order type is at most \(Q\) (\texttt{cofinalBound}).

\begin{itemize}
\item If \(d\prec e\) and \(d<e\), all the finite multiples \(nd\) are lower prefixes of \(e\).
From \(0\) to \(d\) take the lower prefixes of \(d\), and between consecutive positive multiples take the constant-sign steps.
Each contributes weight at least \(W(d)\).
Hence \(W(d)<W(e)\) (\texttt{wStrict}).
The lower prefixes of \(e\) before any particular positive multiple have weight at most \(W(d)\), by the finite dyadic path bound and the lower prefixes of \(d\) (\texttt{lowBound}).
\item For \(D=ef\), one has \(W(D)\le W(e)\otimes W(f)\) (\texttt{wProduct}).
Induct on the natural sum of the two scale birthdays.
A nonzero lower prefix \(t\) of \(D\) has scale \(d\preceq t\) with \(d<D\).
Since \(d\preceq D\), the convolution development's \texttt{lower\_cut} supplies, up to symmetry, a simpler scale \(g<e\) with \(d\le gf\).
Take the simplest scale \(j\) in \([g,e]\), so \(j\prec e\), \(j<e\), and \(d\le jf\le D\).
Simplicity on \([d,D]\) gives \(d\preceq jf\).
Thus
  \[
   W(d)\le W(jf)\le W(j)\otimes W(f)<W(e)\otimes W(f).
  \]
  The middle inequality is induction.
  A positive finite multiple of \(d\) exceeds \(t\) and is still a lower prefix of \(D\).
  Apply \texttt{lowBound} to cover all earlier lower prefixes, then \texttt{cofinalBound}.
  The prefix zero has no predecessors.
\item Call \(d\) an upper ancestor of \(e\) if \(d\preceq e\) and \(e\le d\), allowing equality.
Every upper ancestor \(d\) of \(ef\) is \(mn\) for upper ancestors \(m,n\) of \(e,f\) (\texttt{factorUp}).
For strict inequality, the upper cut gives a simpler \(g>e\) with \(gf\le d\), up to symmetry.
The simplest scale \(j\) in \([e,g]\) is an upper ancestor of \(e\) of smaller birthday.
Since \(ef\le jf\le d\), the same \(d\) is an upper ancestor of \(jf\).
Induct and compose prefixes.

\end{itemize}
\subsubsection*{Counting actual positions after reduction}

Fix a surreal \(x\).
At an active scale \(e\) put \(H=x_{>e}\), \(K=x_{\ge e}\).
For a day \(i\) in \([\iota(H),\iota(K))\) let \(y\) be the prefix of \(x\) of length \(i\).
The full family contains the entire term interval.
The body family contains its days whose displacement is bounded by a finite multiple of the term scale.
The high family groups the remaining days by displacement scale.
For each day, compare \(\lvert y-H\rvert\) with the finite multiples of \(e\).

If no finite multiple suffices, the displacement belongs to a larger scale \(d\). The lemma \texttt{daySplit} in \texttt{SignDays.lean} proves that the two cases cover every day.
The first two families are ordered by decreasing \(e\).
In the high group at \(d\), truncating through \(d\) recovers \(H=x_{\ge d}\) (\texttt{At.cut}).
Consequently a given \(d\) can occur this way in only one term.
Within a term, \texttt{At.ancestor} orders distinct larger displacement scales by prefix, and each is an upper ancestor of \(e\).
Together these comparisons order the high groups by decreasing \(d\) (\texttt{highSorted}).
Within any one body or high group the map \(i\mapsto\iota(\lvert y-H\rvert)\) is strictly increasing by prefix reflection (\texttt{disp\_lt}).
The displacement magnitude is a prefix of \(\lvert K-H\rvert\).

We first give upper bounds for both kinds of groups (\texttt{Out.lean}).
For a dyadic coefficient at \(e\), the body has weight at most \(W(e)\).
Before the birthday of \(e\), displacement magnitudes are lower prefixes of \(e\).
Thereafter their days lie on the path to the dyadic multiple \(\lvert K-H\rvert\).
For a nondyadic coefficient, later dyadic bracketing prefixes give the same bound on the part preceding each selected day.
Thus the body has weight at most any power \(Q>W(e)\) of \(\omega\).
Likewise the high group at \(d\) has weight at most any such \(Q>W(d)\).
For each of its days, the displacement is of scale \(d\), so some \(d/2^n\) is at most that displacement.
The halves are prefixes of the much smaller final term magnitude.
Prefix order therefore bounds the earlier displacement birthdays by the path from \(d\) to \(d/2^n\).
Apply \texttt{cofinalBound}.
Here \(n\) may vary with the day.

We next bound the weights of full intervals and the contributions of upper ancestors from below (\texttt{In.lean} and \texttt{upperPays} in \texttt{SurdProduct.lean}).

\begin{itemize}
\item A full active interval has weight at least \(W(e)\) by \texttt{slotCost}.
For a nondyadic coefficient, successive distinct dyadic bracketing prefixes yield infinitely many successive subintervals with differences of scale \(e\).
This gives strict inequality (\texttt{nonDyadicPays}).
\item If \(d>e\) is an upper ancestor of an active \(e\), either the full interval at \(d\) or the high group at \(d\) has weight strictly above \(W(d)\).
For a nondyadic coefficient at \(d\) use the preceding point.
Otherwise choose the largest active \(g<d\), which exists by reverse well-ordering.
Then \(d\preceq g\) and \(x_{>g}=x_{\ge d}\).
At this dyadic boundary, including coefficient zero, the sign and scale development's \texttt{gap\_grid} makes all sufficiently late signed translates of \(d/2^j\) by \(x_{>g}\) prefixes toward \(x_{\ge g}\), with sign chosen toward the term.
Their intervening days stay at scale \(d\) by \texttt{At.ancestor}.
Consecutive differences have scale \(d\), giving strict inequality by repetition (\texttt{upperDays}).
This distinction handles the loss of signs at a nondyadic boundary.

\end{itemize}
\subsubsection*{Applying the comparison to the product}

By the convolution development's finite convolution, the coefficient at \(d\) in \(xy\) is the sum of the products of coefficients over the finite fiber \(ef=d\).
Only surviving scales need a comparison.

\begin{itemize}
\item For a dyadic output coefficient at an active \(d\), choose any contributing \(e,f\).
The body has weight at most \(W(d)\le W(e)\otimes W(f)\), bounded in turn by the natural product of the full input weights.
For a nondyadic output coefficient, some contributing pair has a nondyadic factor, since a finite sum of products of dyadics is dyadic.
Choose that pair.
Its full input weights give a product \textbf{strictly} above \(W(d)\), as needed for \texttt{bodyBound}.
This proves \texttt{bodyPaid}.
Apply \texttt{packing} once.
\item For a nonempty high group at \(d\), take a contributing pair \(e,f\) for the underlying active output term of scale \(ef<d\).
By \texttt{factorUp} write \(d=mn\) with \(m,n\) upper ancestors of \(e,f\).
At least one is proper.
Use the full group for an unchanged factor and the preceding strict input estimate for each proper ancestor.
The product of the selected weights strictly exceeds \(W(m)\otimes W(n)\ge W(d)\), as required by \texttt{highBound}.
This proves \texttt{highPaid}.
The two possible input families in each coordinate give four applications of \texttt{packing}, followed by finite union (\texttt{highTotal}).

\end{itemize}
The body and high groups cover all product days.
Their union has weight at most \(P\), proving \texttt{surd\_product}.
If \(P=0\) the product birthday is zero.
Otherwise it is strictly below \(P\cdot_o\omega\), so some single \(P\cdot_o N\) bounds it.
Truncations have no greater birthday.
the preceding prefix development's \texttt{prefix\_bound} identifies precisely the proper collected prefixes, proving \texttt{uniform\_prefixes}.

Two consequences complete Theorem~\ref{surdiotapav}.
Applying \texttt{term\_rho} to the product bounds the surd of each collected term, including zero when the coefficients cancel (\texttt{collected\_surd}).
The product estimate, the zero criterion and the strong sum inequality from \texttt{rho\_add} give the three properties of a pseudo-absolute value.
The Lean theorem \texttt{pseudo\_absolute\_value} uses natural multiplication and natural addition in the codomain.

The finite union argument discards finite coefficients and lower terms of order types.
This is exactly where it stops short of the stronger birthday target.
It supplies an arithmetic estimate for growth questions.
The field closure used at epsilon heights retains its independent proof.
Reflection of witnesses in genetic expansions remains a separate question.

\subsection{Witnesses for cuts on birthday trees}
\label{sec:cut-witnesses}

For $g(x)=x^2$ on $(-2,2)$ the sublevel set at $1$ contains $0$, while $-3/2$ lies in its complement.
Thus even on an epsilon tree the sublevel set and its complement, in that order, need not form a separated pair.
The local split on p.~\pageref{nota:local-cuts} asks, at each threshold $t$, whether the trace has a member strictly above $t$.
The answer depends on which witnesses are available.

\medskip
\noindent\textbf{A fixed lower Class.}
Let $D$ be an initial segment of the linear order of $\sur$.
For each $\gamma$ put
\[
 d_\gamma=(D\cap A_\gamma)\mid(A_\gamma\setminus D).
\]
This exhaustive cut gives a number of birthday $\vartheta_\gamma$ by the argument following Proposition~\ref{prop:birthday-refinement}.
For $\gamma<\delta$ every earlier option retains its side, so $d_\delta$ realizes the earlier timely cut.
Hence $d_\gamma\sqsubset d_\delta$ by Proposition~\ref{prop:timely-cone}.
In particular we may take $D=\{t:\exists x\in X\ (t<x)\}$.
Testing this predicate in the full order before restricting to $A_\gamma$ allows witnesses of arbitrary birthday.

For the level set $X=\{n:n<\omega\}$ in Proposition~\ref{restored:sup-property-conjecture}, every witness already lies in every epsilon tree.
Thus the local split coincides with the restriction of the fixed lower class $D=\{t:\exists n<\omega\ (t<n)\}$.
Its codes form a strict simplicity chain.
Given $l\in D$ and $r\notin D$, both eventually belong to the tree and then $l<S_\gamma(X)<r$.
The chain approaches the same analytic gap $\infty$ as $\omega^{x^2}$ at zero.
Thus even exact agreement on every earlier tree can coexist with failure of the sup property.

\medskip
\noindent\textbf{A level set with a late witness.}
Take $\vartheta=\epsilon_0$, $\upsilon=\epsilon_1$ and put
\[
 c=\{t\in O_\vartheta:t\le0\}\mid\{t\in O_\vartheta:t>0\}.
\]
Again $\iota(c)=\vartheta$, so $0<c<1$ and $c\in O_\upsilon\setminus O_\vartheta$.
Use the genetic presentation with one Left term independent of the option variables and no Right terms,
\[
 g_c(x)=\{-[x(x-c)]^2\}\mid\emptyset .
\]
At $0$ and $c$ the Left option is zero, giving $1$.
Elsewhere it is negative, giving $0$ by simplicity.
Thus both $VR(g_c)$ and $BVR(g_c)$ are zero.
The level class $X=\{x:-1<x<1,\ g_c(x)\ge1\}$ is $\{0,c\}$.
With $\alpha=0$ in the definition of the local cuts its first two traces are $\{0\}$ and $\{0,c\}$.
The threshold $0$ moves from Right to Left, so $S_0(X)<0<S_1(X)$ and the proper prefix condition of Theorem~\ref{restored:local-sup-coherence} fails.
The interval $(0,1)$ also isolates $c$ in the larger trace and contains no member of the smaller one.

Here we restrict the interpreted function $g_c$ to the smaller tree.
The coefficient $c$ of its presentation lies outside that tree.
The example concerns bounds on the output function alone.
Additional hypotheses controlling the coefficients and ancestors require a separate analysis.

\begin{cutthm}
Let $X$ be a fixed Class given by a formula with set parameters.
For every $\gamma$ there is $\delta>\gamma$ such that for all $\eta\ge\delta$,
\[
 L_\eta(X)\cap A_\gamma
   =\{t\in A_\gamma:\exists x\in X\ (t<x)\}.
\]
\end{cutthm}
\begin{proof}
For each $t$ on the right let $\beta_t$ be the least birthday of such a witness.
To obtain the minimum one may first bound birthdays by that of any witness.
Replacement on this subset of $A_\gamma$ collects the ordinals $\beta_t+1$ into a set.
Choose $\delta>\gamma$ with $\vartheta_\delta$ at least their supremum, taking the empty supremum to be zero.
At every stage $\eta\ge\delta$ each positive test then has a witness in $A_\eta$.
The reverse inclusion follows from $X_\eta\subseteq X$.
\end{proof}
Thus comparison with every member of a fixed earlier tree stabilizes uniformly.
The stage providing the witnesses can be later than the tree being tested.
To reflect witnesses into that tree itself one needs the corresponding strict birthday bounds there.
For arbitrary first-order formulas in coherent set structures this is the issue addressed in Proposition~\ref{prop:witness-criterion}.

\subsection{Invariant trees for the log-atomic maps}
\label{addendum:log-atomic-heights}

Write $K_\vartheta=\sur(\vartheta)$ and $\zeta_\gamma=\varphi_2(\gamma)$.
Fix a set $\mathcal G$ of codes for jointly evaluated operations of finite arity.
Write $g$ for an interpreted operation and $n_g$ for its arity.
We seek a family of heights $\vartheta$ such that
\[
       g[K_\vartheta^{n_g}]\subseteq K_\vartheta \qquad(g\in\mathcal G).
\]
At each such height the inclusion holds for every tuple of branches of birthday below $\vartheta$.
Include the named constants as operations of arity zero.

\medskip
\noindent\textbf{One height for every finite term.}
Fix $\vartheta$ in the family and a tuple $\bar x$ in the tree.
Variables and constants have values in $K_\vartheta$.
If the subterms $t_1,\ldots,t_{n_g}$ have values there, then
\[
       g\bigl(t_1(\bar x),\ldots,t_{n_g}(\bar x)\bigr)\in K_\vartheta.
\]
Thus every finite term stays in the same tree, regardless of its depth.
For partial operations this argument applies at legal inputs.

For unary generators with a common $BVR$ bound $m$, every $\vartheta=\varphi_{m+1}(\gamma)$ works.
In particular every finite composition has $BVR$ at most $m$.
Given instead a common $VR$ bound $M$, apply $BVR(g)\le VR(g)+1$ once to the generators.
The heights $\varphi_{M+2}(\gamma)$ then suffice for all finite compositions.
For other arities verify the displayed inclusion on the appropriate Cartesian powers.

For $\kappa$ and $\lambda$ the direct preservation estimates give $\vartheta=\zeta_\gamma$ for every $\gamma$.
Theorem~\ref{restored:log-atomic-closure} therefore applies throughout this family without a minimality argument.
We now determine the full range of invariant heights and the classes represented there.

\begin{revisionprop}[Invariant heights and traces]\label{prop:atomic-heights}
Let $f$ be either $\kappa$ or $\lambda$.
For every $\vartheta>0$,
\[
 \begin{aligned}
 f[K_\vartheta]\subseteq K_\vartheta
 &\quad\Longleftrightarrow\quad
       (\forall \alpha<\vartheta)\ \epsilon_\alpha<\vartheta\\
 &\quad\Longleftrightarrow\quad
       \vartheta=\zeta_\gamma\ \text{or}\ \vartheta=\zeta_\gamma+1
       \ \text{for some }\gamma .
 \end{aligned}
\]
In particular, the least height is $\zeta_0$, also for the pair.
With the field operations, $\exp$ and positive $\log$ included, the invariant heights are exactly the $\zeta_\gamma$.

Let $C_a^f$ denote the exp-log class of $\kappa(a)$ or the level of $\lambda(a)$, respectively.
At every invariant height $\vartheta$,
\[
 C_a^f\cap K_\vartheta\ne\varnothing
 \quad\Longleftrightarrow\quad f(a)\in K_\vartheta
 \quad\Longleftrightarrow\quad a\in K_\vartheta .
\]
Even at a height $\zeta_\gamma$ a class with nonempty trace can have members outside the tree.
\end{revisionprop}

\begin{proof}
The upper bound for arbitrary inputs follows from Propositions~\ref{kappavr1} and~\ref{lambdavr1}.
If $\epsilon_\alpha<\vartheta$ for every $\alpha<\vartheta$, then $\iota(f(x))\le\epsilon_{\iota(x)}<\vartheta$ for $x\in K_\vartheta$.

\medskip
\noindent\emph{Ordinal inputs.}
For the converse we use only ordinals.
The canonical cuts of both maps have empty Right side at ordinal inputs, so their values there are ordinals.
Indeed the ordinal of the birthday of the value is at least that value, hence also a separator of the same birthday.
Simplicity forces equality.
Write $s(\alpha)=f(\alpha)$ on ordinals.
Both restrictions are strictly increasing, $s(0)=\omega$, and
\[
                  \exp(s(\alpha))\le s(\alpha+1).
\]
For $\kappa$ this follows from exp-log separation \cite[Remark~5.22, p.~29]{BM00}.
For $\lambda$ it is equality by \cite[Proposition~2.5, p.~8 of v3]{AvDvH02}.

For an ordinal $r>0$, Gonshor gives
\[
 \exp(\omega^r)=\omega^{\omega^{g(r)}},\qquad
 g(r)\ge r,\qquad g(r)=r+1\ \text{if }\omega^r=r
\]
\cite[Theorems~10.11 and~10.14, pp.~169--170, 176]{Gonshor}, also \cite[p.~4 of v3]{AvDvH02}.
Thus $\omega^{g(r)}>r$ even at an epsilon number.
The powers on ordinal inputs are ordinal powers.
If $\omega^r\le s(\alpha)$, then
\[
 \omega^{r+1}\le s(\alpha+1),\qquad
 \omega^{\omega^r}\le s(\alpha+1).                         \tag{*}
\]
In particular $\omega^\alpha\le s(\alpha)$ by induction.
The cases $0,1$ use $s(0)=\omega$, the successor step uses the first inequality in $(*)$, and at limits use continuity of $\alpha\mapsto\omega^\alpha$ and monotonicity of $s$.

\medskip
\noindent\emph{Limit inputs.}
For any nonzero limit $\delta$, let $r$ be the least ordinal such that $s(\beta)<\omega^r$ for every $\beta<\delta$.
We have $1<r\le s(\delta)$ since $s(0)=\omega$ and $s(\delta)\le\omega^{s(\delta)}$.
For $0<a<r$ choose $\beta<\delta$ with $\omega^a\le s(\beta)$.
As $\beta+1<\delta$, both bounds in $(*)$ are strictly below $\omega^r$.
Thus $a+1<r$ and $\omega^a<r$.
It follows that $r$ is a limit and $\omega^r=r$.
In particular, for some $j$,
\[
             s(\beta)<\epsilon_j\le s(\delta)
             \qquad(\beta<\delta).
\]
Here $r=\epsilon_j$ is the least strict upper bound of the earlier values, since any such bound $u$ has $u\le\omega^u$.

Put $q(\alpha)=\omega^{\omega^\alpha}$.
This is strictly increasing and every value is a nonzero limit.
We claim
\[
                     \epsilon_\alpha\le s(q(\alpha)).
\]
Take $\delta=q(\alpha)$ above.
By induction, for every $\xi<\alpha$, $\epsilon_\xi\le s(q(\xi))<\epsilon_j$.
Hence $\alpha\le j$, which proves the claim, including the empty induction at zero.

If $f$ preserves $K_\vartheta$ and $\alpha<\vartheta$, then $\omega^\alpha\le s(\alpha)<\vartheta$.
Applying this twice gives $q(\alpha)<\vartheta$, so $\epsilon_\alpha\le s(q(\alpha))<\vartheta$.
This proves necessity at arbitrary heights.

\medskip
\noindent\emph{The cutoffs.}
For $\vartheta$ a nonzero limit the condition is equivalent by normality to $\epsilon_\vartheta=\vartheta$.
For $\vartheta=\delta+1$ it is equivalent to $\epsilon_\delta=\delta$.
The fixed points of the epsilon function are exactly the $\zeta_\gamma$.
In fact both maps fix each such ordinal, since
\[
 \zeta_\gamma=\omega^{\zeta_\gamma}\le s(\zeta_\gamma)
       =\iota(f(\zeta_\gamma))\le\epsilon_{\zeta_\gamma}=\zeta_\gamma.
\]
Although $K_{\zeta_\gamma+1}$ is preserved by both maps, it contains $\zeta_\gamma$ and $1$ and omits their sum.
At $\vartheta=\zeta_\gamma$ the required field and exp-log closure follows from \cite[Corollaries~4.9 and~5.5, pp.~184, 187]{vdDEhr00} with \cite[p.~295]{vdDEhr01Erratum}.

\medskip
\noindent\emph{Traces.}
The simplest member of $C_a^f$ is $f(a)$ by \cite[Proposition~5.16 and Remark~5.22, pp.~28--29]{BM00}.
It is an initial segment of every member.
Thus the first equivalence holds at every height.
Both maps preserve proper sign prefixes by \cite[Remarks~5.14 and~5.22, pp.~28--29]{BM00}, so $\iota(a)\le\iota(f(a))$ by induction along the prefixes.
The other direction uses preservation of $K_\vartheta$.
In particular
\[
 f[K_\vartheta]=f[\sur]\cap K_\vartheta,\qquad
 \bigcup_{a\in K_\vartheta} C_a^f
   =\{y:\exists a\ (y\in C_a^f\ \land\ C_a^f\cap K_\vartheta\ne\varnothing)\}.
\]
The second equality is a predicate description of all members of the classes witnessed in the tree.

For $\vartheta=\zeta_\gamma$ consider $y=\omega+\omega^{-\vartheta}$.
We have $\omega<y<\omega+1$, so $y$ belongs to the level and the exp-log class of $\omega$.
Yet if $y$ belonged to $K_\vartheta$, subtraction would put $\omega^{-\vartheta}$ there, contrary to $\iota(\omega^{-\vartheta})\ge\iota(-\vartheta)=\vartheta$ \cite[Lemma~4.1, p.~181]{vdDEhr00}.
\end{proof}

\medskip
\noindent\textbf{Ranks and supports.}
In particular $VR(f,\gamma)$ is zero if $\epsilon_\gamma=\gamma$ and one otherwise.
Indeed $K_{\epsilon_\gamma}$ is preserved exactly when $\epsilon_{\epsilon_\gamma}=\epsilon_\gamma$, which by strict increase is equivalent to $\epsilon_\gamma=\gamma$.
The bound one follows from Theorem~\ref{restored:log-atomic-closure} since $\epsilon_\gamma\le\varphi_2(\gamma)$.
The partial $BVR$ has the same values, since all tests of index at least one pass.

At $\vartheta=\zeta_\gamma$ every finite term in this family evaluated in $K_\vartheta$ has a value $z$ with $\iota(z)<\vartheta$.
Write its Conway name as $\sum_{\xi<\nu}\omega^{a_\xi}r_\xi$ in decreasing order of exponent.
Then $\nu\le\iota(z)<\vartheta$, and a single $\mu<\vartheta$ bounds all the $\iota(a_\xi)$ for this $z$ \cite[Lemmas~4.1--4.2 and Proposition~4.7, pp.~181, 183]{vdDEhr00}.
For instance take the successor of the natural sum of two copies of $\iota(z)$.
Each term is the difference of two truncations of $z$, so its birthday is at most that natural sum.
Its leading exponent has no greater birthday by Revision~118.
This gives a bound for each support without assuming regularity of $\vartheta$.

\medskip
\noindent\textbf{A refinement for the least height.}
If one also wants the least positive invariant height, assume replacement for the joint evaluation and put
\[
 F_{\mathcal G}(t)=
 \sup\bigl(\{t\}\cup
   \{\iota(g(\bar x))+1:g\in\mathcal G,\ \bar x\in K_t^{n_g}\}\bigr).
\]
For partial operations take legal inputs only.
Starting with $t_0=1$, put $t_{n+1}=F_{\mathcal G}(t_n)$ and $\vartheta=\sup_{n<\omega}t_n$.
Then $\vartheta$ is the least positive height closed under $\mathcal G$.
Indeed the stages are increasing in the weak sense.
Every finite tuple in $K_\vartheta$ belongs to one stage, and its image belongs to the next.
Conversely every invariant height above or equal to $t_0$ bounds every stage by induction.
The same proof works with any prescribed positive starting height.

For a specified class $C_a^f$, let $d=\iota(f(a))$.
The first tree meeting $C_a^f$ has height $d+1$.
If we require closure under both maps as well, the first height is $d+1$ when $\epsilon_d=d$, and otherwise is the least $\zeta_\gamma>d$.
With the field operations, $\exp$ and positive $\log$ also included it is always the least $\zeta_\gamma>d$, namely
\[
 \sup_{n<\omega} E^{\,n}(d+1),\qquad E(\alpha)=\epsilon_\alpha ,
\]
where $E^{\,n}$ denotes iteration.
This follows from normality and Proposition~\ref{prop:atomic-heights}.
For the class of $\omega$ the first witness height is $\omega+1$, whereas the first tree closed under the indicated family has height $\zeta_0$.

\medskip
\noindent\textbf{The graph language.}
Use $T_{\log,\exp}$ here for the theory of the real exponential field with logarithm defined as the inverse on positive elements, extended by zero elsewhere.
This is a definitional expansion.
The epsilon trees with induced interpretations are elementary extensions in this language by \cite[Corollary~5.5, p.~187]{vdDEhr00} and \cite[p.~295]{vdDEhr01Erratum}.
Compare set-sized trees with the same interpretations on common inputs.

Add two binary predicates $R_f$, for $f=\kappa,\lambda$, interpreted by restricting the respective ambient graphs to $K_\vartheta^2$.
In the \hyperref[par:genetic-diagrams]{atomic diagram} of the relational expansion we have, for $a,b\in K_\vartheta$,
\[
 R_f(c_a,c_b)\in\operatorname{Diag}_{\rm at}(K_\vartheta)
 \quad\Longleftrightarrow\quad f(a)=b .
\]
Otherwise $\neg R_f(c_a,c_b)$ occurs.
If $f(a)$ lies outside $K_\vartheta$, every named pair in this row is negative.
A larger induced tree keeps all these literals and can add the missing output.
The smaller elementary diagram in this case contains $\neg\exists y\,R_f(c_a,y)$.
Once the graph is total we may instead name the operation and record $f(c_a)=c_b$.
Functionality and strict increase are universal.
For each graph the sentence
\[
                      \forall x\,\exists y\,R_f(x,y)
\]
says exactly that $f[K_\vartheta]\subseteq K_\vartheta$.
Among the epsilon trees these two sentences hold together precisely at the $\zeta_\gamma$.
There the functions can be recovered by unique existence.
For example the expanded structure satisfies
\[
 \forall x\,\exists y\,\exists z\,
 \bigl(R_\lambda(x,y)\land R_\lambda(x+1,z)\land z=\exp(y)\bigr).
\]
The common value at zero exceeds every standard natural.
In the graph language this gives, for every $n\in\N$, the sentence
\[
 \exists y\,\bigl(R_\kappa(0,y)\land R_\lambda(0,y)\land n<y\bigr).
\]
Functionality forces the same $y$ for every $n$.
Thus the real exponential field itself cannot be expanded to satisfy these requirements.

To ask for the true $\forall\exists$ theory, fix an expanded set structure $B$ at one of these heights.
For a smaller such tree $A$ and a quantifier-free matrix $\theta$, the required test for $\forall\bar x\,\exists\bar y\,\theta$ true in $B$ is
\[
 \forall\bar a\in A^{|\bar x|}\ \exists\bar b\in A^{|\bar y|}
                  \quad B\models\theta(\bar a,\bar b).
\]
Indeed the induced relations and term closure give agreement on the matrix.
The two totality sentences test individual graph fibers.
A simultaneous system can impose other conditions on the same witness.
Whether all these sentences transfer between the indicated expanded trees remains a separate question.
Compare Propositions~\ref{prop:witness-criterion} and~\ref{prop:missed-zero}.

\clearpage
\section*{Appendix: Corrigendum et erratum}
\addcontentsline{toc}{section}{Appendix: Corrigendum et erratum}
This record identifies changes from the dissertation version of this work.
Each entry preserves the relevant original language, states the reason for the change, and records whether any mathematical conclusion is affected.

We first comment on witnesses in the corrections before describing each correction.

\begin{center}
  {\large\bfseries Witnesses in the corrections\par}
\end{center}

Let $A=\sur(\alpha)\subseteq B=\sur(\beta)$ and $R\subseteq B^n\times B$.
Write $\pi$ for projection onto the first $n$ coordinates.
Does restricting to the tree commute with projection?
\[
  \pi\bigl(R\cap(A^n\times A)\bigr)
  \ \subseteq\ (\pi R)\cap A^n .
\]
Equality holds exactly when every nonempty fiber over $\bar a\in A^n$ has a witness of birthday below $\alpha$.
For the graph of $g:B\to B$ this tests closure under $g$.
Reversing the coordinates tests whether each target in $A\cap g[B]$ has a preimage in $A$.
With names for the elements, a graph point gives the atomic sentence $g(c_a)=c_b$.
The diagram also records the false equalities by their negations.
A preimage may require a name from the larger tree.
See the \hyperref[par:genetic-diagrams]{diagram conventions} in Section~\ref{TGtheories}.

\medskip
\noindent\textbf{The value and the class it represents.}
\hyperref[erratum:number-uniformity]{Corrections~82} and \hyperref[erratum:cut-simplicity]{93} distinguish the simplest separator from the presentation and the class of all separators.
Two intervals can give the same number.
\hyperref[erratum:conway-exponent-graph]{Revision~118} asks for the leading exponent $a$ of $x\ne0$.
The monomial $\omega^a$ represents the Archimedean class of $|x|$.
The bound $\iota(a)\le\iota(\omega^a)\le\iota(x)$ puts both the representative and its index in any whole tree containing $x$.

\medskip
\noindent\textbf{Which operations must stay in the tree?}
\hyperref[erratum:vr-bvr-rewrite]{Revision~26}, \hyperref[erratum:actual-generators]{Correction~79} and \hyperref[erratum:limit-base]{Revision~84} explain why we specify the actual generators, with their arities, named parameters and chosen dependencies.
A bound on a function's outputs can miss a parameter needed to evaluate its presentation.
A bound proved on a smaller input tree can also fail at the proposed height of closure.

\medskip
\noindent\textbf{Which witnesses must stay in the tree?}
\hyperref[erratum:designated-surjections]{Corrections~91} and \hyperref[erratum:preimage-criterion]{122} ask when a target in the tree has a preimage there.
In Proposition~\ref{prop:missed-zero}, every finite term in the chosen operations preserves the first epsilon tree, yet the least birthday of a preimage of zero is $\epsilon_0$.
\hyperref[erratum:h-g-ranks]{Correction~123} establishes the two directions separately for $h$ and $g$.

\medskip
\noindent\textbf{Restricting a class and testing a formula.}
\hyperref[erratum:local-cuts]{Corrections~95}--\hyperref[erratum:local-coherence]{96} and \hyperref[erratum:isolated-reflection]{Revision~97} ask whether a trace has a member above a specified threshold.
Its earliest member may fail that extra condition.
Testing existence first in the larger order and then restricting the answer can change the local cut.
\hyperref[erratum:true-fragment]{Revision~85} and Proposition~\ref{prop:witness-criterion} separate term closure, transfer of $\forall\exists$ sentences and full elementarity.

\medskip
\noindent\textbf{Exp-log classes and levels.}
Read the published Theorem~60, p.~211 (PDF p.~221), as asking whether $\kappa$ and $\lambda$ preserve the tree.
For each $f\in\{\kappa,\lambda\}$ with induced graph $R_f$ on $A$, the test is $A\models\forall x\,\exists y\,R_f(x,y)$.
The atomic diagram records the pairs in $A^2$ and the missing pairs there.
These two sentences test totality alone.
For a given ambient class, the question is whether its simplest representative lies in $A$.
This is a $\kappa$-number for an exp-log class and a $\lambda$-number for a level \cite[Proposition~5.16 and Remark~5.22, pp.~28--29]{BM00}.
For the invariant trees and the traces see Proposition~\ref{prop:atomic-heights} and \hyperref[erratum:atomic-closure]{Correction~127}.

\subsection*{Clarification 1: Epsilon-ordinal truncations}
\label{erratum:epsilon-ordinal-truncations}

\noindent\textbf{Published location.}
Page 23, Section 1.1, ``Summaries'' (PDF page 33).

\medskip
\noindent\textbf{Original language.}
\begin{quote}
In particular, they identified initial subtrees of the surreal numbers consisting of numbers whose height is below epsilon numbers $\alpha$ are real-closed exponential fields, and that further, it is a necessary and sufficient condition that $\alpha$ be an epsilon number for initial subtrees consisting of elements of heights below $\alpha$ to be models of real-closed fields,\footnote{A result shown in [5].} as well as real-closed subfields with exponentiation.
\end{quote}

\noindent\textbf{Clarified language.}
\begin{quote}
For an ordinal $\lambda$, the initial sign-sequence tree $\sur(\lambda)$ is a real-closed subfield of $\sur$ if and only if $\lambda=\varepsilon_\alpha$ for some ordinal $\alpha$, equivalently $\omega^\lambda=\lambda$.
For such $\lambda$, the truncation is also closed under surreal exponentiation and logarithms.
\end{quote}

\noindent\textbf{Reason for the change.}
The original claim is mathematically sound, but its grammar obscures the ordinal parameter, the precise sign-sequence truncation, and the fixed-point condition.
It also attributes the truncation result to Conway rather than to the direct source.
Van den Dries and Ehrlich prove that $\sur(\lambda)$ is a subfield exactly when $\lambda$ is an epsilon number, that epsilon-number truncations are real closed, and that they are closed under exponentiation and logarithms \cite[Proposition 4.7(2) and Corollaries 4.9 and 5.5]{vdDEhr00}.
Their published correction expressly leaves these main results unchanged \cite{vdDEhr01Erratum}.

\medskip
\noindent\textbf{Consequences.}
This is a clarification and attribution repair only.
No theorem, proof, or downstream mathematical conclusion is changed.

\pagebreak

\subsection*{Clarification 2: Surreal exponentiation and its real comparison structure}
\label{erratum:surreal-exponentiation-attribution}

\noindent\textbf{Published location.}
Page 1, Chapter 1, ``Introduction'' (PDF page 11).

\medskip
\noindent\textbf{Original language.}
\begin{quote}
[6] show that $\sur$ endowed with Kruskal's expoentiation function has the same elementary properties as the exponential field of real numbers, in addition to showing that when equipped with restricted analytic functions is also an elementary extension of the surreal numbers.
\end{quote}

\noindent\textbf{Clarified language.}
\begin{quote}
Van den Dries and Ehrlich show that $\sur$, endowed with Kruskal's exponential as first published by Gonshor, is an elementary extension of the real exponential field.
They further show that $\sur$, equipped with restricted analytic functions and exponentiation, is an elementary extension of the field of real numbers with restricted analytic functions and real exponentiation.
\end{quote}

\noindent\textbf{Reason for the change.}
The intended statement comes directly from van den Dries and Ehrlich, but the published dissertation contains a misspelling, omits a grammatical subject, and ends with ``surreal numbers'' where the cited theorem names the corresponding real analytic-exponential structure \cite[Theorem 2.1 and Corollary 2.2]{vdDEhr00}.
The historical attribution to Kruskal is retained: Gonshor records that Kruskal's work was unpublished, credits Kruskal with the natural surreal exponential, and gives its first published account \cite[p.~2 and Chapter~10]{Gonshor}.

\medskip
\noindent\textbf{Consequences.}
This is a source-confirmed clarification and transcription repair.
No theorem, proof, or downstream mathematical conclusion is changed.

\pagebreak

\subsection*{Correction 3: Codomain of Gonshor's index map}
\label{erratum:gonshor-index-codomain}

\noindent\textbf{Published location.}
Page 192, Section 6.3, ``exp, log, and the $g$ function'' (PDF page 202).

\medskip
\noindent\textbf{Original language.}
\begin{quote}
For $x\in\sur_{>0}$, $\exp(\omega(x))=\omega(\omega(g(x)))$, where $g:\sur_{>0}\to\sur$ is defined by
\[
g(x):=\game{c(x),g(x^L)}{g(x^R)},
\]
with $c(x)$ the unique ordinal such that $\omega(c(x))\sim x$.
\end{quote}

\noindent\textbf{Corrected language.}
\begin{quote}
For $x\in\sur_{>0}$, $\exp(\omega(x))=\omega(\omega(g(x)))$, where $g:\sur_{>0}\to\sur$ is defined by
\[
g(x):=\game{c(x),g(x^L)}{g(x^R)},
\]
with $c(x)$ the unique number such that $\omega(c(x))\sim x$.
\end{quote}

\noindent\textbf{Reason for the change.}
Gonshor writes $c=\operatorname{ind}(x)$ for the unique surreal exponent such that $x$ and $\omega^c$ have the same Archimedean class \cite[p.~169, Theorem~10.11, and p.~175]{Gonshor}.
The value $c$ need not be an ordinal: for every surreal $a$, $\operatorname{ind}(\omega^a)=a$.
The published wording is also inconsistent with the dissertation's restatement later in the same subsection, which correctly calls $c$ the unique surreal number satisfying the condition.

\medskip
\noindent\textbf{Consequences.}
This corrects the codomain of $c$ from $\ord$ to $\sur$ and harmonizes the two local statements of the $g$ recursion.
It does not change the recursion for $g$, and it does not by itself resolve the separate proof obligations concerning whether $c$ and $g$ satisfy the dissertation's definition of a genetic function or the claimed Veblen-rank bound.

\pagebreak

\subsection*{Clarification 4: Examples of positive Veblen rank}
\label{erratum:positive-veblen-rank-examples}

\noindent\textbf{Rank-convention note (updated 20 November 2026).}
This entry uses the dissertation's original epsilon-input growth rank, whose published name and notation are again retained as Veblen rank, $VR$.
Its calibration discussion is not a claim about the novel preservation rank $BVR$; the general surreal Veblen-function calibration and the dependencies invoked in that discussion remain subject to the separate review described in Revision~26 below.

\noindent\textbf{Revision-baseline location.}
Chapter 1, ``Introduction.''
This sentence occurs in the chosen revision baseline but not in the published dissertation; it is recorded here to make the Version 3 clarification explicit.

\medskip
\noindent\textbf{Original language.}
\begin{quote}
The least complex genetic functions of higher Veblen rank are the corresponding Veblen functions themselves, and polynomial with a monomial coefficient greater of complexity greater than some epsilon numbers, from which we may generate arbitrary higher Veblen rank genetic functions.
\end{quote}

\noindent\textbf{Clarified language.}
\begin{quote}
For each nonzero ordinal $\alpha$, the Veblen function $\varphi_\alpha$ is a genetic function of Veblen rank $\alpha$.
More generally, every finite polynomial with surreal coefficients is genetic, and its Veblen rank is the maximum of the Veblen ranks of its coefficients, regarded as constant functions.
\end{quote}

\noindent\textbf{Reason for the change.}
This change is made for clarity of the result, not to alter its mathematical content.
The original sentence obscures the claim through duplicated grammar and the undefined phrase ``least complex.''
The manuscript already establishes that $\varphi_\alpha$ has Veblen rank $\alpha$, that polynomial functions with surreal coefficients are genetic, and that the Veblen rank of a polynomial is bounded above by the ranks of its coefficient functions.
The reverse bound follows by finite rational interpolation: after a polynomial is written in collected form, each coefficient is a rational linear combination of finitely many rational-point values of the polynomial.
Evaluation at a rational tuple does not raise Veblen rank, and the ultrametric additive bound together with rank-zero rational scaling gives $VR(c_\nu)\leq VR(p)$ for every coefficient $c_\nu$.
Thus the polynomial's rank is exactly the maximum coefficient rank.
The clarification makes no minimality claim.

\medskip
\noindent\textbf{Consequences.}
This is a clarification of the examples and has no effect on any numbered theorem, existing proof, or downstream mathematical conclusion.

\pagebreak

\subsection*{Correction 5: Veblen-rank closure cutoffs}
\label{erratum:veblen-rank-closure-cutoffs}

\noindent\textbf{Rank-convention note (updated 20 November 2026).}
Every occurrence of $VR$ in the original language, corrected language and argument of this historical entry has the original epsilon-input growth-rank meaning, which again bears its published name Veblen rank.
The cutoff correction and its proof are retained.
The assertion that every admitted genetic function has ordinal rank still requires the separate boundedness argument; the cutoff calculation itself assumes an ordinal bound.
Revision~26 below introduces Berenbeim--Veblen rank $BVR$ as the preservation invariant and explains its rank-zero cutoff.

\noindent\textbf{Published location.}
Chapter 1, ``Introduction,'' in the section-by-section summary of the chapter on the Veblen hierarchy and Veblen rank.

\medskip
\noindent\textbf{Original language.}
\begin{quote}
Further, we show that any given genetic function $g$ will be of bounded complexity in the sense that every genetic function $g$ has a Veblen rank $\alpha\in\ord$, and so every subtree $\sur(\varphi_{\alpha+1}(\gamma))$ will be closed under $g$, where $\varphi_{\alpha+1}$ corresponds to the $\alpha+1$ Veblen function in the Veblen hierarchy.
\end{quote}

\noindent\textbf{Corrected language.}
\begin{quote}
Every genetic function $g$ has a Veblen rank $\alpha\in\ord$.
If $\alpha=0$, then every subtree $\sur(\epsilon_\gamma)$ is closed under $g$.
If $\alpha>0$, then every subtree $\sur(\varphi_{\alpha+2}(\gamma))$ is closed under $g$.
These are sufficient closure bounds and do not assert that these are the only truncations closed under $g$.
\end{quote}

\noindent\textbf{Reason for the change.}
The definition of $VR(g)=\alpha$ gives the output estimate
\[
g\bigl(\sur(\epsilon_\delta)\bigr)
   \subseteq \sur\bigl(\varphi_{\alpha+1}(\delta)\bigr);
\]
the occurrence of $\varphi_{\alpha+1}$ in that definition remains unchanged.
When $\alpha=0$, this is already a self-map estimate because $\varphi_1(\delta)=\epsilon_\delta$.
When $\alpha>0$, put $H=\varphi_{\alpha+2}(\gamma)$.
The ordinal $H$ is a common fixed point of all preceding Veblen functions, so
\[
\epsilon_H=\varphi_1(H)=H
\qquad\text{and}\qquad
\varphi_{\alpha+1}(H)=H.
\]
Applying the rank estimate at the parameter $H$ therefore gives
\[
g(\sur(H))
 =g(\sur(\epsilon_H))
 \subseteq\sur(\varphi_{\alpha+1}(H))
 =\sur(H).
\]
The previous $+1$ closure assertion is false in general; see Example~\ref{exmp:veblen-plus-one-step-counterexample}, inserted immediately after the corrected summary statement.
That counterexample uses the dissertation's construction of step functions as genetic functions.
The failure is therefore a consequence of admitting those discontinuous functions and does not exclude sharper closure bounds for particular rank-one functions.

\medskip
\noindent\textbf{Consequences.}
The abstract and introductory descriptions now state sufficient closure bounds rather than a largest-class characterization.
References to the base model no longer assign it the incompatible height $\varphi_{VR(\mathcal G)}(0)$.
The definition of Veblen rank and its $\varphi_{\alpha+1}$ output estimate are unchanged.
The correction also does not promote the later conjectures that further canonical truncations model $T_{\mathcal G}$ to theorems.

\pagebreak

\subsection*{Correction 6: Strict characteristic functions}
\label{erratum:strict-characteristic-functions}

\noindent\textbf{Published locations.}
The correct unit-step construction occurs on printed page 134 (PDF page 144).
The arbitrary-threshold definitions occur on printed page 189 (PDF page 199), and the assertion that all the resulting characteristic functions are genetic, together with the first dependent consequences, continues on printed page 190 (PDF page 200).
In the current Version 3 draft, the corresponding locations are printed/PDF page 86 for the unit step and printed/PDF pages 117--118 for the corrected threshold definitions and their verification.

\medskip
\noindent\textbf{Original language.}
\begin{quote}
\[
\chi_{\ge a}=\game{\cfrac{x-a}{1+(x-a)^2}}{\emptyset},
\qquad
\chi_{>a}=\game{\cfrac{x^L-a}{1+(x-a)^2}}{\emptyset},
\]
\[
\chi_{<a}=1-\chi_{\ge a},
\qquad
\chi_{\le a}=1-\chi_{>a}.
\]
The text then states that each displayed characteristic map has the uniformity property and hence that all the displayed simple step functions are genetic.
\end{quote}

\noindent\textbf{Corrected language.}
\begin{quote}
Let
\[
U(t):=\game{\cfrac{t}{1+t^2}}{}.
\]
For every $a\in\sur$, define
\[
\chi_{\ge a}(x):=U(x-a),\qquad
\chi_{>a}(x):=1-U(a-x),
\]
\[
\chi_{<a}(x):=1-U(x-a),\qquad
\chi_{\le a}(x):=U(a-x).
\]
The equality, inequality, finite-set, and interval characteristic functions are then formed from these maps by the displayed ring operations.
\end{quote}

\noindent\textbf{Reason for the change.}
The printed formula for $\chi_{>a}$ depends on the chosen Left representation of its argument.
For example, take $x=1$ and $a=\frac12$.
From $1=\game{0}{}$ it gives
\[
\game{-2/5}{}=0,
\]
whereas from the equally valid representation $1=\game{1/2}{}$ it gives
\[
\game{0}{}=1.
\]
Thus the printed formula is not uniform.
The corrected strict formula is the complement of the valid non-strict step applied to $a-x$, so it is $0$ exactly when $x\leq a$ and $1$ exactly when $x>a$.

For completeness, if $q(t)=t/(1+t^2)$, then
\[
-1<q(t)<0\quad(t<0),\qquad 0\leq q(t)<1\quad(t\geq0);
\]
these bounds follow from $t^2+t+1=(t+\frac12)^2+\frac34>0$ and $t^2-t+1=(t-\frac12)^2+\frac34>0$.
Simplicity therefore proves the stated values of $U$.
Its option term is independent of the Left and Right representatives of $t$, so its uniformity is immediate; the empty Right option set makes the corresponding order condition vacuous.

\medskip
\noindent\textbf{Consequences.}
This repairs $\chi_{>a}$ and, consequently, the displayed definitions of $\chi_{\le a}$, $\chi_{=a}$, $\chi_{\ne a}$, and characteristic functions of open or half-open intervals.
The non-strict map $\chi_{\ge a}$ is unchanged in mathematical content.
In particular, the rank-one counterexample in Example~\ref{exmp:veblen-plus-one-step-counterexample}, which uses $\chi_{\geq\epsilon_0}$, is unaffected.
The broader formula-rank claim in Corollary~\ref{vrdefinablecharacteristcs} and the general closure-under- composition proof remain separate audit items.

\pagebreak

\subsection*{Correction 7: Convexity membership condition}
\label{erratum:convexity-membership}

\noindent\textbf{Published location.}
Page 13, Chapter 1, ``Introduction,'' subsection ``Background'' (PDF page 23).

\medskip
\noindent\textbf{Original language.}
\begin{quote}
A class of $A\subset\sur$ is \textbf{convex} if and only if for all $x,y\in A$ and for all $z\in\sur$, if $x<z<y$, then $x\in A$.
\end{quote}

\noindent\textbf{Corrected language.}
Replace the final ``then $x\in A$'' by ``then $z\in A$.''
Thus, for $x,y\in A$ and $z\in\sur$, the required implication is
\[
x<z<y\quad\Longrightarrow\quad z\in A.
\]

\noindent\textbf{Reason for the change.}
The original consequent repeats an assumption, so the printed condition holds for every $A$.
For example, $A=\{0,2\}$ satisfies that condition even though $0<1<2$ and $1\notin A$.
The corrected consequent requires every intervening surreal number to belong to $A$, as intended by convexity.

\medskip
\noindent\textbf{Consequences.}
This corrects a variable typo in the definition.
No theorem statement or proof is altered by this entry; subsequent uses of convexity retain their intended meaning.

\pagebreak

\subsection*{Correction 8: Cuesta-Dutari endpoint order}
\label{erratum:cuesta-dutari-endpoints}

\noindent\textbf{Published location.}
Page 17, Chapter 1, ``Introduction,'' subsection ``Background,'' immediately after Definition 7 (PDF page 27).

\medskip
\noindent\textbf{Original language.}
\begin{quote}
$\chi(X)$ contains its infimum and supremum, at Cuesta-Dutari cuts $(X,\emptyset)$ and $(\emptyset,X)$.
\end{quote}

\noindent\textbf{Corrected language.}
\begin{quote}
$\chi(X)$ contains its infimum and supremum, at Cuesta-Dutari cuts $(\emptyset,X)$ and $(X,\emptyset)$.
\end{quote}

\noindent\textbf{Reason for the change.}
The two endpoint cuts were transposed.
For an ordered set $X$, the ordering in Definition 7(b) gives
\[
(\emptyset,X)<x<(X,\emptyset)\qquad(x\in X).
\]
For every cut $(L,R)$, the inclusions $\emptyset\subseteq L\subseteq X$ and Definition 7(c) place $(L,R)$ between those same endpoints, allowing equality.
Thus $(\emptyset,X)$ is the minimum of $\chi(X)$ and $(X,\emptyset)$ is its maximum.
When $X=\emptyset$, the two endpoints coincide.

\medskip
\noindent\textbf{Consequences.}
This corrects the endpoint identification only; no theorem statement or proof is rewritten.
The formal treatment of proper-Class inputs is a separate issue.

\pagebreak

\subsection*{Clarification 9: Sign-sequence options and positivity}
\label{erratum:canonical-sign-sequence-positivity}

\noindent\textbf{Published location.}
Page 35, Section 2.1, ``Preliminary: Combinatorial Games,'' Remark 4 (PDF page 45).

\medskip
\noindent\textbf{Original language.}
\begin{quote}
In the context of the surreal numbers, positive numbers are precisely the ones where the set of Left options contains 0, and negative numbers are precisely the ones where the set of Right options contains 0.
The corresponding game is said to reflect the \emph{strength} of a given Player's position.
\end{quote}

\noindent\textbf{Clarified language.}
\begin{quote}
Use the canonical sign-sequence representation of a surreal number: its Left options are all proper initial segments below it, and its Right options are all proper initial segments above it.
In this representation, a number is positive precisely when its Left options contain $0$, and negative precisely when its Right options contain $0$.
The corresponding game is said to reflect the \emph{strength} of a given Player's position.
\end{quote}

\noindent\textbf{Reason for the change.}
The positivity and negativity criterion is correct under the intended sign-sequence convention.
Gonshor gives this representation by proper initial segments in Theorem 2.8 \cite[pp.~10--11]{Gonshor}.
Both option sets are sets, indexed by ordinals below the length of the number.
The empty initial segment is $0$: for a nonzero number, it is a Left option exactly when the first sign is $+$, and a Right option exactly when the first sign is $-$.
The fuller name also distinguishes this convention from the game-theoretic canonical form defined later in the subsection.

\medskip
\noindent\textbf{Consequences.}
This is an editorial clarification of the existing representation convention.
The intended sign criterion is unchanged, and no theorem or proof is revised.

\pagebreak

\subsection*{Correction 10: Right-option membership}
\label{erratum:right-option-membership}

\noindent\textbf{Published location.}
Page 38, Section 2.1, ``Preliminary: Combinatorial Games,'' in the paragraph beginning ``For any combinatorial game $G$'' (PDF page 48).

\medskip
\noindent\textbf{Original language.}
\begin{quote}
similarly, $R_G\le 0$ if for every $R_G\in G^R$, we have $G^R\le 0$
\end{quote}

\noindent\textbf{Corrected language.}
\begin{quote}
similarly, $R_G\le 0$ if for every $G^R\in R_G$, we have $G^R\le 0$
\end{quote}

\noindent\textbf{Reason for the change.}
The option and its option set were transposed.
The preceding notation defines $G^R$ as an individual Right option and $R_G$ as the set of Right options, so the membership is $G^R\in R_G$, just as $G^L\in L_G$ in the preceding clause.

\medskip
\noindent\textbf{Consequences.}
This is a notation typo only.
No theorem or proof is changed.

\pagebreak

\subsection*{Correction 11: Normal-form indices and support}
\label{erratum:normal-form-indices-support}

\noindent\textbf{Published location.}
Page 47, Section 2.3, ``Normal Forms and Standard Form,'' in the opening paragraph and support display preceding Definition 23 (PDF page 57).

\medskip
\noindent\textbf{Original language.}
\begin{quote}
Specifically, for every $x\in\sur$, we set $\nu a\in\ord$, a sequence of real numbers $(r_\mu)_{\mu\in\nu a}$, and a descending sequence of surreal numbers $(a_\mu)_{\mu\in\nu a}$ such that
\[
x=\sum\limits_{i\in\alpha}\omega(a_\mu)r_\mu
\quad\mbox{where }(a_\mu)_{\mu\in\nu a}\downarrow
\]
We define \textbf{support} of a surreal number $a$ to be the set
\[
S(a):=\{y\in\sur\mid\exists\beta\in\alpha
(y=y_\alpha\land r_\alpha\ne0)\}.
\]
\end{quote}

\noindent\textbf{Corrected language.}
\begin{quote}
For every $x\in\sur$, its Conway normal form has an ordinal length $\nu(x)$, nonzero real coefficients $r_\mu$, and strictly decreasing surreal exponents $a_\mu$, with
\[
x=\sum\limits_{\mu<\nu(x)}\omega(a_\mu)r_\mu.
\]
Its support is the set of monomials
\[
S(x):=\{\omega(a_\mu):\mu<\nu(x)\}.
\]
For $x=0$, the sum and support are empty.
\end{quote}

\noindent\textbf{Reason for the change.}
The original paragraph switches between $x$ and $a$, binds $i$ in the sum while using $\mu$ in its summand, and binds $\beta$ in the support formula while using $\alpha$ in its subscripts.
The sequence $y_\alpha$ is not defined.
The replacement uses one number, one indexing ordinal, and consistently bound indices.
Monomial support agrees with the immediately following Definition 23 and with Berarducci and Mantova's definition of support and normal-form discussion \cite[Definition~2.7(1), p.~11, and Section~2.6, p.~13]{BM00}.

\medskip
\noindent\textbf{Consequences.}
This repairs the opening notation and makes its existing monomial-support convention explicit.
No theorem or proof is revised.
The later iterated normal-form display remains a separate review item.

\pagebreak

\subsection*{Correction 12: Iterated normal-form coefficients}
\label{erratum:iterated-normal-form-coefficients}

\noindent\textbf{Published location.}
Page 51 (PDF page 61), Section 2.3, ``Normal Forms and Standard Form,'' in Theorem 6(2), which begins on page 50 (PDF page 60).

\medskip
\noindent\textbf{Original language.}
\[
a_i=\sum\limits_{j\in\lambda_i}\omega^{b_{i,j}},
\]

\noindent\textbf{Corrected language.}
For each $i\in\lambda$, identify the inner product with a single Conway monomial:
\[
\prod\limits_{j\in\lambda_i}
\left(\omega^{\omega(b_{i,j})}\right)^{s_{i,j}}
=\omega(a_i),
\qquad
a_i=\sum\limits_{j\in\lambda_i}\omega^{b_{i,j}}s_{i,j}.
\]
The sequences $(a_i)_{i\in\lambda}$ and, for each $i$, $(b_{i,j})_{j\in\lambda_i}$ are strictly decreasing, and the coefficients $s_{i,j},r_i$ are nonzero real numbers.
Thus the displayed sum of products is the Conway normal form
\[
a=\sum\limits_{i\in\lambda}\omega(a_i)r_i.
\]

\noindent\textbf{Source of the omission.}
The omitted coefficient is inherited from Salma Kuhlmann and Micka\"el Matusinski, \emph{The exponential-logarithmic equivalence classes of surreal numbers}, arXiv:1203.4538v1 (submitted 20 March 2012), Proposition 2.5(2), printed page 4 (PDF page 4), with its hypotheses continuing on page 5 \cite[Proposition~2.5(2), pp.~4--5]{2012arXiv1203.4538K}.
In that preprint, as in the dissertation, the sum defining $a_i$ omits $s_{i,j}$ although the accompanying product contains it.
This attribution refers specifically to the checked preprint version.

\medskip
\noindent\textbf{Citation and presentation clarification.}
The source places the inner-product identification beside the defining sum for $a_i$.
The revised statement follows that order and explicitly identifies the outer sum as the ordinary Conway normal form.
Its lead-in now names Proposition~2.5(2) of the cited source explicitly.
Duplicate published bibliography entries [26] and [27], on page 259 (PDF page 269), refer to this same preprint; they are consolidated into one entry in the revision, with the associated citations updated.

\medskip
\noindent\textbf{Reason for the change.}
Take $\lambda=\lambda_0=1$, $b_{0,0}=0$, $s_{0,0}=2$, and $r_0=1$.
These choices satisfy the stated nonzero-coefficient and decreasing-sequence hypotheses.
The printed sum gives $a_0=\omega^0=1$, whereas the accompanying product is
\[
\left(\omega^{\omega^0}\right)^2=\omega^2\ne\omega=\omega(a_0).
\]
The corrected sum gives $a_0=2$ and restores this equality.
In general, retaining $s_{i,j}$ gives the Conway normal form of the exponent $a_i$ corresponding to the displayed product.

\medskip
\noindent\textbf{Consequences.}
This restores the missing coefficients and makes the product-to-monomial identification explicit.
The mathematical content of the surrounding product and outer normal-form expressions is preserved.
No proof is rewritten.

\pagebreak

\subsection*{Correction 13: Nested-truncation closure variable}
\label{erratum:nested-truncation-closure-variable}

\noindent\textbf{Published location.}
Page 58 (PDF page 68), Section 2.3, ``Nested truncation and standard forms,'' Fact 2(6).

\medskip
\noindent\textbf{Original language.}
\begin{quote}
$\mathbb{J}$ is closed under $\unlhd$ and $\nrk$.
Namely, for all $x\in\sur^\times$ and $a\in\mathbb{J}^*$, if $x\nrk a$, then $a\in\mathbb{J}^*$.
\end{quote}

\noindent\textbf{Corrected language.}
Replace the final ``$a\in\mathbb{J}^*$'' by ``$x\in\mathbb{J}^*$.''
Thus,
\[
x\in\sur^\times,\quad a\in\mathbb{J}^*,\quad x\nrk a
\quad\Longrightarrow\quad x\in\mathbb{J}^*.
\]

\noindent\textbf{Reason for the change.}
The hypothesis already assumes that $a$ is nonzero and purely infinite; the conclusion must assert this of its nested truncation $x$.
The corrected statement agrees with Berarducci and Mantova, \emph{Surreal numbers, derivations and transseries}, arXiv:1503.00315v3 (30 July 2015), Proposition 4.12, printed/PDF page 18 \cite[Proposition~4.12, p.~18]{BM00}.
Their statement has the correct variable, so this is a dissertation transcription error.

\medskip
\noindent\textbf{Consequences.}
This repairs a variable typo in Fact 2(6), expressing the intended closure under nested truncation.
No downstream theorem or proof requires revision for this correction.

\pagebreak

\subsection*{Correction 14: Term-rank support condition}
\label{erratum:term-rank-support-minimality}

\noindent\textbf{Published location.}
Page 59 (PDF page 69), Section 2.3, ``Nested truncation and standard forms,'' Fact 3(4).
Fact 3 begins on page 58 (PDF page 68).

\medskip
\noindent\textbf{Original language.}
\begin{quote}
If $x\ne 0$, and if $r\mathfrak{m}$ is a term of $x$, then $NR(r\mathfrak{m})\le NR(x)$ and if $NR(\mathfrak{m})$ is not minimal in $S(x)$, then $NR(r\mathfrak{m})<NR(x)$.
\end{quote}

\noindent\textbf{Corrected language.}
Replace ``if $NR(\mathfrak{m})$ is not minimal in $S(x)$'' by ``if $\mathfrak{m}$ is not minimal in $S(x)$.''
Both rank inequalities remain unchanged.

\medskip
\noindent\textbf{Reason for the change.}
The support $S(x)$ consists of monomials, and the condition concerns the monomial of the term $r\mathfrak{m}$.
The corrected statement agrees with Berarducci and Mantova, \emph{Surreal numbers, derivations and transseries}, arXiv:1503.00315v3 (30 July 2015), Proposition 4.30(2), printed/PDF page 24 \cite[Proposition~4.30(2), p.~24]{BM00}.
Their statement has the correct monomial condition, so this is a dissertation transcription error.

\medskip
\noindent\textbf{Consequences.}
This restores the intended condition in the rank-of-a-term fact.
The later path-rank statements already use the minimum monomial of the support; no downstream statement or proof is revised by this correction.

\pagebreak

\subsection*{Correction 15: The ordered subgroup and its simplicity hierarchy}
\label{erratum:surreal-ordered-subgroup}

\noindent\textbf{Published locations.}
Page 9 (PDF page 19), Chapter 1, ``Introduction,'' subsection ``Background,'' opening paragraph immediately before Definition 1; page 61 (PDF page 71), Section 2.4, ``Fundamentals of Surreal Analysis,'' paragraph immediately before Definition 32; and page 6 (PDF page 16), the introductory discussion following the main-results outline.

\medskip
\noindent\textbf{Original language.}
On page 9:
\begin{quote}
they form a convex subgroup
\end{quote}
On page 61:
\begin{quote}
(or for any other convex subclass, such as $\sur$)
\end{quote}
On page 6:
\begin{quote}
other distinguished convex partially ordered abelian groups
\end{quote}

\noindent\textbf{Corrected language.}
On page 9, replace the introductory convex-subgroup description by the following framing, retaining the subsequent discussion of multiplication and canonical forms:
\begin{quote}
The surreal numbers form a densely linearly ordered subgroup of $\cat{PG}$, equipped with a complete simplicity hierarchy.
Our aim is to use its canonical cut realizations and Veblen-rank bounds to identify initial truncations satisfying $T_{\mathcal{G}}$, and to establish the extension properties yielding homogeneity of the surreal expansion.
\end{quote}
On page 61, replace the quoted parenthesis by:
\begin{quote}
(or for any other densely linearly ordered subclass, such as $\sur$)
\end{quote}
On page 6, replace the quoted phrase by:
\begin{quote}
other distinguished (partially) ordered abelian groups
\end{quote}

\medskip
\noindent\textbf{Reason for the change.}
The induced game order on the surreal numbers is linear and dense.
In particular, for any surreal numbers $x<y$, the surreal midpoint satisfies
\[
x<\frac{x+y}{2}<y.
\]
This follows from the ordered-field structure; see Conway, \emph{On Numbers and Games}, second edition (2001), the field-structure summary on printed page 22 \cite[p.~22]{ONAG} (local excerpt: PDF page 18, left side).

Completeness here concerns the lexicographically ordered binary tree formed by the order and simplicity relation: for every pair of sets $L,R\subseteq\sur$ with $L<R$, the convex Class $\{x\in\sur:L<x<R\}$ has a unique simplest member.
See Ehrlich, \emph{Conway names, the simplicity hierarchy and the surreal number tree}, \emph{Journal of Logic \& Analysis} 3:1 (2011), the completeness definition and Proposition 2.4 on printed/PDF page 6 \cite[p.~6]{Ehr02}.
The aim stated in the second sentence connects this structure to the model-theoretic program.
The theory $T_{\mathcal{G}}$ is described earlier in the introduction, in main-result item (II), as the universal-existential theory of a selected initial subtree closed under the genetic terms.

Convexity in the ambient game order is a different condition and fails:
\[
0<\uparrow<1,\qquad
\uparrow=\game{0}{*}\notin\sur,\qquad *=\game{0}{0}.
\]
For completeness, $*<z$ for every positive surreal number $z$, by induction on a numeric representation of $z$: its Right options $z^R$ are positive, so inductively $*<z^R$; its comparison with $*$ then gives $*\le z$, while $z\le *$ is excluded by the Right option $0$ of $*$.
In fact,
\[
0<\uparrow<a\qquad\text{for every }a\in\sur_{>0}.
\]
To verify $\uparrow\le a$, its sole Left option $0$ is below $a$; for each Right option $a^R$ of a number representation of $a$, the inequality $*<a^R$ excludes $a^R\le\uparrow$.
The reverse comparison $a\le\uparrow$ is excluded by the Right option $*\le a$ of $\uparrow$.
If $\uparrow$ were a surreal number, substituting $a=\uparrow$ would give a contradiction.
Proposition~\ref{up-below-positive-surreals}, added after the example defining $\uparrow$ and $\downarrow$ in the game preliminaries and lettered separately from the original results, gives the full argument.
This strengthens the nonconvexity witness; it expresses infinitesimality in the game order relative to the positive surreal numbers.

The page 61 replacement likewise describes the induced linear order on $\sur$.
The prospective generalization on page 6 specifies no ambient group in which convexity is required.
Removing that qualification leaves the proposed generalization to other (partially) ordered abelian groups open without asserting a particular embedding or construction.

\medskip
\noindent\textbf{Consequences.}
This corrects the introductory description of the subgroup and its repetition on page 61, clarifies the scope of the proposed generalization on page 6, and makes the intended role of completeness and homogeneity explicit.
Density refers to the induced linear order on $\sur$; convexity of cut-realization Classes is likewise relative to $\sur$.
The second sentence states the program of the dissertation.
The additive group and ordered-field structures are retained.
The additional proposition justifies the stronger comparison with every positive surreal; no later result requires a changed hypothesis or conclusion.

\pagebreak

\subsection*{Correction 16: Completing the interval restatement}
\label{erratum:interval-restatement-completion}

\noindent\textbf{Published location.}
Page 61 (PDF page 71), Section 2.4, ``Fundamentals of Surreal Analysis,'' paragraph immediately before Definition 32.
The earlier interval definition is the final sentence of Definition 22, page 46 (PDF page 56).

\medskip
\noindent\textbf{Original language.}
\begin{quote}
Recalling from Chapter 2.2, an interval $I$ of games in $\cat{PG}$ is a class such that whenever $x,y\in I$ such that $y\le x$ for all $G\in\cat{PG}$ (or for any other convex subclass, such as $\sur$).
\end{quote}

\noindent\textbf{Corrected language.}
\begin{quote}
Recalling from Section 2.2, a Class $I\subseteq\cat{PG}$ is an interval if, for all $x,y\in I$ and $G\in\cat{PG}$, $y\le G\le x$ implies $G\in I$.
For a densely linearly ordered subclass $X\subseteq\cat{PG}$, such as $\sur$, the same definition applies with $I\subseteq X$ and $G$ ranging over $X$.
\end{quote}

\noindent\textbf{Reason for the change.}
The restatement omits both the condition that $G$ lies between the endpoints and the conclusion that $G$ belongs to $I$.
The replacement restores the definition already given in Definition 22.
This is ordinary order-convexity in a partially ordered set, expressed here for formal Classes as appropriate; the definition requires neither lattice operations nor density.
The second sentence retains the densely linearly ordered subclass wording agreed in Correction 15 and specifies the ambient Class over which the intervening element ranges.

\medskip
\noindent\textbf{Consequences.}
Intervals in a subclass are taken in its induced order.
In particular, intervals of surreal numbers are tested within $\sur$, rather than within all of $\cat{PG}$.
This completes the local restatement; it supplies no additional completeness or topological assumption.
No downstream theorem statement or proof is rewritten by this entry.

\pagebreak

\subsection*{Correction 17: Dedekind-section side order}
\label{erratum:dedekind-section-side-order}

\noindent\textbf{Published location.}
Page 61 (PDF page 71), Section 2.4, ``Fundamentals of Surreal Analysis,'' Definition 32.
The Left and Right section formulas continue on page 62 (PDF page 72).

\medskip
\noindent\textbf{Original language.}
\begin{quote}
$\mathfrak{X}\cup\mathfrak{Y}=\sur$ and $\mathfrak{X}>\mathfrak{Y}$.
\end{quote}

\noindent\textbf{Corrected language.}
Replace $\mathfrak{X}>\mathfrak{Y}$ by $\mathfrak{X}<\mathfrak{Y}$.
The union condition remains unchanged.

\medskip
\noindent\textbf{Reason for the change.}
The first component is the lower side and the second the upper side.
The following displayed formulas give, at $G=0$,
\[
\mathfrak{L}(0)=\langle\sur_{<0},\sur_{\ge0}\rangle,
\]
\[
\mathfrak{R}(0)=\langle\sur_{\le0},\sur_{>0}\rangle.
\]
Both have the corrected orientation: every member of the first Class is less than every member of the second.
More generally, transitivity of game comparison and linearity of the numeric order establish the same orientation directly from the displayed definitions.
The condition orders the two component Classes within each section.

\medskip
\noindent\textbf{Consequences.}
This repairs the introductory order condition in Definition 32.
The two displayed section formulas remain unchanged.
No downstream theorem statement or proof is rewritten by this entry.

\pagebreak

\subsection*{Correction 18: Closing the upper-closure comprehension}
\label{erratum:upper-closure-closing-brace}

\noindent\textbf{Published location.}
Page 67 (PDF page 77), Section 2.4, ``Dedekind representations and the Dedekind Completion,'' Definition 39, second display.

\medskip
\noindent\textbf{Original language.}
\[
\mathfrak{R}_{\rinf A}=\{y\in\sur\colon\exists a\in A\,(a\le y)
\]

\noindent\textbf{Corrected language.}
Insert the missing closing brace, giving
\[
\mathfrak{R}_{\rinf A}=\{y\in\sur\colon\exists a\in A\,(a\le y)\}.
\]

\noindent\textbf{Reason for the change.}
The opening brace has no corresponding displayed closing brace.
The insertion closes the Class comprehension, consistently with the preceding downward-closure display.

\medskip
\noindent\textbf{Consequences.}
This is a punctuation correction only.
The quantifier, inequality and mathematical meaning are unchanged; no theorem statement or proof is revised.

\pagebreak

\subsection*{Correction 19: Right-closure input in the gap criterion}
\label{erratum:right-closure-input}

\noindent\textbf{Published location.}
Page 71 (PDF page 81), Section 2.4, ``Dedekind representations and the Dedekind Completion,'' proof of Theorem 15, second opening inclusion.

\medskip
\noindent\textbf{Original language.}
\[
\mathfrak{R}_{\rinf F}\subset\mathfrak{R}_{(F|G)^\mathfrak{N}}.
\]

\noindent\textbf{Corrected language.}
Replace $F$ by $G$ in the upper-closure subscript, giving
\[
\mathfrak{R}_{\rinf G}\subset\mathfrak{R}_{(F|G)^\mathfrak{N}}.
\]

\noindent\textbf{Reason for the change.}
The right-side closure is generated by $G$, as in the definition of the Cuesta-Dutari operator on page 70 and the statement of Theorem 15 itself.
The proof line repeats the lower input $F$ in place of the intended upper input $G$.

\medskip
\noindent\textbf{Consequences.}
This repairs the input variable in one proof line.
The theorem statement, inclusion symbol and remaining proof are retained.
The full gap criterion and the well-definedness and equivalence of the completion operators remain subject to separate mathematical review.

\pagebreak

\subsection*{Correction 20: Tail-invariance proof notation}
\label{erratum:tail-invariance-notation}

\noindent\textbf{Published locations.}
Pages 78--79 (PDF pages 88--89), Section 2.4, ``Fundamentals of Surreal Analysis,'' proof of Lemma 3.
The lemma statement begins on page 77 (PDF page 87).

\medskip
\noindent\textbf{Original language.}
In numbered identity (2), the right-hand side begins with $\inf$ although the left-hand side begins with $\sup$.
In identity (3), the right-hand side begins with $\sup$ although the left-hand side begins with $\inf$.
The concluding display uses $\inf T$ after defining $S=S_1\cap S_2$.

\noindent\textbf{Corrected language.}
\begin{enumerate}
\item In identity (2), replace the right-hand $\inf$ by $\sup$.
\item In identity (3), replace the right-hand $\sup$ by $\inf$.
\item In the concluding display, replace $\inf T$ by $\inf S$.
\end{enumerate}

\noindent\textbf{Reason for the change.}
The lemma compares the limit near $c$ with that obtained by restricting to $(b,c)\cup(c,d)$.
Its hypotheses allow $f$ on $(a,e)$ or on the punctured domain $(a,c)\cup(c,e)$; the tail intersections already omit $c$.
The restricted outer index intervals remain cofinal on the left and coinitial on the right toward $c$.
Thus each underlying tail Class is unchanged, and each equality retains the same extremum on both sides.
The aggregate upper Class in the final display is the already defined $S$.

\medskip
\noindent\textbf{Source comparison.}
Rubinstein-Salzedo and Swaminathan's \emph{Analysis on Surreal Numbers}, arXiv:1307.7392v3 (19 May 2015), Lemma 21, printed/PDF page 16, uses matching extrema and explicitly defines its own $T$ \cite[Lemma~21, p.~16, arXiv v3]{R-SS}.
These are local slips in the dissertation's function-neighborhood adaptation of that sequence-tail argument.
The source locators refer to the checked preprint; the bibliography entry records the 2014 journal publication.

\medskip
\noindent\textbf{Consequences.}
The lemma statement, interval endpoints and remaining proof are retained.
This corrects three notation slips in the proof.
The separate questions about completion operators and subsequent one-sided-limit arguments are unchanged by this entry.

\pagebreak

\subsection*{Correction 21: One-sided-limit indices and proof notation}
\label{erratum:one-sided-limit-notation}

\noindent\textbf{Published locations.}
Pages 79--80 (PDF pages 89--90), Section 2.4, ``Fundamentals of Surreal Analysis,'' Lemma 4, items (1)--(2) and its opening proof sentence.

\medskip
\noindent\textbf{Original language.}
In item (1), both $M_1$ and $S_1$ use $x\in(a,c)$ and $y\in[x,c)$.
In item (2), both $M_2$ and $S_2$ use $x\in(c,e)$ and $y\in(c,x]$.
The proof opens with:
\begin{quote}
it follows for all $f(y)\in(b,a)\cup(a,c)$
\end{quote}

\noindent\textbf{Corrected language.}
In item (1), use
\[
M_1=\bigcup_{x\in(b,a)}\bigcap_{y\in[x,a)}\mathfrak{L}_{f(y)},
\qquad
S_1=\bigcup_{x\in(b,a)}\bigcap_{y\in[x,a)}\mathfrak{R}_{f(y)}.
\]
In item (2), use
\[
M_2=\bigcup_{x\in(a,c)}\bigcap_{y\in(a,x]}\mathfrak{L}_{f(y)},
\qquad
S_2=\bigcup_{x\in(a,c)}\bigcap_{y\in(a,x]}\mathfrak{R}_{f(y)}.
\]
In the opening proof sentence, use:
\begin{quote}
it follows for all $y\in(b,a)\cup(a,c)$
\end{quote}

\noindent\textbf{Reason for the change.}
The hypotheses specify $b<a<c$, and both one-sided limits are taken at $a$.
The original item (1) samples $a<x\le y<c$, approaching $c$ from below rather than $a$ from below.
In item (2), $e$ is unbound; even if $e>c$ were supplied, the arguments $c<y\le x<e$ would lie outside the stated domain of $f$.
The corrected regions are $b<x\le y<a$ and $a<y\le x<c$, respectively.
They agree with the preceding definitions of the one-sided limits and with the expressions already used in Theorem 17.

The intervals specify the domain of $f$, so the quantified argument is $y$.
For each such $y$, the value $f(y)$ is a surreal number and
\[
\mathfrak{L}_{f(y)}\cup\mathfrak{R}_{f(y)}
=\sur\backslash\{f(y)\}.
\]
There is no requirement that the value $f(y)$ belong to the domain of $f$.

\medskip
\noindent\textbf{Consequences.}
This restores the four tail-index expressions in the lemma statement and corrects the argument variable in its opening proof sentence.
The extrema, conclusions, label and remaining proof are retained.
Theorem 17 already uses the intended intervals, so no corresponding downstream formula change is required.
The completion-operator construction and the remaining limit proofs are subject to separate mathematical review.

\pagebreak

\subsection*{Correction 22: Local notation in the limit laws}
\label{erratum:limit-law-local-notation}

\noindent\textbf{Published locations.}
Pages 86--89 (PDF pages 96--99), Section 2.4, ``Fundamentals of Surreal Analysis,'' Theorem 18 and its proof: the opening hypothesis on page 86; the proof opening and combined addition estimate on page 87; the product triangle estimate on page 88; and the reciprocal calculation on page 89.

\medskip
\noindent\textbf{Original language.}
The hypothesis uses $\mathscr{L}(g)[a]\in\mathfrak{g}\in\sur$.
The proof opening assigns both $\mathfrak{l}$ and $\mathfrak{g}$ to $\mathscr{L}(f)[a]$.
In the combined addition estimate, $|f(x)-\mathfrak{l}<\epsilon_1$ lacks a closing absolute-value bar.
The product estimate uses $|f(x)-\mathfrak{L}|$ in place of the error relative to $\mathfrak{l}$.
The first reciprocal factor is printed as $\frac{1}{|\mathfrak{l}}$, again without its closing bar.

\noindent\textbf{Corrected language.}
Replace the opening hypothesis by:
\begin{quote}
For functions $f,g:(b,a)\cup(a,c)\to\sur$ such that $\mathscr{L}(f)[a]=\mathfrak{l}$ and $\mathscr{L}(g)[a]=\mathfrak{g}$, with $\mathfrak{l},\mathfrak{g}\in\sur$, we have
\end{quote}
In the proof, make the following four local corrections:
\begin{enumerate}
\item In the opening sentence, replace the second assignment $\mathscr{L}(f)[a]=\mathfrak{g}$ by $\mathscr{L}(g)[a]=\mathfrak{g}$.
\item In the combined addition estimate, use
\[
0<|x-a|<\delta_0\Rightarrow
|f(x)-\mathfrak{l}|<\epsilon_1\land
|g(x)-\mathfrak{g}|<\epsilon_1.
\]
\item In the product triangle estimate, replace $|f(x)-\mathfrak{L}|$ by $|f(x)-\mathfrak{l}|$.
\item In the reciprocal calculation, replace the first factor $\frac{1}{|\mathfrak{l}}$ by $\frac{1}{|\mathfrak{l}|}$.
\end{enumerate}

\noindent\textbf{Reason for the change.}
The two limits are the surreal numbers $\mathfrak{l}$ and $\mathfrak{g}$, assigned to $f$ and $g$, respectively.
Stating both equalities before their joint membership condition makes this explicit.
The corrected error terms and reciprocal denominator agree with the surrounding identities and estimates.

\medskip
\noindent\textbf{Consequences.}
This clarifies the opening hypothesis and repairs four local symbols in the proof.
The limit laws and their scope are retained.
These notation corrections do not repair the separate multiplication-tolerance choices or certify the remaining limit arguments.

\pagebreak

\subsection*{Correction 23: Independent option quantifiers in the game order}
\label{erratum:game-order-option-quantifiers}

\noindent\textbf{Published location.}
Page 39 (PDF page 49), Section 2.1, ``Preliminary: Combinatorial Games,'' item (1) in the five-item comparison list immediately above Definition 14.

\medskip
\noindent\textbf{Original language.}
\[
G\ge H\quad\Longleftrightarrow\quad
\lnot\bigl(\exists G^R\in R_G\exists H^L\in L_H
((G^R\le H)\lor(G\le H^L))\bigr).
\]

\noindent\textbf{Corrected language.}
The two option families must be quantified independently:
\[
\begin{aligned}
G\ge H\quad\Longleftrightarrow\quad
&\neg\bigl(\exists G^R\in R_G\;(G^R\le H)\bigr)\;\land{}\\
&\neg\bigl(\exists H^L\in L_H\;(G\le H^L)\bigr).
\end{aligned}
\]
Equivalently,
\[
\begin{aligned}
G\ge H\quad\Longleftrightarrow\quad
&\bigl(\forall G^R\in R_G\;\neg(G^R\le H)\bigr)\;\land{}\\
&\bigl(\forall H^L\in L_H\;\neg(G\le H^L)\bigr).
\end{aligned}
\]
In words, no Right option of $G$ is at most $H$, and no Left option of $H$ is at least $G$.
An empty option set makes its own condition vacuously true; the other condition must still be checked.

Immediately below the corrected definition, add its outcome formulation:
\begin{quote}
Writing $o(K)$ for the outcome label of $K$, an equivalent characterization is
\[
G\ge H\quad\Longleftrightarrow\quad
\forall X\in\cat{PG}\;o(G+X)\ge_{\mathrm{out}}o(H+X).
\]
Here $\le_{\mathrm{out}}$ orders the four outcome labels by favorability to Left, with maximal chains
\[
\mathsf{R}\le_{\mathrm{out}}\mathsf{N}\le_{\mathrm{out}}\mathsf{L},
\qquad
\mathsf{R}\le_{\mathrm{out}}\mathsf{P}\le_{\mathrm{out}}\mathsf{L},
\]
and $\mathsf{N},\mathsf{P}$ incomparable.
The finite labels represent the corresponding formal outcome Classes, and the quantifier ranges over all game contexts.
\end{quote}

\noindent\textbf{Reason for the change.}
The printed joint existential requires a pair of options before either obstruction can be detected.
Taking $G=0$ and $H=1$, we have $R_0=\emptyset$, so the printed right-hand side holds and incorrectly asserts $0\ge1$.
The corrected second condition detects the Left option $0$ of $1$, since $0\le0$, and excludes this comparison.

In the outcome interpretation, $G\ge H$ means that Left can win $G-H$ playing second.
Right's options have the form $G^R-H$ or $G-H^L$, corresponding to a move in either component.
Each family must therefore be checked independently.
The negated weak inequalities are retained because the game order is partial.

For the contextual characterization, increasing a game preserves both Left-winning conditions, according to which player starts.
Conversely, take $X=-H$.
Since $o(H-H)=\mathsf{P}$, the outcome comparison forces $o(G-H)$ to be $\mathsf{P}$ or $\mathsf{L}$, so $G-H\ge0$ and hence $G\ge H$.

\medskip
\noindent\textbf{Verification and consequences.}
The two option-quantifier formulations agree with Mathlib's recursive comparison \texttt{PGame.le\_iff\_forall\_lf} and its induced order on quotient game values.
This agreement and the $G=0$, $H=1$ counterexample have been checked in Lean 4.13.0 with Mathlib v4.13.0, commit \texttt{d7317655e2826dc1f1de9a0c138db2775c4bb841}.
This restores the intended standard game order.
The other comparison clauses and the subsequent results retain their statements.

\pagebreak

\subsection*{Correction 24: Witness family in the coinitiality definition}
\label{erratum:coinitial-witness-family}

\noindent\textbf{Published location.}
Page 120 (PDF page 130), ``Genetic Functions,'' Definition 52, the clause defining coinitiality in $R_x$.

\medskip
\noindent\textbf{Original language.}
\begin{quote}
Similarly, $F$ is coinitial in $R_x$ if for every $y\in R_x$ there is $f\in G$ such that $f\le y$.
\end{quote}

\noindent\textbf{Corrected language.}
\begin{quote}
Similarly, $F$ is coinitial in $R_x$ if for every $y\in R_x$ there is $f\in F$ such that $f\le y$.
\end{quote}

\noindent\textbf{Reason for the change.}
The family whose coinitiality is being defined is $F$; no family $G$ has been introduced in this definition.
The witness must belong to $F$, as it does in the preceding cofinality clause.

\medskip
\noindent\textbf{Consequences.}
This corrects only the witness-family symbol.
The inequality $f\le y$, the rest of the definition and the subsequent statements are retained.

\pagebreak

\subsection*{Correction 25: Right options in unary composition}
\label{erratum:unary-composition-right-options}

\noindent\textbf{Published location.}
Page 126 (PDF page 136), Definition 55, ``Composition,'' the right-hand inner comprehension.

\medskip
\noindent\textbf{Original language.}
\[
\{g^R(h(x))\colon g^L\in L_g(h^L(x),h^R(x))\}.
\]

\noindent\textbf{Corrected language.}
\[
\{g^R(h(x))\colon g^R\in R_g(h^L(x),h^R(x))\}.
\]

\noindent\textbf{Reason and source attribution.}
The Right-hand comprehension must bind the variable $g^R$ that it evaluates and draw that option from the Right family $R_g$.
The wrong family $L_g$ is inherited from Simon Rubinstein-Salzedo and Ashvin Swaminathan, \emph{Analysis on Surreal Numbers}, \emph{Journal of Logic \& Analysis} 6:5 (2014), 1--39, \cite{R-SS}, Section 2.3, the unnumbered composition display on printed page 10 (PDF page 10), continued from page 9 and immediately before Example 11.
It is retained in arXiv:1307.7392v3 (19 May 2015), Section 2.3, printed page 7 (PDF page 7).
Both source versions bind $g^R\in L_g$ on the Right; the additional change of the binder to $g^L$ is a dissertation transcription error.

The source explicitly assigns Left options to $L_g$ and Right options to $R_g$.
To see the defect within its conventions, take $g=h=\mathrm{id}$ and $x=\game{0}{1}=1/2$.
Both input option sets are nonempty singletons.
The evaluated $h$-options are $0$ and $1$; the evaluated Left family for $g$ supplies $0$, whereas its Right family supplies $1$.
Thus the source's printed Right membership, read literally, gives $\game{0}{0}$ rather than $\game{0}{1}$.
Replacing $L_g$ by $R_g$ restores the intended selection.
No separate published correction was located in the targeted correction search; the later arXiv version retains the typo.

\medskip
\noindent\textbf{Consequences and remaining scope.}
Only the bound variable and option-family symbol in this inner comprehension are changed.
The arguments, surrounding unions and Left-hand expression are retained.
This local correction does not establish the general composition construction.
See Corrections~78 and~82 for termwise evaluation and the separate output-value test.

\pagebreak

\subsection*{Revision 26: Veblen rank and Berenbeim--Veblen rank}
\label{erratum:vr-bvr-rewrite}

\noindent\textbf{Locations.}
Definition~62, printed page~166 (PDF page~176), introduces the original partial and global rank.
Proposition~13, printed pages~166--167 (PDF pages~176--177), asserts ordinal-valued partial ranks; Proposition~14 and Corollary~10, printed pages~167--169 (PDF pages~177--179), concern their profiles.
The relevant arithmetic and composition assertions are Lemmas~10--12, printed pages~172--174 (PDF pages~182--184).
The characteristic-function equality is Corollary~12, printed page~190 (PDF page~200), in Chapter~6.2, immediately after the simple-step-function construction and before the two-variable maximum construction.
The current definition of $A_\gamma$ is revision-baseline material; the corresponding published closure claim is Lemma~15, printed page~220 (PDF page~230).

\medskip
\noindent\textbf{Original language and convention.}
The original definition calls
\[
 \min\{\alpha:g(\sur(\epsilon_\gamma))
        \subseteq\sur(\varphi_{\alpha+1}(\gamma))\}
\]
the ``partial Veblen rank.''
Its supremum over $\gamma$ is the global rank.

Lemma~12 asserts $VR(f\circ g)\leq\max\{VR(f),VR(g)\}$ in this convention.
Quotations retain their original $VR$ notation.

\medskip
\noindent\textbf{Naming decision (20 November 2026).}
From 1 through 12 November the revision temporarily called the original growth invariant $BVR$ and the added preservation invariant $VR$.
The author has now reversed that temporary assignment.
The dissertation's original epsilon-input growth invariant again has its published name \emph{Veblen rank}, $VR$, while the novel preservation/tail invariant is \emph{Berenbeim--Veblen rank}, $BVR$.
This is solely a naming migration: the definitions, normalization, estimates, examples and outstanding proof obligations described below are unchanged.
Dated records retain explicit former-name qualifications where needed for provenance.

\medskip
\noindent\textbf{New definitions and their purpose.}
The revision adds an invariant testing preservation of growing trees, rather than changing the meaning of the original growth invariant.
On 12 November 2026 the author approved normalizing this new invariant with $\alpha+1$ in place of the earlier revision's $\alpha+2$ on both sides of the inclusion.
This is a normalization of the added invariant; the original VR definition and its historical corrections are retained.
For a total unary Class function $f$ and ordinal $\gamma$, let
\[
 P_f(\alpha,\gamma)\quad\Longleftrightarrow\quad
 f(\sur(\varphi_{\alpha+1}(\gamma)))
   \subseteq\sur(\varphi_{\alpha+1}(\gamma)).
\]
Here $P_f$ abbreviates a predicate and every $\sur(\vartheta)$ is the set of surreals of length strictly less than the ordinal $\vartheta$.
Define
\[
 BVR(f,\gamma)=\sup\{\beta+1:\neg P_f(\beta,\gamma)\},
 \qquad BVR(f)=\sup_\gamma BVR(f,\gamma),
\]
with empty supremum $0$ and the marker $\ord$ when no ordinal bound exists.
The equivalent successor clause is
\[
 BVR(f,\gamma)\geq\alpha+1
 \quad\Longleftrightarrow\quad
 \exists\beta\geq\alpha\ \neg P_f(\beta,\gamma).
\]
Together with the zero and limit clauses this defines the new partial $BVR$.
It yields the least successful \emph{tail}, not the first successful level.
The original fixed-input partial/global construction and its inductive clauses retain their published notation $VR$.

\medskip
\noindent\textbf{Justification and corrected bounds.}
If $P_f(a,\delta)$ holds for every ordinal $\delta$ and $a<b$, then $\vartheta=\varphi_{b+1}(\gamma)$ is fixed by $\varphi_{a+1}$.
Applying preservation at parameter $\vartheta$ gives $P_f(b,\gamma)$.
Consequently $BVR(f)$ is also the least global preservation level when such an ordinal exists.
The universal ordinal-valued-partial assertion belongs to $VR$: its input tree is a set whose image under a Class function is a set.
For $BVR$, ordinal-valued partials require the corresponding failure levels to be bounded; a bounded global rank suffices.

The repaired profile argument applies to an ordinal-valued Class function $h:\ord\to\ord$, hence always to $\gamma\mapsto VR(f,\gamma)$, and to the new $BVR$ profile when it is ordinal-valued.
If some fiber is a proper Class it yields a constant subsequence.
Otherwise every bounded sublevel has a set of indices.
At stage $i$, put
\[
 \theta_i=\sup_{j<i}(\xi_j+1),\qquad
 \sigma_i=\sup_{j<i}(h(\xi_j)+1),\qquad
 \xi_i=\min\{\xi\geq\theta_i:h(\xi)\geq\sigma_i\}.
\]
The excluded sublevel is a set, so the minimum exists.
The indices and values are both strictly increasing.
This replaces the defective recursive selection in Proposition~14 and its reversed printed value inequality; the correct comparison for $j<i$ is $h(\xi_j)<h(\xi_i)$.

For addition the maximum bound holds separately for both partial and global ranks, using addition closure of the appropriate epsilon-height tree.
This replaces the unsupported pointwise growth estimate in the old Lemma~10 proof.
For a constant function $C_c$, the two partial profiles coincide and equal $\min\{a:\iota(c)<\varphi_{a+1}(\gamma)\}$; they are nonincreasing and eventually zero.
In particular, $VR(C_{\epsilon_0})=BVR(C_{\epsilon_0})=1$.
Under the full-surreal length hypothesis of Theorem~\ref{Veblenfunctionveblenranks}, the new normalization gives $BVR(\varphi_\alpha)=BVR(\varphi_\alpha,0)=\alpha$, with every partial rank at most $\alpha$.
For $\beta\ge\alpha$, the tested height $\varphi_{\beta+1}(\gamma)$ is fixed by $\varphi_\alpha$, so the length hypothesis proves preservation.
For $\beta<\alpha$, input $0$ at parameter $0$ has output $\varphi_\alpha(0)\ge\varphi_{\beta+1}(0)$, so that test fails.
This is a new proof, not a transfer by relabeling; the length hypothesis remains explicit for the higher surreal extensions.

The composition maximum holds for the new partial and global $BVR$, since both functions preserve each tree above the maximum of their tail bounds.
For the original $VR$ the old maximum assertion is false; the repaired general bound is
\[
 VR(f\circ g)\leq\max\{VR(f),VR(g)\}+1.
\]
The new lettered BVR results give their own preservation proofs, rather than being inferred by relabeling the original growth arguments.
The global comparison, for bounded ranks in the new normalization, is
\[
 VR(f)\leq BVR(f)\leq VR(f)+1.
\]
Indeed, a BVR bound $a$ restricts from the preserved $\varphi_{a+1}(\gamma)$-tree to the epsilon input tree, giving VR at most $a$.
Conversely, for a VR bound $b$, put $\vartheta=\varphi_{b+2}(\gamma)$.
Since $\epsilon_\vartheta=\varphi_{b+1}(\vartheta)=\vartheta$, the VR estimate at parameter $\vartheta$ proves preservation of $\sur(\vartheta)$, giving BVR at most $b+1$.
These implications also show that ordinal boundedness is equivalent.
The restriction argument gives the one-sided partial estimate $VR(f,\gamma)\le BVR(f,\gamma)$ when the latter partial rank is ordinal; the converse estimate with $+1$ need not hold at the same parameter.
For example, put $H=\varphi_2(0)$ and $s=H\chi_{\ge\epsilon_0}$.
At parameter $0$, the level-$0$ test succeeds because its threshold is excluded, the level-$1$ test fails because $s(\epsilon_0)=H$, and all levels at least $2$ succeed.
Thus $BVR(s,0)=2$ but $VR(s,0)=0$, and the first-success index is $0$.
Globally $VR(s)=1$: it vanishes on $\sur(\epsilon_0)$, its output is below $\varphi_2(\gamma)$ for $\gamma>0$, and rank zero fails at $\gamma=1$.
Hence $BVR(s)=2$ by the bridge and its partial lower bound.
The final interplay remark distinguishes fixed-input growth estimates from preservation of invariant trees.

\medskip
\noindent\textbf{Characteristic functions (B068).}
Published Corollary~12, printed page~190 (PDF page~200), states:
\begin{quote}
Suppose $E$ is a Class definable by some quantifier free formula $\phi(x)$ where $\phi$ is a formula expressed in $\lang_{oring}\cup\mathcal G$ for some set of genetic functions $\mathcal G$ (including constant functions).
Then $VR(\chi_E)=VR(\phi)=VR(E)$.
\end{quote}
Here $VR$ has its original and current epsilon-input growth meaning.
The surrounding paragraph claims that the rank of $\chi_E$ is determined by the most complicated number in a term defining $E$; the $0/1$ output range contradicts that claim as well as the displayed equality.
Corollary~\ref{vrdefinablecharacteristcs} now gives $VR(\chi_E)=0$; the following lettered Corollary~\ref{cor:bvr-characteristic-functions} gives $BVR(\chi_E)=0$.
Every partial rank is also zero, because the outputs lie in $\{0,1\}$.
For $E=\{x:x\ge\epsilon_0\}$, the defining formula contains a constant of VR $1$, already refuting the original equality.
Syntactic formula rank is presentation-dependent and is not an intrinsic definable-Class rank.

\medskip
\noindent\textbf{Consequences and remaining obligations.}
The preserved valid original $VR$ statements retain their labels and are followed by new lettered BVR results.
Original-rank Lean declarations in \texttt{FV\_materials/B060} retain their original VR semantics and provenance; they are not kernel checks of the new $BVR$ statements.
Correction~5 remains the historical VR closure-cutoff repair.
Under the new $BVR$, a uniform bound $\alpha$ supplies the common invariant tree $\sur(\varphi_{\alpha+1}(\gamma))$, also when $\alpha=0$.
In this normalization $VR(f)=0$ if and only if $BVR(f)=0$, equivalently $f$ preserves every $\sur(\epsilon_\gamma)$.
The retained base construction uses the sufficient bounds in Revision~84.
Its former limit shortcut fails.
Corrections~78--81 and Theorem~\ref{equivuniformity} specify the individual constructions covered by Corollary~\ref{genebounds}.
Full-surreal Veblen-function calibration remains separate.
The calibration result now states its full-surreal length estimate as a hypothesis; the ordinal fixed-point calculation does not supply that hypothesis.
The surreal multiplication closure used here follows independently from van den Dries--Ehrlich, \cite{vdDEhr00}, Corollary~4.4, printed page~182 (PDF page~10); no disputed sharp product-length estimate is used.
This addition is not an attribution of those obligations to a cited external source.

Addendum~\ref{addendum:generalized-veblen-growth} develops the generalized Veblen growth profiles and their inclusion truth predicates.
This is additional material, not a further admission of an error in the accepted dissertation.
The results hold for general Class functions; for individual genetic adjunctions see Corollary~\ref{genebounds}.
Witness reflection requires its own argument.

\pagebreak

\subsection*{Correction 27: Higher-arity output cofinality}
\label{erratum:higher-arity-output-cofinality}

\noindent\textbf{Published location.}
Higher-arity Adjunction, steps 6--7, printed page~130 (PDF page~140), continued from step~5 on printed page~129 (PDF page~139).

\medskip
\noindent\textbf{Original language.}
Both Right-option comprehensions contain
\[
 \{f^R(\bar x):f^L\in R_f(\bar x^L,\bar x^R)\},
\]
which binds $f^L$ while evaluating $f^R$.
The displayed ``cofinality condition'' has antecedent
\[
 \left(\bigwedge_{i=1}^n y_i\le x_i\le y_i\right)
 \land\left(\bigvee_{i,j,k=1}^n y_j<x_i<z_k\right)
\]
and ends by evaluating the Right family at $[x]$ instead of $[\bar x]$.
The order-condition quantifier also omits the tuple bar from $x^{R^\prime}$.

\medskip
\noindent\textbf{Correction.}
The Right family must bind its own Right-option term.
In the revised notation, each selected Left or Right term is evaluated over only the predecessor slots occurring in its chosen presentation.
A term with no such slots contributes its value once; unused empty option sets do not erase it.
Canonical recursive calls must be justified in the coordinatewise simplicity order.
The resulting cut sides are sets of surreal values.
The manuscript now states this evaluation explicitly, instead of the two malformed comprehensions and their tuple-variable abbreviations.

For an ambient tuple bracket the corrected predicate is
\[
 \left(\bigwedge_{i=1}^n y_i\le x_i\le z_i\right)
 \land\left(\bigvee_{i=1}^n y_i<x_i<z_i\right).
\]
This predicate alone does not license each option term: a Left predecessor slot in coordinate $i$ requires $y_i<x_i$, and a Right predecessor slot requires $x_i<z_i$.
Current arguments in unused coordinates may remain unchanged.
For example, at $\bar x=(0,0)$ the ambient bracket $\bar y=(-1,0)$, $\bar z=(1,0)$ holds, but substituting $y_2=x_2=0$ as a Left predecessor in the addition term $x_1+v_2$ would give equality with $f(\bar x)$ instead of a strict Left inequality.

Once the canonical recursion defines $a=f(\bar x)$, let $C^-(a),C^+(a)$ be its canonical initial-segment option sets.
For every coordinatewise set representation $x_i=\game{A_i}{B_i}$, let $U,V$ be the evaluated Left and Right option sets.
Replace the old single gate by the two explicit requirements
\[
 U<a<V,
\]
\[
 \begin{aligned}
 &\forall\ell\in C^-(a)\ \exists u\in U\quad \ell\le u,\\
 &\forall r\in C^+(a)\ \exists v\in V\quad v\le r.
 \end{aligned}
\]
The first is betweenness; the second is output cofinality in the canonical representation of the output.
Thus $\game{U}{V}=a$ by Gonshor's Theorem~2.6.
Empty sides are covered by the displayed quantifiers.

\medskip
\noindent\textbf{Reason for the explicit set formulation.}
During this review, our own proposed correction raised a foundational question about how to formalize the global condition using Class quantification.
We therefore chose the more explicit construction with specified sets of representatives, evaluated option sets and cofinality in the canonical output cut.
This makes the objects and the cofinality requirements available for direct verification.
The question concerns our proposed formulation; we are not asserting that quantification with a Class restriction is itself illegitimate, or attributing this concern to an error in either primary source.

Once sufficient Veblen-rank bounds have been established for the admitted genetic functions, including any required ancestors and the relevant arities, appropriate invariant set truncations can provide local settings for these checks.
After the reduction of the global condition to those settings has been justified, the Class-quantified wording may serve as a tolerable shorthand, without repeating the explicit set construction in each application.
The general genetic rank bounds and this localization remain proof obligations.
Rank estimates do not themselves establish output cofinality or the stronger option-family uniformity equivalence.

\medskip
\noindent\textbf{Primary-source justification.}
Harry Gonshor, \emph{An Introduction to the Theory of Surreal Numbers}, LMS Lecture Note Series~110 (1986; digitally printed reissue 2008), \cite{Gonshor}, defines cofinality with nonstrict domination inequalities on printed page~9 (PDF page~18).
Theorem~2.6, printed page~10 (PDF page~19), separately assumes strict betweenness.
Theorems~2.8--2.9, printed pages~11--12 (PDF pages~20--21), identify the canonical cut and show that any representation of its value is cofinal in that canonical cut.
Theorems~3.2 and~3.5, printed page~15 and pages~18--19 (PDF page~24 and pages~27--28), prove arithmetic uniformity by checking the needed betweenness and output-cofinality properties.

Simon Rubinstein-Salzedo and Ashvin Swaminathan, \emph{Analysis on Surreal Numbers}, arXiv:1307.7392v3 (19 May 2015), \cite{R-SS}, Section~2.3, printed/PDF page~7, correctly bind $f^R$ in the unary adjunction display.
They supply neither the dissertation's higher-arity gate nor this general output-cofinality condition.
These locators refer to the local arXiv version, not the 2014 journal pagination described by the bibliography key.
The malformed tuple gate and Right binders here are dissertation errors; no such error is attributed to Gonshor or to the RSS adjunction formula.

\medskip
\noindent\textbf{Scope and consequences.}
This is the author-approved explicit higher-arity formulation of betweenness and output cofinality.
It proves representation independence of the value whenever the canonical recursion and evaluations are defined and the conditions hold.
It does not automatically verify those conditions for every admitted construction.
See Corrections~78 and~82 for the coordinate and evaluation rules and the distinction between the two notions of uniformity.
In particular, cofinality in the canonical output cut is not an assertion of mutual cofinality with every other presentation of its value.
The unary $VR/BVR$ inequalities for already-given total Class functions are unchanged.
No general genetic boundedness or model-theoretic conclusion is supplied by this correction.

\pagebreak

\subsection*{Correction 28: First Right option in the reciprocal recursion}
\label{erratum:reciprocal-right-option}

\noindent\textbf{Published location.}
Page 133 (PDF page 143), Section 3.1, ``Genetic Functions,'' the displayed recursion for the multiplicative inverse near the top of the page.

\medskip
\noindent\textbf{Original and corrected language.}
In the first Right option of the displayed cut for $y=1/x$, replace
\[
\frac{(1+x^L)y^L}{x^L}
\qquad\text{by}\qquad
\frac{1+(x^L-x)y^L}{x^L}.
\]

\noindent\textbf{Reason for the change.}
This is a dissertation transcription error.
Gonshor's division construction uses the equation $(a-a_i)b+a_i z=1$ and obtains $z=[1-(a-a_i)b]/a_i$.
Taking $a=x$, $a_i=x^L$ and $b=y^L$ gives the corrected option.
See Harry Gonshor, \emph{An Introduction to the Theory of Surreal Numbers}, LMS Lecture Note Series~110 (1986; digitally printed reissue 2008), \cite{Gonshor}, Chapter~3.C, ``Division,'' the construction preceding Theorem~3.7 and its explicit algebraic form on printed pages~22--23 (PDF pages~31--32).
Gonshor's formula is correct; no error is attributed to that source.

\medskip
\noindent\textbf{Consequences.}
This restores the intended reciprocal example, retaining its restriction to positive $x^L$ and omission of undefined divisions.
No theorem statement or proof is changed by this local transcription repair.

\pagebreak

\subsection*{Correction 29: Symbols and options in the arithmetic construction}
\label{erratum:arithmetic-construction-options}

\noindent\textbf{Published location.}
Pages 137--139 (PDF pages 147--149), the addition and multiplication parts of the proof of Proposition 11 in Section 3.1, ``Genetic Functions.''

\medskip
\noindent\textbf{Corrected notation and options.}
Correct the misplaced function symbols, subscripts and argument symbols: use $R_\sigma$, rather than $R_\nu$, in the addition construction; identify addition and negation with $\sigma$ and $\nu$; and use $\{id,\sigma,\nu\}$ as the available family when adjoining $\mu$.
The recursively adjoined symbol in multiplication's coefficient-ring display is $\mu$, rather than the copied $\sigma$.

For current arguments $(x,y)$, write
\[
T(a,b;x,y)=ay+xb-ab.
\]
The generic multiplication options, with the argument placements corrected, are
\[
\begin{aligned}
L_\mu&=\{T(v_1,v_2;x,y),T(w_1,w_2;x,y)\},\\
R_\mu&=\{T(v_1,w_2;x,y),T(w_1,v_2;x,y)\}.
\end{aligned}
\]
In particular, the second Right option in the preliminary display on page 138 duplicates the first.
Replace it by
\[
\mu(x^R,y)+\mu(x,y^L)-\mu(x^R,y^L).
\]

\noindent\textbf{Justification and consequences.}
These restore the standard multiplication options in Gonshor, \emph{An Introduction to the Theory of Surreal Numbers}, LMS Lecture Note Series~110 (1986; digitally printed reissue 2008), \cite{Gonshor}, Chapter~3.B, the multiplication definition on printed page~17 (PDF page~26).
Gonshor's formulas are correct.
The repaired proof makes admission explicit by selecting affine representatives in the existing option Ring: $T$ is obtained with $h=id$, $c_1=-ab$, $c_2=1$, $A=(b,a)$ and $c_3=0$.
The recursive $\mu$ notation then agrees with these representatives.
No enlargement of the term language or change to the proposition's arithmetic conclusion is required.

\pagebreak

\subsection*{Correction 30: Index in the generation union}
\label{erratum:generation-stage-union}

\noindent\textbf{Published location.}
Page 141 (PDF page 151), Section 3.2, ``Generations and ancestors,'' Definition 57, the opening stage-union display.

\medskip
\noindent\textbf{Original and corrected language.}
For $\alpha>0$, replace
\[
 S^\alpha=\bigcup_{\beta\in\alpha}S_0
 \qquad\text{by}\qquad
 S^\alpha=\bigcup_{\beta\in\alpha}S_\beta.
\]

\noindent\textbf{Reason and consequences.}
The summand's subscript is a transcription error.
The union collects earlier completed generations $S_\beta$ to form the pool $S^\alpha$ used in constructing the next stage.
Repeating $S_0$ would give only $S_0$ for every positive $\alpha$.
Retain the separate base clause $S^0=S_0$ and the restriction $\alpha>0$.
This restores the intended stage inclusion used in Proposition 12.

\pagebreak

\subsection*{Correction 31: Typo in the $A$-radical definition}
\label{erratum:a-radical-addend}

\noindent\textbf{Published location.}
Page 108 (PDF page 118), ``Preliminary: Real-algebraic Geometry,'' the definition of the $A$-radical.

\medskip
\noindent\textbf{Original and corrected language.}
In the defining condition for $\mathcal Q_A(I)$, replace
\[
 c^{2m}_a\in I
 \qquad\text{by}\qquad
 c^{2m}+a\in I.
\]

\noindent\textbf{Reason and consequences.}
This is a typographical error: the subscript $a$ was printed in place of the addend $+a$.
The correction restores the $A$-radical definition in Gilbert Stengle, \emph{A nullstellensatz and a positivstellensatz in semialgebraic geometry}, \emph{Mathematische Annalen} 207 (1974), 87--97, \cite[Definition~5, p.~88]{Stengle1974}.
This is PDF page~95 in the complete journal-volume scan; Lemma~1 begins on the same printed page.
Stengle's formula is correct and uses the same hypotheses on the commutative ring, ideal and subsemiring containing all squares.
This correction restores the intended defining condition.

\pagebreak

\subsection*{Correction 32: Superfluous star on the theory}
\label{erratum:theory-rank-superfluous-star}

\noindent\textbf{Published location.}
Page 222 (PDF page 232), the final equality in the proof of Proposition 33.

\medskip
\noindent\textbf{Original and corrected language.}
Replace
\[
 VR(T_\mathcal{G}^*)=VR(\mathcal{G}^*)
\]
by
\[
 VR(T_\mathcal{G})=VR(\mathcal{G}^*).
\]
Here $VR$ is the dissertation's original output-growth rank, now called Veblen rank.
The active manuscript uses the same notation and therefore writes the corrected equality as $VR(T_\mathcal{G})=VR(\mathcal{G}^*)$.

\noindent\textbf{Reason and consequences.}
The star on $T_\mathcal{G}$ is a typographical error.
The defined theory is $T_\mathcal{G}$, and the proposition statement and preceding inequalities concern that theory.
The star on the generated term family $\mathcal{G}^*$ retains its defined meaning.
This correction makes the concluding equality agree with the proposition statement.

\pagebreak

\subsection*{Correction 33: Characteristic-function membership}
\label{erratum:characteristic-term-closure}

\noindent\textbf{Published location.}
Pages 222--223 (PDF pages 232--233), Lemma 16 and its proof; the characteristic-function display is on page 223 (PDF page 233).

\medskip
\noindent\textbf{Corrected statement and formula.}
Added the missing unit-step hypothesis for the characteristic-function assertion: let $\mathcal G$ contain $U$, where $U(x)=0$ for $x<0$ and $U(x)=1$ for $x\ge0$.
Assume explicitly that $\mathcal G^*$ contains the unary functions interpreted by all finite well-typed terms in its function symbols and the ordered-ring operations.
Parameters must be fixed and named, with their constant functions already in $\mathcal G^*$.
Under these hypotheses, every quantifier-free definable class $E$ in this language has $\chi_E\in\mathcal G^*$.

In the zero-set display, correct the denominator typo:
\[
 \game{\cfrac{-t(x)^2}{1-t(x)^2}}{}
 \qquad\text{becomes}\qquad
 \game{\cfrac{-t(x)^2}{1+t(x)^2}}{}=U(-t(x)^2).
\]
The corrected denominator is positive.
The cut is $1$ when $t(x)=0$ and $0$ otherwise; the equality with $U(-t(x)^2)$ is equality of values, rather than literal substitution in the defining cut for $U$.

\noindent\textbf{Reason and consequences.}
Genetic constructibility by a new cut does not by itself imply membership in a previously generated term family.
The added hypotheses supply that membership by composition.
Replace the proof's unsupported reduction of every quantifier-free formula to one zero equation by induction on formulas: for terms $s,t$, use $U(-(s-t)^2)$ for equality and $1-U(s-t)$ for strict inequality, then use the usual $0/1$ arithmetic for Boolean operations.
The generator condition $U\in\mathcal G$ is sufficient; it is not asserted to be necessary.

This correction concerns the characteristic-function assertion.
The original further assertions about the cutoff $E_0$, extrema and isolated points are withdrawn in their original generality and require a separate repair with additional hypotheses.
No such conclusions are asserted by the corrected lemma.
The full-term assumption is local to this lemma; the typed closure in Correction~79 now supplies it.
See Revisions~84--85 for the separate base and transfer questions.

\pagebreak

\subsection*{Correction 34: Increment in the epsilon recursion}
\label{erratum:epsilon-left-increment}

\noindent\textbf{Published location.}
Page 189 (PDF page 199), Section 6.1, Definition 67 continued from page 188 (PDF page 198).

\medskip
\noindent\textbf{Original and corrected language.}
In the Left options of the displayed definition of $\epsilon(a)$, replace
\[
 \omega_n\bigl(\epsilon(a^L+1)\bigr)
 \qquad\text{by}\qquad
 \omega_n\bigl(\epsilon(a^L)+1\bigr).
\]

\noindent\textbf{Reason and consequences.}
The $+1$ was misplaced inside the recursive argument.
At $a=1$, whose canonical Left option is $0$, the original term invokes $\epsilon(1)$ while defining $\epsilon(1)$.
The corrected term first evaluates $\epsilon$ at the simpler argument $a^L$, then adds $1$.
This restores the corresponding term in Harry Gonshor, \emph{An Introduction to the Theory of Surreal Numbers}, LMS Lecture Note Series~110 (1986; digitally printed reissue 2008), \cite{Gonshor}, Chapter~9.A, the epsilon definition immediately before Theorem~9.1, printed page~122 (PDF page~131 in the full local copy).
Gonshor's formula is correct; this is a dissertation transcription error.
The correction concerns this recursive option; reconciliation of the first Left seed with Gonshor remains under separate review.

\pagebreak

\subsection*{Correction 35: Summation index in the Taylor polynomial}
\label{erratum:taylor-truncation-index}

\noindent\textbf{Published location.}
Page 191 (PDF page 201), Section 6.3, Definition 72, the opening definition of $[x]_n$.

\medskip
\noindent\textbf{Original and corrected language.}
Replace
\[
 [x]_n:=\sum_{i\le n}\frac{x^n}{n!}
 \qquad\text{by}\qquad
 [x]_n:=\sum_{i\le n}\frac{x^i}{i!}.
\]
Here $i$ ranges over the natural numbers $0,\ldots,n$.

\noindent\textbf{Reason and consequences.}
This is a typographical error in the summand's exponent and factorial index.
The original expression repeats $x^n/n!$
instead of forming the Taylor polynomial $1+x+\cdots+x^n/n!$; at $n=1$ it gives $2x$ instead of $1+x$.
The correction restores the notation in Harry Gonshor, \emph{An Introduction to the Theory of Surreal Numbers}, LMS Lecture Note Series~110 (1986; digitally printed reissue 2008), \cite{Gonshor}, Chapter~10.A, the definition of $[x]_n$ on printed page~144 (PDF page~153 in the full local copy).
Gonshor's formula is correct.
Every occurrence of $[x]_n$ in the ensuing exponential recursion uses this corrected polynomial.
See Correction~117 for the positivity conditions on the options.

\pagebreak

\subsection*{Correction 36: Exponent and source reference for the $g$-recursion}
\label{erratum:g-recursion-exponent-citation}

\noindent\textbf{Published locations.}
Page 193 (PDF page 203), the paragraph introducing Theorem 56; page 194 (PDF page 204), the opening identity in its proof.

\medskip
\noindent\textbf{Original and corrected language.}
In the introductory paragraph, replace the reference to Gonshor's ``Theorem 10.13'' by ``Theorem 10.11.''
In the proof, replace
\[
 \exp(\omega^x)=\omega^{g(x)}
 \qquad\text{by}\qquad
 \exp(\omega^x)=\omega^{\omega^{g(x)}}\qquad(x>0).
\]

\noindent\textbf{Reason and consequences.}
These are dissertation transcription errors.
The outer $\omega$ exponent was omitted from the exponential identity.
For example, $g(1)=1$ and $\exp(\omega)=\omega^\omega$, whereas the original display would give only $\omega$.
The auxiliary function $G(a)=\omega^{g(a)}$ used later in the proof is the exponent in $\exp(\omega^a)=\omega^{G(a)}$ and retains its stated meaning.

The corrected identity and recursion are in Harry Gonshor, \emph{An Introduction to the Theory of Surreal Numbers}, LMS Lecture Note Series~110 (1986; digitally printed reissue 2008), \cite{Gonshor}, Theorem~10.11, printed pages~169--170 (PDF pages~178--179 in the full local copy); the example $g(1)=1$ is on printed page~170.
Gonshor assumes a positive input and omits zero from the recursive Left arguments to $g$.
His Theorem~10.13, printed page~173 (PDF page~182), instead gives the generalized linearity of $\exp$.
Both source statements are correct.
This correction restores the opening identity and the source locator for Theorem 56; the separate auxiliary-letter mismatch later in the proof remains under review.

\pagebreak

\subsection*{Correction 37: Parentheses in the logarithm recursion}
\label{erratum:log-recursion-parentheses}

\noindent\textbf{Published location.}
Page 200 (PDF page 210), Definition 73, the opening recurrence for $\log\circ\omega$.

\medskip
\noindent\textbf{Corrected language.}
In the first Left and both Right option families, move the corrections $+n$, $-n$ and $+\omega^{(x-x^L)/n}$ outside their respective logarithms.
Writing $F(x)=\log(\omega^x)$, the corrected recurrence is
\[
 F(x)=\game{
  \begin{gathered}
   F(x^L)+n,\\
   F(x^R)-\omega^{(x^R-x)/n}
  \end{gathered}
 }{
  \begin{gathered}
   F(x^R)-n,\\
   F(x^L)+\omega^{(x-x^L)/n}
  \end{gathered}
 }.
\]
Here $n$ runs through all positive integers, as in the original definition.

\noindent\textbf{Reason and consequences.}
These are misplaced-parenthesis transcription errors.
For example, at $x=-1=\game{}{0}$ and $n=1$, the original first Right family asks for $\log(\omega^0-1)=\log(0)$, which is undefined.
The corrected option is $\log(\omega^0)-1=-1$.
Each logarithm in the corrected recursion is evaluated at a positive monomial; the additive corrections are taken afterward.

The four option families now match Harry Gonshor, \emph{An Introduction to the Theory of Surreal Numbers}, LMS Lecture Note Series~110 (1986; digitally printed reissue 2008), \cite{Gonshor}, Chapter~10.A, the logarithm definition on printed page~161 (PDF page~170 in the full local copy).
Gonshor's formula is correct.
Well-definedness is established in Theorem~10.8 on printed page~162 (PDF page~171), and logarithm uniformity in Lemma~10.1 on printed pages~170--171 (PDF pages~179--180).
This correction restores the recurrence used in the later uniformity discussion; the manuscript's genetic-admission and rank arguments remain separate obligations.

\pagebreak

\subsection*{Correction 38: Real coefficients in the logarithm formula}
\label{erratum:log-normal-form-coefficients}

\noindent\textbf{Published location.}
Page 201 (PDF page 211), Definition 74, the final sum in the normal-form expression for $\log(\omega^a)$.

\medskip
\noindent\textbf{Original and corrected language.}
For $a=\sum_{i<\alpha}\omega^{a_i}r_i$, replace
\[
 \log(\omega^a)=\sum_{i<\alpha}\omega^{h(a_i)}
 \qquad\text{by}\qquad
 \log(\omega^a)=\sum_{i<\alpha}\omega^{h(a_i)}r_i.
\]
The input coefficients $r_i\in\R^\times$ must be retained.

\noindent\textbf{Reason and consequences.}
This is an omitted-coefficient transcription error.
For example, $a=2=\omega^0\cdot2$ gives $\log(\omega^2)=2\log(\omega)=2\omega^{h(0)}$; the original final sum gives only $\omega^{h(0)}$.

The correction follows from Harry Gonshor, \emph{An Introduction to the Theory of Surreal Numbers}, LMS Lecture Note Series~110 (1986; digitally printed reissue 2008), \cite{Gonshor}: Theorem~10.12 and the following definition of $h$, printed pages~171--172 (PDF pages~180--181 in the full local copy), together with Theorem~10.13, printed pages~173--175 (PDF pages~182--184).
These source formulas correctly retain the real coefficients.
Indeed, set $b=\sum_{i<\alpha}\omega^{h(a_i)}r_i$.
Since $h(a_i)>0$ and $g(h(a_i))=a_i$, Theorem~10.13 gives
\[
 \exp(b)=\omega^{\sum_{i<\alpha}\omega^{g(h(a_i))}r_i}
         =\omega^a.
\]
As $h$ is increasing, the transformed exponents retain their normal-form order.
Taking $\log$ therefore yields the corrected sum.
This correction restores the final logarithm formula; it adds no genetic-admission or rank claim.

\pagebreak

\subsection*{Correction 39: Overloaded leading-exponent notation}
\label{erratum:conway-index-ressayre-exponent}

\noindent\textbf{Published locations.}
Page 52 (PDF page 62), Definition 27 and Remark 9; page 200 (PDF page 210), the factorization in Definition 73; and the Conway-leader definition and passing passages beginning on page 229 (PDF page 239), Section 9.1.

\medskip
\noindent\textbf{Explanation and corrected convention.}
The Krull-valuation symbol $\ell$ was overloaded.
Its earlier definition uses the Ressayre exponent, namely the logarithm of the leading monomial (so $-\ell$ is the Krull valuation).
The later factorization and Conway-leader passages instead intended the leading exponent of $\omega$.
For a nonzero Conway normal form $x=\sum_{i<\alpha}\omega^{a_i}r_i$, distinguish these maps by
\[
 \operatorname{ind}(x)=a_0,
 \qquad
 \ell(x)=\log(\omega^{a_0}).
\]
Thus the leading monomial is $\omega^{\operatorname{ind}(x)}=\exp(\ell(x))$.
For $x>0$, the intended factorization and logarithm decomposition are
\[
 \begin{aligned}
 x&=\omega^{\operatorname{ind}(x)}r_0(1+\epsilon),\\
 \log(x)&=\log(\omega^{\operatorname{ind}(x)})
          +\log(r_0)+\log(1+\epsilon).
 \end{aligned}
\]
For example, $\operatorname{ind}(\omega)=1$, whereas $\ell(\omega)=\log(\omega)\ne1$.
The notation $\operatorname{ind}$ is also used consistently for the intended Conway leader in the later passing passages and the current revision's $T_{\exp,\omega}$ description.
The earlier Ressayre notation is retained.

\noindent\textbf{Sources and consequences.}
The conventions agree with Berarducci and Mantova, \emph{Surreal numbers, derivations and transseries}, arXiv:1503.00315v3 (30 July 2015), \cite{BM00}, Section~3.2, Definition~3.6, printed/PDF page~14, and with Gonshor, \emph{An Introduction to the Theory of Surreal Numbers}, LMS Lecture Note Series~110 (1986; digitally printed reissue 2008), \cite{Gonshor}, the definition of $\operatorname{ind}$ on printed pages~168--169 (PDF pages~177--178 in the full local copy).
Both sources are correct; the overload arose in our notation.
This repair distinguishes the intended maps.
Revision~118 gives the defining formula for the Conway exponent in Section~\ref{Texpomega}.

\pagebreak

\subsection*{Correction 40: Initial value of the $\kappa$ map}
\label{erratum:kappa-zero-value}

\noindent\textbf{Published location.}
Page 205 (PDF page 215), Remark 32 following Definition 77.

\medskip
\noindent\textbf{Original and corrected language.}
Replace
\[
 \kappa(0)=\omega(0)
 \qquad\text{by}\qquad
 \kappa(0)=\omega.
\]

\noindent\textbf{Reason and consequences.}
The extra argument $(0)$ is a typographical error.
The manuscript's $\omega$ map has $\omega(0)=\omega^0=1$, whereas the defining cut for $\kappa(0)$ has the countable Left set $\{\exp_n(0):n\in\N\}$ and empty Right side.
Those finite real values are cofinal with $\N$, so the cut has value $\omega$.
This agrees with Berarducci and Mantova, \emph{Surreal numbers, derivations and transseries}, arXiv:1503.00315v3 (30 July 2015), \cite{BM00}, Section~5.3, Definition~5.21 and Remark~5.22, printed/PDF page~29.
Their statement is correct; this is a dissertation typo.
The adjacent value $\kappa(1)=\epsilon_0$ is retained.

\pagebreak

\subsection*{Correction 41: Leibniz rule for surreal derivations}
\label{erratum:surreal-derivation-leibniz}

\noindent\textbf{Published location.}
Page 212 (PDF page 222), item 1 in the definition of a surreal derivation.

\medskip
\noindent\textbf{Original and corrected language.}
Replace
\[
 D(xy)=D(x)+D(y)
 \qquad\text{by}\qquad
 D(xy)=xD(y)+yD(x).
\]

\noindent\textbf{Reason and consequences.}
The multiplicative factors in the Leibniz rule were omitted in transcription.
The printed identity, evaluated at $y=0$, forces $D(x)=0$ for every $x$, contrary to the stated real constant field and H-field positivity.
The corrected identity restores the intended definition and agrees with the product rule stated later in the same subsection.
Berarducci and Mantova, \emph{Surreal numbers, derivations and transseries}, arXiv:1503.00315v3 (30 July 2015), \cite{BM00}, Definition~6.1(1), printed/PDF page~30 (also Theorem~A(1), printed/PDF page~2), give the correct rule.
This is a dissertation typo, not an error in that source.
No other derivation axiom or proof is changed by this correction.

\pagebreak

\subsection*{Correction 42: Specialized pre-derivative formula}
\label{erratum:pre-derivative-specialization}

\noindent\textbf{Published location.}
Page 213 (PDF page 223), Definition 80.

\medskip
\noindent\textbf{Correction and justification.}
Restore the minus sign before the double sum in the specialization at $\lambda=\kappa(-\alpha)$, so that
\[
 \partial_{\mathbb L}(\lambda)
 =\exp\left(-\sum_{\beta<\alpha}\sum_{i=1}^{\infty}
 \log^{(i)}(\kappa(-\beta))\right).
\]
Cancellation removes only the terms indexed by $\alpha$; the remaining terms retain their minus sign.
In the following normalization, replace $\partial_{\mathbb L}(\omega(0))$ by $\partial_{\mathbb L}(\omega)$:
\[
 \partial_{\mathbb L}(\omega)=\partial_{\mathbb L}(\kappa(0))=1.
\]
Here $\kappa(0)=\omega$, whereas the manuscript's omega-map has $\omega(0)=1$.
These corrections agree with Berarducci and Mantova, \emph{Surreal numbers, derivations and transseries}, arXiv:1503.00315v3 (30 July 2015), \cite{BM00}, Definition~6.7 and Remark~6.8, printed/PDF page~32.
Both errors are dissertation transcription errors, not errors in that source.
The correction restores the stated specialized values; the general defining formula is unchanged.

\pagebreak

\subsection*{Correction 43: Path space in the summability induction}
\label{erratum:shifted-path-space}

\noindent\textbf{Published locations.}
Pages 216--217 (PDF pages 226--227), the shifted-path step in the proof of path-derivative summability.

\medskip
\noindent\textbf{Correction and justification.}
For the shifted paths $Q_j(n)=P_j(n+1)$, replace the asserted membership $Q_j\in\mathcal P(x)$ by $Q_j\in\mathcal P(\gamma)$, and state this membership in both induction cases.
Indeed, the preceding argument shows that $Q_j(0)=P_j(1)$ is a term of $\gamma$.
Use $m'$ for the least integer such that $Q_j(m')\ne Q_k(m')$ for some $j,k$, reserving $r$ for the real coefficient in $r\exp(\gamma)$.
When $NR(\gamma)=\alpha$, we have $m'=m-1$.
The final induction step therefore uses either $NR(\gamma)<\alpha$, or $NR(\gamma)=\alpha$ and $m'<m$, and concludes that no such sequence exists in $\mathcal P(\gamma)$.
Replace the malformed final path-space notation by $\mathcal P(\gamma)$ and correct ``suchh'' to ``such''.

These corrections agree with Berarducci and Mantova, \emph{Surreal numbers, derivations and transseries}, arXiv:1503.00315v3 (30 July 2015), \cite{BM00}, Proposition~6.20, proof on printed/PDF page~35.
The source uses the correct path space and a separate integer index; these are dissertation transcription errors.
This local correction restores the intended shifted-path induction step without changing the summability theorem.

\pagebreak

\subsection*{Correction 44: Parameters and intervals in strong tameness}
\label{erratum:strong-tameness-parameters}

\noindent\textbf{Published location.}
Pages 181--182 (PDF pages 191--192), Definition 64, strong-tameness clause.

\medskip
\noindent\textbf{Correction and justification.}
The definition quantifies the parameter tuple $\bar e$ and threshold $d$, whereas the two displayed alternatives incorrectly use $\bar d$ and $c$.
Use the quantified parameters in both alternatives, and replace the second interval $(\zeta_0,\zeta_{i+1})$ by $(\zeta_i,\zeta_{i+1})$:
\[
 \begin{gathered}
 \forall x\in(\zeta_i,\zeta_{i+1}),\quad f(x,\bar e)>d
 \qquad\text{or}\\
 \forall x\in(\zeta_i,\zeta_{i+1}),\quad f(x,\bar e)<d.
 \end{gathered}
\]
The sign test is on each individual partition interval.
The strict inequalities and the constant-function exception are retained.
This agrees with Antongiulio Fornasiero, \emph{Recursive definitions on surreal numbers}, arXiv:math/0612234v1 (9 December 2006), \cite{Fornasiero2006RecursiveDO}, Definition~3.13, printed/PDF page~12.
The source has consistent parameters and intervals; these are dissertation transcription errors.
This correction repairs the definition only; it does not establish the following Theorem 54 asserting strong tameness of every entire genetic function.
See Correction~105 for a counterexample.

\pagebreak

\subsection*{Correction 45: Input in the lambda-rank lower bound}
\label{erratum:lambda-lower-bound-input}

\noindent\textbf{Published location.}
Page 208 (PDF page 218), opening sentence of the proof of Proposition 31.

\medskip
\noindent\textbf{Correction and justification.}
Replace $\lambda(2)=\epsilon_0$ by $\lambda(\omega)=\epsilon_0$, consistently with the preceding Remark 33.
This is the intended witness for $VR(\lambda,0)\ge1$: the input has birthday $\iota(\omega)=\omega<\epsilon_0$, while the output has birthday $\iota(\epsilon_0)=\epsilon_0$ and thus fails the strict rank-zero output cutoff.
Berarducci and Mantova, \emph{Surreal numbers, derivations and transseries}, arXiv:1503.00315v3 (30 July 2015), \cite{BM00}, Remark~5.18, printed/PDF page~28, give $\lambda_n=\exp_n(\omega)$ for $n\in\N$.
In particular $\lambda(2)=\exp(\exp(\omega))$, not $\epsilon_0$.
The incorrect input is a dissertation typo, not an error in that source.
For the full rank calculation see \hyperref[erratum:atomic-lambda-ranks]{Correction~126} below.

\pagebreak

\subsection*{Correction 46: Argument separator in the option axiom}
\label{erratum:option-axiom-separator}

\noindent\textbf{Published location.}
Page 220 (PDF page 230), Definition 83, second bullet.

\medskip
\noindent\textbf{Correction and justification.}
Replace $g^R(x,yz)$ by $g^R(x,y,z)$.
The comma separating the second and third arguments was omitted: the Right option receives the same three arguments as the Left option in this displayed unary axiom.
The corrected sentence is
\[
 \forall xyz\bigl(y<x<z\rightarrow
 g^L(x,y,z)<g(x)<g^R(x,y,z)\bigr).
\]
This is a local dissertation transcription error.
The separator correction repairs the displayed syntax; the general finite-arity framework and the model-theoretic consequences of the axiom scheme require separate review.

\pagebreak

\subsection*{Correction 47: Comparability-class qualifier}
\label{erratum:comparability-class-qualifier}

\noindent\textbf{Published location.}
Page 50 (PDF page 60), Theorem 6(1).

\medskip
\noindent\textbf{Correction and justification.}
For every $a\in\sur$, $\omega(\omega(a))$ is the representative of minimal length \emph{in its comparability class}, rather than in the entire Class $\sur_{>0}^{\gg1}$.
Restore that qualifier, remove the unmatched parentheses, and make the positive-integer witness explicit:
\[
 \forall x,y\in\sur_{>0}^{\gg1},\quad
 x\sim_{comp}y\iff
 \exists n\in\N_{>0}\;\bigl(x^n\ge y\ge x^{1/n}\bigr).
\]
The positive-integer restriction avoids division by zero in $1/n$.
Retain the following reciprocal convention $x\sim_{comp}1/x$.
The comparability-class qualifier occurs in Salma Kuhlmann and Micka\"el Matusinski, \emph{The exponential-logarithmic equivalence classes of surreal numbers}, arXiv:1203.4538v1 (20 March 2012), \cite{2012arXiv1203.4538K}, Proposition~2.5(1), printed/PDF page~4.
The omission is a dissertation wording defect; no error in the source's qualifier is asserted.
This correction leaves the second part of the theorem and its normal-form coefficient correction unchanged.

\pagebreak

\subsection*{Correction 48: Infimum on the second upper endpoint}
\label{erratum:one-sided-limit-infimum}

\noindent\textbf{Published location.}
Page 81 (PDF page 91), proof of Lemma 4(3).

\medskip
\noindent\textbf{Correction and justification.}
Replace $\max\{\inf S_1,S_2\}$ by $\max\{\inf S_1,\inf S_2\}$ in the displayed endpoint equality.
The infimum operator on the second upper endpoint was omitted.
Here $S_2$ is an upper Class, whereas the maximum compares its endpoint $\inf S_2$ with $\inf S_1$, consistently with the subsequent lines of this proof.
This is a local dissertation notation error.
The correction leaves the lemma statement and surrounding case argument unchanged; it does not establish the validity of that argument.

\pagebreak

\subsection*{Correction 49: Argument in the generation definition}
\label{erratum:generation-argument}

\noindent\textbf{Published location.}
Page 142 (PDF page 152), Definition 57, sentence defining $\gimel(f)$.

\medskip
\noindent\textbf{Correction and justification.}
Replace ``$g\in S_\alpha$'' by ``$f\in S_\alpha$'' in that sentence.
The least generation index for the argument $f$ must test membership of $f$; the printed $g$ is unbound in this clause.
This is a local dissertation variable typo.
Existence of generations and the separate generation/supremum issue remain independent obligations; this substitution changes neither the construction of the stages nor those further claims.

\pagebreak

\subsection*{Correction 50: First Left seed of the epsilon recursion}
\label{erratum:epsilon-left-seed}

\noindent\textbf{Published location.}
Page 189 (PDF page 199), Definition 67 continuation.

\medskip
\noindent\textbf{Correction and justification.}
Replace the first Left family $\omega_n(a)$ by $\omega_n(1)$ and specify $n\in\N_{>0}$ in the epsilon recursion.
Together with the previously corrected placement of $+1$, the formula is
\[
 \epsilon(a):=\game{\omega_n(1),\omega_n(\epsilon(a^L)+1)}
 {\omega_n(\epsilon(a^R)-1)},\qquad n\in\N_{>0}.
\]
This agrees with Harry Gonshor, \emph{An Introduction to the Theory of Surreal Numbers}, LMS Lecture Note Series 110 (1986; digitally printed reissue 2008), \cite{Gonshor}, Chapter~9.A, the definition immediately before Theorem~9.1, printed page~122 (PDF page~131 in the full local copy).
The source uses the constant seed $1$ and positive integer indices; this is a dissertation transcription error.

The wrong seed fails at an ordinal $\zeta$ with $\epsilon_\zeta=\zeta$.
Such fixed points are discussed by Gonshor on printed page~121 (PDF page~130).
Since $\omega^\zeta=\zeta$, every $\omega_n(\zeta)=\zeta$, so the erroneous Left family contains the intended output itself and forces the cut strictly above it.
This correction preserves the earlier $+1$ repair and does not establish any independent higher-Veblen length or genetic-presentation claim.

\pagebreak

\subsection*{Correction 51: Auxiliary symbol in the g-recursion proof}
\label{erratum:g-recursion-auxiliary-symbol}

\noindent\textbf{Published location.}
Page 194 (PDF page 204), Theorem 56 proof, displayed auxiliary recurrence.

\medskip
\noindent\textbf{Correction and justification.}
In the second cut replace $rf(a_L)+na$ and $sf(a_R)$ by $rG(a_L)+na$ and $sG(a_R)$, respectively.
The display becomes
\[
 G(a):=\game{rG(a_L)+na}{sG(a_R)}
 =\game{0,rG(a_L)+na}{sG(a_R)}.
\]
The auxiliary function is denoted $G$ throughout this proof, with $G(a)=\omega^{g(a)}$ for positive $a$ and $G(0)=0$; no alias $f$ is introduced.
Gonshor, \emph{An Introduction to the Theory of Surreal Numbers}, LMS Lecture Note Series 110 (1986; digitally printed reissue 2008), \cite{Gonshor}, printed page~169 (PDF page~178 in the full local copy), uses $f$ consistently for the auxiliary function in the argument leading to Theorem~10.11.
The dissertation retained the source letter in one cut after adopting $G$ elsewhere.
This symbol repair preserves the earlier exponential-identity correction and does not settle independent cofinality or domain obligations.

\pagebreak

\subsection*{Correction 52: Unmasked drafting comment}
\label{erratum:unmasked-supremum-comment}

\noindent\textbf{Published location.}
Page 184 (PDF page 194), Remark 28.

\medskip
\noindent\textbf{Correction and explanation.}
Delete Remark 28 from the printed text.
Its sole sentence reads:
\begin{quote}
The second item is equivalent to saying that in each set $A_\gamma\cap(a,b)$, either the function attains its supremum
\end{quote}
This unfinished sentence was a drafting comment that should have been masked.
It is retained as a nonprinting comment in the revision source; no mathematical completion is supplied.
The surrounding propositions are unchanged, and their independent supremum-construction obligations remain under review.

\pagebreak

\subsection*{Correction 53: Extra inequality signs in the conclusion}
\label{erratum:conclusion-sup-property-inequalities}

\noindent\textbf{Published location.}
Page 225 (PDF page 235), two set-builders following Conjecture 3.

\medskip
\noindent\textbf{Correction and justification.}
In both displays replace $a<x<b<$ by $a<x<b$.
The final $<$ before the conjunction is an extra typographical sign.
The corrected classes are
\[
 \{x\in\sur:a<x<b\land f(x,\bar d)\le c\},
\]
\[
 \{x\in\sur:a<x<b\land f(x,\bar d)\ge c\}.
\]
For the separate mathematical question about these level classes see Correction~99.

\pagebreak

\subsection*{Correction 54: Ehrlich simplicity and canonical options}
\label{erratum:ehrlich-simplicity-canonical-options}

\noindent\textbf{Published location.}
Page 46 (PDF page 56), Section 2.2, ``Preliminary: Universal Embedding,'' Definition 21 continuation, the simplicity and canonical-representation sentences following the birthday definition.

\medskip
\noindent\textbf{Original language.}
\begin{quote}
We say $x$ is \textbf{simpler than} $y$ if the least $\alpha$ such that $x\in\sur_\alpha$ is less than the least $\beta$ such that $y\in\sur_\beta$.
\end{quote}
The following sentence describes the positions defining $G$ as its canonical representation using only betweenness and this birthday comparison.

\medskip
\noindent\textbf{Correction.}
Retain the birthday definition, but use Ehrlich's tree simplicity:
\begin{quote}
For surreal numbers $x,y$, write $x<_s y$, and say that $x$ is \textbf{simpler than} $y$, precisely when $x$ is a predecessor of $y$ in the surreal number tree.
In the sign-sequence realization, this means that $x$ is a proper initial segment of $y$.
Consequently, $\iota(x)<\iota(y)$, but the converse does not hold.
\end{quote}
Specify the canonical sign-sequence representation by the sets
\[
 \begin{gathered}
 L_s(G)=\{a\in\sur:a<_s G\land a<G\},\quad
 R_s(G)=\{a\in\sur:a<_s G\land G<a\},\\
 G=\left\{L_s(G)\mid R_s(G)\right\}.
 \end{gathered}
\]
Both option families are sets, indexed by ordinals below $\iota(G)$.

\medskip
\noindent\textbf{Justification and source distinction.}
The intended definition is Philip Ehrlich's tree order in \emph{Conway names, the simplicity hierarchy and the surreal number tree}, \emph{Journal of Logic \& Analysis} 3:1 (2011), \cite{Ehr02}, Section 2, printed pages 4--5 (PDF pages 4--5).
The option sets are his $L_s,R_s$ from the Notational Conventions on page 5; the cut identity is Proposition 2.3(i), printed page 6 (PDF page 6).
For example, $-1$ has birthday $1$ and $2$ has birthday $2$, but the sign sequence $(-)$ is not a proper initial segment of $(++)$.
Ehrlich also explicitly distinguishes Conway's weaker birthday-based convention in footnote 4, printed page 7 (PDF page 7).
That convention is not itself erroneous; the dissertation substituted it for the intended Ehrlich tree relation.
This is not an error attributed to Ehrlich.

\medskip
\noindent\textbf{Consequences.}
The correction agrees with the Introduction and Clarification 9.
It leaves the birthday function and birthday-defined truncations unchanged.
Arbitrary representations and evaluated recursive option families need not be canonical sign-sequence representations.
This correction does not by itself prove representation independence, output-option cofinality, strictness of truncation relations, or the later rank and model-theoretic claims; their independent repair obligations remain open.

\pagebreak

\subsection*{Correction 55: Discrete order in the omnific-integer maximality claim}
\label{erratum:omnific-integer-discrete-maximality}

\noindent\textbf{Published location.}
Page 46 (PDF page 56), Section 2.2, Definition 22, footnote 1.

\medskip
\noindent\textbf{Original language.}
\begin{quote}
$\Oz$ is of great interest, as $\Oz$ is a maximal integral domain such that $Frac(\Oz)=\sur$, see \cite{ONAG} for further details.
\end{quote}

\medskip
\noindent\textbf{Correction.}
Restore the missing discrete-order qualification and specify the ambient field:
\begin{quote}
$\Oz$ is a maximal discretely ordered subring of $\sur$, and its fraction field is $\sur$.
\end{quote}
Here maximality is under inclusion, with the order inherited from $\sur$; discrete order means that $1$ is the least positive element.

\medskip
\noindent\textbf{Justification and source distinction.}
Without the qualification, $\Oz[1/2]$ is a strictly larger integral domain with the same fraction field.
With the qualification, maximality follows from the integer-part property: for every $x\in\sur$ there is $z\in\Oz$ with $z\le x<z+1$.
If a subring strictly containing $\Oz$ contains $x\notin\Oz$, then it also contains $x-z$, with $0<x-z<1$, and hence is not discretely ordered.

Philip Ehrlich and Elliot Kaplan, \emph{Number Systems with Simplicity Hierarchies: A Generalization of Conway's Theory of Surreal Numbers II}, \cite{Ehr05}, Section 6.2, describe $\Oz$ as the canonical integer part of $\sur$.
We use arXiv:\allowbreak 1512.04001v1 (13 December 2015), printed page 14 (PDF page 14).
Their Theorem 3 further characterizes the discrete \emph{initial} subdomains of $\sur$ as precisely the initial subdomains of $\Oz$.
The maximality assertion here follows from the integer-part property without imposing initiality on the larger subring.
The omitted qualifier is corrected in the dissertation; no erroneous claim is attributed to Conway or to Ehrlich--Kaplan.

\medskip
\noindent\textbf{Consequences.}
The omnific-integer definition and fraction-field identity are retained.
This is a local repair of the footnote and does not assert maximality among unrestricted integral domains or change any subsequent theorem.

\pagebreak

\subsection*{Correction 56: Purely infinite numbers}
\label{erratum:purely-infinite-support}

\noindent\textbf{Published location.}
Page 51 (PDF page 61), Section 2.3, the paragraph defining $\mathbb J$ immediately before Definition 26.

\medskip
\noindent\textbf{Original language and revision distinction.}
The paragraph calls $\mathbb J$ the non-unital ring of ``infinite surreal numbers'' and gives the support condition that every monomial is infinite.
The published display then equates it with $\sur^{>0}\cup\{0\}$; the pre-repair active revision instead displays $\sur^{\gg1}\cup\{0\}$.
Neither equality is correct.

\medskip
\noindent\textbf{Correction.}
Restore ``purely infinite'' and retain only the support-based definition:
\begin{quote}
Let $\mathbb J\subset\sur$ denote the non-unital Class ring of \textbf{purely infinite surreal numbers}.
These are precisely the surreal numbers all of whose support monomials are infinite:
\[
 \mathbb J:=\{a\in\sur:\forall y\in S(a)\ \exists z>0\ (y=\omega(z))\}.
\]
In particular, $0\in\mathbb J$, since its support is empty.
Purely infinite numbers may have either sign; an infinite number need not be purely infinite, as $\omega+1$ shows.
\end{quote}

\medskip
\noindent\textbf{Justification and source.}
Alessandro Berarducci and Vincenzo Mantova, \emph{Surreal numbers, derivations and transseries}, arXiv:1503.00315v3 (30 July 2015), \cite[Section~2.5, p.~12]{BM00}, define purely infinite numbers by this support condition (printed page 12, PDF page 12 in the local copy).
The missing qualifier and extraneous equality are dissertation errors, not errors inherited from that source.
The number $\omega+1$ has infinite leading monomial but also the finite support monomial $1$, so it is not purely infinite.
Moreover, infinite numbers together with zero are not closed under addition: $(\omega+1)+(-\omega)=1$.

\medskip
\noindent\textbf{Consequences.}
With this definition, the intended decompositions $\Oz=\mathbb J\oplus\Z$ and $\sur=\mathbb J\oplus\R\oplus o(1)$ are retained.
This also fixes the meaning of $\mathbb J$ for Ressayre form; the separate omission of the exponent restriction in its introductory statement remains an independent repair obligation.

\pagebreak

\subsection*{Correction 57: Ressayre exponents and support indexing}
\label{erratum:ressayre-exponents-support}

\noindent\textbf{Published location.}
Page 52 (PDF page 62), Section 2.3, the Ressayre-form paragraph following Remark 8 and the coefficient condition in Definition 27.

\medskip
\noindent\textbf{Original language.}
The paragraph allows a ``descending sequence of surreal numbers'' $y_\mu$ in $a=\sum_{\mu\in\varrho a}\exp(y_\mu)r_\mu$.
Definition 27 then states $r_a\ne0$ if and only if $a\in S(x)$.

\medskip
\noindent\textbf{Correction.}
Replace the paragraph by:
\begin{quote}
Every surreal number $a$ has a unique \textbf{Ressayre normal form}
\[
 a=\sum_{\mu<\varrho a}\exp(y_\mu)r_\mu,
\]
where $\varrho a$ is an ordinal, the $y_\mu\in\mathbb J$ form a strictly decreasing sequence, and $r_\mu\in\R^\times$.
For $a=0$, the sum is empty.
\end{quote}
In Definition 27 replace $a\in S(x)$ by $\exp(a)\in S(x)$ for clarity about the support convention, leaving the formula for $\ell(x)$ unchanged.

\medskip
\noindent\textbf{Justification and source.}
Alessandro Berarducci and Vincenzo Mantova, \emph{Surreal numbers, derivations and transseries}, arXiv:1503.00315v3 (30 July 2015), \cite[Section~3.2 and Definition~3.6, p.~14]{BM00}, explicitly restrict Ressayre exponents to $\mathbb J$ and state the coefficient condition using $\exp(a)\in S(x)$ (printed page 14, PDF page 14 in the local copy).
The exponent restriction restores a missing normal-form hypothesis in the dissertation; no error is attributed to that source.

An unrestricted exponential expansion can exist without being a unique normal form: $1=\exp(0)\cdot1=\exp(1)\cdot e^{-1}$ gives two distinct one-term expressions with nonzero real coefficients.
Restricting exponents to $\mathbb J$ excludes the latter expression.
Since $\exp(\mathbb J)=\mathfrak M$, the stated uniqueness follows from Conway normal-form uniqueness and the injectivity of $\exp$.

The support condition is clarified to distinguish the indexing numbers from the indexed monomials.
The exponents $a$ with $r_a\ne0$ legitimately index the support: the exponent-index set is $\{a\in\mathbb J:r_a\ne0\}$, whereas the manuscript's monomial support is $S(x)=\{\exp(a):a\in\mathbb J,\ r_a\ne0\}$.
The change makes this convention explicit; it does not reject exponent indexing or change which coefficients are nonzero.

\medskip
\noindent\textbf{Consequences.}
This uses the purely infinite definition of $\mathbb J$ in Correction 56 and supplies the intended normal form for the following $\ell$ definition.
The map $\ell$, its domain, and subsequent valuation statements are not otherwise changed by this correction.

\pagebreak

\subsection*{Correction 58: Truncation and non-strict tree simplicity}
\label{erratum:truncation-tree-simplicity}

\noindent\textbf{Published location.}
Page 54 (PDF page 64), Section 2.3, Proposition 3 and the following sentence describing truncation as a weakening of simplicity.

\medskip
\noindent\textbf{Original language.}
\begin{quote}
If $x\unlhd y$, then $x<_s y$.
\end{quote}
The next sentence calls $\unlhd$ a weakening of $<_s$.

\medskip
\noindent\textbf{Correction and clarification.}
\begin{quote}
If $x\unlhd y$, then $x\le_s y$; if additionally $x\ne y$, then $x<_s y$.
Here $x\le_s y$ means $x=y$ or $x<_s y$.

Following Berarducci--Mantova, truncation is a weakening of the simplicity \emph{partial order}: it is a subrelation of $\le_s$, retaining fewer comparable pairs.
The converse fails, as $1<_s2$ but $1\not\unlhd2$.
\end{quote}

\medskip
\noindent\textbf{Justification and sources.}
Truncation permits equality: truncating $1$ at the monomial $\omega^{-1}$ retains $1$.
The original conclusion would therefore give $1<_s1$.
Alessandro Berarducci and Vincenzo Mantova, \emph{Surreal numbers, derivations and transseries}, arXiv:1503.00315v3 (30 July 2015), \cite{BM00}, Section 2.1, printed page 7 (PDF page 7), use $\le_s$ for initial-segment simplicity and $<_s$ for its strict part.
Their Definition 2.7 and Proposition 2.8, printed page 11 (PDF page 11), distinguish truncation from proper truncation and prove $x\unlhd y\Rightarrow x\le_s y$.
Philip Ehrlich, \emph{Conway names, the simplicity hierarchy and the surreal number tree}, \emph{Journal of Logic \& Analysis} 3:1 (2011), \cite{Ehr02}, Proposition 3.6(iii), printed page 10 (PDF page 10), gives the compatible strict conclusion for strict normal-form approximations.
Thus the missing equality case is a dissertation omission, not an error in either source.

Berarducci--Mantova themselves call truncation a weakening of simplicity on page 11.
This describes an order with fewer comparison pairs, even though truncation is a stronger logical condition on a pair than non-strict simplicity.
The wording is clarified, not reversed.
For the nonconverse, the sign sequence of $1$ is a proper initial segment of that of $2$, while the one-term normal form of $2$ has only $0$ and $2$ as truncations.

\medskip
\noindent\textbf{Consequences.}
The reflexive truncation convention is preserved.
In the separate nested-truncation construction, BM's Definition 4.3 (printed/PDF page 17) distinguishes a reflexive relation from its strict part, and Definition 4.27 (printed/PDF page 24) uses only strict predecessors in the rank supremum.
The corresponding rank-recursion and generalized-rank repairs remain separate obligations; this correction does not implement them.

\pagebreak

\subsection*{Correction 59: Strict predecessors in nested truncation rank}
\label{erratum:nested-truncation-strict-rank}

\noindent\textbf{Published location.}
Page 56 (PDF page 66), Definition 31, and the associated well-foundedness and real-rank-zero explanations in the nested-truncation subsection.

\medskip
\noindent\textbf{Omission and correction.}
The displayed recursion $NR(x)=\sup\{NR(y)+1\mid y\nrk x\}$ omits the restriction to proper nested truncations.
Since $\nrk$ is reflexive, it would require $NR(x)\ge NR(x)+1$.
Retain the reflexive relation and write
\[
 NR(x)=\sup\{NR(y)+1\mid y\in\sur^\times,\ y\nrk x,\ y\ne x\},
 \qquad NR(0)=0,
\]
with $\sup\varnothing=0$.
Well-foundedness here refers to the strict part $y\nrk x$ with $y\ne x$, not to the reflexive relation itself.

\medskip
\noindent\textbf{Justification and source.}
This restores the distinction in Alessandro Berarducci and Vincenzo Mantova, \emph{Surreal numbers, derivations and transseries}, arXiv:1503.00315v3 (30 July 2015), \cite{BM00}: Definition 4.3, printed/PDF page 17; Theorem 4.26, printed/PDF page 23; and Definition 4.27, printed/PDF page 24.
Their rank formula already uses strict predecessors; the omission is in the dissertation, not in that source.
The local attribution of this construction to \cite{BM01} is replaced by \cite{BM00}.
By Theorem 4.26, a distinct nested predecessor is strictly tree-simpler in Ehrlich's sense and has smaller birthday.
Its predecessors form a subset of the set of proper initial segments of its sign sequence.
Thus recursion is well-founded and the supremum is set-sized.
Real numbers have no proper nonzero nested truncations, so their rank is zero, as stated immediately after BM's Definition 4.27.

\medskip
\noindent\textbf{Consequences and scope.}
This is the companion omission to Correction~58: the non-strict simplicity implication yields strict decrease once equality is excluded.
It restores BM's nested truncation rank without changing its intended values.
It does not establish well-foundedness or ordinal-valued ranks for the separate generalized $g$-truncation construction; those hypotheses remain to be established.
Other proofs in the subsection are unchanged.

\pagebreak

\subsection*{Correction 60: Expanding side Classes and shrinking realization intervals}
\label{erratum:closure-realization-monotonicity}

\noindent\textbf{Published location.}
Page 67 (PDF page 77), Definition 39; page 68 (PDF page 78), Theorem 12 and its proof; page 69 (PDF page 79), the use of Theorem 12 in the proof of Theorem 13.

\medskip
\noindent\textbf{Intended construction and correction.}
The intended shrinking objects are the Class intervals of realizations $\mathscr{S}(F|G)=\{x\in\sur:F<x<G\}$.
This construction is already present in the dissertation.
Its connection with the side Classes must be made explicit, and the upper-closure inclusion in Theorem 12 must be reversed.
For $A\subseteq B\subseteq\sur$, the correct inclusions are
\[
\mathfrak{L}_{\rsup A}\subseteq\mathfrak{L}_{\rsup B},
\qquad
\mathfrak{R}_{\rinf A}\subseteq\mathfrak{R}_{\rinf B}.
\]
Indeed, a witness in $A$ to either defining existential condition is also a witness in $B$.
The published reverse upper-closure inclusion fails for $A=\{1\}$ and $B=\{0,1\}$: $0$ belongs to $\mathfrak{R}_{\rinf B}$ but not to $\mathfrak{R}_{\rinf A}$.
The proof's assumption of an element of $B\setminus A$ above every member of $A$ is unnecessary and need not hold.

The fraktur objects remain Classes, with the weak inequalities of Definition 39.
The missing explanatory link is
\[
\mathscr{S}(F|G)=\sur\setminus
 \bigl(\mathfrak{L}_{\rsup F}\cup\mathfrak{R}_{\rinf G}\bigr).
\]
Thus $F\subseteq F'$ and $G\subseteq G'$ imply
\[
\mathscr{S}(F'|G')\subseteq\mathscr{S}(F|G).
\]
Both side closures expand, while their complementary realization interval shrinks.
The faulty inclusion chain in the proof of Theorem 13 is replaced by this direct argument.

\medskip
\noindent\textbf{Source relationship and scope.}
This restores the author's explanation of shrinking realization Classes.
The underlying viewpoint comes from Dedekind representations in Simon Rubinstein-Salzedo and Ashvin Swaminathan, \emph{Analysis on Surreal Numbers}, \emph{Journal of Logic \& Analysis} 6:5 (2014), \cite{R-SS}, Definition 17, printed/PDF page 20, and Definition 19 and Lemma 21, printed/PDF page 21.
In arXiv:1307.7392v3 (19 May 2015), the corresponding printed/PDF pages are 15 and 16.
These source passages do not supply the reversed inclusion; the dissertation's derived closure lemma is corrected here.
RSS's strict Dedekind sides are distinguished from the weak closures in Definition 39.
This repair neither changes the interval construction nor settles the separate gap and operator-well-definedness questions in the surrounding discussion.

\pagebreak

\subsection*{Correction 61: The realization-Class trichotomy}
\label{erratum:realization-class-trichotomy}

\noindent\textbf{Published location.}
Page 66 (PDF page 76), Theorem 10 and its proof.

\medskip
\noindent\textbf{Statement and defective proof step.}
The intended theorem is that the global realization Class $\mathscr{S}(L|R)=\{x\in\sur:L<x<R\}$ is empty, a singleton, or a proper Class.
The original notation $0,1,\ord$ abbreviates these three alternatives; $\ord$ here is a proper-Class size marker, not a set cardinal.
The theorem is retained with this meaning made explicit.
The proof incorrectly infers existence of a realization from $L\cup R\ne\sur$, invoking set-cut simplicity for potentially Class-sized sides.
Taking $L=\ord$ and $R=\varnothing$ refutes that step: no surreal exceeds all ordinals, although $L\cup R\ne\sur$.
This is a defect in the proof, not a counterexample to the trichotomy.

\medskip
\noindent\textbf{Replacement proof.}
The realization Class is convex, since a number between two realizations satisfies every left and right constraint.
If it has fewer than two elements, it is empty or a singleton.
Otherwise choose $a<b$ in it.
For each ordinal $\alpha$, define, using surreal field arithmetic,
\[
 x_\alpha=a+\frac{b-a}{\alpha+2}.
\]
Since $0<1/(\alpha+2)<1$, we have $a<x_\alpha<b$, so each $x_\alpha$ is a realization.
Distinct ordinals give distinct values.
A set cannot contain the range of an injective Class function on all ordinals; thus the realization Class is proper.

As made explicit in Correction~60, the correct emptiness criterion is
\[
\mathscr{S}(L|R)=\varnothing
\quad\Longleftrightarrow\quad
\mathfrak{L}_{\rsup L}\cup\mathfrak{R}_{\rinf R}=\sur.
\]
The closures, rather than the original option families, determine whether all possible realizations have been excluded.

\medskip
\noindent\textbf{Scope.}
This direct proof preserves the intended global Class-interval theorem without assuming a simplest realization or a numeric extremum.
It is not a cardinality statement for realizations restricted to a set-sized tree.
It does not settle the coding of Class-sized cuts in NBG, the operator equality conventions, or the identification of unrealized cuts with analytic gaps.
No error in Conway's set-cut simplicity theorem is asserted; the defective application is in the dissertation.

\pagebreak

\subsection*{Correction 62: Game-value equality and product uniformity}
\label{erratum:game-equality-product-uniformity}

\noindent\textbf{Published location.}
Pages 118--119 (PDF pages 128--129), the remark following the Conway product definition, especially the explanation on page 119.

\medskip
\noindent\textbf{Imprecision and clarification.}
The phrase that $G_1\ge G_2$ and $G_2\ge G_1$ do not preclude the games being confused is replaced by the following clarification.
The existing equality convention permits different presentations of equal game values.
Technical confusion means that neither comparison holds; equality means that both hold.
The issue for the Conway product on arbitrary game presentations is whether replacing an input by an equal-valued presentation preserves the product's value.
This is a separate uniformity requirement.
Restricting both inputs to surreal numbers supplies a linearly ordered domain on which multiplication respects equality.

\medskip
\noindent\textbf{Explicit verification of the product claim.}
Let
\[
 A\equiv\{1\mid\},\qquad B\equiv\{0,1\mid\},\qquad
 *\equiv\{0\mid0\}.
\]
Both $A$ and $B$ have value $2$.
Direct application of the displayed product recursion, using $0*=0$ and $1*=*$, gives
\[
 A*=\{*\mid*\}=0,\qquad B*=\{0,*\mid0,*\}\ne0.
\]
The first product is a second-player win: after the opening move to $*$, the opponent moves to $0$.
In the second product either player can win when starting by moving directly to $0$.
Thus the input values are equal but the output values differ.
This verifies presentation dependence without changing the meaning of game equality.
The same example appears after Definition 3.6, printed/PDF page 15, in Dierk Schleicher and Michael Stoll, \emph{An Introduction to Conway's Games and Numbers}, the 30-page author-hosted version \url{https://www.mathe2.uni-bayreuth.de/stoll/papers/games12.pdf} (accessed 11 December 2026).

\medskip
\noindent\textbf{Scope.}
The revision makes the explanation precise without reconstructing an unstated author intention or requiring identical presentations of equal values.
It preserves the motivation for uniformity and does not change the surrounding genetic-function framework or its separate obligations.

\pagebreak

\subsection*{Correction 63: Restoring the successor recursion}
\label{erratum:successor-recursion}

\noindent\textbf{Published location.}
Page 124 (PDF page 134), Proposition 10(3), and page 125 (PDF page 135), item (3) of its proof and the following description of the right successor.
The successor is also listed in Theorem 2 on page 22 (PDF page 32).

\medskip
\noindent\textbf{Omission and correction.}
The intended successor is $S(x)=x+1$.
Its displayed recursion omits the left-option family $S(x^L)$ and the application of $S$ to the right options.
For surreal numbers the corrected formula is
\[
 S(x)=\game{x,S(x^L)}{S(x^R)}=x+1.
\]
The option families are evaluated independently: the left option $x$ is always present, $S(x^L)$ ranges over the left options of $x$, and $S(x^R)$ ranges over its right options.
In particular, $S(0)=1$.
The printed formula $\game{x}{x^R}$ is representation-dependent: $0=\game{}{}=\game{-1}{1/2}$ yields respectively $\game{0}{}=1$ and $\game{0}{1/2}=1/4$.
The original appeal to cofinality does not justify equality of these outputs.

\medskip
\noindent\textbf{Replacement proof and source relationship.}
Specializing the addition recursion to $1=\game{0}{}$ gives
\[
 x+1=\game{x,x^L+1}{x^R+1}.
\]
Induction on the input presentation therefore identifies the corrected recursion with addition by $1$.
Its value is independent of the presentation of $x$, by uniformity of surreal addition.
Translation by $1$ preserves cofinality and coinitiality of the corresponding option sets.
The order condition follows from $x<x^R+1$ and $x^L+1<x^R+1$ whenever these options occur.
This specializes Definition 2(3), printed/PDF page 3, of Simon Rubinstein-Salzedo and Ashvin Swaminathan, \emph{Analysis on Surreal Numbers}, arXiv:1307.7392v3 (19 May 2015), \cite{R-SS}.
It also fits their genetic construction and polynomial examples on printed/PDF page 7 (Example 11).
These locators refer to the arXiv version, not the journal pagination.
The omitted recursive terms are an error in the dissertation; they are not inherited from that source.

\medskip
\noindent\textbf{Consequences and scope.}
The corrected function agrees with ordinal successor on ordinal inputs, including the natural numbers used in the discussion of primitive recursion.
The identification with the right child in the simplicity tree is removed: that description applies to the printed formula with canonical right options, not to $x+1$ on arbitrary surreal numbers.
The introductory successor example is made explicit as $S(x)=x+1$.
This repair does not establish the broader primitive-recursion claim in Remark 20 or resolve the separate projection and finite-arity questions.

\pagebreak

\subsection*{Correction 64: Generation of a set of genetic functions}
\label{erratum:generation-family-supremum}

\noindent\textbf{Published location.}
Page 143 (PDF page 153), Definition 57, the extension of $\gimel$ to sets of genetic functions; page 144 (PDF page 154), Proposition 12(4) and its proof.

\medskip
\noindent\textbf{Clarification and correction.}
The intended generation of a family is the supremum of the least generations of its members.
For every nonempty set $\mathcal{G}$ of genetic functions, replace the family definition by
\[
 \gimel(\mathcal{G}):=\sup\{\gimel(g):g\in\mathcal{G}\}.
\]
Here the individual definition remains $\gimel(g)=\min\{\alpha:g\in S_\alpha\}$.
The supremum equals the largest generation whenever that value is attained.
Nonemptiness excludes the empty-family case; it does not itself imply that a largest generation is attained.
This is a clarification of the author's intended convention.
The extension is restricted to sets, with the existing ordinal-valued generation assignment; no extension to proper Classes is made.

\medskip
\noindent\textbf{Consequences and proof.}
Restrict the family in Proposition 12 to nonempty sets.
Its conclusion $\gimel(\mathcal{G}^*)=\gimel(\mathcal{G})$ is retained: put $\alpha=\gimel(\mathcal{G})$.
Every $g\in\mathcal{G}$ belongs to $S_\alpha$, and the stated ancestor condition $\mathcal{A}_g\subseteq S_{\gimel(g)}$ places all its ancestors in $S_\alpha$ as well.
Closure of that stage under the finite polynomial and composition operations gives $\mathcal{G}^*\subseteq S_\alpha$.
Thus $\gimel(\mathcal{G}^*)\le\alpha$; the reverse inequality follows from $\mathcal{G}\subseteq\mathcal{G}^*$ by taking suprema.
No generator attaining $\alpha$ is required.
This proof uses the stated stage-closure and ancestor conditions; the correction does not establish the separate existence or leastness claims for generations or ancestors.

\pagebreak

\subsection*{Correction 65: Counting sign pairs under addition}
\label{erratum:sign-pair-addition}

\noindent\textbf{Published location.}
Theorem~32 and proof, pp.~103--104 (PDF pp.~113--114), and the appeal to it in the proof of Theorem~35, p.~106 (PDF p.~116).

\medskip
\noindent\textbf{Discovery of the error.}
The printed inequality $\phi(a+b)\le\phi(a)+\phi(b)$ fails already for dyadics.
In reviewing the induction we found that the recursive options of a sum need not be initial segments of its sign sequence.
For example, $1+_s(-1)=0$ has recursive options $-1$ and $1$, whereas the empty word has no proper initial segments.
We retain the valid observation that extending a sign word cannot decrease its pair count.
Every pair containing a minus persists, and a final plus-only pair can acquire a minus block without losing its place.

\medskip
\noindent\textbf{Finding the correction.}
We first tested an extra pair on the right.
Take the binary fractions formed by repeating $011110$ and $001100$, respectively, $n$ times.
Their sum repeats $101010$.
The input pair counts are both $n+1$, and the output count is $3n$.
Thus $n=4$ rules out the extra pair, and varying $n$ rules out every fixed finite correction.

Write $+_s$ for surreal addition, which gives the natural sum on ordinals, and $+_o$ for ordinary ordinal addition.
Removing the finite term of the Cantor normal form of $\phi(x)$ gives $\widehat\phi(x)$.
The replacement, Theorem~\ref{phithm}, proves
\[
 \widehat\phi(a+_s b)\le\widehat\phi(a)+_s\widehat\phi(b),
 \qquad
 \phi(a+_s b)<(\phi(a)+_s\phi(b))+_o\omega.
\]
Consequently $\omega$ is the least uniform correction when both sums on the right use $+_s$.
We also tried putting the larger count first in the ordinary sum.
Even then, ordinary addition can absorb an arbitrarily large tail that survives in the sum's sign word.
The strict bound with $+_o$ throughout the right side holds if every positive Cantor exponent of $\phi(a)$ is at least every positive one of $\phi(b)$.

\medskip
\noindent\textbf{Source and consequences.}
In revisiting our notes on van den Dries and Ehrlich's product estimates, we distinguished their count of individual plus signs from our count of pairs.
See \emph{Fields of surreal numbers and exponentiation} \cite[p.~175 and Lemma~3.4(1), p.~179]{vdDEhr00} (PDF pp.~3, 7), followed by Lemma~3.5 and Proposition~3.6 (pp.~179--181, PDF pp.~7--9).
Their erratum \cite[p.~295]{vdDEhr01Erratum} (PDF p.~1) corrects Lemma~4.5 and the subsequent remark.
The failed extension to pairs is ours.
The new proof counts distinct prefixes of exponents in Conway normal form using Gonshor's sign expansion.
Theorem~\ref{iotathm} on length is unchanged.
The revised estimate does not justify the printed product argument.

\pagebreak

\subsection*{Correction 66: Counting sign pairs under multiplication}
\label{erratum:sign-pair-product}

\noindent\textbf{Published location.}
Theorem~35 and proof, pp.~105--106 (PDF pp.~115--116).

\medskip
\noindent\textbf{Discovery of the error.}
In light of Correction~65 we revisited the claim $\phi(ab)\le 3\phi(a)\phi(b)$.
The canonical predecessors of each input are initial segments of its sign sequence, and extending a word cannot decrease its pair count.
An evaluated multiplication option need not be an initial segment of the product.
For $a=2$, $b=1/2$, $a^L=1$ and $b^L=0$, the left option $a^Lb+ab^L-a^Lb^L=1/2$ has sign word $+-$, longer than the word $+$ of the product $1$.
The proof also invokes the triangle inequality withdrawn in Correction~65 and drops the factor $3$ from its induction hypothesis.

The intended analogy was with the estimates for individual plus signs and for lengths in van den Dries and Ehrlich, \emph{Fields of surreal numbers and exponentiation} \cite[Lemma~3.4(1), Lemma~3.5 and Proposition~3.6, pp.~179--181]{vdDEhr00} (PDF pp.~7--9).
The erroneous assertion about sign pairs is ours.

\medskip
\noindent\textbf{Replacement and consequences.}
Already $85$ and $1/128$ have one pair each while $85/128$ has four.
More generally, $(4^n-1)/3$ times $2^{1-2n}$ has sign word $(+-)^n$ for $n\ge1$.
Theorem~\ref{thm:pair-product} replaces the published bound.
The auxiliary count of Theorem~\ref{phithm} and the support arithmetic in Correction~67 give closure of finite pair counts, so the exact supremum at input counts $(1,1)$ is $\omega$.
At $(\omega,1)$ even the infinite part can reach $\omega\cdot_o n$ for every positive integer $n$.
For $A=\widehat\phi(a)$ and $B=\widehat\phi(b)$ we prove
\[
 \phi(ab)<
 \big((A+_s B)+_o\omega\big)\cdot_o
 \big((A+_o\omega)\cdot_s(B+_o\omega)\big).
\]
Every infinite cardinal bounding the cardinalities of both input counts also bounds that of the output count.
These estimates concern pairs of signs and leave the separate product-length question open.

\pagebreak
\subsection*{Correction 67: Merging and multiplying supports}
\label{erratum:support-arithmetic}

\noindent\textbf{Published location.}
Theorem~33, its proof and the argument for Theorem~34, pp.~104--105 (PDF pp.~114--115).

\medskip
\noindent\textbf{Discovery of the error.}
The merge argument in Correction~65 led us to recheck the proof of the support inequality.
Disjoint supports need not give equality.
For $1$ and $\sum_{1\le n<\omega}\omega^{-n}$ the union has decreasing order type $\omega$, strictly below $1+_s\omega$.
Conversely, sharing exponent zero need not force strict inequality.
The supports of
\[
 \sum_{n<\omega}\omega^{-n}
 \quad\text{and}\quad
 1+\sum_{n<\omega}\omega^{-(\omega+_o n)}
\]
both have type $\omega$ and their sum has support type $\omega\cdot_o2=\omega+_s\omega$.

\medskip
\noindent\textbf{Corrected argument and consequences.}
We retain Theorems~\ref{nuthm} and~\ref{nupav} and replace the equality argument.
Assign each surviving exponent of a sum to one input containing it.
The natural sum of the two counts before each cut increases strictly as the cut advances.
For products, choose one representing pair per surviving exponent.
Earlier pairs must be earlier in at least one coordinate.
The order bound of Lemma~B in Section~\ref{pav} gives the natural product estimate.
Thus
\[
 \nu(a+_s b)\le\nu(a)+_s\nu(b),\qquad
 \nu(ab)\le\nu(a)\cdot_s\nu(b).
\]
The product estimate agrees with the support step in \cite[proof of Corollary~4.3, p.~181]{vdDEhr00} (PDF p.~9), using the convention on p.~175 (PDF p.~3).
The omitted order argument and the incorrect equality claims were in the dissertation.
The support order type remains a pseudo-absolute value and supplies the support bound in the replacement for Theorem~35.

\pagebreak

\subsection*{Correction 68: The ordinal head of an ordinal}
\label{erratum:ordinal-head}

\noindent\textbf{Published location.}
Section~4.1, Definition~58 and Theorem~43, p.~145 (PDF p.~155).
The proof continues on p.~146 (PDF p.~156).

\medskip
\noindent\textbf{Omission.}
Definition~58 describes the ordinal head as the maximal truncation of $a$ that is an ordinal.
Theorem~43 assumes that the Conway normal form of $a$ contains a further term.
For an ordinal the head is the entire normal form, which is empty when $a=0$.

\medskip
\noindent\textbf{Correction.}
Let $n_a$ be the length of the longest initial segment of the normal form for which every pair $(a_i,r_i)$ belongs to $\ord\times\Z^+$.
If $n_a=\nu a$, then
\[
 \alpha_0(a)=a=\sum_{i<n_a}\omega^{a_i}r_i.
\]
In particular, $\alpha_0(0)=0$.
Only when $n_a<\nu a$ do we introduce $(a_{n_a},r_{n_a})$ and apply the three published cases.

\medskip
\noindent\textbf{Justification and consequences.}
The initial run of plus signs has length equal to the least ordinal greater than or equal to $a$.
For an ordinal this run is the whole sign sequence.
Otherwise, comparison with Cantor normal forms at the first term beyond the head gives the three cases of Theorem~\ref{alphanulldef}.
Subsequent arguments using that term must treat an exhausted normal form separately.

\pagebreak

\subsection*{Correction 69: Cancellation and ordinal heads}
\label{erratum:ordinal-head-cancellation}

\noindent\textbf{Published location.}
Section~4.1, Corollary~7, p.~146, the proof of Theorem~44(3)--(4), pp.~146--149, and Corollary~8, p.~149 (PDF pp.~156--159).

\medskip
\noindent\textbf{Error.}
Write $H_a$ for the ordinal head of $a$.
A term beyond one head can cancel a term of the other.
For $a=\omega^2-\omega$ and $b=\omega$, both numbers are positive, yet
\[
 H_a+H_b=\omega^2+\omega>\omega^2=\alpha_0(a+b).
\]
Thus the proposed lower bound in Corollary~7 and the lower endpoint in Corollary~8 both fail.
For unrestricted signs no ordinal bound on $H_a+H_b$ can depend only on $a+b$, since $\gamma$ and $-\gamma$ sum to zero and have heads $\gamma$ and $0$ for every ordinal $\gamma$.

\medskip
\noindent\textbf{Correction.}
Use surreal arithmetic, hence natural arithmetic on ordinals.
For $a,b\ge0$, Corollaries~7 and~8 now give
\[
 \max\{H_a,H_b\}\le\max\{\alpha_0(a),\alpha_0(b)\}
 \le\alpha_0(a+b)\le\alpha_0(a)+\alpha_0(b).
\]
Indeed, Theorem~43 gives $H_x\le\alpha_0(x)$, and the least ordinal majorant is monotone.
The upper bound holds for all signs because $\alpha_0(a)+\alpha_0(b)$ is an ordinal majorizing $a+b$.
This also proves Theorem~44(4) directly and gives (3) by taking $b=1$.

\medskip
Consequently $H_a+H_b\le 2\alpha_0(a+b)$ for nonnegative inputs.
Even a fixed ordinal allowance $D$ cannot reduce the factor to one.
Choose $\omega^\delta>D$ and replace $\omega^2,\omega$ in the example by $\omega^{\delta+1},\omega^\delta$, respectively.
The excess is then $\omega^\delta$.

\medskip
\noindent\textbf{Additional result.}
For arbitrary signs, the new Theorem~\ref{thm:ordinal-majorant-pav} establishes that $\mathcal A(a)=\alpha_0(|a|)$ is the least ordinal-valued pseudo-absolute value majorizing $|a|$ and gives the corresponding reverse triangle inequality.

\pagebreak

\subsection*{Correction 70: Equality and translation for the initial plus run}
\label{erratum:initial-plus-equality}

\noindent\textbf{Published location.}
Section~4.1, Theorem~45 and proof, pp.~150--152 (PDF pp.~160--162).

\medskip
\noindent\textbf{Error.}
Part~1 holds.
In part~2 the strict floor comparison accepts the exact carry at $a=b=1/2$, although $\alpha_0(1)=1$ and the proposed sum is $2$.
Replacing $a$ by $1/2\pm\omega^{-1}$ leaves the tested coefficients unchanged but gives different answers.
Part~3 misses $a=1/2+\omega^{-1}$, $b=-1/2$, where the initial plus run stays of length one.
Part~4 accepts $a=3/4$, $b=1/4+\omega^{-1}$, where the length increases to two.
The tests also refer to terms that need not exist when the ordinal head exhausts the normal form.

\medskip
\noindent\textbf{Correction.}
For arbitrary signs put $A=\alpha_0(a)$, $\Gamma=A+_s\alpha_0(b)$ and $d(x)=\alpha_0(x)-x$ in the surreal field.
The deficit $d$ is nonnegative, vanishes exactly on ordinals and has the same additive defect as $\alpha_0$.
With $\gamma$ ranging over ordinals,
\[
\begin{aligned}
 \alpha_0(a+b)=\Gamma
 &\iff d(a)+d(b)<\Gamma-\gamma\quad(\gamma<\Gamma),\\
 \alpha_0(a+b)=A
 &\iff b\le d(a)\ \text{and}\ \gamma-a<b\quad(\gamma<A).
\end{aligned}
\]
For $b\ge0$ the second test reduces to $b\le d(a)$.
In each line the indicated inequalities must hold for every smaller ordinal.

\medskip
\noindent\textbf{Justification and consequences.}
Theorem~44 gives the upper bound $\Gamma$, and $b\le d(a)$ is precisely the upper bound $a+b\le A$.
Leastness requires $a+b$ to exceed each smaller ordinal.
Subtracting gives the displayed tests, including the empty lower test at zero.
Theorem~\ref{alphanullub} gives the successor and final Cantor monomial forms.
These criteria concern the initial run only.

\pagebreak

\subsection*{Correction 71: Cumulative plus signs under addition}
\label{erratum:cumulative-plus}

\noindent\textbf{Published location.}
Section~4.1, Theorem~46, pp.~152--153 (PDF pp.~162--163).
See also Section~4.2, Theorem~49, case~3.

\medskip
\noindent\textbf{Error.}
The summand should be $\alpha_i(a)$, not the repeated $\alpha_\mu(a)$.
Even with this correction the inequality fails.
Restricting a sign sequence to its first $\xi$ pairs can discard a nonempty plus block at index $\xi$.
Nor need a recursive option of a sum be a prefix of that sum.
For $a=1/2$, $b=23/32$ and $a+b=39/32$ the sign sequences are $+-$, $+-+-++$ and $++---++$, respectively.
Thus $\gamma_1(a+b)=4>1+2$.

\medskip
\noindent\textbf{Correction.}
Use the ordinary ordinal sum $\gamma_\mu(x)=\bigoplus_{i\le\mu}\alpha_i(x)$, padding with zeros.
Theorem~44 gives the inequality at $\mu=0$.
At $\mu=1$ there is no ordinal bound depending only on the two input counts.
For any ordinal $\eta>0$, append $\eta$ plus signs to $++---$ to form $z$.
Since $9/8<z<5/4$, the number $b=z-1/2$ begins with $+-+-+$.
Hence the counts for $1/2$ and $b$ stay at one and two while the count for $z$ is $2+_o\eta$.

\medskip
\noindent\textbf{Valid bound and consequences.}
For all $\mu$,
\[
 \gamma_\mu(a+b)\le (a+b)^+\le a^++_s b^+.
\]
The first inequality restricts the count to an initial segment.
The second is the total-plus estimate of van den Dries and Ehrlich \cite[Lemma~3.4(1), p.~179]{vdDEhr00} (PDF p.~7).
The extension to matching prefixes was made in the dissertation.
The total count does not supply the prefix estimate in case~3 of Theorem~49, whose product bound is proved independently in Correction~76.

\pagebreak

\subsection*{Correction 72: The cutoff in Corollary 9}
\label{erratum:surd-cutoff}

\noindent\textbf{Published location.}
Section~4.2, Corollary~9 and proof, p.~158 (PDF p.~168).

\medskip
\noindent\textbf{Error.}
Write $S$ for the ordinal surd and $\rho(x)=S(\iota(x))$.
The proof commutes the surd with exponentiation.
In fact $S(\omega^2)=\omega^2$ whereas $\omega^{S(2)}=\omega$.

\medskip
\noindent\textbf{Correction.}
The conclusion holds.
Put $\alpha=\rho(a)$.
The strict hypotheses imply $\alpha>0$, so $\alpha$ is a power of $\omega$.
For such a cutoff, $\rho(x)<\alpha$ exactly when $\iota(x)<\alpha$, by comparison of leading Cantor monomials.
The strong sum inequality gives $\rho(b+c)<\alpha$.
By van den Dries and Ehrlich \cite[Lemma~4.1, p.~181]{vdDEhr00} (PDF p.~9),
\[
 \rho(\omega^{b+c})\le\iota(\omega^{b+c})
 \le\omega^{\iota(b+c)}<\omega^\alpha\le\omega^{\iota(a)}.
\]
The erroneous commutation was introduced in the dissertation.

\subsection*{Correction 73: Epsilon numbers}
\label{erratum:surd-epsilon}

\noindent\textbf{Published location.}
Section~4.2, Definition~59, pp.~153--154 (PDF pp.~163--164).

\medskip
\noindent\textbf{Error and correction.}
For $\epsilon>1$ the condition $x^\epsilon=\epsilon$ for every $x<\epsilon$ fails at $x=1$.
Use the ordinal fixed-point condition $\omega^\epsilon=\epsilon$.
The revised definition retains the additive and multiplicative closure conditions for gamma and delta ordinals.
The powers in the definition of epsilon numbers and in the Veblen hierarchy are ordinal powers on ordinal arguments.

\pagebreak

\subsection*{Correction 74: The surd at zero}
\label{erratum:surd-zero}

\noindent\textbf{Published location.}
Section~4.2, Definition~60 and Remark~25, p.~154 (PDF p.~164), and the convention on p.~162 (PDF p.~172).

\medskip
\noindent\textbf{Error and correction.}
The empty Cantor normal form has no leading exponent.
Put zero in a class by itself and set $S(0)=0$.
For $\xi>0$, let $S(\xi)$ be one copy of the leading Cantor monomial.
Two ordinals are equivalent exactly when their $S$ values agree.
Each class has least member $S(\xi)$ since that monomial is no larger than $\xi$ and is its own leading monomial.
This gives the zero clause required in Theorem~47.
The subsequent shorthand $\surd x$ for a surreal argument denotes $\rho(x)=S(\iota(x))$.

\subsection*{Correction 75: Multiplicative closure at the first delta ordinal}
\label{erratum:delta-product-cutoff}

\noindent\textbf{Published location.}
Section~4.2, Theorem~48(2) and proof, p.~157 (PDF p.~167).

\medskip
\noindent\textbf{Error.}
At $\alpha=\omega$ the upper bound $\omega\cdot_s\iota(b)^2\cdot_s\iota(c)^2$ need not be below $\alpha$.
For instance, with $b=c=1$ the bound is $\omega$.
The error is in the application of the weak estimate.

\medskip
\noindent\textbf{Correction.}
Keep the conclusion.
If $\alpha=\rho(a)$ is a delta ordinal, then $\rho(b),\rho(c)<\alpha$ imply $b,c\in\sur(\alpha)$ by the power cutoff test.
This tree is a subring by van den Dries and Ehrlich \cite[Corollary~4.4, p.~182]{vdDEhr00} (PDF p.~10), including at $\alpha=\omega$.
Thus $\iota(bc)<\alpha\le\iota(a)$, so $bc\ne a$.
This result precedes the lemma corrected in \cite[p.~295]{vdDEhr01Erratum} (PDF p.~1).
It does not require the general product estimate of Theorem~49.

\pagebreak

\subsection*{Correction 76: Products and the surd}
\label{erratum:surd-product}

\noindent\textbf{Published location.}
Section~4.2, Theorem~49, pp.~158--162 (PDF pp.~168--172).

\medskip
\noindent\textbf{Error.}
Four pairs contribute to $(\omega+1)^2=\omega^2+2\omega+1$, but only three terms remain.
At a common exponent, the coefficient is the sum of the pairwise coefficient products.
The product over the fiber on p.~159 would give $1$ in place of $2$ at exponent $1$.
A whole fiber can also cancel, as at exponent $1$ in $(\omega+1)(\omega-1)$.
Thus neither a bijection nor an ordering of output terms by uncollected pairs is justified.
Case~3 on p.~161 also invokes the false prefix estimate of Theorem~46.

\medskip
\noindent\textbf{Partial correction.}
For $\rho(x)=S(\iota(x))$, each collected term $t$ of $ab$ satisfies
\[
 \rho(t)\le\rho(a)\cdot_s\rho(b).
\]
Indeed, apply the individual product and term bounds of van den Dries and Ehrlich \cite[Proposition~3.6 and Lemma~4.2(2), pp.~180--181]{vdDEhr00} (PDF pp.~8--9), then use multiplicativity of $S$ for natural products and the strong sum inequality on the finite fiber.
If $\nu(ab)<\omega$, the same bound holds for $\rho(ab)$ by a second finite sum.
For arbitrary supports, applying $S$ to \cite[Corollary~4.3, p.~181]{vdDEhr00} (PDF p.~9) gives
\[
 \rho(ab)\le\omega\cdot_s\rho(a)^2\cdot_s\rho(b)^2.
\]

\medskip
\noindent\textbf{Correction for arbitrary supports.}
For all surreal $a,b$, put $P=\rho(a)\cdot_s\rho(b)$.
Then
\[\rho(ab)\le P.\]
Together with the zero criterion and the strong sum inequality this proves that $\rho$ is a pseudo-absolute value.
The proof in Section~\ref{addendum:surd-proof} counts actual sign positions after collection and reduction.
An ordinal comparison for ordered families controls accumulation at limit support.
It uses no unproved product birthday estimate.

For $ab\ne0$, its birthday is below $P\cdot_o\omega$.
This is a consequence of the direct proof of the weaker surd statement, rather than an application of the stronger full birthday product estimate.
Consequently one finite $N$ bounds every proper collected prefix birthday by $P\cdot_o N$.
The stronger estimate $\iota(ab)\le\iota(a)\cdot_s\iota(b)$ remains open.
Correction~75 retains its independent proof.

\pagebreak

\subsection*{Correction 77: Translation and first reduction}
\label{erratum:translation-cells}

\noindent\textbf{Published location.}
Theorem~70, pp.~237--238 (PDF pp.~247--248), and the adjacent Corollaries~15--18, pp.~236--239 (PDF pp.~246--249).
See Theorem~\ref{addredintervalfailure} in the revision.

\medskip
\noindent\textbf{Two failures of the test.}
Take $b=1/2$, $c=1/4$ and $a=3/4+\omega^{-1}$.
The sign sequences of $b$ and $a$ begin with the same plus and minus.
Both coefficient ceilings in (3) are $1$.
Nevertheless
\[
 b+c=3/4<1<1+\omega^{-1}=a+c,
\]
so (2) holds.
The lower term matters.
If instead $a=3/4$, the upper endpoint $a+c=1$ has no minus sign.
First reduction fails, although no ordinal strictly below $\alpha_0(a+c)=1$ majorizes $b+c$.
Thus (1) and (2) can also disagree.

\medskip
\noindent\textbf{Correction.}
For $b<a$, first reduction fails after translation by $c$ exactly when
\[
 \exists\delta\in\ord\qquad \delta-a\le c\le\delta-b.
\]
Indeed, the two translated words share an initial segment through a minus exactly when the closed interval $[b+c,a+c]$ contains no ordinal.
Both endpoints must be included.
The subtractions are surreal.
This also tests first reduction after translation when the original pair exhibited second reduction.
It does not test the full relation on pairs with coefficients.

\pagebreak

\subsection*{Correction 78: Tuples and the options used by a term}
\label{erratum:coordinate-cuts}

\noindent\textbf{Published location.}
Theorem~41, pp.~122--123 (PDF pp.~132--133), Proposition~10(4), pp.~124--125 (PDF pp.~134--135), and the composition and adjunction rules of Definition~55, pp.~126--130 (PDF pp.~136--140).

\medskip
\noindent\textbf{Tuple representations.}
For both $(0,1)$ and $(0,0)$ the Cartesian products of all canonical Left sets and of all canonical Right sets are empty.
They cannot determine the tuple.
We withdraw the lexicographic reconstruction.
Keep one pair of sets per coordinate and apply cofinality, with strict betweenness, separately in each coordinate.
Inverse cofinality compares each representation with the canonical options of its own value.
Projection selects that coordinate's pair.
See Gonshor \cite[Theorems~2.6--2.9, pp.~10--12]{Gonshor} (PDF pp.~19--21).

\medskip
\noindent\textbf{Empty sides and source attribution.}
The simultaneous unary loops are inherited from Simon Rubinstein-Salzedo and Ashvin Swaminathan, \emph{Analysis on Surreal Numbers}, \emph{Journal of Logic \& Analysis} 6:5 (2014), \cite{R-SS}, Section~2.3, the adjunction and composition displays on pp.~9--10 (PDF pp.~9--10).
They persist in arXiv:1307.7392v3 (19 May 2015), Section~2.3, p.~7 (PDF p.~7).
No separate published correction of these loops was located.
In Example~11 the Left term $2xx^L-(x^L)^2$ for $x^2$ gives $0$ at $x=1$, $x^L=0$.
The canonical Right set of $1$ is empty.
Requiring a simultaneous Right choice erases that Left value and gives the empty cut of value $0$ instead of $1$.
The higher-arity extension is the dissertation's.

\medskip
\noindent\textbf{Correction.}
Assign only slots occurring in the chosen term.
An empty list of slots has one assignment.
A required empty slot permits none.
Compose by values and supply the inner option pairs separately.
Check the evaluated output cuts as in Correction~27.
This extends Correction~25's binder repair and preserves its choice of the Right family.

\medskip
\noindent\textbf{Further occurrences.}
Remark~21 and the proof of Theorem~42, pp.~131--132 (PDF pp.~141--142), again range over both sides at once.
At $x=0$ this loses even the constant Left term $0$, changing $\game{0}{}$ to $\game{}{}$.
Take the union separately over the terms on each side, with the assignments just described.
The same convention applies to the transport calculation in the retained revision.
It supplies no reason for a field isomorphism to transport a simplest separator.

\pagebreak

\subsection*{Correction 79: The generators of a family of terms}
\label{erratum:actual-generators}

\noindent\textbf{Published location.}
Definition~57, pp.~141--143 (PDF pp.~151--153), especially the ancestors and $\mathcal G^*$ on p.~143, and Lemmas~12--13 and Theorem~52, pp.~173--174 (PDF pp.~183--184).

\medskip
\noindent\textbf{Defect.}
The equality $VR(\mathcal G^*)=\sup_i VR(g_i)$ ignores the extra symbols used to construct the $g_i$.
For instance the product $\chi_{\ge\epsilon_0}\chi_{\le\epsilon_0}$ takes only the values $0,1$, hence has rank zero.
Its threshold presentation uses the constant $\epsilon_0$, of rank one.
Even for a specified family, composition can raise VR, as shown in Revision~26.

\medskip
\noindent\textbf{Correction.}
Fix the presentations and their direct dependencies, including named parameters, with arities and a joint evaluation Class.
From a set of roots, adjoining the dependencies of each member at each finite step gives a set of codes, provided each dependency list is a set.
The union is least for this assignment.
We make no claim of an intrinsic least set over all presentations of the same function.

For a set-indexed family of actual unary generators, write $M,N$ for their respective VR and BVR suprema, assumed ordinal.
For the finite term closure $\mathcal C$ containing those generators,
\[
 M\le VR(\mathcal C)\le M+1,\qquad BVR(\mathcal C)=N.
\]
If $M=0$, then $VR(\mathcal C)=0$.
Preservation of a common tree passes to finite terms by induction.
The VR upper bound follows from the global bridge, with epsilon trees sufficing at zero.
For mixed arities require preservation on the corresponding Cartesian powers of the tree.
Apply these conclusions to $\mathcal G^*$ only after checking the generators and the operations of that ring.
Corollary~\ref{genebounds} supplies a sufficient condition for a common level.

\medskip
\noindent\textbf{Term closure and generation.}
For Definition~57 and Proposition~12 on pp.~143--144 (PDF pp.~153--154), choose construction codes at the least stages of the roots.
Earlier adjunction dependencies descend.
Simultaneous substitution into binary arithmetic absorbs polynomial operations at positive stages.
Thus the chosen ancestors remain in the root stage.
For Proposition~33, pp.~221--222 (PDF pp.~231--232), use all typed finite terms for $\mathcal G^*$.
Polynomial combinations taken only after composition need not allow substitution inside a generator.
The occurrence argument uses the true fragment and does not follow from a list of selected axioms.
See Proposition~\ref{gstaristg}.

\pagebreak

\subsection*{Correction 80: Recursive bounds and equality}
\label{erratum:recursive-bounds}

\noindent\textbf{Published location.}
Theorem~53 and Corollary~11, pp.~175--178 (PDF pp.~185--188).

\medskip
\noindent\textbf{Defect in the induction.}
The bound below $\varphi_{\mu+2}(\gamma)$ on p.~176 does not give the asserted bound by $\varphi_{\mu+1}(\gamma)$.
Replacing a predecessor output by a particular Veblen ordinal on p.~177 also lacks a comparison argument.

\medskip
\noindent\textbf{Counterexample to sufficiency for equality.}
Put $c_0=\varphi_\omega(0)$ and $c_{n+1}=\varphi_\omega(c_n)$.
Use no Left terms and the constant Right terms $t_n(x)=c_n$.
Normality gives a strictly increasing sequence with supremum the least fixed point $\varphi_{\omega+1}(0)$ of $\varphi_\omega$.
Each $c_n$ is an epsilon number and each constant has VR $\omega$, since $\varphi_\omega(0)\le c_n<\varphi_{\omega+1}(0)$.
Thus $\tau=\alpha=\mu=\omega$ in the printed notation.
At $\gamma=0$ and $x=0$ the surds $\rho(t_n(0))=c_n$ satisfy the printed lower bounds $\varphi_n(0)$ and are cofinal in the required height.
Yet $0$ is the simplest separator at every input, so $VR(f)=0$.

\medskip
\noindent\textbf{Correction.}
For the option presentations of Proposition~\ref{prop:unary-option-bound}, a common primitive BVR bound $m$ gives $VR(f)\le BVR(f)\le m+1$.
A common primitive VR bound $M$ gives $M+2$.
Given $VR(f)\le a+1$, equality holds exactly when, for some $\gamma$ and some $x\in\sur(\epsilon_\gamma)$, no separator of the evaluated options lies in $\sur(\varphi_{a+1}(\gamma))$.
This is failure at level $a$ by simplicity.
Corollary~\ref{genebounds} now requires a well-founded system of specified presentations.
Definition~57 now supplies such a system for set-indexed construction codes with joint evaluation.
Internal calls decrease the natural sum of birthdays.
External calls follow the construction.

\medskip
\noindent\textbf{Which ranks are charged?}
The statement on p.~175 charges option functions, the proof their ingredients.
A slot may yield several values at one input.
If every evaluated option on the epsilon input tree has surd below $\varphi_{m+1}(\gamma)$ for each $\gamma$, the bound is $m+1$.
Equality in VR forces cofinal option surds at a failed test.
In contrast, primitive VR bounded by $\omega$ allows rank $\omega+2$ with countably many schemata.
See Propositions~\ref{prop:direct-options} and~\ref{prop:sharp-gates}.

\pagebreak

\subsection*{Correction 81: Genetic adjunction in finite arity}
\label{erratum:finite-arity-adjunction}

\noindent\textbf{Published location.}
Definition~55, pp.~126--130, especially p.~129 (PDF pp.~136--140, especially p.~139), and Definition~57, pp.~141--143, especially p.~142 (PDF pp.~151--153, especially p.~152).

\medskip
\noindent\textbf{Correction and expansion.}
The symbols $f_n$ in Definition~57 leave the scope of recursion unspecified.
The option vectors in Definition~55 omit unchanged coordinates and do not say how to supply arguments to earlier operations of different arities.
This ambiguity arises in our extension of the unary adjunction of Rubinstein-Salzedo and Swaminathan \cite[\S2.3, p.~9]{R-SS} (also arXiv:1307.7392v3, p.~7).

For each positive finite arity $n$, adjoin one fresh symbol $f$ at a time.
Repeat this construction independently for as many symbols of each arity as desired.
With current variables $x_i$ and Left and Right slots $v_i,w_i$, allow precisely the recursive calls
\[
 f(\bar u),\qquad
 \bar u\in\left(\prod_{i=1}^n\{v_i,x_i,w_i\}\right)
                   \setminus\{\bar x\}.
\]
On canonical options at least one coordinate becomes simpler and none becomes more complex.
Thus the natural sum of birthdays decreases.
For multiplication this allows $M(x^L,y)$ as well as $M(x,y^L)$.
For the omega map the only recursive calls are on the two option slots.

Adjoin these formal calls and applications of earlier operations to ordered lists of option slots of the required lengths to form $K_f$.
An earlier $r$-ary operation in the affine layer takes an $r$-vector $A\bar x+\bar b$, with $A$ of size $r\times n$ over $K_f$.
Retain the dissertation's localization at positive expressions using only earlier operations and the termwise evaluation, order and uniformity tests of Correction~78.

At stage $\alpha>0$ use $S^\alpha$ for the earlier operations.
The family $\mathcal F^\alpha$ collects the successful adjunctions.
This specifies the presentations used in Proposition~12 and Theorems~52--53.
Their ancestor and rank estimates require separate proofs.
\pagebreak

\subsection*{Correction 82: Uniformity of the value of a number cut}
\label{erratum:number-uniformity}

\noindent\textbf{Published location.}
The uniformity definition and Remark~19, pp.~123--124 (PDF pp.~133--134), and Remark~21 and Theorem~42 with proof, pp.~131--132 (PDF pp.~141--142).

\medskip
\noindent\textbf{Distinction.}
The earlier game convention compares the option families produced by a given rule.
The proof of Theorem~42 instead compares values.
For numbers, fix the Left term $-v^2-1$ and no Right terms.
The output is always $0$, since every Left value is negative.
At $1/2$ the canonical input gives the Left set $\{-1\}$, whereas $\game{1/4}{3/4}$ gives $\{-17/16\}$.
The latter fails even to dominate the former.

\medskip
\noindent\textbf{Correction.}
Fix an admitted form of expression with a total canonical recursion.
On each set representation of the input, the evaluated sides must strictly bracket the canonical result and dominate its canonical options, upward on the Left and downward on the Right.
This is necessary and sufficient for equality of the output values by Gonshor \cite[Theorems~2.6 and~2.9, pp.~10, 12]{Gonshor} (PDF pp.~19, 21).
Use this test in number adjunction and composition.
It concerns the chosen presentation and leaves the earlier game convention separate.
See Theorem~\ref{equivuniformity}.

\pagebreak

\subsection*{Revision 83: Transport of an expanded structure}
\label{erratum:expanded-transport}

\noindent\textbf{Revision location.}
The first claim in the retained proof at Proposition~\ref{sursatstg} (\texttt{mainv2.tex}, lines 2989--3006).
The argument tried to carry a genetic recursion across an isomorphism of ordered fields.
Neither its specified interpretation nor the simplicity relation is supplied by the reduct.

\medskip
\noindent\textbf{Correction.}
An embedding of real closed ordered fields respects operations defined in both fields by the same graph formulas over corresponding parameters, by quantifier elimination.
Thus the map respects the additional function tables in the atomic diagram.
For arbitrary genetic symbols even existence of an expanded embedding can fail.
With the standard-natural-number indicator of Proposition~\ref{prop:witness-naturals}, compactness gives a model having a marked element above every numeral.
The intended predicate has no such point.
This obstructs the representation step before initiality or exhaustion is considered.

\pagebreak
\subsection*{Revision 84: The base at a limit index}
\label{erratum:limit-base}

\noindent\textbf{Revision location.}
The base definition preceding Proposition~\ref{sursatstg} and Conjecture~\ref{limitvrstructure}.
At a nonzero limit $\alpha$ an estimate on epsilon inputs below the output height $\varphi_\alpha(\gamma)$ need not give invariance there.
Proposition~\ref{prop:witness-limit} exhibits failure at $H=\varphi_\omega(0)$ with $g_H(\epsilon_0)=H$.

\medskip
\noindent\textbf{Correction.}
Keep the shorter height only with an independent preservation proof.
For unary generators of common VR bound $\alpha$ use $\varphi_{\alpha+2}(\gamma)$ in general, retaining $\epsilon_\gamma$ at zero.
Check all constants and arities.
With a common preservation level $m$ use $\varphi_{m+1}(\gamma)$.
These choices give structures.
Their theories require a further argument.

\pagebreak
\subsection*{Revision 85: Transfer of the true fragment}
\label{erratum:true-fragment}

\noindent\textbf{Revision location.}
Proposition~\ref{sursatstg}, its use in the retained universality argument, and Conjecture~\ref{zerovrstructure}.
The assertion about the full surreal interpretation was made for the true $\forall\exists$ fragment of the base.
The published Definition~83, p.~220 (PDF p.~230), instead selects axioms.

\medskip
\noindent\textbf{Counterexample and replacement.}
The rank-zero function $D$ preceding Proposition~\ref{prop:witness-limit} vanishes on the first epsilon tree but takes value $1$ at $\epsilon_0$.
Thus $\forall x\exists y\,(y=0\land D(x)=0)$ fails already on the second tree.
Directed unions preserve this fragment when the stages are themselves models with coherent inclusions.
The proposed chain does not establish this for the intended expansion, nor does it prove coverage.
The claimed universal model does not follow.

\pagebreak
\subsection*{Revision 86: Failure of the proposed test for model completeness}
\label{erratum:rank-zero-conjecture}

\noindent\textbf{Revision location.}
Conjecture~\ref{mctheory1} (\texttt{mainv2.tex}, lines 3773--3775).
The published Conjectures~1--2, pp.~224--225 (PDF pp.~234--235), concern continuity and o-minimality.

\medskip
\noindent\textbf{Resolution.}
Proposition~\ref{prop:witness-naturals} refutes sufficiency of rank zero and preservation of real inputs for the retained theory.
An embedding between models of the complete base theory fails to reflect an existential formula with a parameter.
Both are also models of its true $\forall\exists$ fragment.
The separate conjecture about necessity of eventual partial rank zero remains open.
No conclusion about the selected scheme is drawn without checking its language and axioms.

\pagebreak

\subsection*{Correction 87: Shortened selective play}
\label{erratum:shortened-selective}

Definition~51(6), p.~117 (PDF p.~127), repeats a move in the first component in reverse order and omits the Left move in the second component alone.
For $G=-1,H=1$ every printed Left option requires a nonexistent $G^L$, yet Left can move in $H$.
The three Left moves when both components are nonterminal are
\[
 G^L\medtriangleup H,\qquad G\medtriangleup H^L,\qquad
 G^L\medtriangleup H^L .
\]
This agrees with Aaron N. Siegel, \emph{Combinatorial Game Theory} (AMS, 2013), Chapter~I, \S4, Figure~4.9, \cite[p.~41]{CGT}.
The Right list and immediate ending at a terminal component stand.
Termination concerns the form with no moves.
Equality of values with zero does not suffice.

\pagebreak
\subsection*{Correction 88: Selective play and ordered tuples}
\label{erratum:selective-sum}

Proposition~9, pp.~121--122 (PDF pp.~131--132), claims $1\lor(-1)$ is fuzzy with zero.
Its ordinary selective cut is $\game{-1}{1}=0$.
A Cartesian tuple supplies coordinates.
A compound additionally specifies moves and an ending rule.
No conclusion about inclusion of Classes follows without choosing a coding.
In fact on number forms the ordinary selective rule gives addition by Proposition~\ref{prop:selective-sum}.

Remark~20, p.~125 (PDF p.~135), proposes recovering primitive recursion using ordinal and sequential play.
We retain that as a question.
Proposition~\ref{prop:natural-grid} uses a set of terms encoding the values instead.
It does not prove a finite simulation by those compounds.

\pagebreak
\subsection*{Correction 89: Addition and negation by recursion}
\label{erratum:sum-negation-calls}

Corollary~6 and proof, pp.~140--141 (PDF pp.~150--151), write the unchanged tuple in the addition call and reverse the output inequalities for negation.
For addition move in just one coordinate per term, using every coordinate in turn.
For negation a Right input option gives a Left output option, so $-x^R<-x<-x^L$ whenever both are present.
These are the ordinary arithmetic cuts, with the independent assignments of Correction~78.
The natural sum of birthdays decreases on every canonical call.

\pagebreak
\subsection*{Clarification 90: Semialgebraic sets}
\label{erratum:semialgebraic-convention}

Definition~48, p.~107 (PDF p.~117), calls a set $\mathcal W(S)$ with $S$ finite \emph{semi-algebraic}.
This follows the convention of \cite[Definition~2, p.~88]{Stengle1974} (p.~95 of the journal volume PDF).
In Section~\ref{rag} we call these sets \emph{basic closed semialgebraic over $R$} and use \emph{semialgebraic over $R$} for finite Boolean combinations of polynomial sign conditions over $R$.

The distinction matters for projection.
The equation $xy^2=1$ can be written as two weak inequalities.
Over a real closed field its projection onto the first coordinate is $x>0$, which is not closed in the order topology.
Proposition~\ref{prop:witness-naturals} uses the Boolean convention with real parameters.
The systems in the Positivstellensatz of Theorem~\ref{positivstellensatz} are unchanged.

\pagebreak
\subsection*{Correction 91: Surjectivity on a truncation}
\label{erratum:designated-surjections}

\noindent\textbf{Published location.}
See pp.~220--221 (PDF pp.~230--231) for Definition~83 and Lemma~15, with Corollary~14 and Theorem~63 on p.~221.
These concern the selected axioms, distinct from the true fragment of Revision~85.

\medskip
\noindent\textbf{Defect.}
The fourth clause lists monotonicity, injectivity and surjectivity but specifies axioms only for the first two.
The proof mentions surjections and then checks only injections.
Including the identity ensures that the images together cover the tree.
It gives no preimage for a particular function.
Even a globally onto function of rank zero can miss zero on the first epsilon tree while all its chosen dependencies preserve that tree.
See Proposition~\ref{prop:missed-zero}.

\medskip
\noindent\textbf{Correction.}
Specify a set $S$ of globally onto symbols, possibly empty.
Require $\forall y\exists\bar x\,g(\bar x)=y$ for each $g\in S$.
At height $\vartheta$ verify that the whole interpreted family preserves the tree, including parameters and ancestors.
The printed appeal to the rank of the roots at height $\varphi_{\alpha+1}(\gamma)$ does not establish this.
Check real closedness and the named ordered-field diagram of $Q_{\mathcal G}$.
Transfer each verified universal comparison separately, guarding the slots and divisions it uses.
For each designated surjection and each target in the tree require a preimage with every coordinate born strictly before $\vartheta$.

Lemma~\ref{veblenrankmodels} gives the exact test under these hypotheses.
Theorem~\ref{thm:scheme-union} uses directed unions of models.
Proposition~\ref{prop:onto-heights} supplies arbitrarily high suitable epsilon trees under joint evaluation and replacement.
This recovers coverage without asserting that every invariant tree is a model or that the inclusions are elementary.

\pagebreak
\subsection*{Correction 92: Set-stage reading of Class cuts}
\label{erratum:class-cut-reading}

\noindent\textbf{Published location.}
Page~17, Section~1.1, ``Cuts'' (PDF page~27), in the Cuesta--Dutari construction.

\medskip
\noindent\textbf{Defect.}
The published text treats an ordered Class $X$ uniformly as though $\mathscr C(X)$ were a Class whose elements were ordered pairs of cuts.
For proper-Class $X$, a cut may have proper-Class sides, and such a pair is not a set and therefore cannot be an element of an NBG Class.

\medskip
\noindent\textbf{Correction and note to the reader.}
The Class terminology is schematic for the limiting construction.
The formal construction is carried out at set-sized stages, using ordinary sets of cuts and transfinite induction.
Proper-Class cuts are handled only by predicates or by an explicitly specified coding; no Class of pairs of proper Classes is formed.
The Class-level object denotes the stabilized limit of the set-stage constructions.
The discussion is foundationally agnostic: NBG is a convenient optional top-down presentation, while the arguments otherwise use ordinary ZFC-style set theory.
This clarification does not affect the induction or ordinal-height truncation results.

\pagebreak

\subsection*{Correction 93: Simplicity and presentations of numbers}
\label{erratum:cut-simplicity}
On pp.~60 and 64--65 (PDF pp.~70 and 74--75), read the introductory identification of a realization class with a simplicity subtree in light of Notation~3 and Proposition~5.
The conditions $(L\mid R)$ are $l<x$ for each $l\in L$ and $x<r$ for each $r\in R$, indexed independently.
The number $L\mid R$ is their simplest realization when one exists.
Both $0\mid1$ and $\frac14\mid\frac34$ give $\frac12$, but the intervals differ.
Every realization extends the simplest one in the tree.
For timely presentations every extension is a realization.

We retain Ehrlich's tree order \cite[Proposition~2.3]{Ehr02} and apply Gonshor's cofinality and inverse cofinality theorems \cite[pp.~10, 12]{Gonshor} to the numerical value as in Correction~82.
The genetic definitions and the ranks are unchanged.
Proposition~\ref{prop:cut-tree-test} expresses preservation by the existence of an early enough separator.

\medskip
\subsection*{Correction 94: Cuesta--Dutari sections and analytic gaps}
\label{erratum:cut-boundaries}
Definitions~40--42, Theorems~14--16 and Remark~14, pp.~69--73 (PDF pp.~79--83), require a distinction between adjoining a cut and identifying its cut point.
In Theorem~14 equality of the presentations suffices.
Recovery of both side closures from the realizations alone requires an inhabited interval.
For an empty interval retain the exhaustive pair.

In Theorem~15 the two side equalities hold also for the strict Dedekind representation of a number.
They characterize at most one realization.
Exhaustion characterizes none.
For an analytic gap require in addition two nonempty sides and no cut point.
Theorem~16 compares values after reading the representative.
We retain the Cuesta--Dutari construction and separately project rational sections of the full order to their cut points for analysis.
This implements the exclusion of $1/\ord$ discussed on p.~73.
The projection is never used to construct the next birthday.

\pagebreak
\subsection*{Correction 95: Local suprema and infima}
\label{erratum:local-cuts}
On pp.~183--185 (PDF pp.~193--195), Notation~5 cuts a level set against its complement.
For $x^2\le1$ on $(-2,2)$ the set contains zero while its complement contains $-3/2$.
The sides fail separation.
Use the non-upper-bounds and upper bounds in the given tree instead.
Proposition~18 locates the new number in the next tree.
Membership in the level set does not follow.
The supremum of $(-1,0)$ is zero in a densely ordered field and is never attained.
Proposition~19 concerns eventual equality of actual internal endpoints.
Theorem~55 now uses order convergence of the new numbers and their duals, with explicit empty-set conventions.
Equivalence with the limit of Definition~42 is a separate question.

\medskip
\subsection*{Correction 96: Coherence of the local cuts}
\label{erratum:local-coherence}
Conjecture~4, p.~226 (PDF p.~236), uses $S_\gamma$ without defining it.
With the new meaning in Correction~95, strict prefix coherence is equivalent to reflection of witnesses above each old threshold.
It can fail even at rank zero, as shown in Section~\ref{sec:cut-witnesses}.
Restricting a fixed lower class instead gives unconditional coherence.
We distinguish these readings without attributing either definition to the printed conjecture.

\medskip
\subsection*{Revision 97: Endpoints and isolated points}
\label{erratum:isolated-reflection}
For Lemma~16, pp.~222--223 (PDF pp.~232--233), retain the withdrawal in Correction~33.
Proposition~\ref{prop:cut-endpoints} gives a conditional replacement.
An ambient supremum already in the smaller structure is its internal supremum of the trace exactly when witnesses above old thresholds reflect.
An isolated point is captured if an interval with old parameters isolates it and existence in that interval reflects.
Characteristic-function closure alone supplies neither assertion.

\pagebreak

\subsection*{Correction 98: The canonical birthday recursion}
\label{erratum:birthday-presentation}
Theorem~3, p.~22 (PDF p.~32), concerns the rule that places the birthdays of all options on the Left.
In the published calculation the substituted cut need not have value $\iota(a)+1$.
For $a=\omega$ its options are the birthdays of $\pm(\omega-n)$ for $n<\omega$.
These are $\omega+n$ by the sign expansions, so the value is $\omega\cdot 2$.
For nonuniformity it suffices to test the two presentations $\emptyset\mid\emptyset$ and $\{-1\}\mid\{1\}$ of zero.
The rule gives $0$ and $2$, respectively.
Its failure of uniformity excludes this presentation from genetic adjunction.
Whether a different admissible presentation computes $\iota$ remains open here.

\medskip
\subsection*{Correction 99: The sup property and set-indexed options}
\label{erratum:sup-property-counterexample}
Conjecture~3, pp.~225--226 (PDF pp.~235--236), requires numerical endpoints for nonempty bounded level classes.
Boundedness alone allows gaps.
Retain Correction~53 for the two inequalities.
Under the revised adjunction rules a countable family of Left terms $-(x-n)^2$ for $n<\omega$, with no Right terms, gives the characteristic function of the nonnegative integers.
On $(-1,\omega)$ its superlevel class at $1$ has no least upper bound in $\sur$.
Thus the conjecture fails for the family admitted here.
The criterion of Theorem~\ref{thm:stage-order-limit} remains valid.

\medskip
\subsection*{Correction 100: Preservation of simplicity}
\label{erratum:simplicity-preservation}
Conjecture~5, p.~226 (PDF p.~236), leaves the term \emph{non-trivial} unspecified.
Negation preserves strict sign prefixes.
Even among strictly increasing entire genetic functions, the second iterate of the omega map preserves simplicity and differs from every member of the stated Veblen hierarchy already at zero.
Replace the proposed classification by the question of which further hypotheses could single out that hierarchy.

\pagebreak
\subsection*{Correction 101: Limits at an analytic gap}
\label{erratum:gap-cauchy}
In Propositions~6 and~7, pp.~84--86 (PDF pp.~94--96), the appeal to Theorem~17 presupposes a numerical limit.
Projection leaves a genuine analytic gap unchanged.
We add the Cauchy condition on the punctured neighborhoods of the argument.
Then the gap can be bracketed by numbers arbitrarily close to one another.
Normal form comparison excludes Type~II and forces the exponents of a Type~I gap to tend to $\cat{Off}$.
The argument uses differences of numbers only.

For necessity of the qualification, $\omega^{x^2}$ approaches the Type~II gap above the finite numbers as $x$ approaches zero through nonzero values.
This function fails the Cauchy condition there.
The distinction already appears in the hypotheses for sequences in Rubinstein-Salzedo and Swaminathan \cite{R-SS}, arXiv version~3, Lemmas~26--27, pp.~18--19.
The error concerns the application to functions in this dissertation.
The numerical limit laws retain their separate hypotheses.

\pagebreak

\subsection*{Correction 102: Topology and intermediate values}
\label{erratum:rss-continuity}
On pp.~61 and 73 (PDF pp.~71 and 83) the introductory descriptions omit a hypothesis stated in Theorem~19, pp.~89--90 (PDF pp.~99--100).
Rubinstein-Salzedo and Swaminathan require continuity for their topology of set-indexed unions of open intervals \cite{R-SS} (arXiv version~3, Definitions~7 and~10, Lemmas~35--36 and Theorem~37).
Convex classes are connected in that topology.
Total disconnectedness refers to the unrestricted order topology.

Geneticity alone gives no intermediate value theorem.
On $[0,1]$ the entire genetic function $x\mapsto\omega^{x^2}$ takes the endpoint values $1$ and $\omega$ and misses $2$.
Its inverse image of the open ray below the gap $\infty$ is the singleton $\{0\}$.

The last clause of the published Theorem~19 draws on the discussion following the IVT in \cite{R-SS} (arXiv version~3, p.~23 and footnote~5).
Taken literally, the proposed test by intervals of arbitrarily small width fails even for the zero function at $\infty$.
Correction~101 explains the obstruction.
The revised text gives the conclusion warranted by the IVT on intervals whose numerical endpoints have opposite signs under the function.

\pagebreak

\subsection*{Correction 103: Maximum and truncated subtraction}
\label{erratum:genetic-maximum}
On p.~191 (PDF p.~201), Definition~69 proposes
\[
 M(x,y)=\game{x^L,y^L}{x^R,y^R}.
\]
At $x=1$, $y=-1$ the canonical presentations give $\game{0}{0}$.
The options fail strict separation, so the formula does not define a surreal number for every pair.

Retain the truncated subtraction of Definition~70.
With the unit step $U=\chi_{\ge 0}$ of Correction~6, put
\[
 x\dotminus y=(x-y)U(x-y),\qquad M(x,y)=y+(x\dotminus y).
\]
If $x<y$ the difference is truncated to zero and $M(x,y)=y$.
If $x\ge y$ it is $x-y$ and $M(x,y)=x$, including at equality.
These operations are genetic by composition.
In Propositions~20 and~21 use level-zero preservation for binary operations.
The maximum is an input, and each epsilon-height tree is closed under subtraction and contains zero.

\medskip
\subsection*{Correction 104: Minimum}
\label{erratum:genetic-minimum}
On p.~191 (PDF p.~201), Definition~71 gives
\[
 x\chi_{>0}(y\dotminus x)+y\chi_{>0}(x\dotminus y)
       +x\chi_{=0}(y\dotminus x).
\]
With the thresholds of Correction~6 the last summand contributes $x$ whenever $x\ge y$.
For $x>y$ the sum is $x+y$, giving $3$ at $(2,1)$.
Replace it by the genetic function
\[
 m(x,y)=x-(x\dotminus y).
\]
This is $x$ for $x<y$ and $y$ for $x\ge y$.
In Proposition~22 the minimum preserves level zero since it always returns an input.
The unary ranks are unchanged.

\pagebreak
\subsection*{Correction 105: The unit step and strong tameness}
\label{erratum:unit-step-tameness}
On p.~182 (PDF p.~192), Theorem~54 states that every entire genetic function is strongly tame.
We withdraw this assertion.
Even a bound on all the values of a function gives no finite partition satisfying the strict signs of Definition~64.

Take the genetic unit step $U=\chi_{\ge 0}$ on $(-1,1)$ at threshold zero.
It takes both values $0$ and $1$, yet every point of $(-1,0)$ has value zero.
Each such point would have to be a partition endpoint.
There are infinitely many, even in the relative interval of any epsilon-height tree.
Allowing endpoints in the corresponding Dedekind completion does not help.

We retain the strict inequalities of Fornasiero, \emph{Recursive definitions on surreal numbers}, \cite[Definition~3.13, p.~12]{Fornasiero2006RecursiveDO} (arXiv version~1), as in Correction~44.
The inference from the rank bound to strong tameness is the dissertation's own.
The \hyperref[proof:strict-samples]{criterion following Theorem~\ref*{tame}} gives a necessary and sufficient condition by counting adjacent pairs in finite samples, including equality at either endpoint.

\medskip
\subsection*{Correction 106: The unit step in generalized truncation}
\label{erratum:step-truncation}
Example~4, p.~187 (PDF p.~197), following Definition~66 on pp.~186--187 (PDF pp.~196--197), takes $g=\chi_{\ge 0}$ but uses the values $\pm1$ of the sign function on nonzero arguments.
The step takes the values $0,1$.
For either function the assertion $\nrgene{g}{n}=\unlhd$ for all $n$ fails.

Truncating $b=\omega^2+\omega$ at $\omega$ gives $a=\omega^2$.
Both are positive and purely infinite.
With $z=w=0$ and $r=2$, the successor clause gives $1\nrgene{g}{1}2$.
In contrast, $1\not\unlhd 2$ by Correction~58, since an ordinary truncation retains the coefficient of every term it keeps.
We withdraw the rank comparison.
This calculation uses a proper inner truncation and requires no foundation rank.

\pagebreak
\subsection*{Correction 107: A direct proof of Theorem 17}
\label{erratum:numerical-limit}
In the proof of Theorem~17, pp.~81--84 (PDF pp.~91--94), a typesetting error affected the lower estimate on p.~83 (PDF p.~93).
Both inequality signs should be reversed.
\[
 \begin{array}{lll}
 \text{As printed} & \mathfrak l-\epsilon\le f(y_\alpha)
                    & M\ge\mathfrak l-\epsilon \\[3pt]
 \text{Corrected}  & \mathfrak l-\epsilon\ge f(y_\alpha)
                    & M\le\mathfrak l-\epsilon
 \end{array}
\]
Indeed, if the lower estimate fails, every punctured neighborhood of $a$ contains a point where $f$ is at most $\mathfrak l-\epsilon$.
Thus every eventual lower bound is at most $\mathfrak l-\epsilon$, and so is their supremum $M$, contrary to $M=\mathfrak l$.

We have found a shorter direct argument for both directions of the theorem.
At a numerical limit, the eventual strict lower and upper bounds give the required estimates on a common punctured neighborhood.
Conversely, the estimates recover the two strict sides of $\mathfrak l$.
This avoids subtracting endpoints in the analytic completion and covers the possibility of a different numerical limit omitted from the case distinction on pp.~83--84.
The statement of Theorem~17 is unchanged.

\medskip
\subsection*{Correction 108: The product of two limits}
\label{erratum:product-limit-tolerances}
In the multiplication proof of Theorem~18, pp.~88--89 (PDF pp.~98--99), a typesetting error on p.~88 left $1$ in place of $\epsilon$ in the numerators of $\epsilon_2$ and $\epsilon_3$.
Keep $\epsilon_1=\sqrt{\epsilon/3}$ and take
\[
 \epsilon_2=\frac{\epsilon}{3(1+|\mathfrak g|)},\qquad
 \epsilon_3=\frac{\epsilon}{3(1+|\mathfrak l|)}.
\]
Then $|\mathfrak g|\epsilon_2$ and $|\mathfrak l|\epsilon_3$ are each strictly less than $\epsilon/3$.
The mixed term is strictly less than $\epsilon_1^2=\epsilon/3$.
Thus the product error is less than $\epsilon$, as claimed.

\medskip
\subsection*{Correction 109: Discontinuity of the omega map}
\label{erratum:omega-discontinuity}
The proof of Corollary~5, p.~134 (PDF p.~144), overstates Archimedean separation.
It claims that $|\omega^x-\omega^y|$ is infinite whenever $x\ne y$.
For example, at $x=-1$ and $y=-2$ the difference is infinitesimal, since
\[
 0<\omega^{-1}-\omega^{-2}<\omega^{-1}.
\]

For $x<y$, every natural multiple of $\omega^x$ is less than $\omega^y$ \cite[Theorem~5.2, pp.~55--56]{Gonshor}.
Fix $x$ and take $\epsilon=\omega^x>0$.
For any $\delta>0$, the point $y=x+\delta/2$ satisfies $0<|x-y|<\delta$ and $\omega^y>2\omega^x$.
Thus $|\omega^y-\omega^x|>\epsilon$, which proves the corollary in the standard order topology.

\pagebreak

\subsection*{Revision 110: Continuity and the omega map}
\label{erratum:continuity-consequences}
The former items~18 and~19 of the proposal for $T_{\exp,\omega}$ in Section~\ref{Texpomega} occur only in the retained revision.
Item~18 allowed the input radius $t$ to depend on both $x$ and $y$.
For $x\ne y$, taking $t=|x-y|$ makes the antecedent $|x-y|<t$ false, and for $x=y$ the output error is zero.
Thus every function passes the test, including the omega map mentioned in the same item.
Item~19 allowed the output separation to depend on the pair of inputs.
It expressed injectivity, since for distinct outputs one can take half their distance.

We remove both items and give two $\forall\exists$ consequences in a remark after item~17.
Write $E(x)=\exp(x)$ and $W(x)=\omega^x$.
By (2) and (3), $E$ is an order isomorphism onto the positive ray.
Its continuity can therefore be expressed by requiring that for each $x$ and $s>0$ there be a $t>0$ with
\[
 E(x)-s<E(x-t)\quad\text{and}\quad E(x+t)<E(x)+s.
\]
By (4) and (6), $W(x)>0$.
For every $t>0$, (9) with $n=2$ gives $W(x+t/2)>2W(x)$.
Thus the fixed output tolerance $W(x)$ witnesses discontinuity at $x$.
Items~1--17 are unchanged.

\medskip
\subsection*{Correction 111: The reciprocal estimate}
\label{erratum:reciprocal-limit-estimate}
In the reciprocal proof of Theorem~18, p.~89 (PDF p.~99), the last comparison should be an equality.
With $\mathfrak l\ne0$ and $\epsilon_2=\mathfrak l^2\epsilon/2$ we have
\[
 \frac{1}{|\mathfrak l|}\frac{2}{|\mathfrak l|}\epsilon_2=\epsilon.
\]
The preceding strict inequality suffices.
Indeed, on the chosen punctured neighborhood, $|f(x)-\mathfrak l|<|\mathfrak l|/2$ gives $|f(x)|>|\mathfrak l|/2>0$, so the reciprocal is defined there and its error is strictly below this bound.
The reciprocal and quotient laws are unchanged.

\medskip
\subsection*{Correction 112: Composition at the inner limit}
\label{erratum:composition-inner-limit}
In the composition proof of Theorem~18, p.~89 (PDF p.~99), the estimate for $f$ requires $0<|y-\mathfrak g|<\delta_1$.
Substituting $y=g(x)$ gives only the upper bound on this distance.
If $g(x)=\mathfrak g$, the error $|f(g(x))-f(\mathfrak g)|$ is zero.
Otherwise the punctured estimate applies.
These two cases prove the stated composition law.

\pagebreak

\subsection*{Correction 113: Transitivity of nested truncation}
\label{erratum:nested-truncation-transitivity}
In the proof of Theorem~8, p.~57 (PDF p.~67), write $R_n$ for $\nrk_n$ as in Definition~30, p.~56 (PDF p.~66).
Two steps in the transitivity argument require correction.

\medskip
\noindent\textbf{Interchanged variables.}
For $m>0$, the witness to $yR_m z$ gives the standard forms
\[
 y=u+\sgn(r)\exp(b),\qquad z=u+r\exp(c)+w,\qquad bR_{m-1}c.
\]
In adapting the proof of Berarducci and Mantova, we interchanged the common prefix $u$ and the target $z$.
We have $u\unlhd z$.
If the witness to $xR_n y$, with $n>0$, selects the last term of $y$, then $x=u+\sgn(r)\exp(a)$ with $aR_{n-1}b$.
The required conclusion is $x\nrk z$.
The source uses consistent variables here.

\medskip
\noindent\textbf{The level after an ordinary truncation.}
The assertion that $xR_0y$ and $yR_mz$ imply $xR_mz$ comes from the proof of Proposition~4.8 in Alessandro Berarducci and Vincenzo Mantova, \emph{Surreal numbers, derivations and transseries}, arXiv:1503.00315v3 (30 July 2015), p.~17 (PDF p.~17) \cite[Definition~4.3 and Proposition~4.8, pp.~17--18]{BM00}.
It also appears in the published proof, \emph{J.~Eur.
Math.
Soc.}
\textbf{20} (2018), p.~357 (PDF p.~19).

Take $b=-\omega$ and
\[
 x=1,\qquad y=1+\exp(b),\qquad z=1+2\exp(b).
\]
Since $b\in\mathbb J^*$ and $\exp(b)<1$ is a monomial, the sums are in standard form.
We have $xR_0y$ and $yR_1z$ by $bR_0b$.
But the only term of $x$ has exponent $0\notin\mathbb J^*$, so $xR_1z$ is impossible.
Here $xR_0z$.
Conversely, $yR_0y$ and $yR_1z$ hold while $yR_0z$ fails, since the second coefficient changes.

\medskip
\noindent\textbf{Corrected implication.}
For all $n,m\in\omega$ we have
\[
 xR_ny\ \land\ yR_mz\quad\Longrightarrow\quad xR_nz\ \lor\ xR_mz.
\]
For $m>0$ an ordinary truncation of $y$ either retains $y$ or lies in the common prefix.
At positive levels, selecting an earlier term preserves the first witness, while selecting the last term reduces the assertion to the exponents.
The revised proof gives the induction.
The partial-order conclusion is unchanged.

\pagebreak

\subsection*{Correction 114: Passing Theorem 1}
\label{erratum:passing-one}
In Theorem~65, p.~230 (PDF p.~240), let $a,b>0$ and write $n=\operatorname{ind}(a)\in\N$ and $d=\operatorname{ind}(b)$ for the Conway leading exponents, using the notation of Correction~39.
Write $a=\omega^n r_0+u$, where $u$ consists of the lower terms.
The conditions $n\frown\ominus\sqsubseteq d$ and $0<r_0<1$ together imply $\reducedone{b}{a}$.
The converse fails in two ways.

Take $a=\omega-1$ and $b=\omega-2$.
Then $b<a<\alpha_0(b)=\omega$, so $\reducedone{b}{a}$, although both leading exponents equal $1$.
Even when the exponents differ, the requirement $r_0<1$ is too strong.
Keep $a=\omega-1$ and take $b=\omega^{1/2}$.
Again $b<a<\alpha_0(b)=\omega$, yet $r_0=1$.

\medskip
\noindent\textbf{Corrected criterion.}
\[
 \reducedone{b}{a}\quad\Longleftrightarrow\quad
 \begin{cases}
 b<a<\alpha_0(b), & d=n,\\
 n\frown\ominus\sqsubseteq d\ \land\ a<\omega^n, & d\ne n.
 \end{cases}
\]
The second line allows $r_0=1$ when $u<0$.

For $b<a$, agreement through a minus is equivalent to $a<\alpha_0(b)$, since the initial run of plus signs of $b$ has length $\alpha_0(b)$, its least ordinal majorant.
If $d>n$ then $b>a$.
If $d<n$, then $b<a$, $b<\omega^n$ and every ordinal below $\omega^n$ is less than $a$.
Thus we need $\alpha_0(b)=\omega^n$ and $a<\omega^n$.
The equality holds precisely when $d$ exceeds every ordinal below $n$, which for $d<n$ is the stated prefix condition.
The revised proof gives the comparison in detail.
The criterion concerns first reduction and does not by itself establish the later passing theorems.

\pagebreak

\subsection*{Clarification 115: The upper end of a reduction chain}
\label{erratum:reduction-chain-end}
In Theorem~28, pp.~100--101 (PDF pp.~110--111), the proof tests whether one can append a pair above every member of the chain.
To avoid potential confusion, we distinguish this question from whether the given index order has a last element and whether the chain is maximal under inclusion.

For example, the singleton $\{(1/2,1)\}$ has a last member.
The least ordinal upper bound of its first coordinates is $1$.
Adjoining $(1,1/3)$ leaves no possibility of extending the chain at its upper end.
One can still insert $(3/4,1)$ between the two members.
Indeed, the sign sequences of $1/2$ and $3/4$ agree through their first minus, and both begin with the sign sequence of $1$ followed by a minus.

For a nonempty chain $\mathfrak C$, write $\Omega_{\mathfrak C}=\alpha_0(a)$ for any $(a,r)\in\mathfrak C$.
Comparable pairs have the same initial run of plus signs, so this ordinal is the least ordinal upper bound of the first coordinates.
The chain attains $\Omega_{\mathfrak C}$ if and only if no admissible pair can be appended above all its members.
In that case the pair over $\Omega_{\mathfrak C}$ is the greatest member.
Otherwise we may append $(\Omega_{\mathfrak C},r_*)$ for any $r_*\in\R\setminus\D$.
For the empty chain the bound is $0$.

In the paragraph following Theorem~30, p.~102 (PDF p.~112), the projection has greatest element $\Omega_{\mathfrak C}$ after this extension whenever the bound was initially absent.
The description of the maximal elements in Theorem~29 is unchanged.

\pagebreak

\subsection*{Correction 116: Generalized nested truncation rank}
\label{erratum:generalized-nested-rank}
At the opening of Section~5.2, p.~185 (PDF p.~195), the reference for nested truncation should be item~7 of the original bibliography in place of item~11.
Berarducci and Mantova introduce the exponential relation in \emph{Surreal numbers, derivations and transseries} \cite[Definition~4.3, p.~17, Theorem~4.26 and Definition~4.27, pp.~23--24]{BM00} (arXiv:1503.00315v3).
Their rank supremum already uses strict predecessors, as in Correction~59.
The extension to arbitrary entire genetic functions is ours.

In Definition~66, pp.~186--187 (PDF pp.~196--197), the printed supremum includes $NR_g(x)+1$ because $x\nrgene{g}{0}x$.
Retain the finite levels, testing standard form on the summands that remain after omitting zeros.
For nonzero $x,y$ put
\[
 y\prec_g x\quad\Longleftrightarrow\quad
 y\nrgene{g}{}x\ \text{ and }\ y\ne x.
\]
When $\prec_g$ is well-founded and each predecessor collection is a set, define
\[
 NR_g(0)=0,\qquad NR_g(x)=\sup\{NR_g(y)+1\mid y\prec_g x\}
 \quad(x\ne0).
\]
Both hypotheses hold if $y\prec_g x$ implies $y<_s x$, since the proper sign prefixes of $x$ form a set and have smaller birthdays.

Genetic admission alone gives neither guarantee.
For $g=1+\chi_{\ge 0}$ the proper inner truncation of $\omega^2+\omega$ to $\omega^2$ with multiplier $1/2$ gives $2\prec_g 1$.
Negating both inner arguments and using multiplier $2$ gives $1\prec_g 2$.
The revised section also exhibits a genetic function for which every epsilon ordinal precedes $1$.

The example in Correction~106 remains valid.
The new remark following the example proves the simplicity criterion holds for both the unit step and the sign function, giving $NR_g(1)=0$ and $NR_g(2)=1$.

\pagebreak

\subsection*{Correction 117: The options of the exponential}
\label{erratum:exp-positive-options}
In Definition~72, p.~192 (PDF p.~202), put $v=x^L$ and $d=[v-x]_{2n+1}$, using the polynomial of Correction~35.
The published instruction to omit negative values misses $d=0$.
The proposed substitution for the Right denominator, $\chi_{>0}(d)d+\chi_{<0}(d)$, still vanishes at zero and gives $1$ when $d<0$.
Take $v=0$ and $n=0$.
At $x=1$ we divide by zero.
At $x=2$ the substitution gives the Right option $1$, below the Left option $\exp(0)[2]_1=3$.
The revision baseline omitted this paragraph altogether, giving the Right option $-1$ in the second example.

Use the odd truncations on each side only when positive.
In particular include $\exp(v)/d$ only for $d>0$.
The other denominator $[x^R-x]_n$ is always positive.
This restores the convention of Gonshor, \emph{An Introduction to the Theory of Surreal Numbers} (1986, reissued 2008), \cite[pp.~144--145, Theorem~10.1 and Corollary~10.1, pp.~147--149]{Gonshor} (PDF pp.~153--154, 156--158).
Zero is already a Left option.

For the entire genetic presentation put $a=\game{0,x}{}$, the least ordinal strictly above both $0$ and $x$, and $H(x)=\omega^{\omega^{a+1}}$.
With $s=\chi_{>0}(d)$ use
\[
 \frac{s\exp(v)+(1-s)H(x)}{sd+(1-s)}.
\]
For $d\le0$ this gives $H(x)$ with denominator $1$.
Indeed $x<a\le\omega^a$ and $g(a)\le a+1$, so $\exp(x)<\exp(\omega^a)=\omega^{\omega^{g(a)}}\le H(x)$ by \cite[Theorems~10.11 and 10.14, pp.~169--170, 176]{Gonshor}.
This additional Right bound retains the simplest separator.
Section~\ref{explogg} gives the full presentation of the same exponential.

\pagebreak
\subsection*{Revision 118: The graph of the leading Conway exponent}
\label{erratum:conway-exponent-graph}
The opening of Section~\ref{Texpomega} occurs only in the retained revision.
Write $W(t)=\omega^t$.
The proposed formula for $\operatorname{ind}(x)=y$ required $z>0$ for every $z$, so it failed at zero.
Even restricting $z$ to positive values leaves the last comparison false for $x=1$, $y=0$ and $w_1=1$.
It would require $\omega<W(w_2)<1$.

Using the notation of Correction~39, we replace the formula by
\[
 x\ne0\ \land\ \forall t\,
 \bigl((t<y\to W(t)<|x|)\land(y<t\to |x|<W(t))\bigr).
\]
For $a=\operatorname{ind}(x)$ the monomial $W(a)$ represents the Archimedean class of $|x|$.
Every lower monomial lies below $|x|$ and every higher one above it.
An exponent between two proposed answers would give contradictory inequalities \cite[Theorems~5.1--5.4, pp.~54--58]{Gonshor} (PDF pp.~63--67).
The additive valuation on nonzero inputs is $-\operatorname{ind}$.

The witness satisfies $\iota(a)\le\iota(W(a))\le\iota(x)$ \cite[Lemma~4.1, p.~181]{vdDEhr00} (PDF p.~9), using also the simplicity of $W(a)$ \cite[remark on p.~55]{Gonshor} (PDF p.~64).
Section~\ref{Texpomega} proves agreement on whole epsilon-height trees.
The displayed formula is quantified.
Naming the input and output puts a true instance in the elementary diagram.
The direct totality sentence has prefix $\forall\exists\forall$.
Item~(12) allows its shift to depend on the tolerance.
Section~\ref{addendum:witness-complexity} treats recovery of a $\forall\exists$ axiomatization in the same language as an open question.

\pagebreak
\subsection*{Revision 119: The ground diagram and the exponential}
\label{erratum:exp-omega-ground-diagram}
In item~(16) of Section~\ref{Texpomega}, which occurs only in the retained revision, write $E=\exp$ and $W(x)=\omega^x$.
Closed terms name each ordinal $\alpha<\epsilon_0$ and its negative.
The proposed identity $E(W(x))=W(W(x))$ need not hold at those terms.
At zero it says $e=\omega$.
For $x<0$ we have $E(W(x))<e<\omega<W(W(x))$, since $0<W(x)<1$ \cite[Theorems~5.2 and~10.2, pp.~55, 149--150]{Gonshor} (PDF pp.~64, 158--159).

For $x>0$ the identity holds exactly when $g(x)=x$, by $E(W(x))=W(W(g(x)))$ and injectivity of $W$.
Retain the two special values
\[
 E(W(1))=W(W(1)),\qquad E(W(W(-1)))=W(1).
\]
In the second equality the input to $g$ is $W(-1)=1/\omega>0$, and $g(1/\omega)=0$ \cite[Theorem~10.11 and examples, pp.~169--170]{Gonshor} (PDF pp.~178--179).

We take the true atomic and negated atomic sentences on closed terms of the given language in the induced structure on $\sur(\epsilon_0)$.
This restricts its atomic diagram to the original language, without the fresh names for arbitrary elements.
The ordinal instances of the identity have $0<\alpha<\epsilon_0$.
We keep the ordinal upper bound in item~(17) \cite[Theorems~10.14 and~10.17 and the following note, pp.~176, 181]{Gonshor} (PDF pp.~185, 190).
Section~\ref{Texpomega} justifies the choice of structure and the stated instances.

\pagebreak
\subsection*{Correction 120: Positive arguments of $g$}
\label{erratum:g-positive-arguments}
In Fact~5(5), pp.~192--193 (PDF pp.~202--203), both the natural and ordinal quantifiers include zero, although $g$ is defined only on positive inputs.
Read $g(n)=n$ for $0<n<\omega$ and restrict the ordinal formula to $\alpha>0$.

In the recursion there and in Theorem~56, p.~194 (PDF p.~204), take the input and all recursive Left arguments of $g$ to be positive.
For example, at $1$ the Left option $0$ supplies no call to $g$.
The proof uses $G(0)=0$ for the auxiliary function alone.
See Correction~36 and \cite[Theorems~10.11 and~10.14, pp.~169--170, 176]{Gonshor} (PDF pp.~178--179, 185).

\medskip
\subsection*{Correction 121: Ordinal bounds for fixed points of $g$}
\label{erratum:g-ordinal-bounds}
In Fact~5(5), p.~193 (PDF p.~203), the interval $[\epsilon_\alpha+\omega,\alpha]$ is empty since $\alpha\le\epsilon_\alpha$.
The index and the upper bound must vary separately.
For ordinals $\gamma,\alpha$ we have $g(x)=x$ if
\[
 \epsilon_\gamma+\omega\le x\le\alpha<\epsilon_{\gamma+1}
 \qquad\text{or}\qquad 1\le x\le\alpha<\epsilon_0.
\]
Both alternatives retain the ordinal upper bound \cite[Theorem~10.17 and following note, p.~181]{Gonshor} (PDF p.~190).

\pagebreak
\subsection*{Correction 122: Ranks of inverse functions}
\label{erratum:preimage-criterion}
Defects in the original construction of Veblen rank led us to revisit Lemma~14 and Examples~2--3, pp.~179--181 (PDF pp.~189--191).
Following Revision~26, we use $VR$ to measure growth from an epsilon tree and $BVR$ to test preservation.
For a bijection $f:\sur\to B$ with inverse $r$, restrict each input test for $r$ to $B$.
Writing $K_\alpha=\sur(\alpha)$, we replace the general equality of inverse ranks by the preimage criterion
\[
 VR_B(r,\gamma)\le a
 \quad\Longleftrightarrow\quad
 B\cap K_{\epsilon_\gamma}\subseteq f[K_{\varphi_{a+1}(\gamma)}].
\]
Indeed, the unique preimage of $y\in B$ is $r(y)$.
For $BVR_B(r)\le a$ use the same height $\varphi_{a+1}(\gamma)$ on both sides for every $\gamma$.
The genetic permutation following Lemma~\ref{inversevr} has both ranks zero and its inverse has both ranks one.

Proposition~23, pp.~200--201 (PDF pp.~210--211), retains its conclusion.
Each epsilon tree is closed under the omega map and under logarithms of positive elements \cite[pp.~183, 187, Remark~(2) and Corollary~5.5]{vdDEhr00}, read with \cite[p.~295]{vdDEhr01Erratum}.

\medskip
\subsection*{Correction 123: The ranks of $h$ and $g$}
\label{erratum:h-g-ranks}
For Proposition~25, p.~202 (PDF p.~212), and the reference on p.~196 (PDF p.~206), use the independent estimates
\[
 \iota(h(x))\le\omega^{\iota(x)+1}\quad(x\in\sur),\qquad
 \iota(g(y))\le\iota(y)+1\quad(y>0)
\]
of \cite[Lemma~3.1, p.~10 of v1]{AvDvH02} and \cite[Lemma~5.1, pp.~185--186]{vdDEhr00}, respectively.
Every epsilon height is a limit fixed by ordinal exponentiation with base $\omega$.
Hence both functions have $VR$ and $BVR$ zero on their domains.
Gonshor's inverse identities \cite[Theorems~10.11--10.12, pp.~169--172]{Gonshor} (PDF pp.~178--181) then give $h[\sur(\alpha)]=\sur(\alpha)_{>0}$ at every epsilon height $\alpha$.

\pagebreak

\subsection*{Correction 124: The recursion for $\lambda$}
\label{erratum:lambda-coefficients}
In Definition~78, p.~208 (PDF p.~218), use two independently varying positive integers $h,k$ and the canonical options of $x$.
The recursion is
\[
 \lambda(x)=
 \game{k,\ \exp_h\bigl(k\log_h(\lambda(x^L))\bigr)}
      {\exp_h\bigl(\tfrac1k\log_h(\lambda(x^R))\bigr)} .
\]
The recursive arguments in the published definition are already $\lambda$-values.
The corrected ranges keep the divisor nonzero, including at $x=-1$ with Right option $0$.
The constant Left family is present for every $x$.
The map is total \cite[Definition~5.12 and Proposition~5.13, pp.~27--28]{BM00}.

\medskip
\subsection*{Correction 125: The ranks of $\kappa$}
\label{erratum:atomic-kappa-ranks}
In Proposition~29, pp.~205--206 (PDF pp.~215--216), revisit the original Veblen rank argument to distinguish growth from preservation.
The recursive values at options of $x$ have birthdays strictly below $\epsilon_{\iota(x)}$ by induction.
The finite exponential and logarithmic iterates remain there, using positive infinite inputs for the logarithms.
Taking the simplest separator gives $\iota(\kappa(x))\le\epsilon_{\iota(x)}$.
At $\alpha=\varphi_2(\gamma)$, $\epsilon_\alpha=\alpha$, so $\kappa$ preserves $\sur(\alpha)$.
The value $\kappa(1)=\epsilon_0$ gives the lower bound.
Thus $VR(\kappa)=BVR(\kappa)=1$.

\medskip
\subsection*{Correction 126: The ranks of $\lambda$}
\label{erratum:atomic-lambda-ranks}
For Proposition~31, pp.~208--211 (PDF pp.~218--221), apply Correction~124 on both sides.
The same epsilon tree is a field, so the positive integer multipliers and their reciprocals preserve the required bound.
The option birthdays may be cofinal in that height.
Use $\iota(\lambda(x))\le\epsilon_{\iota(x)}$ for the separator.
Retesting at $\varphi_2(\gamma)$ proves preservation.
The proof now verifies $\lambda(\omega)=\epsilon_0$, the witness in Correction~45.
Hence $VR(\lambda)=BVR(\lambda)=1$.

\pagebreak

\subsection*{Correction 127: Closure under the two log-atomic maps}
\label{erratum:atomic-closure}
For Theorem~60, p.~211 (PDF p.~221), the intended assertion at $\alpha=\varphi_2(\gamma)$ is
\[
 \kappa[\sur(\alpha)]\subseteq\sur(\alpha),\qquad
 \lambda[\sur(\alpha)]\subseteq\sur(\alpha).
\]
Corrections~125 and~126 prove these inclusions for every $\gamma$ and every branch of birthday below $\alpha$.
Each intermediate value remains in the tree, so every finite composition preserves it.
Proposition~\ref{prop:atomic-heights} also determines the full range of invariant heights.

For the exp-log class of $\kappa(a)$ or the level of $\lambda(a)$, the trace on this tree is nonempty exactly when $a\in\sur(\alpha)$.
Indeed the simplest member is an initial segment of every witness, and the maps preserve simplicity.
The trace may still be proper.
For example, the class of $\omega$ meets the tree at $\omega$, while $\omega+\omega^{-\alpha}$ is outside the tree.
The discussion following the proposition distinguishes operation closure from the witness requirements of the expanded $\forall\exists$ theory.

\medskip
\subsection*{Correction 128: The cut for negative ordinal indices}
\label{erratum:negative-kappa}
On p.~207 (PDF p.~217), immediately before Proposition~30, we omitted the word \emph{infinite}.
The number
\[
 \kappa(-\alpha)=\game{m}{\log_n(\kappa(-\beta))}
 \qquad(m,n\in\N,\ \beta<\alpha)
\]
is the simplest positive infinite number below the indicated Right options, since it must exceed every natural number \cite[Remark~5.25, p.~30]{BM00}.

\pagebreak

\subsection*{Correction 129: Bounds in ordered groups}
\label{erratum:odag-bounds}
In \S9.2.0.2, pp.~252--253 (PDF pp.~262--263), our reversal of the two sides of the interval derives from David Marker's \emph{Model Theory: An Introduction} (2002), in the proof preceding Corollary~3.1.17 \cite[p.~80]{Mar01}.
The repair is Marker's own.
In his notation $m_i x>h_i$, his erratum \cite[Chapter~3, p.~80, lines~19--20]{MarkerErrata} gives, when both sides occur,
\[
 k_0=\max_{m_i>0}h_i/m_i,\qquad
 k_1=\min_{m_i<0}h_i/m_i,\qquad k_0<x<k_1 .
\]
Indeed $x>0$ and $-x>-1$ give $0<x<1$, whereas the printed order of the extrema would require $1<x<0$.

Marker divided by the coefficients.
We additionally omitted this division.
For $1<2x<2$, even placing the unscaled bounds in increasing order gives $\game{1}{2}=3/2$, which fails, whereas $3/4$ works.
We also invoked addition alone for equations and assumed the given copy was initial.
Section~\ref{add:odag-witness} treats zero coefficients separately, uses divisibility and uniqueness for equations, and takes a midpoint or a point on the required ray, or zero when unconstrained.
In an initial copy, the simplest separator is a prefix of that witness.

\medskip
\subsection*{Correction 130: A common interval for polynomial signs}
\label{erratum:rcf-signs}
In \S9.2.0.3, pp.~254--256 (PDF pp.~264--266), we adapted Marker's proof for real closed fields.
His \emph{Introduction to Model Theory} (2000) \cite[Theorem~3.5, pp.~24--25]{MarkerMSRI} likewise lists only monic factors, suppressing the scalar.
This matters for signs.
The repair follows his choice of an interval \emph{containing the given witness}, also used in \cite[Theorem~3.3.15, p.~97]{Mar01}.
The finite endpoints used on p.~97 need not exist.
For $A=\R$ and $b$ greater than every real in a real closed extension, even $v>0$ has no such upper endpoint above $b$ in $A$.
We allow rays as in the 2000 proof and take a midpoint only between finite endpoints.
Marker's p.~80 erratum concerns the ordered-group argument above.

The choice of the final ray was ours.
For $1-v^2=-(v-1)(v+1)$, zero works but the last root plus one gives $2$, which fails.
Section~\ref{add:rcf-witness} retains the scalar and multiplicities and uses one interval for all the polynomials.
Only a nonzero polynomial equation forces algebraicity.
Our alternative argument also failed.
A sign can change at a root, and constant sign on a ray does not imply decrease there.
The partial cut $G$ tests positivity at a given input.
We first find the input and only then apply simplicity to the output.
Both model-completeness conclusions stand.

\pagebreak

\subsection*{Correction 131: Nonnegativity and sums of squares}
\label{erratum:univariate-squares}
Corollary~3, p.~110 (PDF p.~120), asserted that a polynomial in one variable over an ordered ring $R$ is a sum of squares in $R[x]$ whenever it is nonnegative at every point of $R$.
Take $R=\Z$ and $p(x)=x(x-1)$.
Every integer is at most $0$ or at least $1$, so $p$ is nonnegative at every integer.
But an identity in $\Z[x]$ expressing $p$ as a sum of squares would still hold on evaluating in $\Q$ at $1/2$, where $p(1/2)=-1/4$.

The inference after Theorem~36 was ours.
In the unconstrained case Stengle takes an ordered field $k$ inside a real closed field $K$ and tests nonnegativity on $K^n$.
His certificate \cite[Theorems~3--4, pp.~91--92]{Stengle1974} has the form
\[
 p^{2m+1}+\Bigl(\sum_i r_i g_i^2\Bigr)p=\sum_j s_j h_j^2,
\]
with positive coefficients in $k$ and polynomials over $k$.
This does not express $p$ itself as a sum of polynomial squares over an arbitrary ordered ring.

Corollary~\ref{cor:univariate-squares} retains the implication from a sum of squares to pointwise nonnegativity over a linearly ordered commutative ring.
For the converse we take a real closed field and one variable.
Each real root of a nonzero nonnegative polynomial has even multiplicity.
Conjugate pairs give positive quadratics, and the two-square identity yields $p=u^2+v^2$ in the same polynomial ring.
The zero polynomial is included.
This argument uses factorization independently of Theorem~\ref{positivstellensatz} and leaves the rational-function statement of Hilbert's seventeenth problem separate.

\pagebreak

\subsection*{Correction 132: Completeness and nested intervals}
\label{erratum:tree-intersection}

\noindent\textbf{Published location.}
Theorem~78(3), pp.~246--247 (PDF pp.~256--257), repeated Ehrlich's Theorem~4(iii) \cite[p.~1237]{Ehr01}.
On a one-point tree every nested sequence of inhabited convex subclasses has a simplest common member.
That tree has no separator above its one point.
Ehrlich's 2005 corrigendum \cite[p.~1022]{Ehr01Corrigendum} restores both cofinal and coinitial character $\ord$.
These conditions are necessary for the two kinds of one-sided cut.

\medskip
\noindent\textbf{Further correction.}
Both versions allow arbitrary convex subclasses.
Even in the full tree take the interval above $n$ consisting of numbers below some standard natural.
Its simplest member is $n+1$.
As $n$ increases the intervals decrease to the empty intersection.
In the limit step of the published proof, collecting the canonical sides of the successive simplest members does not preserve the original upper restrictions.
The resulting separator $\omega$ belongs to none of the intervals.

Theorem~\ref{thm:tree-intersection} retains fullness and completeness, requires density and both characters, and tests decreasing intervals with a nonempty \emph{set} of strict bounds on each side.
Completeness realizes their combined bounds.
Conversely, after the characters handle empty sides, two inductions add first the upper and then the lower bounds.
Density starts the construction and the interval condition handles limits.
This restriction and proof are ours.
For the equivalence of the first two clauses see also Ehrlich and Kaplan \cite[Proposition~2.2]{Ehr05}.
The result concerns the tree order.
It does not imply elementarity in a genetic expansion.

\pagebreak
\subsection*{Revision 133: Prescribed cuts and compatible embeddings}
\label{erratum:prescribed-cuts}

\noindent\textbf{Revision location.}
The second step of the attempted proof at Proposition~\ref{sursatstg}, \texttt{mainv2.tex}, lines 3015--3027.
This argument belongs to the revision.
The accepted treatment on pp.~220--221 uses a selected scheme.
The error here was our use of upward L\"owenheim--Skolem to realize a prescribed type.
Even the elementary inclusion of the real algebraic numbers in $\R$ omits the type above every natural.
Neither order has a last point.
In the Hahn fields preceding Proposition~\ref{prop:initial-exhaustion} the same omission above all ordinals below $\epsilon_0$ persists at unbounded cardinalities.
That example applies van den Dries and Ehrlich \cite[Lemma~4.6 and Propositions~4.7, 6.1]{vdDEhr00} with their corrected estimates \cite[p.~295]{vdDEhr01Erratum}.

\medskip
\noindent\textbf{Correction.}
Use the elementary diagram of the expansion and compactness, with separate inequalities for the two sides \cite[pp.~56--57]{Doets1996}.
Finite one-sided requests use absence of endpoints.
This gives an elementary extension.
To cover $\sur$ by initial images, one also needs embeddings preserving all the specified operations and extending one another.
For a least omitted birthday, replacement puts the set of proper prefixes together at a common stage.
If a later image realizes the canonical cut, Ehrlich's interval theorem \cite[Theorem~2]{Ehr01} and initiality put the omitted number in that image.
Revision~83 explains the obstruction to transport.

Propositions~\ref{prop:prescribed-cuts}--\ref{prop:ae-heights} separate these steps and give a second route through arbitrarily high whole trees for verified $\forall\exists$ truths.
It bounds operation values and simultaneous witnesses together.
It supplies neither upward transfer from the base nor a general elementary embedding theorem.

\pagebreak
\subsection*{Correction 134: Joint embedding and amalgamation}
\label{erratum:marked-amalgamation}

\noindent\textbf{Locations and attribution.}
The accepted dissertation presents the program on pp.~29 and 218 and acknowledges the failed general argument on pp.~227--228.
The identification of the intended homogeneous universal model on p.~247 was nevertheless asserted too broadly.
The proofs at \texttt{mainv2.tex}, lines 3065--3097, belong to the alternative revision.
We had not established consistency of the combined diagrams.
Ordered-field embeddings alone do not force agreement on the common expanded base or disjointness outside it.
These inferences were ours.
Ehrlich requires ordinary amalgamation as a hypothesis \cite[pp.~40--42]{Ehrlich1989}.

\medskip
\noindent\textbf{Correction.}
Lemma~\ref{tgjep} proves joint embedding for the true fragment.
The negation of a finite diagram obstruction would yield a universal sentence of the base.
Lemma~\ref{tgstrongamalgamation} gives strong amalgamation when the common model reflects existential formulas from one leg.
The proof uses the elementary diagram of the other and explicit inequalities between new elements, following the diagram method \cite[pp.~56--57]{Doets1996}.

Proposition~\ref{prop:marked-span} strengthens our Proposition~\ref{prop:witness-naturals}.
Its two extensions put a marked point at distances in $(0,1/4)$ and $(1/4,1/2)$ above the two images of $\omega$.
The finite diagram argument avoids the image of the countable exceptional set.
Identifying the images of $\omega$ would violate the universal spacing of the marks.
Even ordinary amalgamation fails for this true fragment and its base's complete theory.
For the separate selection of Section~\ref{TGtheories} specified after the proposition, a valid homomorphism identity enforces the needed separation.
Changing $P$ to $2P$ also disproves joint embedding for that selection.

Theorem~\ref{thm:historical-universal} replaces the unconditional J\'onsson and homogeneous universal conclusions.
Corollary~\ref{cor:set-diagrams} retains the set-model argument in \cat{ZFC}.
We withdraw the claimed $V_\alpha$ coding consequence of a Veblen rank.

\pagebreak

\subsection*{Correction 135: Nonvanishing in Theorem 36}
\label{erratum:weak-positivstellensatz}
In the weak form of Theorem~36, pp.~109--110 (PDF pp.~119--120), we wrote $\forall h(x).\ h(x)\ne 0$.
We omitted the restriction to $H$.
Read over all polynomials, the condition includes the zero polynomial and makes the locus empty in every case.
For example, in one variable take $F=\{1\}$, $G=\{0\}$ and $H=\{1\}$.
The intended locus is the whole field $K$.
A certificate of emptiness would make a sum of squares equal to $-1$, which is impossible even upon evaluation at zero.

In Theorem~\ref{positivstellensatz} we now require $h(\bar x)\ne0$ for every $h\in H$.
The three finite conjunctions are independent.
An empty conjunction is true and an empty product is $1$.
Write $D=\prod_{h\in H}h$.
The locus is empty exactly when $D$ vanishes on $\mathcal W(F)\cap\mathcal V(G)$.

This deduction uses Gilbert Stengle's semialgebraic Nullstellensatz \cite[Definitions~3 and~5 and Theorem~1, pp.~88--89]{Stengle1974} (volume PDF pp.~95--96).
Take $K$ as both the coefficient field and the field of evaluation.
Every positive scalar is a square in $K$, so Stengle's semiring is $\mathcal C(F)$.
His radical criterion gives
\[
 D^{2m}+c\in\langle G\rangle
 \qquad\text{for some integer }m\ge 1
 \text{ and some }c\in\mathcal C(F).
\]
Taking the negative of this ideal element gives the term from $\langle G\rangle$ in the certificate.
If the original exponent index was allowed to be zero, multiplying such a certificate by $D^2$ gives one with index $1$.
This correction concerns only the weak form.
Correction~131 is independent of it.

\pagebreak

\subsection*{Correction 136: Higher Veblen functions and their ranks}
\label{erratum:higher-veblen-calibration}
After Definition~61, p.~165 (PDF p.~175), we called the genetic admission of every Veblen function immediate.
In Theorem~51 and its proof, pp.~170--171 (PDF pp.~180--181), we used a birthday estimate without proof, asserted $VR(\varphi_\alpha,\gamma)=\alpha$ for every $\gamma$, and inferred the least generation from one construction.
These inferences are ours.
Gonshor supplies the fixed point construction \cite[Theorems~9.4 and~9.4a, pp.~124--129]{Gonshor} (PDF pp.~133--138).

Write $\Phi_\alpha$ for the surreal maps obtained there from $\Phi_0(x)=\omega^x$ and $\varphi_\alpha$ for the ordinal hierarchy.
For these maps we prove
\[
 \Phi_\alpha(\xi)=\varphi_\alpha(\xi)\quad(\xi\in\ord),
 \qquad \iota(\Phi_\alpha(x))\le\varphi_\alpha(\iota(x))
 \quad(x\in\sur).
\]
For $\alpha>0$ put $\vartheta=\varphi_\alpha(\iota(x))$.
Induction on the birthday of $x$ puts the recursive values on canonical options below $\vartheta$ in length.
Induction on $\alpha$ shows that each earlier map preserves $\sur(\vartheta)$, since its ordinal counterpart fixes $\vartheta$.
The field operations and finite compositions in the cut therefore keep every option below $\vartheta$ in length.
We use van den Dries and Ehrlich \cite[Lemma~4.1 and Corollary~4.9, pp.~181, 184]{vdDEhr00} (PDF pp.~9, 12) for the base estimate and the field property, with their erratum \cite[pp.~295--297]{vdDEhr01Erratum} (PDF pp.~1--3).

Theorem~\ref{Veblenfunctionveblenranks} and Corollary~\ref{cor:bvr-veblen-calibration} now give
\[
 VR(\Phi_\alpha)=VR(\Phi_\alpha,0)
 =BVR(\Phi_\alpha)=BVR(\Phi_\alpha,0)=\alpha .
\]
At other parameters these are upper bounds for the partial ranks.
For example, $H=\varphi_2(0)$ satisfies $\epsilon_H=H$.
If $\iota(x)<H$, then $\iota(\Phi_1(x))\le\epsilon_{\iota(x)}<H$.
Thus $VR(\Phi_1,H)=0$ although $VR(\Phi_1)=1$.

Section~\ref{Veblen} verifies genetic admission separately, including uniformity on arbitrary set representations.
The resulting bounds are $\gimel(\Phi_n)\le n+1$ for $n<\omega$ and $\gimel(\Phi_\alpha)\le\alpha$ for $\alpha\ge\omega$.
We withdraw the assertion of minimality.
It would require excluding all earlier presentations.
Revision~26 retains its conditional form for other extensions.

\pagebreak

\subsection*{Correction 137: Passing Theorem 2}
\label{erratum:passing-two}
In Theorem~66, p.~231 (PDF p.~241), we asserted that for nonreal $a,b$ with trivial ordinal heads and $r_0$ nondyadic, $\reducedone{b}{a}$ is equivalent to reduction of the leading pairs $(b_0,s_0)$ relative to $(a_0,r_0)$, with $0<r_0<1$ required in the second case.
Here $a_0,b_0$ are the leading Conway exponents.
The proof on pp.~231--233 (PDF pp.~241--243) overlooks equality of exponents in one direction and the signs of the numbers in the other.

For the forward implication take
\[
 b=\omega^{-1},\qquad a=\tfrac43\omega^{-1}.
\]
Both numbers lie strictly between $0$ and $1$, so their signs begin with a plus followed by a minus.
Thus $\reducedone{b}{a}$, although $b_0=a_0=-1$ precludes the strict comparison required of the pairs.
For the converse keep $a$ and take $b=-\omega^{-2}$.
The exponents $-2<-1$ share a first minus, but $b$ and $a$ have opposite first signs.

The hypotheses do not even ensure that both pairs are admissible.
For $b=\tfrac12+\omega^{-1}$ and $a=\tfrac23+\omega^{-1}$ the lower pair $(0,\tfrac12)$ belongs to the excluded set $\ord\times\D$.

\medskip
\noindent\textbf{Corrected criterion.}
Under the same hypotheses,
\[
 \reducedone{b}{a}\quad\Longleftrightarrow\quad
 b<a\ \land\
 \bigl(a<0\ \lor\ (0<b\ \land\ \alpha_0(a)=\alpha_0(b))\bigr).
\]
Two negative numbers share their first minus.
For positive numbers with trivial ordinal heads, each initial run of plus signs ends at a minus.
Theorem~\ref{alphanulldef} computes the lengths of these runs from the leading terms.
Equality of the lengths is exactly what is needed for agreement through a minus.

The error arose in our passage from Gonshor's reduction of exponents within one normal form \cite[pp.~84--85, Theorem~5.12]{Gonshor} (PDF pp.~93--94) to a comparison of two numbers.
The repair uses the first-sign argument of Correction~114.
It leaves the definition of reduction on pairs unchanged.
The later passing criteria and the iteration in Theorem~\ref{passing4} require separate arguments.

\pagebreak

\subsection*{Correction 138: Passing Theorem 3}
\label{erratum:passing-three}
In Theorem~67, pp.~233--235 (PDF pp.~243--245), we asserted
\[
 \reducedone{b}{a}\quad\Longleftrightarrow\quad
 \reducedrel{(b_0,s_0)}{(a_0,r_0)} .
\]
Here $b<a$ are nonzero, with leading terms $\omega^{b_0}s_0$ and $\omega^{a_0}r_0$.
The exponent $b_0$ is nonordinal.
If $a_0$ is an ordinal, we require $r_0\in[-1,1]\setminus\D$.

Both errors in the statement are omissions.
In assuming $a>b>0$ without loss of generality on p.~234, we omitted the case of two negative numbers.
For $b=-\omega^{-1}$ and $a=-\omega^{-2}$ we have $b<a$ and both sign sequences begin with a minus, yet $b_0>a_0$.
We also omitted equality of the leading exponents.
Even for $b=\omega^{-1}$ and $a=\tfrac43\omega^{-1}$, first reduction holds while $b_0=a_0$.
The relation on pairs requires strict comparison.

\medskip
\noindent\textbf{Clarification for $b<0<a$.}
The first signs differ, so first reduction is impossible by definition.
The explicit clause below makes this clear even when the exponents share a minus, as for $b=-\omega^{-2}$ and $a=\omega^{-1}$.

\medskip
\noindent\textbf{Corrected criterion.}
With the same hypotheses,
\[
 \reducedone{b}{a}\quad\Longleftrightarrow\quad
 \begin{cases}
  \text{true}, & a<0,\\
  \text{false}, & b<0<a,\\
  b_0=a_0\ \lor\ \reducedrel{(b_0,s_0)}{(a_0,r_0)}, & 0<b .
 \end{cases}
\]
For positive inputs $b_0\le a_0$.
Theorem~\ref{alphanulldef} gives initial plus runs of lengths $\omega^{\alpha_0(b_0)}$ and $\omega^{\alpha_0(a_0)}$, each followed by a minus.
In the ordinal case the coefficient restriction gives $0<r_0<1$.
Equality of the run lengths therefore amounts to $\alpha_0(b_0)=\alpha_0(a_0)$.
For distinct exponents this is exactly the test in the proof of Theorem~\ref{maxl} on admissible pairs.

The omissions are ours.
Gonshor explicitly reverses the signs for a negative coefficient \cite[Theorem~5.12(b), p.~85]{Gonshor} (PDF p.~94).
We use the initial runs of the two numbers to correct the comparison.
See Correction~139 for the subsequent Lemma~\ref{nopassing}.

\pagebreak

\subsection*{Correction 139: Passage to the leading pairs}
\label{erratum:passage-to-leading-pairs}
In Lemma~17, p.~235 (PDF p.~245), we assumed $\reducedone{b}{a}$ and listed three exceptions to passage to the leading pairs.
We listed the case of two real numbers, an ordinal $a_0$ with $r_0\in\D$ or $|r_0|>1$, and an ordinal $b_0$.
Here the leading terms of $b$ and $a$ are $\omega^{b_0}s_0$ and $\omega^{a_0}r_0$.

The errors are omissions from this list.
The leading exponents can be equal or in reverse order even when neither is an ordinal.
For example,
\[
 \begin{array}{c|c|c}
 b & a & (b_0,a_0)\\ \hline
 \omega^{-1} & \tfrac43\omega^{-1} & (-1,-1)\\
 -\omega^{-1} & -\omega^{-2} & (-1,-2)
 \end{array}
\]
In the first row both numbers begin with a plus followed by a minus.
In the second both begin with a minus.
In each row $b<a$, so first reduction holds.
Both leading pairs are admissible, yet $b_0<a_0$ fails.
None of the three exceptions applies.

\medskip
\noindent\textbf{Clarification for $b<0<a$.}
As in Correction~138, the first signs differ.
The hypothesis $\reducedone{b}{a}$ already excludes this case, so it adds no exception to the list.

\medskip
\noindent\textbf{Corrected criterion.}
Passage requires two admissible pairs and reduction of the first relative to the second.
Equivalently, we require all four conditions
\[
 b_0<a_0,\qquad b_0\notin\ord,\qquad
 \alpha_0(b_0)=\alpha_0(a_0),\qquad
 (a_0\notin\ord\ \lor\ r_0\notin\D).
\]
An inadmissible pair lies outside the domain of the relation.
On its domain, the proof of Theorem~\ref{maxl} gives precisely strict comparison and equality of the initial plus runs.
These force $b_0$ to be nonordinal, since otherwise $\alpha_0(b_0)=b_0<a_0\le\alpha_0(a_0)$.

The omissions are ours.
Gonshor treats reduction within one normal form \cite[Theorem~5.12, pp.~84--85]{Gonshor} (PDF pp.~93--94).
We derive Lemma~\ref{nopassing} from our binary relation on pairs.
This test for one step does not establish termination in Passing Theorem~4 (Theorem~\ref{passing4}).

\pagebreak

\subsection*{Correction 140: Passing Theorem 4}
\label{erratum:passing-four}
In Theorem~68, p.~235 (PDF p.~245), we assumed $\reducedrel{(b,s)}{(a,r)}$ and claimed a maximal finite length $n$ for a sequence satisfying $\reducedone{b_{0,i}}{a_{0,i}}$ at each $i<n$.
We omitted the starting pair, the rule for passing to the next pair and the stopping convention.
Both $\tfrac12$ and $\tfrac34$ begin with a plus followed by a minus.
Repeating $(\tfrac12,\tfrac34)$ therefore meets the printed requirement for every finite length.

\medskip
\noindent\textbf{Corrected iteration.}
Start with $(B_0,A_0)=(b,a)$ and write $W(x)=\omega^x$.
Test $\reducedone{B_i}{A_i}$ at each stage.
If the test fails, stop without recording the pair.
Otherwise record the pair and stop if either coordinate is real or fixed by $W$.
In all other cases continue with
\[
 (B_{i+1},A_{i+1})=
 (\operatorname{ind}(B_i),\operatorname{ind}(A_i)).
\]
The number of recorded pairs is finite and is the maximal length under these rules.
It is zero if the original pair reduces only by the second clause of the definition.

\medskip
\noindent\textbf{Reason for termination.}
In an infinite sequence the birthdays in each coordinate would eventually be constant.
For each coordinate $X$ the monomial $W(X_{i+1})$ would then be an initial segment of $|X_i|$ of the same length, hence equal to $|X_i|$.
First reduction forces the same sign, and two negative monomials would reverse the strict order at the next step.
On the resulting positive tail, each coordinate belongs to the image of every finite iterate of $W$, hence is fixed by $W$.
The stopping rule excludes such a tail.

The omissions are ours.
The proof of Theorem~\ref{passing4} combines Gonshor's canonical representative \cite[Theorems~5.1--5.3, pp.~54--57]{Gonshor} (PDF pp.~63--66), the length bound of van den Dries and Ehrlich \cite[Lemma~4.1, p.~181]{vdDEhr00} (PDF p.~9), unaffected by \cite[pp.~295--297]{vdDEhr01Erratum} (PDF pp.~1--3), and the fixed point criterion of Bagayoko and van der Hoeven \cite[author version, Proposition~5.2 and Example~5.3, pp.~24--25]{BagayokoVdH24} (PDF pp.~24--25).
We do not use the claim about individual orbits in Theorem~\ref{finitetower}.

\pagebreak

\subsection*{Revision 141: The quantifier in axiom (15)}
\label{erratum:exp-omega-guard}
Item~(15) of Section~\ref{Texpomega} occurs only in the retained revision.
Writing $W(t)=\omega^t$, we proposed
\[
 \forall x\,\exists y\,
 \bigl((-1<y<0\land W(y)<x<1)
       \longrightarrow \exp(W(x))=W(W(x))\bigr).
\]
For every $x$ we may choose $y=0$.
The antecedent is then false, so the sentence imposes no condition on the exponential.

\medskip
\noindent\textbf{Revised axiom.}
Require the identity whenever the inequalities hold.
Replace $\exists y$ by $\forall y$, giving
\[
 \forall x\,\forall y\,
 \bigl((-1<y<0\land W(y)<x<1)
       \longrightarrow \exp(W(x))=W(W(x))\bigr).
\]
Equivalently, the existence of a $y$ satisfying the inequalities for a given $x$ suffices to require the identity at $x$.

The quantifier error is ours.
To verify the revised axiom in the surreal numbers, let $n$ be any positive integer.
Since $-1<y$, the comparison of orders of magnitude in \cite[Theorems~5.2 and~5.4, pp.~55--58]{Gonshor} (PDF pp.~64--67) gives
\[
 n/\omega=nW(-1)<W(y)<x<1.
\]
With ordinal bound $1<\epsilon_0$, Gonshor's Theorem~10.20(1) gives $g(x)=x$ \cite[pp.~188--189]{Gonshor} (PDF pp.~197--198).
Since $x>0$, his Theorem~10.11 \cite[pp.~169--170]{Gonshor} (PDF pp.~178--179) now gives
\[
 \exp(W(x))=W(W(g(x)))=W(W(x)).
\]

\pagebreak

\subsection*{Correction 142: The coefficient order in Theorem 36}
\label{erratum:positivstellensatz-order}
In Theorem~36(1), p.~109 (PDF p.~119), we tested signs in the real closure for a chosen ordering but sought certificates in $\mathcal C(F)+\langle G\rangle$ over the original ring.
The cone generated by squares and $F$ need not contain the positive scalars of that ordering.
We also allowed $s\in\Z$ in $p^{2s}$, although a negative exponent need not give a polynomial.

Take $R=\mathbb Q(\sqrt2)$ with $\sqrt2>0$, one variable, $F=G=\varnothing$ and $p=\sqrt2$.
This constant is strictly positive everywhere.
In either proposed identity
\[
 q_1p=p^{2s}+q_2,\qquad q_1p=1+q_2,
\]
conjugate the coefficients and evaluate at zero.
The images of $q_1,q_2$ are nonnegative since both are sums of squares.
The image of $p$ is negative, so the left side is nonpositive and the right side strictly positive.

Even adjoining positive ring scalars need not suffice.
Order $R=\Z[t]$ by the sign of the lowest nonzero coefficient, so $t$ is positive infinitesimal.
Take $F=\{tX\}$, $G=\varnothing$ and $p=X$.
On $tX\ge0$ we have $X\ge0$.
Substitution of $t=0$, $X=-1$ sends every positive ring scalar to a nonnegative integer and $tX$ to zero.
The first identity would give $-q_1=1+q_2$ with both evaluated coefficients nonnegative.

\medskip
\noindent\textbf{Corrected coefficient domain.}
Keep the input polynomials over the ordered domain $R$ and evaluate them in the ordered real closure of $k=\operatorname{Frac}(R)$.
In $k[\bar x]$ let $S$ be the semiring generated by the positive elements of $k$, all polynomial squares and $F$.
Take $q_1,q_2\in S+\langle G\rangle$ and an integer $s\ge1$ in the first identity.
Use the same preordering in the second.
In the first example $q_2=0$ works with $q_1=p$ and $s=1$ for nonnegativity, and with $q_1=1/p$ for strict positivity.

These omissions are ours.
Stengle includes the ordered positive scalars in Definition~3.
The proof of Theorem~\ref{positivstellensatz}(1) applies his Theorem~1 after adjoining $-p$ to the inequalities \cite[Definitions~1, 3 and~5 and Theorem~1, pp.~87--89]{Stengle1974} (volume PDF pp.~94--96).
Correction~135 treats the weak form separately.
The proof of Corollary~\ref{cor:univariate-squares} is independent of these certificates.

\pagebreak

\subsection*{Correction 143: Universality, homogeneity and saturation}
\label{erratum:marker-ehrlich}
In Definition~50 and Theorem~38, p.~114 (PDF p.~124), we wrote $\model N\prec\model M$ for universality and $S_n^{\model M}$ without the parameters $A$.
After the one-point extension condition we added “i.e. every isomorphism between substructures of $\model M$ can be extended to an automorphism.”
We also dropped all three indices at $|M|$.
The conflation is ours.

In $(\N,<)$ each number is definable by the number of its predecessors.
Every partial elementary self-map therefore extends by the identity.
The isomorphism $\{0\}\to\{1\}$ cannot extend to an automorphism.
Moreover, for the complete theory of this order, $\aleph_0$-universality is vacuous and the type of a point with infinitely many predecessors is omitted.

\medskip
\noindent\textbf{Set models.}
Restore Marker's complete theory with infinite models in a countable language.
Use elementary embeddings of models of size $<\kappa$, one-point extensions of partial elementary maps on $<\kappa$ parameters and realization of the types in $S_n^{\model M}(A)$ over such parameters.
Unindexed universality uses $|M|^+$.
Theorem~\ref{homgunivequivsat} proves both equivalences, retaining the uncountability hypothesis for the weaker universality test \cite[pp.~133--134, 138, 143--144]{Mar01}.

\medskip
\noindent\textbf{Comparison with Ehrlich.}
On pp.~112--115 (PDF pp.~122--125) we passed from set cardinals to $\ord$ without specifying the fragment of Class truth or the change of maps.
Ehrlich tests embeddings up to and including the given size and extends isomorphisms between smaller submodels of the theory.
Model completeness makes those embeddings elementary.
His Corollary~2 gives the precise absolute comparison for complete model-complete theories with infinite models \cite[pp.~39--44]{Ehrlich1989}.
Section~\ref{prelim:mtwithclasses} gives the details.
By “saturated real-closed field” on p.~5 (PDF p.~15) we mean absolutely saturated for real closed ordered fields.
The ordered-field application on p.~246 (PDF p.~256) uses isomorphisms of \emph{set} ordered subfields and universality also for Class models.

Which genetic expansions have these properties?
This question on pp.~227--228 (PDF pp.~237--238) remains open in general.
We apply Correction~134 also to the promise of “homogeneous theories” in the revision at \texttt{mainv2.tex}, line~3402.
At lines~3764--3769 of that revision we conflated elementarity and universality with saturation.
Section~\ref{originalmotivation} gives the additional cut argument for the analytic-exponential example and explains why fixing the real constant field prevents absolute saturation in the differential example.

\pagebreak

\subsection*{Correction 144: Iteration of the leading exponent}
\label{erratum:leading-orbits}
Theorem~64, pp.~229--230 (PDF pp.~239--240), claimed that iteration of the leading exponent $\ell$ (now $\operatorname{ind}$) always reaches a real number or an epsilon number in finitely many steps.
We also identified leading exponent zero with being real.
Both errors are ours.

\medskip
\noindent\textbf{Real inputs and other finite numbers.}
Stop at zero, where $\operatorname{ind}$ is undefined.
Every nonzero real goes to zero in one step.
So does the nonreal number $1+\omega^{-1}$.
In fact $\operatorname{ind}(x)=0$ precisely when $|x|$ belongs to the Archimedean class of $1$.
A nonzero infinitesimal has negative leading exponent.

\medskip
\noindent\textbf{Infinite inputs.}
An infinite number has positive leading exponent.
For instance, $\omega$ goes to $1$ and then to $0$.
But Gonshor gives a positive infinitesimal $u=\omega^{-u}$ \cite[Theorem~9.11, pp.~138--140]{Gonshor}.
Since $u>0$, $\omega^u$ is positive infinite.
Its orbit is
\[
 \omega^u\ \longmapsto\ u\ \longmapsto\ -u\ \longmapsto\ -u
 \ \longmapsto\ \cdots .
\]
Indeed $-u=-\omega^{-u}$.
Thus $-u$ is fixed by $\operatorname{ind}$ although it is neither real nor fixed by $W(x)=\omega^x$.
Negating the starting value leaves its leading exponent unchanged.

\medskip
\noindent\textbf{Infinite orbits.}
For $x_{n+1}=\operatorname{ind}(x_n)$ we have
\[
 \iota(x_{n+1})\le\iota(W(x_{n+1}))\le\iota(x_n).
\]
The first inequality is due to van den Dries and Ehrlich \cite[Lemma~4.1, p.~181]{vdDEhr00}, unchanged by their erratum \cite{vdDEhr01Erratum}.
For the second, Gonshor's simplest representative $W(x_{n+1})$ is a prefix of $|x_n|$ \cite[pp.~54--57]{Gonshor}.
Once the birthdays attain their minimum this prefix has full length.
Thus $|x_n|=W(x_{n+1})$ on the tail.
If that tail is positive, its first term lies in every finite iterated image of $W$ and is fixed by $W$, by Bagayoko and van der Hoeven \cite[author version, Proposition~5.2 and Example~5.3, pp.~24--25]{BagayokoVdH24}.
Conversely such a fixed point repeats.
Hence an infinite orbit reaches a generalized epsilon number exactly when it is eventually positive (Theorem~\ref{finitetower}).

For the use of Theorem~64 on p.~235 (PDF p.~245) see Correction~140.
There the tests on \emph{two} coordinates force positivity on the tail.

\pagebreak

\subsection*{Correction 145: Initial copies and dense orders}
\label{erratum:initial-orders}
On p.~246 (PDF p.~256) we proposed as a sufficient condition for model completeness that the language consist of order, genetic functions and constants and that every model have an initial copy in $\sur$.
The inference was ours.
Ehrlich represents a given lexicographically ordered binary tree by signs \cite[Theorem~1, p.~1234]{Ehr01}.
His ordered-field homogeneity result extends isomorphisms between set subfields \cite[pp.~43--44]{Ehrlich1989}.
His corrigendum \cite[p.~1022]{Ehr01Corrigendum} concerns Theorem~4(iii), discussed in Correction~132.

Already in the pure order language every set-sized linear order has an initial copy.
Yet $\Z\subseteq\Q$ are initial orders without endpoints and only $\Q$ realizes $0<x<1$.
Even for the complete theory of $(\Z,<)$ the embedding $n\mapsto 2n$ changes the truth of “there is a point between” at the pair $(0,1)$.
Section~\ref{SomeModelTheory} separates representation from the reflection of witnesses along each embedding.
On pp.~247--249 (PDF pp.~257--259) we also appealed to one Archimedean class for $\Q$ and $\R$.
Zero already lies outside the class of $1$.
The reason both are initial is that each proper sign prefix of a real has finite length and represents a dyadic rational.

\medskip
\noindent\textbf{Dense linear orders.}
On pp.~249--251 (PDF pp.~259--261) we treated the given order as a well-order and extended a back-and-forth argument beyond finite partial maps.
After matching the dyadics identically, the point $\omega$ in $\sur(\omega+1)$ has no possible preimage in $\R$ above them all.
Requiring every target point would also force surjectivity onto a tree with endpoints.

We retain both conclusions.
Section~\ref{add:dlo} uses an auxiliary well-order and inserts the simplest separator at each step, by Conway's simplicity theorem \cite[Theorem~11, p.~23]{ONAG} and Gonshor's prefix property \cite[Theorem~2.1, pp.~4--7]{Gonshor}.
Each proper prefix of the new point fails an earlier bound and is a prefix of that bound, so it is already present.
At limits take unions.

For elementarity we realize finite order patterns in every inclusion of dense linear orders without endpoints.
Equalities fix the entries at parameters, density supplies the points between successive parameters and absence of endpoints handles the outer rays.
An initial copy then also contains the simplest separator of any such interval, as a prefix of its witness.
Compare Cantor's countable argument and the general quantifier elimination theorem in Marker \cite[Theorems~2.4.1 and~3.1.3, pp.~48--49, 72--73]{Mar01}.
The transfinite back step was our addition.

\pagebreak

\subsection*{Correction 146: Testing equality of games}
\label{erratum:game-contexts}
Definition~15 on pp.~39--40 (PDF pp.~49--50) tests $o(G+X)=o(H+X)$ “for every game $X$ in the given (sub)class of combinatorial games.”
It then identifies this relation with $G\ge H$ and $H\ge G$.
The unrestricted comparison in Correction~23 uses \emph{all} contexts.

For a family $\mathcal C$ of tests write $G\sim_{\mathcal C}H$ for agreement of these outcomes on $\mathcal C$.
Equal games pass every test.
Conversely, if $-G\in\mathcal C$, the test at $-G$ gives
\[
 o(H-G)=o(G-G)=\mathsf P .
\]
The second player wins precisely at value zero.
Thus $H-G=0$ and $G=H$.
In particular the equivalence holds for all games as contexts, or within a subclass closed under negation containing $G$ and $H$.
See Schleicher and Stoll \cite[Definition~2.9 and Theorems~2.10, 2.16--2.17, pp.~8--10]{SS} for the group law and comparison.

Take instead the nonnegative games.
They contain zero and are closed under addition.
For each such $X$ both $1+X$ and $2+X$ are positive, so Left wins both games regardless of who starts.
Yet $1<2$.
The overstatement about arbitrary subclasses was ours.
Section~\ref{PG} now distinguishes relative agreement from equality.
Game values, the order of $*$ in Proposition~2 and the later substitutions of equal games use ordinary game equality.

\pagebreak

\subsection*{Correction 147: Reduction of transfinite games}
\label{erratum:game-reduction}
On p.~40 (PDF p.~50), before Definition~16, we wrote that “every partizan game $G$ has a canonical representation” in the sense of having no dominated or reversible options at any subposition.
The definition continues on p.~41 (PDF p.~51).

One may delete an option dominated by another retained option.
One may also bypass a reversible Left option by replacing it with all the Left options of the reversing reply, and dually for Right.
These are local equalities of game values.
Schleicher and Stoll prove them in Lemmas~2.21 and~2.23 and discuss $\omega$ before Definition~2.24.
Their normal form theorem is for short games \cite[pp.~11--13, Theorem~2.25]{SS}.
The unrestricted assertion was ours.

Indeed let $G=\omega$ in value.
For every natural number $n$ some Left option of $G$ is at least $n$.
Otherwise $G\le n$, since $n$ has no Right option.
Take any Left option $A$.
If it has no Right reply at most $G$, then $A\not\ge\omega$ forces $A\le n$ for some natural number $n$, by comparison with the ordinal presentation of $\omega$.
A Left option of $G$ at least $n+1$ then strictly dominates $A$.
This excludes a reduced representative of $\omega$ even at the root.

Section~\ref{PG} retains both local operations.
The canonical presentation of a surreal number by all its proper sign prefixes still exists.
The cofinality arguments of Section~\ref{geneticdefinable} use that presentation.

\pagebreak

\subsection*{Correction 148: Equality in the second sign deletion}
\label{erratum:second-deletion-equality}
In Definition~45 on p.~91 (PDF p.~101), we required a proper initial segment in the second rule for reducing the exponents of a normal form.
We restore the equality case from Gonshor's rule~II \cite[p.~84, immediately before Theorem~5.12]{Gonshor} (PDF p.~93).

If $i=j+1$ and $r_j$ is nondyadic, the condition is
\[
 a_j\frown\ominus\ \sqsubseteq\ a_i .
\]
Delete the minus immediately following $a_j$ in $a_i$, even when it is the last sign of $a_i$.
In Gonshor's example, $a_0=(+++)$ and $a_1=(+++-)$.
For nondyadic $r_0$ the reduced sequence of $a_1$ is $(+++)$.

Both statements of the rule in Section~\ref{prelimss} now include equality.
This is the reduction used in Theorem~\ref{signsequencereduced} and its length formula in Corollary~\ref{keycor}.
The separate binary relation on pairs already included equality.

\pagebreak

\subsection*{Correction 149: The birthday of a dyadic multiple}
\label{erratum:dyadic-multiple-birthday}
In Fact~4(16c) on p.~96 (PDF p.~106), a stray dollar sign and $\omega$ appear where the birthday symbol $\iota$ belongs.
For $x\in\sur$ and a positive dyadic rational $r$, read
\[
 \iota(\omega^x r)=\iota(\omega^x)+\omega^{x^+}\iota(r^\flat).
\]
The sum and product on the right are natural ordinal operations.
Item~(16b) uses ordinary ordinal addition and multiplication.

\subsection*{Correction 150: The classes of the exponent relation}
\label{erratum:exponent-quotient}
In the proof of Theorem~\ref{iso} on p.~101 (PDF p.~111), we attributed the bijection with $\sur$ to each equivalence class.
It is the quotient $\mathfrak M$ that is in bijection with $\sur$.
Indeed, two admissible pairs are equivalent exactly when their first coordinates agree.
The map
\[
 [(a,r)]_E\longmapsto a
\]
has inverse $a\longmapsto[(a,1/3)]_E$, since $1/3$ is nonzero and nondyadic.
The statement of the theorem is unchanged.

\pagebreak

\subsection*{Correction 151: The range of the fixed point test}
\label{erratum:fixed-point-blocks}
On pp.~93--94 (PDF pp.~103--104) we quantified over all ordinals in adapting Gonshor's block criterion \cite[p.~133, Theorem~9.7]{Gonshor} (PDF p.~142).
The strings of signs in his statement correspond to actual blocks.
Under our pair convention, padding the sequence with zeros makes the strict growth condition fail at the first missing pair.

Theorem~\ref{fixpointsignsequence} now compares the number of pairs as well as their lengths.
We test exactly the indices $\mu<\phi a$ when the counts agree.
An empty plus block at an actual index cannot be fixed by the prescribed positive output length.
An empty terminal minus block satisfies the divisibility condition with quotient zero.
For the empty word only the count test remains.
The fixed point criterion presupposes the block formulas.
Its proof does not establish those formulas for a particular hierarchy.

\subsection*{Correction 152: Simplicity of real coefficients}
\label{erratum:real-coefficient-prefix}
On p.~53 (PDF p.~63), item~2 of the normal form facts concerns real coefficients of a fixed monomial.
We omitted their domain.
For arbitrary surreal factors, $1<_s\omega$ but multiplication by $\omega^{-1}$ gives $\omega^{-1}$ and $1$, in that order.
The sign sequence of $1$ has only one sign, so the positive infinitesimal cannot be its proper prefix.

For positive real coefficients, the sign expansion of the product starts with the word of the monomial.
Each remaining coefficient sign after the first plus is repeated in a fixed nonempty block, of length $\omega^{x^+}$ for the monomial $\omega^x$ \cite[p.~85, Theorem~5.12(a,b)]{Gonshor} (PDF p.~94).
This preserves proper prefixes.
Simultaneous sign reversal gives the negative case.
Two nonzero comparable coefficients have the same sign, and zero is the empty prefix.

\pagebreak

\subsection*{Correction 153: Power series of limit length}
\label{erratum:series-domain}
On p.~134 (PDF p.~144), item~3 of Lemma~\ref{basicgenefacts} asserted geneticity of power series of limit ordinal length without qualification.
We withdraw that assertion.
At $x=1$ the geometric series of length $\omega$ contributes infinitely often at the unit monomial.
Its partial sums also have successive differences equal to $1$.

Rubinstein-Salzedo and Swaminathan discuss the difficulty with limits of partial sums and give an extrapolation rule for suitable closed forms \cite[\S6.1]{R-SS} (arXiv version~3, pp.~23--24, Example~38 and Definition~39).
The unrestricted assertion was ours.
Even when the sum exists on a specified domain, a genetic presentation requires a separate argument.

\subsection*{Correction 154: The interval at ordinal zero}
\label{erratum:ordinal-reduction-bound}
On p.~236 (PDF p.~246), Theorem~69(2) put the upper bound $b<a$ inside an intersection indexed by the ordinals below $a$.
At $a=0$ this family is empty.
In the full order the intersection then admits even $b=0$, whereas reduction is strict.
Theorem~\ref{redinterval}(2) now requires $b<a$ separately.
For positive ordinals the condition is unchanged.

\subsection*{Correction 155: Translation when the head exhausts the support}
\label{erratum:translated-head}
On p.~241 (PDF p.~251), Corollary~19 used the coefficient $r_{n_a}$ even when $n_a=\nu a$.
For example, take $a=2$, $b=3/2$, $c=-1/2$, $r=1/3$ and $s=1$.
The word of $b$ is the word of $a$ followed by a minus and $r$ is nondyadic.
The head of $a$ exhausts its support.
The translated lower endpoint is $1$, so first reduction fails.

In Corollary~\ref{a>b>0>ctwo} we retain the sign cases and apply Correction~77 to the translated interval.
We compute the least ordinal at least $b+c$ from the collected normal form of $b+c$.
Theorem~\ref{alphanulldef} handles an exhausted head before consulting any further coefficient.

\subsection*{Clarification 156: Minimality among genetic functions}
\label{erratum:family-minimality}
Before Proposition~\ref{GenRing} we distinguish comparison with one function from minimality in a family.
A competitor must differ from the given function somewhere and be strictly simpler wherever the two differ.
For addition, multiplication and the omega map we assert that no such competitor satisfies the respective law.
We assert neither uniqueness of a minimal element nor existence of a least element.

\subsection*{Clarification 157: Uniformity and numerical cofinality}
\label{erratum:game-uniformity}
We extend Gonshor's comparison of pairs to sets of game values using the game order \cite[Theorem~II.1.20]{CGT}.
The new Left family is cofinal in the old Left family and the new Right family is coinitial in the old Right family.
For games the definition before Proposition~\ref{basicgenes} requires both the stated comparisons of options and invariance of the game value.
For numbers, if the new output options still lie strictly on their respective sides of the original value, cofinality on the Left and coinitiality on the Right give invariance by simplicity \cite[Theorem~2.6, p.~10]{Gonshor}.

\subsection*{Correction 158: The original Right family}
\label{erratum:original-right-family}
In Theorem~\ref{cofinalthms}(1) the original pair is $(F_1,G_1)$.
Read $a=\game{F_1}{G_1}$ in place of $a=\game{F_1}{G_2}$.
The replacement pair remains $(F_2,G_2)$.

\subsection*{Correction 159: Pre-derivation hypotheses in Corollary 13}
\label{erratum:pre-derivation-hypotheses}
On p.~217 (PDF p.~227), in Corollary~13(1), read $d(\mu)$ in place of $D(\mu)$.
In item (2), read $\lambda\in\mathbb{L}$ in place of $\lambda(\mathbb{L})$.
Both hypotheses concern the given map $d$.
The conclusion asserts that $d$ extends to a surreal derivation $D$ \cite[Theorem~6.32]{BM00}.

\subsection*{Correction 160: Sign sequences of higher Veblen values}
\label{erratum:higher-veblen-signs}
On p.~94 (PDF p.~104), Corollary~2(3) assigns a positive plus block to every pair, even when the plus block at a nonzero limit index is empty.
Let $x$ alternate plus and minus for $\omega$ signs, beginning with plus, and put $y=x\frown(-)$.
Then $y<x$.
The printed formula gives the same first $\omega$ pairs on both inputs and appends to the second output a block beginning with $\varphi_\delta(\omega)>0$ pluses.
This reverses the order.

In Corollary~\ref{veblensignsequence} we provide the case $a=0$ for completeness, and amend the proof to explicitly handle flagged concerns about empty plus blocks at nonzero limit indices.
For a nonzero input the initial pair supplies a positive plus block even when the input starts with minus.
A later empty plus block stays empty.
The cumulative plus count still determines the minus multiplier, including at a limit.
The former proof used a fixed point test that presupposes block laws.
We derive them from the individual omega-map sign rule and the common fixed point construction \cite[Theorems~5.11(a), 9.4 and 9.4a]{Gonshor}.
The ranks in Correction~136 are unchanged.

\subsection*{Correction 161: The Left option in a dyadic monomial cut}
\label{erratum:dyadic-left-option}
In Fact~1(7), p.~53 (PDF p.~63), the plus sign between $\omega(y)$ and $r^L$ is a typesetting error.
Read $\omega(y)r^L$ in place of $\omega(y)+r^L$, as in item~(8).

\subsection*{Correction 162: Commentary on limits and gaps}
\label{erratum:limit-commentary}
We have amended the commentary in Remark~17, pp.~76--77 (PDF pp.~86--87), in light of the surrounding revisions to the dissertation's definitions of limits and gaps.

\subsection*{Correction 163: Plus blocks of the epsilon map}
\label{erratum:epsilon-plus-blocks}
In Theorem~23(2), p.~93 (PDF p.~103), the formula for the lengths of the plus blocks follows Gonshor's Theorem~9.6 \cite[pp.~132--133]{Gonshor} and requires the same qualification as in \hyperref[erratum:higher-veblen-signs]{Correction~160}.
An empty plus block at a nonzero limit index remains empty.
We retain the initial plus block and the formula for the lengths of the minus blocks.
The proof of Corollary~\ref{veblensignsequence} includes this case at $\delta=1$.

\subsection*{Correction 164: Full reduction under translation}
\label{erratum:full-translation}
With the aid of Lean, we replaced Theorem~71 (pp.~240--241) with a stronger result on full reduction under translation, Theorem~\ref{a>b>0>c}, which holds for all $b<a$ and all translations with admissible coefficient pairs.

\subsection*{Correction 165: Positive translation of negative exponents}
\label{erratum:positive-translation}
We also used Lean to repair Theorem~72 (pp.~241--242) by applying the general interval criterion for first reduction to all three sign cases in Theorem~\ref{c>0>a>b}.

\subsection*{Correction 166: Translation of a second reduction at zero}
\label{erratum:zero-translation}
Corollary~20, p.~242 (PDF p.~252), overlooks zero and the possibility of a positive ordinal in $[b+c,c]$.
The proof of Theorem~\ref{c>0>a>b} in \hyperref[erratum:positive-translation]{Correction~165} also applies when $a=0$.
We include this case and obtain Corollary~\ref{c>0>a>btwo} by negating the criterion for first reduction.

\subsection*{Correction 167: A preimage of zero}
\label{erratum:generated-permutation}
In an earlier draft of Proposition~\ref{prop:missed-zero} we treated $D(x)=1$ as equivalent to $x\ge E$, where $E=\epsilon_0$.
In fact $D(x)=1$ means that $x$ majorizes every ordinal below $E$.
Since $\xi+1<E$ whenever $\xi<E$, we have $D(x-1)=D(x)$, even at $x=E$.
The proposed term therefore reduced to $x+P(x)$ when $D(x)=0$ and to $x-1$ otherwise.
The first expression shifts the natural numbers past zero and fixes all other inputs.
In the second case $x\ge2$, so neither case gives zero.
We give the permutation following Lemma~\ref{inversevr} a second presentation, using $g_E$ from Proposition~\ref{prop:witness-limit} in place of a coefficient $E$.
Every chosen dependency now preserves the first epsilon tree, while the unique preimage of zero still has birthday $E$.

\subsection*{Correction 168: The ordering in Hilbert's seventeenth problem}
\label{erratum:hilbert-ordering}
In the proof of Theorem~37, p.~111 (PDF p.~121), we omitted the Artin--Schreier step.
We noted that every ordering makes every sum of squares nonnegative.
We restore the converse needed here.
If $f$ is not a sum of squares, we can choose an ordering of $k(\bar x)$ in which $f<0$.
Marker uses this step explicitly in his proof of Hilbert's seventeenth problem \cite[Theorem~3.3.3, p.~94, and Theorem~3.3.22, p.~99]{Mar01}.
In Definition~49 on the same page of the dissertation we also specify the domain of evaluation.
For $f=p/q$ the formula transferred by model completeness in Theorem~\ref{Hilbert17} requires $q\ne0$ and $pq<0$ at the same tuple.

\subsection*{Correction 169: The initial plus in the omega map}
\label{erratum:omega-initial-plus}
In Theorem~20, p.~92 (PDF p.~102), the displayed concatenation is empty at $a=0$ since $\phi a=0$.
The sign sequence of $\omega^0=1$ is the single pair $\langle 1,0\rangle$.
For $a\ne0$ retain the minus lengths and use $\omega^{\gamma_i}$ pluses if $i=0$ or $\alpha_i>0$, and zero pluses otherwise.
Indeed Gonshor starts with one plus and then expands each input sign separately \cite[Theorem~5.11(a), p.~80]{Gonshor}.
A later empty plus run contributes nothing.
For example, appending a minus to the alternating word $(+-)^\omega$ decreases the input, whereas the printed rule starts the new pair with $\omega^\omega$ pluses and increases the output.
The proof of Theorem~\ref{signsequencetheorem} gives the grouping used for monomials.
See also Corrections~160 and~163 for the higher maps.

\subsection*{Correction 170: Strategies and normal play}
\label{erratum:normal-play-strategies}
In Definition~13, p.~37 (PDF p.~47), the equation $G_{i+1}=\sigma(G_i)$ applies only on the turns of the player following $\sigma$.
Fix the starting player and allow every legal reply by the opponent.
A winning strategy must win every maximal play consistent with it.
In normal play the player unable to move on their turn loses.
For instance, if Right starts at $1=\game{0}{}$, Left wins without a move and the position never reaches $0$.
We state the stopping rule consistently at the start of Section~\ref{PG}.
Under the Descending Game Condition every play terminates, so survival and winning agree.
The comparisons $G>0$ and $G<0$ require Left and Right, respectively, to win for either choice of starting player.

\subsection*{Clarification 171: Minimal length and reciprocals}
\label{erratum:comparability-domain}
In Theorem~6(1), p.~50 (PDF p.~60), and Correction~47, minimize length only among positive infinitely large members of the class.
Although $x\sim_{comp}1/x$, for $x=\omega^\omega$ Theorem~20 gives
$\iota(1/x)=\omega^2<\omega^\omega=\iota(x)$.

\subsection*{Correction 172: Upper options in logarithm uniformity}
\label{erratum:log-upper-options}
In the proof of Theorem~58, p.~203 (PDF p.~213), let $F(t)=\log(\omega^t)$.
For $a<x<a_R$ the second upper comparison introduces two undefined symbols.
Read $a$ for $b$ and $a_R$ for $b_R$, as in Gonshor's comparison with a single upper option \cite[Lemma~10.1, pp.~170--171]{Gonshor}.
Thus $F(x)-\omega^{(x-a)/n}\ge F(a_R)-\omega^{(a_R-a)/n}$.
Subtracting $2n$ from both sides of the preceding $+n$ comparison gives the required Right option comparison $F(x)-n\le F(a_R)-n$.
These comparisons use the cut of Correction~37.

\subsection*{Correction 173: Definition of the semiring}
\label{erratum:semiring-opening}
In the definition of $S(C)$ on p.~108 (PDF p.~118), read “For any subset $C$” for “For any subset for any subset $C$”.
The repetition affects neither the generators nor any subsequent result.

\subsection*{Correction 174: Birthdays after first reduction}
\label{erratum:first-reduction-birthdays}
In Lemma~18 and Corollary~21, pp.~243--244 (PDF pp.~253--254), put $z=b^oa$ for the first reduction of $b$ by $a$.
Both birthdays weakly decrease under reduction.
Equality of the birthdays of $z$ and $b$ implies equality for $\omega^z$ and $\omega^b$.
Equivalently, a strict decrease for the images implies a strict decrease for the exponents.
Both converses fail. For $a=(-+)$ and $b=(--++)$, Rule~I deletes the initial minus, giving $z=(-++)$.
The final plus block of length $\omega^2$ absorbs the preceding signs in both images.
See \cite[Theorem~5.11(a), p.~80, and Rule~I, pp.~84--85]{Gonshor} and the proof of Lemma~\ref{iotaomegared}.

\subsection*{Correction 175: The birthday of a real multiple}
\label{erratum:real-multiple-birthday}
In Fact~4(5), p.~95 (PDF p.~105), take the birthday of the whole product and require $a\ne0$.
For $r\in\R^\times$ and $a\ne0$ we have $|\iota(\omega^a r)|=|\iota(\omega^a)|$ by \cite[Lemma~6.2, p.~98]{Gonshor}.
At $a=0$ and $r=2$ the two cardinalities are $2$ and $1$.

\subsection*{Correction 176: Exponents in the constructed root}
\label{erratum:root-exponent-bound}
In Fact~4(12), p.~95 (PDF p.~105), the parameters $\alpha$ and $\kappa$ lack their context.
In the proof of Gonshor's Theorem~6.4 let $\alpha$ bound the birthdays of the coefficients of the odd-degree polynomial, with $\kappa=|\alpha|$ infinite.
The least epsilon number above $\alpha$ has cardinality $\kappa$ and bounds the birthdays of the exponents in the normal form of the constructed root \cite[pp.~102--103]{Gonshor}.
\pagebreak
\subsection*{Correction 177: Strict birthday cardinality cutoffs}
\label{erratum:strict-cardinal-field}
In Fact~4(13), p.~95 (PDF p.~105), the last sentence introduces $d$ without specifying the cutoff.
Keep $|\iota(a)|\le\kappa$ for infinite $\kappa$. In particular, $|\iota(a)|\le\aleph_0$ is equivalent to $\iota(a)<\omega_1$, so all countable ordinal birthdays are included.
The strict version $|\iota(a)|<\kappa$ gives a real closed field for uncountable $\kappa$ by the finite-parameter argument in Fact~\ref{iotafacts}(13).
For $\kappa=\aleph_0$ the strict cut consists of the dyadics and omits $1/3$.

\subsection*{Correction 178: Common heads at a limit}
\label{erratum:union-shared-heads}
In the reduction remark on p.~97 (PDF p.~107), a largest common head with one earlier exponent need not exist.
For Rule~I take the union of all earlier common heads, as in the positionwise definition \cite[pp.~84--85]{Gonshor}.
A single earlier exponent suffices when the union is attained.
Rule~II still requires the immediate predecessor.

\subsection*{Correction 179: Exponential compatibility}
\label{erratum:exponential-compatibility-typo}
In Fact~9(15) of the revised text, delete the stray dollar sign after the exponential compatibility identity.

\subsection*{Correction 180: Path comparisons and derivation laws}
\label{erratum:path-fact-references}
In Fact~9(6), refer to item~(5) and state explicitly that both path derivatives are nonzero.
In the proof of Theorem~61, cite Fact~9(8) for the minimum term and Fact~9(7) for the comparison of path derivatives. Replace \emph{but} with \emph{by} in the latter reference.
In the proof of Theorem~62, cite Fact~9(12)--(17) for the derivation laws.

\subsection*{Correction 181: Exponential field reference}
\label{erratum:exponential-field-reference}
For Theorem~81, cite van den Dries and Ehrlich on surreal exponentiation together with their erratum \cite{vdDEhr00,vdDEhr01Erratum}.

\subsection*{Correction 182: Logarithmic sequence}
\label{erratum:logarithmic-sequence}
In the discussion of the pre-derivative, close the second sequence as \(\langle \log^{(i)}(\kappa(-\alpha)) \rangle\).

\subsection*{Correction 183: Definition of a path}
\label{erratum:definition-of-a-path}
In the path definition, read \emph{a sequence} and \emph{is a term}. In the following sentence, typeset \(x\) in math mode.

\subsection*{Correction 184: Second path in the comparison}
\label{erratum:second-path-in-the-comparison}
In Fact~9(7), read \(\ell(Q(n))\), where \(Q\) denotes the second path.

\subsection*{Correction 185: Summability reference}
\label{erratum:summability-reference}
For the proof of Theorem~61, cite Berarducci and Mantova \cite[Proposition~6.20, pp.~34--35]{BM00}.

\subsection*{Correction 186: Domination along a path}
\label{erratum:path-domination}
In Fact~9(3) (original p.~214), replace the final \(<\) by \(\prec\), as in \cite[Lemma~6.14, p.~33]{BM00}.
For \(i>0\), the term \(P(i)\) has infinite absolute value, so \(\log|P(i)|\prec P(i)\) regardless of its sign.
Indeed, writing \(P(i)=r\exp(\gamma)\) with \(r\in\R^\times\), we have
\(\log|P(i)|=\gamma+\log|r|\).
The next term \(P(i+1)\) belongs to the purely infinite part \(\gamma\), giving
\(1\prec P(i+1)\preceq\log|P(i)|\).

\subsection*{Correction 187: Inclusive partial sums in Theorem 57}
\label{erratum:inclusive-exponential-prefixes}
In the limit step of Theorem~57, both partial sums include the term at index \(\gamma\), as in \cite[Theorem~10.13, p.~174]{Gonshor}.
The remaining sum runs over \(\gamma<i<\alpha\).
Its quotient by \(\omega^{a_\gamma}\) is infinitesimal because every remaining exponent is strictly smaller than \(a_\gamma\).

\subsection*{Correction 188: Exponential bounds in Theorem 57}
\label{erratum:exponential-series-bounds}
With the inclusive prefixes of Correction~187, put \(A=\omega^{a_\gamma}\) and \(B=\omega^{g(a_\gamma)}\).
Use \(X_\gamma\pm sA\) on the two sides, with \(s\) positive real.
For either distance \(d\) from the input to these bounds, \(d/A\) is infinitely close to \(s\).
Thus \(1\le[d]_n<A^{n+1}\), and the odd partial sums at \(-d\) are negative.
Compare the exponents using \((n+1)a_\gamma<sB/2\) before applying the omega map.
The options at \(n=0\) already give the bounds needed for simplicity.
The revised proof spells out this argument for real coefficients and at limits \cite[Theorem~10.13, pp.~173--175]{Gonshor}.

\subsection*{Correction 189: Nonzero contributions and shifted paths in Theorem 61}
\label{erratum:nonzero-path-chain}
The proof on original pp.~215--217 follows Berarducci and Mantova \cite[Proposition~6.20, pp.~34--35]{BM00}.
Two steps left implicit in that proof also went unstated in the dissertation.
Discard zero contributions before forming the chain, since they have empty support.
If two shifted paths coincided, their distinct initial terms would be strictly decreasing in domination.
Multiplication by the common nonzero shifted derivative would contradict the ascending chain.
Thus the shifted paths remain pairwise distinct, as required for induction.
The source correctly distinguishes the maximizing term \(r\exp(\gamma)\) from its \(\ell\)-value \(\gamma\).
We restore that distinction and retain the path space \(\mathcal P(\gamma)\) of Correction~43.

\subsection*{Correction 190: Restriction to the log-atomic numbers}
\label{erratum:log-atomic-restriction}
In Theorem~62 (original p.~217), evaluate the unique path at a log-atomic input at index zero.
Its empty initial product gives the prescribed pre-derivative.
The dissertation combined the extension theorem with a separate field observation and introduced inconsistent field notation.
Berarducci and Mantova use \(\R\langle\langle\mathbb L\rangle\rangle\) throughout their remark \cite[Theorem~6.30, Remark~6.31 and Definition~8.1]{BM00}.
The revised remark restores this field and proves closure under the derivation by minimality.

\subsection*{Revision 191: The growth hypothesis in item (5)}
\label{erratum:exp-omega-growth}
In the retained proposal of Section~\ref{Texpomega}, item~(5) omitted a sufficient lower bound on the argument.
For \(n=3\) and \(x=4\) the old hypothesis \(x>n\) would give \(\exp(4)>64\), whereas item~(16) gives \(\exp(4)<64\).
Replace the scheme by
\[
 \forall x\,\bigl(x>n^2\longrightarrow \exp(x)>x^n\bigr)
 \qquad(n=1,2,\ldots).
\]
Section~\ref{Texpomega} verifies the bound and gives a set model.
The questions of model completeness and of the implication \(T_0\models\tau\) concern the revised scheme.

\subsection*{Correction 192: The numeric subgroup of games}
\label{erratum:numeric-subgroup}
The introduction (original pp.~5 and~24) described the surreal numbers as a maximal or maximum linear order among partizan games.
Delete both assertions.
For every positive surreal \(a\) and every positive integer \(n\), Proposition~\ref{up-below-positive-surreals} gives \(\uparrow<a/n\), hence \(n{\uparrow}<a\).
Thus the sign of \(b+k{\uparrow}\), for \(b\in\sur\) and \(k\in\Z\), is the sign of \(b\) if \(b\ne0\) and the sign of \(k\) otherwise.
These values form a strictly larger linearly ordered subgroup.

\subsection*{Correction 193: Uniform continuity and partial Veblen rank}
\label{erratum:continuous-rank}
Conjecture~1 (original p.~224) asked whether continuity forces the partial Veblen ranks of a genetic function to vanish eventually.
Even the displayed uniform continuity condition permits a counterexample.
In Section~\ref{furtherresultstg} we construct a genetic \(J\) which is constant on every interval of radius less than \(1/2\).
For \(F=\Phi_1\circ J\), the input \(\omega^\delta\) witnesses failure of rank zero whenever \(\delta<\epsilon_\delta\), in particular at every successor index.
The separate conjecture about o-minimality remains open.

\subsection*{Correction 194: Misère play at the empty game}
\label{erratum:misere-empty}
On original p.~34 (PDF p.~44) the winner is correct, but the explanation assigns the missing move to the second player.
In misère play the player to move wins when unable to move.
At the empty game this is the first player.

\subsection*{Correction 195: The limit sum in Fact 1(4)}
\label{erratum:limit-summand}
On original p.~53 (PDF p.~63), the summand was omitted to the left of the defining cut.
Read \(\sum_{i<\mu}\omega(y_i)r_i\), continuing the notation of item~(3).
Both families of options remain unchanged.

\subsection*{Correction 196: The number of sign pairs}
\label{erratum:length-pair-range}
On original p.~16 (PDF p.~26), the length formula included the index \(\phi a\).
Since \(\phi a\) counts the pairs, the ordinal sum runs over \(i<\phi a\).
For the empty sequence the sum is empty.
The cumulative plus count through a given pair still includes that pair.

\subsection*{Correction 197: The trailing pairs in Theorem 21}
\label{erratum:coefficient-pair-range}
In Theorem~\ref{signsequencereal} (original p.~92, PDF p.~102), replace \(0<i\le\iota r\) by \(0<i<\phi r\).
The first pair has already been treated separately.
For instance, \(2\) has two signs in a single pair, so there are no further pairs to append.
The sign expansion still follows \cite[Theorem~5.12(a,b), p.~85]{Gonshor}.

\subsection*{Revision 198: Grouping and numbering in the exponential scheme}
\label{erratum:exp-omega-grouping}
In the retained proposal of Section~\ref{Texpomega}, close the monotonicity implications in (2) and (6).
Item~(13) repeats (10) by symmetry of equality.
We retain both positions to preserve references to the seventeen clauses.

\subsection*{Correction 199: The generator ring}
\label{erratum:generator-ring-index}
On original pp.~256--257 (PDF pp.~266--267), the parameter \(s\subseteq n\) in \(M_n^s\) did not occur in the generators.
Write \(M_n\) throughout this discussion.
All four families still range over every coordinate, with the same coefficient field \(k\).

\subsection*{Clarification 200: The height index in the unary option bound}
\label{erratum:unary-height-index}
In the proof of the unary option bound in Addendum~9, the index \(g\) was free.
For every ordinal \(\gamma\), the first hypothesis gives preservation of \(\sur(\varphi_{m+1}(\gamma))\) by each \(G_i\).
This includes each successor index used in the induction.

\subsection*{Clarification 201: References to the selected scheme}
\label{erratum:selected-scheme-number}
The references to Definition~83 in Section~\ref{TGtheories} and the witness addendum refer to the accepted dissertation, p.~220 (PDF p.~230).
They concern the selection of axioms, which is distinct from taking the entire true \(\forall\exists\) fragment.

\subsection*{Clarification 202: The partition of sign positions}
\label{erratum:sign-day-interval}
In the addendum for Theorem~\ref{surdiotapav}, the interval is \([\iota(H),\iota(K))\).
The day of the prefix \(H\) is included and the day of \(K\) is excluded.
The restored explanation groups these days by the size of the displacement from \(H\) and identifies the corresponding upper and lower estimates in Lean.

\subsection*{Correction 203: Restricted analytic functions and genetic admission}
\label{erratum:restricted-analytic-admission}
The Summary, p.~viii (PDF p.~9), and Chapter~6, p.~188 (PDF p.~198), include real-analytic functions among the genetic functions studied here.
Convergence of a real power series alone gives no genetic presentation.
Even at a real argument, its partial sums may fail to converge in the surreal order topology, as we show in Section~\ref{restricted-analytic-functions}.

In his 2004 Edinburgh dissertation \emph{Integration on Surreal Numbers}, Section~4.2, pp.~83--85 (PDF pp.~84--86), Antongiulio Fornasiero treats infinitesimal arguments by simultaneous recursion on the function and its derivatives.
Whether every induced restricted analytic operation admits an individual genetic presentation under Section~\ref{geneticdefinable} remains open here.

Every whole tree of epsilon height is closed under the induced restricted analytic operations
\cite[Proposition~4.7(2) and Corollary~5.5, pp.~183, 187]{vdDEhr00}, read with \cite[p.~295]{vdDEhr01Erratum}.
Consequently each unary operation in this family has both Veblen rank and Berenbeim--Veblen rank zero.

\subsection*{Correction 204: Entire genetic presentations of $\kappa$ and $\lambda$}
\label{erratum:atomic-admission}
In the opening of Chapter~6, p.~188 (PDF p.~198), we denied that $\kappa$ and $\lambda$ are entire genetic.
Remark~31, p.~201 (PDF p.~211), asserted that both are.
Under the individual adjunction rule of Section~\ref{geneticdefinable} the affirmative statement holds.
The uniform recursions of Berarducci and Mantova \cite[Definitions~5.12 and~5.21, Corollary~5.15 and Remark~5.22, pp.~27--29]{BM00} require a further argument here, since the positive logarithm itself has a restricted domain.

Every logarithm in either recursion acts on a number of the form $\omega^{\omega^a}$.
In Section~\ref{sec:atomic-maps} we construct an entire genetic function agreeing with $\log$ on these arguments and prove that its iterates give the required options.
We then adjoin each map separately.
The \hyperref[proof:atomic-admission]{proof}, also verified in Lean, uses no hypothesis about invariant trees.
The rank and closure arguments of Corrections~124--127 and Theorem~\ref{restored:log-atomic-closure} stand independently.

\pagebreak

\subsection*{Correction 205: The Berarducci--Mantova derivative}
\label{erratum:bm-ranks}
On p.~188 (PDF p.~198) we proposed to study the Veblen rank of $\partial_{BM}$.
On p.~211 (PDF p.~221) we asserted without proof that the derivative is not entire genetic.
We withdraw that assertion.
The individual presentations of $\kappa$ and $\lambda$ in \hyperref[erratum:atomic-admission]{Correction~204} do not settle the corresponding question for the derivative.
The path construction itself can pass from $-\omega$ to $\log\omega$, which is no initial segment of $-\omega$.

Both ranks in Section~\ref{Veblen} apply to every total unary Class function from $\sur$ to $\sur$.
The \hyperref[proof:bm-ranks]{proof in Section~\ref*{BMderivative}} gives
$VR(\partial_{BM})=BVR(\partial_{BM})=0$.
It bounds the birthdays of the path contributions uniformly for each input and separately bounds the order type of the collected support.
The earlier appeal in the revised motivation to closure under $\lambda$ alone was insufficient.
The \hyperref[proof:bm-levels]{level tests} also show why rank zero is consistent with failure of tameness, strong tameness and the sup property.
Whether $\partial_{BM}$ admits an entire genetic presentation under the individual rule remains open here.
\pagebreak

\subsection*{Correction 206: Branch extension and witnesses}
\label{erratum:branch-extension}
In the expanded discussion of Conjecture~\ref{branchextension} in Section~\ref{furtherresultstg},
we conflated nonnegativity at every predecessor pair with persistence of a single witness.
This passage was added after the dissertation.
Even the affine polynomial $v+1-2u$ can be positive at every old pair and negative at a new one.
The certificate of Theorem~\ref{positivstellensatz} applies on the locus for which it was obtained.
Bounding the current argument by an old Right predecessor gives no such certificate for the pairs.

A fixed term in the predecessor slots alone retains every old witness along a sign extension.
The \hyperref[proof:branch-persistence]{proof} uses simplicity.
When the term also uses the current argument, even continuous, pointwise linearly ordered Left options
can lose all their witnesses at the first omitted birthday.
The \hyperref[proof:branch-limit]{example} refines the construction in Section~\ref{addendum:witness-complexity}.
Thus the proposed induction needs a further hypothesis at limit branches.
The transfer of positivity for a polynomial function over a real closed subfield stands.
\pagebreak

\section{Bibliography}
\bibliography{main}{}
\bibliographystyle{plain}
\pagebreak

\section{Index}
\end{document}